\pdfoutput=1
\documentclass[10pt, letterpaper, openany]{book}
\usepackage[hcentering,
includehead,width=14.2cm,
top=0.5cm,
height=21.6cm,
paperheight=23.8cm,paperwidth=17cm
]{geometry}

\usepackage[utf8]{inputenc}
\usepackage{textcomp}
\usepackage{amsmath}
\usepackage{amsthm}
\usepackage{amsfonts}
\usepackage{amssymb}
\usepackage{mathtools}
\usepackage{enumitem}
\usepackage{float}
\usepackage{gensymb}
\usepackage{longtable,booktabs,array,calc}
\usepackage{tabularx}
\usepackage{adjustbox}
\usepackage{microtype}
\usepackage{xcolor}
\usepackage{tikz}
\usetikzlibrary{calc,positioning,arrows.meta,patterns,decorations.pathreplacing,fit,backgrounds}
\usepackage{aliascnt}
\usepackage{hyperref}
\usepackage[nameinlink,capitalise,noabbrev]{cleveref}

\hypersetup{
    colorlinks,
    linkcolor={red!50!black},
    citecolor={blue!50!black},
    urlcolor={blue!80!black},
    pdftitle={The Moving Sofa Problem in Angled Hallways},
    pdfauthor={Jerry Anunrojwong}
}

\usepackage[
backend=bibtex,
style=alphabetic,
natbib=true,
]{biblatex}
\makeatletter
\renewcommand*{\l@section}{\@dottedtocline{1}{1.5em}{2.9em}}
\renewcommand*{\l@subsection}{\@dottedtocline{2}{4.4em}{3.2em}}
\makeatother
\AtBeginBibliography{\raggedright}

\allowdisplaybreaks
\numberwithin{equation}{chapter}

\theoremstyle{plain}
\newtheorem{theorem}{Theorem}[section]
\newaliascnt{proposition}{theorem}\newtheorem{proposition}[proposition]{Proposition}\aliascntresetthe{proposition}
\newaliascnt{lemma}{theorem}\newtheorem{lemma}[lemma]{Lemma}\aliascntresetthe{lemma}
\newaliascnt{corollary}{theorem}\newtheorem{corollary}[corollary]{Corollary}\aliascntresetthe{corollary}
\newaliascnt{conjecture}{theorem}\aliascntresetthe{conjecture}
\newtheorem*{mainthm}{Main Theorem}

\theoremstyle{definition}
\newaliascnt{definition}{theorem}\newtheorem{definition}[definition]{Definition}\aliascntresetthe{definition}
\theoremstyle{remark}
\newaliascnt{remark}{theorem}\newtheorem{remark}[remark]{Remark}\aliascntresetthe{remark}
\newaliascnt{example}{theorem}\aliascntresetthe{example}
\crefname{proposition}{Proposition}{Propositions}
\crefname{lemma}{Lemma}{Lemmas}
\crefname{corollary}{Corollary}{Corollaries}
\crefname{conjecture}{Conjecture}{Conjectures}
\crefname{definition}{Definition}{Definitions}
\crefname{remark}{Remark}{Remarks}
\crefname{example}{Example}{Examples}
\crefname{part}{Part}{Parts}
\crefname{mainlemma}{Lemma}{Lemmas}

\setlist[enumerate,1]{label=\arabic*.}

\newcommand{\R}{\mathbb{R}}
\newcommand{\Z}{\mathbb{Z}}
\newcommand{\J}{\mathcal{J}}
\newcommand{\Q}{\mathcal{Q}}
\newcommand{\N}{\mathcal{N}}
\newcommand{\A}{\mathcal{A}}
\newcommand{\Lc}{\mathcal{L}}
\newcommand{\x}{\times}
\newcommand{\Ex}{\operatorname{ex}}

\newcommand{\Fan}{\Upsilon}
\newcommand{\K}{\mathcal K}
\newcommand{\dH}{d_{\rm H}}
\newcommand{\Db}{\bar D}
\newcommand{\Df}{D^\flat}
\newcommand{\Fm}{F_{\rm m}}
\newcommand{\dd}{\,d}
\newcommand{\ua}{u_\alpha}\newcommand{\ub}{u_\beta}
\newcommand{\va}{v_\alpha}\newcommand{\vb}{v_\beta}
\newcommand{\ra}{\rho_\alpha}\newcommand{\rb}{\rho_\beta}
\newcommand{\EB}{E_B}\newcommand{\ED}{E_D}
\newcommand{\Hm}{\mathcal H^1}
\newcommand{\cl}{\operatorname{cl}}
\newcommand{\face}{e}
\newcommand{\Garea}{\mathsf G}
\newcommand{\Tarea}{\mathsf T}
\newcommand{\SI}{\mathcal S_{\rm I}}
\newcommand{\SII}{\mathcal S_{\rm II}}
\newcommand{\muI}{\mu^*_{\rm I}}
\newcommand{\muII}{\mu^*_{\rm II}}
\newcommand{\Law}{\Lambda}
\newcommand{\Xn}{(X$^\natural$)}

\newcommand{\figACap}{(-0.7272,1.0000) -- (-0.7279,1.0000) -- (-0.7285,1.0000) -- (-0.7292,1.0000) -- (-0.7299,1.0000) -- (-0.7306,1.0000) -- (-0.7313,1.0000) -- (-0.7320,1.0000) -- (-0.7327,1.0000) -- (-0.7334,1.0000) -- (-0.7341,1.0000) -- (-0.7348,0.9999) -- (-0.7355,0.9999) -- (-0.7362,0.9999) -- (-0.7369,0.9999) -- (-0.7376,0.9999) -- (-0.7383,0.9999) -- (-0.7390,0.9999) -- (-0.7396,0.9998) -- (-0.7403,0.9998) -- (-0.7410,0.9998) -- (-0.7417,0.9998) -- (-0.7424,0.9998) -- (-0.7431,0.9997) -- (-0.7438,0.9997) -- (-0.7445,0.9997) -- (-0.7452,0.9997) -- (-0.7459,0.9996) -- (-0.7466,0.9996) -- (-0.7473,0.9996) -- (-0.7480,0.9996) -- (-0.7487,0.9995) -- (-0.7493,0.9995) -- (-0.7500,0.9995) -- (-0.7507,0.9994) -- (-0.7514,0.9994) -- (-0.7521,0.9994) -- (-0.7528,0.9993) -- (-0.7535,0.9993) -- (-0.7542,0.9993) -- (-0.7549,0.9992) -- (-0.7556,0.9992) -- (-0.7563,0.9992) -- (-0.7570,0.9991) -- (-0.7577,0.9991) -- (-0.7583,0.9990) -- (-0.7590,0.9990) -- (-0.7597,0.9989) -- (-0.7604,0.9989) -- (-0.7611,0.9988) -- (-0.7618,0.9988) -- (-0.7625,0.9987) -- (-0.7632,0.9987) -- (-0.7639,0.9986) -- (-0.7646,0.9986) -- (-0.7653,0.9985) -- (-0.7660,0.9985) -- (-0.7666,0.9984) -- (-0.7673,0.9984) -- (-0.7680,0.9983) -- (-0.7687,0.9983) -- (-0.7694,0.9982) -- (-0.7701,0.9982) -- (-0.7708,0.9981) -- (-0.7715,0.9980) -- (-0.7722,0.9980) -- (-0.7729,0.9979) -- (-0.7754,0.9977) -- (-0.7798,0.9972) -- (-0.7842,0.9967) -- (-0.7886,0.9962) -- (-0.7931,0.9957) -- (-0.7976,0.9950) -- (-0.8021,0.9944) -- (-0.8067,0.9937) -- (-0.8113,0.9929) -- (-0.8159,0.9922) -- (-0.8205,0.9913) -- (-0.8252,0.9905) -- (-0.8299,0.9895) -- (-0.8346,0.9886) -- (-0.8394,0.9875) -- (-0.8442,0.9865) -- (-0.8490,0.9853) -- (-0.8538,0.9842) -- (-0.8587,0.9830) -- (-0.8636,0.9817) -- (-0.8685,0.9804) -- (-0.8734,0.9790) -- (-0.8783,0.9776) -- (-0.8833,0.9761) -- (-0.8883,0.9746) -- (-0.8933,0.9730) -- (-0.8983,0.9714) -- (-0.9034,0.9697) -- (-0.9085,0.9680) -- (-0.9136,0.9662) -- (-0.9187,0.9643) -- (-0.9238,0.9624) -- (-0.9289,0.9605) -- (-0.9341,0.9585) -- (-0.9392,0.9564) -- (-0.9444,0.9543) -- (-0.9496,0.9521) -- (-0.9548,0.9498) -- (-0.9601,0.9475) -- (-0.9653,0.9452) -- (-0.9705,0.9427) -- (-0.9758,0.9403) -- (-0.9811,0.9377) -- (-0.9863,0.9351) -- (-0.9916,0.9325) -- (-0.9969,0.9298) -- (-1.0022,0.9270) -- (-1.0075,0.9241) -- (-1.0128,0.9212) -- (-1.0181,0.9183) -- (-1.0234,0.9152) -- (-1.0288,0.9122) -- (-1.0341,0.9090) -- (-1.0394,0.9058) -- (-1.0447,0.9025) -- (-1.0501,0.8992) -- (-1.0554,0.8958) -- (-1.0607,0.8923) -- (-1.0661,0.8888) -- (-1.0714,0.8852) -- (-1.0767,0.8816) -- (-1.0820,0.8778) -- (-1.0873,0.8740) -- (-1.0926,0.8702) -- (-1.0979,0.8663) -- (-1.1032,0.8623) -- (-1.1085,0.8583) -- (-1.1105,0.8567) -- (-1.1125,0.8551) -- (-1.1145,0.8536) -- (-1.1165,0.8520) -- (-1.1185,0.8504) -- (-1.1205,0.8488) -- (-1.1225,0.8472) -- (-1.1245,0.8455) -- (-1.1265,0.8439) -- (-1.1285,0.8423) -- (-1.1305,0.8406) -- (-1.1325,0.8390) -- (-1.1345,0.8373) -- (-1.1365,0.8356) -- (-1.1385,0.8339) -- (-1.1405,0.8322) -- (-1.1424,0.8305) -- (-1.1444,0.8288) -- (-1.1464,0.8271) -- (-1.1484,0.8254) -- (-1.1503,0.8236) -- (-1.1523,0.8219) -- (-1.1543,0.8201) -- (-1.1562,0.8183) -- (-1.1582,0.8166) -- (-1.1602,0.8148) -- (-1.1621,0.8130) -- (-1.1641,0.8112) -- (-1.1660,0.8093) -- (-1.1680,0.8075) -- (-1.1699,0.8057) -- (-1.1719,0.8038) -- (-1.1738,0.8020) -- (-1.1757,0.8001) -- (-1.1777,0.7982) -- (-1.1796,0.7964) -- (-1.1815,0.7945) -- (-1.1835,0.7926) -- (-1.1854,0.7907) -- (-1.1873,0.7887) -- (-1.1892,0.7868) -- (-1.1911,0.7849) -- (-1.1930,0.7829) -- (-1.1949,0.7810) -- (-1.1968,0.7790) -- (-1.1987,0.7770) -- (-1.2006,0.7751) -- (-1.2025,0.7731) -- (-1.2044,0.7711) -- (-1.2063,0.7691) -- (-1.2082,0.7670) -- (-1.2101,0.7650) -- (-1.2119,0.7630) -- (-1.2138,0.7609) -- (-1.2157,0.7589) -- (-1.2175,0.7568) -- (-1.2194,0.7547) -- (-1.2212,0.7527) -- (-1.2231,0.7506) -- (-1.2249,0.7485) -- (-1.2268,0.7464) -- (-1.2286,0.7442) -- (-1.2304,0.7421) -- (-1.2323,0.7400) -- (-1.2341,0.7378) -- (-1.2359,0.7357) -- (-1.2377,0.7335) -- (-1.2395,0.7314) -- (-1.2413,0.7292) -- (-1.2431,0.7270) -- (-1.2449,0.7248) -- (-1.2467,0.7226) -- (-1.2485,0.7204) -- (-1.2503,0.7181) -- (-1.2521,0.7159) -- (-1.2538,0.7137) -- (-1.2556,0.7114) -- (-1.2574,0.7092) -- (-1.2591,0.7069) -- (-1.2609,0.7046) -- (-1.2626,0.7023) -- (-1.2644,0.7000) -- (-1.2661,0.6977) -- (-1.2678,0.6954) -- (-1.2696,0.6931) -- (-1.2713,0.6908) -- (-1.2730,0.6884) -- (-1.2747,0.6861) -- (-1.2764,0.6837) -- (-1.2781,0.6814) -- (-1.2798,0.6790) -- (-1.2815,0.6766) -- (-1.2832,0.6742) -- (-1.2849,0.6718) -- (-1.2865,0.6694) -- (-1.2882,0.6670) -- (-1.2899,0.6646) -- (-1.2915,0.6622) -- (-1.2932,0.6597) -- (-1.2948,0.6573) -- (-1.2965,0.6548) -- (-1.2981,0.6523) -- (-1.2997,0.6499) -- (-1.3013,0.6474) -- (-1.3029,0.6449) -- (-1.3046,0.6424) -- (-1.3062,0.6399) -- (-1.3077,0.6374) -- (-1.3093,0.6349) -- (-1.3109,0.6323) -- (-1.3125,0.6298) -- (-1.3141,0.6273) -- (-1.3156,0.6247) -- (-1.3172,0.6221) -- (-1.3187,0.6196) -- (-1.3203,0.6170) -- (-1.3218,0.6144) -- (-1.3234,0.6118) -- (-1.3249,0.6092) -- (-1.3264,0.6066) -- (-1.3279,0.6040) -- (-1.3294,0.6013) -- (-1.3309,0.5987) -- (-1.3324,0.5961) -- (-1.3339,0.5934) -- (-1.3354,0.5908) -- (-1.3368,0.5881) -- (-1.3383,0.5854) -- (-1.3397,0.5827) -- (-1.3412,0.5801) -- (-1.3426,0.5774) -- (-1.3441,0.5747) -- (-1.3455,0.5719) -- (-1.3490,0.5652) -- (-1.3525,0.5583) -- (-1.3559,0.5514) -- (-1.3593,0.5445) -- (-1.3627,0.5374) -- (-1.3660,0.5303) -- (-1.3692,0.5231) -- (-1.3725,0.5159) -- (-1.3757,0.5086) -- (-1.3788,0.5012) -- (-1.3819,0.4938) -- (-1.3849,0.4862) -- (-1.3879,0.4787) -- (-1.3909,0.4710) -- (-1.3938,0.4633) -- (-1.3966,0.4556) -- (-1.3994,0.4477) -- (-1.4021,0.4399) -- (-1.4048,0.4319) -- (-1.4074,0.4239) -- (-1.4100,0.4158) -- (-1.4125,0.4077) -- (-1.4150,0.3995) -- (-1.4174,0.3913) -- (-1.4197,0.3830) -- (-1.4220,0.3746) -- (-1.4242,0.3662) -- (-1.4264,0.3577) -- (-1.4285,0.3492) -- (-1.4305,0.3407) -- (-1.4324,0.3320) -- (-1.4343,0.3234) -- (-1.4362,0.3147) -- (-1.4379,0.3059) -- (-1.4396,0.2971) -- (-1.4412,0.2882) -- (-1.4428,0.2793) -- (-1.4443,0.2703) -- (-1.4457,0.2613) -- (-1.4470,0.2523) -- (-1.4483,0.2432) -- (-1.4495,0.2341) -- (-1.4506,0.2249) -- (-1.4517,0.2157) -- (-1.4526,0.2064) -- (-1.4535,0.1971) -- (-1.4544,0.1878) -- (-1.4551,0.1785) -- (-1.4558,0.1691) -- (-1.4564,0.1596) -- (-1.4569,0.1502) -- (-1.4573,0.1407) -- (-1.4576,0.1311) -- (-1.4579,0.1216) -- (-1.4581,0.1120) -- (-1.4582,0.1024) -- (-1.4582,0.0927) -- (-1.4582,0.0831) -- (-1.4580,0.0734) -- (-1.4578,0.0637) -- (-1.4575,0.0539) -- (-1.4571,0.0442) -- (-1.4566,0.0344) -- (-1.4561,0.0246) -- (-1.4554,0.0148) -- (-1.4547,0.0049) -- (-1.4543,-0.0000) -- (-1.4543,-0.0000) -- (-1.4543,-0.0000) -- (-1.4543,-0.0000) -- (-1.4543,-0.0000) -- (-1.4543,-0.0000) -- (-1.4543,-0.0000) -- (-1.4543,-0.0000) -- (-1.4543,-0.0000) -- (-1.4543,-0.0000) -- (-1.4543,-0.0000) -- (-1.4543,-0.0000) -- (-1.4543,-0.0000) -- (-1.4543,-0.0000) -- (-1.4543,-0.0000) -- (-1.4543,-0.0000) -- (-1.4543,-0.0000) -- (-1.4543,-0.0000) -- (-1.4543,-0.0000) -- (-1.4543,-0.0000) -- (-1.4543,-0.0000) -- (-1.4543,-0.0000) -- (-1.4543,-0.0000) -- (-1.4543,-0.0000) -- (-1.4543,-0.0000) -- (-1.4543,-0.0000) -- (-1.4543,-0.0000) -- (-1.4543,-0.0000) -- (-1.4543,-0.0000) -- (-1.4543,-0.0000) -- (-1.4543,-0.0000) -- (-1.4543,-0.0000) -- (-1.4543,-0.0000) -- (-1.4543,-0.0000) -- (-1.4543,-0.0000) -- (-1.4543,-0.0000) -- (-1.4543,-0.0000) -- (-1.4543,-0.0000) -- (-1.4543,-0.0000) -- (-1.4543,-0.0000) -- (-1.4543,-0.0000) -- (-1.4543,-0.0000) -- (-1.4543,-0.0000) -- (-1.4543,-0.0000) -- (-1.4543,-0.0000) -- (-1.4543,-0.0000) -- (-1.4543,-0.0000) -- (-1.4543,-0.0000) -- (-1.4543,-0.0000) -- (-1.4543,-0.0000) -- (-1.4543,-0.0000) -- (-1.4543,-0.0000) -- (-1.4543,-0.0000) -- (-1.4543,-0.0000) -- (-1.4543,-0.0000) -- (-1.4543,-0.0000) -- (-1.4543,-0.0000) -- (-1.4543,-0.0000) -- (-1.4543,-0.0000) -- (-1.4543,-0.0000) -- (-1.4543,-0.0000) -- (-1.4543,-0.0000) -- (-1.4543,-0.0000) -- (-1.4543,-0.0000) -- (-1.4543,-0.0000) -- (-1.4543,-0.0000) -- (-1.4543,-0.0000) -- (1.4543,-0.0000) -- (1.4543,-0.0000) -- (1.4543,-0.0000) -- (1.4543,-0.0000) -- (1.4543,-0.0000) -- (1.4543,-0.0000) -- (1.4543,-0.0000) -- (1.4543,-0.0000) -- (1.4543,-0.0000) -- (1.4543,-0.0000) -- (1.4543,-0.0000) -- (1.4543,-0.0000) -- (1.4543,-0.0000) -- (1.4543,-0.0000) -- (1.4543,-0.0000) -- (1.4543,-0.0000) -- (1.4543,-0.0000) -- (1.4543,-0.0000) -- (1.4543,-0.0000) -- (1.4543,-0.0000) -- (1.4543,-0.0000) -- (1.4543,-0.0000) -- (1.4543,-0.0000) -- (1.4543,-0.0000) -- (1.4543,-0.0000) -- (1.4543,-0.0000) -- (1.4543,-0.0000) -- (1.4543,-0.0000) -- (1.4543,-0.0000) -- (1.4543,-0.0000) -- (1.4543,-0.0000) -- (1.4543,-0.0000) -- (1.4543,-0.0000) -- (1.4543,-0.0000) -- (1.4543,-0.0000) -- (1.4543,-0.0000) -- (1.4543,-0.0000) -- (1.4543,-0.0000) -- (1.4543,-0.0000) -- (1.4543,-0.0000) -- (1.4543,-0.0000) -- (1.4543,-0.0000) -- (1.4543,-0.0000) -- (1.4543,-0.0000) -- (1.4543,-0.0000) -- (1.4543,-0.0000) -- (1.4543,-0.0000) -- (1.4543,-0.0000) -- (1.4543,-0.0000) -- (1.4543,-0.0000) -- (1.4543,-0.0000) -- (1.4543,-0.0000) -- (1.4543,-0.0000) -- (1.4543,-0.0000) -- (1.4543,-0.0000) -- (1.4543,-0.0000) -- (1.4543,-0.0000) -- (1.4543,-0.0000) -- (1.4543,-0.0000) -- (1.4543,-0.0000) -- (1.4543,-0.0000) -- (1.4543,-0.0000) -- (1.4543,-0.0000) -- (1.4543,-0.0000) -- (1.4543,-0.0000) -- (1.4543,-0.0000) -- (1.4546,0.0033) -- (1.4553,0.0131) -- (1.4560,0.0229) -- (1.4566,0.0328) -- (1.4570,0.0425) -- (1.4575,0.0523) -- (1.4578,0.0620) -- (1.4580,0.0718) -- (1.4582,0.0815) -- (1.4582,0.0911) -- (1.4582,0.1008) -- (1.4581,0.1104) -- (1.4579,0.1200) -- (1.4577,0.1296) -- (1.4574,0.1391) -- (1.4569,0.1486) -- (1.4564,0.1581) -- (1.4559,0.1675) -- (1.4552,0.1769) -- (1.4545,0.1863) -- (1.4537,0.1956) -- (1.4528,0.2049) -- (1.4518,0.2141) -- (1.4508,0.2234) -- (1.4497,0.2325) -- (1.4485,0.2417) -- (1.4473,0.2508) -- (1.4459,0.2598) -- (1.4445,0.2688) -- (1.4431,0.2778) -- (1.4415,0.2867) -- (1.4399,0.2956) -- (1.4382,0.3044) -- (1.4365,0.3132) -- (1.4347,0.3219) -- (1.4328,0.3306) -- (1.4308,0.3392) -- (1.4288,0.3478) -- (1.4267,0.3563) -- (1.4246,0.3648) -- (1.4224,0.3732) -- (1.4201,0.3816) -- (1.4178,0.3899) -- (1.4154,0.3981) -- (1.4129,0.4063) -- (1.4104,0.4145) -- (1.4079,0.4226) -- (1.4053,0.4306) -- (1.4026,0.4385) -- (1.3999,0.4464) -- (1.3971,0.4543) -- (1.3942,0.4620) -- (1.3914,0.4698) -- (1.3884,0.4774) -- (1.3854,0.4850) -- (1.3824,0.4925) -- (1.3793,0.5000) -- (1.3762,0.5074) -- (1.3730,0.5147) -- (1.3698,0.5219) -- (1.3665,0.5291) -- (1.3632,0.5362) -- (1.3599,0.5433) -- (1.3565,0.5503) -- (1.3530,0.5572) -- (1.3496,0.5640) -- (1.3461,0.5708) -- (1.3443,0.5742) -- (1.3429,0.5769) -- (1.3414,0.5796) -- (1.3400,0.5823) -- (1.3385,0.5850) -- (1.3371,0.5876) -- (1.3356,0.5903) -- (1.3341,0.5930) -- (1.3326,0.5956) -- (1.3312,0.5983) -- (1.3297,0.6009) -- (1.3282,0.6035) -- (1.3266,0.6062) -- (1.3251,0.6088) -- (1.3236,0.6114) -- (1.3221,0.6140) -- (1.3205,0.6166) -- (1.3190,0.6191) -- (1.3174,0.6217) -- (1.3159,0.6243) -- (1.3143,0.6268) -- (1.3128,0.6294) -- (1.3112,0.6319) -- (1.3096,0.6344) -- (1.3080,0.6370) -- (1.3064,0.6395) -- (1.3048,0.6420) -- (1.3032,0.6445) -- (1.3016,0.6470) -- (1.3000,0.6495) -- (1.2984,0.6519) -- (1.2967,0.6544) -- (1.2951,0.6569) -- (1.2934,0.6593) -- (1.2918,0.6617) -- (1.2901,0.6642) -- (1.2885,0.6666) -- (1.2868,0.6690) -- (1.2851,0.6714) -- (1.2835,0.6738) -- (1.2818,0.6762) -- (1.2801,0.6786) -- (1.2784,0.6810) -- (1.2767,0.6833) -- (1.2750,0.6857) -- (1.2733,0.6880) -- (1.2716,0.6904) -- (1.2699,0.6927) -- (1.2681,0.6950) -- (1.2664,0.6973) -- (1.2647,0.6996) -- (1.2629,0.7019) -- (1.2612,0.7042) -- (1.2594,0.7065) -- (1.2577,0.7088) -- (1.2559,0.7110) -- (1.2541,0.7133) -- (1.2524,0.7155) -- (1.2506,0.7178) -- (1.2488,0.7200) -- (1.2470,0.7222) -- (1.2452,0.7244) -- (1.2434,0.7266) -- (1.2416,0.7288) -- (1.2398,0.7310) -- (1.2380,0.7332) -- (1.2362,0.7353) -- (1.2344,0.7375) -- (1.2326,0.7396) -- (1.2307,0.7418) -- (1.2289,0.7439) -- (1.2271,0.7460) -- (1.2252,0.7481) -- (1.2234,0.7502) -- (1.2215,0.7523) -- (1.2197,0.7544) -- (1.2178,0.7565) -- (1.2160,0.7585) -- (1.2141,0.7606) -- (1.2122,0.7626) -- (1.2104,0.7647) -- (1.2085,0.7667) -- (1.2066,0.7687) -- (1.2047,0.7707) -- (1.2028,0.7727) -- (1.2010,0.7747) -- (1.1991,0.7767) -- (1.1972,0.7787) -- (1.1953,0.7807) -- (1.1934,0.7826) -- (1.1914,0.7846) -- (1.1895,0.7865) -- (1.1876,0.7884) -- (1.1857,0.7903) -- (1.1838,0.7923) -- (1.1819,0.7942) -- (1.1799,0.7961) -- (1.1780,0.7979) -- (1.1761,0.7998) -- (1.1741,0.8017) -- (1.1722,0.8035) -- (1.1702,0.8054) -- (1.1683,0.8072) -- (1.1664,0.8090) -- (1.1644,0.8109) -- (1.1625,0.8127) -- (1.1605,0.8145) -- (1.1585,0.8163) -- (1.1566,0.8180) -- (1.1546,0.8198) -- (1.1526,0.8216) -- (1.1507,0.8233) -- (1.1487,0.8251) -- (1.1467,0.8268) -- (1.1448,0.8285) -- (1.1428,0.8302) -- (1.1408,0.8320) -- (1.1388,0.8337) -- (1.1368,0.8353) -- (1.1348,0.8370) -- (1.1328,0.8387) -- (1.1309,0.8403) -- (1.1289,0.8420) -- (1.1269,0.8436) -- (1.1249,0.8453) -- (1.1229,0.8469) -- (1.1209,0.8485) -- (1.1189,0.8501) -- (1.1169,0.8517) -- (1.1149,0.8533) -- (1.1128,0.8549) -- (1.1108,0.8564) -- (1.1088,0.8580) -- (1.1041,0.8616) -- (1.0988,0.8656) -- (1.0935,0.8696) -- (1.0882,0.8734) -- (1.0829,0.8772) -- (1.0776,0.8809) -- (1.0723,0.8846) -- (1.0669,0.8882) -- (1.0616,0.8917) -- (1.0563,0.8952) -- (1.0510,0.8986) -- (1.0456,0.9020) -- (1.0403,0.9053) -- (1.0350,0.9085) -- (1.0297,0.9116) -- (1.0243,0.9147) -- (1.0190,0.9178) -- (1.0137,0.9207) -- (1.0084,0.9237) -- (1.0031,0.9265) -- (0.9978,0.9293) -- (0.9925,0.9320) -- (0.9872,0.9347) -- (0.9819,0.9373) -- (0.9767,0.9398) -- (0.9714,0.9423) -- (0.9662,0.9448) -- (0.9609,0.9471) -- (0.9557,0.9494) -- (0.9505,0.9517) -- (0.9453,0.9539) -- (0.9401,0.9560) -- (0.9349,0.9581) -- (0.9298,0.9601) -- (0.9246,0.9621) -- (0.9195,0.9640) -- (0.9144,0.9659) -- (0.9093,0.9677) -- (0.9042,0.9694) -- (0.8992,0.9711) -- (0.8941,0.9728) -- (0.8891,0.9743) -- (0.8841,0.9759) -- (0.8792,0.9774) -- (0.8742,0.9788) -- (0.8693,0.9802) -- (0.8644,0.9815) -- (0.8595,0.9828) -- (0.8546,0.9840) -- (0.8498,0.9852) -- (0.8450,0.9863) -- (0.8402,0.9874) -- (0.8354,0.9884) -- (0.8307,0.9894) -- (0.8260,0.9903) -- (0.8213,0.9912) -- (0.8166,0.9920) -- (0.8120,0.9928) -- (0.8074,0.9936) -- (0.8029,0.9943) -- (0.7983,0.9949) -- (0.7938,0.9956) -- (0.7893,0.9961) -- (0.7849,0.9967) -- (0.7805,0.9971) -- (0.7761,0.9976) -- (0.7730,0.9979) -- (0.7723,0.9980) -- (0.7716,0.9980) -- (0.7709,0.9981) -- (0.7702,0.9981) -- (0.7695,0.9982) -- (0.7688,0.9983) -- (0.7681,0.9983) -- (0.7675,0.9984) -- (0.7668,0.9984) -- (0.7661,0.9985) -- (0.7654,0.9985) -- (0.7647,0.9986) -- (0.7640,0.9986) -- (0.7633,0.9987) -- (0.7626,0.9987) -- (0.7619,0.9988) -- (0.7612,0.9988) -- (0.7605,0.9989) -- (0.7598,0.9989) -- (0.7592,0.9990) -- (0.7585,0.9990) -- (0.7578,0.9991) -- (0.7571,0.9991) -- (0.7564,0.9991) -- (0.7557,0.9992) -- (0.7550,0.9992) -- (0.7543,0.9993) -- (0.7536,0.9993) -- (0.7529,0.9993) -- (0.7522,0.9994) -- (0.7515,0.9994) -- (0.7508,0.9994) -- (0.7502,0.9995) -- (0.7495,0.9995) -- (0.7488,0.9995) -- (0.7481,0.9996) -- (0.7474,0.9996) -- (0.7467,0.9996) -- (0.7460,0.9996) -- (0.7453,0.9997) -- (0.7446,0.9997) -- (0.7439,0.9997) -- (0.7432,0.9997) -- (0.7425,0.9998) -- (0.7418,0.9998) -- (0.7411,0.9998) -- (0.7405,0.9998) -- (0.7398,0.9998) -- (0.7391,0.9999) -- (0.7384,0.9999) -- (0.7377,0.9999) -- (0.7370,0.9999) -- (0.7363,0.9999) -- (0.7356,0.9999) -- (0.7349,0.9999) -- (0.7342,1.0000) -- (0.7335,1.0000) -- (0.7328,1.0000) -- (0.7321,1.0000) -- (0.7314,1.0000) -- (0.7307,1.0000) -- (0.7301,1.0000) -- (0.7294,1.0000) -- (0.7287,1.0000) -- (0.7280,1.0000) -- (0.7273,1.0000) -- cycle}
\newcommand{\figANiche}{(-0.7272,0.0000) -- (-0.7267,0.0000) -- (-0.7262,0.0000) -- (-0.7258,0.0000) -- (-0.7253,0.0000) -- (-0.7249,0.0000) -- (-0.7244,0.0000) -- (-0.7239,0.0000) -- (-0.7235,0.0000) -- (-0.7230,0.0000) -- (-0.7225,0.0000) -- (-0.7221,0.0000) -- (-0.7216,0.0000) -- (-0.7212,0.0000) -- (-0.7207,0.0000) -- (-0.7202,0.0000) -- (-0.7198,0.0001) -- (-0.7193,0.0001) -- (-0.7188,0.0001) -- (-0.7184,0.0001) -- (-0.7179,0.0001) -- (-0.7175,0.0001) -- (-0.7170,0.0001) -- (-0.7165,0.0001) -- (-0.7161,0.0001) -- (-0.7156,0.0001) -- (-0.7151,0.0001) -- (-0.7147,0.0002) -- (-0.7142,0.0002) -- (-0.7138,0.0002) -- (-0.7133,0.0002) -- (-0.7128,0.0002) -- (-0.7124,0.0002) -- (-0.7119,0.0002) -- (-0.7114,0.0002) -- (-0.7110,0.0003) -- (-0.7105,0.0003) -- (-0.7101,0.0003) -- (-0.7096,0.0003) -- (-0.7091,0.0003) -- (-0.7087,0.0003) -- (-0.7082,0.0004) -- (-0.7078,0.0004) -- (-0.7073,0.0004) -- (-0.7068,0.0004) -- (-0.7064,0.0004) -- (-0.7059,0.0005) -- (-0.7054,0.0005) -- (-0.7050,0.0005) -- (-0.7045,0.0005) -- (-0.7041,0.0005) -- (-0.7036,0.0006) -- (-0.7031,0.0006) -- (-0.7027,0.0006) -- (-0.7022,0.0006) -- (-0.7017,0.0006) -- (-0.7013,0.0007) -- (-0.7008,0.0007) -- (-0.7004,0.0007) -- (-0.6999,0.0007) -- (-0.6994,0.0008) -- (-0.6990,0.0008) -- (-0.6985,0.0008) -- (-0.6981,0.0008) -- (-0.6976,0.0009) -- (-0.6971,0.0009) -- (-0.6967,0.0009) -- (-0.6962,0.0010) -- (-0.6957,0.0010) -- (-0.6953,0.0010) -- (-0.6948,0.0010) -- (-0.6944,0.0011) -- (-0.6939,0.0011) -- (-0.6934,0.0011) -- (-0.6930,0.0012) -- (-0.6925,0.0012) -- (-0.6921,0.0012) -- (-0.6916,0.0013) -- (-0.6911,0.0013) -- (-0.6907,0.0013) -- (-0.6902,0.0014) -- (-0.6898,0.0014) -- (-0.6893,0.0014) -- (-0.6888,0.0015) -- (-0.6884,0.0015) -- (-0.6879,0.0015) -- (-0.6874,0.0016) -- (-0.6870,0.0016) -- (-0.6865,0.0017) -- (-0.6861,0.0017) -- (-0.6856,0.0017) -- (-0.6851,0.0018) -- (-0.6847,0.0018) -- (-0.6842,0.0018) -- (-0.6838,0.0019) -- (-0.6833,0.0019) -- (-0.6828,0.0020) -- (-0.6824,0.0020) -- (-0.6819,0.0021) -- (-0.6815,0.0021) -- (-0.6804,0.0022) -- (-0.6777,0.0025) -- (-0.6750,0.0027) -- (-0.6723,0.0030) -- (-0.6696,0.0033) -- (-0.6669,0.0036) -- (-0.6643,0.0040) -- (-0.6617,0.0043) -- (-0.6590,0.0047) -- (-0.6565,0.0051) -- (-0.6539,0.0054) -- (-0.6513,0.0058) -- (-0.6488,0.0062) -- (-0.6463,0.0067) -- (-0.6438,0.0071) -- (-0.6413,0.0075) -- (-0.6388,0.0080) -- (-0.6364,0.0084) -- (-0.6339,0.0089) -- (-0.6315,0.0094) -- (-0.6291,0.0099) -- (-0.6268,0.0104) -- (-0.6244,0.0109) -- (-0.6221,0.0114) -- (-0.6198,0.0120) -- (-0.6175,0.0125) -- (-0.6152,0.0131) -- (-0.6129,0.0136) -- (-0.6107,0.0142) -- (-0.6085,0.0148) -- (-0.6062,0.0154) -- (-0.6041,0.0160) -- (-0.6019,0.0166) -- (-0.5997,0.0172) -- (-0.5976,0.0178) -- (-0.5955,0.0184) -- (-0.5934,0.0191) -- (-0.5913,0.0197) -- (-0.5893,0.0204) -- (-0.5872,0.0210) -- (-0.5852,0.0217) -- (-0.5832,0.0224) -- (-0.5812,0.0230) -- (-0.5793,0.0237) -- (-0.5773,0.0244) -- (-0.5754,0.0251) -- (-0.5735,0.0258) -- (-0.5716,0.0265) -- (-0.5697,0.0272) -- (-0.5679,0.0279) -- (-0.5660,0.0287) -- (-0.5642,0.0294) -- (-0.5624,0.0301) -- (-0.5606,0.0308) -- (-0.5589,0.0316) -- (-0.5571,0.0323) -- (-0.5554,0.0331) -- (-0.5537,0.0338) -- (-0.5520,0.0346) -- (-0.5503,0.0353) -- (-0.5487,0.0361) -- (-0.5470,0.0369) -- (-0.5454,0.0376) -- (-0.5438,0.0384) -- (-0.5422,0.0392) -- (-0.5407,0.0399) -- (-0.5391,0.0407) -- (-0.5376,0.0415) -- (-0.5361,0.0423) -- (-0.5346,0.0430) -- (-0.5331,0.0438) -- (-0.5317,0.0446) -- (-0.5303,0.0454) -- (-0.5288,0.0462) -- (-0.5274,0.0469) -- (-0.5260,0.0477) -- (-0.5247,0.0485) -- (-0.5233,0.0493) -- (-0.5220,0.0501) -- (-0.5207,0.0509) -- (-0.5194,0.0517) -- (-0.5181,0.0524) -- (-0.5168,0.0532) -- (-0.5156,0.0540) -- (-0.5144,0.0548) -- (-0.5132,0.0556) -- (-0.5120,0.0563) -- (-0.5108,0.0571) -- (-0.5096,0.0579) -- (-0.5085,0.0587) -- (-0.5074,0.0594) -- (-0.5062,0.0602) -- (-0.5052,0.0610) -- (-0.5041,0.0618) -- (-0.5030,0.0625) -- (-0.5020,0.0633) -- (-0.5009,0.0640) -- (-0.4999,0.0648) -- (-0.4989,0.0655) -- (-0.4979,0.0663) -- (-0.4973,0.0668) -- (-0.4969,0.0671) -- (-0.4966,0.0674) -- (-0.4962,0.0676) -- (-0.4958,0.0679) -- (-0.4955,0.0682) -- (-0.4951,0.0685) -- (-0.4948,0.0688) -- (-0.4944,0.0691) -- (-0.4941,0.0693) -- (-0.4937,0.0696) -- (-0.4934,0.0699) -- (-0.4930,0.0702) -- (-0.4927,0.0704) -- (-0.4924,0.0707) -- (-0.4920,0.0710) -- (-0.4917,0.0713) -- (-0.4914,0.0716) -- (-0.4910,0.0718) -- (-0.4907,0.0721) -- (-0.4904,0.0724) -- (-0.4901,0.0726) -- (-0.4897,0.0729) -- (-0.4894,0.0732) -- (-0.4891,0.0735) -- (-0.4888,0.0737) -- (-0.4885,0.0740) -- (-0.4882,0.0743) -- (-0.4879,0.0745) -- (-0.4876,0.0748) -- (-0.4872,0.0751) -- (-0.4869,0.0754) -- (-0.4866,0.0756) -- (-0.4863,0.0759) -- (-0.4860,0.0761) -- (-0.4858,0.0764) -- (-0.4855,0.0767) -- (-0.4852,0.0769) -- (-0.4849,0.0772) -- (-0.4846,0.0775) -- (-0.4843,0.0777) -- (-0.4840,0.0780) -- (-0.4838,0.0782) -- (-0.4835,0.0785) -- (-0.4832,0.0788) -- (-0.4829,0.0790) -- (-0.4827,0.0793) -- (-0.4824,0.0795) -- (-0.4821,0.0798) -- (-0.4818,0.0800) -- (-0.4816,0.0803) -- (-0.4813,0.0806) -- (-0.4811,0.0808) -- (-0.4808,0.0811) -- (-0.4805,0.0813) -- (-0.4803,0.0816) -- (-0.4800,0.0818) -- (-0.4798,0.0821) -- (-0.4795,0.0823) -- (-0.4793,0.0826) -- (-0.4790,0.0828) -- (-0.4788,0.0831) -- (-0.4785,0.0833) -- (-0.4783,0.0835) -- (-0.4781,0.0838) -- (-0.4778,0.0840) -- (-0.4776,0.0843) -- (-0.4774,0.0845) -- (-0.4771,0.0848) -- (-0.4769,0.0850) -- (-0.4767,0.0852) -- (-0.4764,0.0855) -- (-0.4762,0.0857) -- (-0.4760,0.0859) -- (-0.4758,0.0862) -- (-0.4756,0.0864) -- (-0.4753,0.0866) -- (-0.4751,0.0869) -- (-0.4749,0.0871) -- (-0.4747,0.0873) -- (-0.4745,0.0876) -- (-0.4743,0.0878) -- (-0.4741,0.0880) -- (-0.4739,0.0883) -- (-0.4737,0.0885) -- (-0.4735,0.0887) -- (-0.4733,0.0889) -- (-0.4731,0.0892) -- (-0.4729,0.0894) -- (-0.4727,0.0896) -- (-0.4725,0.0898) -- (-0.4723,0.0900) -- (-0.4721,0.0903) -- (-0.4719,0.0905) -- (-0.4717,0.0907) -- (-0.4715,0.0909) -- (-0.4714,0.0911) -- (-0.4712,0.0913) -- (-0.4710,0.0916) -- (-0.4708,0.0918) -- (-0.4706,0.0920) -- (-0.4705,0.0922) -- (-0.4703,0.0924) -- (-0.4701,0.0926) -- (-0.4699,0.0928) -- (-0.4698,0.0930) -- (-0.4696,0.0932) -- (-0.4694,0.0934) -- (-0.4693,0.0936) -- (-0.4691,0.0938) -- (-0.4689,0.0940) -- (-0.4688,0.0942) -- (-0.4686,0.0944) -- (-0.4685,0.0946) -- (-0.4683,0.0948) -- (-0.4682,0.0950) -- (-0.4680,0.0952) -- (-0.4679,0.0954) -- (-0.4677,0.0956) -- (-0.4676,0.0958) -- (-0.4674,0.0960) -- (-0.4673,0.0962) -- (-0.4671,0.0964) -- (-0.4670,0.0966) -- (-0.4668,0.0968) -- (-0.4667,0.0969) -- (-0.4666,0.0971) -- (-0.4664,0.0973) -- (-0.4663,0.0975) -- (-0.4662,0.0977) -- (-0.4660,0.0979) -- (-0.4659,0.0980) -- (-0.4658,0.0982) -- (-0.4656,0.0984) -- (-0.4655,0.0986) -- (-0.4654,0.0988) -- (-0.4652,0.0989) -- (-0.4651,0.0991) -- (-0.4650,0.0993) -- (-0.4649,0.0994) -- (-0.4648,0.0996) -- (-0.4646,0.0998) -- (-0.4645,0.1000) -- (-0.4644,0.1001) -- (-0.4643,0.1003) -- (-0.4642,0.1005) -- (-0.4641,0.1006) -- (-0.4640,0.1008) -- (-0.4639,0.1009) -- (-0.4637,0.1011) -- (-0.4636,0.1013) -- (-0.4635,0.1014) -- (-0.4634,0.1016) -- (-0.4633,0.1017) -- (-0.4632,0.1019) -- (-0.4631,0.1020) -- (-0.4630,0.1022) -- (-0.4629,0.1023) -- (-0.4628,0.1025) -- (-0.4627,0.1026) -- (-0.4626,0.1028) -- (-0.4625,0.1029) -- (-0.4625,0.1031) -- (-0.4624,0.1032) -- (-0.4623,0.1034) -- (-0.4622,0.1035) -- (-0.4621,0.1037) -- (-0.4620,0.1038) -- (-0.4619,0.1039) -- (-0.4618,0.1041) -- (-0.4618,0.1042) -- (-0.4617,0.1043) -- (-0.4616,0.1045) -- (-0.4615,0.1046) -- (-0.4614,0.1047) -- (-0.4614,0.1049) -- (-0.4613,0.1050) -- (-0.4612,0.1051) -- (-0.4611,0.1053) -- (-0.4611,0.1054) -- (-0.4610,0.1055) -- (-0.4609,0.1056) -- (-0.4609,0.1058) -- (-0.4608,0.1059) -- (-0.4607,0.1060) -- (-0.4606,0.1061) -- (-0.4606,0.1062) -- (-0.4605,0.1063) -- (-0.4605,0.1065) -- (-0.4604,0.1066) -- (-0.4603,0.1067) -- (-0.4603,0.1068) -- (-0.4602,0.1069) -- (-0.4601,0.1070) -- (-0.4601,0.1071) -- (-0.4600,0.1072) -- (-0.4600,0.1073) -- (-0.4599,0.1074) -- (-0.4599,0.1075) -- (-0.4598,0.1077) -- (-0.4601,0.1126) -- (-0.4604,0.1191) -- (-0.4606,0.1256) -- (-0.4608,0.1322) -- (-0.4609,0.1387) -- (-0.4609,0.1451) -- (-0.4609,0.1516) -- (-0.4608,0.1581) -- (-0.4606,0.1645) -- (-0.4604,0.1710) -- (-0.4600,0.1774) -- (-0.4597,0.1837) -- (-0.4592,0.1901) -- (-0.4587,0.1965) -- (-0.4581,0.2028) -- (-0.4574,0.2091) -- (-0.4567,0.2154) -- (-0.4559,0.2217) -- (-0.4551,0.2279) -- (-0.4542,0.2341) -- (-0.4532,0.2403) -- (-0.4521,0.2465) -- (-0.4510,0.2527) -- (-0.4498,0.2588) -- (-0.4486,0.2649) -- (-0.4473,0.2709) -- (-0.4459,0.2770) -- (-0.4444,0.2830) -- (-0.4429,0.2890) -- (-0.4414,0.2949) -- (-0.4397,0.3009) -- (-0.4380,0.3068) -- (-0.4363,0.3126) -- (-0.4345,0.3184) -- (-0.4326,0.3242) -- (-0.4307,0.3300) -- (-0.4287,0.3357) -- (-0.4266,0.3414) -- (-0.4245,0.3471) -- (-0.4223,0.3527) -- (-0.4201,0.3583) -- (-0.4178,0.3638) -- (-0.4154,0.3693) -- (-0.4130,0.3748) -- (-0.4105,0.3803) -- (-0.4080,0.3856) -- (-0.4054,0.3910) -- (-0.4027,0.3963) -- (-0.4000,0.4016) -- (-0.3973,0.4068) -- (-0.3945,0.4120) -- (-0.3916,0.4172) -- (-0.3887,0.4223) -- (-0.3857,0.4273) -- (-0.3827,0.4323) -- (-0.3796,0.4373) -- (-0.3765,0.4422) -- (-0.3733,0.4471) -- (-0.3701,0.4520) -- (-0.3668,0.4568) -- (-0.3634,0.4615) -- (-0.3600,0.4662) -- (-0.3566,0.4708) -- (-0.3531,0.4754) -- (-0.3496,0.4800) -- (-0.3460,0.4845) -- (-0.3424,0.4889) -- (-0.3387,0.4933) -- (-0.3350,0.4977) -- (-0.3312,0.5019) -- (-0.3274,0.5062) -- (-0.3235,0.5104) -- (-0.3196,0.5145) -- (-0.3156,0.5186) -- (-0.3116,0.5226) -- (-0.3076,0.5266) -- (-0.3035,0.5305) -- (-0.2994,0.5344) -- (-0.2952,0.5382) -- (-0.2910,0.5419) -- (-0.2868,0.5456) -- (-0.2825,0.5493) -- (-0.2782,0.5528) -- (-0.2738,0.5564) -- (-0.2694,0.5598) -- (-0.2650,0.5632) -- (-0.2605,0.5666) -- (-0.2560,0.5699) -- (-0.2515,0.5731) -- (-0.2469,0.5762) -- (-0.2423,0.5794) -- (-0.2376,0.5824) -- (-0.2330,0.5854) -- (-0.2283,0.5883) -- (-0.2235,0.5912) -- (-0.2187,0.5940) -- (-0.2139,0.5967) -- (-0.2091,0.5994) -- (-0.2042,0.6020) -- (-0.1993,0.6045) -- (-0.1975,0.6055) -- (-0.1956,0.6064) -- (-0.1937,0.6073) -- (-0.1918,0.6083) -- (-0.1900,0.6092) -- (-0.1881,0.6101) -- (-0.1862,0.6110) -- (-0.1843,0.6119) -- (-0.1824,0.6128) -- (-0.1805,0.6136) -- (-0.1786,0.6145) -- (-0.1766,0.6153) -- (-0.1747,0.6162) -- (-0.1728,0.6170) -- (-0.1709,0.6178) -- (-0.1690,0.6187) -- (-0.1670,0.6195) -- (-0.1651,0.6203) -- (-0.1632,0.6210) -- (-0.1612,0.6218) -- (-0.1593,0.6226) -- (-0.1574,0.6233) -- (-0.1554,0.6241) -- (-0.1535,0.6248) -- (-0.1515,0.6256) -- (-0.1496,0.6263) -- (-0.1476,0.6270) -- (-0.1456,0.6277) -- (-0.1437,0.6284) -- (-0.1417,0.6291) -- (-0.1397,0.6297) -- (-0.1378,0.6304) -- (-0.1358,0.6311) -- (-0.1338,0.6317) -- (-0.1318,0.6323) -- (-0.1299,0.6330) -- (-0.1279,0.6336) -- (-0.1259,0.6342) -- (-0.1239,0.6348) -- (-0.1219,0.6354) -- (-0.1199,0.6360) -- (-0.1179,0.6365) -- (-0.1159,0.6371) -- (-0.1139,0.6376) -- (-0.1119,0.6382) -- (-0.1099,0.6387) -- (-0.1079,0.6392) -- (-0.1059,0.6397) -- (-0.1039,0.6402) -- (-0.1019,0.6407) -- (-0.0998,0.6412) -- (-0.0978,0.6417) -- (-0.0958,0.6421) -- (-0.0938,0.6426) -- (-0.0918,0.6430) -- (-0.0897,0.6435) -- (-0.0877,0.6439) -- (-0.0857,0.6443) -- (-0.0836,0.6447) -- (-0.0816,0.6451) -- (-0.0796,0.6455) -- (-0.0775,0.6459) -- (-0.0755,0.6462) -- (-0.0735,0.6466) -- (-0.0714,0.6469) -- (-0.0694,0.6473) -- (-0.0674,0.6476) -- (-0.0653,0.6479) -- (-0.0633,0.6482) -- (-0.0612,0.6485) -- (-0.0592,0.6488) -- (-0.0571,0.6491) -- (-0.0551,0.6493) -- (-0.0530,0.6496) -- (-0.0510,0.6499) -- (-0.0489,0.6501) -- (-0.0469,0.6503) -- (-0.0448,0.6505) -- (-0.0428,0.6507) -- (-0.0407,0.6509) -- (-0.0386,0.6511) -- (-0.0366,0.6513) -- (-0.0345,0.6515) -- (-0.0325,0.6516) -- (-0.0304,0.6518) -- (-0.0284,0.6519) -- (-0.0263,0.6521) -- (-0.0242,0.6522) -- (-0.0222,0.6523) -- (-0.0201,0.6524) -- (-0.0181,0.6525) -- (-0.0160,0.6526) -- (-0.0139,0.6526) -- (-0.0119,0.6527) -- (-0.0098,0.6528) -- (-0.0077,0.6528) -- (-0.0057,0.6528) -- (-0.0036,0.6528) -- (-0.0015,0.6529) -- (0.0005,0.6529) -- (0.0026,0.6529) -- (0.0046,0.6528) -- (0.0067,0.6528) -- (0.0088,0.6528) -- (0.0108,0.6527) -- (0.0129,0.6527) -- (0.0150,0.6526) -- (0.0170,0.6525) -- (0.0191,0.6524) -- (0.0211,0.6523) -- (0.0232,0.6522) -- (0.0253,0.6521) -- (0.0273,0.6520) -- (0.0294,0.6519) -- (0.0314,0.6517) -- (0.0335,0.6516) -- (0.0356,0.6514) -- (0.0376,0.6512) -- (0.0397,0.6510) -- (0.0417,0.6508) -- (0.0438,0.6506) -- (0.0458,0.6504) -- (0.0479,0.6502) -- (0.0499,0.6500) -- (0.0520,0.6497) -- (0.0540,0.6495) -- (0.0561,0.6492) -- (0.0581,0.6489) -- (0.0602,0.6487) -- (0.0622,0.6484) -- (0.0643,0.6481) -- (0.0663,0.6478) -- (0.0684,0.6474) -- (0.0704,0.6471) -- (0.0725,0.6468) -- (0.0745,0.6464) -- (0.0765,0.6460) -- (0.0786,0.6457) -- (0.0806,0.6453) -- (0.0826,0.6449) -- (0.0847,0.6445) -- (0.0867,0.6441) -- (0.0887,0.6437) -- (0.0907,0.6433) -- (0.0928,0.6428) -- (0.0948,0.6424) -- (0.0968,0.6419) -- (0.0988,0.6414) -- (0.1008,0.6410) -- (0.1029,0.6405) -- (0.1049,0.6400) -- (0.1069,0.6395) -- (0.1089,0.6390) -- (0.1109,0.6384) -- (0.1129,0.6379) -- (0.1149,0.6374) -- (0.1169,0.6368) -- (0.1189,0.6362) -- (0.1209,0.6357) -- (0.1229,0.6351) -- (0.1249,0.6345) -- (0.1269,0.6339) -- (0.1289,0.6333) -- (0.1308,0.6327) -- (0.1328,0.6320) -- (0.1348,0.6314) -- (0.1368,0.6307) -- (0.1388,0.6301) -- (0.1407,0.6294) -- (0.1427,0.6287) -- (0.1447,0.6280) -- (0.1466,0.6274) -- (0.1486,0.6266) -- (0.1505,0.6259) -- (0.1525,0.6252) -- (0.1544,0.6245) -- (0.1564,0.6237) -- (0.1583,0.6230) -- (0.1603,0.6222) -- (0.1622,0.6214) -- (0.1641,0.6207) -- (0.1661,0.6199) -- (0.1680,0.6191) -- (0.1699,0.6183) -- (0.1719,0.6174) -- (0.1738,0.6166) -- (0.1757,0.6158) -- (0.1776,0.6149) -- (0.1795,0.6141) -- (0.1814,0.6132) -- (0.1833,0.6123) -- (0.1852,0.6114) -- (0.1871,0.6105) -- (0.1890,0.6096) -- (0.1909,0.6087) -- (0.1928,0.6078) -- (0.1947,0.6069) -- (0.1965,0.6059) -- (0.1984,0.6050) -- (0.2018,0.6033) -- (0.2067,0.6007) -- (0.2115,0.5980) -- (0.2163,0.5953) -- (0.2211,0.5926) -- (0.2259,0.5897) -- (0.2306,0.5868) -- (0.2353,0.5839) -- (0.2400,0.5809) -- (0.2446,0.5778) -- (0.2492,0.5747) -- (0.2538,0.5715) -- (0.2583,0.5682) -- (0.2628,0.5649) -- (0.2672,0.5615) -- (0.2716,0.5581) -- (0.2760,0.5546) -- (0.2804,0.5511) -- (0.2847,0.5474) -- (0.2889,0.5438) -- (0.2931,0.5401) -- (0.2973,0.5363) -- (0.3015,0.5324) -- (0.3056,0.5286) -- (0.3096,0.5246) -- (0.3136,0.5206) -- (0.3176,0.5166) -- (0.3216,0.5124) -- (0.3254,0.5083) -- (0.3293,0.5041) -- (0.3331,0.4998) -- (0.3368,0.4955) -- (0.3405,0.4911) -- (0.3442,0.4867) -- (0.3478,0.4822) -- (0.3513,0.4777) -- (0.3549,0.4731) -- (0.3583,0.4685) -- (0.3617,0.4638) -- (0.3651,0.4591) -- (0.3684,0.4544) -- (0.3717,0.4496) -- (0.3749,0.4447) -- (0.3780,0.4398) -- (0.3812,0.4348) -- (0.3842,0.4298) -- (0.3872,0.4248) -- (0.3902,0.4197) -- (0.3931,0.4146) -- (0.3959,0.4094) -- (0.3987,0.4042) -- (0.4014,0.3990) -- (0.4041,0.3937) -- (0.4067,0.3883) -- (0.4092,0.3830) -- (0.4118,0.3775) -- (0.4142,0.3721) -- (0.4166,0.3666) -- (0.4189,0.3611) -- (0.4212,0.3555) -- (0.4234,0.3499) -- (0.4255,0.3443) -- (0.4276,0.3386) -- (0.4297,0.3329) -- (0.4316,0.3271) -- (0.4335,0.3213) -- (0.4354,0.3155) -- (0.4372,0.3097) -- (0.4389,0.3038) -- (0.4406,0.2979) -- (0.4422,0.2920) -- (0.4437,0.2860) -- (0.4452,0.2800) -- (0.4466,0.2740) -- (0.4479,0.2679) -- (0.4492,0.2618) -- (0.4504,0.2557) -- (0.4516,0.2496) -- (0.4527,0.2434) -- (0.4537,0.2372) -- (0.4546,0.2310) -- (0.4555,0.2248) -- (0.4563,0.2185) -- (0.4571,0.2123) -- (0.4578,0.2060) -- (0.4584,0.1996) -- (0.4590,0.1933) -- (0.4594,0.1869) -- (0.4599,0.1806) -- (0.4602,0.1742) -- (0.4605,0.1677) -- (0.4607,0.1613) -- (0.4608,0.1549) -- (0.4609,0.1484) -- (0.4609,0.1419) -- (0.4609,0.1354) -- (0.4607,0.1289) -- (0.4605,0.1224) -- (0.4602,0.1158) -- (0.4599,0.1093) -- (0.4598,0.1076) -- (0.4599,0.1075) -- (0.4599,0.1074) -- (0.4600,0.1073) -- (0.4601,0.1072) -- (0.4601,0.1071) -- (0.4602,0.1070) -- (0.4602,0.1069) -- (0.4603,0.1067) -- (0.4604,0.1066) -- (0.4604,0.1065) -- (0.4605,0.1064) -- (0.4605,0.1063) -- (0.4606,0.1062) -- (0.4607,0.1061) -- (0.4607,0.1059) -- (0.4608,0.1058) -- (0.4609,0.1057) -- (0.4610,0.1056) -- (0.4610,0.1054) -- (0.4611,0.1053) -- (0.4612,0.1052) -- (0.4612,0.1051) -- (0.4613,0.1049) -- (0.4614,0.1048) -- (0.4615,0.1047) -- (0.4616,0.1045) -- (0.4616,0.1044) -- (0.4617,0.1043) -- (0.4618,0.1041) -- (0.4619,0.1040) -- (0.4620,0.1039) -- (0.4621,0.1037) -- (0.4621,0.1036) -- (0.4622,0.1034) -- (0.4623,0.1033) -- (0.4624,0.1032) -- (0.4625,0.1030) -- (0.4626,0.1029) -- (0.4627,0.1027) -- (0.4628,0.1026) -- (0.4629,0.1024) -- (0.4630,0.1023) -- (0.4631,0.1021) -- (0.4632,0.1020) -- (0.4633,0.1018) -- (0.4634,0.1017) -- (0.4635,0.1015) -- (0.4636,0.1013) -- (0.4637,0.1012) -- (0.4638,0.1010) -- (0.4639,0.1009) -- (0.4640,0.1007) -- (0.4641,0.1005) -- (0.4642,0.1004) -- (0.4644,0.1002) -- (0.4645,0.1000) -- (0.4646,0.0999) -- (0.4647,0.0997) -- (0.4648,0.0995) -- (0.4649,0.0994) -- (0.4651,0.0992) -- (0.4652,0.0990) -- (0.4653,0.0988) -- (0.4654,0.0987) -- (0.4656,0.0985) -- (0.4657,0.0983) -- (0.4658,0.0981) -- (0.4660,0.0980) -- (0.4661,0.0978) -- (0.4662,0.0976) -- (0.4664,0.0974) -- (0.4665,0.0972) -- (0.4666,0.0970) -- (0.4668,0.0969) -- (0.4669,0.0967) -- (0.4670,0.0965) -- (0.4672,0.0963) -- (0.4673,0.0961) -- (0.4675,0.0959) -- (0.4676,0.0957) -- (0.4678,0.0955) -- (0.4679,0.0953) -- (0.4681,0.0951) -- (0.4682,0.0949) -- (0.4684,0.0947) -- (0.4685,0.0945) -- (0.4687,0.0943) -- (0.4689,0.0941) -- (0.4690,0.0939) -- (0.4692,0.0937) -- (0.4694,0.0935) -- (0.4695,0.0933) -- (0.4697,0.0931) -- (0.4699,0.0929) -- (0.4700,0.0927) -- (0.4702,0.0925) -- (0.4704,0.0923) -- (0.4705,0.0921) -- (0.4707,0.0919) -- (0.4709,0.0917) -- (0.4711,0.0914) -- (0.4713,0.0912) -- (0.4714,0.0910) -- (0.4716,0.0908) -- (0.4718,0.0906) -- (0.4720,0.0904) -- (0.4722,0.0902) -- (0.4724,0.0899) -- (0.4726,0.0897) -- (0.4728,0.0895) -- (0.4730,0.0893) -- (0.4732,0.0890) -- (0.4734,0.0888) -- (0.4736,0.0886) -- (0.4738,0.0884) -- (0.4740,0.0881) -- (0.4742,0.0879) -- (0.4744,0.0877) -- (0.4746,0.0875) -- (0.4748,0.0872) -- (0.4750,0.0870) -- (0.4752,0.0868) -- (0.4755,0.0865) -- (0.4757,0.0863) -- (0.4759,0.0861) -- (0.4761,0.0858) -- (0.4763,0.0856) -- (0.4766,0.0853) -- (0.4768,0.0851) -- (0.4770,0.0849) -- (0.4772,0.0846) -- (0.4775,0.0844) -- (0.4777,0.0841) -- (0.4780,0.0839) -- (0.4782,0.0837) -- (0.4784,0.0834) -- (0.4787,0.0832) -- (0.4789,0.0829) -- (0.4792,0.0827) -- (0.4794,0.0824) -- (0.4797,0.0822) -- (0.4799,0.0819) -- (0.4802,0.0817) -- (0.4804,0.0814) -- (0.4807,0.0812) -- (0.4809,0.0809) -- (0.4812,0.0807) -- (0.4814,0.0804) -- (0.4817,0.0802) -- (0.4820,0.0799) -- (0.4822,0.0797) -- (0.4825,0.0794) -- (0.4828,0.0792) -- (0.4831,0.0789) -- (0.4833,0.0786) -- (0.4836,0.0784) -- (0.4839,0.0781) -- (0.4842,0.0779) -- (0.4845,0.0776) -- (0.4847,0.0773) -- (0.4850,0.0771) -- (0.4853,0.0768) -- (0.4856,0.0765) -- (0.4859,0.0763) -- (0.4862,0.0760) -- (0.4865,0.0757) -- (0.4868,0.0755) -- (0.4871,0.0752) -- (0.4874,0.0749) -- (0.4877,0.0747) -- (0.4880,0.0744) -- (0.4883,0.0741) -- (0.4886,0.0739) -- (0.4889,0.0736) -- (0.4893,0.0733) -- (0.4896,0.0731) -- (0.4899,0.0728) -- (0.4902,0.0725) -- (0.4905,0.0722) -- (0.4909,0.0720) -- (0.4912,0.0717) -- (0.4915,0.0714) -- (0.4919,0.0711) -- (0.4922,0.0709) -- (0.4925,0.0706) -- (0.4929,0.0703) -- (0.4932,0.0700) -- (0.4936,0.0698) -- (0.4939,0.0695) -- (0.4942,0.0692) -- (0.4946,0.0689) -- (0.4949,0.0686) -- (0.4953,0.0684) -- (0.4957,0.0681) -- (0.4960,0.0678) -- (0.4964,0.0675) -- (0.4967,0.0672) -- (0.4971,0.0669) -- (0.4975,0.0667) -- (0.4984,0.0659) -- (0.4994,0.0652) -- (0.5004,0.0644) -- (0.5015,0.0637) -- (0.5025,0.0629) -- (0.5035,0.0621) -- (0.5046,0.0614) -- (0.5057,0.0606) -- (0.5068,0.0598) -- (0.5079,0.0591) -- (0.5091,0.0583) -- (0.5102,0.0575) -- (0.5114,0.0567) -- (0.5126,0.0560) -- (0.5138,0.0552) -- (0.5150,0.0544) -- (0.5162,0.0536) -- (0.5175,0.0528) -- (0.5187,0.0520) -- (0.5200,0.0513) -- (0.5213,0.0505) -- (0.5227,0.0497) -- (0.5240,0.0489) -- (0.5254,0.0481) -- (0.5267,0.0473) -- (0.5281,0.0466) -- (0.5295,0.0458) -- (0.5310,0.0450) -- (0.5324,0.0442) -- (0.5339,0.0434) -- (0.5354,0.0426) -- (0.5369,0.0419) -- (0.5384,0.0411) -- (0.5399,0.0403) -- (0.5415,0.0395) -- (0.5430,0.0388) -- (0.5446,0.0380) -- (0.5462,0.0372) -- (0.5479,0.0365) -- (0.5495,0.0357) -- (0.5512,0.0350) -- (0.5528,0.0342) -- (0.5545,0.0334) -- (0.5562,0.0327) -- (0.5580,0.0320) -- (0.5597,0.0312) -- (0.5615,0.0305) -- (0.5633,0.0297) -- (0.5651,0.0290) -- (0.5669,0.0283) -- (0.5688,0.0276) -- (0.5706,0.0269) -- (0.5725,0.0262) -- (0.5744,0.0255) -- (0.5763,0.0248) -- (0.5783,0.0241) -- (0.5802,0.0234) -- (0.5822,0.0227) -- (0.5842,0.0220) -- (0.5862,0.0214) -- (0.5882,0.0207) -- (0.5903,0.0200) -- (0.5924,0.0194) -- (0.5944,0.0188) -- (0.5965,0.0181) -- (0.5987,0.0175) -- (0.6008,0.0169) -- (0.6030,0.0163) -- (0.6052,0.0157) -- (0.6073,0.0151) -- (0.6096,0.0145) -- (0.6118,0.0139) -- (0.6141,0.0134) -- (0.6163,0.0128) -- (0.6186,0.0122) -- (0.6209,0.0117) -- (0.6232,0.0112) -- (0.6256,0.0107) -- (0.6280,0.0101) -- (0.6303,0.0096) -- (0.6327,0.0092) -- (0.6352,0.0087) -- (0.6376,0.0082) -- (0.6401,0.0077) -- (0.6425,0.0073) -- (0.6450,0.0069) -- (0.6475,0.0064) -- (0.6501,0.0060) -- (0.6526,0.0056) -- (0.6552,0.0052) -- (0.6578,0.0049) -- (0.6604,0.0045) -- (0.6630,0.0042) -- (0.6656,0.0038) -- (0.6683,0.0035) -- (0.6709,0.0032) -- (0.6736,0.0029) -- (0.6763,0.0026) -- (0.6791,0.0023) -- (0.6812,0.0021) -- (0.6817,0.0021) -- (0.6821,0.0020) -- (0.6826,0.0020) -- (0.6831,0.0019) -- (0.6835,0.0019) -- (0.6840,0.0019) -- (0.6845,0.0018) -- (0.6849,0.0018) -- (0.6854,0.0017) -- (0.6858,0.0017) -- (0.6863,0.0017) -- (0.6868,0.0016) -- (0.6872,0.0016) -- (0.6877,0.0016) -- (0.6881,0.0015) -- (0.6886,0.0015) -- (0.6891,0.0015) -- (0.6895,0.0014) -- (0.6900,0.0014) -- (0.6904,0.0014) -- (0.6909,0.0013) -- (0.6914,0.0013) -- (0.6918,0.0013) -- (0.6923,0.0012) -- (0.6927,0.0012) -- (0.6932,0.0012) -- (0.6937,0.0011) -- (0.6941,0.0011) -- (0.6946,0.0011) -- (0.6951,0.0010) -- (0.6955,0.0010) -- (0.6960,0.0010) -- (0.6964,0.0009) -- (0.6969,0.0009) -- (0.6974,0.0009) -- (0.6978,0.0009) -- (0.6983,0.0008) -- (0.6987,0.0008) -- (0.6992,0.0008) -- (0.6997,0.0008) -- (0.7001,0.0007) -- (0.7006,0.0007) -- (0.7011,0.0007) -- (0.7015,0.0007) -- (0.7020,0.0006) -- (0.7024,0.0006) -- (0.7029,0.0006) -- (0.7034,0.0006) -- (0.7038,0.0005) -- (0.7043,0.0005) -- (0.7047,0.0005) -- (0.7052,0.0005) -- (0.7057,0.0005) -- (0.7061,0.0004) -- (0.7066,0.0004) -- (0.7071,0.0004) -- (0.7075,0.0004) -- (0.7080,0.0004) -- (0.7084,0.0004) -- (0.7089,0.0003) -- (0.7094,0.0003) -- (0.7098,0.0003) -- (0.7103,0.0003) -- (0.7108,0.0003) -- (0.7112,0.0003) -- (0.7117,0.0002) -- (0.7121,0.0002) -- (0.7126,0.0002) -- (0.7131,0.0002) -- (0.7135,0.0002) -- (0.7140,0.0002) -- (0.7145,0.0002) -- (0.7149,0.0002) -- (0.7154,0.0001) -- (0.7158,0.0001) -- (0.7163,0.0001) -- (0.7168,0.0001) -- (0.7172,0.0001) -- (0.7177,0.0001) -- (0.7181,0.0001) -- (0.7186,0.0001) -- (0.7191,0.0001) -- (0.7195,0.0001) -- (0.7200,0.0001) -- (0.7205,0.0000) -- (0.7209,0.0000) -- (0.7214,0.0000) -- (0.7218,0.0000) -- (0.7223,0.0000) -- (0.7228,0.0000) -- (0.7232,0.0000) -- (0.7237,0.0000) -- (0.7242,0.0000) -- (0.7246,0.0000) -- (0.7251,0.0000) -- (0.7255,0.0000) -- (0.7260,0.0000) -- (0.7265,0.0000) -- (0.7269,0.0000)}
\newcommand{\figADtail}{(-0.7272,0.0000) -- (-0.7267,0.0000) -- (-0.7262,0.0000) -- (-0.7258,0.0000) -- (-0.7253,0.0000) -- (-0.7249,0.0000) -- (-0.7244,0.0000) -- (-0.7239,0.0000) -- (-0.7235,0.0000) -- (-0.7230,0.0000) -- (-0.7225,0.0000) -- (-0.7221,0.0000) -- (-0.7216,0.0000) -- (-0.7212,0.0000) -- (-0.7207,0.0000) -- (-0.7202,0.0000) -- (-0.7198,0.0001) -- (-0.7193,0.0001) -- (-0.7188,0.0001) -- (-0.7184,0.0001) -- (-0.7179,0.0001) -- (-0.7175,0.0001) -- (-0.7170,0.0001) -- (-0.7165,0.0001) -- (-0.7161,0.0001) -- (-0.7156,0.0001) -- (-0.7151,0.0001) -- (-0.7147,0.0002) -- (-0.7142,0.0002) -- (-0.7138,0.0002) -- (-0.7133,0.0002) -- (-0.7128,0.0002) -- (-0.7124,0.0002) -- (-0.7119,0.0002) -- (-0.7114,0.0002) -- (-0.7110,0.0003) -- (-0.7105,0.0003) -- (-0.7101,0.0003) -- (-0.7096,0.0003) -- (-0.7091,0.0003) -- (-0.7087,0.0003) -- (-0.7082,0.0004) -- (-0.7078,0.0004) -- (-0.7073,0.0004) -- (-0.7068,0.0004) -- (-0.7064,0.0004) -- (-0.7059,0.0005) -- (-0.7054,0.0005) -- (-0.7050,0.0005) -- (-0.7045,0.0005) -- (-0.7041,0.0005) -- (-0.7036,0.0006) -- (-0.7031,0.0006) -- (-0.7027,0.0006) -- (-0.7022,0.0006) -- (-0.7017,0.0006) -- (-0.7013,0.0007) -- (-0.7008,0.0007) -- (-0.7004,0.0007) -- (-0.6999,0.0007) -- (-0.6994,0.0008) -- (-0.6990,0.0008) -- (-0.6985,0.0008) -- (-0.6981,0.0008) -- (-0.6976,0.0009) -- (-0.6971,0.0009) -- (-0.6967,0.0009) -- (-0.6962,0.0010) -- (-0.6957,0.0010) -- (-0.6953,0.0010) -- (-0.6948,0.0010) -- (-0.6944,0.0011) -- (-0.6939,0.0011) -- (-0.6934,0.0011) -- (-0.6930,0.0012) -- (-0.6925,0.0012) -- (-0.6921,0.0012) -- (-0.6916,0.0013) -- (-0.6911,0.0013) -- (-0.6907,0.0013) -- (-0.6902,0.0014) -- (-0.6898,0.0014) -- (-0.6893,0.0014) -- (-0.6888,0.0015) -- (-0.6884,0.0015) -- (-0.6879,0.0015) -- (-0.6874,0.0016) -- (-0.6870,0.0016) -- (-0.6865,0.0017) -- (-0.6861,0.0017) -- (-0.6856,0.0017) -- (-0.6851,0.0018) -- (-0.6847,0.0018) -- (-0.6842,0.0018) -- (-0.6838,0.0019) -- (-0.6833,0.0019) -- (-0.6828,0.0020) -- (-0.6824,0.0020) -- (-0.6819,0.0021) -- (-0.6815,0.0021) -- (-0.6804,0.0022) -- (-0.6777,0.0025) -- (-0.6750,0.0027) -- (-0.6723,0.0030) -- (-0.6696,0.0033) -- (-0.6669,0.0036) -- (-0.6643,0.0040) -- (-0.6617,0.0043) -- (-0.6590,0.0047) -- (-0.6565,0.0051) -- (-0.6539,0.0054) -- (-0.6513,0.0058) -- (-0.6488,0.0062) -- (-0.6463,0.0067) -- (-0.6438,0.0071) -- (-0.6413,0.0075) -- (-0.6388,0.0080) -- (-0.6364,0.0084) -- (-0.6339,0.0089) -- (-0.6315,0.0094) -- (-0.6291,0.0099) -- (-0.6268,0.0104) -- (-0.6244,0.0109) -- (-0.6221,0.0114) -- (-0.6198,0.0120) -- (-0.6175,0.0125) -- (-0.6152,0.0131) -- (-0.6129,0.0136) -- (-0.6107,0.0142) -- (-0.6085,0.0148) -- (-0.6062,0.0154) -- (-0.6041,0.0160) -- (-0.6019,0.0166) -- (-0.5997,0.0172) -- (-0.5976,0.0178) -- (-0.5955,0.0184) -- (-0.5934,0.0191) -- (-0.5913,0.0197) -- (-0.5893,0.0204) -- (-0.5872,0.0210) -- (-0.5852,0.0217) -- (-0.5832,0.0224) -- (-0.5812,0.0230) -- (-0.5793,0.0237) -- (-0.5773,0.0244) -- (-0.5754,0.0251) -- (-0.5735,0.0258) -- (-0.5716,0.0265) -- (-0.5697,0.0272) -- (-0.5679,0.0279) -- (-0.5660,0.0287) -- (-0.5642,0.0294) -- (-0.5624,0.0301) -- (-0.5606,0.0308) -- (-0.5589,0.0316) -- (-0.5571,0.0323) -- (-0.5554,0.0331) -- (-0.5537,0.0338) -- (-0.5520,0.0346) -- (-0.5503,0.0353) -- (-0.5487,0.0361) -- (-0.5470,0.0369) -- (-0.5454,0.0376) -- (-0.5438,0.0384) -- (-0.5422,0.0392) -- (-0.5407,0.0399) -- (-0.5391,0.0407) -- (-0.5376,0.0415) -- (-0.5361,0.0423) -- (-0.5346,0.0430) -- (-0.5331,0.0438) -- (-0.5317,0.0446) -- (-0.5303,0.0454) -- (-0.5288,0.0462) -- (-0.5274,0.0469) -- (-0.5260,0.0477) -- (-0.5247,0.0485) -- (-0.5233,0.0493) -- (-0.5220,0.0501) -- (-0.5207,0.0509) -- (-0.5194,0.0517) -- (-0.5181,0.0524) -- (-0.5168,0.0532) -- (-0.5156,0.0540) -- (-0.5144,0.0548) -- (-0.5132,0.0556) -- (-0.5120,0.0563) -- (-0.5108,0.0571) -- (-0.5096,0.0579) -- (-0.5085,0.0587) -- (-0.5074,0.0594) -- (-0.5062,0.0602) -- (-0.5052,0.0610) -- (-0.5041,0.0618) -- (-0.5030,0.0625) -- (-0.5020,0.0633) -- (-0.5009,0.0640) -- (-0.4999,0.0648) -- (-0.4989,0.0655) -- (-0.4979,0.0663) -- (-0.4973,0.0668) -- (-0.4969,0.0671) -- (-0.4966,0.0674) -- (-0.4962,0.0676) -- (-0.4958,0.0679) -- (-0.4955,0.0682) -- (-0.4951,0.0685) -- (-0.4948,0.0688) -- (-0.4944,0.0691) -- (-0.4941,0.0693) -- (-0.4937,0.0696) -- (-0.4934,0.0699) -- (-0.4930,0.0702) -- (-0.4927,0.0704) -- (-0.4924,0.0707) -- (-0.4920,0.0710) -- (-0.4917,0.0713) -- (-0.4914,0.0716) -- (-0.4910,0.0718) -- (-0.4907,0.0721) -- (-0.4904,0.0724) -- (-0.4901,0.0726) -- (-0.4897,0.0729) -- (-0.4894,0.0732) -- (-0.4891,0.0735) -- (-0.4888,0.0737) -- (-0.4885,0.0740) -- (-0.4882,0.0743) -- (-0.4879,0.0745) -- (-0.4876,0.0748) -- (-0.4872,0.0751) -- (-0.4869,0.0754) -- (-0.4866,0.0756) -- (-0.4863,0.0759) -- (-0.4860,0.0761) -- (-0.4858,0.0764) -- (-0.4855,0.0767) -- (-0.4852,0.0769) -- (-0.4849,0.0772) -- (-0.4846,0.0775) -- (-0.4843,0.0777) -- (-0.4840,0.0780) -- (-0.4838,0.0782) -- (-0.4835,0.0785) -- (-0.4832,0.0788) -- (-0.4829,0.0790) -- (-0.4827,0.0793) -- (-0.4824,0.0795) -- (-0.4821,0.0798) -- (-0.4818,0.0800) -- (-0.4816,0.0803) -- (-0.4813,0.0806) -- (-0.4811,0.0808) -- (-0.4808,0.0811) -- (-0.4805,0.0813) -- (-0.4803,0.0816) -- (-0.4800,0.0818) -- (-0.4798,0.0821) -- (-0.4795,0.0823) -- (-0.4793,0.0826) -- (-0.4790,0.0828) -- (-0.4788,0.0831) -- (-0.4785,0.0833) -- (-0.4783,0.0835) -- (-0.4781,0.0838) -- (-0.4778,0.0840) -- (-0.4776,0.0843) -- (-0.4774,0.0845) -- (-0.4771,0.0848) -- (-0.4769,0.0850) -- (-0.4767,0.0852) -- (-0.4764,0.0855) -- (-0.4762,0.0857) -- (-0.4760,0.0859) -- (-0.4758,0.0862) -- (-0.4756,0.0864) -- (-0.4753,0.0866) -- (-0.4751,0.0869) -- (-0.4749,0.0871) -- (-0.4747,0.0873) -- (-0.4745,0.0876) -- (-0.4743,0.0878) -- (-0.4741,0.0880) -- (-0.4739,0.0883) -- (-0.4737,0.0885) -- (-0.4735,0.0887) -- (-0.4733,0.0889) -- (-0.4731,0.0892) -- (-0.4729,0.0894) -- (-0.4727,0.0896) -- (-0.4725,0.0898) -- (-0.4723,0.0900) -- (-0.4721,0.0903) -- (-0.4719,0.0905) -- (-0.4717,0.0907) -- (-0.4715,0.0909) -- (-0.4714,0.0911) -- (-0.4712,0.0913) -- (-0.4710,0.0916) -- (-0.4708,0.0918) -- (-0.4706,0.0920) -- (-0.4705,0.0922) -- (-0.4703,0.0924) -- (-0.4701,0.0926) -- (-0.4699,0.0928) -- (-0.4698,0.0930) -- (-0.4696,0.0932) -- (-0.4694,0.0934) -- (-0.4693,0.0936) -- (-0.4691,0.0938) -- (-0.4689,0.0940) -- (-0.4688,0.0942) -- (-0.4686,0.0944) -- (-0.4685,0.0946) -- (-0.4683,0.0948) -- (-0.4682,0.0950) -- (-0.4680,0.0952) -- (-0.4679,0.0954) -- (-0.4677,0.0956) -- (-0.4676,0.0958) -- (-0.4674,0.0960) -- (-0.4673,0.0962) -- (-0.4671,0.0964) -- (-0.4670,0.0966) -- (-0.4668,0.0968) -- (-0.4667,0.0969) -- (-0.4666,0.0971) -- (-0.4664,0.0973) -- (-0.4663,0.0975) -- (-0.4662,0.0977) -- (-0.4660,0.0979) -- (-0.4659,0.0980) -- (-0.4658,0.0982) -- (-0.4656,0.0984) -- (-0.4655,0.0986) -- (-0.4654,0.0988) -- (-0.4652,0.0989) -- (-0.4651,0.0991) -- (-0.4650,0.0993) -- (-0.4649,0.0994) -- (-0.4648,0.0996) -- (-0.4646,0.0998) -- (-0.4645,0.1000) -- (-0.4644,0.1001) -- (-0.4643,0.1003) -- (-0.4642,0.1005) -- (-0.4641,0.1006) -- (-0.4640,0.1008) -- (-0.4639,0.1009) -- (-0.4637,0.1011) -- (-0.4636,0.1013) -- (-0.4635,0.1014) -- (-0.4634,0.1016) -- (-0.4633,0.1017) -- (-0.4632,0.1019) -- (-0.4631,0.1020) -- (-0.4630,0.1022) -- (-0.4629,0.1023) -- (-0.4628,0.1025) -- (-0.4627,0.1026) -- (-0.4626,0.1028) -- (-0.4625,0.1029) -- (-0.4625,0.1031) -- (-0.4624,0.1032) -- (-0.4623,0.1034) -- (-0.4622,0.1035) -- (-0.4621,0.1037) -- (-0.4620,0.1038) -- (-0.4619,0.1039) -- (-0.4618,0.1041) -- (-0.4618,0.1042) -- (-0.4617,0.1043) -- (-0.4616,0.1045) -- (-0.4615,0.1046) -- (-0.4614,0.1047) -- (-0.4614,0.1049) -- (-0.4613,0.1050) -- (-0.4612,0.1051) -- (-0.4611,0.1053) -- (-0.4611,0.1054) -- (-0.4610,0.1055) -- (-0.4609,0.1056) -- (-0.4609,0.1058) -- (-0.4608,0.1059) -- (-0.4607,0.1060) -- (-0.4606,0.1061) -- (-0.4606,0.1062) -- (-0.4605,0.1063) -- (-0.4605,0.1065) -- (-0.4604,0.1066) -- (-0.4603,0.1067) -- (-0.4603,0.1068) -- (-0.4602,0.1069) -- (-0.4601,0.1070) -- (-0.4601,0.1071) -- (-0.4600,0.1072) -- (-0.4600,0.1073) -- (-0.4599,0.1074) -- (-0.4599,0.1075) -- (-0.4598,0.1077)}
\newcommand{\figABtail}{(0.4598,0.1077) -- (0.4599,0.1075) -- (0.4599,0.1074) -- (0.4600,0.1073) -- (0.4600,0.1072) -- (0.4601,0.1071) -- (0.4601,0.1070) -- (0.4602,0.1069) -- (0.4603,0.1068) -- (0.4603,0.1067) -- (0.4604,0.1066) -- (0.4605,0.1065) -- (0.4605,0.1063) -- (0.4606,0.1062) -- (0.4606,0.1061) -- (0.4607,0.1060) -- (0.4608,0.1059) -- (0.4609,0.1058) -- (0.4609,0.1056) -- (0.4610,0.1055) -- (0.4611,0.1054) -- (0.4611,0.1053) -- (0.4612,0.1051) -- (0.4613,0.1050) -- (0.4614,0.1049) -- (0.4614,0.1047) -- (0.4615,0.1046) -- (0.4616,0.1045) -- (0.4617,0.1043) -- (0.4618,0.1042) -- (0.4618,0.1041) -- (0.4619,0.1039) -- (0.4620,0.1038) -- (0.4621,0.1037) -- (0.4622,0.1035) -- (0.4623,0.1034) -- (0.4624,0.1032) -- (0.4625,0.1031) -- (0.4625,0.1029) -- (0.4626,0.1028) -- (0.4627,0.1026) -- (0.4628,0.1025) -- (0.4629,0.1023) -- (0.4630,0.1022) -- (0.4631,0.1020) -- (0.4632,0.1019) -- (0.4633,0.1017) -- (0.4634,0.1016) -- (0.4635,0.1014) -- (0.4636,0.1013) -- (0.4637,0.1011) -- (0.4639,0.1009) -- (0.4640,0.1008) -- (0.4641,0.1006) -- (0.4642,0.1005) -- (0.4643,0.1003) -- (0.4644,0.1001) -- (0.4645,0.1000) -- (0.4646,0.0998) -- (0.4648,0.0996) -- (0.4649,0.0994) -- (0.4650,0.0993) -- (0.4651,0.0991) -- (0.4652,0.0989) -- (0.4654,0.0988) -- (0.4655,0.0986) -- (0.4656,0.0984) -- (0.4658,0.0982) -- (0.4659,0.0980) -- (0.4660,0.0979) -- (0.4662,0.0977) -- (0.4663,0.0975) -- (0.4664,0.0973) -- (0.4666,0.0971) -- (0.4667,0.0969) -- (0.4668,0.0968) -- (0.4670,0.0966) -- (0.4671,0.0964) -- (0.4673,0.0962) -- (0.4674,0.0960) -- (0.4676,0.0958) -- (0.4677,0.0956) -- (0.4679,0.0954) -- (0.4680,0.0952) -- (0.4682,0.0950) -- (0.4683,0.0948) -- (0.4685,0.0946) -- (0.4686,0.0944) -- (0.4688,0.0942) -- (0.4689,0.0940) -- (0.4691,0.0938) -- (0.4693,0.0936) -- (0.4694,0.0934) -- (0.4696,0.0932) -- (0.4698,0.0930) -- (0.4699,0.0928) -- (0.4701,0.0926) -- (0.4703,0.0924) -- (0.4705,0.0922) -- (0.4706,0.0920) -- (0.4708,0.0918) -- (0.4710,0.0916) -- (0.4712,0.0913) -- (0.4714,0.0911) -- (0.4715,0.0909) -- (0.4717,0.0907) -- (0.4719,0.0905) -- (0.4721,0.0903) -- (0.4723,0.0900) -- (0.4725,0.0898) -- (0.4727,0.0896) -- (0.4729,0.0894) -- (0.4731,0.0892) -- (0.4733,0.0889) -- (0.4735,0.0887) -- (0.4737,0.0885) -- (0.4739,0.0883) -- (0.4741,0.0880) -- (0.4743,0.0878) -- (0.4745,0.0876) -- (0.4747,0.0873) -- (0.4749,0.0871) -- (0.4751,0.0869) -- (0.4753,0.0866) -- (0.4756,0.0864) -- (0.4758,0.0862) -- (0.4760,0.0859) -- (0.4762,0.0857) -- (0.4764,0.0855) -- (0.4767,0.0852) -- (0.4769,0.0850) -- (0.4771,0.0848) -- (0.4774,0.0845) -- (0.4776,0.0843) -- (0.4778,0.0840) -- (0.4781,0.0838) -- (0.4783,0.0835) -- (0.4785,0.0833) -- (0.4788,0.0831) -- (0.4790,0.0828) -- (0.4793,0.0826) -- (0.4795,0.0823) -- (0.4798,0.0821) -- (0.4800,0.0818) -- (0.4803,0.0816) -- (0.4805,0.0813) -- (0.4808,0.0811) -- (0.4811,0.0808) -- (0.4813,0.0806) -- (0.4816,0.0803) -- (0.4818,0.0800) -- (0.4821,0.0798) -- (0.4824,0.0795) -- (0.4827,0.0793) -- (0.4829,0.0790) -- (0.4832,0.0788) -- (0.4835,0.0785) -- (0.4838,0.0782) -- (0.4840,0.0780) -- (0.4843,0.0777) -- (0.4846,0.0775) -- (0.4849,0.0772) -- (0.4852,0.0769) -- (0.4855,0.0767) -- (0.4858,0.0764) -- (0.4860,0.0761) -- (0.4863,0.0759) -- (0.4866,0.0756) -- (0.4869,0.0754) -- (0.4872,0.0751) -- (0.4876,0.0748) -- (0.4879,0.0745) -- (0.4882,0.0743) -- (0.4885,0.0740) -- (0.4888,0.0737) -- (0.4891,0.0735) -- (0.4894,0.0732) -- (0.4897,0.0729) -- (0.4901,0.0726) -- (0.4904,0.0724) -- (0.4907,0.0721) -- (0.4910,0.0718) -- (0.4914,0.0716) -- (0.4917,0.0713) -- (0.4920,0.0710) -- (0.4924,0.0707) -- (0.4927,0.0704) -- (0.4930,0.0702) -- (0.4934,0.0699) -- (0.4937,0.0696) -- (0.4941,0.0693) -- (0.4944,0.0691) -- (0.4948,0.0688) -- (0.4951,0.0685) -- (0.4955,0.0682) -- (0.4958,0.0679) -- (0.4962,0.0676) -- (0.4966,0.0674) -- (0.4969,0.0671) -- (0.4973,0.0668) -- (0.4979,0.0663) -- (0.4989,0.0655) -- (0.4999,0.0648) -- (0.5009,0.0640) -- (0.5020,0.0633) -- (0.5030,0.0625) -- (0.5041,0.0618) -- (0.5052,0.0610) -- (0.5062,0.0602) -- (0.5074,0.0594) -- (0.5085,0.0587) -- (0.5096,0.0579) -- (0.5108,0.0571) -- (0.5120,0.0563) -- (0.5132,0.0556) -- (0.5144,0.0548) -- (0.5156,0.0540) -- (0.5168,0.0532) -- (0.5181,0.0524) -- (0.5194,0.0517) -- (0.5207,0.0509) -- (0.5220,0.0501) -- (0.5233,0.0493) -- (0.5247,0.0485) -- (0.5260,0.0477) -- (0.5274,0.0469) -- (0.5288,0.0462) -- (0.5303,0.0454) -- (0.5317,0.0446) -- (0.5331,0.0438) -- (0.5346,0.0430) -- (0.5361,0.0423) -- (0.5376,0.0415) -- (0.5391,0.0407) -- (0.5407,0.0399) -- (0.5422,0.0392) -- (0.5438,0.0384) -- (0.5454,0.0376) -- (0.5470,0.0369) -- (0.5487,0.0361) -- (0.5503,0.0353) -- (0.5520,0.0346) -- (0.5537,0.0338) -- (0.5554,0.0331) -- (0.5571,0.0323) -- (0.5589,0.0316) -- (0.5606,0.0308) -- (0.5624,0.0301) -- (0.5642,0.0294) -- (0.5660,0.0287) -- (0.5679,0.0279) -- (0.5697,0.0272) -- (0.5716,0.0265) -- (0.5735,0.0258) -- (0.5754,0.0251) -- (0.5773,0.0244) -- (0.5793,0.0237) -- (0.5812,0.0230) -- (0.5832,0.0224) -- (0.5852,0.0217) -- (0.5872,0.0210) -- (0.5893,0.0204) -- (0.5913,0.0197) -- (0.5934,0.0191) -- (0.5955,0.0184) -- (0.5976,0.0178) -- (0.5997,0.0172) -- (0.6019,0.0166) -- (0.6041,0.0160) -- (0.6062,0.0154) -- (0.6085,0.0148) -- (0.6107,0.0142) -- (0.6129,0.0136) -- (0.6152,0.0131) -- (0.6175,0.0125) -- (0.6198,0.0120) -- (0.6221,0.0114) -- (0.6244,0.0109) -- (0.6268,0.0104) -- (0.6291,0.0099) -- (0.6315,0.0094) -- (0.6339,0.0089) -- (0.6364,0.0084) -- (0.6388,0.0080) -- (0.6413,0.0075) -- (0.6438,0.0071) -- (0.6463,0.0067) -- (0.6488,0.0062) -- (0.6513,0.0058) -- (0.6539,0.0054) -- (0.6565,0.0051) -- (0.6590,0.0047) -- (0.6617,0.0043) -- (0.6643,0.0040) -- (0.6669,0.0036) -- (0.6696,0.0033) -- (0.6723,0.0030) -- (0.6750,0.0027) -- (0.6777,0.0025) -- (0.6804,0.0022) -- (0.6815,0.0021) -- (0.6819,0.0021) -- (0.6824,0.0020) -- (0.6828,0.0020) -- (0.6833,0.0019) -- (0.6838,0.0019) -- (0.6842,0.0018) -- (0.6847,0.0018) -- (0.6851,0.0018) -- (0.6856,0.0017) -- (0.6861,0.0017) -- (0.6865,0.0017) -- (0.6870,0.0016) -- (0.6874,0.0016) -- (0.6879,0.0015) -- (0.6884,0.0015) -- (0.6888,0.0015) -- (0.6893,0.0014) -- (0.6898,0.0014) -- (0.6902,0.0014) -- (0.6907,0.0013) -- (0.6911,0.0013) -- (0.6916,0.0013) -- (0.6921,0.0012) -- (0.6925,0.0012) -- (0.6930,0.0012) -- (0.6934,0.0011) -- (0.6939,0.0011) -- (0.6944,0.0011) -- (0.6948,0.0010) -- (0.6953,0.0010) -- (0.6957,0.0010) -- (0.6962,0.0010) -- (0.6967,0.0009) -- (0.6971,0.0009) -- (0.6976,0.0009) -- (0.6981,0.0008) -- (0.6985,0.0008) -- (0.6990,0.0008) -- (0.6994,0.0008) -- (0.6999,0.0007) -- (0.7004,0.0007) -- (0.7008,0.0007) -- (0.7013,0.0007) -- (0.7017,0.0006) -- (0.7022,0.0006) -- (0.7027,0.0006) -- (0.7031,0.0006) -- (0.7036,0.0006) -- (0.7041,0.0005) -- (0.7045,0.0005) -- (0.7050,0.0005) -- (0.7054,0.0005) -- (0.7059,0.0005) -- (0.7064,0.0004) -- (0.7068,0.0004) -- (0.7073,0.0004) -- (0.7078,0.0004) -- (0.7082,0.0004) -- (0.7087,0.0003) -- (0.7091,0.0003) -- (0.7096,0.0003) -- (0.7101,0.0003) -- (0.7105,0.0003) -- (0.7110,0.0003) -- (0.7114,0.0002) -- (0.7119,0.0002) -- (0.7124,0.0002) -- (0.7128,0.0002) -- (0.7133,0.0002) -- (0.7138,0.0002) -- (0.7142,0.0002) -- (0.7147,0.0002) -- (0.7151,0.0001) -- (0.7156,0.0001) -- (0.7161,0.0001) -- (0.7165,0.0001) -- (0.7170,0.0001) -- (0.7175,0.0001) -- (0.7179,0.0001) -- (0.7184,0.0001) -- (0.7188,0.0001) -- (0.7193,0.0001) -- (0.7198,0.0001) -- (0.7202,0.0000) -- (0.7207,0.0000) -- (0.7212,0.0000) -- (0.7216,0.0000) -- (0.7221,0.0000) -- (0.7225,0.0000) -- (0.7230,0.0000) -- (0.7235,0.0000) -- (0.7239,0.0000) -- (0.7244,0.0000) -- (0.7249,0.0000) -- (0.7253,0.0000) -- (0.7258,0.0000) -- (0.7262,0.0000) -- (0.7267,0.0000) -- (0.7272,-0.0000)}
\newcommand{\figACore}{(0.4598,0.1077) -- (0.4602,0.1142) -- (0.4605,0.1207) -- (0.4607,0.1273) -- (0.4608,0.1338) -- (0.4609,0.1403) -- (0.4609,0.1468) -- (0.4609,0.1532) -- (0.4607,0.1597) -- (0.4605,0.1661) -- (0.4603,0.1726) -- (0.4599,0.1790) -- (0.4595,0.1853) -- (0.4591,0.1917) -- (0.4585,0.1981) -- (0.4579,0.2044) -- (0.4573,0.2107) -- (0.4565,0.2170) -- (0.4557,0.2232) -- (0.4549,0.2295) -- (0.4539,0.2357) -- (0.4529,0.2419) -- (0.4518,0.2481) -- (0.4507,0.2542) -- (0.4495,0.2603) -- (0.4482,0.2664) -- (0.4469,0.2725) -- (0.4455,0.2785) -- (0.4441,0.2845) -- (0.4426,0.2905) -- (0.4410,0.2964) -- (0.4393,0.3023) -- (0.4376,0.3082) -- (0.4358,0.3141) -- (0.4340,0.3199) -- (0.4321,0.3257) -- (0.4302,0.3314) -- (0.4281,0.3372) -- (0.4261,0.3428) -- (0.4239,0.3485) -- (0.4217,0.3541) -- (0.4195,0.3597) -- (0.4172,0.3652) -- (0.4148,0.3707) -- (0.4124,0.3762) -- (0.4099,0.3816) -- (0.4073,0.3870) -- (0.4047,0.3923) -- (0.4021,0.3976) -- (0.3994,0.4029) -- (0.3966,0.4081) -- (0.3938,0.4133) -- (0.3909,0.4184) -- (0.3880,0.4235) -- (0.3850,0.4286) -- (0.3819,0.4336) -- (0.3788,0.4386) -- (0.3757,0.4435) -- (0.3725,0.4483) -- (0.3692,0.4532) -- (0.3659,0.4579) -- (0.3626,0.4627) -- (0.3592,0.4674) -- (0.3557,0.4720) -- (0.3522,0.4766) -- (0.3487,0.4811) -- (0.3451,0.4856) -- (0.3414,0.4900) -- (0.3377,0.4944) -- (0.3340,0.4987) -- (0.3302,0.5030) -- (0.3264,0.5072) -- (0.3225,0.5114) -- (0.3186,0.5155) -- (0.3146,0.5196) -- (0.3106,0.5236) -- (0.3066,0.5276) -- (0.3025,0.5315) -- (0.2984,0.5353) -- (0.2942,0.5391) -- (0.2900,0.5429) -- (0.2857,0.5465) -- (0.2814,0.5502) -- (0.2771,0.5537) -- (0.2727,0.5572) -- (0.2683,0.5607) -- (0.2639,0.5641) -- (0.2594,0.5674) -- (0.2549,0.5707) -- (0.2503,0.5739) -- (0.2458,0.5770) -- (0.2411,0.5801) -- (0.2365,0.5831) -- (0.2318,0.5861) -- (0.2271,0.5890) -- (0.2223,0.5919) -- (0.2175,0.5946) -- (0.2127,0.5974) -- (0.2079,0.6000) -- (0.2030,0.6026) -- (0.1989,0.6048) -- (0.1970,0.6057) -- (0.1951,0.6066) -- (0.1933,0.6076) -- (0.1914,0.6085) -- (0.1895,0.6094) -- (0.1876,0.6103) -- (0.1857,0.6112) -- (0.1838,0.6121) -- (0.1819,0.6130) -- (0.1800,0.6138) -- (0.1781,0.6147) -- (0.1762,0.6156) -- (0.1743,0.6164) -- (0.1723,0.6172) -- (0.1704,0.6180) -- (0.1685,0.6189) -- (0.1666,0.6197) -- (0.1646,0.6205) -- (0.1627,0.6212) -- (0.1608,0.6220) -- (0.1588,0.6228) -- (0.1569,0.6235) -- (0.1549,0.6243) -- (0.1530,0.6250) -- (0.1510,0.6257) -- (0.1491,0.6265) -- (0.1471,0.6272) -- (0.1451,0.6279) -- (0.1432,0.6286) -- (0.1412,0.6292) -- (0.1392,0.6299) -- (0.1373,0.6306) -- (0.1353,0.6312) -- (0.1333,0.6319) -- (0.1313,0.6325) -- (0.1294,0.6331) -- (0.1274,0.6337) -- (0.1254,0.6343) -- (0.1234,0.6349) -- (0.1214,0.6355) -- (0.1194,0.6361) -- (0.1174,0.6367) -- (0.1154,0.6372) -- (0.1134,0.6378) -- (0.1114,0.6383) -- (0.1094,0.6388) -- (0.1074,0.6394) -- (0.1054,0.6399) -- (0.1034,0.6404) -- (0.1013,0.6408) -- (0.0993,0.6413) -- (0.0973,0.6418) -- (0.0953,0.6423) -- (0.0933,0.6427) -- (0.0912,0.6431) -- (0.0892,0.6436) -- (0.0872,0.6440) -- (0.0852,0.6444) -- (0.0831,0.6448) -- (0.0811,0.6452) -- (0.0791,0.6456) -- (0.0770,0.6460) -- (0.0750,0.6463) -- (0.0730,0.6467) -- (0.0709,0.6470) -- (0.0689,0.6473) -- (0.0668,0.6477) -- (0.0648,0.6480) -- (0.0628,0.6483) -- (0.0607,0.6486) -- (0.0587,0.6489) -- (0.0566,0.6491) -- (0.0546,0.6494) -- (0.0525,0.6497) -- (0.0505,0.6499) -- (0.0484,0.6501) -- (0.0464,0.6504) -- (0.0443,0.6506) -- (0.0422,0.6508) -- (0.0402,0.6510) -- (0.0381,0.6512) -- (0.0361,0.6514) -- (0.0340,0.6515) -- (0.0320,0.6517) -- (0.0299,0.6518) -- (0.0278,0.6520) -- (0.0258,0.6521) -- (0.0237,0.6522) -- (0.0217,0.6523) -- (0.0196,0.6524) -- (0.0175,0.6525) -- (0.0155,0.6526) -- (0.0134,0.6527) -- (0.0113,0.6527) -- (0.0093,0.6528) -- (0.0072,0.6528) -- (0.0052,0.6528) -- (0.0031,0.6529) -- (0.0010,0.6529) -- (-0.0010,0.6529) -- (-0.0031,0.6529) -- (-0.0052,0.6528) -- (-0.0072,0.6528) -- (-0.0093,0.6528) -- (-0.0113,0.6527) -- (-0.0134,0.6527) -- (-0.0155,0.6526) -- (-0.0175,0.6525) -- (-0.0196,0.6524) -- (-0.0217,0.6523) -- (-0.0237,0.6522) -- (-0.0258,0.6521) -- (-0.0278,0.6520) -- (-0.0299,0.6518) -- (-0.0320,0.6517) -- (-0.0340,0.6515) -- (-0.0361,0.6514) -- (-0.0381,0.6512) -- (-0.0402,0.6510) -- (-0.0422,0.6508) -- (-0.0443,0.6506) -- (-0.0464,0.6504) -- (-0.0484,0.6501) -- (-0.0505,0.6499) -- (-0.0525,0.6497) -- (-0.0546,0.6494) -- (-0.0566,0.6491) -- (-0.0587,0.6489) -- (-0.0607,0.6486) -- (-0.0628,0.6483) -- (-0.0648,0.6480) -- (-0.0668,0.6477) -- (-0.0689,0.6473) -- (-0.0709,0.6470) -- (-0.0730,0.6467) -- (-0.0750,0.6463) -- (-0.0770,0.6460) -- (-0.0791,0.6456) -- (-0.0811,0.6452) -- (-0.0831,0.6448) -- (-0.0852,0.6444) -- (-0.0872,0.6440) -- (-0.0892,0.6436) -- (-0.0912,0.6431) -- (-0.0933,0.6427) -- (-0.0953,0.6423) -- (-0.0973,0.6418) -- (-0.0993,0.6413) -- (-0.1013,0.6408) -- (-0.1034,0.6404) -- (-0.1054,0.6399) -- (-0.1074,0.6394) -- (-0.1094,0.6388) -- (-0.1114,0.6383) -- (-0.1134,0.6378) -- (-0.1154,0.6372) -- (-0.1174,0.6367) -- (-0.1194,0.6361) -- (-0.1214,0.6355) -- (-0.1234,0.6349) -- (-0.1254,0.6343) -- (-0.1274,0.6337) -- (-0.1294,0.6331) -- (-0.1313,0.6325) -- (-0.1333,0.6319) -- (-0.1353,0.6312) -- (-0.1373,0.6306) -- (-0.1392,0.6299) -- (-0.1412,0.6292) -- (-0.1432,0.6286) -- (-0.1451,0.6279) -- (-0.1471,0.6272) -- (-0.1491,0.6265) -- (-0.1510,0.6257) -- (-0.1530,0.6250) -- (-0.1549,0.6243) -- (-0.1569,0.6235) -- (-0.1588,0.6228) -- (-0.1608,0.6220) -- (-0.1627,0.6212) -- (-0.1646,0.6205) -- (-0.1666,0.6197) -- (-0.1685,0.6189) -- (-0.1704,0.6180) -- (-0.1723,0.6172) -- (-0.1743,0.6164) -- (-0.1762,0.6156) -- (-0.1781,0.6147) -- (-0.1800,0.6138) -- (-0.1819,0.6130) -- (-0.1838,0.6121) -- (-0.1857,0.6112) -- (-0.1876,0.6103) -- (-0.1895,0.6094) -- (-0.1914,0.6085) -- (-0.1933,0.6076) -- (-0.1951,0.6066) -- (-0.1970,0.6057) -- (-0.1989,0.6048) -- (-0.2030,0.6026) -- (-0.2079,0.6000) -- (-0.2127,0.5974) -- (-0.2175,0.5946) -- (-0.2223,0.5919) -- (-0.2271,0.5890) -- (-0.2318,0.5861) -- (-0.2365,0.5831) -- (-0.2411,0.5801) -- (-0.2458,0.5770) -- (-0.2503,0.5739) -- (-0.2549,0.5707) -- (-0.2594,0.5674) -- (-0.2639,0.5641) -- (-0.2683,0.5607) -- (-0.2727,0.5572) -- (-0.2771,0.5537) -- (-0.2814,0.5502) -- (-0.2857,0.5465) -- (-0.2900,0.5429) -- (-0.2942,0.5391) -- (-0.2984,0.5353) -- (-0.3025,0.5315) -- (-0.3066,0.5276) -- (-0.3106,0.5236) -- (-0.3146,0.5196) -- (-0.3186,0.5155) -- (-0.3225,0.5114) -- (-0.3264,0.5072) -- (-0.3302,0.5030) -- (-0.3340,0.4987) -- (-0.3377,0.4944) -- (-0.3414,0.4900) -- (-0.3451,0.4856) -- (-0.3487,0.4811) -- (-0.3522,0.4766) -- (-0.3557,0.4720) -- (-0.3592,0.4674) -- (-0.3626,0.4627) -- (-0.3659,0.4579) -- (-0.3692,0.4532) -- (-0.3725,0.4483) -- (-0.3757,0.4435) -- (-0.3788,0.4386) -- (-0.3819,0.4336) -- (-0.3850,0.4286) -- (-0.3880,0.4235) -- (-0.3909,0.4184) -- (-0.3938,0.4133) -- (-0.3966,0.4081) -- (-0.3994,0.4029) -- (-0.4021,0.3976) -- (-0.4047,0.3923) -- (-0.4073,0.3870) -- (-0.4099,0.3816) -- (-0.4124,0.3762) -- (-0.4148,0.3707) -- (-0.4172,0.3652) -- (-0.4195,0.3597) -- (-0.4217,0.3541) -- (-0.4239,0.3485) -- (-0.4261,0.3428) -- (-0.4281,0.3372) -- (-0.4302,0.3314) -- (-0.4321,0.3257) -- (-0.4340,0.3199) -- (-0.4358,0.3141) -- (-0.4376,0.3082) -- (-0.4393,0.3023) -- (-0.4410,0.2964) -- (-0.4426,0.2905) -- (-0.4441,0.2845) -- (-0.4455,0.2785) -- (-0.4469,0.2725) -- (-0.4482,0.2664) -- (-0.4495,0.2603) -- (-0.4507,0.2542) -- (-0.4518,0.2481) -- (-0.4529,0.2419) -- (-0.4539,0.2357) -- (-0.4549,0.2295) -- (-0.4557,0.2232) -- (-0.4565,0.2170) -- (-0.4573,0.2107) -- (-0.4579,0.2044) -- (-0.4585,0.1981) -- (-0.4591,0.1917) -- (-0.4595,0.1853) -- (-0.4599,0.1790) -- (-0.4603,0.1726) -- (-0.4605,0.1661) -- (-0.4607,0.1597) -- (-0.4609,0.1532) -- (-0.4609,0.1468) -- (-0.4609,0.1403) -- (-0.4608,0.1338) -- (-0.4607,0.1273) -- (-0.4605,0.1207) -- (-0.4602,0.1142) -- (-0.4598,0.1077)}
\newcommand{\figAQ}{(0.4389,0.0000) -- (0.4393,0.0011) -- (0.4396,0.0022) -- (0.4400,0.0032) -- (0.4403,0.0043) -- (0.4406,0.0054) -- (0.4410,0.0065) -- (0.4413,0.0076) -- (0.4416,0.0086) -- (0.4420,0.0097) -- (0.4423,0.0108) -- (0.4426,0.0119) -- (0.4430,0.0130) -- (0.4433,0.0140) -- (0.4436,0.0151) -- (0.4439,0.0162) -- (0.4442,0.0173) -- (0.4445,0.0184) -- (0.4448,0.0194) -- (0.4451,0.0205) -- (0.4454,0.0216) -- (0.4457,0.0227) -- (0.4460,0.0238) -- (0.4463,0.0248) -- (0.4466,0.0259) -- (0.4469,0.0270) -- (0.4472,0.0281) -- (0.4474,0.0292) -- (0.4477,0.0303) -- (0.4480,0.0313) -- (0.4482,0.0324) -- (0.4485,0.0335) -- (0.4488,0.0346) -- (0.4490,0.0357) -- (0.4493,0.0367) -- (0.4495,0.0378) -- (0.4498,0.0389) -- (0.4500,0.0400) -- (0.4503,0.0411) -- (0.4505,0.0422) -- (0.4508,0.0432) -- (0.4510,0.0443) -- (0.4512,0.0454) -- (0.4515,0.0465) -- (0.4517,0.0476) -- (0.4519,0.0487) -- (0.4522,0.0497) -- (0.4524,0.0508) -- (0.4526,0.0519) -- (0.4528,0.0530) -- (0.4530,0.0541) -- (0.4532,0.0551) -- (0.4534,0.0562) -- (0.4536,0.0573) -- (0.4538,0.0584) -- (0.4540,0.0595) -- (0.4542,0.0606) -- (0.4544,0.0616) -- (0.4546,0.0627) -- (0.4548,0.0638) -- (0.4550,0.0649) -- (0.4551,0.0660) -- (0.4553,0.0670) -- (0.4555,0.0681) -- (0.4557,0.0692) -- (0.4558,0.0703) -- (0.4560,0.0714) -- (0.4561,0.0724) -- (0.4563,0.0735) -- (0.4565,0.0746) -- (0.4566,0.0757) -- (0.4568,0.0768) -- (0.4569,0.0778) -- (0.4570,0.0789) -- (0.4572,0.0800) -- (0.4573,0.0811) -- (0.4575,0.0821) -- (0.4576,0.0832) -- (0.4577,0.0843) -- (0.4578,0.0854) -- (0.4580,0.0865) -- (0.4581,0.0875) -- (0.4582,0.0886) -- (0.4583,0.0897) -- (0.4584,0.0908) -- (0.4585,0.0918) -- (0.4586,0.0929) -- (0.4588,0.0940) -- (0.4589,0.0951) -- (0.4589,0.0961) -- (0.4590,0.0972) -- (0.4591,0.0983) -- (0.4592,0.0993) -- (0.4593,0.1004) -- (0.4594,0.1015) -- (0.4595,0.1026) -- (0.4595,0.1036) -- (0.4596,0.1047) -- (0.4597,0.1058) -- (0.4598,0.1068) -- (0.4599,0.1093) -- (0.4602,0.1158) -- (0.4605,0.1224) -- (0.4607,0.1289) -- (0.4609,0.1354) -- (0.4609,0.1419) -- (0.4609,0.1484) -- (0.4608,0.1549) -- (0.4607,0.1613) -- (0.4605,0.1677) -- (0.4602,0.1742) -- (0.4599,0.1806) -- (0.4594,0.1869) -- (0.4590,0.1933) -- (0.4584,0.1996) -- (0.4578,0.2060) -- (0.4571,0.2123) -- (0.4563,0.2185) -- (0.4555,0.2248) -- (0.4546,0.2310) -- (0.4537,0.2372) -- (0.4527,0.2434) -- (0.4516,0.2496) -- (0.4504,0.2557) -- (0.4492,0.2618) -- (0.4479,0.2679) -- (0.4466,0.2740) -- (0.4452,0.2800) -- (0.4437,0.2860) -- (0.4422,0.2920) -- (0.4406,0.2979) -- (0.4389,0.3038) -- (0.4372,0.3097) -- (0.4354,0.3155) -- (0.4335,0.3213) -- (0.4316,0.3271) -- (0.4297,0.3329) -- (0.4276,0.3386) -- (0.4255,0.3443) -- (0.4234,0.3499) -- (0.4212,0.3555) -- (0.4189,0.3611) -- (0.4166,0.3666) -- (0.4142,0.3721) -- (0.4118,0.3775) -- (0.4092,0.3830) -- (0.4067,0.3883) -- (0.4041,0.3937) -- (0.4014,0.3990) -- (0.3987,0.4042) -- (0.3959,0.4094) -- (0.3931,0.4146) -- (0.3902,0.4197) -- (0.3872,0.4248) -- (0.3842,0.4298) -- (0.3812,0.4348) -- (0.3780,0.4398) -- (0.3749,0.4447) -- (0.3717,0.4496) -- (0.3684,0.4544) -- (0.3651,0.4591) -- (0.3617,0.4638) -- (0.3583,0.4685) -- (0.3549,0.4731) -- (0.3513,0.4777) -- (0.3478,0.4822) -- (0.3442,0.4867) -- (0.3405,0.4911) -- (0.3368,0.4955) -- (0.3331,0.4998) -- (0.3293,0.5041) -- (0.3254,0.5083) -- (0.3216,0.5124) -- (0.3176,0.5166) -- (0.3136,0.5206) -- (0.3096,0.5246) -- (0.3056,0.5286) -- (0.3015,0.5324) -- (0.2973,0.5363) -- (0.2931,0.5401) -- (0.2889,0.5438) -- (0.2847,0.5474) -- (0.2804,0.5511) -- (0.2760,0.5546) -- (0.2716,0.5581) -- (0.2672,0.5615) -- (0.2628,0.5649) -- (0.2583,0.5682) -- (0.2538,0.5715) -- (0.2492,0.5747) -- (0.2446,0.5778) -- (0.2400,0.5809) -- (0.2353,0.5839) -- (0.2306,0.5868) -- (0.2259,0.5897) -- (0.2211,0.5926) -- (0.2163,0.5953) -- (0.2115,0.5980) -- (0.2067,0.6007) -- (0.2018,0.6033) -- (0.1984,0.6050) -- (0.1965,0.6059) -- (0.1947,0.6069) -- (0.1928,0.6078) -- (0.1909,0.6087) -- (0.1890,0.6096) -- (0.1871,0.6105) -- (0.1852,0.6114) -- (0.1833,0.6123) -- (0.1814,0.6132) -- (0.1795,0.6141) -- (0.1776,0.6149) -- (0.1757,0.6158) -- (0.1738,0.6166) -- (0.1719,0.6174) -- (0.1699,0.6183) -- (0.1680,0.6191) -- (0.1661,0.6199) -- (0.1641,0.6207) -- (0.1622,0.6214) -- (0.1603,0.6222) -- (0.1583,0.6230) -- (0.1564,0.6237) -- (0.1544,0.6245) -- (0.1525,0.6252) -- (0.1505,0.6259) -- (0.1486,0.6266) -- (0.1466,0.6274) -- (0.1447,0.6280) -- (0.1427,0.6287) -- (0.1407,0.6294) -- (0.1388,0.6301) -- (0.1368,0.6307) -- (0.1348,0.6314) -- (0.1328,0.6320) -- (0.1308,0.6327) -- (0.1289,0.6333) -- (0.1269,0.6339) -- (0.1249,0.6345) -- (0.1229,0.6351) -- (0.1209,0.6357) -- (0.1189,0.6362) -- (0.1169,0.6368) -- (0.1149,0.6374) -- (0.1129,0.6379) -- (0.1109,0.6384) -- (0.1089,0.6390) -- (0.1069,0.6395) -- (0.1049,0.6400) -- (0.1029,0.6405) -- (0.1008,0.6410) -- (0.0988,0.6414) -- (0.0968,0.6419) -- (0.0948,0.6424) -- (0.0928,0.6428) -- (0.0907,0.6433) -- (0.0887,0.6437) -- (0.0867,0.6441) -- (0.0847,0.6445) -- (0.0826,0.6449) -- (0.0806,0.6453) -- (0.0786,0.6457) -- (0.0765,0.6460) -- (0.0745,0.6464) -- (0.0725,0.6468) -- (0.0704,0.6471) -- (0.0684,0.6474) -- (0.0663,0.6478) -- (0.0643,0.6481) -- (0.0622,0.6484) -- (0.0602,0.6487) -- (0.0581,0.6489) -- (0.0561,0.6492) -- (0.0540,0.6495) -- (0.0520,0.6497) -- (0.0499,0.6500) -- (0.0479,0.6502) -- (0.0458,0.6504) -- (0.0438,0.6506) -- (0.0417,0.6508) -- (0.0397,0.6510) -- (0.0376,0.6512) -- (0.0356,0.6514) -- (0.0335,0.6516) -- (0.0314,0.6517) -- (0.0294,0.6519) -- (0.0273,0.6520) -- (0.0253,0.6521) -- (0.0232,0.6522) -- (0.0211,0.6523) -- (0.0191,0.6524) -- (0.0170,0.6525) -- (0.0150,0.6526) -- (0.0129,0.6527) -- (0.0108,0.6527) -- (0.0088,0.6528) -- (0.0067,0.6528) -- (0.0046,0.6528) -- (0.0026,0.6529) -- (0.0005,0.6529) -- (-0.0015,0.6529) -- (-0.0036,0.6528) -- (-0.0057,0.6528) -- (-0.0077,0.6528) -- (-0.0098,0.6528) -- (-0.0119,0.6527) -- (-0.0139,0.6526) -- (-0.0160,0.6526) -- (-0.0181,0.6525) -- (-0.0201,0.6524) -- (-0.0222,0.6523) -- (-0.0242,0.6522) -- (-0.0263,0.6521) -- (-0.0284,0.6519) -- (-0.0304,0.6518) -- (-0.0325,0.6516) -- (-0.0345,0.6515) -- (-0.0366,0.6513) -- (-0.0386,0.6511) -- (-0.0407,0.6509) -- (-0.0428,0.6507) -- (-0.0448,0.6505) -- (-0.0469,0.6503) -- (-0.0489,0.6501) -- (-0.0510,0.6499) -- (-0.0530,0.6496) -- (-0.0551,0.6493) -- (-0.0571,0.6491) -- (-0.0592,0.6488) -- (-0.0612,0.6485) -- (-0.0633,0.6482) -- (-0.0653,0.6479) -- (-0.0674,0.6476) -- (-0.0694,0.6473) -- (-0.0714,0.6469) -- (-0.0735,0.6466) -- (-0.0755,0.6462) -- (-0.0775,0.6459) -- (-0.0796,0.6455) -- (-0.0816,0.6451) -- (-0.0836,0.6447) -- (-0.0857,0.6443) -- (-0.0877,0.6439) -- (-0.0897,0.6435) -- (-0.0918,0.6430) -- (-0.0938,0.6426) -- (-0.0958,0.6421) -- (-0.0978,0.6417) -- (-0.0998,0.6412) -- (-0.1019,0.6407) -- (-0.1039,0.6402) -- (-0.1059,0.6397) -- (-0.1079,0.6392) -- (-0.1099,0.6387) -- (-0.1119,0.6382) -- (-0.1139,0.6376) -- (-0.1159,0.6371) -- (-0.1179,0.6365) -- (-0.1199,0.6360) -- (-0.1219,0.6354) -- (-0.1239,0.6348) -- (-0.1259,0.6342) -- (-0.1279,0.6336) -- (-0.1299,0.6330) -- (-0.1318,0.6323) -- (-0.1338,0.6317) -- (-0.1358,0.6311) -- (-0.1378,0.6304) -- (-0.1397,0.6297) -- (-0.1417,0.6291) -- (-0.1437,0.6284) -- (-0.1456,0.6277) -- (-0.1476,0.6270) -- (-0.1496,0.6263) -- (-0.1515,0.6256) -- (-0.1535,0.6248) -- (-0.1554,0.6241) -- (-0.1574,0.6233) -- (-0.1593,0.6226) -- (-0.1612,0.6218) -- (-0.1632,0.6210) -- (-0.1651,0.6203) -- (-0.1670,0.6195) -- (-0.1690,0.6187) -- (-0.1709,0.6178) -- (-0.1728,0.6170) -- (-0.1747,0.6162) -- (-0.1766,0.6153) -- (-0.1786,0.6145) -- (-0.1805,0.6136) -- (-0.1824,0.6128) -- (-0.1843,0.6119) -- (-0.1862,0.6110) -- (-0.1881,0.6101) -- (-0.1900,0.6092) -- (-0.1918,0.6083) -- (-0.1937,0.6073) -- (-0.1956,0.6064) -- (-0.1975,0.6055) -- (-0.1993,0.6045) -- (-0.2042,0.6020) -- (-0.2091,0.5994) -- (-0.2139,0.5967) -- (-0.2187,0.5940) -- (-0.2235,0.5912) -- (-0.2283,0.5883) -- (-0.2330,0.5854) -- (-0.2376,0.5824) -- (-0.2423,0.5794) -- (-0.2469,0.5762) -- (-0.2515,0.5731) -- (-0.2560,0.5699) -- (-0.2605,0.5666) -- (-0.2650,0.5632) -- (-0.2694,0.5598) -- (-0.2738,0.5564) -- (-0.2782,0.5528) -- (-0.2825,0.5493) -- (-0.2868,0.5456) -- (-0.2910,0.5419) -- (-0.2952,0.5382) -- (-0.2994,0.5344) -- (-0.3035,0.5305) -- (-0.3076,0.5266) -- (-0.3116,0.5226) -- (-0.3156,0.5186) -- (-0.3196,0.5145) -- (-0.3235,0.5104) -- (-0.3274,0.5062) -- (-0.3312,0.5019) -- (-0.3350,0.4977) -- (-0.3387,0.4933) -- (-0.3424,0.4889) -- (-0.3460,0.4845) -- (-0.3496,0.4800) -- (-0.3531,0.4754) -- (-0.3566,0.4708) -- (-0.3600,0.4662) -- (-0.3634,0.4615) -- (-0.3668,0.4568) -- (-0.3701,0.4520) -- (-0.3733,0.4471) -- (-0.3765,0.4422) -- (-0.3796,0.4373) -- (-0.3827,0.4323) -- (-0.3857,0.4273) -- (-0.3887,0.4223) -- (-0.3916,0.4172) -- (-0.3945,0.4120) -- (-0.3973,0.4068) -- (-0.4000,0.4016) -- (-0.4027,0.3963) -- (-0.4054,0.3910) -- (-0.4080,0.3856) -- (-0.4105,0.3803) -- (-0.4130,0.3748) -- (-0.4154,0.3693) -- (-0.4178,0.3638) -- (-0.4201,0.3583) -- (-0.4223,0.3527) -- (-0.4245,0.3471) -- (-0.4266,0.3414) -- (-0.4287,0.3357) -- (-0.4307,0.3300) -- (-0.4326,0.3242) -- (-0.4345,0.3184) -- (-0.4363,0.3126) -- (-0.4380,0.3068) -- (-0.4397,0.3009) -- (-0.4414,0.2949) -- (-0.4429,0.2890) -- (-0.4444,0.2830) -- (-0.4459,0.2770) -- (-0.4473,0.2709) -- (-0.4486,0.2649) -- (-0.4498,0.2588) -- (-0.4510,0.2527) -- (-0.4521,0.2465) -- (-0.4532,0.2403) -- (-0.4542,0.2341) -- (-0.4551,0.2279) -- (-0.4559,0.2217) -- (-0.4567,0.2154) -- (-0.4574,0.2091) -- (-0.4581,0.2028) -- (-0.4587,0.1965) -- (-0.4592,0.1901) -- (-0.4597,0.1837) -- (-0.4600,0.1774) -- (-0.4604,0.1710) -- (-0.4606,0.1645) -- (-0.4608,0.1581) -- (-0.4609,0.1516) -- (-0.4609,0.1451) -- (-0.4609,0.1387) -- (-0.4608,0.1322) -- (-0.4606,0.1256) -- (-0.4604,0.1191) -- (-0.4601,0.1126) -- (-0.4598,0.1074) -- (-0.4597,0.1063) -- (-0.4597,0.1052) -- (-0.4596,0.1042) -- (-0.4595,0.1031) -- (-0.4594,0.1020) -- (-0.4593,0.1010) -- (-0.4593,0.0999) -- (-0.4592,0.0988) -- (-0.4591,0.0977) -- (-0.4590,0.0967) -- (-0.4589,0.0956) -- (-0.4588,0.0945) -- (-0.4587,0.0934) -- (-0.4586,0.0924) -- (-0.4585,0.0913) -- (-0.4584,0.0902) -- (-0.4583,0.0891) -- (-0.4581,0.0881) -- (-0.4580,0.0870) -- (-0.4579,0.0859) -- (-0.4578,0.0848) -- (-0.4577,0.0838) -- (-0.4575,0.0827) -- (-0.4574,0.0816) -- (-0.4573,0.0805) -- (-0.4571,0.0795) -- (-0.4570,0.0784) -- (-0.4568,0.0773) -- (-0.4567,0.0762) -- (-0.4565,0.0751) -- (-0.4564,0.0741) -- (-0.4562,0.0730) -- (-0.4561,0.0719) -- (-0.4559,0.0708) -- (-0.4557,0.0697) -- (-0.4556,0.0687) -- (-0.4554,0.0676) -- (-0.4552,0.0665) -- (-0.4550,0.0654) -- (-0.4549,0.0643) -- (-0.4547,0.0633) -- (-0.4545,0.0622) -- (-0.4543,0.0611) -- (-0.4541,0.0600) -- (-0.4539,0.0589) -- (-0.4537,0.0579) -- (-0.4535,0.0568) -- (-0.4533,0.0557) -- (-0.4531,0.0546) -- (-0.4529,0.0535) -- (-0.4527,0.0524) -- (-0.4525,0.0514) -- (-0.4523,0.0503) -- (-0.4520,0.0492) -- (-0.4518,0.0481) -- (-0.4516,0.0470) -- (-0.4514,0.0459) -- (-0.4511,0.0449) -- (-0.4509,0.0438) -- (-0.4507,0.0427) -- (-0.4504,0.0416) -- (-0.4502,0.0405) -- (-0.4499,0.0395) -- (-0.4497,0.0384) -- (-0.4494,0.0373) -- (-0.4492,0.0362) -- (-0.4489,0.0351) -- (-0.4486,0.0340) -- (-0.4484,0.0330) -- (-0.4481,0.0319) -- (-0.4478,0.0308) -- (-0.4476,0.0297) -- (-0.4473,0.0286) -- (-0.4470,0.0276) -- (-0.4467,0.0265) -- (-0.4464,0.0254) -- (-0.4462,0.0243) -- (-0.4459,0.0232) -- (-0.4456,0.0221) -- (-0.4453,0.0211) -- (-0.4450,0.0200) -- (-0.4447,0.0189) -- (-0.4444,0.0178) -- (-0.4441,0.0167) -- (-0.4437,0.0157) -- (-0.4434,0.0146) -- (-0.4431,0.0135) -- (-0.4428,0.0124) -- (-0.4425,0.0113) -- (-0.4421,0.0103) -- (-0.4418,0.0092) -- (-0.4415,0.0081) -- (-0.4411,0.0070) -- (-0.4408,0.0059) -- (-0.4405,0.0049) -- (-0.4401,0.0038) -- (-0.4398,0.0027) -- (-0.4394,0.0016) -- (-0.4391,0.0005)}
\newcommand{\figAWedge}{(-0.9454,-0.8055) -- (-0.1942,0.6071) -- (1.0666,-0.3780)}
\newcommand{\figAOuter}{(-1.7383,-0.1667) -- (-0.5175,2.1289) -- (1.5312,0.5280)}
\newcommand{\figACoords}{\coordinate (Aq) at (-0.1942,0.6071); \coordinate (Ay) at (-0.5175,2.1289); \coordinate (AED) at (-0.4600,0.1074); \coordinate (AEB) at (0.4965,0.0674); \coordinate (ATL) at (-0.7272,1.0000); \coordinate (ATR) at (0.7272,1.0000); \coordinate (AVL) at (-1.4543,-0.0000); \coordinate (AVR) at (1.4543,0.0000); \coordinate (AEDz) at (-0.7272,0.0000); \coordinate (AEBz) at (0.7272,-0.0000); \coordinate (Atop) at (0.0000,0.6529);}
\newcommand{\figBCap}{(-0.5928,1.0000) -- (-0.5954,1.0000) -- (-0.5980,1.0000) -- (-0.6006,0.9999) -- (-0.6032,0.9999) -- (-0.6058,0.9998) -- (-0.6084,0.9998) -- (-0.6110,0.9997) -- (-0.6136,0.9996) -- (-0.6162,0.9995) -- (-0.6188,0.9993) -- (-0.6214,0.9992) -- (-0.6240,0.9990) -- (-0.6266,0.9989) -- (-0.6292,0.9987) -- (-0.6318,0.9985) -- (-0.6344,0.9983) -- (-0.6370,0.9980) -- (-0.6396,0.9978) -- (-0.6421,0.9976) -- (-0.6447,0.9973) -- (-0.6473,0.9970) -- (-0.6499,0.9967) -- (-0.6525,0.9964) -- (-0.6551,0.9961) -- (-0.6577,0.9958) -- (-0.6602,0.9954) -- (-0.6628,0.9951) -- (-0.6654,0.9947) -- (-0.6680,0.9943) -- (-0.6705,0.9939) -- (-0.6731,0.9935) -- (-0.6757,0.9931) -- (-0.6782,0.9926) -- (-0.6808,0.9922) -- (-0.6834,0.9917) -- (-0.6859,0.9913) -- (-0.6885,0.9908) -- (-0.6910,0.9903) -- (-0.6936,0.9897) -- (-0.6961,0.9892) -- (-0.6987,0.9887) -- (-0.7012,0.9881) -- (-0.7037,0.9875) -- (-0.7063,0.9869) -- (-0.7088,0.9864) -- (-0.7113,0.9857) -- (-0.7139,0.9851) -- (-0.7164,0.9845) -- (-0.7189,0.9838) -- (-0.7214,0.9832) -- (-0.7239,0.9825) -- (-0.7264,0.9818) -- (-0.7290,0.9811) -- (-0.7315,0.9804) -- (-0.7340,0.9797) -- (-0.7364,0.9789) -- (-0.7389,0.9782) -- (-0.7414,0.9774) -- (-0.7439,0.9766) -- (-0.7464,0.9758) -- (-0.7489,0.9750) -- (-0.7513,0.9742) -- (-0.7538,0.9734) -- (-0.7563,0.9725) -- (-0.7587,0.9717) -- (-0.7612,0.9708) -- (-0.7650,0.9694) -- (-0.7703,0.9674) -- (-0.7757,0.9653) -- (-0.7811,0.9632) -- (-0.7865,0.9610) -- (-0.7920,0.9586) -- (-0.7975,0.9562) -- (-0.8030,0.9537) -- (-0.8086,0.9511) -- (-0.8142,0.9484) -- (-0.8198,0.9457) -- (-0.8255,0.9428) -- (-0.8312,0.9398) -- (-0.8369,0.9368) -- (-0.8426,0.9336) -- (-0.8483,0.9304) -- (-0.8541,0.9271) -- (-0.8598,0.9236) -- (-0.8656,0.9201) -- (-0.8714,0.9165) -- (-0.8772,0.9128) -- (-0.8830,0.9089) -- (-0.8889,0.9050) -- (-0.8947,0.9010) -- (-0.9005,0.8969) -- (-0.9063,0.8927) -- (-0.9121,0.8884) -- (-0.9179,0.8840) -- (-0.9238,0.8795) -- (-0.9296,0.8749) -- (-0.9353,0.8702) -- (-0.9411,0.8654) -- (-0.9469,0.8605) -- (-0.9526,0.8555) -- (-0.9584,0.8504) -- (-0.9641,0.8452) -- (-0.9698,0.8399) -- (-0.9754,0.8345) -- (-0.9811,0.8290) -- (-0.9867,0.8234) -- (-0.9923,0.8177) -- (-0.9978,0.8120) -- (-1.0034,0.8061) -- (-1.0089,0.8001) -- (-1.0143,0.7940) -- (-1.0197,0.7879) -- (-1.0251,0.7816) -- (-1.0304,0.7752) -- (-1.0357,0.7688) -- (-1.0410,0.7623) -- (-1.0462,0.7556) -- (-1.0513,0.7489) -- (-1.0564,0.7421) -- (-1.0615,0.7352) -- (-1.0665,0.7282) -- (-1.0714,0.7211) -- (-1.0763,0.7139) -- (-1.0811,0.7066) -- (-1.0859,0.6993) -- (-1.0906,0.6919) -- (-1.0952,0.6843) -- (-1.0998,0.6767) -- (-1.1043,0.6690) -- (-1.1087,0.6613) -- (-1.1131,0.6534) -- (-1.1174,0.6455) -- (-1.1216,0.6375) -- (-1.1258,0.6294) -- (-1.1299,0.6212) -- (-1.1339,0.6130) -- (-1.1378,0.6047) -- (-1.1416,0.5963) -- (-1.1454,0.5878) -- (-1.1491,0.5793) -- (-1.1527,0.5707) -- (-1.1562,0.5620) -- (-1.1596,0.5533) -- (-1.1629,0.5445) -- (-1.1662,0.5356) -- (-1.1693,0.5267) -- (-1.1724,0.5177) -- (-1.1754,0.5087) -- (-1.1783,0.4996) -- (-1.1810,0.4904) -- (-1.1837,0.4812) -- (-1.1863,0.4719) -- (-1.1888,0.4626) -- (-1.1912,0.4532) -- (-1.1935,0.4438) -- (-1.1957,0.4343) -- (-1.1978,0.4248) -- (-1.1998,0.4152) -- (-1.2017,0.4056) -- (-1.2035,0.3960) -- (-1.2052,0.3863) -- (-1.2068,0.3765) -- (-1.2082,0.3668) -- (-1.2096,0.3570) -- (-1.2109,0.3471) -- (-1.2120,0.3373) -- (-1.2130,0.3274) -- (-1.2140,0.3174) -- (-1.2148,0.3075) -- (-1.2155,0.2975) -- (-1.2161,0.2875) -- (-1.2166,0.2775) -- (-1.2170,0.2674) -- (-1.2172,0.2573) -- (-1.2174,0.2473) -- (-1.2174,0.2372) -- (-1.2174,0.2271) -- (-1.2172,0.2169) -- (-1.2169,0.2068) -- (-1.2165,0.1967) -- (-1.2159,0.1865) -- (-1.2153,0.1764) -- (-1.2145,0.1662) -- (-1.2137,0.1561) -- (-1.2127,0.1459) -- (-1.2116,0.1358) -- (-1.2104,0.1256) -- (-1.2090,0.1155) -- (-1.2076,0.1054) -- (-1.2060,0.0953) -- (-1.2044,0.0852) -- (-1.2026,0.0751) -- (-1.2007,0.0650) -- (-1.1987,0.0549) -- (-1.1965,0.0449) -- (-1.1943,0.0349) -- (-1.1919,0.0249) -- (-1.1895,0.0149) -- (-1.1869,0.0050) -- (-1.1856,-0.0000) -- (-1.1856,-0.0000) -- (-1.1856,-0.0000) -- (-1.1856,-0.0000) -- (-1.1856,-0.0000) -- (-1.1856,-0.0000) -- (-1.1856,-0.0000) -- (-1.1856,-0.0000) -- (-1.1856,-0.0000) -- (-1.1856,-0.0000) -- (-1.1856,-0.0000) -- (-1.1856,-0.0000) -- (-1.1856,-0.0000) -- (-1.1856,-0.0000) -- (-1.1856,-0.0000) -- (-1.1856,-0.0000) -- (-1.1856,-0.0000) -- (-1.1856,-0.0000) -- (-1.1856,-0.0000) -- (-1.1856,-0.0000) -- (-1.1856,-0.0000) -- (-1.1856,-0.0000) -- (-1.1856,-0.0000) -- (-1.1856,-0.0000) -- (-1.1856,-0.0000) -- (-1.1856,-0.0000) -- (-1.1856,-0.0000) -- (-1.1856,-0.0000) -- (-1.1856,-0.0000) -- (-1.1856,-0.0000) -- (-1.1856,-0.0000) -- (-1.1856,-0.0000) -- (-1.1856,-0.0000) -- (-1.1856,-0.0000) -- (-1.1856,-0.0000) -- (-1.1856,-0.0000) -- (-1.1856,-0.0000) -- (-1.1856,-0.0000) -- (-1.1856,-0.0000) -- (-1.1856,-0.0000) -- (-1.1856,-0.0000) -- (-1.1856,-0.0000) -- (-1.1856,-0.0000) -- (-1.1856,-0.0000) -- (-1.1856,-0.0000) -- (-1.1856,-0.0000) -- (-1.1856,-0.0000) -- (-1.1856,-0.0000) -- (-1.1856,-0.0000) -- (-1.1856,-0.0000) -- (-1.1856,-0.0000) -- (-1.1856,-0.0000) -- (-1.1856,-0.0000) -- (-1.1856,-0.0000) -- (-1.1856,-0.0000) -- (-1.1856,-0.0000) -- (-1.1856,-0.0000) -- (-1.1856,-0.0000) -- (-1.1856,-0.0000) -- (-1.1856,-0.0000) -- (-1.1856,-0.0000) -- (-1.1856,-0.0000) -- (-1.1856,-0.0000) -- (-1.1856,-0.0000) -- (-1.1856,-0.0000) -- (-1.1856,-0.0000) -- (-1.1856,0.0000) -- (1.1856,-0.0000) -- (1.1856,-0.0000) -- (1.1856,-0.0000) -- (1.1856,-0.0000) -- (1.1856,-0.0000) -- (1.1856,-0.0000) -- (1.1856,-0.0000) -- (1.1856,-0.0000) -- (1.1856,-0.0000) -- (1.1856,-0.0000) -- (1.1856,-0.0000) -- (1.1856,-0.0000) -- (1.1856,-0.0000) -- (1.1856,-0.0000) -- (1.1856,-0.0000) -- (1.1856,-0.0000) -- (1.1856,-0.0000) -- (1.1856,-0.0000) -- (1.1856,-0.0000) -- (1.1856,-0.0000) -- (1.1856,-0.0000) -- (1.1856,-0.0000) -- (1.1856,-0.0000) -- (1.1856,-0.0000) -- (1.1856,-0.0000) -- (1.1856,-0.0000) -- (1.1856,-0.0000) -- (1.1856,-0.0000) -- (1.1856,-0.0000) -- (1.1856,-0.0000) -- (1.1856,-0.0000) -- (1.1856,-0.0000) -- (1.1856,-0.0000) -- (1.1856,-0.0000) -- (1.1856,-0.0000) -- (1.1856,-0.0000) -- (1.1856,-0.0000) -- (1.1856,-0.0000) -- (1.1856,-0.0000) -- (1.1856,-0.0000) -- (1.1856,-0.0000) -- (1.1856,-0.0000) -- (1.1856,-0.0000) -- (1.1856,-0.0000) -- (1.1856,-0.0000) -- (1.1856,-0.0000) -- (1.1856,-0.0000) -- (1.1856,-0.0000) -- (1.1856,-0.0000) -- (1.1856,-0.0000) -- (1.1856,-0.0000) -- (1.1856,-0.0000) -- (1.1856,-0.0000) -- (1.1856,-0.0000) -- (1.1856,-0.0000) -- (1.1856,-0.0000) -- (1.1856,-0.0000) -- (1.1856,-0.0000) -- (1.1856,-0.0000) -- (1.1856,-0.0000) -- (1.1856,-0.0000) -- (1.1856,-0.0000) -- (1.1856,-0.0000) -- (1.1856,-0.0000) -- (1.1856,-0.0000) -- (1.1856,-0.0000) -- (1.1865,0.0033) -- (1.1891,0.0132) -- (1.1915,0.0232) -- (1.1939,0.0332) -- (1.1962,0.0432) -- (1.1983,0.0533) -- (1.2003,0.0633) -- (1.2023,0.0734) -- (1.2041,0.0835) -- (1.2058,0.0936) -- (1.2073,0.1037) -- (1.2088,0.1138) -- (1.2102,0.1240) -- (1.2114,0.1341) -- (1.2125,0.1442) -- (1.2135,0.1544) -- (1.2144,0.1645) -- (1.2152,0.1747) -- (1.2158,0.1848) -- (1.2164,0.1950) -- (1.2168,0.2051) -- (1.2171,0.2153) -- (1.2173,0.2254) -- (1.2174,0.2355) -- (1.2174,0.2456) -- (1.2173,0.2557) -- (1.2170,0.2657) -- (1.2167,0.2758) -- (1.2162,0.2858) -- (1.2156,0.2958) -- (1.2149,0.3058) -- (1.2141,0.3158) -- (1.2132,0.3257) -- (1.2122,0.3356) -- (1.2111,0.3455) -- (1.2098,0.3553) -- (1.2085,0.3651) -- (1.2070,0.3749) -- (1.2055,0.3846) -- (1.2038,0.3943) -- (1.2020,0.4040) -- (1.2001,0.4136) -- (1.1982,0.4232) -- (1.1961,0.4327) -- (1.1939,0.4422) -- (1.1916,0.4517) -- (1.1892,0.4610) -- (1.1868,0.4704) -- (1.1842,0.4797) -- (1.1815,0.4889) -- (1.1787,0.4981) -- (1.1759,0.5072) -- (1.1729,0.5162) -- (1.1699,0.5252) -- (1.1667,0.5342) -- (1.1635,0.5430) -- (1.1602,0.5519) -- (1.1568,0.5606) -- (1.1533,0.5693) -- (1.1497,0.5779) -- (1.1460,0.5864) -- (1.1423,0.5949) -- (1.1384,0.6033) -- (1.1345,0.6116) -- (1.1305,0.6199) -- (1.1265,0.6280) -- (1.1223,0.6361) -- (1.1181,0.6442) -- (1.1138,0.6521) -- (1.1095,0.6600) -- (1.1051,0.6678) -- (1.1006,0.6755) -- (1.0960,0.6831) -- (1.0914,0.6906) -- (1.0867,0.6981) -- (1.0819,0.7054) -- (1.0771,0.7127) -- (1.0722,0.7199) -- (1.0673,0.7270) -- (1.0623,0.7340) -- (1.0573,0.7409) -- (1.0522,0.7478) -- (1.0470,0.7545) -- (1.0418,0.7612) -- (1.0366,0.7677) -- (1.0313,0.7742) -- (1.0260,0.7805) -- (1.0206,0.7868) -- (1.0152,0.7930) -- (1.0098,0.7991) -- (1.0043,0.8051) -- (0.9988,0.8110) -- (0.9932,0.8168) -- (0.9876,0.8225) -- (0.9820,0.8281) -- (0.9764,0.8336) -- (0.9707,0.8390) -- (0.9650,0.8443) -- (0.9593,0.8495) -- (0.9536,0.8546) -- (0.9478,0.8596) -- (0.9421,0.8646) -- (0.9363,0.8694) -- (0.9305,0.8741) -- (0.9247,0.8787) -- (0.9189,0.8832) -- (0.9131,0.8877) -- (0.9073,0.8920) -- (0.9015,0.8962) -- (0.8956,0.9003) -- (0.8898,0.9044) -- (0.8840,0.9083) -- (0.8782,0.9121) -- (0.8724,0.9159) -- (0.8666,0.9195) -- (0.8608,0.9230) -- (0.8550,0.9265) -- (0.8493,0.9298) -- (0.8435,0.9331) -- (0.8378,0.9363) -- (0.8321,0.9393) -- (0.8264,0.9423) -- (0.8208,0.9452) -- (0.8151,0.9480) -- (0.8095,0.9507) -- (0.8040,0.9533) -- (0.7984,0.9558) -- (0.7929,0.9582) -- (0.7874,0.9606) -- (0.7820,0.9628) -- (0.7766,0.9650) -- (0.7712,0.9671) -- (0.7659,0.9691) -- (0.7616,0.9707) -- (0.7591,0.9715) -- (0.7567,0.9724) -- (0.7542,0.9732) -- (0.7517,0.9741) -- (0.7493,0.9749) -- (0.7468,0.9757) -- (0.7443,0.9765) -- (0.7418,0.9773) -- (0.7393,0.9780) -- (0.7369,0.9788) -- (0.7344,0.9795) -- (0.7319,0.9803) -- (0.7294,0.9810) -- (0.7269,0.9817) -- (0.7244,0.9824) -- (0.7218,0.9831) -- (0.7193,0.9837) -- (0.7168,0.9844) -- (0.7143,0.9850) -- (0.7118,0.9856) -- (0.7092,0.9863) -- (0.7067,0.9869) -- (0.7042,0.9874) -- (0.7016,0.9880) -- (0.6991,0.9886) -- (0.6965,0.9891) -- (0.6940,0.9896) -- (0.6914,0.9902) -- (0.6889,0.9907) -- (0.6863,0.9912) -- (0.6838,0.9917) -- (0.6812,0.9921) -- (0.6787,0.9926) -- (0.6761,0.9930) -- (0.6735,0.9934) -- (0.6710,0.9939) -- (0.6684,0.9943) -- (0.6658,0.9946) -- (0.6632,0.9950) -- (0.6607,0.9954) -- (0.6581,0.9957) -- (0.6555,0.9961) -- (0.6529,0.9964) -- (0.6503,0.9967) -- (0.6478,0.9970) -- (0.6452,0.9972) -- (0.6426,0.9975) -- (0.6400,0.9978) -- (0.6374,0.9980) -- (0.6348,0.9982) -- (0.6322,0.9984) -- (0.6296,0.9986) -- (0.6270,0.9988) -- (0.6244,0.9990) -- (0.6218,0.9992) -- (0.6192,0.9993) -- (0.6166,0.9994) -- (0.6140,0.9995) -- (0.6114,0.9997) -- (0.6088,0.9997) -- (0.6062,0.9998) -- (0.6036,0.9999) -- (0.6010,0.9999) -- (0.5984,1.0000) -- (0.5958,1.0000) -- (0.5932,1.0000) -- cycle}
\newcommand{\figBNiche}{(-0.5928,0.0000) -- (-0.5911,0.0000) -- (-0.5893,0.0000) -- (-0.5876,0.0000) -- (-0.5858,0.0000) -- (-0.5841,0.0001) -- (-0.5824,0.0001) -- (-0.5806,0.0001) -- (-0.5789,0.0002) -- (-0.5772,0.0002) -- (-0.5754,0.0003) -- (-0.5737,0.0004) -- (-0.5720,0.0004) -- (-0.5702,0.0005) -- (-0.5685,0.0006) -- (-0.5668,0.0007) -- (-0.5650,0.0008) -- (-0.5633,0.0009) -- (-0.5616,0.0010) -- (-0.5599,0.0011) -- (-0.5581,0.0012) -- (-0.5564,0.0013) -- (-0.5547,0.0015) -- (-0.5529,0.0016) -- (-0.5512,0.0017) -- (-0.5495,0.0019) -- (-0.5477,0.0020) -- (-0.5460,0.0022) -- (-0.5443,0.0024) -- (-0.5426,0.0025) -- (-0.5408,0.0027) -- (-0.5391,0.0029) -- (-0.5374,0.0031) -- (-0.5357,0.0033) -- (-0.5339,0.0035) -- (-0.5322,0.0037) -- (-0.5305,0.0039) -- (-0.5288,0.0041) -- (-0.5271,0.0043) -- (-0.5253,0.0046) -- (-0.5236,0.0048) -- (-0.5219,0.0050) -- (-0.5202,0.0053) -- (-0.5185,0.0056) -- (-0.5168,0.0058) -- (-0.5150,0.0061) -- (-0.5133,0.0064) -- (-0.5116,0.0066) -- (-0.5099,0.0069) -- (-0.5082,0.0072) -- (-0.5065,0.0075) -- (-0.5048,0.0078) -- (-0.5031,0.0081) -- (-0.5014,0.0084) -- (-0.4997,0.0087) -- (-0.4980,0.0091) -- (-0.4963,0.0094) -- (-0.4946,0.0097) -- (-0.4929,0.0101) -- (-0.4912,0.0104) -- (-0.4895,0.0108) -- (-0.4878,0.0112) -- (-0.4861,0.0115) -- (-0.4844,0.0119) -- (-0.4827,0.0123) -- (-0.4810,0.0127) -- (-0.4793,0.0131) -- (-0.4776,0.0134) -- (-0.4759,0.0138) -- (-0.4742,0.0143) -- (-0.4725,0.0147) -- (-0.4709,0.0151) -- (-0.4692,0.0155) -- (-0.4675,0.0159) -- (-0.4658,0.0164) -- (-0.4641,0.0168) -- (-0.4625,0.0173) -- (-0.4608,0.0177) -- (-0.4591,0.0182) -- (-0.4575,0.0187) -- (-0.4558,0.0191) -- (-0.4541,0.0196) -- (-0.4525,0.0201) -- (-0.4508,0.0206) -- (-0.4491,0.0211) -- (-0.4475,0.0216) -- (-0.4458,0.0221) -- (-0.4441,0.0226) -- (-0.4425,0.0231) -- (-0.4408,0.0236) -- (-0.4392,0.0242) -- (-0.4375,0.0247) -- (-0.4359,0.0253) -- (-0.4342,0.0258) -- (-0.4326,0.0264) -- (-0.4310,0.0269) -- (-0.4293,0.0275) -- (-0.4277,0.0280) -- (-0.4260,0.0286) -- (-0.4244,0.0292) -- (-0.4223,0.0300) -- (-0.4188,0.0312) -- (-0.4154,0.0325) -- (-0.4120,0.0338) -- (-0.4086,0.0352) -- (-0.4053,0.0365) -- (-0.4020,0.0378) -- (-0.3987,0.0392) -- (-0.3955,0.0406) -- (-0.3923,0.0420) -- (-0.3892,0.0434) -- (-0.3861,0.0448) -- (-0.3830,0.0462) -- (-0.3800,0.0476) -- (-0.3770,0.0491) -- (-0.3741,0.0505) -- (-0.3711,0.0520) -- (-0.3683,0.0534) -- (-0.3654,0.0549) -- (-0.3626,0.0564) -- (-0.3598,0.0579) -- (-0.3571,0.0594) -- (-0.3544,0.0609) -- (-0.3517,0.0624) -- (-0.3491,0.0639) -- (-0.3465,0.0654) -- (-0.3439,0.0670) -- (-0.3414,0.0685) -- (-0.3389,0.0701) -- (-0.3365,0.0716) -- (-0.3340,0.0731) -- (-0.3316,0.0747) -- (-0.3293,0.0763) -- (-0.3270,0.0778) -- (-0.3247,0.0794) -- (-0.3224,0.0809) -- (-0.3202,0.0825) -- (-0.3180,0.0841) -- (-0.3158,0.0856) -- (-0.3137,0.0872) -- (-0.3116,0.0888) -- (-0.3095,0.0904) -- (-0.3075,0.0919) -- (-0.3055,0.0935) -- (-0.3035,0.0951) -- (-0.3016,0.0966) -- (-0.2997,0.0982) -- (-0.2978,0.0998) -- (-0.2959,0.1014) -- (-0.2941,0.1029) -- (-0.2923,0.1045) -- (-0.2905,0.1061) -- (-0.2888,0.1076) -- (-0.2871,0.1092) -- (-0.2854,0.1107) -- (-0.2838,0.1123) -- (-0.2821,0.1138) -- (-0.2805,0.1154) -- (-0.2790,0.1169) -- (-0.2774,0.1185) -- (-0.2759,0.1200) -- (-0.2744,0.1215) -- (-0.2730,0.1231) -- (-0.2715,0.1246) -- (-0.2701,0.1261) -- (-0.2687,0.1276) -- (-0.2674,0.1291) -- (-0.2660,0.1306) -- (-0.2647,0.1321) -- (-0.2634,0.1336) -- (-0.2622,0.1351) -- (-0.2609,0.1366) -- (-0.2597,0.1381) -- (-0.2585,0.1395) -- (-0.2574,0.1410) -- (-0.2562,0.1424) -- (-0.2551,0.1439) -- (-0.2540,0.1453) -- (-0.2529,0.1468) -- (-0.2519,0.1482) -- (-0.2508,0.1496) -- (-0.2498,0.1510) -- (-0.2488,0.1524) -- (-0.2479,0.1538) -- (-0.2469,0.1552) -- (-0.2460,0.1566) -- (-0.2451,0.1580) -- (-0.2442,0.1594) -- (-0.2433,0.1607) -- (-0.2425,0.1621) -- (-0.2416,0.1634) -- (-0.2408,0.1647) -- (-0.2400,0.1661) -- (-0.2392,0.1674) -- (-0.2385,0.1687) -- (-0.2377,0.1700) -- (-0.2370,0.1713) -- (-0.2363,0.1726) -- (-0.2356,0.1738) -- (-0.2350,0.1751) -- (-0.2343,0.1764) -- (-0.2337,0.1776) -- (-0.2330,0.1789) -- (-0.2324,0.1801) -- (-0.2318,0.1813) -- (-0.2313,0.1825) -- (-0.2307,0.1837) -- (-0.2302,0.1849) -- (-0.2296,0.1861) -- (-0.2291,0.1873) -- (-0.2286,0.1884) -- (-0.2281,0.1896) -- (-0.2277,0.1908) -- (-0.2272,0.1919) -- (-0.2268,0.1930) -- (-0.2263,0.1941) -- (-0.2259,0.1953) -- (-0.2255,0.1964) -- (-0.2251,0.1975) -- (-0.2247,0.1985) -- (-0.2244,0.1996) -- (-0.2240,0.2007) -- (-0.2237,0.2017) -- (-0.2233,0.2028) -- (-0.2230,0.2038) -- (-0.2227,0.2049) -- (-0.2224,0.2059) -- (-0.2221,0.2069) -- (-0.2218,0.2079) -- (-0.2215,0.2089) -- (-0.2213,0.2099) -- (-0.2210,0.2109) -- (-0.2208,0.2118) -- (-0.2206,0.2128) -- (-0.2203,0.2138) -- (-0.2201,0.2147) -- (-0.2199,0.2156) -- (-0.2197,0.2166) -- (-0.2196,0.2175) -- (-0.2194,0.2184) -- (-0.2192,0.2193) -- (-0.2191,0.2202) -- (-0.2189,0.2211) -- (-0.2188,0.2220) -- (-0.2186,0.2228) -- (-0.2185,0.2237) -- (-0.2184,0.2246) -- (-0.2183,0.2254) -- (-0.2182,0.2263) -- (-0.2181,0.2271) -- (-0.2180,0.2279) -- (-0.2179,0.2287) -- (-0.2178,0.2296) -- (-0.2178,0.2304) -- (-0.2177,0.2312) -- (-0.2177,0.2319) -- (-0.2176,0.2327) -- (-0.2176,0.2335) -- (-0.2175,0.2343) -- (-0.2175,0.2350) -- (-0.2175,0.2358) -- (-0.2175,0.2366) -- (-0.2174,0.2373) -- (-0.2174,0.2380) -- (-0.2174,0.2388) -- (-0.2174,0.2395) -- (-0.2175,0.2402) -- (-0.2175,0.2409) -- (-0.2175,0.2417) -- (-0.2175,0.2424) -- (-0.2175,0.2431) -- (-0.2176,0.2438) -- (-0.2176,0.2445) -- (-0.2177,0.2451) -- (-0.2177,0.2458) -- (-0.2178,0.2465) -- (-0.2178,0.2472) -- (-0.2179,0.2478) -- (-0.2180,0.2485) -- (-0.2180,0.2491) -- (-0.2181,0.2498) -- (-0.2182,0.2504) -- (-0.2183,0.2511) -- (-0.2184,0.2517) -- (-0.2185,0.2524) -- (-0.2186,0.2530) -- (-0.2187,0.2536) -- (-0.2188,0.2543) -- (-0.2189,0.2549) -- (-0.2190,0.2555) -- (-0.2191,0.2561) -- (-0.2192,0.2567) -- (-0.2194,0.2574) -- (-0.2195,0.2580) -- (-0.2196,0.2586) -- (-0.2198,0.2592) -- (-0.2199,0.2598) -- (-0.2201,0.2604) -- (-0.2202,0.2610) -- (-0.2204,0.2616) -- (-0.2212,0.2647) -- (-0.2228,0.2707) -- (-0.2242,0.2767) -- (-0.2255,0.2827) -- (-0.2267,0.2887) -- (-0.2278,0.2946) -- (-0.2289,0.3006) -- (-0.2298,0.3065) -- (-0.2306,0.3124) -- (-0.2313,0.3182) -- (-0.2319,0.3241) -- (-0.2324,0.3299) -- (-0.2329,0.3357) -- (-0.2332,0.3415) -- (-0.2334,0.3472) -- (-0.2336,0.3529) -- (-0.2336,0.3586) -- (-0.2335,0.3642) -- (-0.2334,0.3699) -- (-0.2332,0.3754) -- (-0.2328,0.3810) -- (-0.2324,0.3865) -- (-0.2319,0.3920) -- (-0.2313,0.3974) -- (-0.2306,0.4028) -- (-0.2298,0.4081) -- (-0.2289,0.4134) -- (-0.2280,0.4187) -- (-0.2270,0.4239) -- (-0.2258,0.4291) -- (-0.2246,0.4342) -- (-0.2233,0.4393) -- (-0.2220,0.4443) -- (-0.2205,0.4493) -- (-0.2190,0.4542) -- (-0.2174,0.4591) -- (-0.2157,0.4639) -- (-0.2139,0.4687) -- (-0.2121,0.4734) -- (-0.2102,0.4781) -- (-0.2082,0.4827) -- (-0.2061,0.4872) -- (-0.2040,0.4917) -- (-0.2018,0.4961) -- (-0.1995,0.5005) -- (-0.1972,0.5048) -- (-0.1948,0.5090) -- (-0.1923,0.5132) -- (-0.1898,0.5173) -- (-0.1871,0.5213) -- (-0.1845,0.5253) -- (-0.1817,0.5292) -- (-0.1790,0.5331) -- (-0.1761,0.5368) -- (-0.1732,0.5405) -- (-0.1702,0.5442) -- (-0.1672,0.5477) -- (-0.1641,0.5512) -- (-0.1610,0.5546) -- (-0.1578,0.5580) -- (-0.1545,0.5613) -- (-0.1513,0.5645) -- (-0.1479,0.5676) -- (-0.1445,0.5706) -- (-0.1411,0.5736) -- (-0.1376,0.5765) -- (-0.1341,0.5793) -- (-0.1305,0.5821) -- (-0.1269,0.5848) -- (-0.1233,0.5873) -- (-0.1196,0.5898) -- (-0.1158,0.5923) -- (-0.1121,0.5946) -- (-0.1083,0.5969) -- (-0.1044,0.5991) -- (-0.1006,0.6012) -- (-0.0967,0.6032) -- (-0.0927,0.6051) -- (-0.0888,0.6070) -- (-0.0848,0.6088) -- (-0.0807,0.6105) -- (-0.0767,0.6121) -- (-0.0726,0.6136) -- (-0.0685,0.6151) -- (-0.0644,0.6164) -- (-0.0603,0.6177) -- (-0.0562,0.6189) -- (-0.0520,0.6200) -- (-0.0478,0.6210) -- (-0.0436,0.6219) -- (-0.0394,0.6228) -- (-0.0352,0.6235) -- (-0.0309,0.6242) -- (-0.0267,0.6248) -- (-0.0224,0.6253) -- (-0.0182,0.6257) -- (-0.0139,0.6260) -- (-0.0096,0.6262) -- (-0.0053,0.6264) -- (-0.0011,0.6265) -- (0.0032,0.6264) -- (0.0075,0.6263) -- (0.0118,0.6261) -- (0.0160,0.6259) -- (0.0203,0.6255) -- (0.0246,0.6250) -- (0.0288,0.6245) -- (0.0330,0.6239) -- (0.0373,0.6231) -- (0.0415,0.6223) -- (0.0457,0.6215) -- (0.0499,0.6205) -- (0.0541,0.6194) -- (0.0582,0.6183) -- (0.0624,0.6171) -- (0.0665,0.6157) -- (0.0706,0.6143) -- (0.0747,0.6129) -- (0.0787,0.6113) -- (0.0828,0.6096) -- (0.0868,0.6079) -- (0.0907,0.6061) -- (0.0947,0.6042) -- (0.0986,0.6022) -- (0.1025,0.6001) -- (0.1063,0.5980) -- (0.1102,0.5958) -- (0.1140,0.5935) -- (0.1177,0.5911) -- (0.1214,0.5886) -- (0.1251,0.5861) -- (0.1287,0.5834) -- (0.1323,0.5807) -- (0.1359,0.5779) -- (0.1394,0.5751) -- (0.1428,0.5721) -- (0.1462,0.5691) -- (0.1496,0.5660) -- (0.1529,0.5629) -- (0.1562,0.5596) -- (0.1594,0.5563) -- (0.1626,0.5529) -- (0.1657,0.5495) -- (0.1687,0.5460) -- (0.1717,0.5424) -- (0.1747,0.5387) -- (0.1775,0.5349) -- (0.1804,0.5311) -- (0.1831,0.5273) -- (0.1858,0.5233) -- (0.1885,0.5193) -- (0.1910,0.5152) -- (0.1935,0.5111) -- (0.1960,0.5069) -- (0.1984,0.5026) -- (0.2007,0.4983) -- (0.2029,0.4939) -- (0.2051,0.4895) -- (0.2072,0.4849) -- (0.2092,0.4804) -- (0.2111,0.4757) -- (0.2130,0.4711) -- (0.2148,0.4663) -- (0.2166,0.4615) -- (0.2182,0.4567) -- (0.2198,0.4518) -- (0.2213,0.4468) -- (0.2227,0.4418) -- (0.2240,0.4368) -- (0.2252,0.4317) -- (0.2264,0.4265) -- (0.2275,0.4213) -- (0.2285,0.4161) -- (0.2294,0.4108) -- (0.2302,0.4055) -- (0.2309,0.4001) -- (0.2316,0.3947) -- (0.2322,0.3892) -- (0.2326,0.3837) -- (0.2330,0.3782) -- (0.2333,0.3727) -- (0.2335,0.3671) -- (0.2336,0.3614) -- (0.2336,0.3558) -- (0.2335,0.3501) -- (0.2333,0.3443) -- (0.2330,0.3386) -- (0.2327,0.3328) -- (0.2322,0.3270) -- (0.2316,0.3212) -- (0.2310,0.3153) -- (0.2302,0.3094) -- (0.2293,0.3035) -- (0.2284,0.2976) -- (0.2273,0.2916) -- (0.2261,0.2857) -- (0.2249,0.2797) -- (0.2235,0.2737) -- (0.2220,0.2677) -- (0.2204,0.2617) -- (0.2203,0.2613) -- (0.2201,0.2607) -- (0.2200,0.2601) -- (0.2198,0.2595) -- (0.2197,0.2589) -- (0.2196,0.2583) -- (0.2194,0.2577) -- (0.2193,0.2570) -- (0.2192,0.2564) -- (0.2191,0.2558) -- (0.2189,0.2552) -- (0.2188,0.2546) -- (0.2187,0.2540) -- (0.2186,0.2533) -- (0.2185,0.2527) -- (0.2184,0.2521) -- (0.2183,0.2514) -- (0.2182,0.2508) -- (0.2181,0.2501) -- (0.2181,0.2495) -- (0.2180,0.2488) -- (0.2179,0.2482) -- (0.2179,0.2475) -- (0.2178,0.2468) -- (0.2177,0.2462) -- (0.2177,0.2455) -- (0.2176,0.2448) -- (0.2176,0.2441) -- (0.2176,0.2434) -- (0.2175,0.2427) -- (0.2175,0.2420) -- (0.2175,0.2413) -- (0.2175,0.2406) -- (0.2174,0.2399) -- (0.2174,0.2391) -- (0.2174,0.2384) -- (0.2174,0.2377) -- (0.2175,0.2369) -- (0.2175,0.2362) -- (0.2175,0.2354) -- (0.2175,0.2347) -- (0.2176,0.2339) -- (0.2176,0.2331) -- (0.2176,0.2323) -- (0.2177,0.2316) -- (0.2177,0.2308) -- (0.2178,0.2300) -- (0.2179,0.2291) -- (0.2180,0.2283) -- (0.2180,0.2275) -- (0.2181,0.2267) -- (0.2182,0.2258) -- (0.2183,0.2250) -- (0.2185,0.2241) -- (0.2186,0.2233) -- (0.2187,0.2224) -- (0.2188,0.2215) -- (0.2190,0.2207) -- (0.2191,0.2198) -- (0.2193,0.2189) -- (0.2195,0.2180) -- (0.2197,0.2170) -- (0.2198,0.2161) -- (0.2200,0.2152) -- (0.2202,0.2142) -- (0.2205,0.2133) -- (0.2207,0.2123) -- (0.2209,0.2114) -- (0.2212,0.2104) -- (0.2214,0.2094) -- (0.2217,0.2084) -- (0.2220,0.2074) -- (0.2222,0.2064) -- (0.2225,0.2054) -- (0.2228,0.2044) -- (0.2232,0.2033) -- (0.2235,0.2023) -- (0.2238,0.2012) -- (0.2242,0.2002) -- (0.2245,0.1991) -- (0.2249,0.1980) -- (0.2253,0.1969) -- (0.2257,0.1958) -- (0.2261,0.1947) -- (0.2265,0.1936) -- (0.2270,0.1925) -- (0.2274,0.1913) -- (0.2279,0.1902) -- (0.2284,0.1890) -- (0.2289,0.1879) -- (0.2294,0.1867) -- (0.2299,0.1855) -- (0.2304,0.1843) -- (0.2310,0.1831) -- (0.2316,0.1819) -- (0.2321,0.1807) -- (0.2327,0.1795) -- (0.2334,0.1782) -- (0.2340,0.1770) -- (0.2346,0.1757) -- (0.2353,0.1745) -- (0.2360,0.1732) -- (0.2367,0.1719) -- (0.2374,0.1706) -- (0.2381,0.1693) -- (0.2389,0.1680) -- (0.2396,0.1667) -- (0.2404,0.1654) -- (0.2412,0.1641) -- (0.2420,0.1627) -- (0.2429,0.1614) -- (0.2437,0.1600) -- (0.2446,0.1587) -- (0.2455,0.1573) -- (0.2464,0.1559) -- (0.2474,0.1545) -- (0.2483,0.1531) -- (0.2493,0.1517) -- (0.2503,0.1503) -- (0.2514,0.1489) -- (0.2524,0.1475) -- (0.2535,0.1461) -- (0.2546,0.1446) -- (0.2557,0.1432) -- (0.2568,0.1417) -- (0.2580,0.1403) -- (0.2591,0.1388) -- (0.2603,0.1373) -- (0.2616,0.1358) -- (0.2628,0.1344) -- (0.2641,0.1329) -- (0.2654,0.1314) -- (0.2667,0.1299) -- (0.2681,0.1284) -- (0.2694,0.1269) -- (0.2708,0.1253) -- (0.2722,0.1238) -- (0.2737,0.1223) -- (0.2752,0.1208) -- (0.2767,0.1192) -- (0.2782,0.1177) -- (0.2798,0.1162) -- (0.2813,0.1146) -- (0.2830,0.1131) -- (0.2846,0.1115) -- (0.2863,0.1100) -- (0.2880,0.1084) -- (0.2897,0.1068) -- (0.2914,0.1053) -- (0.2932,0.1037) -- (0.2950,0.1021) -- (0.2969,0.1006) -- (0.2987,0.0990) -- (0.3006,0.0974) -- (0.3025,0.0959) -- (0.3045,0.0943) -- (0.3065,0.0927) -- (0.3085,0.0911) -- (0.3106,0.0896) -- (0.3127,0.0880) -- (0.3148,0.0864) -- (0.3169,0.0849) -- (0.3191,0.0833) -- (0.3213,0.0817) -- (0.3235,0.0802) -- (0.3258,0.0786) -- (0.3281,0.0770) -- (0.3305,0.0755) -- (0.3328,0.0739) -- (0.3352,0.0724) -- (0.3377,0.0708) -- (0.3402,0.0693) -- (0.3427,0.0677) -- (0.3452,0.0662) -- (0.3478,0.0647) -- (0.3504,0.0632) -- (0.3531,0.0617) -- (0.3557,0.0601) -- (0.3585,0.0586) -- (0.3612,0.0571) -- (0.3640,0.0557) -- (0.3668,0.0542) -- (0.3697,0.0527) -- (0.3726,0.0512) -- (0.3755,0.0498) -- (0.3785,0.0483) -- (0.3815,0.0469) -- (0.3846,0.0455) -- (0.3876,0.0441) -- (0.3908,0.0427) -- (0.3939,0.0413) -- (0.3971,0.0399) -- (0.4004,0.0385) -- (0.4036,0.0372) -- (0.4069,0.0358) -- (0.4103,0.0345) -- (0.4137,0.0332) -- (0.4171,0.0319) -- (0.4206,0.0306) -- (0.4236,0.0295) -- (0.4252,0.0289) -- (0.4269,0.0283) -- (0.4285,0.0278) -- (0.4301,0.0272) -- (0.4318,0.0266) -- (0.4334,0.0261) -- (0.4351,0.0255) -- (0.4367,0.0250) -- (0.4384,0.0244) -- (0.4400,0.0239) -- (0.4417,0.0234) -- (0.4433,0.0229) -- (0.4450,0.0223) -- (0.4466,0.0218) -- (0.4483,0.0213) -- (0.4500,0.0208) -- (0.4516,0.0203) -- (0.4533,0.0199) -- (0.4550,0.0194) -- (0.4566,0.0189) -- (0.4583,0.0184) -- (0.4600,0.0180) -- (0.4616,0.0175) -- (0.4633,0.0171) -- (0.4650,0.0166) -- (0.4667,0.0162) -- (0.4683,0.0157) -- (0.4700,0.0153) -- (0.4717,0.0149) -- (0.4734,0.0145) -- (0.4751,0.0141) -- (0.4768,0.0136) -- (0.4785,0.0132) -- (0.4801,0.0129) -- (0.4818,0.0125) -- (0.4835,0.0121) -- (0.4852,0.0117) -- (0.4869,0.0113) -- (0.4886,0.0110) -- (0.4903,0.0106) -- (0.4920,0.0103) -- (0.4937,0.0099) -- (0.4954,0.0096) -- (0.4971,0.0092) -- (0.4988,0.0089) -- (0.5005,0.0086) -- (0.5022,0.0083) -- (0.5039,0.0080) -- (0.5056,0.0077) -- (0.5073,0.0074) -- (0.5091,0.0071) -- (0.5108,0.0068) -- (0.5125,0.0065) -- (0.5142,0.0062) -- (0.5159,0.0059) -- (0.5176,0.0057) -- (0.5193,0.0054) -- (0.5210,0.0052) -- (0.5228,0.0049) -- (0.5245,0.0047) -- (0.5262,0.0045) -- (0.5279,0.0042) -- (0.5296,0.0040) -- (0.5314,0.0038) -- (0.5331,0.0036) -- (0.5348,0.0034) -- (0.5365,0.0032) -- (0.5383,0.0030) -- (0.5400,0.0028) -- (0.5417,0.0026) -- (0.5434,0.0024) -- (0.5452,0.0023) -- (0.5469,0.0021) -- (0.5486,0.0020) -- (0.5503,0.0018) -- (0.5521,0.0017) -- (0.5538,0.0015) -- (0.5555,0.0014) -- (0.5573,0.0013) -- (0.5590,0.0011) -- (0.5607,0.0010) -- (0.5624,0.0009) -- (0.5642,0.0008) -- (0.5659,0.0007) -- (0.5676,0.0006) -- (0.5694,0.0005) -- (0.5711,0.0005) -- (0.5728,0.0004) -- (0.5746,0.0003) -- (0.5763,0.0003) -- (0.5780,0.0002) -- (0.5798,0.0002) -- (0.5815,0.0001) -- (0.5832,0.0001) -- (0.5850,0.0001) -- (0.5867,0.0000) -- (0.5884,0.0000) -- (0.5902,0.0000) -- (0.5919,0.0000)}
\newcommand{\figBDtail}{(-0.5928,0.0000) -- (-0.5911,0.0000) -- (-0.5893,0.0000) -- (-0.5876,0.0000) -- (-0.5858,0.0000) -- (-0.5841,0.0001) -- (-0.5824,0.0001) -- (-0.5806,0.0001) -- (-0.5789,0.0002) -- (-0.5772,0.0002) -- (-0.5754,0.0003) -- (-0.5737,0.0004) -- (-0.5720,0.0004) -- (-0.5702,0.0005) -- (-0.5685,0.0006) -- (-0.5668,0.0007) -- (-0.5650,0.0008) -- (-0.5633,0.0009) -- (-0.5616,0.0010) -- (-0.5599,0.0011) -- (-0.5581,0.0012) -- (-0.5564,0.0013) -- (-0.5547,0.0015) -- (-0.5529,0.0016) -- (-0.5512,0.0017) -- (-0.5495,0.0019) -- (-0.5477,0.0020) -- (-0.5460,0.0022) -- (-0.5443,0.0024) -- (-0.5426,0.0025) -- (-0.5408,0.0027) -- (-0.5391,0.0029) -- (-0.5374,0.0031) -- (-0.5357,0.0033) -- (-0.5339,0.0035) -- (-0.5322,0.0037) -- (-0.5305,0.0039) -- (-0.5288,0.0041) -- (-0.5271,0.0043) -- (-0.5253,0.0046) -- (-0.5236,0.0048) -- (-0.5219,0.0050) -- (-0.5202,0.0053) -- (-0.5185,0.0056) -- (-0.5168,0.0058) -- (-0.5150,0.0061) -- (-0.5133,0.0064) -- (-0.5116,0.0066) -- (-0.5099,0.0069) -- (-0.5082,0.0072) -- (-0.5065,0.0075) -- (-0.5048,0.0078) -- (-0.5031,0.0081) -- (-0.5014,0.0084) -- (-0.4997,0.0087) -- (-0.4980,0.0091) -- (-0.4963,0.0094) -- (-0.4946,0.0097) -- (-0.4929,0.0101) -- (-0.4912,0.0104) -- (-0.4895,0.0108) -- (-0.4878,0.0112) -- (-0.4861,0.0115) -- (-0.4844,0.0119) -- (-0.4827,0.0123) -- (-0.4810,0.0127) -- (-0.4793,0.0131) -- (-0.4776,0.0134) -- (-0.4759,0.0138) -- (-0.4742,0.0143) -- (-0.4725,0.0147) -- (-0.4709,0.0151) -- (-0.4692,0.0155) -- (-0.4675,0.0159) -- (-0.4658,0.0164) -- (-0.4641,0.0168) -- (-0.4625,0.0173) -- (-0.4608,0.0177) -- (-0.4591,0.0182) -- (-0.4575,0.0187) -- (-0.4558,0.0191) -- (-0.4541,0.0196) -- (-0.4525,0.0201) -- (-0.4508,0.0206) -- (-0.4491,0.0211) -- (-0.4475,0.0216) -- (-0.4458,0.0221) -- (-0.4441,0.0226) -- (-0.4425,0.0231) -- (-0.4408,0.0236) -- (-0.4392,0.0242) -- (-0.4375,0.0247) -- (-0.4359,0.0253) -- (-0.4342,0.0258) -- (-0.4326,0.0264) -- (-0.4310,0.0269) -- (-0.4293,0.0275) -- (-0.4277,0.0280) -- (-0.4260,0.0286) -- (-0.4244,0.0292) -- (-0.4223,0.0300) -- (-0.4188,0.0312) -- (-0.4154,0.0325) -- (-0.4120,0.0338) -- (-0.4086,0.0352) -- (-0.4053,0.0365) -- (-0.4020,0.0378) -- (-0.3987,0.0392) -- (-0.3955,0.0406) -- (-0.3923,0.0420) -- (-0.3892,0.0434) -- (-0.3861,0.0448) -- (-0.3830,0.0462) -- (-0.3800,0.0476) -- (-0.3770,0.0491) -- (-0.3741,0.0505) -- (-0.3711,0.0520) -- (-0.3683,0.0534) -- (-0.3654,0.0549) -- (-0.3626,0.0564) -- (-0.3598,0.0579) -- (-0.3571,0.0594) -- (-0.3544,0.0609) -- (-0.3517,0.0624) -- (-0.3491,0.0639) -- (-0.3465,0.0654) -- (-0.3439,0.0670) -- (-0.3414,0.0685) -- (-0.3389,0.0701) -- (-0.3365,0.0716) -- (-0.3340,0.0731) -- (-0.3316,0.0747) -- (-0.3293,0.0763) -- (-0.3270,0.0778) -- (-0.3247,0.0794) -- (-0.3224,0.0809) -- (-0.3202,0.0825) -- (-0.3180,0.0841) -- (-0.3158,0.0856) -- (-0.3137,0.0872) -- (-0.3116,0.0888) -- (-0.3095,0.0904) -- (-0.3075,0.0919) -- (-0.3055,0.0935) -- (-0.3035,0.0951) -- (-0.3016,0.0966) -- (-0.2997,0.0982) -- (-0.2978,0.0998) -- (-0.2959,0.1014) -- (-0.2941,0.1029) -- (-0.2923,0.1045) -- (-0.2905,0.1061) -- (-0.2888,0.1076) -- (-0.2871,0.1092) -- (-0.2854,0.1107) -- (-0.2838,0.1123) -- (-0.2821,0.1138) -- (-0.2805,0.1154) -- (-0.2790,0.1169) -- (-0.2774,0.1185) -- (-0.2759,0.1200) -- (-0.2744,0.1215) -- (-0.2730,0.1231) -- (-0.2715,0.1246) -- (-0.2701,0.1261) -- (-0.2687,0.1276) -- (-0.2674,0.1291) -- (-0.2660,0.1306) -- (-0.2647,0.1321) -- (-0.2634,0.1336) -- (-0.2622,0.1351) -- (-0.2609,0.1366) -- (-0.2597,0.1381) -- (-0.2585,0.1395) -- (-0.2574,0.1410) -- (-0.2562,0.1424) -- (-0.2551,0.1439) -- (-0.2540,0.1453) -- (-0.2529,0.1468) -- (-0.2519,0.1482) -- (-0.2508,0.1496) -- (-0.2498,0.1510) -- (-0.2488,0.1524) -- (-0.2479,0.1538) -- (-0.2469,0.1552) -- (-0.2460,0.1566) -- (-0.2451,0.1580) -- (-0.2442,0.1594) -- (-0.2433,0.1607) -- (-0.2425,0.1621) -- (-0.2416,0.1634) -- (-0.2408,0.1647) -- (-0.2400,0.1661) -- (-0.2392,0.1674) -- (-0.2385,0.1687) -- (-0.2377,0.1700) -- (-0.2370,0.1713) -- (-0.2363,0.1726) -- (-0.2356,0.1738) -- (-0.2350,0.1751) -- (-0.2343,0.1764) -- (-0.2337,0.1776) -- (-0.2330,0.1789) -- (-0.2324,0.1801) -- (-0.2318,0.1813) -- (-0.2313,0.1825) -- (-0.2307,0.1837) -- (-0.2302,0.1849) -- (-0.2296,0.1861) -- (-0.2291,0.1873) -- (-0.2286,0.1884) -- (-0.2281,0.1896) -- (-0.2277,0.1908) -- (-0.2272,0.1919) -- (-0.2268,0.1930) -- (-0.2263,0.1941) -- (-0.2259,0.1953) -- (-0.2255,0.1964) -- (-0.2251,0.1975) -- (-0.2247,0.1985) -- (-0.2244,0.1996) -- (-0.2240,0.2007) -- (-0.2237,0.2017) -- (-0.2233,0.2028) -- (-0.2230,0.2038) -- (-0.2227,0.2049) -- (-0.2224,0.2059) -- (-0.2221,0.2069) -- (-0.2218,0.2079) -- (-0.2215,0.2089) -- (-0.2213,0.2099) -- (-0.2210,0.2109) -- (-0.2208,0.2118) -- (-0.2206,0.2128) -- (-0.2203,0.2138) -- (-0.2201,0.2147) -- (-0.2199,0.2156) -- (-0.2197,0.2166) -- (-0.2196,0.2175) -- (-0.2194,0.2184) -- (-0.2192,0.2193) -- (-0.2191,0.2202) -- (-0.2189,0.2211) -- (-0.2188,0.2220) -- (-0.2186,0.2228) -- (-0.2185,0.2237) -- (-0.2184,0.2246) -- (-0.2183,0.2254) -- (-0.2182,0.2263) -- (-0.2181,0.2271) -- (-0.2180,0.2279) -- (-0.2179,0.2287) -- (-0.2178,0.2296) -- (-0.2178,0.2304) -- (-0.2177,0.2312) -- (-0.2177,0.2319) -- (-0.2176,0.2327) -- (-0.2176,0.2335) -- (-0.2175,0.2343) -- (-0.2175,0.2350) -- (-0.2175,0.2358) -- (-0.2175,0.2366) -- (-0.2174,0.2373) -- (-0.2174,0.2380) -- (-0.2174,0.2388) -- (-0.2174,0.2395) -- (-0.2175,0.2402) -- (-0.2175,0.2409) -- (-0.2175,0.2417) -- (-0.2175,0.2424) -- (-0.2175,0.2431) -- (-0.2176,0.2438) -- (-0.2176,0.2445) -- (-0.2177,0.2451) -- (-0.2177,0.2458) -- (-0.2178,0.2465) -- (-0.2178,0.2472) -- (-0.2179,0.2478) -- (-0.2180,0.2485) -- (-0.2180,0.2491) -- (-0.2181,0.2498) -- (-0.2182,0.2504) -- (-0.2183,0.2511) -- (-0.2184,0.2517) -- (-0.2185,0.2524) -- (-0.2186,0.2530) -- (-0.2187,0.2536) -- (-0.2188,0.2543) -- (-0.2189,0.2549) -- (-0.2190,0.2555) -- (-0.2191,0.2561) -- (-0.2192,0.2567) -- (-0.2194,0.2574) -- (-0.2195,0.2580) -- (-0.2196,0.2586) -- (-0.2198,0.2592) -- (-0.2199,0.2598) -- (-0.2201,0.2604) -- (-0.2202,0.2610) -- (-0.2204,0.2616)}
\newcommand{\figBBtail}{(0.2204,0.2617) -- (0.2203,0.2611) -- (0.2201,0.2605) -- (0.2200,0.2599) -- (0.2198,0.2593) -- (0.2197,0.2587) -- (0.2195,0.2581) -- (0.2194,0.2575) -- (0.2193,0.2569) -- (0.2191,0.2563) -- (0.2190,0.2557) -- (0.2189,0.2550) -- (0.2188,0.2544) -- (0.2187,0.2538) -- (0.2186,0.2532) -- (0.2185,0.2525) -- (0.2184,0.2519) -- (0.2183,0.2513) -- (0.2182,0.2506) -- (0.2181,0.2500) -- (0.2180,0.2493) -- (0.2180,0.2487) -- (0.2179,0.2480) -- (0.2178,0.2473) -- (0.2178,0.2467) -- (0.2177,0.2460) -- (0.2177,0.2453) -- (0.2176,0.2446) -- (0.2176,0.2439) -- (0.2176,0.2432) -- (0.2175,0.2425) -- (0.2175,0.2418) -- (0.2175,0.2411) -- (0.2175,0.2404) -- (0.2174,0.2397) -- (0.2174,0.2390) -- (0.2174,0.2382) -- (0.2174,0.2375) -- (0.2175,0.2367) -- (0.2175,0.2360) -- (0.2175,0.2352) -- (0.2175,0.2345) -- (0.2176,0.2337) -- (0.2176,0.2329) -- (0.2176,0.2321) -- (0.2177,0.2314) -- (0.2178,0.2306) -- (0.2178,0.2298) -- (0.2179,0.2289) -- (0.2180,0.2281) -- (0.2181,0.2273) -- (0.2182,0.2265) -- (0.2183,0.2256) -- (0.2184,0.2248) -- (0.2185,0.2239) -- (0.2186,0.2231) -- (0.2187,0.2222) -- (0.2189,0.2213) -- (0.2190,0.2204) -- (0.2192,0.2195) -- (0.2193,0.2186) -- (0.2195,0.2177) -- (0.2197,0.2168) -- (0.2199,0.2159) -- (0.2201,0.2149) -- (0.2203,0.2140) -- (0.2205,0.2131) -- (0.2207,0.2121) -- (0.2210,0.2111) -- (0.2212,0.2101) -- (0.2215,0.2092) -- (0.2217,0.2082) -- (0.2220,0.2072) -- (0.2223,0.2061) -- (0.2226,0.2051) -- (0.2229,0.2041) -- (0.2232,0.2031) -- (0.2236,0.2020) -- (0.2239,0.2010) -- (0.2243,0.1999) -- (0.2246,0.1988) -- (0.2250,0.1977) -- (0.2254,0.1966) -- (0.2258,0.1955) -- (0.2262,0.1944) -- (0.2266,0.1933) -- (0.2271,0.1922) -- (0.2275,0.1910) -- (0.2280,0.1899) -- (0.2285,0.1887) -- (0.2290,0.1876) -- (0.2295,0.1864) -- (0.2300,0.1852) -- (0.2306,0.1840) -- (0.2311,0.1828) -- (0.2317,0.1816) -- (0.2323,0.1804) -- (0.2329,0.1792) -- (0.2335,0.1779) -- (0.2341,0.1767) -- (0.2348,0.1754) -- (0.2355,0.1742) -- (0.2361,0.1729) -- (0.2368,0.1716) -- (0.2376,0.1703) -- (0.2383,0.1690) -- (0.2391,0.1677) -- (0.2398,0.1664) -- (0.2406,0.1651) -- (0.2414,0.1637) -- (0.2423,0.1624) -- (0.2431,0.1610) -- (0.2440,0.1597) -- (0.2448,0.1583) -- (0.2458,0.1570) -- (0.2467,0.1556) -- (0.2476,0.1542) -- (0.2486,0.1528) -- (0.2496,0.1514) -- (0.2506,0.1500) -- (0.2516,0.1486) -- (0.2527,0.1471) -- (0.2537,0.1457) -- (0.2548,0.1443) -- (0.2559,0.1428) -- (0.2571,0.1414) -- (0.2582,0.1399) -- (0.2594,0.1384) -- (0.2606,0.1370) -- (0.2619,0.1355) -- (0.2631,0.1340) -- (0.2644,0.1325) -- (0.2657,0.1310) -- (0.2670,0.1295) -- (0.2684,0.1280) -- (0.2698,0.1265) -- (0.2712,0.1250) -- (0.2726,0.1234) -- (0.2741,0.1219) -- (0.2755,0.1204) -- (0.2771,0.1189) -- (0.2786,0.1173) -- (0.2802,0.1158) -- (0.2817,0.1142) -- (0.2834,0.1127) -- (0.2850,0.1111) -- (0.2867,0.1096) -- (0.2884,0.1080) -- (0.2901,0.1064) -- (0.2919,0.1049) -- (0.2937,0.1033) -- (0.2955,0.1017) -- (0.2973,0.1002) -- (0.2992,0.0986) -- (0.3011,0.0970) -- (0.3030,0.0955) -- (0.3050,0.0939) -- (0.3070,0.0923) -- (0.3090,0.0907) -- (0.3111,0.0892) -- (0.3132,0.0876) -- (0.3153,0.0860) -- (0.3175,0.0845) -- (0.3196,0.0829) -- (0.3219,0.0813) -- (0.3241,0.0798) -- (0.3264,0.0782) -- (0.3287,0.0766) -- (0.3311,0.0751) -- (0.3334,0.0735) -- (0.3359,0.0720) -- (0.3383,0.0704) -- (0.3408,0.0689) -- (0.3433,0.0674) -- (0.3459,0.0658) -- (0.3485,0.0643) -- (0.3511,0.0628) -- (0.3537,0.0613) -- (0.3564,0.0598) -- (0.3592,0.0583) -- (0.3619,0.0568) -- (0.3647,0.0553) -- (0.3676,0.0538) -- (0.3704,0.0523) -- (0.3733,0.0509) -- (0.3763,0.0494) -- (0.3793,0.0480) -- (0.3823,0.0465) -- (0.3853,0.0451) -- (0.3884,0.0437) -- (0.3916,0.0423) -- (0.3947,0.0409) -- (0.3979,0.0395) -- (0.4012,0.0382) -- (0.4045,0.0368) -- (0.4078,0.0355) -- (0.4111,0.0342) -- (0.4145,0.0329) -- (0.4180,0.0316) -- (0.4214,0.0303) -- (0.4240,0.0293) -- (0.4256,0.0288) -- (0.4273,0.0282) -- (0.4289,0.0276) -- (0.4305,0.0271) -- (0.4322,0.0265) -- (0.4338,0.0259) -- (0.4355,0.0254) -- (0.4371,0.0248) -- (0.4388,0.0243) -- (0.4404,0.0238) -- (0.4421,0.0233) -- (0.4437,0.0227) -- (0.4454,0.0222) -- (0.4471,0.0217) -- (0.4487,0.0212) -- (0.4504,0.0207) -- (0.4520,0.0202) -- (0.4537,0.0197) -- (0.4554,0.0193) -- (0.4570,0.0188) -- (0.4587,0.0183) -- (0.4604,0.0178) -- (0.4621,0.0174) -- (0.4637,0.0169) -- (0.4654,0.0165) -- (0.4671,0.0161) -- (0.4688,0.0156) -- (0.4704,0.0152) -- (0.4721,0.0148) -- (0.4738,0.0144) -- (0.4755,0.0140) -- (0.4772,0.0135) -- (0.4789,0.0131) -- (0.4806,0.0128) -- (0.4823,0.0124) -- (0.4839,0.0120) -- (0.4856,0.0116) -- (0.4873,0.0112) -- (0.4890,0.0109) -- (0.4907,0.0105) -- (0.4924,0.0102) -- (0.4941,0.0098) -- (0.4958,0.0095) -- (0.4975,0.0092) -- (0.4992,0.0088) -- (0.5009,0.0085) -- (0.5026,0.0082) -- (0.5044,0.0079) -- (0.5061,0.0076) -- (0.5078,0.0073) -- (0.5095,0.0070) -- (0.5112,0.0067) -- (0.5129,0.0064) -- (0.5146,0.0061) -- (0.5163,0.0059) -- (0.5180,0.0056) -- (0.5198,0.0054) -- (0.5215,0.0051) -- (0.5232,0.0049) -- (0.5249,0.0046) -- (0.5266,0.0044) -- (0.5283,0.0042) -- (0.5301,0.0039) -- (0.5318,0.0037) -- (0.5335,0.0035) -- (0.5352,0.0033) -- (0.5370,0.0031) -- (0.5387,0.0029) -- (0.5404,0.0028) -- (0.5421,0.0026) -- (0.5439,0.0024) -- (0.5456,0.0022) -- (0.5473,0.0021) -- (0.5490,0.0019) -- (0.5508,0.0018) -- (0.5525,0.0016) -- (0.5542,0.0015) -- (0.5560,0.0014) -- (0.5577,0.0012) -- (0.5594,0.0011) -- (0.5611,0.0010) -- (0.5629,0.0009) -- (0.5646,0.0008) -- (0.5663,0.0007) -- (0.5681,0.0006) -- (0.5698,0.0005) -- (0.5715,0.0005) -- (0.5733,0.0004) -- (0.5750,0.0003) -- (0.5767,0.0003) -- (0.5785,0.0002) -- (0.5802,0.0002) -- (0.5819,0.0001) -- (0.5837,0.0001) -- (0.5854,0.0001) -- (0.5871,0.0000) -- (0.5889,0.0000) -- (0.5906,0.0000) -- (0.5924,0.0000)}
\newcommand{\figBCore}{(0.2204,0.2617) -- (0.2220,0.2677) -- (0.2235,0.2737) -- (0.2249,0.2797) -- (0.2261,0.2857) -- (0.2273,0.2916) -- (0.2284,0.2976) -- (0.2293,0.3035) -- (0.2302,0.3094) -- (0.2310,0.3153) -- (0.2316,0.3212) -- (0.2322,0.3270) -- (0.2327,0.3328) -- (0.2330,0.3386) -- (0.2333,0.3443) -- (0.2335,0.3501) -- (0.2336,0.3558) -- (0.2336,0.3614) -- (0.2335,0.3671) -- (0.2333,0.3727) -- (0.2330,0.3782) -- (0.2326,0.3837) -- (0.2322,0.3892) -- (0.2316,0.3947) -- (0.2309,0.4001) -- (0.2302,0.4055) -- (0.2294,0.4108) -- (0.2285,0.4161) -- (0.2275,0.4213) -- (0.2264,0.4265) -- (0.2252,0.4317) -- (0.2240,0.4368) -- (0.2227,0.4418) -- (0.2213,0.4468) -- (0.2198,0.4518) -- (0.2182,0.4567) -- (0.2166,0.4615) -- (0.2148,0.4663) -- (0.2130,0.4711) -- (0.2111,0.4757) -- (0.2092,0.4804) -- (0.2072,0.4849) -- (0.2051,0.4895) -- (0.2029,0.4939) -- (0.2007,0.4983) -- (0.1984,0.5026) -- (0.1960,0.5069) -- (0.1935,0.5111) -- (0.1910,0.5152) -- (0.1885,0.5193) -- (0.1858,0.5233) -- (0.1831,0.5273) -- (0.1804,0.5311) -- (0.1775,0.5349) -- (0.1747,0.5387) -- (0.1717,0.5424) -- (0.1687,0.5460) -- (0.1657,0.5495) -- (0.1626,0.5529) -- (0.1594,0.5563) -- (0.1562,0.5596) -- (0.1529,0.5629) -- (0.1496,0.5660) -- (0.1462,0.5691) -- (0.1428,0.5721) -- (0.1394,0.5751) -- (0.1359,0.5779) -- (0.1323,0.5807) -- (0.1287,0.5834) -- (0.1251,0.5861) -- (0.1214,0.5886) -- (0.1177,0.5911) -- (0.1140,0.5935) -- (0.1102,0.5958) -- (0.1063,0.5980) -- (0.1025,0.6001) -- (0.0986,0.6022) -- (0.0947,0.6042) -- (0.0907,0.6061) -- (0.0868,0.6079) -- (0.0828,0.6096) -- (0.0787,0.6113) -- (0.0747,0.6129) -- (0.0706,0.6143) -- (0.0665,0.6157) -- (0.0624,0.6171) -- (0.0582,0.6183) -- (0.0541,0.6194) -- (0.0499,0.6205) -- (0.0457,0.6215) -- (0.0415,0.6223) -- (0.0373,0.6231) -- (0.0330,0.6239) -- (0.0288,0.6245) -- (0.0246,0.6250) -- (0.0203,0.6255) -- (0.0160,0.6259) -- (0.0118,0.6261) -- (0.0075,0.6263) -- (0.0032,0.6264) -- (-0.0011,0.6265) -- (-0.0053,0.6264) -- (-0.0096,0.6262) -- (-0.0139,0.6260) -- (-0.0182,0.6257) -- (-0.0224,0.6253) -- (-0.0267,0.6248) -- (-0.0309,0.6242) -- (-0.0352,0.6235) -- (-0.0394,0.6228) -- (-0.0436,0.6219) -- (-0.0478,0.6210) -- (-0.0520,0.6200) -- (-0.0562,0.6189) -- (-0.0603,0.6177) -- (-0.0644,0.6164) -- (-0.0685,0.6151) -- (-0.0726,0.6136) -- (-0.0767,0.6121) -- (-0.0807,0.6105) -- (-0.0848,0.6088) -- (-0.0888,0.6070) -- (-0.0927,0.6051) -- (-0.0967,0.6032) -- (-0.1006,0.6012) -- (-0.1044,0.5991) -- (-0.1083,0.5969) -- (-0.1121,0.5946) -- (-0.1158,0.5923) -- (-0.1196,0.5898) -- (-0.1233,0.5873) -- (-0.1269,0.5848) -- (-0.1305,0.5821) -- (-0.1341,0.5793) -- (-0.1376,0.5765) -- (-0.1411,0.5736) -- (-0.1445,0.5706) -- (-0.1479,0.5676) -- (-0.1513,0.5645) -- (-0.1545,0.5613) -- (-0.1578,0.5580) -- (-0.1610,0.5546) -- (-0.1641,0.5512) -- (-0.1672,0.5477) -- (-0.1702,0.5442) -- (-0.1732,0.5405) -- (-0.1761,0.5368) -- (-0.1790,0.5331) -- (-0.1817,0.5292) -- (-0.1845,0.5253) -- (-0.1871,0.5213) -- (-0.1898,0.5173) -- (-0.1923,0.5132) -- (-0.1948,0.5090) -- (-0.1972,0.5048) -- (-0.1995,0.5005) -- (-0.2018,0.4961) -- (-0.2040,0.4917) -- (-0.2061,0.4872) -- (-0.2082,0.4827) -- (-0.2102,0.4781) -- (-0.2121,0.4734) -- (-0.2139,0.4687) -- (-0.2157,0.4639) -- (-0.2174,0.4591) -- (-0.2190,0.4542) -- (-0.2205,0.4493) -- (-0.2220,0.4443) -- (-0.2233,0.4393) -- (-0.2246,0.4342) -- (-0.2258,0.4291) -- (-0.2270,0.4239) -- (-0.2280,0.4187) -- (-0.2289,0.4134) -- (-0.2298,0.4081) -- (-0.2306,0.4028) -- (-0.2313,0.3974) -- (-0.2319,0.3920) -- (-0.2324,0.3865) -- (-0.2328,0.3810) -- (-0.2332,0.3754) -- (-0.2334,0.3699) -- (-0.2335,0.3642) -- (-0.2336,0.3586) -- (-0.2336,0.3529) -- (-0.2334,0.3472) -- (-0.2332,0.3415) -- (-0.2329,0.3357) -- (-0.2324,0.3299) -- (-0.2319,0.3241) -- (-0.2313,0.3182) -- (-0.2306,0.3124) -- (-0.2298,0.3065) -- (-0.2289,0.3006) -- (-0.2278,0.2946) -- (-0.2267,0.2887) -- (-0.2255,0.2827) -- (-0.2242,0.2767) -- (-0.2228,0.2707) -- (-0.2212,0.2647)}
\newcommand{\figBQ}{(-0.0352,0.0000) -- (-0.0309,0.0019) -- (-0.0266,0.0039) -- (-0.0224,0.0059) -- (-0.0182,0.0079) -- (-0.0140,0.0100) -- (-0.0099,0.0120) -- (-0.0058,0.0141) -- (-0.0017,0.0162) -- (0.0023,0.0183) -- (0.0064,0.0205) -- (0.0103,0.0227) -- (0.0143,0.0249) -- (0.0182,0.0271) -- (0.0220,0.0293) -- (0.0259,0.0315) -- (0.0297,0.0338) -- (0.0335,0.0361) -- (0.0372,0.0384) -- (0.0409,0.0407) -- (0.0446,0.0431) -- (0.0482,0.0455) -- (0.0518,0.0478) -- (0.0553,0.0502) -- (0.0589,0.0526) -- (0.0624,0.0551) -- (0.0658,0.0575) -- (0.0692,0.0600) -- (0.0726,0.0625) -- (0.0760,0.0650) -- (0.0793,0.0675) -- (0.0825,0.0700) -- (0.0858,0.0725) -- (0.0890,0.0751) -- (0.0922,0.0777) -- (0.0953,0.0803) -- (0.0984,0.0829) -- (0.1015,0.0855) -- (0.1045,0.0881) -- (0.1075,0.0907) -- (0.1104,0.0934) -- (0.1133,0.0960) -- (0.1162,0.0987) -- (0.1191,0.1014) -- (0.1219,0.1041) -- (0.1246,0.1068) -- (0.1274,0.1095) -- (0.1301,0.1122) -- (0.1327,0.1149) -- (0.1354,0.1177) -- (0.1380,0.1204) -- (0.1405,0.1232) -- (0.1430,0.1260) -- (0.1455,0.1287) -- (0.1479,0.1315) -- (0.1503,0.1343) -- (0.1527,0.1371) -- (0.1550,0.1399) -- (0.1573,0.1427) -- (0.1596,0.1455) -- (0.1618,0.1484) -- (0.1640,0.1512) -- (0.1661,0.1540) -- (0.1683,0.1569) -- (0.1703,0.1597) -- (0.1724,0.1625) -- (0.1744,0.1654) -- (0.1763,0.1682) -- (0.1782,0.1711) -- (0.1801,0.1740) -- (0.1820,0.1768) -- (0.1838,0.1797) -- (0.1856,0.1826) -- (0.1873,0.1854) -- (0.1890,0.1883) -- (0.1907,0.1912) -- (0.1923,0.1940) -- (0.1939,0.1969) -- (0.1955,0.1998) -- (0.1970,0.2027) -- (0.1985,0.2055) -- (0.1999,0.2084) -- (0.2014,0.2113) -- (0.2027,0.2142) -- (0.2041,0.2170) -- (0.2054,0.2199) -- (0.2066,0.2227) -- (0.2079,0.2256) -- (0.2091,0.2285) -- (0.2102,0.2313) -- (0.2113,0.2342) -- (0.2124,0.2370) -- (0.2135,0.2399) -- (0.2145,0.2427) -- (0.2155,0.2455) -- (0.2164,0.2484) -- (0.2173,0.2512) -- (0.2182,0.2540) -- (0.2190,0.2568) -- (0.2198,0.2596) -- (0.2208,0.2632) -- (0.2224,0.2692) -- (0.2238,0.2752) -- (0.2252,0.2812) -- (0.2264,0.2872) -- (0.2276,0.2931) -- (0.2286,0.2991) -- (0.2296,0.3050) -- (0.2304,0.3109) -- (0.2311,0.3168) -- (0.2318,0.3226) -- (0.2323,0.3284) -- (0.2328,0.3342) -- (0.2331,0.3400) -- (0.2334,0.3458) -- (0.2335,0.3515) -- (0.2336,0.3572) -- (0.2336,0.3628) -- (0.2334,0.3685) -- (0.2332,0.3741) -- (0.2329,0.3796) -- (0.2325,0.3851) -- (0.2320,0.3906) -- (0.2314,0.3960) -- (0.2308,0.4014) -- (0.2300,0.4068) -- (0.2292,0.4121) -- (0.2282,0.4174) -- (0.2272,0.4226) -- (0.2261,0.4278) -- (0.2249,0.4330) -- (0.2237,0.4380) -- (0.2223,0.4431) -- (0.2209,0.4481) -- (0.2194,0.4530) -- (0.2178,0.4579) -- (0.2161,0.4627) -- (0.2144,0.4675) -- (0.2126,0.4722) -- (0.2107,0.4769) -- (0.2087,0.4815) -- (0.2067,0.4861) -- (0.2045,0.4906) -- (0.2024,0.4950) -- (0.2001,0.4994) -- (0.1978,0.5037) -- (0.1954,0.5079) -- (0.1929,0.5121) -- (0.1904,0.5163) -- (0.1878,0.5203) -- (0.1851,0.5243) -- (0.1824,0.5282) -- (0.1797,0.5321) -- (0.1768,0.5359) -- (0.1739,0.5396) -- (0.1710,0.5433) -- (0.1680,0.5468) -- (0.1649,0.5504) -- (0.1618,0.5538) -- (0.1586,0.5572) -- (0.1554,0.5605) -- (0.1521,0.5637) -- (0.1488,0.5668) -- (0.1454,0.5699) -- (0.1420,0.5729) -- (0.1385,0.5758) -- (0.1350,0.5786) -- (0.1314,0.5814) -- (0.1278,0.5841) -- (0.1242,0.5867) -- (0.1205,0.5892) -- (0.1168,0.5917) -- (0.1130,0.5940) -- (0.1092,0.5963) -- (0.1054,0.5985) -- (0.1015,0.6007) -- (0.0976,0.6027) -- (0.0937,0.6047) -- (0.0898,0.6066) -- (0.0858,0.6083) -- (0.0818,0.6101) -- (0.0777,0.6117) -- (0.0737,0.6132) -- (0.0696,0.6147) -- (0.0655,0.6161) -- (0.0613,0.6174) -- (0.0572,0.6186) -- (0.0530,0.6197) -- (0.0488,0.6207) -- (0.0447,0.6217) -- (0.0404,0.6225) -- (0.0362,0.6233) -- (0.0320,0.6240) -- (0.0277,0.6246) -- (0.0235,0.6251) -- (0.0192,0.6256) -- (0.0150,0.6259) -- (0.0107,0.6262) -- (0.0064,0.6264) -- (0.0021,0.6264) -- (-0.0021,0.6264) -- (-0.0064,0.6264) -- (-0.0107,0.6262) -- (-0.0150,0.6259) -- (-0.0192,0.6256) -- (-0.0235,0.6251) -- (-0.0277,0.6246) -- (-0.0320,0.6240) -- (-0.0362,0.6233) -- (-0.0404,0.6225) -- (-0.0447,0.6217) -- (-0.0488,0.6207) -- (-0.0530,0.6197) -- (-0.0572,0.6186) -- (-0.0613,0.6174) -- (-0.0655,0.6161) -- (-0.0696,0.6147) -- (-0.0737,0.6132) -- (-0.0777,0.6117) -- (-0.0818,0.6101) -- (-0.0858,0.6083) -- (-0.0898,0.6066) -- (-0.0937,0.6047) -- (-0.0976,0.6027) -- (-0.1015,0.6007) -- (-0.1054,0.5985) -- (-0.1092,0.5963) -- (-0.1130,0.5940) -- (-0.1168,0.5917) -- (-0.1205,0.5892) -- (-0.1242,0.5867) -- (-0.1278,0.5841) -- (-0.1314,0.5814) -- (-0.1350,0.5786) -- (-0.1385,0.5758) -- (-0.1420,0.5729) -- (-0.1454,0.5699) -- (-0.1488,0.5668) -- (-0.1521,0.5637) -- (-0.1554,0.5605) -- (-0.1586,0.5572) -- (-0.1618,0.5538) -- (-0.1649,0.5504) -- (-0.1680,0.5468) -- (-0.1710,0.5433) -- (-0.1739,0.5396) -- (-0.1768,0.5359) -- (-0.1797,0.5321) -- (-0.1824,0.5282) -- (-0.1851,0.5243) -- (-0.1878,0.5203) -- (-0.1904,0.5163) -- (-0.1929,0.5121) -- (-0.1954,0.5079) -- (-0.1978,0.5037) -- (-0.2001,0.4994) -- (-0.2024,0.4950) -- (-0.2045,0.4906) -- (-0.2067,0.4861) -- (-0.2087,0.4815) -- (-0.2107,0.4769) -- (-0.2126,0.4722) -- (-0.2144,0.4675) -- (-0.2161,0.4627) -- (-0.2178,0.4579) -- (-0.2194,0.4530) -- (-0.2209,0.4481) -- (-0.2223,0.4431) -- (-0.2237,0.4380) -- (-0.2249,0.4330) -- (-0.2261,0.4278) -- (-0.2272,0.4226) -- (-0.2282,0.4174) -- (-0.2292,0.4121) -- (-0.2300,0.4068) -- (-0.2308,0.4014) -- (-0.2314,0.3960) -- (-0.2320,0.3906) -- (-0.2325,0.3851) -- (-0.2329,0.3796) -- (-0.2332,0.3741) -- (-0.2334,0.3685) -- (-0.2336,0.3628) -- (-0.2336,0.3572) -- (-0.2335,0.3515) -- (-0.2334,0.3458) -- (-0.2331,0.3400) -- (-0.2328,0.3342) -- (-0.2323,0.3284) -- (-0.2318,0.3226) -- (-0.2311,0.3168) -- (-0.2304,0.3109) -- (-0.2296,0.3050) -- (-0.2286,0.2991) -- (-0.2276,0.2931) -- (-0.2264,0.2872) -- (-0.2252,0.2812) -- (-0.2238,0.2752) -- (-0.2224,0.2692) -- (-0.2208,0.2632) -- (-0.2198,0.2596) -- (-0.2190,0.2568) -- (-0.2182,0.2540) -- (-0.2173,0.2512) -- (-0.2164,0.2484) -- (-0.2155,0.2455) -- (-0.2145,0.2427) -- (-0.2135,0.2399) -- (-0.2124,0.2370) -- (-0.2113,0.2342) -- (-0.2102,0.2313) -- (-0.2091,0.2285) -- (-0.2079,0.2256) -- (-0.2066,0.2227) -- (-0.2054,0.2199) -- (-0.2041,0.2170) -- (-0.2027,0.2142) -- (-0.2014,0.2113) -- (-0.1999,0.2084) -- (-0.1985,0.2055) -- (-0.1970,0.2027) -- (-0.1955,0.1998) -- (-0.1939,0.1969) -- (-0.1923,0.1940) -- (-0.1907,0.1912) -- (-0.1890,0.1883) -- (-0.1873,0.1854) -- (-0.1856,0.1826) -- (-0.1838,0.1797) -- (-0.1820,0.1768) -- (-0.1801,0.1740) -- (-0.1782,0.1711) -- (-0.1763,0.1682) -- (-0.1744,0.1654) -- (-0.1724,0.1625) -- (-0.1703,0.1597) -- (-0.1683,0.1569) -- (-0.1661,0.1540) -- (-0.1640,0.1512) -- (-0.1618,0.1484) -- (-0.1596,0.1455) -- (-0.1573,0.1427) -- (-0.1550,0.1399) -- (-0.1527,0.1371) -- (-0.1503,0.1343) -- (-0.1479,0.1315) -- (-0.1455,0.1287) -- (-0.1430,0.1260) -- (-0.1405,0.1232) -- (-0.1380,0.1204) -- (-0.1354,0.1177) -- (-0.1327,0.1149) -- (-0.1301,0.1122) -- (-0.1274,0.1095) -- (-0.1246,0.1068) -- (-0.1219,0.1041) -- (-0.1191,0.1014) -- (-0.1162,0.0987) -- (-0.1133,0.0960) -- (-0.1104,0.0934) -- (-0.1075,0.0907) -- (-0.1045,0.0881) -- (-0.1015,0.0855) -- (-0.0984,0.0829) -- (-0.0953,0.0803) -- (-0.0922,0.0777) -- (-0.0890,0.0751) -- (-0.0858,0.0725) -- (-0.0825,0.0700) -- (-0.0793,0.0675) -- (-0.0760,0.0650) -- (-0.0726,0.0625) -- (-0.0692,0.0600) -- (-0.0658,0.0575) -- (-0.0624,0.0551) -- (-0.0589,0.0526) -- (-0.0553,0.0502) -- (-0.0518,0.0478) -- (-0.0482,0.0455) -- (-0.0446,0.0431) -- (-0.0409,0.0407) -- (-0.0372,0.0384) -- (-0.0335,0.0361) -- (-0.0297,0.0338) -- (-0.0259,0.0315) -- (-0.0220,0.0293) -- (-0.0182,0.0271) -- (-0.0143,0.0249) -- (-0.0103,0.0227) -- (-0.0064,0.0205) -- (-0.0023,0.0183) -- (0.0017,0.0162) -- (0.0058,0.0141) -- (0.0099,0.0120) -- (0.0140,0.0100) -- (0.0182,0.0079) -- (0.0224,0.0059) -- (0.0266,0.0039) -- (0.0309,0.0019) -- (0.0352,0.0000)}
\newcommand{\figBWedge}{(-0.4873,-0.9876) -- (-0.1402,0.5744) -- (0.9402,-0.6058)}
\newcommand{\figBOuter}{(-1.2637,0.1284) -- (-0.6997,2.6665) -- (1.0559,0.7487)}
\newcommand{\figBCoords}{\coordinate (Bq) at (-0.1402,0.5744); \coordinate (By) at (-0.6997,2.6665); \coordinate (BED) at (-0.2202,0.2142); \coordinate (BEB) at (0.2694,0.1269); \coordinate (BTL) at (-0.5928,1.0000); \coordinate (BTR) at (0.5928,1.0000); \coordinate (BVL) at (-1.1856,0.0000); \coordinate (BVR) at (1.1856,0.0000); \coordinate (BEDz) at (-0.5928,0.0000); \coordinate (BEBz) at (0.5928,0.0000); \coordinate (Btop) at (0.0000,0.6265);}
\newcommand{\figASofa}{(-0.7272,1.0000) -- (-0.7279,1.0000) -- (-0.7285,1.0000) -- (-0.7292,1.0000) -- (-0.7299,1.0000) -- (-0.7306,1.0000) -- (-0.7313,1.0000) -- (-0.7320,1.0000) -- (-0.7327,1.0000) -- (-0.7334,1.0000) -- (-0.7341,1.0000) -- (-0.7348,0.9999) -- (-0.7355,0.9999) -- (-0.7362,0.9999) -- (-0.7369,0.9999) -- (-0.7376,0.9999) -- (-0.7383,0.9999) -- (-0.7390,0.9999) -- (-0.7396,0.9998) -- (-0.7403,0.9998) -- (-0.7410,0.9998) -- (-0.7417,0.9998) -- (-0.7424,0.9998) -- (-0.7431,0.9997) -- (-0.7438,0.9997) -- (-0.7445,0.9997) -- (-0.7452,0.9997) -- (-0.7459,0.9996) -- (-0.7466,0.9996) -- (-0.7473,0.9996) -- (-0.7480,0.9996) -- (-0.7487,0.9995) -- (-0.7493,0.9995) -- (-0.7500,0.9995) -- (-0.7507,0.9994) -- (-0.7514,0.9994) -- (-0.7521,0.9994) -- (-0.7528,0.9993) -- (-0.7535,0.9993) -- (-0.7542,0.9993) -- (-0.7549,0.9992) -- (-0.7556,0.9992) -- (-0.7563,0.9992) -- (-0.7570,0.9991) -- (-0.7577,0.9991) -- (-0.7583,0.9990) -- (-0.7590,0.9990) -- (-0.7597,0.9989) -- (-0.7604,0.9989) -- (-0.7611,0.9988) -- (-0.7618,0.9988) -- (-0.7625,0.9987) -- (-0.7632,0.9987) -- (-0.7639,0.9986) -- (-0.7646,0.9986) -- (-0.7653,0.9985) -- (-0.7660,0.9985) -- (-0.7666,0.9984) -- (-0.7673,0.9984) -- (-0.7680,0.9983) -- (-0.7687,0.9983) -- (-0.7694,0.9982) -- (-0.7701,0.9982) -- (-0.7708,0.9981) -- (-0.7715,0.9980) -- (-0.7722,0.9980) -- (-0.7729,0.9979) -- (-0.7754,0.9977) -- (-0.7798,0.9972) -- (-0.7842,0.9967) -- (-0.7886,0.9962) -- (-0.7931,0.9957) -- (-0.7976,0.9950) -- (-0.8021,0.9944) -- (-0.8067,0.9937) -- (-0.8113,0.9929) -- (-0.8159,0.9922) -- (-0.8205,0.9913) -- (-0.8252,0.9905) -- (-0.8299,0.9895) -- (-0.8346,0.9886) -- (-0.8394,0.9875) -- (-0.8442,0.9865) -- (-0.8490,0.9853) -- (-0.8538,0.9842) -- (-0.8587,0.9830) -- (-0.8636,0.9817) -- (-0.8685,0.9804) -- (-0.8734,0.9790) -- (-0.8783,0.9776) -- (-0.8833,0.9761) -- (-0.8883,0.9746) -- (-0.8933,0.9730) -- (-0.8983,0.9714) -- (-0.9034,0.9697) -- (-0.9085,0.9680) -- (-0.9136,0.9662) -- (-0.9187,0.9643) -- (-0.9238,0.9624) -- (-0.9289,0.9605) -- (-0.9341,0.9585) -- (-0.9392,0.9564) -- (-0.9444,0.9543) -- (-0.9496,0.9521) -- (-0.9548,0.9498) -- (-0.9601,0.9475) -- (-0.9653,0.9452) -- (-0.9705,0.9427) -- (-0.9758,0.9403) -- (-0.9811,0.9377) -- (-0.9863,0.9351) -- (-0.9916,0.9325) -- (-0.9969,0.9298) -- (-1.0022,0.9270) -- (-1.0075,0.9241) -- (-1.0128,0.9212) -- (-1.0181,0.9183) -- (-1.0234,0.9152) -- (-1.0288,0.9122) -- (-1.0341,0.9090) -- (-1.0394,0.9058) -- (-1.0447,0.9025) -- (-1.0501,0.8992) -- (-1.0554,0.8958) -- (-1.0607,0.8923) -- (-1.0661,0.8888) -- (-1.0714,0.8852) -- (-1.0767,0.8816) -- (-1.0820,0.8778) -- (-1.0873,0.8740) -- (-1.0926,0.8702) -- (-1.0979,0.8663) -- (-1.1032,0.8623) -- (-1.1085,0.8583) -- (-1.1105,0.8567) -- (-1.1125,0.8551) -- (-1.1145,0.8536) -- (-1.1165,0.8520) -- (-1.1185,0.8504) -- (-1.1205,0.8488) -- (-1.1225,0.8472) -- (-1.1245,0.8455) -- (-1.1265,0.8439) -- (-1.1285,0.8423) -- (-1.1305,0.8406) -- (-1.1325,0.8390) -- (-1.1345,0.8373) -- (-1.1365,0.8356) -- (-1.1385,0.8339) -- (-1.1405,0.8322) -- (-1.1424,0.8305) -- (-1.1444,0.8288) -- (-1.1464,0.8271) -- (-1.1484,0.8254) -- (-1.1503,0.8236) -- (-1.1523,0.8219) -- (-1.1543,0.8201) -- (-1.1562,0.8183) -- (-1.1582,0.8166) -- (-1.1602,0.8148) -- (-1.1621,0.8130) -- (-1.1641,0.8112) -- (-1.1660,0.8093) -- (-1.1680,0.8075) -- (-1.1699,0.8057) -- (-1.1719,0.8038) -- (-1.1738,0.8020) -- (-1.1757,0.8001) -- (-1.1777,0.7982) -- (-1.1796,0.7964) -- (-1.1815,0.7945) -- (-1.1835,0.7926) -- (-1.1854,0.7907) -- (-1.1873,0.7887) -- (-1.1892,0.7868) -- (-1.1911,0.7849) -- (-1.1930,0.7829) -- (-1.1949,0.7810) -- (-1.1968,0.7790) -- (-1.1987,0.7770) -- (-1.2006,0.7751) -- (-1.2025,0.7731) -- (-1.2044,0.7711) -- (-1.2063,0.7691) -- (-1.2082,0.7670) -- (-1.2101,0.7650) -- (-1.2119,0.7630) -- (-1.2138,0.7609) -- (-1.2157,0.7589) -- (-1.2175,0.7568) -- (-1.2194,0.7547) -- (-1.2212,0.7527) -- (-1.2231,0.7506) -- (-1.2249,0.7485) -- (-1.2268,0.7464) -- (-1.2286,0.7442) -- (-1.2304,0.7421) -- (-1.2323,0.7400) -- (-1.2341,0.7378) -- (-1.2359,0.7357) -- (-1.2377,0.7335) -- (-1.2395,0.7314) -- (-1.2413,0.7292) -- (-1.2431,0.7270) -- (-1.2449,0.7248) -- (-1.2467,0.7226) -- (-1.2485,0.7204) -- (-1.2503,0.7181) -- (-1.2521,0.7159) -- (-1.2538,0.7137) -- (-1.2556,0.7114) -- (-1.2574,0.7092) -- (-1.2591,0.7069) -- (-1.2609,0.7046) -- (-1.2626,0.7023) -- (-1.2644,0.7000) -- (-1.2661,0.6977) -- (-1.2678,0.6954) -- (-1.2696,0.6931) -- (-1.2713,0.6908) -- (-1.2730,0.6884) -- (-1.2747,0.6861) -- (-1.2764,0.6837) -- (-1.2781,0.6814) -- (-1.2798,0.6790) -- (-1.2815,0.6766) -- (-1.2832,0.6742) -- (-1.2849,0.6718) -- (-1.2865,0.6694) -- (-1.2882,0.6670) -- (-1.2899,0.6646) -- (-1.2915,0.6622) -- (-1.2932,0.6597) -- (-1.2948,0.6573) -- (-1.2965,0.6548) -- (-1.2981,0.6523) -- (-1.2997,0.6499) -- (-1.3013,0.6474) -- (-1.3029,0.6449) -- (-1.3046,0.6424) -- (-1.3062,0.6399) -- (-1.3077,0.6374) -- (-1.3093,0.6349) -- (-1.3109,0.6323) -- (-1.3125,0.6298) -- (-1.3141,0.6273) -- (-1.3156,0.6247) -- (-1.3172,0.6221) -- (-1.3187,0.6196) -- (-1.3203,0.6170) -- (-1.3218,0.6144) -- (-1.3234,0.6118) -- (-1.3249,0.6092) -- (-1.3264,0.6066) -- (-1.3279,0.6040) -- (-1.3294,0.6013) -- (-1.3309,0.5987) -- (-1.3324,0.5961) -- (-1.3339,0.5934) -- (-1.3354,0.5908) -- (-1.3368,0.5881) -- (-1.3383,0.5854) -- (-1.3397,0.5827) -- (-1.3412,0.5801) -- (-1.3426,0.5774) -- (-1.3441,0.5747) -- (-1.3455,0.5719) -- (-1.3490,0.5652) -- (-1.3525,0.5583) -- (-1.3559,0.5514) -- (-1.3593,0.5445) -- (-1.3627,0.5374) -- (-1.3660,0.5303) -- (-1.3692,0.5231) -- (-1.3725,0.5159) -- (-1.3757,0.5086) -- (-1.3788,0.5012) -- (-1.3819,0.4938) -- (-1.3849,0.4862) -- (-1.3879,0.4787) -- (-1.3909,0.4710) -- (-1.3938,0.4633) -- (-1.3966,0.4556) -- (-1.3994,0.4477) -- (-1.4021,0.4399) -- (-1.4048,0.4319) -- (-1.4074,0.4239) -- (-1.4100,0.4158) -- (-1.4125,0.4077) -- (-1.4150,0.3995) -- (-1.4174,0.3913) -- (-1.4197,0.3830) -- (-1.4220,0.3746) -- (-1.4242,0.3662) -- (-1.4264,0.3577) -- (-1.4285,0.3492) -- (-1.4305,0.3407) -- (-1.4324,0.3320) -- (-1.4343,0.3234) -- (-1.4362,0.3147) -- (-1.4379,0.3059) -- (-1.4396,0.2971) -- (-1.4412,0.2882) -- (-1.4428,0.2793) -- (-1.4443,0.2703) -- (-1.4457,0.2613) -- (-1.4470,0.2523) -- (-1.4483,0.2432) -- (-1.4495,0.2341) -- (-1.4506,0.2249) -- (-1.4517,0.2157) -- (-1.4526,0.2064) -- (-1.4535,0.1971) -- (-1.4544,0.1878) -- (-1.4551,0.1785) -- (-1.4558,0.1691) -- (-1.4564,0.1596) -- (-1.4569,0.1502) -- (-1.4573,0.1407) -- (-1.4576,0.1311) -- (-1.4579,0.1216) -- (-1.4581,0.1120) -- (-1.4582,0.1024) -- (-1.4582,0.0927) -- (-1.4582,0.0831) -- (-1.4580,0.0734) -- (-1.4578,0.0637) -- (-1.4575,0.0539) -- (-1.4571,0.0442) -- (-1.4566,0.0344) -- (-1.4561,0.0246) -- (-1.4554,0.0148) -- (-1.4547,0.0049) -- (-1.4543,-0.0000) -- (-1.4543,-0.0000) -- (-1.4543,-0.0000) -- (-1.4543,-0.0000) -- (-1.4543,-0.0000) -- (-1.4543,-0.0000) -- (-1.4543,-0.0000) -- (-1.4543,-0.0000) -- (-1.4543,-0.0000) -- (-1.4543,-0.0000) -- (-1.4543,-0.0000) -- (-1.4543,-0.0000) -- (-1.4543,-0.0000) -- (-1.4543,-0.0000) -- (-1.4543,-0.0000) -- (-1.4543,-0.0000) -- (-1.4543,-0.0000) -- (-1.4543,-0.0000) -- (-1.4543,-0.0000) -- (-1.4543,-0.0000) -- (-1.4543,-0.0000) -- (-1.4543,-0.0000) -- (-1.4543,-0.0000) -- (-1.4543,-0.0000) -- (-1.4543,-0.0000) -- (-1.4543,-0.0000) -- (-1.4543,-0.0000) -- (-1.4543,-0.0000) -- (-1.4543,-0.0000) -- (-1.4543,-0.0000) -- (-1.4543,-0.0000) -- (-1.4543,-0.0000) -- (-1.4543,-0.0000) -- (-1.4543,-0.0000) -- (-1.4543,-0.0000) -- (-1.4543,-0.0000) -- (-1.4543,-0.0000) -- (-1.4543,-0.0000) -- (-1.4543,-0.0000) -- (-1.4543,-0.0000) -- (-1.4543,-0.0000) -- (-1.4543,-0.0000) -- (-1.4543,-0.0000) -- (-1.4543,-0.0000) -- (-1.4543,-0.0000) -- (-1.4543,-0.0000) -- (-1.4543,-0.0000) -- (-1.4543,-0.0000) -- (-1.4543,-0.0000) -- (-1.4543,-0.0000) -- (-1.4543,-0.0000) -- (-1.4543,-0.0000) -- (-1.4543,-0.0000) -- (-1.4543,-0.0000) -- (-1.4543,-0.0000) -- (-1.4543,-0.0000) -- (-1.4543,-0.0000) -- (-1.4543,-0.0000) -- (-1.4543,-0.0000) -- (-1.4543,-0.0000) -- (-1.4543,-0.0000) -- (-1.4543,-0.0000) -- (-1.4543,-0.0000) -- (-1.4543,-0.0000) -- (-1.4543,-0.0000) -- (-1.4543,-0.0000) -- (-1.4543,-0.0000) -- (-0.7272,0.0000) -- (-0.7267,0.0000) -- (-0.7262,0.0000) -- (-0.7258,0.0000) -- (-0.7253,0.0000) -- (-0.7249,0.0000) -- (-0.7244,0.0000) -- (-0.7239,0.0000) -- (-0.7235,0.0000) -- (-0.7230,0.0000) -- (-0.7225,0.0000) -- (-0.7221,0.0000) -- (-0.7216,0.0000) -- (-0.7212,0.0000) -- (-0.7207,0.0000) -- (-0.7202,0.0000) -- (-0.7198,0.0001) -- (-0.7193,0.0001) -- (-0.7188,0.0001) -- (-0.7184,0.0001) -- (-0.7179,0.0001) -- (-0.7175,0.0001) -- (-0.7170,0.0001) -- (-0.7165,0.0001) -- (-0.7161,0.0001) -- (-0.7156,0.0001) -- (-0.7151,0.0001) -- (-0.7147,0.0002) -- (-0.7142,0.0002) -- (-0.7138,0.0002) -- (-0.7133,0.0002) -- (-0.7128,0.0002) -- (-0.7124,0.0002) -- (-0.7119,0.0002) -- (-0.7114,0.0002) -- (-0.7110,0.0003) -- (-0.7105,0.0003) -- (-0.7101,0.0003) -- (-0.7096,0.0003) -- (-0.7091,0.0003) -- (-0.7087,0.0003) -- (-0.7082,0.0004) -- (-0.7078,0.0004) -- (-0.7073,0.0004) -- (-0.7068,0.0004) -- (-0.7064,0.0004) -- (-0.7059,0.0005) -- (-0.7054,0.0005) -- (-0.7050,0.0005) -- (-0.7045,0.0005) -- (-0.7041,0.0005) -- (-0.7036,0.0006) -- (-0.7031,0.0006) -- (-0.7027,0.0006) -- (-0.7022,0.0006) -- (-0.7017,0.0006) -- (-0.7013,0.0007) -- (-0.7008,0.0007) -- (-0.7004,0.0007) -- (-0.6999,0.0007) -- (-0.6994,0.0008) -- (-0.6990,0.0008) -- (-0.6985,0.0008) -- (-0.6981,0.0008) -- (-0.6976,0.0009) -- (-0.6971,0.0009) -- (-0.6967,0.0009) -- (-0.6962,0.0010) -- (-0.6957,0.0010) -- (-0.6953,0.0010) -- (-0.6948,0.0010) -- (-0.6944,0.0011) -- (-0.6939,0.0011) -- (-0.6934,0.0011) -- (-0.6930,0.0012) -- (-0.6925,0.0012) -- (-0.6921,0.0012) -- (-0.6916,0.0013) -- (-0.6911,0.0013) -- (-0.6907,0.0013) -- (-0.6902,0.0014) -- (-0.6898,0.0014) -- (-0.6893,0.0014) -- (-0.6888,0.0015) -- (-0.6884,0.0015) -- (-0.6879,0.0015) -- (-0.6874,0.0016) -- (-0.6870,0.0016) -- (-0.6865,0.0017) -- (-0.6861,0.0017) -- (-0.6856,0.0017) -- (-0.6851,0.0018) -- (-0.6847,0.0018) -- (-0.6842,0.0018) -- (-0.6838,0.0019) -- (-0.6833,0.0019) -- (-0.6828,0.0020) -- (-0.6824,0.0020) -- (-0.6819,0.0021) -- (-0.6815,0.0021) -- (-0.6804,0.0022) -- (-0.6777,0.0025) -- (-0.6750,0.0027) -- (-0.6723,0.0030) -- (-0.6696,0.0033) -- (-0.6669,0.0036) -- (-0.6643,0.0040) -- (-0.6617,0.0043) -- (-0.6590,0.0047) -- (-0.6565,0.0051) -- (-0.6539,0.0054) -- (-0.6513,0.0058) -- (-0.6488,0.0062) -- (-0.6463,0.0067) -- (-0.6438,0.0071) -- (-0.6413,0.0075) -- (-0.6388,0.0080) -- (-0.6364,0.0084) -- (-0.6339,0.0089) -- (-0.6315,0.0094) -- (-0.6291,0.0099) -- (-0.6268,0.0104) -- (-0.6244,0.0109) -- (-0.6221,0.0114) -- (-0.6198,0.0120) -- (-0.6175,0.0125) -- (-0.6152,0.0131) -- (-0.6129,0.0136) -- (-0.6107,0.0142) -- (-0.6085,0.0148) -- (-0.6062,0.0154) -- (-0.6041,0.0160) -- (-0.6019,0.0166) -- (-0.5997,0.0172) -- (-0.5976,0.0178) -- (-0.5955,0.0184) -- (-0.5934,0.0191) -- (-0.5913,0.0197) -- (-0.5893,0.0204) -- (-0.5872,0.0210) -- (-0.5852,0.0217) -- (-0.5832,0.0224) -- (-0.5812,0.0230) -- (-0.5793,0.0237) -- (-0.5773,0.0244) -- (-0.5754,0.0251) -- (-0.5735,0.0258) -- (-0.5716,0.0265) -- (-0.5697,0.0272) -- (-0.5679,0.0279) -- (-0.5660,0.0287) -- (-0.5642,0.0294) -- (-0.5624,0.0301) -- (-0.5606,0.0308) -- (-0.5589,0.0316) -- (-0.5571,0.0323) -- (-0.5554,0.0331) -- (-0.5537,0.0338) -- (-0.5520,0.0346) -- (-0.5503,0.0353) -- (-0.5487,0.0361) -- (-0.5470,0.0369) -- (-0.5454,0.0376) -- (-0.5438,0.0384) -- (-0.5422,0.0392) -- (-0.5407,0.0399) -- (-0.5391,0.0407) -- (-0.5376,0.0415) -- (-0.5361,0.0423) -- (-0.5346,0.0430) -- (-0.5331,0.0438) -- (-0.5317,0.0446) -- (-0.5303,0.0454) -- (-0.5288,0.0462) -- (-0.5274,0.0469) -- (-0.5260,0.0477) -- (-0.5247,0.0485) -- (-0.5233,0.0493) -- (-0.5220,0.0501) -- (-0.5207,0.0509) -- (-0.5194,0.0517) -- (-0.5181,0.0524) -- (-0.5168,0.0532) -- (-0.5156,0.0540) -- (-0.5144,0.0548) -- (-0.5132,0.0556) -- (-0.5120,0.0563) -- (-0.5108,0.0571) -- (-0.5096,0.0579) -- (-0.5085,0.0587) -- (-0.5074,0.0594) -- (-0.5062,0.0602) -- (-0.5052,0.0610) -- (-0.5041,0.0618) -- (-0.5030,0.0625) -- (-0.5020,0.0633) -- (-0.5009,0.0640) -- (-0.4999,0.0648) -- (-0.4989,0.0655) -- (-0.4979,0.0663) -- (-0.4973,0.0668) -- (-0.4969,0.0671) -- (-0.4966,0.0674) -- (-0.4962,0.0676) -- (-0.4958,0.0679) -- (-0.4955,0.0682) -- (-0.4951,0.0685) -- (-0.4948,0.0688) -- (-0.4944,0.0691) -- (-0.4941,0.0693) -- (-0.4937,0.0696) -- (-0.4934,0.0699) -- (-0.4930,0.0702) -- (-0.4927,0.0704) -- (-0.4924,0.0707) -- (-0.4920,0.0710) -- (-0.4917,0.0713) -- (-0.4914,0.0716) -- (-0.4910,0.0718) -- (-0.4907,0.0721) -- (-0.4904,0.0724) -- (-0.4901,0.0726) -- (-0.4897,0.0729) -- (-0.4894,0.0732) -- (-0.4891,0.0735) -- (-0.4888,0.0737) -- (-0.4885,0.0740) -- (-0.4882,0.0743) -- (-0.4879,0.0745) -- (-0.4876,0.0748) -- (-0.4872,0.0751) -- (-0.4869,0.0754) -- (-0.4866,0.0756) -- (-0.4863,0.0759) -- (-0.4860,0.0761) -- (-0.4858,0.0764) -- (-0.4855,0.0767) -- (-0.4852,0.0769) -- (-0.4849,0.0772) -- (-0.4846,0.0775) -- (-0.4843,0.0777) -- (-0.4840,0.0780) -- (-0.4838,0.0782) -- (-0.4835,0.0785) -- (-0.4832,0.0788) -- (-0.4829,0.0790) -- (-0.4827,0.0793) -- (-0.4824,0.0795) -- (-0.4821,0.0798) -- (-0.4818,0.0800) -- (-0.4816,0.0803) -- (-0.4813,0.0806) -- (-0.4811,0.0808) -- (-0.4808,0.0811) -- (-0.4805,0.0813) -- (-0.4803,0.0816) -- (-0.4800,0.0818) -- (-0.4798,0.0821) -- (-0.4795,0.0823) -- (-0.4793,0.0826) -- (-0.4790,0.0828) -- (-0.4788,0.0831) -- (-0.4785,0.0833) -- (-0.4783,0.0835) -- (-0.4781,0.0838) -- (-0.4778,0.0840) -- (-0.4776,0.0843) -- (-0.4774,0.0845) -- (-0.4771,0.0848) -- (-0.4769,0.0850) -- (-0.4767,0.0852) -- (-0.4764,0.0855) -- (-0.4762,0.0857) -- (-0.4760,0.0859) -- (-0.4758,0.0862) -- (-0.4756,0.0864) -- (-0.4753,0.0866) -- (-0.4751,0.0869) -- (-0.4749,0.0871) -- (-0.4747,0.0873) -- (-0.4745,0.0876) -- (-0.4743,0.0878) -- (-0.4741,0.0880) -- (-0.4739,0.0883) -- (-0.4737,0.0885) -- (-0.4735,0.0887) -- (-0.4733,0.0889) -- (-0.4731,0.0892) -- (-0.4729,0.0894) -- (-0.4727,0.0896) -- (-0.4725,0.0898) -- (-0.4723,0.0900) -- (-0.4721,0.0903) -- (-0.4719,0.0905) -- (-0.4717,0.0907) -- (-0.4715,0.0909) -- (-0.4714,0.0911) -- (-0.4712,0.0913) -- (-0.4710,0.0916) -- (-0.4708,0.0918) -- (-0.4706,0.0920) -- (-0.4705,0.0922) -- (-0.4703,0.0924) -- (-0.4701,0.0926) -- (-0.4699,0.0928) -- (-0.4698,0.0930) -- (-0.4696,0.0932) -- (-0.4694,0.0934) -- (-0.4693,0.0936) -- (-0.4691,0.0938) -- (-0.4689,0.0940) -- (-0.4688,0.0942) -- (-0.4686,0.0944) -- (-0.4685,0.0946) -- (-0.4683,0.0948) -- (-0.4682,0.0950) -- (-0.4680,0.0952) -- (-0.4679,0.0954) -- (-0.4677,0.0956) -- (-0.4676,0.0958) -- (-0.4674,0.0960) -- (-0.4673,0.0962) -- (-0.4671,0.0964) -- (-0.4670,0.0966) -- (-0.4668,0.0968) -- (-0.4667,0.0969) -- (-0.4666,0.0971) -- (-0.4664,0.0973) -- (-0.4663,0.0975) -- (-0.4662,0.0977) -- (-0.4660,0.0979) -- (-0.4659,0.0980) -- (-0.4658,0.0982) -- (-0.4656,0.0984) -- (-0.4655,0.0986) -- (-0.4654,0.0988) -- (-0.4652,0.0989) -- (-0.4651,0.0991) -- (-0.4650,0.0993) -- (-0.4649,0.0994) -- (-0.4648,0.0996) -- (-0.4646,0.0998) -- (-0.4645,0.1000) -- (-0.4644,0.1001) -- (-0.4643,0.1003) -- (-0.4642,0.1005) -- (-0.4641,0.1006) -- (-0.4640,0.1008) -- (-0.4639,0.1009) -- (-0.4637,0.1011) -- (-0.4636,0.1013) -- (-0.4635,0.1014) -- (-0.4634,0.1016) -- (-0.4633,0.1017) -- (-0.4632,0.1019) -- (-0.4631,0.1020) -- (-0.4630,0.1022) -- (-0.4629,0.1023) -- (-0.4628,0.1025) -- (-0.4627,0.1026) -- (-0.4626,0.1028) -- (-0.4625,0.1029) -- (-0.4625,0.1031) -- (-0.4624,0.1032) -- (-0.4623,0.1034) -- (-0.4622,0.1035) -- (-0.4621,0.1037) -- (-0.4620,0.1038) -- (-0.4619,0.1039) -- (-0.4618,0.1041) -- (-0.4618,0.1042) -- (-0.4617,0.1043) -- (-0.4616,0.1045) -- (-0.4615,0.1046) -- (-0.4614,0.1047) -- (-0.4614,0.1049) -- (-0.4613,0.1050) -- (-0.4612,0.1051) -- (-0.4611,0.1053) -- (-0.4611,0.1054) -- (-0.4610,0.1055) -- (-0.4609,0.1056) -- (-0.4609,0.1058) -- (-0.4608,0.1059) -- (-0.4607,0.1060) -- (-0.4606,0.1061) -- (-0.4606,0.1062) -- (-0.4605,0.1063) -- (-0.4605,0.1065) -- (-0.4604,0.1066) -- (-0.4603,0.1067) -- (-0.4603,0.1068) -- (-0.4602,0.1069) -- (-0.4601,0.1070) -- (-0.4601,0.1071) -- (-0.4600,0.1072) -- (-0.4600,0.1073) -- (-0.4599,0.1074) -- (-0.4599,0.1075) -- (-0.4598,0.1077) -- (-0.4601,0.1126) -- (-0.4604,0.1191) -- (-0.4606,0.1256) -- (-0.4608,0.1322) -- (-0.4609,0.1387) -- (-0.4609,0.1451) -- (-0.4609,0.1516) -- (-0.4608,0.1581) -- (-0.4606,0.1645) -- (-0.4604,0.1710) -- (-0.4600,0.1774) -- (-0.4597,0.1837) -- (-0.4592,0.1901) -- (-0.4587,0.1965) -- (-0.4581,0.2028) -- (-0.4574,0.2091) -- (-0.4567,0.2154) -- (-0.4559,0.2217) -- (-0.4551,0.2279) -- (-0.4542,0.2341) -- (-0.4532,0.2403) -- (-0.4521,0.2465) -- (-0.4510,0.2527) -- (-0.4498,0.2588) -- (-0.4486,0.2649) -- (-0.4473,0.2709) -- (-0.4459,0.2770) -- (-0.4444,0.2830) -- (-0.4429,0.2890) -- (-0.4414,0.2949) -- (-0.4397,0.3009) -- (-0.4380,0.3068) -- (-0.4363,0.3126) -- (-0.4345,0.3184) -- (-0.4326,0.3242) -- (-0.4307,0.3300) -- (-0.4287,0.3357) -- (-0.4266,0.3414) -- (-0.4245,0.3471) -- (-0.4223,0.3527) -- (-0.4201,0.3583) -- (-0.4178,0.3638) -- (-0.4154,0.3693) -- (-0.4130,0.3748) -- (-0.4105,0.3803) -- (-0.4080,0.3856) -- (-0.4054,0.3910) -- (-0.4027,0.3963) -- (-0.4000,0.4016) -- (-0.3973,0.4068) -- (-0.3945,0.4120) -- (-0.3916,0.4172) -- (-0.3887,0.4223) -- (-0.3857,0.4273) -- (-0.3827,0.4323) -- (-0.3796,0.4373) -- (-0.3765,0.4422) -- (-0.3733,0.4471) -- (-0.3701,0.4520) -- (-0.3668,0.4568) -- (-0.3634,0.4615) -- (-0.3600,0.4662) -- (-0.3566,0.4708) -- (-0.3531,0.4754) -- (-0.3496,0.4800) -- (-0.3460,0.4845) -- (-0.3424,0.4889) -- (-0.3387,0.4933) -- (-0.3350,0.4977) -- (-0.3312,0.5019) -- (-0.3274,0.5062) -- (-0.3235,0.5104) -- (-0.3196,0.5145) -- (-0.3156,0.5186) -- (-0.3116,0.5226) -- (-0.3076,0.5266) -- (-0.3035,0.5305) -- (-0.2994,0.5344) -- (-0.2952,0.5382) -- (-0.2910,0.5419) -- (-0.2868,0.5456) -- (-0.2825,0.5493) -- (-0.2782,0.5528) -- (-0.2738,0.5564) -- (-0.2694,0.5598) -- (-0.2650,0.5632) -- (-0.2605,0.5666) -- (-0.2560,0.5699) -- (-0.2515,0.5731) -- (-0.2469,0.5762) -- (-0.2423,0.5794) -- (-0.2376,0.5824) -- (-0.2330,0.5854) -- (-0.2283,0.5883) -- (-0.2235,0.5912) -- (-0.2187,0.5940) -- (-0.2139,0.5967) -- (-0.2091,0.5994) -- (-0.2042,0.6020) -- (-0.1993,0.6045) -- (-0.1975,0.6055) -- (-0.1956,0.6064) -- (-0.1937,0.6073) -- (-0.1918,0.6083) -- (-0.1900,0.6092) -- (-0.1881,0.6101) -- (-0.1862,0.6110) -- (-0.1843,0.6119) -- (-0.1824,0.6128) -- (-0.1805,0.6136) -- (-0.1786,0.6145) -- (-0.1766,0.6153) -- (-0.1747,0.6162) -- (-0.1728,0.6170) -- (-0.1709,0.6178) -- (-0.1690,0.6187) -- (-0.1670,0.6195) -- (-0.1651,0.6203) -- (-0.1632,0.6210) -- (-0.1612,0.6218) -- (-0.1593,0.6226) -- (-0.1574,0.6233) -- (-0.1554,0.6241) -- (-0.1535,0.6248) -- (-0.1515,0.6256) -- (-0.1496,0.6263) -- (-0.1476,0.6270) -- (-0.1456,0.6277) -- (-0.1437,0.6284) -- (-0.1417,0.6291) -- (-0.1397,0.6297) -- (-0.1378,0.6304) -- (-0.1358,0.6311) -- (-0.1338,0.6317) -- (-0.1318,0.6323) -- (-0.1299,0.6330) -- (-0.1279,0.6336) -- (-0.1259,0.6342) -- (-0.1239,0.6348) -- (-0.1219,0.6354) -- (-0.1199,0.6360) -- (-0.1179,0.6365) -- (-0.1159,0.6371) -- (-0.1139,0.6376) -- (-0.1119,0.6382) -- (-0.1099,0.6387) -- (-0.1079,0.6392) -- (-0.1059,0.6397) -- (-0.1039,0.6402) -- (-0.1019,0.6407) -- (-0.0998,0.6412) -- (-0.0978,0.6417) -- (-0.0958,0.6421) -- (-0.0938,0.6426) -- (-0.0918,0.6430) -- (-0.0897,0.6435) -- (-0.0877,0.6439) -- (-0.0857,0.6443) -- (-0.0836,0.6447) -- (-0.0816,0.6451) -- (-0.0796,0.6455) -- (-0.0775,0.6459) -- (-0.0755,0.6462) -- (-0.0735,0.6466) -- (-0.0714,0.6469) -- (-0.0694,0.6473) -- (-0.0674,0.6476) -- (-0.0653,0.6479) -- (-0.0633,0.6482) -- (-0.0612,0.6485) -- (-0.0592,0.6488) -- (-0.0571,0.6491) -- (-0.0551,0.6493) -- (-0.0530,0.6496) -- (-0.0510,0.6499) -- (-0.0489,0.6501) -- (-0.0469,0.6503) -- (-0.0448,0.6505) -- (-0.0428,0.6507) -- (-0.0407,0.6509) -- (-0.0386,0.6511) -- (-0.0366,0.6513) -- (-0.0345,0.6515) -- (-0.0325,0.6516) -- (-0.0304,0.6518) -- (-0.0284,0.6519) -- (-0.0263,0.6521) -- (-0.0242,0.6522) -- (-0.0222,0.6523) -- (-0.0201,0.6524) -- (-0.0181,0.6525) -- (-0.0160,0.6526) -- (-0.0139,0.6526) -- (-0.0119,0.6527) -- (-0.0098,0.6528) -- (-0.0077,0.6528) -- (-0.0057,0.6528) -- (-0.0036,0.6528) -- (-0.0015,0.6529) -- (0.0005,0.6529) -- (0.0026,0.6529) -- (0.0046,0.6528) -- (0.0067,0.6528) -- (0.0088,0.6528) -- (0.0108,0.6527) -- (0.0129,0.6527) -- (0.0150,0.6526) -- (0.0170,0.6525) -- (0.0191,0.6524) -- (0.0211,0.6523) -- (0.0232,0.6522) -- (0.0253,0.6521) -- (0.0273,0.6520) -- (0.0294,0.6519) -- (0.0314,0.6517) -- (0.0335,0.6516) -- (0.0356,0.6514) -- (0.0376,0.6512) -- (0.0397,0.6510) -- (0.0417,0.6508) -- (0.0438,0.6506) -- (0.0458,0.6504) -- (0.0479,0.6502) -- (0.0499,0.6500) -- (0.0520,0.6497) -- (0.0540,0.6495) -- (0.0561,0.6492) -- (0.0581,0.6489) -- (0.0602,0.6487) -- (0.0622,0.6484) -- (0.0643,0.6481) -- (0.0663,0.6478) -- (0.0684,0.6474) -- (0.0704,0.6471) -- (0.0725,0.6468) -- (0.0745,0.6464) -- (0.0765,0.6460) -- (0.0786,0.6457) -- (0.0806,0.6453) -- (0.0826,0.6449) -- (0.0847,0.6445) -- (0.0867,0.6441) -- (0.0887,0.6437) -- (0.0907,0.6433) -- (0.0928,0.6428) -- (0.0948,0.6424) -- (0.0968,0.6419) -- (0.0988,0.6414) -- (0.1008,0.6410) -- (0.1029,0.6405) -- (0.1049,0.6400) -- (0.1069,0.6395) -- (0.1089,0.6390) -- (0.1109,0.6384) -- (0.1129,0.6379) -- (0.1149,0.6374) -- (0.1169,0.6368) -- (0.1189,0.6362) -- (0.1209,0.6357) -- (0.1229,0.6351) -- (0.1249,0.6345) -- (0.1269,0.6339) -- (0.1289,0.6333) -- (0.1308,0.6327) -- (0.1328,0.6320) -- (0.1348,0.6314) -- (0.1368,0.6307) -- (0.1388,0.6301) -- (0.1407,0.6294) -- (0.1427,0.6287) -- (0.1447,0.6280) -- (0.1466,0.6274) -- (0.1486,0.6266) -- (0.1505,0.6259) -- (0.1525,0.6252) -- (0.1544,0.6245) -- (0.1564,0.6237) -- (0.1583,0.6230) -- (0.1603,0.6222) -- (0.1622,0.6214) -- (0.1641,0.6207) -- (0.1661,0.6199) -- (0.1680,0.6191) -- (0.1699,0.6183) -- (0.1719,0.6174) -- (0.1738,0.6166) -- (0.1757,0.6158) -- (0.1776,0.6149) -- (0.1795,0.6141) -- (0.1814,0.6132) -- (0.1833,0.6123) -- (0.1852,0.6114) -- (0.1871,0.6105) -- (0.1890,0.6096) -- (0.1909,0.6087) -- (0.1928,0.6078) -- (0.1947,0.6069) -- (0.1965,0.6059) -- (0.1984,0.6050) -- (0.2018,0.6033) -- (0.2067,0.6007) -- (0.2115,0.5980) -- (0.2163,0.5953) -- (0.2211,0.5926) -- (0.2259,0.5897) -- (0.2306,0.5868) -- (0.2353,0.5839) -- (0.2400,0.5809) -- (0.2446,0.5778) -- (0.2492,0.5747) -- (0.2538,0.5715) -- (0.2583,0.5682) -- (0.2628,0.5649) -- (0.2672,0.5615) -- (0.2716,0.5581) -- (0.2760,0.5546) -- (0.2804,0.5511) -- (0.2847,0.5474) -- (0.2889,0.5438) -- (0.2931,0.5401) -- (0.2973,0.5363) -- (0.3015,0.5324) -- (0.3056,0.5286) -- (0.3096,0.5246) -- (0.3136,0.5206) -- (0.3176,0.5166) -- (0.3216,0.5124) -- (0.3254,0.5083) -- (0.3293,0.5041) -- (0.3331,0.4998) -- (0.3368,0.4955) -- (0.3405,0.4911) -- (0.3442,0.4867) -- (0.3478,0.4822) -- (0.3513,0.4777) -- (0.3549,0.4731) -- (0.3583,0.4685) -- (0.3617,0.4638) -- (0.3651,0.4591) -- (0.3684,0.4544) -- (0.3717,0.4496) -- (0.3749,0.4447) -- (0.3780,0.4398) -- (0.3812,0.4348) -- (0.3842,0.4298) -- (0.3872,0.4248) -- (0.3902,0.4197) -- (0.3931,0.4146) -- (0.3959,0.4094) -- (0.3987,0.4042) -- (0.4014,0.3990) -- (0.4041,0.3937) -- (0.4067,0.3883) -- (0.4092,0.3830) -- (0.4118,0.3775) -- (0.4142,0.3721) -- (0.4166,0.3666) -- (0.4189,0.3611) -- (0.4212,0.3555) -- (0.4234,0.3499) -- (0.4255,0.3443) -- (0.4276,0.3386) -- (0.4297,0.3329) -- (0.4316,0.3271) -- (0.4335,0.3213) -- (0.4354,0.3155) -- (0.4372,0.3097) -- (0.4389,0.3038) -- (0.4406,0.2979) -- (0.4422,0.2920) -- (0.4437,0.2860) -- (0.4452,0.2800) -- (0.4466,0.2740) -- (0.4479,0.2679) -- (0.4492,0.2618) -- (0.4504,0.2557) -- (0.4516,0.2496) -- (0.4527,0.2434) -- (0.4537,0.2372) -- (0.4546,0.2310) -- (0.4555,0.2248) -- (0.4563,0.2185) -- (0.4571,0.2123) -- (0.4578,0.2060) -- (0.4584,0.1996) -- (0.4590,0.1933) -- (0.4594,0.1869) -- (0.4599,0.1806) -- (0.4602,0.1742) -- (0.4605,0.1677) -- (0.4607,0.1613) -- (0.4608,0.1549) -- (0.4609,0.1484) -- (0.4609,0.1419) -- (0.4609,0.1354) -- (0.4607,0.1289) -- (0.4605,0.1224) -- (0.4602,0.1158) -- (0.4599,0.1093) -- (0.4598,0.1076) -- (0.4599,0.1075) -- (0.4599,0.1074) -- (0.4600,0.1073) -- (0.4601,0.1072) -- (0.4601,0.1071) -- (0.4602,0.1070) -- (0.4602,0.1069) -- (0.4603,0.1067) -- (0.4604,0.1066) -- (0.4604,0.1065) -- (0.4605,0.1064) -- (0.4605,0.1063) -- (0.4606,0.1062) -- (0.4607,0.1061) -- (0.4607,0.1059) -- (0.4608,0.1058) -- (0.4609,0.1057) -- (0.4610,0.1056) -- (0.4610,0.1054) -- (0.4611,0.1053) -- (0.4612,0.1052) -- (0.4612,0.1051) -- (0.4613,0.1049) -- (0.4614,0.1048) -- (0.4615,0.1047) -- (0.4616,0.1045) -- (0.4616,0.1044) -- (0.4617,0.1043) -- (0.4618,0.1041) -- (0.4619,0.1040) -- (0.4620,0.1039) -- (0.4621,0.1037) -- (0.4621,0.1036) -- (0.4622,0.1034) -- (0.4623,0.1033) -- (0.4624,0.1032) -- (0.4625,0.1030) -- (0.4626,0.1029) -- (0.4627,0.1027) -- (0.4628,0.1026) -- (0.4629,0.1024) -- (0.4630,0.1023) -- (0.4631,0.1021) -- (0.4632,0.1020) -- (0.4633,0.1018) -- (0.4634,0.1017) -- (0.4635,0.1015) -- (0.4636,0.1013) -- (0.4637,0.1012) -- (0.4638,0.1010) -- (0.4639,0.1009) -- (0.4640,0.1007) -- (0.4641,0.1005) -- (0.4642,0.1004) -- (0.4644,0.1002) -- (0.4645,0.1000) -- (0.4646,0.0999) -- (0.4647,0.0997) -- (0.4648,0.0995) -- (0.4649,0.0994) -- (0.4651,0.0992) -- (0.4652,0.0990) -- (0.4653,0.0988) -- (0.4654,0.0987) -- (0.4656,0.0985) -- (0.4657,0.0983) -- (0.4658,0.0981) -- (0.4660,0.0980) -- (0.4661,0.0978) -- (0.4662,0.0976) -- (0.4664,0.0974) -- (0.4665,0.0972) -- (0.4666,0.0970) -- (0.4668,0.0969) -- (0.4669,0.0967) -- (0.4670,0.0965) -- (0.4672,0.0963) -- (0.4673,0.0961) -- (0.4675,0.0959) -- (0.4676,0.0957) -- (0.4678,0.0955) -- (0.4679,0.0953) -- (0.4681,0.0951) -- (0.4682,0.0949) -- (0.4684,0.0947) -- (0.4685,0.0945) -- (0.4687,0.0943) -- (0.4689,0.0941) -- (0.4690,0.0939) -- (0.4692,0.0937) -- (0.4694,0.0935) -- (0.4695,0.0933) -- (0.4697,0.0931) -- (0.4699,0.0929) -- (0.4700,0.0927) -- (0.4702,0.0925) -- (0.4704,0.0923) -- (0.4705,0.0921) -- (0.4707,0.0919) -- (0.4709,0.0917) -- (0.4711,0.0914) -- (0.4713,0.0912) -- (0.4714,0.0910) -- (0.4716,0.0908) -- (0.4718,0.0906) -- (0.4720,0.0904) -- (0.4722,0.0902) -- (0.4724,0.0899) -- (0.4726,0.0897) -- (0.4728,0.0895) -- (0.4730,0.0893) -- (0.4732,0.0890) -- (0.4734,0.0888) -- (0.4736,0.0886) -- (0.4738,0.0884) -- (0.4740,0.0881) -- (0.4742,0.0879) -- (0.4744,0.0877) -- (0.4746,0.0875) -- (0.4748,0.0872) -- (0.4750,0.0870) -- (0.4752,0.0868) -- (0.4755,0.0865) -- (0.4757,0.0863) -- (0.4759,0.0861) -- (0.4761,0.0858) -- (0.4763,0.0856) -- (0.4766,0.0853) -- (0.4768,0.0851) -- (0.4770,0.0849) -- (0.4772,0.0846) -- (0.4775,0.0844) -- (0.4777,0.0841) -- (0.4780,0.0839) -- (0.4782,0.0837) -- (0.4784,0.0834) -- (0.4787,0.0832) -- (0.4789,0.0829) -- (0.4792,0.0827) -- (0.4794,0.0824) -- (0.4797,0.0822) -- (0.4799,0.0819) -- (0.4802,0.0817) -- (0.4804,0.0814) -- (0.4807,0.0812) -- (0.4809,0.0809) -- (0.4812,0.0807) -- (0.4814,0.0804) -- (0.4817,0.0802) -- (0.4820,0.0799) -- (0.4822,0.0797) -- (0.4825,0.0794) -- (0.4828,0.0792) -- (0.4831,0.0789) -- (0.4833,0.0786) -- (0.4836,0.0784) -- (0.4839,0.0781) -- (0.4842,0.0779) -- (0.4845,0.0776) -- (0.4847,0.0773) -- (0.4850,0.0771) -- (0.4853,0.0768) -- (0.4856,0.0765) -- (0.4859,0.0763) -- (0.4862,0.0760) -- (0.4865,0.0757) -- (0.4868,0.0755) -- (0.4871,0.0752) -- (0.4874,0.0749) -- (0.4877,0.0747) -- (0.4880,0.0744) -- (0.4883,0.0741) -- (0.4886,0.0739) -- (0.4889,0.0736) -- (0.4893,0.0733) -- (0.4896,0.0731) -- (0.4899,0.0728) -- (0.4902,0.0725) -- (0.4905,0.0722) -- (0.4909,0.0720) -- (0.4912,0.0717) -- (0.4915,0.0714) -- (0.4919,0.0711) -- (0.4922,0.0709) -- (0.4925,0.0706) -- (0.4929,0.0703) -- (0.4932,0.0700) -- (0.4936,0.0698) -- (0.4939,0.0695) -- (0.4942,0.0692) -- (0.4946,0.0689) -- (0.4949,0.0686) -- (0.4953,0.0684) -- (0.4957,0.0681) -- (0.4960,0.0678) -- (0.4964,0.0675) -- (0.4967,0.0672) -- (0.4971,0.0669) -- (0.4975,0.0667) -- (0.4984,0.0659) -- (0.4994,0.0652) -- (0.5004,0.0644) -- (0.5015,0.0637) -- (0.5025,0.0629) -- (0.5035,0.0621) -- (0.5046,0.0614) -- (0.5057,0.0606) -- (0.5068,0.0598) -- (0.5079,0.0591) -- (0.5091,0.0583) -- (0.5102,0.0575) -- (0.5114,0.0567) -- (0.5126,0.0560) -- (0.5138,0.0552) -- (0.5150,0.0544) -- (0.5162,0.0536) -- (0.5175,0.0528) -- (0.5187,0.0520) -- (0.5200,0.0513) -- (0.5213,0.0505) -- (0.5227,0.0497) -- (0.5240,0.0489) -- (0.5254,0.0481) -- (0.5267,0.0473) -- (0.5281,0.0466) -- (0.5295,0.0458) -- (0.5310,0.0450) -- (0.5324,0.0442) -- (0.5339,0.0434) -- (0.5354,0.0426) -- (0.5369,0.0419) -- (0.5384,0.0411) -- (0.5399,0.0403) -- (0.5415,0.0395) -- (0.5430,0.0388) -- (0.5446,0.0380) -- (0.5462,0.0372) -- (0.5479,0.0365) -- (0.5495,0.0357) -- (0.5512,0.0350) -- (0.5528,0.0342) -- (0.5545,0.0334) -- (0.5562,0.0327) -- (0.5580,0.0320) -- (0.5597,0.0312) -- (0.5615,0.0305) -- (0.5633,0.0297) -- (0.5651,0.0290) -- (0.5669,0.0283) -- (0.5688,0.0276) -- (0.5706,0.0269) -- (0.5725,0.0262) -- (0.5744,0.0255) -- (0.5763,0.0248) -- (0.5783,0.0241) -- (0.5802,0.0234) -- (0.5822,0.0227) -- (0.5842,0.0220) -- (0.5862,0.0214) -- (0.5882,0.0207) -- (0.5903,0.0200) -- (0.5924,0.0194) -- (0.5944,0.0188) -- (0.5965,0.0181) -- (0.5987,0.0175) -- (0.6008,0.0169) -- (0.6030,0.0163) -- (0.6052,0.0157) -- (0.6073,0.0151) -- (0.6096,0.0145) -- (0.6118,0.0139) -- (0.6141,0.0134) -- (0.6163,0.0128) -- (0.6186,0.0122) -- (0.6209,0.0117) -- (0.6232,0.0112) -- (0.6256,0.0107) -- (0.6280,0.0101) -- (0.6303,0.0096) -- (0.6327,0.0092) -- (0.6352,0.0087) -- (0.6376,0.0082) -- (0.6401,0.0077) -- (0.6425,0.0073) -- (0.6450,0.0069) -- (0.6475,0.0064) -- (0.6501,0.0060) -- (0.6526,0.0056) -- (0.6552,0.0052) -- (0.6578,0.0049) -- (0.6604,0.0045) -- (0.6630,0.0042) -- (0.6656,0.0038) -- (0.6683,0.0035) -- (0.6709,0.0032) -- (0.6736,0.0029) -- (0.6763,0.0026) -- (0.6791,0.0023) -- (0.6812,0.0021) -- (0.6817,0.0021) -- (0.6821,0.0020) -- (0.6826,0.0020) -- (0.6831,0.0019) -- (0.6835,0.0019) -- (0.6840,0.0019) -- (0.6845,0.0018) -- (0.6849,0.0018) -- (0.6854,0.0017) -- (0.6858,0.0017) -- (0.6863,0.0017) -- (0.6868,0.0016) -- (0.6872,0.0016) -- (0.6877,0.0016) -- (0.6881,0.0015) -- (0.6886,0.0015) -- (0.6891,0.0015) -- (0.6895,0.0014) -- (0.6900,0.0014) -- (0.6904,0.0014) -- (0.6909,0.0013) -- (0.6914,0.0013) -- (0.6918,0.0013) -- (0.6923,0.0012) -- (0.6927,0.0012) -- (0.6932,0.0012) -- (0.6937,0.0011) -- (0.6941,0.0011) -- (0.6946,0.0011) -- (0.6951,0.0010) -- (0.6955,0.0010) -- (0.6960,0.0010) -- (0.6964,0.0009) -- (0.6969,0.0009) -- (0.6974,0.0009) -- (0.6978,0.0009) -- (0.6983,0.0008) -- (0.6987,0.0008) -- (0.6992,0.0008) -- (0.6997,0.0008) -- (0.7001,0.0007) -- (0.7006,0.0007) -- (0.7011,0.0007) -- (0.7015,0.0007) -- (0.7020,0.0006) -- (0.7024,0.0006) -- (0.7029,0.0006) -- (0.7034,0.0006) -- (0.7038,0.0005) -- (0.7043,0.0005) -- (0.7047,0.0005) -- (0.7052,0.0005) -- (0.7057,0.0005) -- (0.7061,0.0004) -- (0.7066,0.0004) -- (0.7071,0.0004) -- (0.7075,0.0004) -- (0.7080,0.0004) -- (0.7084,0.0004) -- (0.7089,0.0003) -- (0.7094,0.0003) -- (0.7098,0.0003) -- (0.7103,0.0003) -- (0.7108,0.0003) -- (0.7112,0.0003) -- (0.7117,0.0002) -- (0.7121,0.0002) -- (0.7126,0.0002) -- (0.7131,0.0002) -- (0.7135,0.0002) -- (0.7140,0.0002) -- (0.7145,0.0002) -- (0.7149,0.0002) -- (0.7154,0.0001) -- (0.7158,0.0001) -- (0.7163,0.0001) -- (0.7168,0.0001) -- (0.7172,0.0001) -- (0.7177,0.0001) -- (0.7181,0.0001) -- (0.7186,0.0001) -- (0.7191,0.0001) -- (0.7195,0.0001) -- (0.7200,0.0001) -- (0.7205,0.0000) -- (0.7209,0.0000) -- (0.7214,0.0000) -- (0.7218,0.0000) -- (0.7223,0.0000) -- (0.7228,0.0000) -- (0.7232,0.0000) -- (0.7237,0.0000) -- (0.7242,0.0000) -- (0.7246,0.0000) -- (0.7251,0.0000) -- (0.7255,0.0000) -- (0.7260,0.0000) -- (0.7265,0.0000) -- (0.7269,0.0000) -- (1.4543,-0.0000) -- (1.4543,-0.0000) -- (1.4543,-0.0000) -- (1.4543,-0.0000) -- (1.4543,-0.0000) -- (1.4543,-0.0000) -- (1.4543,-0.0000) -- (1.4543,-0.0000) -- (1.4543,-0.0000) -- (1.4543,-0.0000) -- (1.4543,-0.0000) -- (1.4543,-0.0000) -- (1.4543,-0.0000) -- (1.4543,-0.0000) -- (1.4543,-0.0000) -- (1.4543,-0.0000) -- (1.4543,-0.0000) -- (1.4543,-0.0000) -- (1.4543,-0.0000) -- (1.4543,-0.0000) -- (1.4543,-0.0000) -- (1.4543,-0.0000) -- (1.4543,-0.0000) -- (1.4543,-0.0000) -- (1.4543,-0.0000) -- (1.4543,-0.0000) -- (1.4543,-0.0000) -- (1.4543,-0.0000) -- (1.4543,-0.0000) -- (1.4543,-0.0000) -- (1.4543,-0.0000) -- (1.4543,-0.0000) -- (1.4543,-0.0000) -- (1.4543,-0.0000) -- (1.4543,-0.0000) -- (1.4543,-0.0000) -- (1.4543,-0.0000) -- (1.4543,-0.0000) -- (1.4543,-0.0000) -- (1.4543,-0.0000) -- (1.4543,-0.0000) -- (1.4543,-0.0000) -- (1.4543,-0.0000) -- (1.4543,-0.0000) -- (1.4543,-0.0000) -- (1.4543,-0.0000) -- (1.4543,-0.0000) -- (1.4543,-0.0000) -- (1.4543,-0.0000) -- (1.4543,-0.0000) -- (1.4543,-0.0000) -- (1.4543,-0.0000) -- (1.4543,-0.0000) -- (1.4543,-0.0000) -- (1.4543,-0.0000) -- (1.4543,-0.0000) -- (1.4543,-0.0000) -- (1.4543,-0.0000) -- (1.4543,-0.0000) -- (1.4543,-0.0000) -- (1.4543,-0.0000) -- (1.4543,-0.0000) -- (1.4543,-0.0000) -- (1.4543,-0.0000) -- (1.4543,-0.0000) -- (1.4543,-0.0000) -- (1.4546,0.0033) -- (1.4553,0.0131) -- (1.4560,0.0229) -- (1.4566,0.0328) -- (1.4570,0.0425) -- (1.4575,0.0523) -- (1.4578,0.0620) -- (1.4580,0.0718) -- (1.4582,0.0815) -- (1.4582,0.0911) -- (1.4582,0.1008) -- (1.4581,0.1104) -- (1.4579,0.1200) -- (1.4577,0.1296) -- (1.4574,0.1391) -- (1.4569,0.1486) -- (1.4564,0.1581) -- (1.4559,0.1675) -- (1.4552,0.1769) -- (1.4545,0.1863) -- (1.4537,0.1956) -- (1.4528,0.2049) -- (1.4518,0.2141) -- (1.4508,0.2234) -- (1.4497,0.2325) -- (1.4485,0.2417) -- (1.4473,0.2508) -- (1.4459,0.2598) -- (1.4445,0.2688) -- (1.4431,0.2778) -- (1.4415,0.2867) -- (1.4399,0.2956) -- (1.4382,0.3044) -- (1.4365,0.3132) -- (1.4347,0.3219) -- (1.4328,0.3306) -- (1.4308,0.3392) -- (1.4288,0.3478) -- (1.4267,0.3563) -- (1.4246,0.3648) -- (1.4224,0.3732) -- (1.4201,0.3816) -- (1.4178,0.3899) -- (1.4154,0.3981) -- (1.4129,0.4063) -- (1.4104,0.4145) -- (1.4079,0.4226) -- (1.4053,0.4306) -- (1.4026,0.4385) -- (1.3999,0.4464) -- (1.3971,0.4543) -- (1.3942,0.4620) -- (1.3914,0.4698) -- (1.3884,0.4774) -- (1.3854,0.4850) -- (1.3824,0.4925) -- (1.3793,0.5000) -- (1.3762,0.5074) -- (1.3730,0.5147) -- (1.3698,0.5219) -- (1.3665,0.5291) -- (1.3632,0.5362) -- (1.3599,0.5433) -- (1.3565,0.5503) -- (1.3530,0.5572) -- (1.3496,0.5640) -- (1.3461,0.5708) -- (1.3443,0.5742) -- (1.3429,0.5769) -- (1.3414,0.5796) -- (1.3400,0.5823) -- (1.3385,0.5850) -- (1.3371,0.5876) -- (1.3356,0.5903) -- (1.3341,0.5930) -- (1.3326,0.5956) -- (1.3312,0.5983) -- (1.3297,0.6009) -- (1.3282,0.6035) -- (1.3266,0.6062) -- (1.3251,0.6088) -- (1.3236,0.6114) -- (1.3221,0.6140) -- (1.3205,0.6166) -- (1.3190,0.6191) -- (1.3174,0.6217) -- (1.3159,0.6243) -- (1.3143,0.6268) -- (1.3128,0.6294) -- (1.3112,0.6319) -- (1.3096,0.6344) -- (1.3080,0.6370) -- (1.3064,0.6395) -- (1.3048,0.6420) -- (1.3032,0.6445) -- (1.3016,0.6470) -- (1.3000,0.6495) -- (1.2984,0.6519) -- (1.2967,0.6544) -- (1.2951,0.6569) -- (1.2934,0.6593) -- (1.2918,0.6617) -- (1.2901,0.6642) -- (1.2885,0.6666) -- (1.2868,0.6690) -- (1.2851,0.6714) -- (1.2835,0.6738) -- (1.2818,0.6762) -- (1.2801,0.6786) -- (1.2784,0.6810) -- (1.2767,0.6833) -- (1.2750,0.6857) -- (1.2733,0.6880) -- (1.2716,0.6904) -- (1.2699,0.6927) -- (1.2681,0.6950) -- (1.2664,0.6973) -- (1.2647,0.6996) -- (1.2629,0.7019) -- (1.2612,0.7042) -- (1.2594,0.7065) -- (1.2577,0.7088) -- (1.2559,0.7110) -- (1.2541,0.7133) -- (1.2524,0.7155) -- (1.2506,0.7178) -- (1.2488,0.7200) -- (1.2470,0.7222) -- (1.2452,0.7244) -- (1.2434,0.7266) -- (1.2416,0.7288) -- (1.2398,0.7310) -- (1.2380,0.7332) -- (1.2362,0.7353) -- (1.2344,0.7375) -- (1.2326,0.7396) -- (1.2307,0.7418) -- (1.2289,0.7439) -- (1.2271,0.7460) -- (1.2252,0.7481) -- (1.2234,0.7502) -- (1.2215,0.7523) -- (1.2197,0.7544) -- (1.2178,0.7565) -- (1.2160,0.7585) -- (1.2141,0.7606) -- (1.2122,0.7626) -- (1.2104,0.7647) -- (1.2085,0.7667) -- (1.2066,0.7687) -- (1.2047,0.7707) -- (1.2028,0.7727) -- (1.2010,0.7747) -- (1.1991,0.7767) -- (1.1972,0.7787) -- (1.1953,0.7807) -- (1.1934,0.7826) -- (1.1914,0.7846) -- (1.1895,0.7865) -- (1.1876,0.7884) -- (1.1857,0.7903) -- (1.1838,0.7923) -- (1.1819,0.7942) -- (1.1799,0.7961) -- (1.1780,0.7979) -- (1.1761,0.7998) -- (1.1741,0.8017) -- (1.1722,0.8035) -- (1.1702,0.8054) -- (1.1683,0.8072) -- (1.1664,0.8090) -- (1.1644,0.8109) -- (1.1625,0.8127) -- (1.1605,0.8145) -- (1.1585,0.8163) -- (1.1566,0.8180) -- (1.1546,0.8198) -- (1.1526,0.8216) -- (1.1507,0.8233) -- (1.1487,0.8251) -- (1.1467,0.8268) -- (1.1448,0.8285) -- (1.1428,0.8302) -- (1.1408,0.8320) -- (1.1388,0.8337) -- (1.1368,0.8353) -- (1.1348,0.8370) -- (1.1328,0.8387) -- (1.1309,0.8403) -- (1.1289,0.8420) -- (1.1269,0.8436) -- (1.1249,0.8453) -- (1.1229,0.8469) -- (1.1209,0.8485) -- (1.1189,0.8501) -- (1.1169,0.8517) -- (1.1149,0.8533) -- (1.1128,0.8549) -- (1.1108,0.8564) -- (1.1088,0.8580) -- (1.1041,0.8616) -- (1.0988,0.8656) -- (1.0935,0.8696) -- (1.0882,0.8734) -- (1.0829,0.8772) -- (1.0776,0.8809) -- (1.0723,0.8846) -- (1.0669,0.8882) -- (1.0616,0.8917) -- (1.0563,0.8952) -- (1.0510,0.8986) -- (1.0456,0.9020) -- (1.0403,0.9053) -- (1.0350,0.9085) -- (1.0297,0.9116) -- (1.0243,0.9147) -- (1.0190,0.9178) -- (1.0137,0.9207) -- (1.0084,0.9237) -- (1.0031,0.9265) -- (0.9978,0.9293) -- (0.9925,0.9320) -- (0.9872,0.9347) -- (0.9819,0.9373) -- (0.9767,0.9398) -- (0.9714,0.9423) -- (0.9662,0.9448) -- (0.9609,0.9471) -- (0.9557,0.9494) -- (0.9505,0.9517) -- (0.9453,0.9539) -- (0.9401,0.9560) -- (0.9349,0.9581) -- (0.9298,0.9601) -- (0.9246,0.9621) -- (0.9195,0.9640) -- (0.9144,0.9659) -- (0.9093,0.9677) -- (0.9042,0.9694) -- (0.8992,0.9711) -- (0.8941,0.9728) -- (0.8891,0.9743) -- (0.8841,0.9759) -- (0.8792,0.9774) -- (0.8742,0.9788) -- (0.8693,0.9802) -- (0.8644,0.9815) -- (0.8595,0.9828) -- (0.8546,0.9840) -- (0.8498,0.9852) -- (0.8450,0.9863) -- (0.8402,0.9874) -- (0.8354,0.9884) -- (0.8307,0.9894) -- (0.8260,0.9903) -- (0.8213,0.9912) -- (0.8166,0.9920) -- (0.8120,0.9928) -- (0.8074,0.9936) -- (0.8029,0.9943) -- (0.7983,0.9949) -- (0.7938,0.9956) -- (0.7893,0.9961) -- (0.7849,0.9967) -- (0.7805,0.9971) -- (0.7761,0.9976) -- (0.7730,0.9979) -- (0.7723,0.9980) -- (0.7716,0.9980) -- (0.7709,0.9981) -- (0.7702,0.9981) -- (0.7695,0.9982) -- (0.7688,0.9983) -- (0.7681,0.9983) -- (0.7675,0.9984) -- (0.7668,0.9984) -- (0.7661,0.9985) -- (0.7654,0.9985) -- (0.7647,0.9986) -- (0.7640,0.9986) -- (0.7633,0.9987) -- (0.7626,0.9987) -- (0.7619,0.9988) -- (0.7612,0.9988) -- (0.7605,0.9989) -- (0.7598,0.9989) -- (0.7592,0.9990) -- (0.7585,0.9990) -- (0.7578,0.9991) -- (0.7571,0.9991) -- (0.7564,0.9991) -- (0.7557,0.9992) -- (0.7550,0.9992) -- (0.7543,0.9993) -- (0.7536,0.9993) -- (0.7529,0.9993) -- (0.7522,0.9994) -- (0.7515,0.9994) -- (0.7508,0.9994) -- (0.7502,0.9995) -- (0.7495,0.9995) -- (0.7488,0.9995) -- (0.7481,0.9996) -- (0.7474,0.9996) -- (0.7467,0.9996) -- (0.7460,0.9996) -- (0.7453,0.9997) -- (0.7446,0.9997) -- (0.7439,0.9997) -- (0.7432,0.9997) -- (0.7425,0.9998) -- (0.7418,0.9998) -- (0.7411,0.9998) -- (0.7405,0.9998) -- (0.7398,0.9998) -- (0.7391,0.9999) -- (0.7384,0.9999) -- (0.7377,0.9999) -- (0.7370,0.9999) -- (0.7363,0.9999) -- (0.7356,0.9999) -- (0.7349,0.9999) -- (0.7342,1.0000) -- (0.7335,1.0000) -- (0.7328,1.0000) -- (0.7321,1.0000) -- (0.7314,1.0000) -- (0.7307,1.0000) -- (0.7301,1.0000) -- (0.7294,1.0000) -- (0.7287,1.0000) -- (0.7280,1.0000) -- (0.7273,1.0000) -- cycle}
\newcommand{\figBSofa}{(-0.5928,1.0000) -- (-0.5954,1.0000) -- (-0.5980,1.0000) -- (-0.6006,0.9999) -- (-0.6032,0.9999) -- (-0.6058,0.9998) -- (-0.6084,0.9998) -- (-0.6110,0.9997) -- (-0.6136,0.9996) -- (-0.6162,0.9995) -- (-0.6188,0.9993) -- (-0.6214,0.9992) -- (-0.6240,0.9990) -- (-0.6266,0.9989) -- (-0.6292,0.9987) -- (-0.6318,0.9985) -- (-0.6344,0.9983) -- (-0.6370,0.9980) -- (-0.6396,0.9978) -- (-0.6421,0.9976) -- (-0.6447,0.9973) -- (-0.6473,0.9970) -- (-0.6499,0.9967) -- (-0.6525,0.9964) -- (-0.6551,0.9961) -- (-0.6577,0.9958) -- (-0.6602,0.9954) -- (-0.6628,0.9951) -- (-0.6654,0.9947) -- (-0.6680,0.9943) -- (-0.6705,0.9939) -- (-0.6731,0.9935) -- (-0.6757,0.9931) -- (-0.6782,0.9926) -- (-0.6808,0.9922) -- (-0.6834,0.9917) -- (-0.6859,0.9913) -- (-0.6885,0.9908) -- (-0.6910,0.9903) -- (-0.6936,0.9897) -- (-0.6961,0.9892) -- (-0.6987,0.9887) -- (-0.7012,0.9881) -- (-0.7037,0.9875) -- (-0.7063,0.9869) -- (-0.7088,0.9864) -- (-0.7113,0.9857) -- (-0.7139,0.9851) -- (-0.7164,0.9845) -- (-0.7189,0.9838) -- (-0.7214,0.9832) -- (-0.7239,0.9825) -- (-0.7264,0.9818) -- (-0.7290,0.9811) -- (-0.7315,0.9804) -- (-0.7340,0.9797) -- (-0.7364,0.9789) -- (-0.7389,0.9782) -- (-0.7414,0.9774) -- (-0.7439,0.9766) -- (-0.7464,0.9758) -- (-0.7489,0.9750) -- (-0.7513,0.9742) -- (-0.7538,0.9734) -- (-0.7563,0.9725) -- (-0.7587,0.9717) -- (-0.7612,0.9708) -- (-0.7650,0.9694) -- (-0.7703,0.9674) -- (-0.7757,0.9653) -- (-0.7811,0.9632) -- (-0.7865,0.9610) -- (-0.7920,0.9586) -- (-0.7975,0.9562) -- (-0.8030,0.9537) -- (-0.8086,0.9511) -- (-0.8142,0.9484) -- (-0.8198,0.9457) -- (-0.8255,0.9428) -- (-0.8312,0.9398) -- (-0.8369,0.9368) -- (-0.8426,0.9336) -- (-0.8483,0.9304) -- (-0.8541,0.9271) -- (-0.8598,0.9236) -- (-0.8656,0.9201) -- (-0.8714,0.9165) -- (-0.8772,0.9128) -- (-0.8830,0.9089) -- (-0.8889,0.9050) -- (-0.8947,0.9010) -- (-0.9005,0.8969) -- (-0.9063,0.8927) -- (-0.9121,0.8884) -- (-0.9179,0.8840) -- (-0.9238,0.8795) -- (-0.9296,0.8749) -- (-0.9353,0.8702) -- (-0.9411,0.8654) -- (-0.9469,0.8605) -- (-0.9526,0.8555) -- (-0.9584,0.8504) -- (-0.9641,0.8452) -- (-0.9698,0.8399) -- (-0.9754,0.8345) -- (-0.9811,0.8290) -- (-0.9867,0.8234) -- (-0.9923,0.8177) -- (-0.9978,0.8120) -- (-1.0034,0.8061) -- (-1.0089,0.8001) -- (-1.0143,0.7940) -- (-1.0197,0.7879) -- (-1.0251,0.7816) -- (-1.0304,0.7752) -- (-1.0357,0.7688) -- (-1.0410,0.7623) -- (-1.0462,0.7556) -- (-1.0513,0.7489) -- (-1.0564,0.7421) -- (-1.0615,0.7352) -- (-1.0665,0.7282) -- (-1.0714,0.7211) -- (-1.0763,0.7139) -- (-1.0811,0.7066) -- (-1.0859,0.6993) -- (-1.0906,0.6919) -- (-1.0952,0.6843) -- (-1.0998,0.6767) -- (-1.1043,0.6690) -- (-1.1087,0.6613) -- (-1.1131,0.6534) -- (-1.1174,0.6455) -- (-1.1216,0.6375) -- (-1.1258,0.6294) -- (-1.1299,0.6212) -- (-1.1339,0.6130) -- (-1.1378,0.6047) -- (-1.1416,0.5963) -- (-1.1454,0.5878) -- (-1.1491,0.5793) -- (-1.1527,0.5707) -- (-1.1562,0.5620) -- (-1.1596,0.5533) -- (-1.1629,0.5445) -- (-1.1662,0.5356) -- (-1.1693,0.5267) -- (-1.1724,0.5177) -- (-1.1754,0.5087) -- (-1.1783,0.4996) -- (-1.1810,0.4904) -- (-1.1837,0.4812) -- (-1.1863,0.4719) -- (-1.1888,0.4626) -- (-1.1912,0.4532) -- (-1.1935,0.4438) -- (-1.1957,0.4343) -- (-1.1978,0.4248) -- (-1.1998,0.4152) -- (-1.2017,0.4056) -- (-1.2035,0.3960) -- (-1.2052,0.3863) -- (-1.2068,0.3765) -- (-1.2082,0.3668) -- (-1.2096,0.3570) -- (-1.2109,0.3471) -- (-1.2120,0.3373) -- (-1.2130,0.3274) -- (-1.2140,0.3174) -- (-1.2148,0.3075) -- (-1.2155,0.2975) -- (-1.2161,0.2875) -- (-1.2166,0.2775) -- (-1.2170,0.2674) -- (-1.2172,0.2573) -- (-1.2174,0.2473) -- (-1.2174,0.2372) -- (-1.2174,0.2271) -- (-1.2172,0.2169) -- (-1.2169,0.2068) -- (-1.2165,0.1967) -- (-1.2159,0.1865) -- (-1.2153,0.1764) -- (-1.2145,0.1662) -- (-1.2137,0.1561) -- (-1.2127,0.1459) -- (-1.2116,0.1358) -- (-1.2104,0.1256) -- (-1.2090,0.1155) -- (-1.2076,0.1054) -- (-1.2060,0.0953) -- (-1.2044,0.0852) -- (-1.2026,0.0751) -- (-1.2007,0.0650) -- (-1.1987,0.0549) -- (-1.1965,0.0449) -- (-1.1943,0.0349) -- (-1.1919,0.0249) -- (-1.1895,0.0149) -- (-1.1869,0.0050) -- (-1.1856,-0.0000) -- (-1.1856,-0.0000) -- (-1.1856,-0.0000) -- (-1.1856,-0.0000) -- (-1.1856,-0.0000) -- (-1.1856,-0.0000) -- (-1.1856,-0.0000) -- (-1.1856,-0.0000) -- (-1.1856,-0.0000) -- (-1.1856,-0.0000) -- (-1.1856,-0.0000) -- (-1.1856,-0.0000) -- (-1.1856,-0.0000) -- (-1.1856,-0.0000) -- (-1.1856,-0.0000) -- (-1.1856,-0.0000) -- (-1.1856,-0.0000) -- (-1.1856,-0.0000) -- (-1.1856,-0.0000) -- (-1.1856,-0.0000) -- (-1.1856,-0.0000) -- (-1.1856,-0.0000) -- (-1.1856,-0.0000) -- (-1.1856,-0.0000) -- (-1.1856,-0.0000) -- (-1.1856,-0.0000) -- (-1.1856,-0.0000) -- (-1.1856,-0.0000) -- (-1.1856,-0.0000) -- (-1.1856,-0.0000) -- (-1.1856,-0.0000) -- (-1.1856,-0.0000) -- (-1.1856,-0.0000) -- (-1.1856,-0.0000) -- (-1.1856,-0.0000) -- (-1.1856,-0.0000) -- (-1.1856,-0.0000) -- (-1.1856,-0.0000) -- (-1.1856,-0.0000) -- (-1.1856,-0.0000) -- (-1.1856,-0.0000) -- (-1.1856,-0.0000) -- (-1.1856,-0.0000) -- (-1.1856,-0.0000) -- (-1.1856,-0.0000) -- (-1.1856,-0.0000) -- (-1.1856,-0.0000) -- (-1.1856,-0.0000) -- (-1.1856,-0.0000) -- (-1.1856,-0.0000) -- (-1.1856,-0.0000) -- (-1.1856,-0.0000) -- (-1.1856,-0.0000) -- (-1.1856,-0.0000) -- (-1.1856,-0.0000) -- (-1.1856,-0.0000) -- (-1.1856,-0.0000) -- (-1.1856,-0.0000) -- (-1.1856,-0.0000) -- (-1.1856,-0.0000) -- (-1.1856,-0.0000) -- (-1.1856,-0.0000) -- (-1.1856,-0.0000) -- (-1.1856,-0.0000) -- (-1.1856,-0.0000) -- (-1.1856,-0.0000) -- (-1.1856,0.0000) -- (-0.5928,0.0000) -- (-0.5911,0.0000) -- (-0.5893,0.0000) -- (-0.5876,0.0000) -- (-0.5858,0.0000) -- (-0.5841,0.0001) -- (-0.5824,0.0001) -- (-0.5806,0.0001) -- (-0.5789,0.0002) -- (-0.5772,0.0002) -- (-0.5754,0.0003) -- (-0.5737,0.0004) -- (-0.5720,0.0004) -- (-0.5702,0.0005) -- (-0.5685,0.0006) -- (-0.5668,0.0007) -- (-0.5650,0.0008) -- (-0.5633,0.0009) -- (-0.5616,0.0010) -- (-0.5599,0.0011) -- (-0.5581,0.0012) -- (-0.5564,0.0013) -- (-0.5547,0.0015) -- (-0.5529,0.0016) -- (-0.5512,0.0017) -- (-0.5495,0.0019) -- (-0.5477,0.0020) -- (-0.5460,0.0022) -- (-0.5443,0.0024) -- (-0.5426,0.0025) -- (-0.5408,0.0027) -- (-0.5391,0.0029) -- (-0.5374,0.0031) -- (-0.5357,0.0033) -- (-0.5339,0.0035) -- (-0.5322,0.0037) -- (-0.5305,0.0039) -- (-0.5288,0.0041) -- (-0.5271,0.0043) -- (-0.5253,0.0046) -- (-0.5236,0.0048) -- (-0.5219,0.0050) -- (-0.5202,0.0053) -- (-0.5185,0.0056) -- (-0.5168,0.0058) -- (-0.5150,0.0061) -- (-0.5133,0.0064) -- (-0.5116,0.0066) -- (-0.5099,0.0069) -- (-0.5082,0.0072) -- (-0.5065,0.0075) -- (-0.5048,0.0078) -- (-0.5031,0.0081) -- (-0.5014,0.0084) -- (-0.4997,0.0087) -- (-0.4980,0.0091) -- (-0.4963,0.0094) -- (-0.4946,0.0097) -- (-0.4929,0.0101) -- (-0.4912,0.0104) -- (-0.4895,0.0108) -- (-0.4878,0.0112) -- (-0.4861,0.0115) -- (-0.4844,0.0119) -- (-0.4827,0.0123) -- (-0.4810,0.0127) -- (-0.4793,0.0131) -- (-0.4776,0.0134) -- (-0.4759,0.0138) -- (-0.4742,0.0143) -- (-0.4725,0.0147) -- (-0.4709,0.0151) -- (-0.4692,0.0155) -- (-0.4675,0.0159) -- (-0.4658,0.0164) -- (-0.4641,0.0168) -- (-0.4625,0.0173) -- (-0.4608,0.0177) -- (-0.4591,0.0182) -- (-0.4575,0.0187) -- (-0.4558,0.0191) -- (-0.4541,0.0196) -- (-0.4525,0.0201) -- (-0.4508,0.0206) -- (-0.4491,0.0211) -- (-0.4475,0.0216) -- (-0.4458,0.0221) -- (-0.4441,0.0226) -- (-0.4425,0.0231) -- (-0.4408,0.0236) -- (-0.4392,0.0242) -- (-0.4375,0.0247) -- (-0.4359,0.0253) -- (-0.4342,0.0258) -- (-0.4326,0.0264) -- (-0.4310,0.0269) -- (-0.4293,0.0275) -- (-0.4277,0.0280) -- (-0.4260,0.0286) -- (-0.4244,0.0292) -- (-0.4223,0.0300) -- (-0.4188,0.0312) -- (-0.4154,0.0325) -- (-0.4120,0.0338) -- (-0.4086,0.0352) -- (-0.4053,0.0365) -- (-0.4020,0.0378) -- (-0.3987,0.0392) -- (-0.3955,0.0406) -- (-0.3923,0.0420) -- (-0.3892,0.0434) -- (-0.3861,0.0448) -- (-0.3830,0.0462) -- (-0.3800,0.0476) -- (-0.3770,0.0491) -- (-0.3741,0.0505) -- (-0.3711,0.0520) -- (-0.3683,0.0534) -- (-0.3654,0.0549) -- (-0.3626,0.0564) -- (-0.3598,0.0579) -- (-0.3571,0.0594) -- (-0.3544,0.0609) -- (-0.3517,0.0624) -- (-0.3491,0.0639) -- (-0.3465,0.0654) -- (-0.3439,0.0670) -- (-0.3414,0.0685) -- (-0.3389,0.0701) -- (-0.3365,0.0716) -- (-0.3340,0.0731) -- (-0.3316,0.0747) -- (-0.3293,0.0763) -- (-0.3270,0.0778) -- (-0.3247,0.0794) -- (-0.3224,0.0809) -- (-0.3202,0.0825) -- (-0.3180,0.0841) -- (-0.3158,0.0856) -- (-0.3137,0.0872) -- (-0.3116,0.0888) -- (-0.3095,0.0904) -- (-0.3075,0.0919) -- (-0.3055,0.0935) -- (-0.3035,0.0951) -- (-0.3016,0.0966) -- (-0.2997,0.0982) -- (-0.2978,0.0998) -- (-0.2959,0.1014) -- (-0.2941,0.1029) -- (-0.2923,0.1045) -- (-0.2905,0.1061) -- (-0.2888,0.1076) -- (-0.2871,0.1092) -- (-0.2854,0.1107) -- (-0.2838,0.1123) -- (-0.2821,0.1138) -- (-0.2805,0.1154) -- (-0.2790,0.1169) -- (-0.2774,0.1185) -- (-0.2759,0.1200) -- (-0.2744,0.1215) -- (-0.2730,0.1231) -- (-0.2715,0.1246) -- (-0.2701,0.1261) -- (-0.2687,0.1276) -- (-0.2674,0.1291) -- (-0.2660,0.1306) -- (-0.2647,0.1321) -- (-0.2634,0.1336) -- (-0.2622,0.1351) -- (-0.2609,0.1366) -- (-0.2597,0.1381) -- (-0.2585,0.1395) -- (-0.2574,0.1410) -- (-0.2562,0.1424) -- (-0.2551,0.1439) -- (-0.2540,0.1453) -- (-0.2529,0.1468) -- (-0.2519,0.1482) -- (-0.2508,0.1496) -- (-0.2498,0.1510) -- (-0.2488,0.1524) -- (-0.2479,0.1538) -- (-0.2469,0.1552) -- (-0.2460,0.1566) -- (-0.2451,0.1580) -- (-0.2442,0.1594) -- (-0.2433,0.1607) -- (-0.2425,0.1621) -- (-0.2416,0.1634) -- (-0.2408,0.1647) -- (-0.2400,0.1661) -- (-0.2392,0.1674) -- (-0.2385,0.1687) -- (-0.2377,0.1700) -- (-0.2370,0.1713) -- (-0.2363,0.1726) -- (-0.2356,0.1738) -- (-0.2350,0.1751) -- (-0.2343,0.1764) -- (-0.2337,0.1776) -- (-0.2330,0.1789) -- (-0.2324,0.1801) -- (-0.2318,0.1813) -- (-0.2313,0.1825) -- (-0.2307,0.1837) -- (-0.2302,0.1849) -- (-0.2296,0.1861) -- (-0.2291,0.1873) -- (-0.2286,0.1884) -- (-0.2281,0.1896) -- (-0.2277,0.1908) -- (-0.2272,0.1919) -- (-0.2268,0.1930) -- (-0.2263,0.1941) -- (-0.2259,0.1953) -- (-0.2255,0.1964) -- (-0.2251,0.1975) -- (-0.2247,0.1985) -- (-0.2244,0.1996) -- (-0.2240,0.2007) -- (-0.2237,0.2017) -- (-0.2233,0.2028) -- (-0.2230,0.2038) -- (-0.2227,0.2049) -- (-0.2224,0.2059) -- (-0.2221,0.2069) -- (-0.2218,0.2079) -- (-0.2215,0.2089) -- (-0.2213,0.2099) -- (-0.2210,0.2109) -- (-0.2208,0.2118) -- (-0.2206,0.2128) -- (-0.2203,0.2138) -- (-0.2201,0.2147) -- (-0.2199,0.2156) -- (-0.2197,0.2166) -- (-0.2196,0.2175) -- (-0.2194,0.2184) -- (-0.2192,0.2193) -- (-0.2191,0.2202) -- (-0.2189,0.2211) -- (-0.2188,0.2220) -- (-0.2186,0.2228) -- (-0.2185,0.2237) -- (-0.2184,0.2246) -- (-0.2183,0.2254) -- (-0.2182,0.2263) -- (-0.2181,0.2271) -- (-0.2180,0.2279) -- (-0.2179,0.2287) -- (-0.2178,0.2296) -- (-0.2178,0.2304) -- (-0.2177,0.2312) -- (-0.2177,0.2319) -- (-0.2176,0.2327) -- (-0.2176,0.2335) -- (-0.2175,0.2343) -- (-0.2175,0.2350) -- (-0.2175,0.2358) -- (-0.2175,0.2366) -- (-0.2174,0.2373) -- (-0.2174,0.2380) -- (-0.2174,0.2388) -- (-0.2174,0.2395) -- (-0.2175,0.2402) -- (-0.2175,0.2409) -- (-0.2175,0.2417) -- (-0.2175,0.2424) -- (-0.2175,0.2431) -- (-0.2176,0.2438) -- (-0.2176,0.2445) -- (-0.2177,0.2451) -- (-0.2177,0.2458) -- (-0.2178,0.2465) -- (-0.2178,0.2472) -- (-0.2179,0.2478) -- (-0.2180,0.2485) -- (-0.2180,0.2491) -- (-0.2181,0.2498) -- (-0.2182,0.2504) -- (-0.2183,0.2511) -- (-0.2184,0.2517) -- (-0.2185,0.2524) -- (-0.2186,0.2530) -- (-0.2187,0.2536) -- (-0.2188,0.2543) -- (-0.2189,0.2549) -- (-0.2190,0.2555) -- (-0.2191,0.2561) -- (-0.2192,0.2567) -- (-0.2194,0.2574) -- (-0.2195,0.2580) -- (-0.2196,0.2586) -- (-0.2198,0.2592) -- (-0.2199,0.2598) -- (-0.2201,0.2604) -- (-0.2202,0.2610) -- (-0.2204,0.2616) -- (-0.2212,0.2647) -- (-0.2228,0.2707) -- (-0.2242,0.2767) -- (-0.2255,0.2827) -- (-0.2267,0.2887) -- (-0.2278,0.2946) -- (-0.2289,0.3006) -- (-0.2298,0.3065) -- (-0.2306,0.3124) -- (-0.2313,0.3182) -- (-0.2319,0.3241) -- (-0.2324,0.3299) -- (-0.2329,0.3357) -- (-0.2332,0.3415) -- (-0.2334,0.3472) -- (-0.2336,0.3529) -- (-0.2336,0.3586) -- (-0.2335,0.3642) -- (-0.2334,0.3699) -- (-0.2332,0.3754) -- (-0.2328,0.3810) -- (-0.2324,0.3865) -- (-0.2319,0.3920) -- (-0.2313,0.3974) -- (-0.2306,0.4028) -- (-0.2298,0.4081) -- (-0.2289,0.4134) -- (-0.2280,0.4187) -- (-0.2270,0.4239) -- (-0.2258,0.4291) -- (-0.2246,0.4342) -- (-0.2233,0.4393) -- (-0.2220,0.4443) -- (-0.2205,0.4493) -- (-0.2190,0.4542) -- (-0.2174,0.4591) -- (-0.2157,0.4639) -- (-0.2139,0.4687) -- (-0.2121,0.4734) -- (-0.2102,0.4781) -- (-0.2082,0.4827) -- (-0.2061,0.4872) -- (-0.2040,0.4917) -- (-0.2018,0.4961) -- (-0.1995,0.5005) -- (-0.1972,0.5048) -- (-0.1948,0.5090) -- (-0.1923,0.5132) -- (-0.1898,0.5173) -- (-0.1871,0.5213) -- (-0.1845,0.5253) -- (-0.1817,0.5292) -- (-0.1790,0.5331) -- (-0.1761,0.5368) -- (-0.1732,0.5405) -- (-0.1702,0.5442) -- (-0.1672,0.5477) -- (-0.1641,0.5512) -- (-0.1610,0.5546) -- (-0.1578,0.5580) -- (-0.1545,0.5613) -- (-0.1513,0.5645) -- (-0.1479,0.5676) -- (-0.1445,0.5706) -- (-0.1411,0.5736) -- (-0.1376,0.5765) -- (-0.1341,0.5793) -- (-0.1305,0.5821) -- (-0.1269,0.5848) -- (-0.1233,0.5873) -- (-0.1196,0.5898) -- (-0.1158,0.5923) -- (-0.1121,0.5946) -- (-0.1083,0.5969) -- (-0.1044,0.5991) -- (-0.1006,0.6012) -- (-0.0967,0.6032) -- (-0.0927,0.6051) -- (-0.0888,0.6070) -- (-0.0848,0.6088) -- (-0.0807,0.6105) -- (-0.0767,0.6121) -- (-0.0726,0.6136) -- (-0.0685,0.6151) -- (-0.0644,0.6164) -- (-0.0603,0.6177) -- (-0.0562,0.6189) -- (-0.0520,0.6200) -- (-0.0478,0.6210) -- (-0.0436,0.6219) -- (-0.0394,0.6228) -- (-0.0352,0.6235) -- (-0.0309,0.6242) -- (-0.0267,0.6248) -- (-0.0224,0.6253) -- (-0.0182,0.6257) -- (-0.0139,0.6260) -- (-0.0096,0.6262) -- (-0.0053,0.6264) -- (-0.0011,0.6265) -- (0.0032,0.6264) -- (0.0075,0.6263) -- (0.0118,0.6261) -- (0.0160,0.6259) -- (0.0203,0.6255) -- (0.0246,0.6250) -- (0.0288,0.6245) -- (0.0330,0.6239) -- (0.0373,0.6231) -- (0.0415,0.6223) -- (0.0457,0.6215) -- (0.0499,0.6205) -- (0.0541,0.6194) -- (0.0582,0.6183) -- (0.0624,0.6171) -- (0.0665,0.6157) -- (0.0706,0.6143) -- (0.0747,0.6129) -- (0.0787,0.6113) -- (0.0828,0.6096) -- (0.0868,0.6079) -- (0.0907,0.6061) -- (0.0947,0.6042) -- (0.0986,0.6022) -- (0.1025,0.6001) -- (0.1063,0.5980) -- (0.1102,0.5958) -- (0.1140,0.5935) -- (0.1177,0.5911) -- (0.1214,0.5886) -- (0.1251,0.5861) -- (0.1287,0.5834) -- (0.1323,0.5807) -- (0.1359,0.5779) -- (0.1394,0.5751) -- (0.1428,0.5721) -- (0.1462,0.5691) -- (0.1496,0.5660) -- (0.1529,0.5629) -- (0.1562,0.5596) -- (0.1594,0.5563) -- (0.1626,0.5529) -- (0.1657,0.5495) -- (0.1687,0.5460) -- (0.1717,0.5424) -- (0.1747,0.5387) -- (0.1775,0.5349) -- (0.1804,0.5311) -- (0.1831,0.5273) -- (0.1858,0.5233) -- (0.1885,0.5193) -- (0.1910,0.5152) -- (0.1935,0.5111) -- (0.1960,0.5069) -- (0.1984,0.5026) -- (0.2007,0.4983) -- (0.2029,0.4939) -- (0.2051,0.4895) -- (0.2072,0.4849) -- (0.2092,0.4804) -- (0.2111,0.4757) -- (0.2130,0.4711) -- (0.2148,0.4663) -- (0.2166,0.4615) -- (0.2182,0.4567) -- (0.2198,0.4518) -- (0.2213,0.4468) -- (0.2227,0.4418) -- (0.2240,0.4368) -- (0.2252,0.4317) -- (0.2264,0.4265) -- (0.2275,0.4213) -- (0.2285,0.4161) -- (0.2294,0.4108) -- (0.2302,0.4055) -- (0.2309,0.4001) -- (0.2316,0.3947) -- (0.2322,0.3892) -- (0.2326,0.3837) -- (0.2330,0.3782) -- (0.2333,0.3727) -- (0.2335,0.3671) -- (0.2336,0.3614) -- (0.2336,0.3558) -- (0.2335,0.3501) -- (0.2333,0.3443) -- (0.2330,0.3386) -- (0.2327,0.3328) -- (0.2322,0.3270) -- (0.2316,0.3212) -- (0.2310,0.3153) -- (0.2302,0.3094) -- (0.2293,0.3035) -- (0.2284,0.2976) -- (0.2273,0.2916) -- (0.2261,0.2857) -- (0.2249,0.2797) -- (0.2235,0.2737) -- (0.2220,0.2677) -- (0.2204,0.2617) -- (0.2203,0.2613) -- (0.2201,0.2607) -- (0.2200,0.2601) -- (0.2198,0.2595) -- (0.2197,0.2589) -- (0.2196,0.2583) -- (0.2194,0.2577) -- (0.2193,0.2570) -- (0.2192,0.2564) -- (0.2191,0.2558) -- (0.2189,0.2552) -- (0.2188,0.2546) -- (0.2187,0.2540) -- (0.2186,0.2533) -- (0.2185,0.2527) -- (0.2184,0.2521) -- (0.2183,0.2514) -- (0.2182,0.2508) -- (0.2181,0.2501) -- (0.2181,0.2495) -- (0.2180,0.2488) -- (0.2179,0.2482) -- (0.2179,0.2475) -- (0.2178,0.2468) -- (0.2177,0.2462) -- (0.2177,0.2455) -- (0.2176,0.2448) -- (0.2176,0.2441) -- (0.2176,0.2434) -- (0.2175,0.2427) -- (0.2175,0.2420) -- (0.2175,0.2413) -- (0.2175,0.2406) -- (0.2174,0.2399) -- (0.2174,0.2391) -- (0.2174,0.2384) -- (0.2174,0.2377) -- (0.2175,0.2369) -- (0.2175,0.2362) -- (0.2175,0.2354) -- (0.2175,0.2347) -- (0.2176,0.2339) -- (0.2176,0.2331) -- (0.2176,0.2323) -- (0.2177,0.2316) -- (0.2177,0.2308) -- (0.2178,0.2300) -- (0.2179,0.2291) -- (0.2180,0.2283) -- (0.2180,0.2275) -- (0.2181,0.2267) -- (0.2182,0.2258) -- (0.2183,0.2250) -- (0.2185,0.2241) -- (0.2186,0.2233) -- (0.2187,0.2224) -- (0.2188,0.2215) -- (0.2190,0.2207) -- (0.2191,0.2198) -- (0.2193,0.2189) -- (0.2195,0.2180) -- (0.2197,0.2170) -- (0.2198,0.2161) -- (0.2200,0.2152) -- (0.2202,0.2142) -- (0.2205,0.2133) -- (0.2207,0.2123) -- (0.2209,0.2114) -- (0.2212,0.2104) -- (0.2214,0.2094) -- (0.2217,0.2084) -- (0.2220,0.2074) -- (0.2222,0.2064) -- (0.2225,0.2054) -- (0.2228,0.2044) -- (0.2232,0.2033) -- (0.2235,0.2023) -- (0.2238,0.2012) -- (0.2242,0.2002) -- (0.2245,0.1991) -- (0.2249,0.1980) -- (0.2253,0.1969) -- (0.2257,0.1958) -- (0.2261,0.1947) -- (0.2265,0.1936) -- (0.2270,0.1925) -- (0.2274,0.1913) -- (0.2279,0.1902) -- (0.2284,0.1890) -- (0.2289,0.1879) -- (0.2294,0.1867) -- (0.2299,0.1855) -- (0.2304,0.1843) -- (0.2310,0.1831) -- (0.2316,0.1819) -- (0.2321,0.1807) -- (0.2327,0.1795) -- (0.2334,0.1782) -- (0.2340,0.1770) -- (0.2346,0.1757) -- (0.2353,0.1745) -- (0.2360,0.1732) -- (0.2367,0.1719) -- (0.2374,0.1706) -- (0.2381,0.1693) -- (0.2389,0.1680) -- (0.2396,0.1667) -- (0.2404,0.1654) -- (0.2412,0.1641) -- (0.2420,0.1627) -- (0.2429,0.1614) -- (0.2437,0.1600) -- (0.2446,0.1587) -- (0.2455,0.1573) -- (0.2464,0.1559) -- (0.2474,0.1545) -- (0.2483,0.1531) -- (0.2493,0.1517) -- (0.2503,0.1503) -- (0.2514,0.1489) -- (0.2524,0.1475) -- (0.2535,0.1461) -- (0.2546,0.1446) -- (0.2557,0.1432) -- (0.2568,0.1417) -- (0.2580,0.1403) -- (0.2591,0.1388) -- (0.2603,0.1373) -- (0.2616,0.1358) -- (0.2628,0.1344) -- (0.2641,0.1329) -- (0.2654,0.1314) -- (0.2667,0.1299) -- (0.2681,0.1284) -- (0.2694,0.1269) -- (0.2708,0.1253) -- (0.2722,0.1238) -- (0.2737,0.1223) -- (0.2752,0.1208) -- (0.2767,0.1192) -- (0.2782,0.1177) -- (0.2798,0.1162) -- (0.2813,0.1146) -- (0.2830,0.1131) -- (0.2846,0.1115) -- (0.2863,0.1100) -- (0.2880,0.1084) -- (0.2897,0.1068) -- (0.2914,0.1053) -- (0.2932,0.1037) -- (0.2950,0.1021) -- (0.2969,0.1006) -- (0.2987,0.0990) -- (0.3006,0.0974) -- (0.3025,0.0959) -- (0.3045,0.0943) -- (0.3065,0.0927) -- (0.3085,0.0911) -- (0.3106,0.0896) -- (0.3127,0.0880) -- (0.3148,0.0864) -- (0.3169,0.0849) -- (0.3191,0.0833) -- (0.3213,0.0817) -- (0.3235,0.0802) -- (0.3258,0.0786) -- (0.3281,0.0770) -- (0.3305,0.0755) -- (0.3328,0.0739) -- (0.3352,0.0724) -- (0.3377,0.0708) -- (0.3402,0.0693) -- (0.3427,0.0677) -- (0.3452,0.0662) -- (0.3478,0.0647) -- (0.3504,0.0632) -- (0.3531,0.0617) -- (0.3557,0.0601) -- (0.3585,0.0586) -- (0.3612,0.0571) -- (0.3640,0.0557) -- (0.3668,0.0542) -- (0.3697,0.0527) -- (0.3726,0.0512) -- (0.3755,0.0498) -- (0.3785,0.0483) -- (0.3815,0.0469) -- (0.3846,0.0455) -- (0.3876,0.0441) -- (0.3908,0.0427) -- (0.3939,0.0413) -- (0.3971,0.0399) -- (0.4004,0.0385) -- (0.4036,0.0372) -- (0.4069,0.0358) -- (0.4103,0.0345) -- (0.4137,0.0332) -- (0.4171,0.0319) -- (0.4206,0.0306) -- (0.4236,0.0295) -- (0.4252,0.0289) -- (0.4269,0.0283) -- (0.4285,0.0278) -- (0.4301,0.0272) -- (0.4318,0.0266) -- (0.4334,0.0261) -- (0.4351,0.0255) -- (0.4367,0.0250) -- (0.4384,0.0244) -- (0.4400,0.0239) -- (0.4417,0.0234) -- (0.4433,0.0229) -- (0.4450,0.0223) -- (0.4466,0.0218) -- (0.4483,0.0213) -- (0.4500,0.0208) -- (0.4516,0.0203) -- (0.4533,0.0199) -- (0.4550,0.0194) -- (0.4566,0.0189) -- (0.4583,0.0184) -- (0.4600,0.0180) -- (0.4616,0.0175) -- (0.4633,0.0171) -- (0.4650,0.0166) -- (0.4667,0.0162) -- (0.4683,0.0157) -- (0.4700,0.0153) -- (0.4717,0.0149) -- (0.4734,0.0145) -- (0.4751,0.0141) -- (0.4768,0.0136) -- (0.4785,0.0132) -- (0.4801,0.0129) -- (0.4818,0.0125) -- (0.4835,0.0121) -- (0.4852,0.0117) -- (0.4869,0.0113) -- (0.4886,0.0110) -- (0.4903,0.0106) -- (0.4920,0.0103) -- (0.4937,0.0099) -- (0.4954,0.0096) -- (0.4971,0.0092) -- (0.4988,0.0089) -- (0.5005,0.0086) -- (0.5022,0.0083) -- (0.5039,0.0080) -- (0.5056,0.0077) -- (0.5073,0.0074) -- (0.5091,0.0071) -- (0.5108,0.0068) -- (0.5125,0.0065) -- (0.5142,0.0062) -- (0.5159,0.0059) -- (0.5176,0.0057) -- (0.5193,0.0054) -- (0.5210,0.0052) -- (0.5228,0.0049) -- (0.5245,0.0047) -- (0.5262,0.0045) -- (0.5279,0.0042) -- (0.5296,0.0040) -- (0.5314,0.0038) -- (0.5331,0.0036) -- (0.5348,0.0034) -- (0.5365,0.0032) -- (0.5383,0.0030) -- (0.5400,0.0028) -- (0.5417,0.0026) -- (0.5434,0.0024) -- (0.5452,0.0023) -- (0.5469,0.0021) -- (0.5486,0.0020) -- (0.5503,0.0018) -- (0.5521,0.0017) -- (0.5538,0.0015) -- (0.5555,0.0014) -- (0.5573,0.0013) -- (0.5590,0.0011) -- (0.5607,0.0010) -- (0.5624,0.0009) -- (0.5642,0.0008) -- (0.5659,0.0007) -- (0.5676,0.0006) -- (0.5694,0.0005) -- (0.5711,0.0005) -- (0.5728,0.0004) -- (0.5746,0.0003) -- (0.5763,0.0003) -- (0.5780,0.0002) -- (0.5798,0.0002) -- (0.5815,0.0001) -- (0.5832,0.0001) -- (0.5850,0.0001) -- (0.5867,0.0000) -- (0.5884,0.0000) -- (0.5902,0.0000) -- (0.5919,0.0000) -- (1.1856,-0.0000) -- (1.1856,-0.0000) -- (1.1856,-0.0000) -- (1.1856,-0.0000) -- (1.1856,-0.0000) -- (1.1856,-0.0000) -- (1.1856,-0.0000) -- (1.1856,-0.0000) -- (1.1856,-0.0000) -- (1.1856,-0.0000) -- (1.1856,-0.0000) -- (1.1856,-0.0000) -- (1.1856,-0.0000) -- (1.1856,-0.0000) -- (1.1856,-0.0000) -- (1.1856,-0.0000) -- (1.1856,-0.0000) -- (1.1856,-0.0000) -- (1.1856,-0.0000) -- (1.1856,-0.0000) -- (1.1856,-0.0000) -- (1.1856,-0.0000) -- (1.1856,-0.0000) -- (1.1856,-0.0000) -- (1.1856,-0.0000) -- (1.1856,-0.0000) -- (1.1856,-0.0000) -- (1.1856,-0.0000) -- (1.1856,-0.0000) -- (1.1856,-0.0000) -- (1.1856,-0.0000) -- (1.1856,-0.0000) -- (1.1856,-0.0000) -- (1.1856,-0.0000) -- (1.1856,-0.0000) -- (1.1856,-0.0000) -- (1.1856,-0.0000) -- (1.1856,-0.0000) -- (1.1856,-0.0000) -- (1.1856,-0.0000) -- (1.1856,-0.0000) -- (1.1856,-0.0000) -- (1.1856,-0.0000) -- (1.1856,-0.0000) -- (1.1856,-0.0000) -- (1.1856,-0.0000) -- (1.1856,-0.0000) -- (1.1856,-0.0000) -- (1.1856,-0.0000) -- (1.1856,-0.0000) -- (1.1856,-0.0000) -- (1.1856,-0.0000) -- (1.1856,-0.0000) -- (1.1856,-0.0000) -- (1.1856,-0.0000) -- (1.1856,-0.0000) -- (1.1856,-0.0000) -- (1.1856,-0.0000) -- (1.1856,-0.0000) -- (1.1856,-0.0000) -- (1.1856,-0.0000) -- (1.1856,-0.0000) -- (1.1856,-0.0000) -- (1.1856,-0.0000) -- (1.1856,-0.0000) -- (1.1856,-0.0000) -- (1.1865,0.0033) -- (1.1891,0.0132) -- (1.1915,0.0232) -- (1.1939,0.0332) -- (1.1962,0.0432) -- (1.1983,0.0533) -- (1.2003,0.0633) -- (1.2023,0.0734) -- (1.2041,0.0835) -- (1.2058,0.0936) -- (1.2073,0.1037) -- (1.2088,0.1138) -- (1.2102,0.1240) -- (1.2114,0.1341) -- (1.2125,0.1442) -- (1.2135,0.1544) -- (1.2144,0.1645) -- (1.2152,0.1747) -- (1.2158,0.1848) -- (1.2164,0.1950) -- (1.2168,0.2051) -- (1.2171,0.2153) -- (1.2173,0.2254) -- (1.2174,0.2355) -- (1.2174,0.2456) -- (1.2173,0.2557) -- (1.2170,0.2657) -- (1.2167,0.2758) -- (1.2162,0.2858) -- (1.2156,0.2958) -- (1.2149,0.3058) -- (1.2141,0.3158) -- (1.2132,0.3257) -- (1.2122,0.3356) -- (1.2111,0.3455) -- (1.2098,0.3553) -- (1.2085,0.3651) -- (1.2070,0.3749) -- (1.2055,0.3846) -- (1.2038,0.3943) -- (1.2020,0.4040) -- (1.2001,0.4136) -- (1.1982,0.4232) -- (1.1961,0.4327) -- (1.1939,0.4422) -- (1.1916,0.4517) -- (1.1892,0.4610) -- (1.1868,0.4704) -- (1.1842,0.4797) -- (1.1815,0.4889) -- (1.1787,0.4981) -- (1.1759,0.5072) -- (1.1729,0.5162) -- (1.1699,0.5252) -- (1.1667,0.5342) -- (1.1635,0.5430) -- (1.1602,0.5519) -- (1.1568,0.5606) -- (1.1533,0.5693) -- (1.1497,0.5779) -- (1.1460,0.5864) -- (1.1423,0.5949) -- (1.1384,0.6033) -- (1.1345,0.6116) -- (1.1305,0.6199) -- (1.1265,0.6280) -- (1.1223,0.6361) -- (1.1181,0.6442) -- (1.1138,0.6521) -- (1.1095,0.6600) -- (1.1051,0.6678) -- (1.1006,0.6755) -- (1.0960,0.6831) -- (1.0914,0.6906) -- (1.0867,0.6981) -- (1.0819,0.7054) -- (1.0771,0.7127) -- (1.0722,0.7199) -- (1.0673,0.7270) -- (1.0623,0.7340) -- (1.0573,0.7409) -- (1.0522,0.7478) -- (1.0470,0.7545) -- (1.0418,0.7612) -- (1.0366,0.7677) -- (1.0313,0.7742) -- (1.0260,0.7805) -- (1.0206,0.7868) -- (1.0152,0.7930) -- (1.0098,0.7991) -- (1.0043,0.8051) -- (0.9988,0.8110) -- (0.9932,0.8168) -- (0.9876,0.8225) -- (0.9820,0.8281) -- (0.9764,0.8336) -- (0.9707,0.8390) -- (0.9650,0.8443) -- (0.9593,0.8495) -- (0.9536,0.8546) -- (0.9478,0.8596) -- (0.9421,0.8646) -- (0.9363,0.8694) -- (0.9305,0.8741) -- (0.9247,0.8787) -- (0.9189,0.8832) -- (0.9131,0.8877) -- (0.9073,0.8920) -- (0.9015,0.8962) -- (0.8956,0.9003) -- (0.8898,0.9044) -- (0.8840,0.9083) -- (0.8782,0.9121) -- (0.8724,0.9159) -- (0.8666,0.9195) -- (0.8608,0.9230) -- (0.8550,0.9265) -- (0.8493,0.9298) -- (0.8435,0.9331) -- (0.8378,0.9363) -- (0.8321,0.9393) -- (0.8264,0.9423) -- (0.8208,0.9452) -- (0.8151,0.9480) -- (0.8095,0.9507) -- (0.8040,0.9533) -- (0.7984,0.9558) -- (0.7929,0.9582) -- (0.7874,0.9606) -- (0.7820,0.9628) -- (0.7766,0.9650) -- (0.7712,0.9671) -- (0.7659,0.9691) -- (0.7616,0.9707) -- (0.7591,0.9715) -- (0.7567,0.9724) -- (0.7542,0.9732) -- (0.7517,0.9741) -- (0.7493,0.9749) -- (0.7468,0.9757) -- (0.7443,0.9765) -- (0.7418,0.9773) -- (0.7393,0.9780) -- (0.7369,0.9788) -- (0.7344,0.9795) -- (0.7319,0.9803) -- (0.7294,0.9810) -- (0.7269,0.9817) -- (0.7244,0.9824) -- (0.7218,0.9831) -- (0.7193,0.9837) -- (0.7168,0.9844) -- (0.7143,0.9850) -- (0.7118,0.9856) -- (0.7092,0.9863) -- (0.7067,0.9869) -- (0.7042,0.9874) -- (0.7016,0.9880) -- (0.6991,0.9886) -- (0.6965,0.9891) -- (0.6940,0.9896) -- (0.6914,0.9902) -- (0.6889,0.9907) -- (0.6863,0.9912) -- (0.6838,0.9917) -- (0.6812,0.9921) -- (0.6787,0.9926) -- (0.6761,0.9930) -- (0.6735,0.9934) -- (0.6710,0.9939) -- (0.6684,0.9943) -- (0.6658,0.9946) -- (0.6632,0.9950) -- (0.6607,0.9954) -- (0.6581,0.9957) -- (0.6555,0.9961) -- (0.6529,0.9964) -- (0.6503,0.9967) -- (0.6478,0.9970) -- (0.6452,0.9972) -- (0.6426,0.9975) -- (0.6400,0.9978) -- (0.6374,0.9980) -- (0.6348,0.9982) -- (0.6322,0.9984) -- (0.6296,0.9986) -- (0.6270,0.9988) -- (0.6244,0.9990) -- (0.6218,0.9992) -- (0.6192,0.9993) -- (0.6166,0.9994) -- (0.6140,0.9995) -- (0.6114,0.9997) -- (0.6088,0.9997) -- (0.6062,0.9998) -- (0.6036,0.9999) -- (0.6010,0.9999) -- (0.5984,1.0000) -- (0.5958,1.0000) -- (0.5932,1.0000) -- cycle}

\title{The Moving Sofa Problem in Angled Hallways}
\author{Jerry Anunrojwong\thanks{Yale University. \texttt{jerry.anunrojwong@yale.edu}}}
\date{\today\\[4\baselineskip]
  \input{fig/fig_hero}\\[1\baselineskip]
  {\small The optimal sofa turning a corner of $60^\circ$, $90^\circ$, $125^\circ$ and $150^\circ$ in a hallway of unit width.}}

\begin{document}

\frontmatter
\maketitle
\begingroup
\makeatletter
\renewcommand{\@makeschapterhead}[1]{{\vspace*{-8\p@}\parindent\z@\raggedright\normalfont
  \interlinepenalty\@M\Huge\bfseries #1\par\nobreak\vskip 20\p@}}
\makeatother
\chapter*{Abstract}
\endgroup
\addcontentsline{toc}{chapter}{\protect\numberline{~}Abstract}

How large a planar shape can turn a corner in a hallway of unit width? For each turning angle $0<\theta<\pi$ we determine the maximum area $\mu(\theta)$ among compact connected shapes and identify all shapes attaining it. The maximum area is smallest at $\theta_c\approx136.672^\circ$, where $\mu(\theta_c)=1.8674\ldots$ and, up to congruence, exactly two shapes are optimal. At every other angle the optimal shape is unique up to congruence.

Below $\theta_c$ the optimal shape belongs to a family that contains Gerver's sofa at a right angle, where we recover Baek's theorem. Above $\theta_c$ it is a convex teardrop. At $\theta_c$ both are optimal, and they turn in opposite directions: the first follows the turn of the hallway, while the teardrop comes out back first. The first family changes with the angle. Up to $\varphi^*\approx68.908^\circ$ the inner corner touches the sofa throughout the turn, and the inner walls never do. Beyond $\varphi^*$ the inner walls also touch the sofa, in five phases: the first inner wall, then that wall and the corner, a middle phase, then the corner and the second wall, and finally that wall alone. In the middle phase the corner touches alone up to about $93.757^\circ$, and together with both walls beyond. At about $109.721^\circ$ the two phases in which a wall and the corner touch together disappear, leaving three.

The proof follows Baek's strategy: bound the area of every sofa by a quantity that depends concavely on its shape, and show that the proposed shape maximizes it. For acute and right angles his bound extends directly. For obtuse angles the path of the inner corner can loop, and the bound can then subtract some area twice. We show that the bound still holds, using an exact formula for how concave it is. For the sofa that turns the other way we construct a new concave bound, maximized by the teardrop. Equality in each bound determines the optimal shape, which gives uniqueness. We prove the required inequalities analytically.

\medskip
\noindent\textbf{Formalization.} The main theorem and every numbered result of the paper are formally verified in Lean~4; see \url{https://github.com/jerryanunroj/sofa-lean}.

\noindent\textbf{Use of AI.} The author thanks Claude Opus 5.5, Claude Fable 5.2, and ChatGPT Astra 6.2 for research assistance.

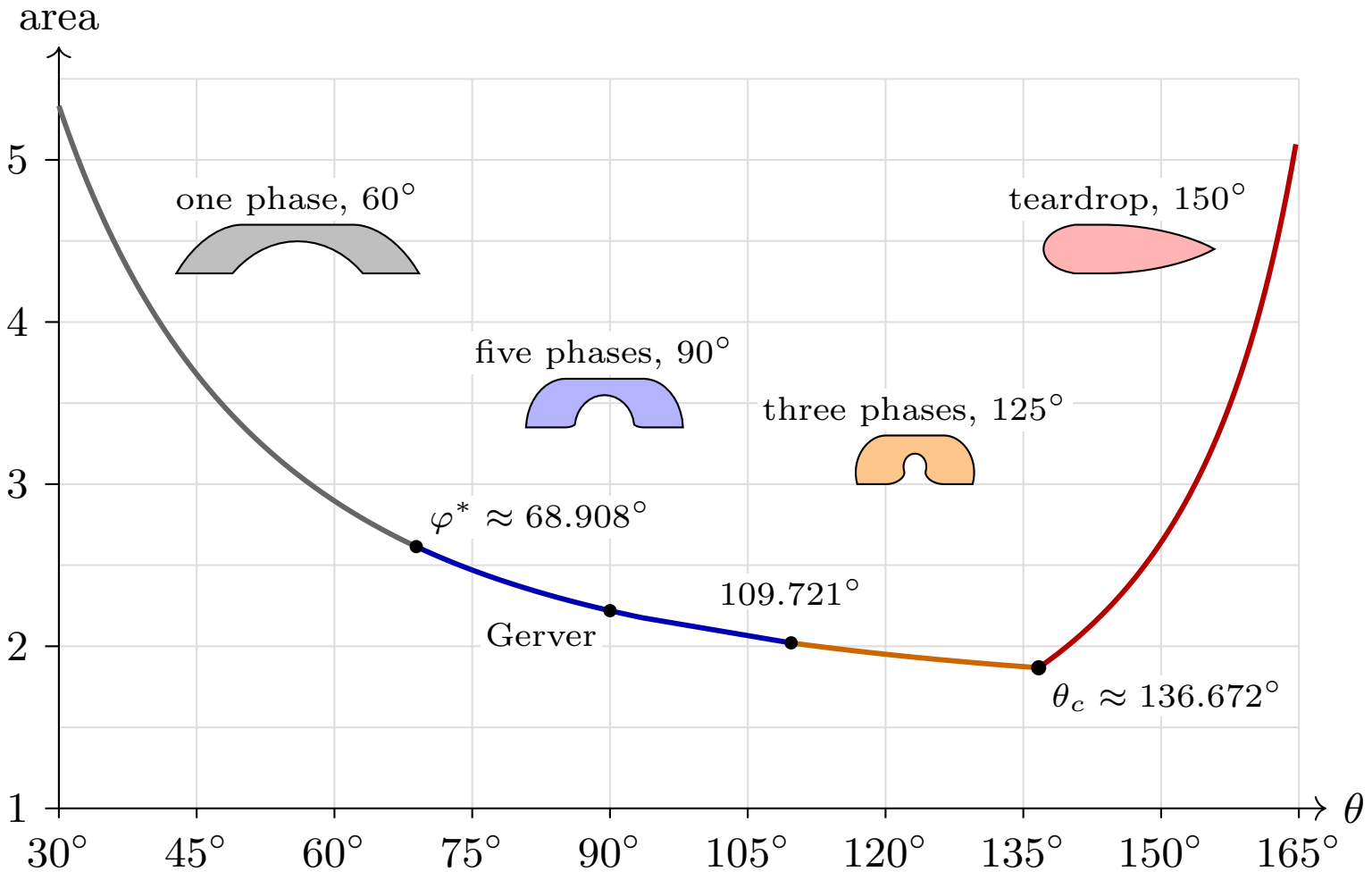
\vspace{\baselineskip}
\begin{center}
\begin{tikzpicture}[x=0.068cm,y=1.2cm,font=\small]
\begin{scope}[shift={(-30,-1)}]
\draw[gray!25] (30,1) grid[xstep=15,ystep=0.5] (165,5.5);
\draw[->] (30,1) -- (168,1) node[right] {$\theta$};
\draw[->] (30,1) -- (30,5.7) node[above] {area};
\foreach \x/\l in {30/30^\circ,45/45^\circ,60/60^\circ,75/75^\circ,90/90^\circ,105/105^\circ,120/120^\circ,135/135^\circ,150/150^\circ,165/165^\circ} \draw (\x,1) -- (\x,0.94) node[below] {$\l$};
\foreach \y in {1,2,3,4,5} \draw (30,\y) -- (28.5,\y) node[left] {$\y$};
\draw[black!60,line width=1.1pt] plot coordinates {(30.000,5.3331) (30.500,5.2504) (31.000,5.1705) (31.500,5.0932) (32.000,5.0185) (32.500,4.9460) (33.000,4.8759) (33.500,4.8080) (34.000,4.7421) (34.500,4.6782) (35.000,4.6162) (35.500,4.5560) (36.000,4.4976) (36.500,4.4408) (37.000,4.3857) (37.500,4.3321) (38.000,4.2800) (38.500,4.2293) (39.000,4.1800) (39.500,4.1320) (40.000,4.0853) (40.500,4.0398) (41.000,3.9954) (41.500,3.9522) (42.000,3.9102) (42.500,3.8691) (43.000,3.8291) (43.500,3.7901) (44.000,3.7520) (44.500,3.7149) (45.000,3.6786) (45.500,3.6432) (46.000,3.6086) (46.500,3.5749) (47.000,3.5419) (47.500,3.5097) (48.000,3.4782) (48.500,3.4475) (49.000,3.4174) (49.500,3.3880) (50.000,3.3592) (50.500,3.3311) (51.000,3.3036) (51.500,3.2767) (52.000,3.2504) (52.500,3.2246) (53.000,3.1994) (53.500,3.1747) (54.000,3.1505) (54.500,3.1268) (55.000,3.1037) (55.500,3.0810) (56.000,3.0587) (56.500,3.0370) (57.000,3.0156) (57.500,2.9947) (58.000,2.9742) (58.500,2.9542) (59.000,2.9345) (59.500,2.9152) (60.000,2.8963) (60.500,2.8778) (61.000,2.8596) (61.500,2.8418) (62.000,2.8243) (62.500,2.8072) (63.000,2.7904) (63.500,2.7740) (64.000,2.7578) (64.500,2.7420) (65.000,2.7264) (65.500,2.7112) (66.000,2.6962) (66.500,2.6816) (67.000,2.6672) (67.500,2.6530) (68.000,2.6392) (68.500,2.6256) (68.908,2.6147)};
\draw[blue!70!black,line width=1.1pt] plot coordinates {(68.908,2.6147) (69.408,2.6016) (69.908,2.5887) (70.408,2.5761) (70.908,2.5637) (71.408,2.5515) (71.908,2.5395) (72.408,2.5278) (72.908,2.5163) (73.408,2.5049) (73.908,2.4938) (74.408,2.4829) (74.908,2.4721) (75.408,2.4616) (75.908,2.4512) (76.408,2.4410) (76.908,2.4310) (77.408,2.4212) (77.908,2.4115) (78.408,2.4020) (78.908,2.3926) (79.408,2.3834) (79.908,2.3744) (80.408,2.3655) (80.908,2.3567) (81.408,2.3481) (81.908,2.3396) (82.408,2.3313) (82.908,2.3231) (83.408,2.3150) (83.908,2.3071) (84.408,2.2993) (84.908,2.2915) (85.408,2.2840) (85.908,2.2765) (86.408,2.2692) (86.908,2.2619) (87.408,2.2548) (87.908,2.2478) (88.408,2.2409) (88.908,2.2341) (89.408,2.2273) (89.908,2.2207) (90.005,2.2195) (90.505,2.2130) (91.005,2.2066) (91.505,2.2003) (92.005,2.1941) (92.505,2.1880) (93.005,2.1820) (93.505,2.1760) (109.505,2.0225) (109.721,2.0209)};
\draw[orange!80!black,line width=1.1pt] plot coordinates {(109.721,2.0209) (110.005,2.0187) (110.505,2.0149) (111.005,2.0111) (111.505,2.0074) (112.005,2.0038) (112.505,2.0001) (113.005,1.9966) (113.505,1.9930) (114.005,1.9895) (114.505,1.9861) (115.005,1.9827) (115.505,1.9793) (116.005,1.9760) (116.505,1.9727) (117.005,1.9694) (117.505,1.9662) (118.005,1.9631) (118.505,1.9599) (119.005,1.9568) (119.505,1.9538) (120.005,1.9507) (120.505,1.9477) (121.005,1.9448) (121.505,1.9419) (122.005,1.9390) (122.505,1.9361) (123.005,1.9333) (123.505,1.9305) (124.005,1.9278) (124.505,1.9250) (125.005,1.9223) (125.505,1.9197) (126.005,1.9170) (126.505,1.9144) (127.005,1.9119) (127.505,1.9093) (128.005,1.9068) (128.505,1.9043) (129.005,1.9018) (129.505,1.8994) (130.005,1.8970) (130.505,1.8946) (131.005,1.8923) (131.505,1.8900) (132.005,1.8877) (132.505,1.8854) (133.005,1.8831) (133.505,1.8809) (134.005,1.8787) (134.505,1.8766) (135.005,1.8744) (135.505,1.8723) (136.005,1.8702) (136.505,1.8681)};
\draw[red!70!black,line width=1.1pt] plot coordinates {(136.672,1.8674) (137.172,1.8875) (137.672,1.9080) (138.172,1.9291) (138.672,1.9507) (139.172,1.9728) (139.672,1.9955) (140.172,2.0188) (140.672,2.0428) (141.172,2.0673) (141.672,2.0926) (142.172,2.1185) (142.672,2.1451) (143.172,2.1725) (143.672,2.2007) (144.172,2.2297) (144.672,2.2595) (145.172,2.2902) (145.672,2.3219) (146.172,2.3545) (146.672,2.3881) (147.172,2.4227) (147.672,2.4585) (148.172,2.4954) (148.672,2.5335) (149.172,2.5729) (149.672,2.6136) (150.172,2.6557) (150.672,2.6993) (151.172,2.7444) (151.672,2.7911) (152.172,2.8395) (152.672,2.8898) (153.172,2.9419) (153.672,2.9961) (154.172,3.0524) (154.672,3.1110) (155.172,3.1719) (155.672,3.2354) (156.172,3.3016) (156.672,3.3707) (157.172,3.4428) (157.672,3.5182) (158.172,3.5971) (158.672,3.6797) (159.172,3.7664) (159.672,3.8573) (160.172,3.9529) (160.672,4.0535) (161.172,4.1594) (161.672,4.2712) (162.172,4.3893) (162.672,4.5143) (163.172,4.6467) (163.672,4.7873) (164.172,4.9368) (164.672,5.0962)};
\tikzset{every node/.append style={fill=white,inner sep=1pt,outer sep=1pt}}
\fill (68.908,2.6147) circle (1.4pt) node[above right=1pt,font=\scriptsize] {$\varphi^*\approx68.908^\circ$};
\fill (109.721,2.0209) circle (1.4pt) node[above=6pt,font=\scriptsize] {$109.721^\circ$};
\fill (136.672,1.8674) circle (1.6pt) node[below right=1pt,font=\scriptsize] {$\theta_c\approx136.672^\circ$};
\fill (90,2.2195) circle (1.4pt) node[below left=1pt,font=\scriptsize] {Gerver};
\begin{scope}[shift={(56.00,4.30)},x=0.36cm,y=0.36cm]
\path[fill=black!25,draw=black,line width=.4pt] (1.519,0.922) -- (1.656,0.858) -- (1.791,0.778) -- (1.924,0.681) -- (2.052,0.569) -- (2.173,0.446) -- (2.289,0.308) -- (2.397,0.158) -- (2.495,0.000) -- (1.340,0.000) -- (1.206,0.145) -- (1.054,0.279) -- (0.894,0.394) -- (0.724,0.490) -- (0.548,0.564) -- (0.367,0.618) -- (0.184,0.650) -- (0.000,0.660) -- (-0.185,0.650) -- (-0.368,0.618) -- (-0.548,0.564) -- (-0.724,0.490) -- (-0.894,0.394) -- (-1.054,0.279) -- (-1.206,0.145) -- (-1.340,0.000) -- (-2.495,0.000) -- (-2.379,0.184) -- (-2.253,0.353) -- (-2.115,0.507) -- (-1.970,0.643) -- (-1.817,0.760) -- (-1.660,0.856) -- (-1.500,0.929) -- (-1.344,0.977) -- (-1.249,0.994) -- (-1.161,1.000) -- (1.168,1.000) -- (1.251,0.994) -- (1.338,0.978) -- (1.427,0.954) -- cycle;
\node[font=\scriptsize,above] at (0,1) {one phase, $60^\circ$};
\end{scope}
\begin{scope}[shift={(89.40,3.35)},x=0.36cm,y=0.36cm]
\path[fill=blue!30,draw=black,line width=.4pt] (-1.098,0.925) -- (-1.028,0.956) -- (-0.957,0.979) -- (-0.886,0.994) -- (-0.816,1.000) -- (0.816,1.000) -- (0.909,0.990) -- (1.002,0.966) -- (1.066,0.941) -- (1.127,0.910) -- (1.187,0.872) -- (1.244,0.829) -- (1.344,0.731) -- (1.431,0.613) -- (1.505,0.477) -- (1.560,0.326) -- (1.598,0.166) -- (1.614,0.000) -- (0.793,0.000) -- (0.725,0.007) -- (0.662,0.025) -- (0.611,0.055) -- (0.587,0.181) -- (0.543,0.300) -- (0.482,0.405) -- (0.402,0.497) -- (0.312,0.568) -- (0.213,0.621) -- (0.107,0.653) -- (0.001,0.664) -- (-0.107,0.653) -- (-0.213,0.621) -- (-0.312,0.568) -- (-0.402,0.497) -- (-0.480,0.405) -- (-0.543,0.300) -- (-0.586,0.181) -- (-0.611,0.055) -- (-0.662,0.025) -- (-0.723,0.007) -- (-0.793,0.000) -- (-1.614,0.000) -- (-1.599,0.150) -- (-1.569,0.296) -- (-1.522,0.434) -- (-1.461,0.562) -- (-1.387,0.677) -- (-1.300,0.777) -- (-1.206,0.859) -- cycle;
\node[font=\scriptsize,above] at (0,1) {five phases, $90^\circ$};
\end{scope}
\begin{scope}[shift={(123.20,3.00)},x=0.36cm,y=0.36cm]
\path[fill=orange!45,draw=black,line width=.4pt] \figBSofa;
\node[font=\scriptsize,above] at (0,1) {three phases, $125^\circ$};
\end{scope}
\begin{scope}[shift={(146.50,4.30)},x=0.36cm,y=0.36cm]
\path[fill=red!30,draw=black,line width=.4pt] (-1.110,1.000) -- (-1.241,0.975) -- (-1.363,0.938) -- (-1.473,0.889) -- (-1.521,0.861) -- (-1.566,0.830) -- (-1.606,0.798) -- (-1.644,0.761) -- (-1.675,0.725) -- (-1.702,0.685) -- (-1.723,0.646) -- (-1.740,0.604) -- (-1.751,0.561) -- (-1.756,0.517) -- (-1.755,0.474) -- (-1.749,0.430) -- (-1.737,0.388) -- (-1.720,0.348) -- (-1.697,0.307) -- (-1.670,0.269) -- (-1.637,0.231) -- (-1.600,0.197) -- (-1.557,0.163) -- (-1.511,0.133) -- (-1.461,0.105) -- (-1.408,0.080) -- (-1.290,0.038) -- (-1.160,0.008) -- (-1.110,0.000) -- (-0.469,0.000) -- (-0.254,0.006) -- (-0.078,0.017) -- (0.094,0.032) -- (0.271,0.054) -- (0.445,0.080) -- (0.633,0.115) -- (0.813,0.155) -- (0.992,0.201) -- (1.168,0.254) -- (1.334,0.311) -- (1.491,0.372) -- (1.636,0.437) -- (1.756,0.500) -- (1.638,0.562) -- (1.499,0.625) -- (1.348,0.684) -- (1.186,0.740) -- (1.017,0.792) -- (0.840,0.838) -- (0.661,0.879) -- (0.479,0.914) -- (0.311,0.941) -- (0.140,0.963) -- (-0.032,0.980) -- (-0.204,0.992) -- (-0.460,1.000) -- cycle;
\node[font=\scriptsize,above] at (0,1) {teardrop, $150^\circ$};
\end{scope}
\end{scope}
\end{tikzpicture}

\smallskip
{\small The optimal area $\mu(\theta)$ and the optimal sofas, drawn at one scale.}
\end{center}

\tableofcontents

\mainmatter
\chapter{The Moving Sofa Problem in~Angled~Hallways}\label{ch:intro}

Moser's moving sofa problem asks how large a planar shape can turn a right-angled corner in a hallway of unit width \cite{moser1966}. What happens if we vary the angle of the turn?

For a gentle turn, the largest sofa follows the bend of the hallway. For a turn close to a reversal, a larger sofa can get through by rotating in the opposite direction and emerging back first. We determine exactly where these motions exchange optimality. The angle at which they tie, about $136.67^\circ$, is also the angle at which the largest sofa has the least area.

\section{The problem and the main theorem}\label{sec:intro}

\begin{definition}[Hallway]\label{def:intro-hallway}
Let $0<\theta<\pi$ and $n_\theta=(\sin\theta,\cos\theta)$. The \emph{hallway turning by $\theta$} is $L_\theta=H_\theta\cup V_\theta$, the union of its \emph{first arm} $H_\theta=\{p=(x,y):0\le y\le1,\ p\cdot n_\theta\le1\}$ and its \emph{second arm} $V_\theta=\{p:0\le p\cdot n_\theta\le1,\ y\le1\}$.
\end{definition}

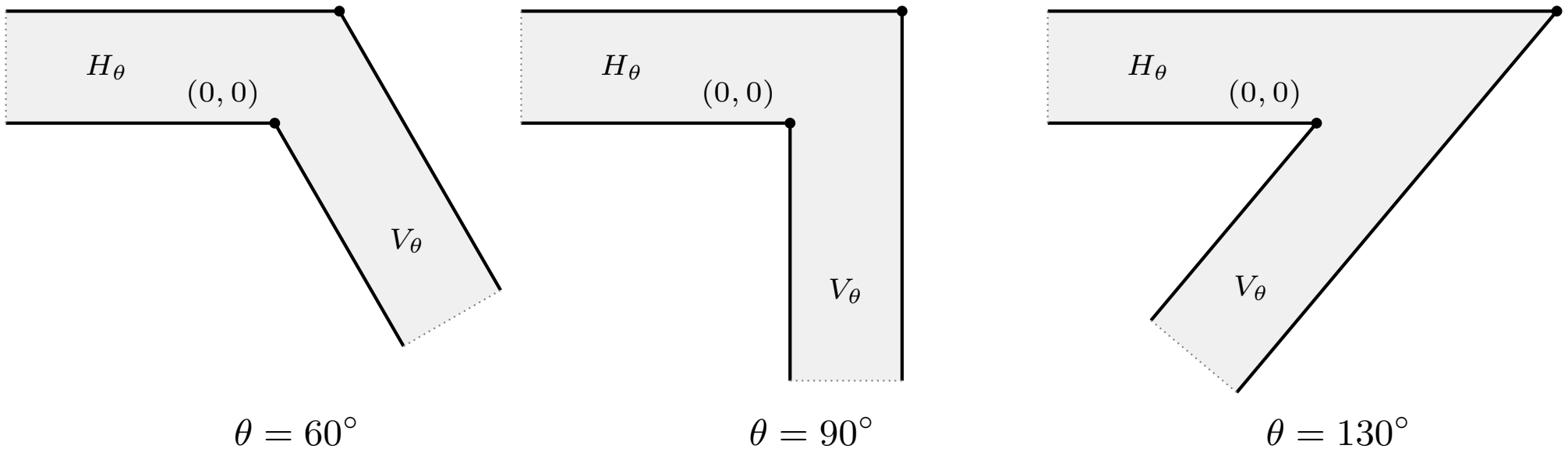
\begin{figure}[t]
\centering
\begin{tikzpicture}[x=0.95cm,y=0.95cm,font=\small]
\foreach \th/\xs/\name in {60/0/{$\theta=60^\circ$},90/4.6/{$\theta=90^\circ$},130/9.3/{$\theta=130^\circ$}}{
\begin{scope}[shift={(\xs,0)}]
  \pgfmathsetmacro{\s}{sin(\th)}\pgfmathsetmacro{\c}{cos(\th)}
  \pgfmathsetmacro{\ox}{(1-\c)/\s}      %
  \pgfmathsetmacro{\dx}{\c}\pgfmathsetmacro{\dy}{-\s} %
  \pgfmathsetmacro{\Lg}{2.3}
  \fill[gray!12] (-2.4,0) -- (0,0) -- ({\Lg*\dx},{\Lg*\dy}) -- ({\Lg*\dx+\s},{\Lg*\dy+\c}) -- (\ox,1) -- (-2.4,1) -- cycle;
  \draw[thick] (-2.4,1) -- (\ox,1) -- ({\Lg*\dx+\s},{\Lg*\dy+\c});
  \draw[thick] (-2.4,0) -- (0,0) -- ({\Lg*\dx},{\Lg*\dy});
  \draw[gray,densely dotted] ({\Lg*\dx},{\Lg*\dy}) -- ({\Lg*\dx+\s},{\Lg*\dy+\c}) (-2.4,0) -- (-2.4,1);
  \fill (0,0) circle (1.3pt);
  \fill (\ox,1) circle (1.3pt);
  \node[font=\scriptsize,above left] at (0,0) {$(0,0)$};
  \node at (-1.5,0.5) {\scriptsize $H_\theta$};
  \node at ({0.5*\s+1.5*\dx},{0.5*\c+1.5*\dy}) {\scriptsize $V_\theta$};
  \node at (0.2,-2.75) {\name};
\end{scope}}
\end{tikzpicture}
\caption{The hallway $L_\theta=H_\theta\cup V_\theta$ for $\theta=60^\circ$, $90^\circ$ and $130^\circ$. The dots are the inner corner $(0,0)$ and the outer corner. A moving sofa starts far out in the first arm $H_\theta$, on the left, and ends far out in the second arm $V_\theta$.}\label{fig:intro-hallways}
\end{figure}

Both arms are half-strips of width one. The first arm runs to the left. Entering from the left, one travels in direction $(1,0)$ and leaves in direction $(\cos\theta,-\sin\theta)$. Thus for $\theta<\pi/2$ the second arm runs down and to the right, for $\theta=\pi/2$ straight down, and for $\theta>\pi/2$ down and back to the left (\Cref{fig:intro-hallways}). The outer walls $\{y=1\}$ and $\{p\cdot n_\theta=1\}$ meet at the \emph{outer corner}, and the inner walls $\{y=0\}$ and $\{p\cdot n_\theta=0\}$ meet at the \emph{inner corner} $(0,0)$. For $\theta=\pi/2$, $L_\theta$ is the hallway $(-\infty,1]\times[0,1]\cup[0,1]\times(-\infty,1]$ of \citet{baek}.

\begin{definition}[Moving sofa]\label{def:intro-sofa}
A \emph{moving sofa} in $L_\theta$ is a nonempty, compact and connected set $S\subseteq\R^2$ such that some translate of $S$ lies in $H_\theta$ and can be moved inside $L_\theta$ by a continuous rigid motion to a subset of $V_\theta$. We write $\mu(\theta)$ for the supremum of the areas $|S|$ of moving sofas in $L_\theta$.
\end{definition}

The rigid motion may rotate in either direction, overshoot, or turn several times. We can always extend it by straight slides at both ends to start and finish arbitrarily far from the corner.

\paragraph{History.}
\citet{moser1966} posed the right-angled problem in 1966; \citet[Problem~G5]{croft1991} survey its early history. In a list of problems for readers, \citet[p.~84, Problem~8]{hammersley1968} asked for a proof of the upper bound $2\sqrt2$ and for a shape of area $\pi/2+2/\pi$. \citet{gerver1992} constructed a sofa $G$ with $18$ boundary curves and area $|G|=2.2195\ldots$, and showed that it satisfies a local optimality condition. \citet{romik2018} found $G$ in closed form from a system of ordinary differential equations, and \citet{kallusromik2018} proved the upper bound $\mu(\pi/2)\le2.37$ with computer assistance. \citet{baek} then proved that Gerver's sofa is optimal, $\mu(\pi/2)=|G|$. His proof assumes several properties of Gerver's sofa that had only been checked numerically; \citet{trela2026} verified them in exact rational interval arithmetic, together with the motion that carries the sofa around the corner. Baek's proof has since been formalized in Lean~4 by several authors \cite{cureton2026,cao2026,vltanh}, and the formalization of \citet{vltanh} also established uniqueness at $\pi/2$.

For other angles, \citet{he2026} found numerical evidence that two kinds of motion exchange optimality near $136.67^\circ$. That work measures the supplementary angle and so reports this angle as $43.327\ldots^\circ$. For $0<\theta\le\pi/2$, \citet{gut} generalized Hammersley's lower and upper bounds and constructed a family of sofas that he conjectured to be optimal. Below an angle $\varphi^*$ the inner corner of the hallway touches his sofa throughout the turn, and he gave its area in closed form. Above $\varphi^*$ a deformation of Gerver's sofa has five phases of contact, and he computed its areas numerically. Our optimal sofas for $0<\theta\le\pi/2$ are his sofas, up to a horizontal translation: his contact equations are our balance conditions, and his shooting conditions are our matching equation (\Cref{g:thm}). This proves his conjecture. We also settle the obtuse range $\pi/2<\theta<\pi$, including the exchange of optimality that He observed numerically.

\paragraph{The optimal sofas.}
For $0<\theta<\pi/2$ put
\[ A_1(\theta)=\frac{e^{\theta\cot\theta}-\sin^2\theta}{\sin\theta\cos^2\theta}-\frac{\theta}{\cos\theta}. \]
The contact pattern is easiest to describe with the sofa held fixed and the hallway moving around it. The hallway then cuts an indentation into the underside of the sofa (\Cref{fig:intro-sofas}). The inner corner traces a curve that forms the middle part of the indentation, called the \emph{core}. At some times an inner wall also touches the sofa away from the corner. The envelope of the moving wall then forms an end of the indentation, and the two ends are called the \emph{tails}. For $\theta\le\varphi^*$ there are no tails: the core is the whole indentation. In the five-phase family let $\varphi$ be the time of first core contact and $\psi$ the time when the first tail loses contact, with time measured by the angle turned. We call $\varphi$ and $\psi$ the \emph{cuts}. By symmetry the other tail begins at $\theta-\psi$ and core contact ends at $\theta-\varphi$.

The table lists the changes in these contacts and in the optimal motion. The last angle, $\theta_3$, lies beyond the switch to the teardrop; we construct the three-phase family only up to $\theta_3$.
\begin{center}
\begin{tabularx}{\linewidth}{@{}ll>{\raggedright\arraybackslash}X@{}}
\toprule
angle & numerical value & defining property\\
\midrule
$\varphi^*$ & $68.908\ldots^\circ$ & $\theta\cot\theta=\ln(1+2\cos\theta-\cos^2\theta)$ in $(0,\pi/2)$\\
$\theta_1$ & $93.757\ldots^\circ$ & the five-phase cut $\psi$ reaches $\theta/2$\\
$\theta_2$ & $109.721\ldots^\circ$ & the cuts meet at $\psi=\theta-\varphi$, leaving three phases\\
$\theta_c$ & $136.672\ldots^\circ$ & the pattern-I sofa and the teardrop have equal area\\
$\theta_3$ & $141.477\ldots^\circ$ & the inner corner at time $0$ reaches the floor end of the first tail\\
\bottomrule
\end{tabularx}
\end{center}
The two candidate families turn in opposite directions. We count clockwise rotations as positive.
\begin{itemize}
\item The \emph{pattern-I sofa} $G_\theta$ follows the corner through angle $\theta$. Up to $\varphi^*$ this is the one-phase sofa of area $A_1(\theta)$, denoted $S_\theta$ in \Cref{sec:onephase}. For $\varphi^*<\theta<\theta_2$ it has five phases and passes through Gerver's sofa at $\theta=\pi/2$ (\Cref{sec:fivephase,o:ch:G}). For $\theta_2\le\theta\le\theta_3$ it has three phases (\Cref{o:ch:G}).
\item The \emph{teardrop} $T_\theta$ turns through angle $\theta-\pi$, against the corner. We give a closed formula for it throughout $\pi/2<\theta<\pi$ (\Cref{o:ch:T}).
\end{itemize}
We write $\Garea(\theta)=|G_\theta|$ and $\Tarea(\theta)=|T_\theta|$. \Cref{fig:intro-sofas,fig:intro-sofas-obtuse} show the optimal sofas at eight angles, all at the same scale.

\begin{mainthm}
Let $0<\theta<\pi$.
\begin{enumerate}[label=(\alph*)]
\item For $0<\theta\le\varphi^*$, $\mu(\theta)=A_1(\theta)$, attained by the one-phase sofa $G_\theta$.
\item For $\varphi^*<\theta\le\pi/2$, $\mu(\theta)=|G_\theta|$, attained by the five-phase sofa $G_\theta$. It is given in closed form by two angles $0<\varphi<\psi<\theta/2$ that solve one complex equation. At $\theta=\pi/2$, $G_{\pi/2}$ is Gerver's sofa (\Cref{prop:gerver-id}), and part~(b) is Baek's theorem.
\item For $\pi/2<\theta\le\theta_c$, $\mu(\theta)=|G_\theta|$, attained by $G_\theta$, which has five phases for $\theta<\theta_2$ (with a zero-length middle phase at $\theta_1$) and three phases for $\theta\ge\theta_2$.
\item For $\theta_c\le\theta<\pi$, $\mu(\theta)=|T_\theta|$, attained by the teardrop $T_\theta$.
\item\label{it:intro-unique} \emph{Uniqueness.} Let $S$ be a moving sofa with $|S|=\mu(\theta)$.
\begin{itemize}
\item If $\theta<\theta_c$, then $S$ is congruent to $G_\theta$.
\item If $\theta>\theta_c$, then $S$ is congruent to $T_\theta$.
\item If $\theta=\theta_c$, then $S$ is congruent to $G_{\theta_c}$, or to $T_{\theta_c}$. The sofas $G_{\theta_c}$ and $T_{\theta_c}$ are not congruent.
\end{itemize}
\end{enumerate}
In short, the optimal sofa turns with the corner for $\theta<\theta_c$ and against it for $\theta>\theta_c$; for every angle except $\theta_c$ it is unique up to congruence.
\end{mainthm}

The proof is assembled in \Cref{ch:main-proof}. For acute and right angles \Cref{sec:assembly} gives the area and \Cref{u2:thm:unique} gives uniqueness. For obtuse angles \Cref{o:thm:main} gives both conclusions. Two details make the statement exact. The five-phase constructions on the two sides of $\pi/2$ agree at Gerver's sofa, so $G_\theta$ is a single family across the right angle. For the teardrop, uniqueness holds point by point, including the points on the two walls of the strip: wedges at times arbitrarily close to the ends of the turn rule out any extension of its horizontal edges (\Cref{o:A:prop:tearcap}(d)).

\begin{figure}[t]
\centering
\tikzset{every picture/.append style={scale=0.90}}
\begin{tikzpicture}[x=1.179cm,y=1.179cm,font=\small]
\draw[gray!60,dashed] (0.050,0.000) -- (7.908,0.000) (0.050,1.000) -- (7.908,1.000);
\path[fill=black!20,draw=black,line width=.5pt] (6.133,0.918) -- (6.339,0.856) -- (6.549,0.779) -- (6.761,0.685) -- (6.972,0.577) -- (7.183,0.454) -- (7.393,0.316) -- (7.603,0.164) -- (7.807,0.000) -- (6.249,0.000) -- (5.986,0.147) -- (5.705,0.282) -- (5.423,0.395) -- (5.135,0.488) -- (4.847,0.560) -- (4.558,0.612) -- (4.268,0.642) -- (3.979,0.652) -- (3.689,0.642) -- (3.400,0.612) -- (3.111,0.560) -- (2.822,0.488) -- (2.535,0.395) -- (2.252,0.282) -- (1.972,0.147) -- (1.708,0.000) -- (0.151,0.000) -- (0.390,0.189) -- (0.634,0.363) -- (0.879,0.516) -- (1.128,0.651) -- (1.374,0.764) -- (1.621,0.857) -- (1.862,0.927) -- (2.095,0.974) -- (2.255,0.993) -- (2.409,1.000) -- (5.560,1.000) -- (5.696,0.993) -- (5.838,0.977) -- (5.983,0.952) -- cycle;
\draw[red,line width=.9pt] (6.251,0.000) -- (6.116,0.078) -- (5.976,0.153) -- (5.841,0.220) -- (5.700,0.284) -- (5.560,0.343) -- (5.418,0.396) -- (5.277,0.445) -- (5.135,0.488) -- (4.994,0.526) -- (4.847,0.560) -- (4.705,0.588) -- (4.558,0.612) -- (4.416,0.629) -- (4.268,0.642) -- (4.126,0.650) -- (3.979,0.652) -- (3.832,0.650) -- (3.689,0.642) -- (3.542,0.629) -- (3.400,0.612) -- (3.253,0.588) -- (3.111,0.560) -- (2.964,0.526) -- (2.822,0.488) -- (2.681,0.445) -- (2.540,0.396) -- (2.398,0.343) -- (2.258,0.284) -- (2.117,0.220) -- (1.982,0.153) -- (1.842,0.078) -- (1.707,0.000);
\node[below] at (3.979,0.000) {$\theta=40^\circ$, one phase, area $4.085$};
\draw[gray!60,dashed] (8.008,0.000) -- (13.096,0.000) (8.008,1.000) -- (13.096,1.000);
\path[fill=black!20,draw=black,line width=.5pt] (12.071,0.922) -- (12.208,0.858) -- (12.343,0.778) -- (12.476,0.681) -- (12.604,0.569) -- (12.725,0.446) -- (12.841,0.308) -- (12.949,0.158) -- (13.047,0.000) -- (11.892,0.000) -- (11.758,0.145) -- (11.606,0.279) -- (11.446,0.394) -- (11.276,0.490) -- (11.100,0.564) -- (10.919,0.618) -- (10.736,0.650) -- (10.552,0.660) -- (10.367,0.650) -- (10.184,0.618) -- (10.004,0.564) -- (9.828,0.490) -- (9.658,0.394) -- (9.498,0.279) -- (9.346,0.145) -- (9.212,0.000) -- (8.057,0.000) -- (8.173,0.184) -- (8.299,0.353) -- (8.437,0.507) -- (8.582,0.643) -- (8.735,0.760) -- (8.892,0.856) -- (9.052,0.929) -- (9.208,0.977) -- (9.303,0.994) -- (9.391,1.000) -- (11.720,1.000) -- (11.803,0.994) -- (11.890,0.978) -- (11.979,0.954) -- cycle;
\draw[red,line width=.9pt] (11.893,0.000) -- (11.825,0.076) -- (11.753,0.150) -- (11.680,0.217) -- (11.603,0.282) -- (11.524,0.341) -- (11.443,0.396) -- (11.360,0.445) -- (11.276,0.490) -- (11.190,0.529) -- (11.100,0.564) -- (11.012,0.593) -- (10.919,0.618) -- (10.830,0.636) -- (10.736,0.650) -- (10.646,0.658) -- (10.552,0.660) -- (10.458,0.658) -- (10.367,0.650) -- (10.274,0.636) -- (10.184,0.618) -- (10.092,0.593) -- (10.004,0.564) -- (9.914,0.529) -- (9.828,0.490) -- (9.744,0.445) -- (9.661,0.396) -- (9.580,0.341) -- (9.501,0.282) -- (9.424,0.217) -- (9.351,0.150) -- (9.279,0.076) -- (9.211,0.000);
\node[below] at (10.552,0.000) {$\theta=60^\circ$, one phase, area $2.896$};
\draw[gray!60,dashed] (0.050,-1.763) -- (6.923,-1.763) (0.050,-0.763) -- (6.923,-0.763);
\path[fill=blue!24,draw=black,line width=.5pt] (1.864,-1.233) -- (1.925,-1.141) -- (1.993,-1.057) -- (2.065,-0.983) -- (2.141,-0.919) -- (2.218,-0.866) -- (2.296,-0.825) -- (2.379,-0.794) -- (2.465,-0.773) -- (2.575,-0.763) -- (4.400,-0.763) -- (4.495,-0.771) -- (4.567,-0.786) -- (4.638,-0.808) -- (4.700,-0.835) -- (4.763,-0.870) -- (4.828,-0.915) -- (4.891,-0.967) -- (4.951,-1.025) -- (5.008,-1.090) -- (5.061,-1.159) -- (5.111,-1.234) -- (5.197,-1.399) -- (5.264,-1.576) -- (5.310,-1.763) -- (4.391,-1.763) -- (4.337,-1.758) -- (4.291,-1.746) -- (4.234,-1.603) -- (4.163,-1.478) -- (4.076,-1.366) -- (3.976,-1.271) -- (3.865,-1.195) -- (3.743,-1.139) -- (3.616,-1.105) -- (3.487,-1.093) -- (3.357,-1.105) -- (3.230,-1.139) -- (3.109,-1.195) -- (2.998,-1.271) -- (2.897,-1.366) -- (2.810,-1.478) -- (2.740,-1.603) -- (2.683,-1.746) -- (2.636,-1.758) -- (2.583,-1.763) -- (1.664,-1.763) -- (1.697,-1.620) -- (1.741,-1.485) -- (1.797,-1.355) -- cycle;
\draw[red,line width=.9pt] (4.289,-1.745) -- (4.271,-1.693) -- (4.243,-1.622) -- (4.209,-1.555) -- (4.172,-1.491) -- (4.130,-1.432) -- (4.085,-1.376) -- (4.036,-1.324) -- (3.983,-1.277) -- (3.928,-1.235) -- (3.871,-1.199) -- (3.811,-1.167) -- (3.748,-1.140) -- (3.685,-1.120) -- (3.619,-1.105) -- (3.554,-1.096) -- (3.487,-1.093) -- (3.419,-1.096) -- (3.355,-1.105) -- (3.289,-1.120) -- (3.226,-1.140) -- (3.162,-1.167) -- (3.103,-1.199) -- (3.045,-1.235) -- (2.990,-1.277) -- (2.938,-1.324) -- (2.889,-1.376) -- (2.843,-1.432) -- (2.802,-1.491) -- (2.764,-1.555) -- (2.731,-1.622) -- (2.702,-1.693) -- (2.684,-1.745);
\node[below] at (3.487,-1.763) {$\theta=80^\circ$, five phases, area $2.373$};
\draw[gray!60,dashed] (7.023,-1.763) -- (13.096,-1.763) (7.023,-0.763) -- (13.096,-0.763);
\path[fill=blue!24,draw=black,line width=.5pt] (8.962,-0.838) -- (9.031,-0.807) -- (9.103,-0.784) -- (9.173,-0.769) -- (9.243,-0.763) -- (10.876,-0.763) -- (10.968,-0.773) -- (11.062,-0.797) -- (11.125,-0.822) -- (11.186,-0.853) -- (11.246,-0.891) -- (11.303,-0.934) -- (11.403,-1.032) -- (11.491,-1.150) -- (11.564,-1.286) -- (11.620,-1.437) -- (11.657,-1.597) -- (11.673,-1.763) -- (10.853,-1.763) -- (10.784,-1.756) -- (10.722,-1.738) -- (10.670,-1.708) -- (10.646,-1.582) -- (10.603,-1.463) -- (10.541,-1.358) -- (10.462,-1.266) -- (10.372,-1.195) -- (10.273,-1.142) -- (10.167,-1.110) -- (10.060,-1.099) -- (9.952,-1.110) -- (9.846,-1.142) -- (9.747,-1.195) -- (9.658,-1.266) -- (9.579,-1.358) -- (9.517,-1.463) -- (9.473,-1.582) -- (9.449,-1.708) -- (9.397,-1.738) -- (9.336,-1.756) -- (9.266,-1.763) -- (8.446,-1.763) -- (8.460,-1.613) -- (8.491,-1.467) -- (8.537,-1.329) -- (8.598,-1.201) -- (8.672,-1.086) -- (8.759,-0.986) -- (8.854,-0.904) -- cycle;
\draw[red,line width=.9pt] (10.671,-1.709) -- (10.659,-1.635) -- (10.643,-1.570) -- (10.622,-1.508) -- (10.595,-1.449) -- (10.564,-1.393) -- (10.529,-1.342) -- (10.488,-1.293) -- (10.444,-1.250) -- (10.395,-1.211) -- (10.345,-1.178) -- (10.291,-1.150) -- (10.234,-1.127) -- (10.177,-1.112) -- (10.120,-1.102) -- (10.060,-1.099) -- (10.000,-1.102) -- (9.942,-1.112) -- (9.886,-1.127) -- (9.829,-1.150) -- (9.774,-1.178) -- (9.724,-1.211) -- (9.675,-1.250) -- (9.632,-1.293) -- (9.591,-1.342) -- (9.555,-1.393) -- (9.524,-1.449) -- (9.498,-1.508) -- (9.476,-1.570) -- (9.460,-1.635) -- (9.449,-1.709);
\node[below] at (10.060,-1.763) {$\theta=90^\circ$, five phases, area $2.220$};
\end{tikzpicture}
\caption{The one-phase sofas at $40^\circ$ and $60^\circ$ and the five-phase sofas at $80^\circ$ and $90^\circ$, all at the same scale. The dashed lines are the walls of the first arm. In the upper row the red path of the inner corner traces the entire curved lower boundary. In the lower row the inner walls trace the short arcs joining the red curve to the floor.}\label{fig:intro-sofas}
\end{figure}
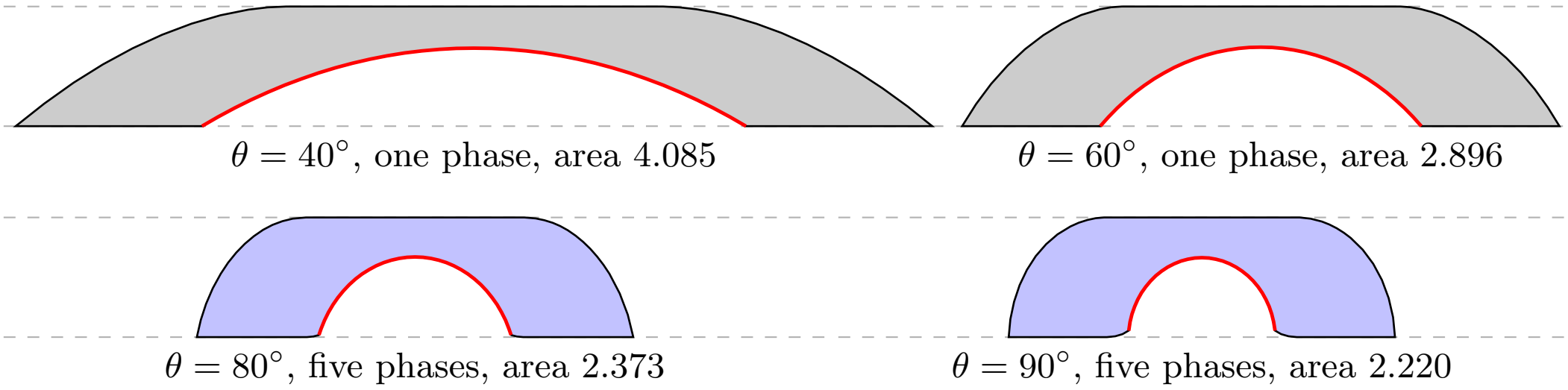

\begin{figure}[t]
\centering
\tikzset{every picture/.append style={scale=0.90}}
\begin{tikzpicture}[x=1.179cm,y=1.179cm,font=\small]
\begin{scope}[shift={(1.508,0)}]
\draw[gray!60,dashed] (-1.508,0) -- (1.508,0) (-1.508,1) -- (1.508,1);
\path[fill=blue!24,draw=black,line width=.5pt] \figASofa;
\draw[red,line width=.9pt] \figACore;
\node[below,align=center,font=\footnotesize] at (0,0) {$\theta=100^\circ$, five phases\\area $2.106$};
\end{scope}
\begin{scope}[shift={(5.42,0)}]
\draw[gray!60,dashed] (-1.267,0) -- (1.267,0) (-1.267,1) -- (1.267,1);
\path[fill=orange!40,draw=black,line width=.5pt] \figBSofa;
\draw[red,line width=.9pt] \figBCore;
\node[below,align=center,font=\footnotesize] at (0,0) {$\theta=125^\circ$, three phases\\area $1.922$};
\end{scope}
\begin{scope}[shift={(11.45,3.1)}]
\draw[gray!60,dashed] (-3.6,-2.1) -- (0.1,-2.1) (-3.6,-3.1) -- (0.1,-3.1);
\path[fill=red!23,draw=black,line width=.5pt] (-2.866,-2.100) -- (-2.997,-2.125) -- (-3.119,-2.162) -- (-3.229,-2.211) -- (-3.277,-2.239) -- (-3.322,-2.270) -- (-3.362,-2.302) -- (-3.400,-2.339) -- (-3.431,-2.375) -- (-3.458,-2.415) -- (-3.479,-2.454) -- (-3.496,-2.496) -- (-3.507,-2.539) -- (-3.512,-2.583) -- (-3.511,-2.626) -- (-3.505,-2.670) -- (-3.493,-2.712) -- (-3.476,-2.752) -- (-3.453,-2.793) -- (-3.426,-2.831) -- (-3.393,-2.869) -- (-3.356,-2.903) -- (-3.313,-2.937) -- (-3.267,-2.967) -- (-3.217,-2.995) -- (-3.164,-3.020) -- (-3.046,-3.062) -- (-2.916,-3.092) -- (-2.866,-3.100) -- (-2.225,-3.100) -- (-2.010,-3.094) -- (-1.834,-3.083) -- (-1.662,-3.068) -- (-1.485,-3.046) -- (-1.311,-3.020) -- (-1.123,-2.985) -- (-0.943,-2.945) -- (-0.764,-2.899) -- (-0.588,-2.846) -- (-0.422,-2.789) -- (-0.265,-2.728) -- (-0.120,-2.663) -- (-0.000,-2.600) -- (-0.118,-2.538) -- (-0.257,-2.475) -- (-0.408,-2.416) -- (-0.570,-2.360) -- (-0.739,-2.308) -- (-0.916,-2.262) -- (-1.095,-2.221) -- (-1.277,-2.186) -- (-1.445,-2.159) -- (-1.616,-2.137) -- (-1.788,-2.120) -- (-1.960,-2.108) -- (-2.216,-2.100) -- cycle;
\draw[red,line width=.9pt] (-2.866,-2.100) -- (-3.000,-2.125) -- (-3.126,-2.164) -- (-3.182,-2.188) -- (-3.237,-2.215) -- (-3.285,-2.244) -- (-3.331,-2.277) -- (-3.373,-2.312) -- (-3.409,-2.349) -- (-3.440,-2.388) -- (-3.466,-2.428) -- (-3.486,-2.470) -- (-3.501,-2.512) -- (-3.509,-2.555) -- (-3.513,-2.601) -- (-3.509,-2.645) -- (-3.501,-2.688) -- (-3.486,-2.730) -- (-3.466,-2.772) -- (-3.440,-2.812) -- (-3.409,-2.851) -- (-3.373,-2.888) -- (-3.331,-2.923) -- (-3.285,-2.956) -- (-3.237,-2.985) -- (-3.182,-3.012) -- (-3.126,-3.036) -- (-3.000,-3.075) -- (-2.866,-3.100);
\node[below,align=center,font=\footnotesize] at (-1.75,-3.1) {$\theta=150^\circ$, teardrop\\area $2.641$};
\end{scope}
\begin{scope}[shift={(9.275,4.4-2.0)}]
\draw[gray!60,dashed] (-7.05,-3.4) -- (0.1,-3.4) (-7.05,-4.4) -- (0.1,-4.4);
\path[fill=red!23,draw=black,line width=.5pt] (-5.730,-3.400) -- (-5.881,-3.412) -- (-6.024,-3.428) -- (-6.159,-3.448) -- (-6.285,-3.472) -- (-6.402,-3.499) -- (-6.515,-3.531) -- (-6.611,-3.565) -- (-6.701,-3.603) -- (-6.780,-3.644) -- (-6.848,-3.689) -- (-6.900,-3.734) -- (-6.941,-3.783) -- (-6.967,-3.830) -- (-6.980,-3.880) -- (-6.978,-3.931) -- (-6.962,-3.981) -- (-6.944,-4.013) -- (-6.923,-4.042) -- (-6.864,-4.098) -- (-6.783,-4.154) -- (-6.685,-4.204) -- (-6.569,-4.251) -- (-6.436,-4.292) -- (-6.292,-4.327) -- (-6.133,-4.356) -- (-5.939,-4.382) -- (-5.730,-4.400) -- (-4.346,-4.398) -- (-3.767,-4.384) -- (-3.180,-4.355) -- (-2.599,-4.311) -- (-2.025,-4.253) -- (-1.461,-4.181) -- (-1.188,-4.140) -- (-0.923,-4.095) -- (-0.667,-4.049) -- (-0.420,-3.999) -- (-0.195,-3.949) -- (-0.000,-3.900) -- (-0.250,-3.838) -- (-0.543,-3.776) -- (-0.861,-3.715) -- (-1.195,-3.659) -- (-1.545,-3.608) -- (-1.897,-3.562) -- (-2.250,-3.522) -- (-2.619,-3.487) -- (-2.958,-3.460) -- (-3.301,-3.438) -- (-3.636,-3.421) -- (-3.979,-3.409) -- (-4.492,-3.400) -- cycle;
\draw[red,line width=.9pt] (-5.730,-3.400) -- (-5.989,-3.424) -- (-6.113,-3.441) -- (-6.230,-3.461) -- (-6.339,-3.484) -- (-6.447,-3.511) -- (-6.540,-3.539) -- (-6.630,-3.572) -- (-6.709,-3.607) -- (-6.780,-3.644) -- (-6.839,-3.683) -- (-6.889,-3.723) -- (-6.928,-3.765) -- (-6.958,-3.810) -- (-6.975,-3.853) -- (-6.981,-3.899) -- (-6.975,-3.945) -- (-6.959,-3.988) -- (-6.930,-4.033) -- (-6.891,-4.075) -- (-6.842,-4.115) -- (-6.783,-4.154) -- (-6.713,-4.191) -- (-6.634,-4.226) -- (-6.545,-4.259) -- (-6.452,-4.288) -- (-6.345,-4.315) -- (-6.236,-4.338) -- (-6.120,-4.358) -- (-5.996,-4.376) -- (-5.730,-4.400);
\node[below,font=\footnotesize] at (-3.5,-4.4) {$\theta=165^\circ$, teardrop, area $5.206$};
\end{scope}
\end{tikzpicture}
\caption{The optimal sofas for obtuse angles, at the scale of \Cref{fig:intro-sofas}. At $100^\circ$ and $125^\circ$ the sofa follows the turn. The red corner path and the two inner walls cut out the white region below it. At $150^\circ$ and $165^\circ$ the sofa turns the other way. The inner corner now traces the rounded end of a convex teardrop.}\label{fig:intro-sofas-obtuse}
\end{figure}
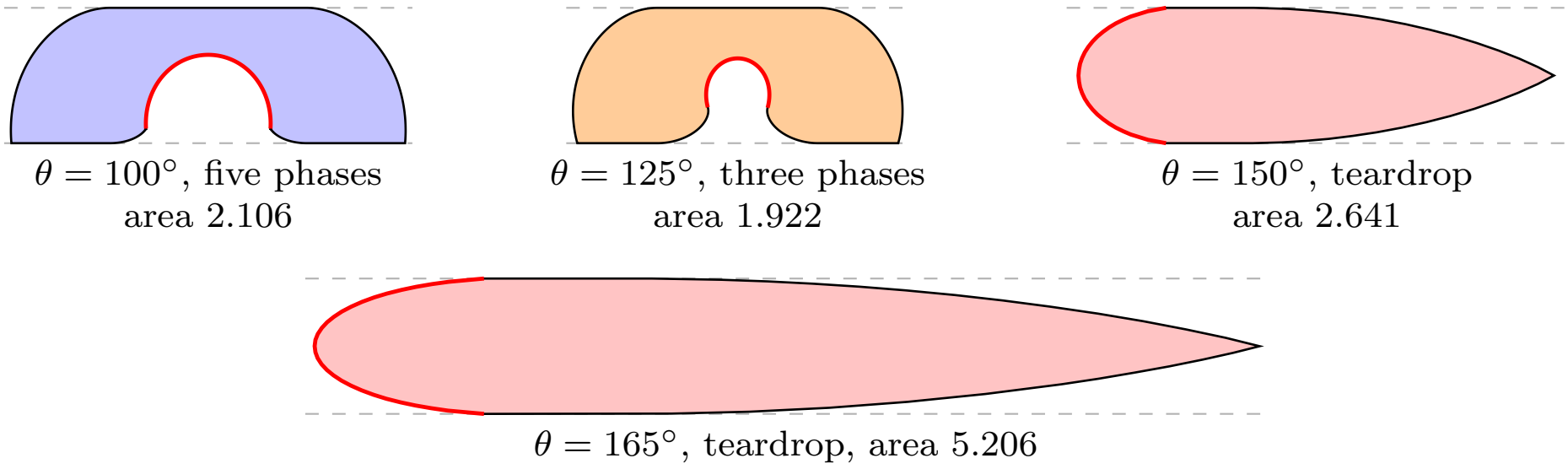

\begin{figure}[t]
\centering
\input{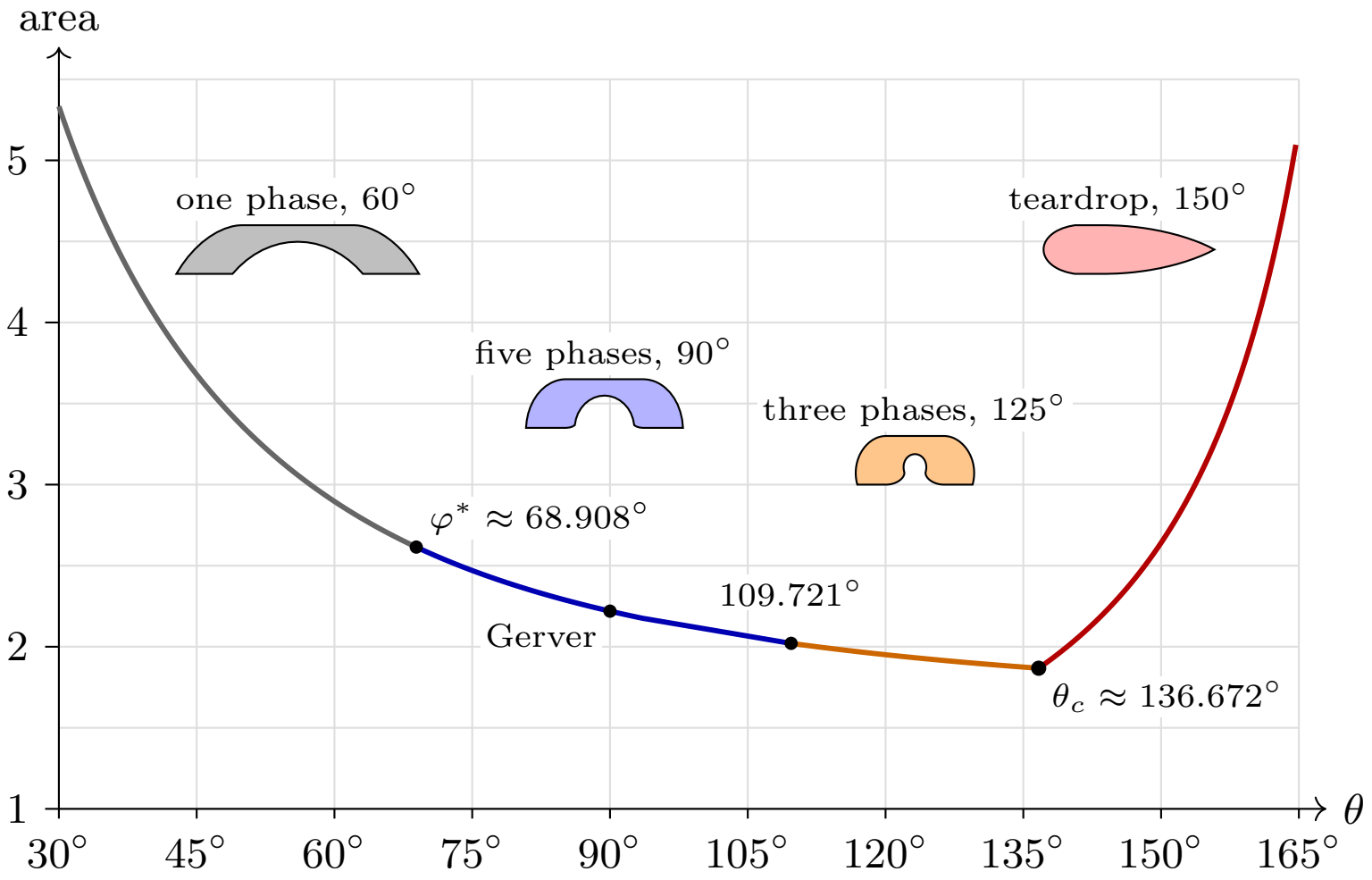}
\caption{The optimal area $\mu(\theta)$ from $30^\circ$ to $165^\circ$. The one-phase, five-phase and three-phase families are shown in gray, blue and orange. The red curve gives the area of the teardrop from $\theta_c$ onward. At the minimum the three-phase sofa and the teardrop have equal area. The four examples are drawn at one scale.}\label{fig:intro-mu}
\end{figure}

\paragraph{The hardest corner.} By \Cref{mp:cor:monotone}, $\mu$ decreases strictly up to $\theta_c$ and increases strictly thereafter. So $\theta_c$ is the hardest corner: the one through which the least area can pass. In particular $\mu(\theta)>\mu(\theta_c)=1.8674\ldots$ for every $\theta\ne\theta_c$ (\Cref{cor:hardest}, \Cref{fig:intro-mu}). Thus the corner that minimizes the largest area one can move through it is also the only corner with two incongruent optimal sofas.

\paragraph{What is new.} \citet{gut} found the candidate sofas for acute angles, and \citet{he2026} observed the crossing of the two patterns numerically. Our contribution is the global theorem: optimality among all moving sofas and all motions, together with every equality case, across the whole range of angles. The main new obstruction is that for obtuse turns the signed-area bound can fail, because the path of the inner corner may loop. Four results carry most of the new work.
\begin{itemize}
\item \emph{An exact concavity identity.} At every angle the second variation of Baek's functional is minus an explicit sum of squares (\Cref{u2:prop:sos}). The identity proves concavity, shows that horizontal translations are the only null directions (\Cref{un:cor:rigid}), and leaves a quantitative surplus that later absorbs geometric errors.
\item \emph{A corrected bound for pattern~I.} For $\pi/2<\theta\le\theta_c$ we add to the functional the squares of the negative parts of the arms. By the sum of squares the result is still concave, with maximum $\Garea(\theta)$ (\Cref{o:B:cor:concave,o:B:cor:Qpen}). The defect bound charges the loops of the corner path to this correction, up to an overlap of the tails (\Cref{o:B:thm:defect}), and a structure theory for maximizers rules out the overlap (\Cref{o:thm:C-main}).
\item \emph{A new bound for pattern~II.} Pairing crossings of the corner path at each height gives a second concave functional. The teardrop is its unique maximizer up to horizontal translation (\Cref{o:thm:A-muII}).
\item \emph{All motions.} A reduction by net rotation (\Cref{o:lem:A-reduction}), bounds for partial turns next to each pattern (\Cref{sec:rotation,o:A:sec:underII,o:B:cor:partial}) and a comparison between angles (\Cref{o:B:thm:above}) cover every motion, including those that overshoot, reverse or stop early.
\end{itemize}
\Cref{sec:ov-acute,sec:ov-obtuse,sec:ov-unique} explain these steps in more detail.

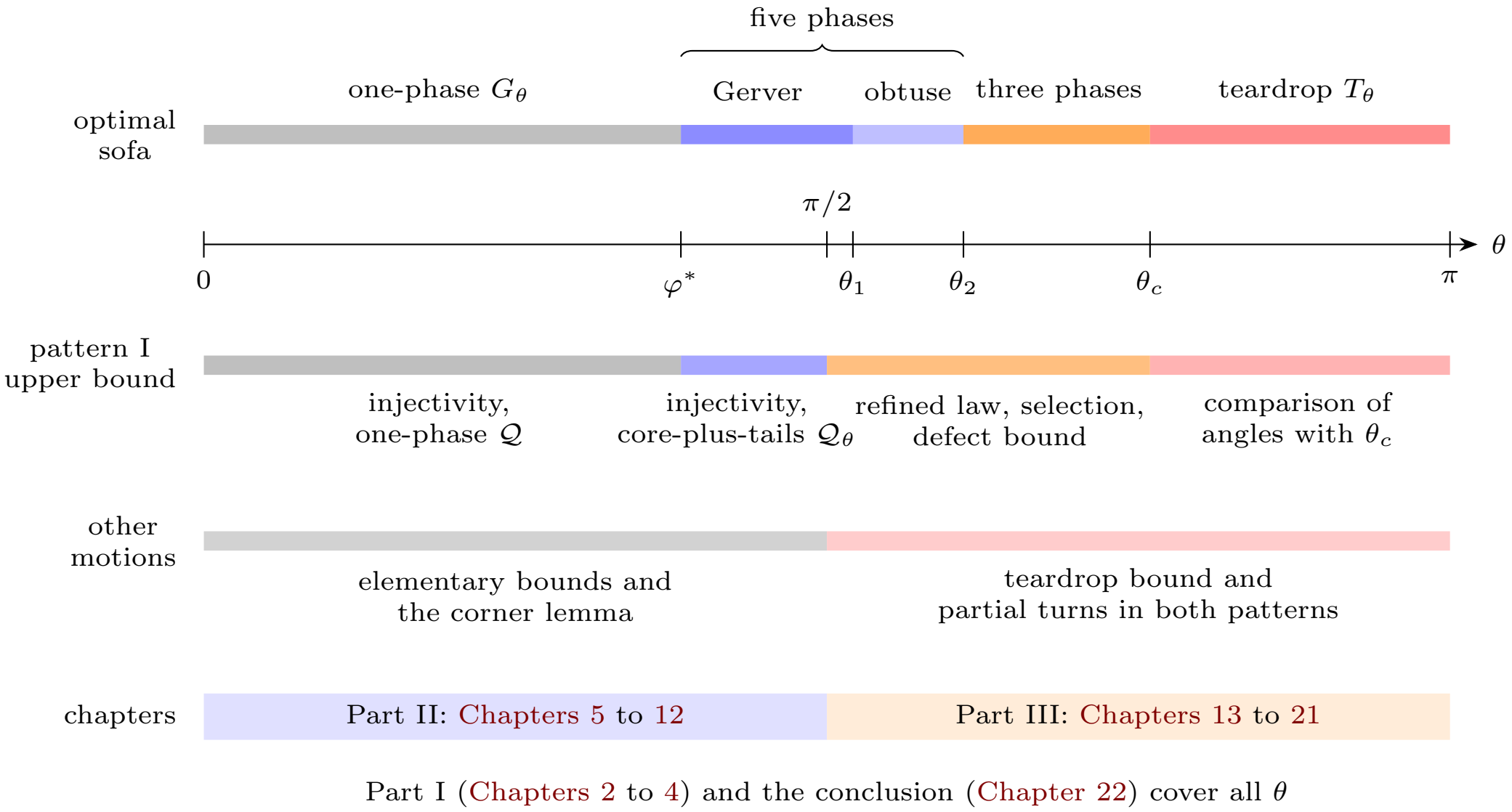
\begin{figure}[t]
\centering
\begin{tikzpicture}[x=0.063cm,y=1cm,
  lab/.style={font=\scriptsize,align=center},
  seg/.style={line width=5pt},
  tick/.style={font=\scriptsize}]
\def\ps{68.908}\def\ta{93.757}\def\tb{109.721}\def\tc{136.672}\def\tt{141.478}
\draw[-{Stealth}] (0,0) -- (184,0) node[right,tick] {$\theta$};
\foreach \x/\n in {0/$0$,\ps/$\varphi^*$,\tb/$\theta_2$,\tc/$\theta_c$,180/$\pi$}
  {\draw (\x,0.12) -- (\x,-0.12) node[below,tick] {\n};}
\draw (90,-0.12) -- (90,0.12) node[above,tick] {$\pi/2$};
\draw (\ta,0.12) -- (\ta,-0.12) node[below,tick] {$\theta_1$};
\node[lab,anchor=east] at (-2,1) {optimal\\sofa};
\draw[seg,black!25] (0,1) -- (\ps,1);
\draw[seg,blue!45] (\ps,1) -- (\ta,1);
\draw[seg,blue!25] (\ta,1) -- (\tb,1);
\draw[seg,orange!65] (\tb,1) -- (\tc,1);
\draw[seg,red!45] (\tc,1) -- (180,1);
\node[lab] at (34,1.4) {one-phase $G_\theta$};
\draw[decorate,decoration={brace,amplitude=3pt},thin]
  (\ps,1.71) -- (\tb,1.71) node[midway,above=3pt,lab] {five phases};
\node[lab] at (80,1.4) {Gerver};
\node[lab] at (101.7,1.4) {obtuse};
\node[lab] at (123.5,1.4) {three phases};
\node[lab] at (158,1.4) {teardrop $T_\theta$};
\node[lab,anchor=east] at (-2,-1.1) {pattern I\\upper bound};
\draw[seg,black!25] (0,-1.1) -- (\ps,-1.1);
\draw[seg,blue!35] (\ps,-1.1) -- (90,-1.1);
\draw[seg,orange!50] (90,-1.1) -- (\tc,-1.1);
\draw[seg,red!30] (\tc,-1.1) -- (180,-1.1);
\node[lab] at (34,-1.6) {injectivity,\\one-phase $\Q$};
\node[lab] at (77,-1.6) {injectivity,\\core-plus-tails $\Q_\theta$};
\node[lab] at (115,-1.6) {refined law, selection,\\defect bound};
\node[lab] at (158,-1.6) {comparison of\\angles with $\theta_c$};
\node[lab,anchor=east] at (-2,-2.7) {other\\motions};
\draw[seg,gray!35] (0,-2.7) -- (90,-2.7);
\draw[seg,red!20] (90,-2.7) -- (180,-2.7);
\node[lab] at (45,-3.2) {elementary bounds and\\the corner lemma};
\node[lab] at (135,-3.2) {teardrop bound and\\partial turns in both patterns};
\node[lab,anchor=east] at (-2,-4.3) {chapters};
\draw[line width=12pt,blue!12] (0,-4.3) -- (90,-4.3);
\node[lab] at (90,-5.0) {Part I (\Crefrange{z:sec:prelim}{fw:ch:caps}) and the conclusion (\Cref{ch:main-proof}) cover all $\theta$};
\draw[line width=12pt,orange!15] (90,-4.3) -- (180,-4.3);
\node[lab] at (45,-4.3) {Part II: \Crefrange{z:sec:ch2}{sec:assembly}};
\node[lab] at (135,-4.3) {Part III: \Crefrange{o:ch:G}{o:ch:D}};
\end{tikzpicture}
\caption{The ranges of the turning angle $\theta$: the optimal sofa, the method that bounds the sofas turning with the corner (pattern~I), and the method for all other motions. The five-phase types, labeled Gerver and obtuse, are the Gerver order and the obtuse order of \Cref{sec:ov-explicit}. They differ in whether the two inner walls touch the sofa in disjoint or overlapping time intervals. The change occurs at $\theta_1$, just beyond $\pi/2$.}\label{fig:intro-regimes}
\end{figure}

\section{Two ways to turn the corner}\label{sec:ov-frame}

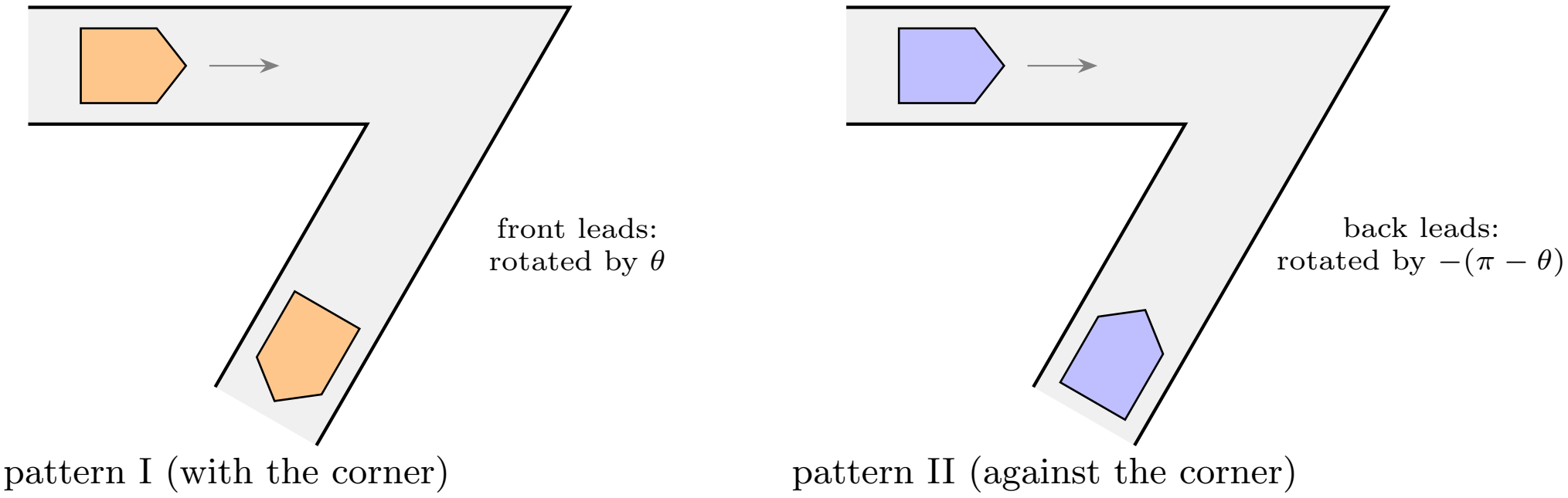
\begin{figure}[t]
\centering
\begin{tikzpicture}[x=1cm,y=1cm,font=\small,
  sofa/.style={draw=black,line width=.5pt},
  arrowsofa/.pic={\path[pic actions] (-0.45,-0.32) -- (0.2,-0.32) -- (0.45,0) -- (0.2,0.32) -- (-0.45,0.32) -- cycle;}]
\foreach \pat/\xs/\rot/\col/\name in {I/0/-120/orange!45/{pattern I (with the corner)},II/7.0/60/blue!25/{pattern II (against the corner)}}{
\begin{scope}[shift={(\xs,0)}]
  \pgfmathsetmacro{\th}{120}\pgfmathsetmacro{\s}{sin(\th)}\pgfmathsetmacro{\c}{cos(\th)}
  \pgfmathsetmacro{\ox}{(1-\c)/\s}\pgfmathsetmacro{\dx}{\c}\pgfmathsetmacro{\dy}{-\s}
  \pgfmathsetmacro{\Lg}{2.6}
  \fill[gray!12] (-2.9,0) -- (0,0) -- ({\Lg*\dx},{\Lg*\dy}) -- ({\Lg*\dx+\s},{\Lg*\dy+\c}) -- (\ox,1) -- (-2.9,1) -- cycle;
  \draw[thick] (-2.9,1) -- (\ox,1) -- ({\Lg*\dx+\s},{\Lg*\dy+\c});
  \draw[thick] (-2.9,0) -- (0,0) -- ({\Lg*\dx},{\Lg*\dy});
  \pic[sofa,fill=\col] at (-2.0,0.5) {arrowsofa};
  \draw[-{Stealth},gray] (-1.35,0.5) -- (-0.75,0.5);
  \pic[sofa,fill=\col,rotate=\rot] at ({2.0*\dx+0.5*\s},{2.0*\dy+0.5*\c}) {arrowsofa};
  \node at (-1.2,-3.0) {\name};
\end{scope}}
\node[font=\scriptsize,align=center] at (1.8,-1.05) {front leads:\\rotated by $\theta$};
\node[font=\scriptsize,align=center] at (9.02,-1.05) {back leads:\\rotated by $-(\pi-\theta)$};
\end{tikzpicture}
\caption{The two patterns, for $\theta=120^\circ$ (schematic). The arrow marks the front of the sofa. In pattern~I the sofa turns clockwise with the corner, by $\theta$, and its front leads all the way. In pattern~II it turns counterclockwise, by $\pi-\theta$, so that its back leads in the second arm. The two final positions differ by a half turn.}\label{fig:intro-patterns}
\end{figure}

It is convenient to fix the sofa and move the hallway. Suppose a sofa starts in the first arm, which lies in the horizontal strip $P=\{0\le p_2\le1\}$. As the sofa rotates clockwise by an angle $t$, the hallway, seen from the sofa, rotates counterclockwise by $t$. Its outer walls then have the outer unit normals
\[ u_{\alpha(t)},\quad u_{\beta(t)},\qquad \alpha(t)=\tfrac\pi2-\theta+t,\quad \beta(t)=\tfrac\pi2+t, \]
where $u_\varphi=(\cos\varphi,\sin\varphi)$. In this frame the second arm becomes horizontal when $u_{\alpha(t)}$ is vertical, or $t\equiv\theta\pmod\pi$. The first such angle in each direction gives one of the two patterns in \Cref{fig:intro-patterns}.

In \emph{pattern~I} the sofa rotates clockwise by $\theta$ and comes out front first. In \emph{pattern~II} it rotates counterclockwise by $\pi-\theta$ and comes out back first. The second motion requires at least a quarter-turn for $\theta\le\pi/2$ but very little rotation for $\theta$ close to $\pi$.

Let $\omega$ be the net clockwise rotation of the sofa, counting complete turns. By continuity, if $\omega\ge\theta$ the hallway visits every orientation in $[0,\theta]$. If $\omega\le\theta-\pi$ it visits every orientation in $[\theta-\pi,0]$. In either case we can bound the area by requiring a fit at each of the indicated orientations. The intermediate case $\theta-\pi<\omega<\theta$ is a \emph{partial rotation}. The sofa then leaves at a slant and must fit two nonparallel unit strips, one at each end of the motion.

\Cref{sec:ov-acute} describes the proof for $0<\theta\le\pi/2$. We first treat a full turn of pattern~I and then explain why no other motion improves the bound. The competition between the two patterns for obtuse angles begins in \Cref{sec:ov-obtuse}.

\section{The proof for acute and right angles}\label{sec:ov-acute}
We first replace the sofa by a convex set, its cap, keeping track of the region cut out by the inner walls. We then bound the area of this region from below, and hence the area of the sofa from above, by a signed area that depends quadratically on the supports. For sharpness we must recover the geometry lost at each step.

\subsection{Monotone sofas and caps}\label{sec:ov-monotone}
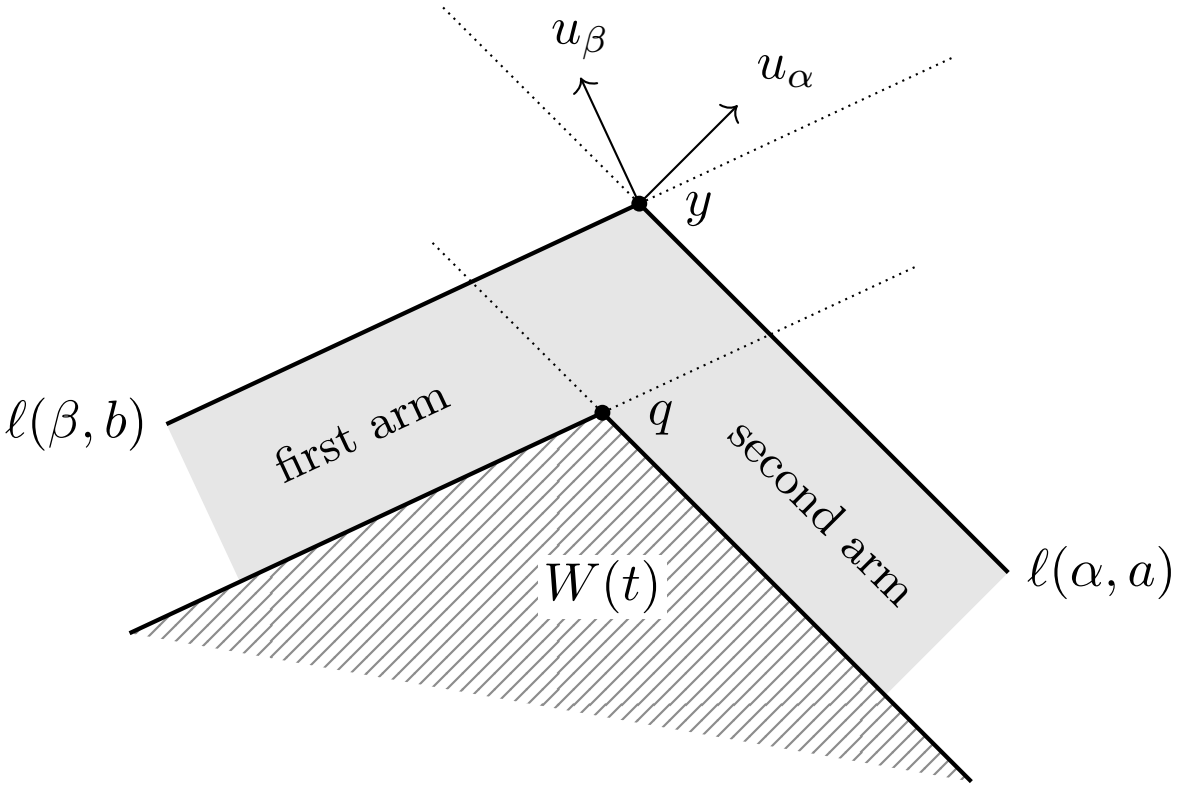
\begin{figure}[t]
\centering
\begin{tikzpicture}[scale=1.15]
\coordinate (y) at (0,0);
\coordinate (q) at (-0.2120,-1.2022);          %
\coordinate (P1) at (205:1.0642);              %
\coordinate (P2) at (315:1.0642);              %
\def\L{3.0}
\fill[black!10] (y) -- (315:\L) -- ($(315:\L)+(225:1)$) -- (P1) -- cycle;
\fill[black!10] (y) -- (P2) -- ($(205:\L)+(295:1)$) -- (205:\L) -- cycle;
\fill[pattern=north east lines, pattern color=black!45] (q) -- ($(q)+(315:\L)$) -- ($(q)+(205:\L)$) -- cycle;
\draw[thick] (315:\L) -- (y) -- (205:\L);
\draw[thick] ($(q)+(315:\L)$) -- (q) -- ($(q)+(205:\L)$);
\draw[densely dotted] (y) -- ++(135:1.6) (y) -- ++(25:2.0);
\draw[densely dotted] (q) -- ++(135:1.4) (q) -- ++(25:2.0);
\draw[->] (y) -- ++(45:0.8) node[above right] {$u_\alpha$};
\draw[->] (y) -- ++(115:0.8) node[above] {$u_\beta$};
\fill (y) circle (1.3pt) node[right=5pt,yshift=-1pt] {$y$};
\fill (q) circle (1.3pt) node[right=5pt,yshift=-1pt] {$q$};
\node[rotate=-45] at ($(315:2.0)+(225:0.5)$) {\small second arm};
\node[rotate=25] at ($(205:2.0)+(295:0.5)$) {\small first arm};
\node[fill=white, inner sep=1pt] at ($(q)+(0,-1.0)$) {$W(t)$};
\node[right] at (315:\L) {$\ell(\alpha,a)$};
\node[left] at (205:\L) {$\ell(\beta,b)$};
\end{tikzpicture}
\caption{The supporting hallway $L_S(t)$ in the frame of the sofa ($\theta=70^\circ$, $t=25^\circ$). The outer walls $\ell(\alpha,a)$, $\ell(\beta,b)$ meet at the outer corner $y$, the inner walls at the inner corner $q=y-w$. The hatched wedge $W(t)$ is the open cone at $q$ spanned by $-v_\alpha$ and $v_\beta$. Here it contains the downward ray from $q$.}\label{z:fig:hallway}
\end{figure}

Consider first a sofa that rotates monotonically by exactly $\theta$. Translate it vertically in the initial strip until it meets the top line. Sliding the two outer walls inward until each first meets the sofa gives the \emph{supporting hallway} $L_S(t)$ (\Cref{z:fig:hallway}). Its outer corner $y(t)$ and inner corner $q(t)$ are determined by the two support values $a(t)=h_S(\alpha(t))$ and $b(t)=h_S(\beta(t))$ of the sofa.

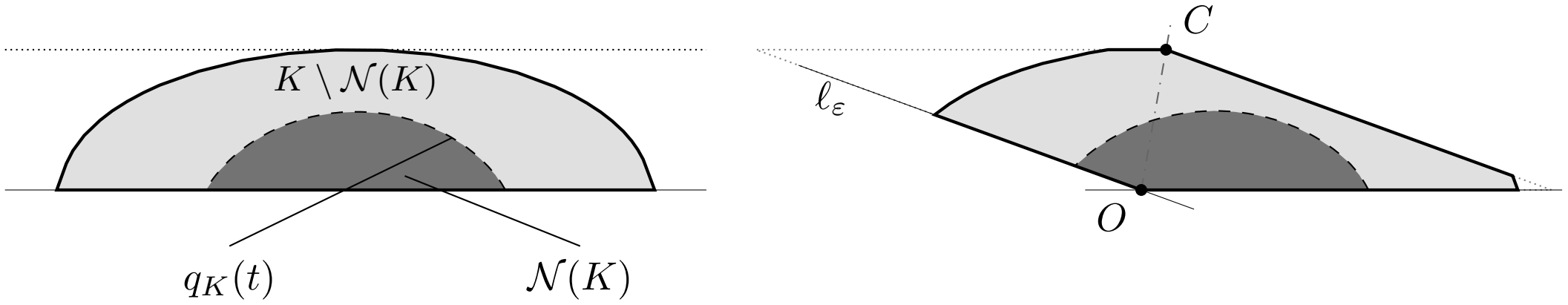
\begin{figure}[t]
\centering
\begin{tikzpicture}[scale=1.25]
\begin{scope}
\path[fill=black!12] (-1.822,0.497) -- (-1.735,0.564) -- (-1.629,0.631) -- (-1.512,0.694) -- (-1.395,0.748) -- (-1.119,0.846) -- (-0.811,0.922) -- (-0.482,0.973) -- (-0.143,0.998) -- (0.193,0.996) -- (0.535,0.967) -- (0.857,0.913) -- (1.150,0.837) -- (1.417,0.738) -- (1.542,0.679) -- (1.649,0.619) -- (1.747,0.555) -- (1.828,0.492) -- (1.908,0.418) -- (1.967,0.350) -- (2.011,0.287) -- (2.049,0.219) -- (2.131,0.000) -- (-2.131,0.000) -- (-2.063,0.188) -- (-2.016,0.280) -- (-1.935,0.389) -- cycle;
\path[fill=black!55] (-1.066,0.000) -- (-0.975,0.133) -- (-0.868,0.241) -- (-0.745,0.335) -- (-0.607,0.416) -- (-0.461,0.478) -- (-0.302,0.524) -- (-0.145,0.550) -- (0.015,0.557) -- (0.175,0.546) -- (0.331,0.517) -- (0.488,0.468) -- (0.632,0.403) -- (0.766,0.321) -- (0.891,0.220) -- (0.995,0.108) -- (1.066,0.000) -- cycle;
\path[draw, thick] (-1.822,0.497) -- (-1.735,0.564) -- (-1.629,0.631) -- (-1.512,0.694) -- (-1.395,0.748) -- (-1.119,0.846) -- (-0.811,0.922) -- (-0.482,0.973) -- (-0.143,0.998) -- (0.193,0.996) -- (0.535,0.967) -- (0.857,0.913) -- (1.150,0.837) -- (1.417,0.738) -- (1.542,0.679) -- (1.649,0.619) -- (1.747,0.555) -- (1.828,0.492) -- (1.908,0.418) -- (1.967,0.350) -- (2.011,0.287) -- (2.049,0.219) -- (2.131,0.000) -- (-2.131,0.000) -- (-2.063,0.188) -- (-2.016,0.280) -- (-1.935,0.389) -- cycle;
\draw[very thin] (-2.5,0) -- (2.5,0);
\draw[densely dotted] (-2.5,1) -- (2.5,1);
\draw[dashed] (1.067,-0.000) -- (1.061,0.011) -- (1.054,0.022) -- (1.047,0.034) -- (1.040,0.046) -- (1.032,0.058) -- (1.024,0.070) -- (1.015,0.082) -- (1.006,0.094) -- (0.996,0.107) -- (0.986,0.119) -- (0.975,0.132) -- (0.964,0.145) -- (0.953,0.158) -- (0.941,0.171) -- (0.928,0.184) -- (0.915,0.197) -- (0.902,0.210) -- (0.888,0.223) -- (0.874,0.236) -- (0.859,0.249) -- (0.844,0.262) -- (0.828,0.275) -- (0.812,0.287) -- (0.796,0.300) -- (0.779,0.312) -- (0.761,0.325) -- (0.743,0.337) -- (0.725,0.349) -- (0.706,0.360) -- (0.687,0.372) -- (0.668,0.383) -- (0.648,0.394) -- (0.628,0.405) -- (0.607,0.416) -- (0.586,0.426) -- (0.565,0.436) -- (0.544,0.445) -- (0.522,0.455) -- (0.500,0.464) -- (0.477,0.472) -- (0.454,0.480) -- (0.431,0.488) -- (0.408,0.496) -- (0.385,0.503) -- (0.361,0.509) -- (0.337,0.516) -- (0.313,0.522) -- (0.288,0.527) -- (0.264,0.532) -- (0.239,0.537) -- (0.214,0.541) -- (0.190,0.544) -- (0.164,0.548) -- (0.139,0.550) -- (0.114,0.553) -- (0.089,0.555) -- (0.063,0.556) -- (0.038,0.557) -- (0.013,0.557) -- (-0.013,0.557) -- (-0.038,0.557) -- (-0.063,0.556) -- (-0.089,0.555) -- (-0.114,0.553) -- (-0.139,0.550) -- (-0.164,0.548) -- (-0.190,0.544) -- (-0.214,0.541) -- (-0.239,0.537) -- (-0.264,0.532) -- (-0.288,0.527) -- (-0.313,0.522) -- (-0.337,0.516) -- (-0.361,0.509) -- (-0.385,0.503) -- (-0.408,0.496) -- (-0.431,0.488) -- (-0.454,0.480) -- (-0.477,0.472) -- (-0.500,0.464) -- (-0.522,0.455) -- (-0.544,0.445) -- (-0.565,0.436) -- (-0.586,0.426) -- (-0.607,0.416) -- (-0.628,0.405) -- (-0.648,0.394) -- (-0.668,0.383) -- (-0.687,0.372) -- (-0.706,0.360) -- (-0.725,0.349) -- (-0.743,0.337) -- (-0.761,0.325) -- (-0.779,0.312) -- (-0.796,0.300) -- (-0.812,0.287) -- (-0.828,0.275) -- (-0.844,0.262) -- (-0.859,0.249) -- (-0.874,0.236) -- (-0.888,0.223) -- (-0.902,0.210) -- (-0.915,0.197) -- (-0.928,0.184) -- (-0.941,0.171) -- (-0.953,0.158) -- (-0.964,0.145) -- (-0.975,0.132) -- (-0.986,0.119) -- (-0.996,0.107) -- (-1.006,0.094) -- (-1.015,0.082) -- (-1.024,0.070) -- (-1.032,0.058) -- (-1.040,0.046) -- (-1.047,0.034) -- (-1.054,0.022) -- (-1.061,0.011) -- (-1.067,-0.000);
\draw[thin] (0.687,0.372) -- (-0.9,-0.4) node[below] {$q_K(t)$};
\draw[thin] (0.35,0.1) -- (1.6,-0.4) node[below] {$\mathcal N(K)$};
\node[font=\small] at (0,0.77) {$K\setminus\mathcal N(K)$};
\end{scope}
\begin{scope}[xshift=5.6cm]
\path[draw=black!50, densely dotted] (0.176,1.000) -- (2.924,0.000) -- (0.000,0.000) -- (-2.747,1.000) -- cycle;
\path[fill=black!12] (-0.373,0.977) -- (-0.237,1.000) -- (0.176,1.000) -- (2.647,0.101) -- (2.684,0.000) -- (0.000,0.000) -- (-1.473,0.536) -- (-1.367,0.614) -- (-1.257,0.681) -- (-1.134,0.744) -- (-1.000,0.802) -- (-0.856,0.855) -- (-0.703,0.902) -- cycle;
\path[fill=black!55] (-0.472,0.172) -- (-0.342,0.283) -- (-0.216,0.366) -- (-0.083,0.435) -- (0.057,0.489) -- (0.208,0.529) -- (0.360,0.554) -- (0.519,0.564) -- (0.665,0.557) -- (0.822,0.534) -- (0.970,0.496) -- (1.113,0.441) -- (1.248,0.372) -- (1.369,0.292) -- (1.473,0.202) -- (1.554,0.107) -- (1.619,0.000) -- (0.000,0.000) -- cycle;
\path[draw, thick] (-0.373,0.977) -- (-0.237,1.000) -- (0.176,1.000) -- (2.647,0.101) -- (2.684,0.000) -- (0.000,0.000) -- (-1.473,0.536) -- (-1.367,0.614) -- (-1.257,0.681) -- (-1.134,0.744) -- (-1.000,0.802) -- (-0.856,0.855) -- (-0.703,0.902) -- cycle;
\draw[dashed] (1.620,-0.000) -- (1.612,0.014) -- (1.605,0.027) -- (1.598,0.040) -- (1.590,0.053) -- (1.582,0.066) -- (1.574,0.079) -- (1.565,0.091) -- (1.557,0.104) -- (1.548,0.116) -- (1.539,0.128) -- (1.529,0.140) -- (1.520,0.151) -- (1.510,0.162) -- (1.500,0.174) -- (1.490,0.185) -- (1.480,0.195) -- (1.469,0.206) -- (1.459,0.216) -- (1.448,0.226) -- (1.437,0.236) -- (1.426,0.246) -- (1.414,0.256) -- (1.402,0.266) -- (1.390,0.275) -- (1.378,0.285) -- (1.365,0.295) -- (1.352,0.304) -- (1.339,0.314) -- (1.326,0.323) -- (1.312,0.332) -- (1.298,0.342) -- (1.283,0.351) -- (1.269,0.360) -- (1.254,0.369) -- (1.239,0.378) -- (1.223,0.387) -- (1.208,0.395) -- (1.192,0.404) -- (1.175,0.412) -- (1.159,0.420) -- (1.142,0.428) -- (1.125,0.436) -- (1.108,0.444) -- (1.091,0.451) -- (1.073,0.458) -- (1.055,0.466) -- (1.037,0.473) -- (1.019,0.479) -- (1.000,0.486) -- (0.982,0.492) -- (0.963,0.498) -- (0.943,0.504) -- (0.924,0.509) -- (0.905,0.515) -- (0.885,0.520) -- (0.865,0.525) -- (0.845,0.529) -- (0.825,0.534) -- (0.804,0.538) -- (0.784,0.541) -- (0.763,0.545) -- (0.742,0.548) -- (0.721,0.551) -- (0.700,0.554) -- (0.679,0.556) -- (0.657,0.558) -- (0.636,0.560) -- (0.614,0.561) -- (0.592,0.562) -- (0.570,0.563) -- (0.548,0.564) -- (0.526,0.564) -- (0.504,0.563) -- (0.482,0.563) -- (0.460,0.562) -- (0.438,0.561) -- (0.415,0.559) -- (0.393,0.558) -- (0.370,0.555) -- (0.348,0.553) -- (0.325,0.550) -- (0.303,0.547) -- (0.280,0.543) -- (0.258,0.539) -- (0.235,0.535) -- (0.212,0.530) -- (0.190,0.525) -- (0.167,0.520) -- (0.145,0.514) -- (0.122,0.508) -- (0.100,0.502) -- (0.077,0.495) -- (0.055,0.488) -- (0.032,0.481) -- (0.010,0.473) -- (-0.012,0.464) -- (-0.034,0.456) -- (-0.056,0.447) -- (-0.078,0.437) -- (-0.099,0.427) -- (-0.120,0.417) -- (-0.142,0.407) -- (-0.163,0.396) -- (-0.184,0.384) -- (-0.204,0.373) -- (-0.225,0.361) -- (-0.245,0.348) -- (-0.265,0.336) -- (-0.285,0.322) -- (-0.305,0.309) -- (-0.325,0.295) -- (-0.344,0.281) -- (-0.363,0.266) -- (-0.382,0.251) -- (-0.401,0.236) -- (-0.419,0.221) -- (-0.437,0.205) -- (-0.455,0.189) -- (-0.473,0.172);
\draw[very thin] (-0.4,0) -- (3.0,0);
\draw[very thin] (0.376,-0.137) -- (-2.443,0.889) node[below right=1pt] {$\ell_\varepsilon$};
\draw[dash dot, black!60] (0,0) -- (0.212,1.200);
\fill (0,0) circle (1.2pt) node[below left=0pt] {$O$};
\fill (0.176,1.000) circle (1.2pt) node[above right=1pt] {$C$};
\end{scope}
\end{tikzpicture}
\caption{Left: a $\theta$-cap $K$ ($\theta=70^\circ$), the path of the inner corner $q_K(t)$, $0\le t\le\theta$, and the niche $\N(K)$ (dark), swept out by the wedges $W_K(t)\cap \Fan$; the monotone sofa is $K\setminus\N(K)$. Right: an $\omega$-cap in the rhombus $P_\varepsilon$ ($\theta=70^\circ$, $\omega=50^\circ$), with the fixed points $O$, $C$, the line $\ell_\varepsilon$ and the diagonal of the mirror symmetry $R$.}\label{z:fig:cap}
\end{figure}

The sofa lies in every supporting hallway. The intersection of the outer half-planes of all of them with the strip $P$ is a compact convex set $K$, the \emph{cap}. Each pair of inner walls cuts out an open \emph{wedge} $W(t)$. Their union in the closed upper half-plane is the \emph{niche} $\N(K)$. Since the sofa is connected, the niche lies in the cap by \Cref{z:thm:R1}. Thus
\[
 S\subseteq K\setminus\N(K),\qquad |S|\le\A(K):=|K|-|\N(K)|.
\]
Conversely, if a cap contains its niche, the entire remainder is a moving sofa. This is Baek's reduction. The key geometric fact is that for $\theta\le\pi/2$ moving a point of any wedge vertically down keeps it in the wedge (\Cref{lem:wedge}). The region beneath the corner path therefore belongs to the niche. See \Cref{z:fig:cap} for the geometry and \Cref{z:sec:ch2} for the proof.

\subsection{Balanced maximum caps}\label{sec:ov-balanced}
\citet{gerver1992} observed that the sides of a maximum-area polygonal sofa should balance. Moving a wall outward gains area along its outer edge and loses area along its inner edge. The difficulty is that the variation can disconnect the sofa.

Following \citet{baek}, we first keep only finitely many hallway angles and maximize $|K|-|\N(K)|$ over polygon caps. The functional charges the entire niche, including any part outside the polygon. Varying the walls now shows that the cap boundary and the broken line along the niche have the same total length in each direction. The convex boundary puts these segments in angular order. Since the normals lie in a semicircle, no rearrangement can go farther in any supporting direction. Hence the maximizing polygon contains its niche (\Cref{z:thm:polyconn}).

Refining the mesh gives a \emph{balanced maximum cap}. It maximizes $\A$ and contains its niche (\Cref{z:thm:R2}). Compactness follows because a wide cap incurs a niche cost quadratic in its width (\Cref{z:lem:width}).

\subsection{Injectivity}\label{sec:ov-injectivity}
\begin{figure}[t]
\centering
\begin{tikzpicture}[scale=1.9]
\coordinate (y) at (0,0);
\coordinate (ca) at (315:1.8);
\coordinate (cb) at (205:1.5);
\coordinate (q) at (-0.2119,-1.2021);
\coordinate (fa) at (315:{tan(35)});
\coordinate (fb) at (205:{tan(35)});
\fill[black!10] (cb) .. controls ($(cb)+(25:0.9)$) and ($(ca)+(135:0.9)$) .. (ca) -- ($(ca)+(250:0.9)$) -- ($(cb)+(290:0.9)$) -- cycle;
\draw[thick] (cb) .. controls ($(cb)+(25:0.9)$) and ($(ca)+(135:0.9)$) .. (ca);
\draw (315:2.4) -- (y) -- (205:2.2);
\draw[densely dashed] ($(q)+(315:1.3)$) -- (q) -- ($(q)+(205:1.3)$);
\fill (y) circle (1.2pt) node[above=2pt,xshift=2pt] {$y$};
\fill (q) circle (1.2pt) node[below=3pt,xshift=-1pt] {$q$};
\fill (ca) circle (1.2pt) node[right=1pt,yshift=2pt] {$c_\alpha$};
\fill (cb) circle (1.2pt) node[above left=0pt] {$c_\beta$};
\draw[decorate, decoration={brace, amplitude=4pt}] (y) -- (ca) node[midway, above right=2pt] {$f$};
\draw[decorate, decoration={brace, amplitude=4pt}] (cb) -- (y) node[midway, above left=1pt] {$g$};
\draw[->] (y) -- ++(135:0.6) node[above] {$v_\alpha$};
\draw[->] (cb) -- ++(205:0.7) node[below] {$v_\beta$};
\draw[blue!65!black,thin] (fa)--(q)--(fb);
\draw[blue!65!black,thin] ($(fa)+(135:.085)$)--++(225:.085)--++(315:.085);
\draw[blue!65!black,thin] ($(fb)+(25:.085)$)--++(295:.085)--++(205:.085);
\fill[blue!65!black] (fa) circle (.85pt) (fb) circle (.85pt);
\node at (0.80,-1.12) {$K$};
\end{tikzpicture}
\caption{The arm lengths $f,g$ locate the contacts $c_\alpha,c_\beta$ on the outer walls. The perpendiculars from the inner corner $q$ (blue) have length one. Their feet lie at distance $\tau$ from $y$, so the contacts shown here lie beyond both feet. The dashed rays are the inner walls.}\label{z:fig:arms}
\end{figure}
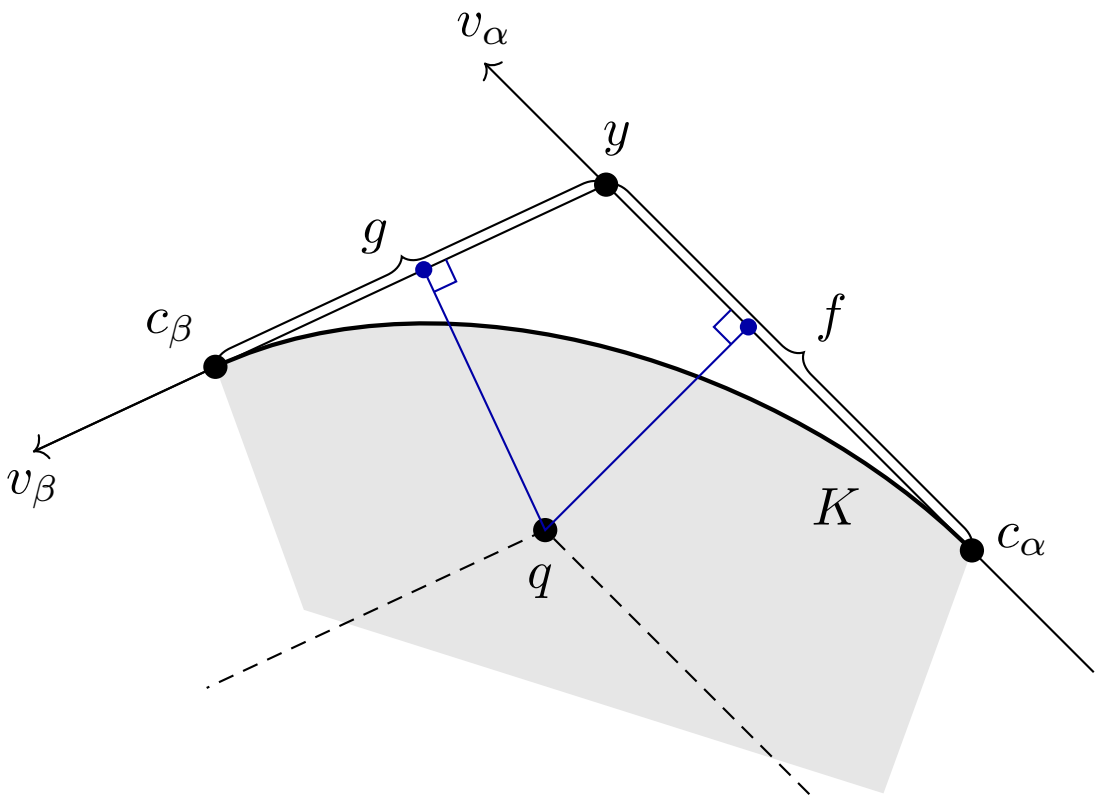

Here and below $s=\sin\theta$ and $c=\cos\theta$. If the corner path doubles back, its signed area may count the same region twice. We can tell which way the corner moves by looking at the contacts on the outer walls. Measure distances along each wall from the outer corner $y(t)$. The foot of the perpendicular from $q(t)$ is at distance $\tau=\tan(\theta/2)$ on each wall. Let $f(t)$ and $g(t)$ be the distances to the contacts with the cap on the walls with normals $u_{\alpha(t)}$ and $u_{\beta(t)}$, respectively, called the \emph{arm lengths} (\Cref{z:fig:arms}). Differentiating the wall equations gives (\Cref{lem:corners})
\[ q'(t)=\frac{(g-\tau)\,v_{\alpha(t)}+(f-\tau)\,v_{\beta(t)}}{s},\qquad v_\varphi=u_{\varphi+\pi/2},\quad \tau=\tan\tfrac\theta2, \]
so $q$ moves monotonically to the left as long as $f,g\ge\tau$. At $\theta=\pi/2$ the threshold is Baek's $1$.

For a balanced maximum cap with rotation angle $0<\omega\le\theta$, the balancing condition becomes a differential inequality for the arm lengths (\Cref{prop:limit}):
\[ f(0)=\frac1s,\qquad f'\ge kf+m_\theta(g)\quad\text{a.e.},\qquad k=\cot\theta, \]
with an explicit nondecreasing function $m_\theta$, and the mirror inequality for $g$. We rescale time by $x=t/s$ and the arms by $F=(f-\tau)/s$, $G=(g-\tau)/s$. The negative parts of $F,G$ have zero data at opposite ends. We compare them using a pair of weights whose vector rotates at speed at most $1+c/2$. The available time $\omega/s$ allows at most a quarter-turn, and equality would force a negative part to stay at its maximum up to an endpoint where it vanishes. Thus $F,G\ge0$. The positive forcing in the arm inequalities then gives $f,g\ge1/s\ge\tau$, with $f,g>\tau$ on $(0,\omega)$ (\Cref{thm:injU}). For $\theta>\pi/2$ even the initial value $F(0)=c/s^2$ is negative.

\subsection{The one-phase regime}\label{sec:ov-onephase}
Assume $0<\theta<\pi/2$ and $\omega=\theta$. If $q_K$ moves from right to left, the niche contains each vertical segment from the floor up to the path, apart from its upper endpoint. Where the path dips below the floor it contributes negatively to the signed area. Thus
\[
 \A(K)\le\Q(K):=|K|-\J(q_K),\qquad
 \J(q)=\tfrac12\int q\x dq
\]
by \Cref{thm:main}(b). When does the signed area account for the whole niche? This question determines the first transition angle.

\emph{Concavity.} $\Q$ is a quadratic polynomial in the support function of $K$. Its quadratic part is
\[ \Phi_2(L)=-\frac12\int_0^\theta f_L^2\,dt-\frac12\int_0^\theta m_L^2\,dt\ \le0, \]
where $f_L$ and $m_L$ are linear in the difference $L$ of two support functions (\Cref{thm:concave}). In particular, the second derivative along any segment of support data is nonpositive. Thus $\Q$ is concave on the convex set of caps.

\emph{The maximizer.} We seek a stationary point in the affine space of support data with the prescribed end values. The interior variations give curvature radii $(g-\tau)/s$ and $(f-\tau)/s$ on the two arcs. The endpoint variations give $f(0)=g(\theta)=1/s$. Substituting the radii decouples the arm equations. The first becomes $f'=kf+\tau/s$, whence
\[ f_\theta(t)=\frac{e^{t\cot\theta}-1+c}{s\,c}, \]
and the cap $K_\theta$ is explicit (\Cref{prop:Ktheta}). Its value is $\Q(K_\theta)=A_1(\theta)$ (\Cref{prop:value}). This is where the exponential $e^{\theta\cot\theta}$ comes from.

\emph{The first transition.} When does the niche of $K_\theta$ consist exactly of the region below the corner path? The danger is that a wedge $W(t)$ reaches above the path. The inner wall of the hallway at time $t$ must therefore stay below the later part of the path. The initial slope of the clearance at the far endpoint decides this for the entire path. By \Cref{lem:G} the condition is
\[ e^{\theta\cot\theta}\ \ge\ 1+2\cos\theta-\cos^2\theta, \]
that is, exactly when $\theta\le\varphi^*$ (\Cref{lem:phistar}). For $\theta>\varphi^*$ the wedge at small $t$ cuts off a sliver of the region above the path near the end point $q(\theta)$. The upper bound is still valid there but is no longer attained.

\subsection{The five-phase regime}\label{sec:ov-fivephase}
For $\varphi^*<\theta\le\pi/2$ the optimal sofa has five contact phases (\Cref{def:phases}). The inner corner traces the \emph{core} during the middle three phases. One inner wall traces a \emph{tail} during the first two phases, the other during the last two. The one-phase bound misses the area under these tails.

\begin{figure}[t]
\centering
\begin{tikzpicture}[scale=2.9,font=\small]
\def\rad{.8}
\def\cut{25}
\pgfmathsetmacro{\xtop}{\rad-tan(\cut)}
\pgfmathsetmacro{\xend}{\rad+.14*tan(\cut)}
\def\capshape{(-1.8,0) arc[start angle=180,end angle=90,radius=1] -- (.8,1)
 arc[start angle=90,end angle=0,radius=1] -- cycle}
\fill[black!7] \capshape;
\fill[black!38] (.8,0) arc[start angle=0,end angle=180,radius=.8] -- cycle;
\foreach \sgn/\pat/\body/\lineName/\floorName/\qName in
 {1/{north east lines}/B_K/b^R_K/W^R_K/{q_K(\varphi)},
 -1/{north west lines}/D_K/d^L_K/Z^L_K/{q_K(\theta-\varphi)}}{
 \begin{scope}[xscale=\sgn]
 \begin{scope}
 \clip \capshape;
 \path[pattern=\pat,pattern color=black!55] (.8,0) -- (\xtop,1) -- (2,1) -- (2,0) -- cycle;
 \end{scope}
 \draw[dash dot] (\xtop,1) -- (\xend,-.14);
 \draw[thin] (50:.8) -- (.94,1.16) node[above] {$\qName$};
 \fill (50:.8) circle (.95pt);
 \fill (.8,0) circle (.95pt);
 \node at (.72,-.20) {$\floorName$};
 \node at (.235,.883) {$\lineName$};
 \node[fill=black!7,inner sep=1pt] at (1.17,.44) {$\body$};
 \end{scope}
}
\draw[thick] \capshape;
\draw[very thin] (-1.95,0) -- (1.95,0);
\draw[line width=1.4pt] (50:.8) arc[start angle=50,end angle=130,radius=.8];
\node at (0,.28) {$\N(K)$};
\end{tikzpicture}
\caption{A strict upper bound. In the Hammersley construction with $\theta=\pi/2$ and $r=4/5$, the corner traces the semicircle $q(t)=r u_{2t}$. The cuts at $\varphi=25^\circ$ and $\theta-\varphi$ leave the thick arc as core. All inner $\alpha$-lines pass through $W^R_K=(r,0)$, so $B_K$ is the entire hatched part on the right and its tail arc is a point. The reflected statement holds for $D_K$. The two hatched portions of the dark niche are therefore missed by the area subtraction in $\Q_\theta$.}\label{z:fig:Q}
\end{figure}
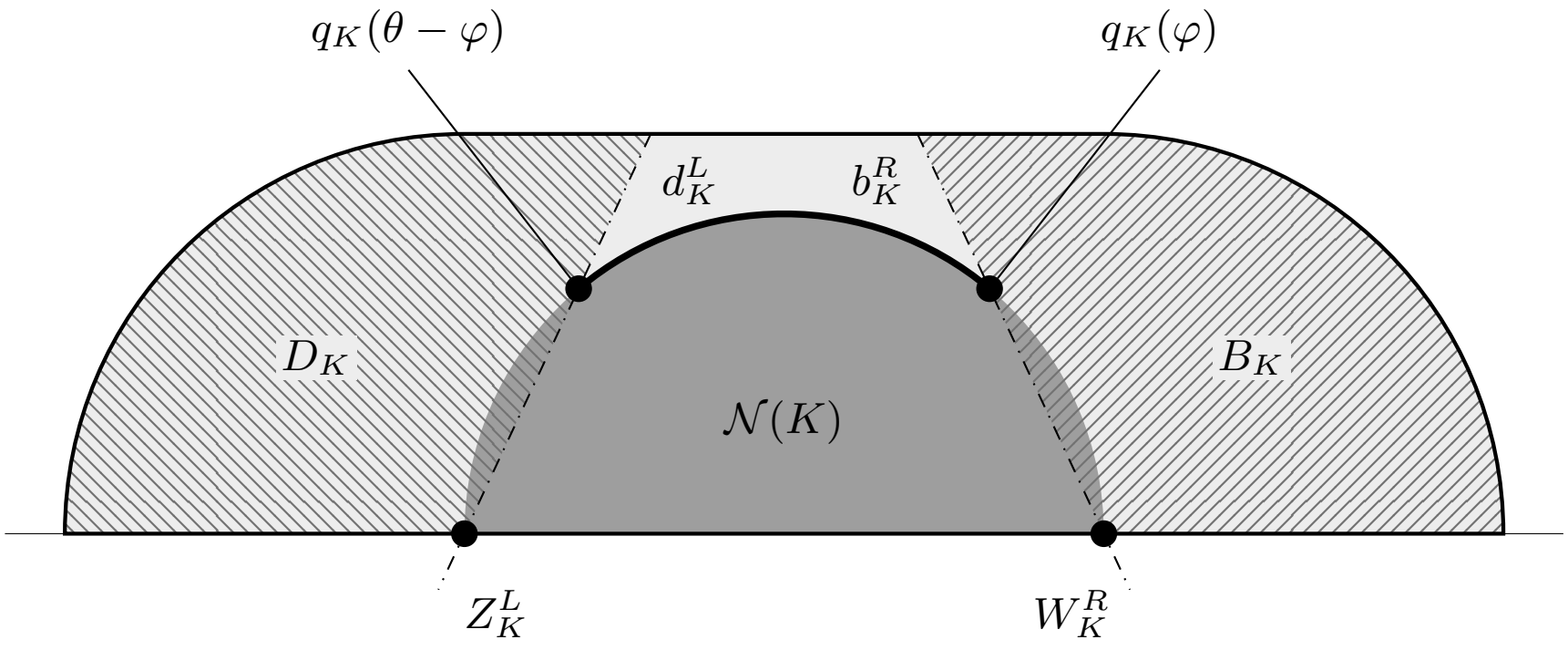

To include it, \citet{baek} introduces two convex bodies $B,D$ whose boundaries follow the tails. His functional $\Q_\theta(K,B,D)$ subtracts from $|K|$ the area below the core and the two areas cut off by $B,D$ (\Cref{z:def:Q,z:fig:Q}). In extending the construction to angle $\theta$ we replace Baek's nonlinear restriction $|K|\ge2.2$ by the linear width condition \eqref{z:eq:W}, valid for all balanced maximum caps (\Cref{z:sec:Q}).

\emph{Constructing $G_\theta$.} In each phase the radii of curvature are fixed by balancing, and the arm-length equations become linear ODEs with constant coefficients. So the five-phase cap is explicit in exponential and trigonometric functions of two unknown angles $0<\varphi<\psi<\theta/2$, the ends of the phases (\Cref{prop:closed}). The angles are fixed by the \emph{matching equation}, a single complex equation saying that the right end $q(\varphi)$ of the core is the point where the second tail begins (\Cref{def:match}). At $\varphi=\psi=0$ and $\theta<\pi/2$ one of its two real components reduces to the equation $e^{\theta\cot\theta}=1+2c-c^2$ of the critical angle. So the five-phase family branches off the one-phase family exactly at $\varphi^*$. The two real components of the matching equation, the \emph{matching moments}, play different roles. At each fixed angle, the first determines a graph in the triangle of admissible cuts. The second changes sign between the origin and the first point where this graph meets the line $\varphi+\psi=\theta/2$ of \eqref{eq:V1}, and every zero crosses upward. This gives existence and uniqueness together (\Cref{thm:exist,prop:fp-unique}).

\emph{Optimality.} We then check that $G_\theta$ is a valid sofa whose niche is bounded by the core and the two tails (\Cref{thm:valid}), and that the directional derivatives of $\Q_\theta$ at $G_\theta$ are nonpositive (\Cref{thm:DQ}). Since $\Q_\theta$ is concave, $G_\theta$ maximizes it.

\subsection{The rotation angle}\label{sec:ov-rotation}
It remains to justify the restriction to full turns of pattern~I. A sofa with nonpositive net rotation has area strictly below that of the Hammersley construction, by considering either a bisector section or the two end strips (\Cref{lem:rev2}). A motion with net rotation at least $\theta$ already visits every orientation of a full turn. In both arguments the sofa may reverse direction along the way.

For a shorter positive turn the end strips intersect in a rhombus. Following Baek's Chapter~4, we show that for a balanced maximum cap of sufficiently large sofa area, a single wedge removes an entire triangle at the corner of this rhombus. The remaining set fits every intermediate strip needed to complete the turn (\Cref{thm:corner}). The argument uses the side lengths of a balanced maximum cap and an area threshold $2/s$ that the Hammersley construction beats at every acute or right angle. In the one-phase range the shorter arm integral also gives a quantitative loss (\Cref{thm:under}). \Cref{sec:assembly} puts the steps together and proves parts~(a) and~(b) of the Main Theorem.

\section{The proof for obtuse angles}\label{sec:ov-obtuse}
For $\pi/2<\theta<\pi$ two things change: both patterns compete, and the wedges no longer share a direction. We respond with a relaxed problem. \Cref{part:obtuse} is organized around these three points.

\emph{Both patterns compete.} The teardrop $T_\theta$ of pattern~II beats every pattern-I sofa for $\theta>\theta_c$. So the proof needs a sharp bound for pattern~II and a bound for the partial rotations on both sides.

\emph{The wedges no longer share a direction.} For $\theta\le\pi/2$ every wedge $W(t)$ contains the downward ray from each of its points, which is why the region below the corner path lies in the niche, and why the balanced sofas stay connected. For $\theta>\pi/2$ the arc of common directions of all wedges is empty. The connectedness argument for balanced polygon caps and the area comparison for the one-phase bound both lose their geometric justification. Even the sign condition used to prove injectivity fails at the first step ($F(0)=c/s^2<0$).

\emph{A relaxed problem.} Since the connectedness argument is no longer available, we bound a larger class. It contains every compact $S\subset P$ that fits, at each required orientation $t\in\Theta$, inside some translate of the hallway rotated by $t$. The translations at different orientations are unrelated, and $S$ need not be connected. Every moving sofa belongs to this relaxed class $\mathcal S(\Theta)$ of \Cref{o:def:A-classes}, so an upper bound for the class bounds $\mu$. The two full turns give $\SI=\mathcal S([0,\theta])$ and $\SII=\mathcal S([\theta-\pi,0])$, with area suprema $\muI$ and $\muII$. For partial rotations we retain the final strip as well. Even in these larger classes, the maximizers are horizontal translates of $G_\theta$ for pattern~I up to $\theta_c$, and of the teardrop for pattern~II (\Cref{un:cor:recover,o:thm:A-muII}).

In pattern~I we still take the intersection of the outer half-planes with $P$, but a wedge may now cut across the cap boundary. Accordingly we maximize $|K\setminus\N(K)|$, subtracting only the part of the niche inside the cap (\Cref{o:B:prop:caps}).

\subsection{The two families of sofas}\label{sec:ov-explicit}
The pattern-I family $G_\theta$ for $\pi/2<\theta\le\theta_3$ continues Gerver's sofa (\Cref{o:ch:G}). Each phase is again a linear ODE with constant coefficients, the junctions are fixed by balancing, and one matching condition closes the system. The five-phase family continues from $\pi/2$ to $\theta_2$, changing type at $\theta_1$ where a phase junction passes the midpoint. At $\theta_2$ the phases in which one tail and the core touch the sofa shrink to points, and the sofa has three phases from there on; we construct it up to $\theta_3>\theta_c$. The five phases come in two orders. In the \emph{Gerver order}, for $\theta<\theta_1$, the two tails touch the sofa in disjoint time intervals, as for Gerver's sofa. In the \emph{obtuse order}, for $\theta_1<\theta<\theta_2$, their contact intervals overlap. At fixed phase lengths the two matching moments determine the initial arms by a linear system. For the Gerver order, a crossing criterion common to acute and obtuse angles gives uniqueness (\Cref{lem:gerver-crossing}). For the other order, the excess of the meeting angle over $\theta/2$ increases strictly with the length (\Cref{lem:five-meeting}). Together they give uniqueness on the full five-phase domain (\Cref{sec:five-count}). Above the floor, the core and tails bound exactly the swept niche (\Cref{lem:swept-slices} and \Cref{o:A:swept-niche}).

The teardrop $T_\theta$ of \Cref{o:ch:T} is our candidate for pattern~II. Throughout the rotation the inner corner of the hallway touches the sofa, and the two outer walls slide along it. The inner corner traces the rounded left end. Two horizontal segments join it to the outer contact arcs, which meet at the tip. A Wronskian comparison proves positivity of the radii of curvature. Pairing reflected contacts then shows that the gain from turning the wall exceeds the loss from horizontal contraction at every pair. Thus even the scaled area $\sin\theta\,\Tarea(\theta)$ increases throughout the obtuse range (\Cref{o:A:lem:phase,o:A:lem:sT}). The pattern-I area, by contrast, decreases by the first-variation formula. Comparing the two families gives the crossing angle $\theta_c$, where $\Garea(\theta_c)=\Tarea(\theta_c)=1.8674\ldots$ (\Cref{o:A:thm:compare}).

\subsection{Pattern II}\label{sec:ov-patternII}
For pattern~II the hallway rotates through $[\theta-\pi,0]$, an interval of length $\pi-\theta<\pi/2$. At interior times the wedges all contain the horizontal direction $(-1,0)$. Pairing crossings at each height bounds the surviving area of a full-height competitor by the signed area between the right boundary of its cap and the corner path. This defines a functional $\Q_{\rm II}$ (\Cref{o:A:sec:patII}). We show that it is a concave quadratic whose only null directions are horizontal translations, and that the teardrop cap is its stationary point (\Cref{o:A:thm:concII,o:A:thm:QmaxII}). The coefficient that penalizes horizontal displacement of the endpoints is a positive multiple of the length of a horizontal edge of the teardrop. Thus the same sign that makes the construction possible also gives strict concavity modulo translations.

Two more steps make this rigorous for all of $\SII$. First, for sets that meet both walls of the strip, the cap contains every point of the corner path strictly between those walls. This is the hypothesis needed in the signed area bound (\Cref{o:A:lem:scaleII,o:A:thm:condII}). Second, sets that do not meet both walls are scaled to full height, at a controlled cost (\Cref{o:A:thm:lowII}). The result is $\muII=\Tarea$, with equality only for horizontal translates of the teardrop (\Cref{o:thm:A-muII}). For a shortened turn of magnitude $\varkappa$ we append the final slide to the path. The same pairing argument then bounds the area by $\Q_\varkappa$ (\Cref{o:A:sec:underII}).

\subsection{Pattern I for obtuse angles}\label{sec:ov-patternI}
This is the longest part of the proof (\Cref{o:ch:B,o:ch:C}). We keep Baek's core-plus-tails functional $\Q_\theta$, which is defined for all $\theta<\pi$, and must now control the error caused by loops in the corner path.

\emph{Concavity by a sum of squares.} The second variation of $\Q_\theta$ along a Minkowski segment is minus an explicit sum of squares, for every split point $m$ of the core (\Cref{u2:prop:sos}):
\[ -\frac{d^2}{d\lambda^2}\Q_\theta=\int_\varphi^m\xi^2+\int_m^\chi\eta^2+\Sigma_m . \]
This holds for all $0<\theta<\pi$, and it gives a short proof of the concavity that Baek proves with Mamikon's theorem \citep{mnatsakanian1997}. Here $\xi,\eta$ are the changes in the two arm lengths $f,g$ and $\Sigma_m$ collects the remaining squares. For $\pi/2<\theta\le\theta_c$, using the cuts of $G_\theta$, we can add a nonnegative correction to $\Q_\theta$ while retaining the upper bound $\Garea(\theta)$ (\Cref{o:B:cor:Qpen}).

\emph{A defect bound in place of injectivity.} Without injectivity the corner path may loop. We compare its winding number plus the two tail indicators with the indicator of the niche in the cap. The resulting area bound accounts for the negative parts of the arms and for any overlap of the tails above the core (\Cref{o:B:thm:defect}). Explicit geometric properties of the cap rule out this overlap. These properties hold for every \emph{structured} maximizer (\Cref{o:B:def:structured}), so $\muI=\Garea$ as soon as one maximizer is structured (\Cref{o:B:thm:main}).

\emph{The structure of a maximizer.} Moving a wall outward gains area along the exposed part of its face. Comparing this gain with the loss along the inner wall bounds the curvature measure of the exposed boundary (\Cref{o:thm:C-law}). To extend these bounds to the whole arc we must exclude contact of positive length with the closed niche. We do this for a maximizer with \emph{interval projection}, one whose horizontal projection is an interval, unless a supporting line separates it into two pieces. In the absence of such a separation we obtain all the required properties, including the signs of the arms (\Cref{o:thm:C-main}).

A separation lets us raise one piece while preserving feasibility. We can therefore exclude this possibility by choosing a maximizer with largest vertical moment. To prove uniqueness we will need to make this choice among competitors distinct from the proposed solution (\Cref{un:cor:recover}).

\subsection{Above the crossing angle}\label{sec:ov-above}
For $\theta>\theta_c$ it suffices to prove $\muI(\theta)<\Tarea(\theta)$. We compare two angles directly. If $S\in\SI(\theta)$ and $0<\phi<\theta$, the scaled set $L(\phi,\theta)^{-1}S$ belongs to $\SI(\phi)$. Thus
\[ \muI(\theta)\le L(\phi,\theta)^2\,\muI(\phi),\qquad L(\phi,\theta)=\frac{\cos\frac{2\phi-\theta}4}{\cos\frac\theta4} \]
(\Cref{o:B:lem:angle}). Take $\phi=\theta_c$, where $\muI(\theta_c)=\Garea(\theta_c)=\Tarea(\theta_c)$. Multiplication by $\sin\theta$ makes the dilation bound decrease while the scaled teardrop area increases. Thus $\muI<\Tarea$ on all of $(\theta_c,\pi)$ (\Cref{o:B:thm:above}). The structure theory of the maximizer is therefore needed only up to $\theta_c$.

For partial rotations $\omega=\theta-\varepsilon$ with $0<\varepsilon<\pi/2$, the two end strips alone sometimes give a strict bound. In the remaining range we compare the area lost in extending the turn with the area that can be added along the boundary. In that range we obtain $|S|\le\muI(\theta)$, with equality only if a copy of $S$ belongs to $\SI$ (\Cref{o:B:cor:partial}). \Cref{o:ch:D} assembles the bounds according to the net rotation.

\section{Uniqueness}\label{sec:ov-unique}
The area argument can select a convenient maximizer. Part~(e) asks us to start with any optimal sofa and recover its shape. The same three steps occur on both sides of the right angle.

\emph{Penalized selection.} Given a maximizing cap $K_*$, subtract from the polygon area functional a weighted sum of squared differences from the supports of $K_*$. The penalized maximizers converge to $K_*$, and their first-variation inequalities hold up to errors that vanish in the limit. Thus $K_*$ inherits the limiting first-order bounds. The Lean formalization of the right-angled case introduced this argument \cite{vltanh}. We adapt it to both full and partial turns (\Cref{ch:uniq-acute}).

For pattern~I in the range $\pi/2<\theta\le\theta_c$, any other maximizer normalized to meet the ceiling and with interval projection would split into two pieces. We show that closing horizontal gaps cannot produce $G_\theta$ from any other competitor. This lets us maximize the vertical moment among all remaining maximizers and then increase it by moving one piece, proving uniqueness even in the relaxed class (\Cref{un:sec:recover}).

\emph{The equality case of concavity.} If two caps both maximize a concave quadratic functional, the functional is constant on the segment between them, so its second variation vanishes. For the one-phase functional the two squares in the area deficit vanish. For $\Q_\theta$ all the squares at a single split point vanish. In either case the support differences satisfy the same pair of first-order equations, propagating a horizontal translation from the split to both ends of the core (\Cref{un:lem:squares,un:cor:rigid}). This identifies the maximizing cap in pattern~I up to horizontal translation.

\emph{From the cap to the sofa.} For the candidate cap the region outside the niche is the closure of its interior. A closed subset of full area contains that interior and hence the whole region. This determines the sofa point by point. Finally, for $0<\theta\le\theta_c$, $G_\theta$ has width $1$ vertically and width greater than $1$ in every other direction. The two end strips must therefore be parallel in the frame of the sofa, which excludes $0<\theta-\omega<\pi$.

At $\theta_c$ the same arguments show that an optimal sofa that turns with the corner is congruent to $G_{\theta_c}$, and one that turns against it is congruent to the teardrop. Both kinds exist, and they are not congruent, because the teardrop is convex and $G_{\theta_c}$ is not.

\section{Numerical values}\label{sec:ov-computer}
The transition angles are defined by matching or equality of areas. The proofs locate the relevant crossings before computing their decimal values. For the acute five-phase family, \Cref{sec:exist} proves a single crossing at each angle.

In the three-phase family the matching condition asks whether the two arms meet in the time left before the midpoint of the turn. We follow the gap between the arms in the middle phase and the length of a chord of a circle in the incoming phase. In both coordinates the acceleration is proportional to the displacement, so conservation of energy gives the speed along each path. Pairing points equidistant from the midpoint of the circular projection then lets us compare the travel times by convexity (\Cref{lem:time-mean,lem:three-trials}). Convexity of the area as a function of the excess time, the time left over at a trial speed, then bounds the crossing with the teardrop without solving for the matching time (\Cref{eq:three-area-at-bound}).

Bisection supplies the quoted approximations to the transition angles. The numerical illustrations are independent of the proof. \Cref{o:app:cert} is a guide to the key inequalities and where they are proved.

\section{Relation to earlier proofs}\label{sec:ov-related}
For $\theta\le\pi/2$ we follow Baek's proof at the right angle. His Sections~2.1--2.2 and his Chapter~5 correspond to \Cref{z:sec:prelim}, the rest of his Chapter~2 and his Chapter~3 to \Cref{z:sec:ch2,z:sec:ch3}, his Chapter~4 to \Cref{sec:ch4}, his Chapter~6 to \Cref{sec:ch6}, and his Chapters~7 and~8 to \Cref{z:sec:Q}. We give the arguments in full at angle $\theta$ and use no result of Baek without proof. His numbering serves only for comparison. In passing from caps to triples $(K,B,D)$ we make explicit a hypothesis used in Baek's proof of his Theorem~8.1.8. In both arguments the relevant caps contain their niches (\Cref{rem:scope}).

The new ingredients in \Cref{part:acute} include the proof of optimality in the one-phase regime, the closed form of the five-phase sofa and the determination of its parameters, the extension of partial turns, and an angular comparison for the coupled arm inequalities. In \Cref{part:obtuse} we retain the caps, the niche and the core-plus-tails functional. Here we bound a relaxed class that allows disconnected sets, balance only the exposed boundary, estimate the error due to loops and compare hallway angles above $\theta_c$. The sum-of-squares identity for $\Q_\theta$ works at every angle and also supplies the concavity proof in \Cref{part:acute} (\Cref{z:thm:concave}).

Two tools for uniqueness come from the Lean formalization of the right-angle case \cite{vltanh}. These are penalized selection and the recovery of a regularly closed set from a closed subset of full area. Both are proved here in full. The equality cases of the concavity identities, the rigidity under horizontal contractions and the width argument for partial rotations are new.

\section{Organization and conventions}\label{sec:ov-conventions}
\Cref{part:framework} develops the geometry of supporting hallways and sorts motions by their net rotation. \Cref{part:acute} proves the area bound and uniqueness for $0<\theta\le\pi/2$. \Cref{part:obtuse} treats $\pi/2<\theta<\pi$. The two arguments meet in \Cref{ch:main-proof}, where we also determine the hardest corner. Within each part, constructing the candidates is separate from bounding the competitors. \Cref{sec:onephase,sec:fivephase,o:ch:G,o:ch:T,ch:match-three,ch:match-five} construct the candidate sofas and show that they are moving sofas. For obtuse angles, \Cref{o:B:prop:Gfacts} collects the main properties of $G_\theta$ on which the pattern-I bound relies.

A reader interested primarily in obtuse angles will need the support and variation formulas of \Cref{sec:op-support,z:sec:arcs,z:sec:concave}, the balance identity of \Cref{lem:balanced-variation} and the selection lemma of \Cref{un:sec:select}. For the construction of the five-phase family the shared matching arguments are in \Cref{sec:fp-verify,app:hand}. \Cref{o:app:cert} collects the analytic comparisons and \Cref{app:symbols} lists the recurring notation.

We refer to results of \citet{baek} by their numbers in his paper, as in ``Baek's Theorem~2.3.2''. The area of a set $X\subseteq\R^2$ is $|X|$. Two sets are \emph{congruent} if a rotation followed by a translation maps one onto the other. Allowing reflections as well would change none of our statements, since $G_\theta$ and $T_\theta$ are each symmetric under a reflection. We write $s=\sin\theta$, $c=\cos\theta$, $\tau=\tan(\theta/2)$, $k=\cot\theta$ and $E=e^{\theta k}$. For obtuse angles we frequently use the supplementary angle $\gamma=\pi-\theta$, so $\cos\gamma=|c|$ and $\tan(\gamma/2)=\tau^{-1}$. We specify local conventions where the same letter plays a different role.

\part{Framework}\label{part:framework}
\chapter{Preliminaries}\label{z:sec:prelim}
At each orientation we want to slide the two outer walls inward until they touch the sofa. The distance of each supporting line from the origin, with its sign, is a value of the support function. As the wall turns, the derivative of this function locates the point of contact along the wall. A flat side has a whole interval of contacts, so we need one-sided derivatives.

\Cref{sec:pre-convex,sec:pre-calculus} develop this description of a convex boundary, and \Cref{sec:pre-hallway} applies it to the two corners of a supporting hallway. We adapt Baek's Sections~2.1--2.2 and his Chapter~5. The results hold for $0<\theta<\pi$ unless a smaller range is specified.

\section{Standing notation}
Throughout, $0<\theta<\pi$. For a positive turn $0<\omega\le\theta$ we write $\varepsilon=\theta-\omega$. The net rotation of a general motion in \Cref{fw:ch:motions} may have either sign. We write
\[ s=\sin\theta,\quad c=\cos\theta,\quad \tau=\tan\tfrac\theta2=\frac{1-c}{s}=\frac{s}{1+c}, \]
and $k=\cot\theta$. \Cref{app:symbols} collects the recurring notation.

We also write $u_\varphi=(\cos\varphi,\sin\varphi)$, $v_\varphi=u_{\varphi+\pi/2}=(-\sin\varphi,\cos\varphi)$, and $p\x q=p_1q_2-p_2q_1$. We represent arcs of $S^1=\R/2\pi\Z$ by intervals of real angles and use the identities
\begin{equation}\label{z:eq:trig}
u_\varphi\cdot u_\psi=v_\varphi\cdot v_\psi=\cos(\psi-\varphi),\qquad v_\varphi\cdot u_\psi=\sin(\psi-\varphi),\qquad u_\varphi\x u_\psi=\sin(\psi-\varphi).
\end{equation}
For any real $t$ put
\[ \alpha(t)=\tfrac\pi2-\theta+t,\qquad \beta(t)=\tfrac\pi2+t, \]
so that $\beta(t)-\alpha(t)=\theta$ and
\[ u_{\alpha}=(\sin(\theta-t),\cos(\theta-t)),\quad v_\alpha=(-\cos(\theta-t),\sin(\theta-t)), \]
\[ u_\beta=(-\sin t,\cos t),\quad v_\beta=(-\cos t,-\sin t). \]

\begin{lemma}[Inner products]\label{lem:ip}
$u_\alpha\cdot u_\beta=v_\alpha\cdot v_\beta=c$, $v_\alpha\cdot u_\beta=s$, $u_\alpha\cdot v_\beta=-s$ and $v_\alpha\x v_\beta=u_\alpha\x u_\beta=s$. If $0\le t\le\omega\le\theta\le\pi/2$, the angles $\alpha(t),\beta(t)$ lie in $[\pi/2-\theta,\pi/2+\omega]\subseteq[0,\pi-\varepsilon]$. Hence $u_\alpha,u_\beta$ have nonnegative second component, and for $\varphi\in(0,\pi)$ the first component of $v_\varphi$ is $-\sin\varphi<0$.
\end{lemma}
\begin{proof}
Apply \eqref{z:eq:trig} with $\beta-\alpha=\theta$. For the angle bounds use $\pi/2-\theta\ge0$ and $\pi/2+\omega=\pi/2+\theta-\varepsilon\le\pi-\varepsilon$.
\end{proof}

\section{Convex bodies}\label{sec:pre-convex}
A \emph{convex body} is a nonempty compact convex subset of $\R^2$, possibly with empty interior. For a nonempty compact $S\subseteq\R^2$ the \emph{support function} is $h_S(\varphi)=\max_{p\in S}p\cdot u_\varphi$. We write
\[ \ell(\varphi,h)=\{p:p\cdot u_\varphi=h\},\qquad H_-(\varphi,h)=\{p:p\cdot u_\varphi\le h\},\qquad H_+(\varphi,h)=\{p:p\cdot u_\varphi\ge h\}, \]
and $H^\circ_\pm$ for the open half-planes. The \emph{supporting line} and \emph{supporting half-plane} of $S$ with normal $\varphi$ are $\ell_S(\varphi)=\ell(\varphi,h_S(\varphi))$ and $H_S(\varphi)=H_-(\varphi,h_S(\varphi))$. 

For a convex body $K$ the \emph{face} (or \emph{edge}) $e_K(\varphi)=K\cap\ell_K(\varphi)$ is a segment or a point. Its endpoints are the \emph{vertices} $v^+_K(\varphi)$ and $v^-_K(\varphi)$, the one farthest in the direction $v_\varphi$ and the one farthest in the direction $-v_\varphi$. So, moving counterclockwise along $\partial K$, one traverses $e_K(\varphi)$ from $v^-_K(\varphi)$ to $v^+_K(\varphi)$. A set $X$ is \emph{closed in the direction} $d$ if $X+\lambda d\subseteq X$ for all $\lambda\ge0$.

We use four standard facts, all from Schneider's book \citep{schneider}.
\begin{enumerate}[label=(C\arabic*),leftmargin=*]
\item\label{z:C1} The Hausdorff distance of convex bodies is $d_{\rm H}(K,L)=\max_\varphi|h_K(\varphi)-h_L(\varphi)|$ \citep[Lemma~1.8.14]{schneider}.
\item\label{z:C2} (Blaschke selection) Every sequence of convex bodies in a fixed bounded set has a subsequence converging in $d_{\rm H}$ to a convex body \citep[Thm.~1.8.7]{schneider}.
\item\label{z:C3} Every convex body $K$ has a \emph{surface area measure} $\sigma_K$, a finite Borel measure on $S^1$. If $K$ has interior, then for every Borel $X\subseteq S^1$,
\[ \sigma_K(X)=\mathcal H^1\Big(\bigcup_{\varphi\in X}e_K(\varphi)\Big) \]
\citep[Thm.~4.2.3]{schneider}. For a segment the two opposite normals each carry its length, and a point has zero measure. In all cases $\sigma_K(\{\varphi\})$ is the length of $e_K(\varphi)$, so $v^+_K(\varphi)=v^-_K(\varphi)+\sigma_K(\{\varphi\})\,v_\varphi$. For a polygon, $\sigma_K$ is the sum of the point masses (edge lengths) at the edge normals.
\item\label{z:C4} If $K_n\to K$ in $d_{\rm H}$, then $\sigma_{K_n}\to\sigma_K$ weakly \citep[Thm.~4.2.1]{schneider}.
\end{enumerate}

The contact of a supporting line with a convex body is a vertex, or a face when the boundary has a flat side. We need to know how these contacts behave as the normal turns and as the body varies.

\begin{lemma}[Limits of vertices]\label{z:lem:vertexlim}
If $K_i\to K$, $\psi_i\to\varphi$ and $p_i\in e_{K_i}(\psi_i)$, every limit point of $p_i$ lies in $e_K(\varphi)$. In particular the contacts converge whenever this face is a point.

For a fixed convex body $K$, as $\psi\downarrow\varphi$, both $v^\pm_K(\psi)$ tend to $v^+_K(\varphi)$, and so does $\ell_K(\varphi)\cap\ell_K(\psi)$. As $\psi\uparrow\varphi$, all three tend to $v^-_K(\varphi)$. In particular $v^+_K$ is right-continuous and $v^-_K$ is left-continuous.
\end{lemma}
\begin{proof}
The first claim follows by passing to the limit in $p_i\in K_i$ and $p_i\cdot u_{\psi_i}=h_{K_i}(\psi_i)$, using \ref{z:C1}.

Let $z=v^+_K(\varphi)$, $p\in e_K(\psi)$ and $w=\ell_K(\varphi)\cap\ell_K(\psi)$, with $0<\psi-\varphi<\pi/2$. The two supporting inequalities give
\[
 z\cdot v_\varphi\le w\cdot v_\varphi\le p\cdot v_\varphi .
\]
Indeed, expand $u_\psi$ in the frame $(u_\varphi,v_\varphi)$ and use $z\cdot u_\psi\le w\cdot u_\psi=p\cdot u_\psi$ and $p\cdot u_\varphi\le w\cdot u_\varphi$. Every limit of $p$ is therefore on the limiting face and maximizes its tangential coordinate, hence equals $z$. Since $w\cdot u_\varphi=h_K(\varphi)$, the squeeze also gives $w\to z$. The case $\psi\uparrow\varphi$ is the same with $v_\varphi$ replaced by $-v_\varphi$.
\end{proof}

\section{Calculus of the boundary}\label{sec:pre-calculus}
At a flat side the contact point jumps from one end of the side to the other. So contact points, and the arm lengths built from them later, are functions of bounded variation rather than smooth functions, and we differentiate them as measures.

For a right-continuous function $F$ of bounded variation on $[a,b]$, let $dF$ be the Lebesgue--Stieltjes measure on $(a,b]$ determined by $dF((a,x])=F(x)-F(a)$. For vector-valued $F$ we take this measure componentwise. If $G$ is $C^1$, integration by parts gives \citep[Thm.~3.36]{folland}
\begin{equation}\label{z:eq:ibp}
F(x)G(x)-F(a)G(a)=\int_{(a,x]}G\,dF+\int_a^xF(\varphi)G'(\varphi)\,d\varphi .
\end{equation}
Continuity of $G$ makes its value at a jump of $F$ unambiguous. The function $F$ is absolutely continuous precisely when $dF=r\,d\varphi$ for some integrable $r$, in which case $F'=r$ almost everywhere.

When both factors jump, one of them must be evaluated before the jump and the other after it. We record the convention for later area calculations.

\begin{lemma}[Product rule]\label{z:lem:prod}
Let $F,G$ be right-continuous of bounded variation on $[a,b]$, with values in $\R^2$, and let $F^-(t)=\lim_{u\uparrow t}F(u)$. Then
\[ F(b)\x G(b)-F(a)\x G(a)=\int_{(a,b]}F^-\x dG+\int_{(a,b]}dF\x G . \]
The same rule holds for the ordinary product of real functions.
\end{lemma}
\begin{proof}
By bilinearity it suffices to prove $F(b)G(b)-F(a)G(a)=\int F^-dG+\int G\,dF$ for real $F,G$. Split $(a,b]^2$ into $\{s<t\}$ and $\{s\ge t\}$. Integrating $dF(s)\,dG(t)$ over these triangles by Fubini gives
\[ (F(b)-F(a))(G(b)-G(a))=\int_{(a,b]}(F^-(t)-F(a))\,dG(t)+\int_{(a,b]}(G(s)-G(a))\,dF(s). \]
Expanding both sides gives the claim.
\end{proof}

\begin{proposition}[Differential Gauss--Minkowski]\label{z:prop:dv}
Let $K$ be a convex body and $a<x\le a+2\pi$. Then $v^+_K$ has bounded variation and
\[ v^+_K(x)-v^+_K(a)=\int_{(a,x]}v_\varphi\,\sigma_K(d\varphi),\qquad\text{i.e.}\qquad dv^+_K=v_\varphi\,\sigma_K\ \text{on }(a,a+2\pi]. \]
\end{proposition}
\begin{proof}
For a polygon the right side adds the directed edges in counterclockwise order. Starting at $v^+_K(a)$ means that the edge with normal $a$ has already been traversed. We include the edge at $x$ to reach $v^+_K(x)$. The same description works for a segment, traversed once in each direction, and for a point.

Approximate $K$ in Hausdorff distance by polygons, for instance the convex hulls of finite nets in $K$. First suppose that neither endpoint is an atom of $\sigma_K$. Both limiting faces are points, so the vertices converge by \Cref{z:lem:vertexlim}. On the right, weak convergence in \ref{z:C4} suffices since the integrand $v_\varphi\mathbf1_{(a,x]}$ is continuous except possibly at the two endpoints.

For general $a,x$ approach both from the right by a common shift decreasing to zero and avoiding the countably many atoms at both ends. Right continuity gives the left side and bounded convergence gives the integral on $(a,x]$. A full turn includes each direction once. Summing norms of increments over a partition bounds the variation by the total mass of $\sigma_K$.
\end{proof}

In words: as the normal turns through an arc, the contact point moves in the tangent direction $v_\varphi$ by the length of boundary whose normals lie in that arc.

\begin{corollary}\label{z:cor:dh}
For every convex body $K$ the support function is Lipschitz, with one-sided derivatives
\[
 (h_K)'_\pm(\varphi)=v^\pm_K(\varphi)\cdot v_\varphi .
\]
Moreover, on every $(a,b]$,
\[ d\big(v^+_K(\varphi)\cdot v_\varphi\big)=\sigma_K-h_K(\varphi)\,d\varphi . \]
\end{corollary}
\begin{proof}
For $\varphi<\psi$, $h_K(\psi)\ge v^+_K(\varphi)\cdot u_\psi$ and $h_K(\varphi)\ge v^+_K(\psi)\cdot u_\varphi$. Hence
\[ v^+_K(\varphi)\cdot(u_\psi-u_\varphi)\le h_K(\psi)-h_K(\varphi)\le v^+_K(\psi)\cdot(u_\psi-u_\varphi). \]
This gives the Lipschitz bound, and by right-continuity of $v^+_K$ (Lemma~\ref{z:lem:vertexlim}) the right derivative. Using $v^-_K$ in both supporting inequalities and letting $\varphi\uparrow\psi$ gives the left derivative $v^-_K(\psi)\cdot v_\psi$. For the second formula differentiate the scalar product using \eqref{z:eq:ibp} and \Cref{z:prop:dv},
\[
 d(v_K^+\cdot v_\varphi)=v_\varphi\cdot dv_K^+-v_K^+\cdot u_\varphi\,d\varphi
 =\sigma_K-h_K\,d\varphi .\qedhere
\]
\end{proof}
The jump of the derivative at $\varphi$ is the length of the face, $\sigma_K(\{\varphi\})$. Thus $h_K$ is $C^1$ precisely when $\sigma_K$ has no atoms. In general $h_K+h_K''=\sigma_K$ in the sense of distributions.

Caps will be defined by their supporting half-planes with normals in an arc. The next lemma says when such half-planes already determine the body.

\begin{lemma}[Gaps between supporting directions]\label{lem:normal-gaps}
Let $E\subset S^1$ be nonempty and closed, with each complementary arc, or \emph{gap}, shorter than $\pi$. For a convex body $K$ the following are equivalent:
\[
 K=\bigcap_{\psi\in E}H_K(\psi),\qquad
 \sigma_K(S^1\setminus E)=0,\qquad
 v_K^+(a)=v_K^-(b)\ \text{for every gap }(a,b).
\]
The common vertex supports every direction in the gap.
\end{lemma}
\begin{proof}
Let $P=v_K^+(a)$, $Q=v_K^-(b)$ and $V=\ell_K(a)\cap\ell_K(b)$. The support inequalities give $V-P=\lambda v_a$ and $Q-V=\mu v_b$ with $\lambda,\mu\ge0$. Indeed, projecting the first difference onto $u_b$ and the second onto $u_a$ gives $\lambda\sin(b-a)\ge0$ and $-\mu\sin(b-a)\le0$. If $V\cdot u_\psi$ exceeded both $P\cdot u_\psi$ and $Q\cdot u_\psi$, we would have $\sin(\psi-a)>0$ and $\sin(\psi-b)<0$. Since $b-a<\pi$, this can occur only inside the gap. Thus $V$ satisfies every support inequality indexed by $E$. If these inequalities cut out $K$, then $V\in K$, forcing $P=V=Q$ by the choice of endpoints.

Conversely, if $P=Q$, every normal in the gap is a positive combination of the end normals and attains its support at this point. The missing inequalities follow from the two end inequalities. This proves the equivalence with the intersection condition.

Finally, \Cref{z:prop:dv,z:lem:vertexlim} give $Q-P=\int_{(a,b)}v_\psi\,d\sigma_K$. Its scalar product with $v_{(a+b)/2}$ has strictly positive integrand, so it vanishes precisely when the gap has zero mass. There are at most countably many gaps.
\end{proof}

A set is \emph{regularly closed} if it is the closure of its interior. Convex bodies with interior points are regularly closed. This property lets us recover the boundary even when an area comparison gives only equality almost everywhere.

\begin{lemma}[Recovery from full area {\cite[\S12.23]{vltanh}}]\label{u2:lem:recover}\label{un:lem:regeq}
If $Z$ is regularly closed, $X$ is closed and $|Z\setminus X|=0$, then $Z\subseteq X$. In particular a closed subset of the same finite area as $Z$ equals $Z$, and regularly closed sets agreeing almost everywhere are equal.
\end{lemma}
\begin{proof}
The open set $\operatorname{int}Z\setminus X$ has measure zero, hence is empty. Take closures. For the last assertion apply the inclusion in both directions.
\end{proof}

\section{The hallway and its corners}\label{sec:pre-hallway}
We now describe a hallway by the positions of its two outer walls, so that it can be fitted tightly around a given set. The hallway turning by $\theta$, with outer walls $\ell(\varphi_1,\bar a)$ and $\ell(\varphi_2,\bar b)$, where $\varphi_2-\varphi_1=\theta$, is
\[ L=Q^+\setminus W,\qquad Q^+=H_-(\varphi_1,\bar a)\cap H_-(\varphi_2,\bar b),\qquad W=H^\circ_-(\varphi_1,\bar a-1)\cap H^\circ_-(\varphi_2,\bar b-1). \]
Indeed $Q^+\setminus W$ is the union of the two closed arms $\{\bar a-1\le p\cdot u_{\varphi_1}\le \bar a\}\cap H_-(\varphi_2,\bar b)$ and $\{\bar b-1\le p\cdot u_{\varphi_2}\le \bar b\}\cap H_-(\varphi_1,\bar a)$, two strips of width one, each cut off by the other's outer wall. Their unbounded directions make angle $\pi-\theta$. We call the arm whose walls are normal to $u_{\varphi_2}$ the \emph{first arm} and the other one the \emph{second arm}. In the frame of a sofa that has turned by $t$, $\varphi_1=\alpha(t)$ and $\varphi_2=\beta(t)$. The first arm is horizontal at $t=0$ and the second at $t=\theta$.

\begin{definition}[Supporting hallway]\label{z:def:supphall}
For a nonempty compact $S$ and $t\in\R$ let $a(t)=h_S(\alpha(t))$ and $b(t)=h_S(\beta(t))$. The \emph{supporting hallway} $L_S(t)=Q^+_S(t)\setminus W_S(t)$ is the hallway above with $\bar a=a(t)$, $\bar b=b(t)$. Its \emph{outer corner} $y_S(t)$ and \emph{inner corner} $q_S(t)$ are the points with
\[ y\cdot u_\alpha=a,\ y\cdot u_\beta=b,\qquad q\cdot u_\alpha=a-1,\ q\cdot u_\beta=b-1 . \]
The lines $\ell(\alpha,a)$, $\ell(\beta,b)$ are the \emph{outer $\alpha$- and $\beta$-lines}, and $\ell(\alpha,a-1)$, $\ell(\beta,b-1)$ the \emph{inner} ones. We call $W_S(t)$ the \emph{wedge}.
\end{definition}

\begin{lemma}[Corners]\label{z:lem:corners0}
\[ y_S=\frac{b\,v_\alpha-a\,v_\beta}{s},\qquad q_S=y_S-w,\qquad w=\frac{u_\alpha+u_\beta}{1+c}=u_\alpha+\tau v_\alpha=u_\beta-\tau v_\beta. \]
Also $y_S\cdot v_\alpha=(b-ac)/s$ and $y_S\cdot v_\beta=(bc-a)/s$.
\end{lemma}
\begin{proof}
By Lemma~\ref{lem:ip}, $(b v_\alpha-a v_\beta)\cdot u_\alpha=as$ and $(bv_\alpha-av_\beta)\cdot u_\beta=bs$. Similarly $w\cdot u_\alpha=w\cdot u_\beta=(1+c)/(1+c)=1$. The other expressions for $w$ follow from $u_\beta=c\,u_\alpha+s\,v_\alpha$ and $u_\alpha=c\,u_\beta-s\,v_\beta$. Project the expression for $y_S$ onto the two tangents to obtain the last two identities.
\end{proof}

\begin{lemma}[Supporting hallway]\label{lem:support}
If $S$ is contained in some hallway with outer normals $u_{\alpha(t)},u_{\beta(t)}$, then $S\subseteq L_S(t)$.
\end{lemma}
\begin{proof}
Let $S\subseteq Q^+(\bar a,\bar b)\setminus W(\bar a,\bar b)$. Then $a(t)\le \bar a$ and $b(t)\le \bar b$, so $W_S(t)\subseteq W(\bar a,\bar b)$, which is disjoint from $S$. Also $S\subseteq Q^+_S(t)$ by definition of the support function.
\end{proof}

Whether the wedge contains the downward direction decides whether the region below the inner corner is cut out of the sofa. This is where acute and obtuse angles part ways.

\begin{lemma}[Shape of the wedge]\label{lem:wedge}
$Q^+_S(t)=y_S(t)+\{\lambda(-v_\alpha)+\mu v_\beta:\lambda,\mu\ge0\}$ and $W_S(t)=q_S(t)+\{\lambda(-v_\alpha)+\mu v_\beta:\lambda,\mu>0\}$. The rays issuing from $y_S(t)$ in the outer sector have angles in $[\pi+t,2\pi+t-\theta]$. For the open wedge at $q_S(t)$ the endpoints are excluded.

Both sets are closed in the downward direction if and only if $\cos t$ and $\cos(\theta-t)$ are nonnegative. The open downward ray from $q_S(t)$ lies in $W_S(t)$ if and only if both cosines are positive. On $[0,\theta]$ the weak inequalities hold throughout for $\theta\le\pi/2$, and only on $[\theta-\pi/2,\pi/2]$ for $\theta>\pi/2$.
\end{lemma}
\begin{proof}
On the line $\ell(\alpha,a-1)$ the direction $-v_\alpha$ decreases $p\cdot u_\beta$, since $-v_\alpha\cdot u_\beta=-s$. On $\ell(\beta,b-1)$ the direction $v_\beta$ decreases $p\cdot u_\alpha$, since $v_\beta\cdot u_\alpha=-s$. This gives the cone descriptions. The angle of $v_\beta=u_{\pi+t}$ is $\pi+t$, and that of $-v_\alpha=u_{t-\theta}$ is $t-\theta\equiv2\pi+t-\theta$. The vertical direction has the decomposition
\[ (0,-1)=\frac{\cos t}{s}(-v_\alpha)+\frac{\cos(\theta-t)}{s}v_\beta. \]
Adding a nonnegative combination of the generators preserves both sets. A negative coefficient eventually takes any point out of the sector, whereas starting at the apex of the open wedge requires two strictly positive coefficients.
\end{proof}

\begin{corollary}\label{z:cor:commondir}
For $0<\omega\le\theta$, the set of directions $d$ in which every $Q^+_S(t)$, $t\in[0,\omega]$, is closed is $[\pi+\omega,2\pi-\theta]$, interpreted as empty if $\omega+\theta>\pi$. For $\theta\le\pi/2$ it is nonempty, since $\omega+\theta\le\pi$, and it contains $3\pi/2$. For $\theta>\pi/2$ and $\omega=\theta$ it is empty. The same holds for the wedges $W_S(t)$.
\end{corollary}
\begin{proof}
For either pair of half-planes, translation by every nonnegative multiple of $d$ preserves the intersection exactly when $d\cdot u_\alpha\le0$ and $d\cdot u_\beta\le0$. A positive projection would eventually violate the corresponding inequality. Thus even for the open wedge we intersect the \emph{closed} arcs $[\pi+t,2\pi+t-\theta]$ over $0\le t\le\omega$. The largest lower endpoint is $\pi+\omega$ and the smallest upper endpoint is $2\pi-\theta$.
\end{proof}
Thus for $\theta\le\pi/2$ the vertical direction serves throughout the turn, while for a full obtuse turn no single direction does. Much of the extra work in \Cref{part:obtuse} comes from this.

\chapter{Motions, Relaxed Classes and~Elementary~Bounds}\label{fw:ch:motions}\label{o:ch:A}
A motion can reverse direction many times. Its net rotation still tells us every intermediate orientation that the sofa must visit. If we freeze the sofa and move the hallway instead, each such visit gives a containment condition on the same set.

We keep only these containment conditions. We allow the hallway translation at each orientation to be chosen independently, and we allow the set to be disconnected. Every moving sofa belongs to the resulting \emph{relaxed class}, so an upper bound for the class applies to every moving sofa. The one link between the two ends that we retain is the angle between the entrance and exit strips. It bounds the area of a partial turn and, in the equality case, can force a full turn.

\section{Hallways, motions and moving sofas}\label{o:sec:A-setting}
We first make motions precise with the hallway fixed, and then pass to the frame of the sofa. Translate the hallway of \Cref{def:intro-hallway} to put its outer corner at the origin and call the result $\mathbb L$. Write $R_t$ for rotation by $t$ and $L_t(y)=y+R_t\mathbb L$. With $\ua=\ua(t)$ and $\ub=\ub(t)$, the description in \Cref{sec:pre-hallway} becomes
\[
 L_t(y)=\{p:-1\le\max\{(p-y)\cdot\ua,(p-y)\cdot\ub\}\le0\}.
\]
The arms of $\mathbb L$ lie in the strips $\Sigma_\beta=\{-1\le p_2\le0\}$ and $\Sigma_\alpha=\{-1\le p\cdot\ua(0)\le0\}$. To require the sofa to start and finish clear of the bend, we use the parts beyond the inner corner,
\[
 \mathbb L_\beta=\{p\in\mathbb L:p\cdot\ua(0)<-1\},\qquad
 \mathbb L_\alpha=\{p\in\mathbb L:p_2<-1\}.
\]

\begin{definition}[Motions, moving sofas]\label{o:def:A-motion}
A \emph{motion} of a compact set $S$ is a family $g_\sigma(p)=R_{\vartheta(\sigma)}p+b(\sigma)$, $\sigma\in[0,1]$, with $\vartheta,b$ continuous, such that $g_\sigma(S)\subset\mathbb L$ for all $\sigma$, $g_0(S)\subset\mathbb L_\beta$ and $g_1(S)\subset\mathbb L_\alpha$. Its \emph{net rotation} is $\omega=\vartheta(0)-\vartheta(1)$.
\end{definition}
A nonempty compact connected set $S$ has a motion if and only if some rotation of $S$ is a moving sofa in the sense of \Cref{def:intro-sofa}. In one direction we take that rotation to be $R_{\vartheta(0)}$, since the definition in the introduction allows only a translation when placing the sofa in the first arm.
To pass from the arms of \Cref{def:intro-sofa} to these strict end conditions, slide the initial copy far enough along the first arm and the final copy far enough along the second. Compactness gives a finite slide at each end. Reversing the first slide and appending the last one leaves the net rotation unchanged. Since rotations preserve area, the supremum over sets admitting a motion is again $\mu(\theta)$ when we require connectedness.

For upper bounds we use only $g_0(S)\subset\Sigma_\beta$ and $g_1(S)\subset\Sigma_\alpha$ at the two ends.

\begin{definition}[Relaxed classes]\label{o:def:A-classes}
Write $P=\{p:0\le p_2\le1\}$. For $\Theta\subset\R$ let $\mathcal S(\Theta)$ consist of the compact sets $S\subset P$ such that for every $t\in\Theta$ some $y_t$ satisfies $S\subset L_t(y_t)$. The translations may be chosen independently. The two full-turn classes are
\[
 \SI=\mathcal S([0,\theta]),\qquad \SII=\mathcal S([\theta-\pi,0]).
\]
Write $\muI,\muII$ for their area suprema and $\mu^c_{\rm I},\mu^c_{\rm II}$ for the suprema over their connected members.

For $\theta-\pi<\omega<\theta$, let $\mathcal S_\omega$ consist of those sets in $\mathcal S([\min(0,\omega),\max(0,\omega)])$ that also lie in an exit strip $\{h-1\le p\cdot\ua(\omega)\le h\}$ for some $h$.
\end{definition}

\section{Reduction to the two patterns}\label{o:sec:A-reduction}
Freezing the sofa turns a motion into a family of hallways around one fixed set. The next lemma records what this family must contain, and sorts motions by their net rotation.

\begin{lemma}[Reduction]\label{o:lem:A-reduction}
Let $S$ be compact with a motion of net rotation $\omega$. A congruent copy $S_0$ satisfies the following conditions.
\begin{enumerate}[nosep,label=\textup{(\alph*)}]
\item $S_0\subset P$ and $S_0\subset L_0(y_0)$ with $(y_0)_2=1$.
\item For every $t$ between $0$ and $\omega$ there is $y_t$ with $S_0\subset L_t(y_t)$.
\item $S_0$ lies in a strip $\{h-1\le p\cdot\ua(\omega)\le h\}$.
\end{enumerate}
Consequently,
\[
 S_0\in
 \begin{cases}
 \SI & \omega\ge\theta,\\
 \SII & \omega\le\theta-\pi,\\
 \mathcal S_\omega & \theta-\pi<\omega<\theta .
 \end{cases}
\]
\end{lemma}
\begin{proof}
Freeze the sofa in its initial orientation $S_1=R_{\vartheta(0)}S$. The hallway then turns through the angle $t(\sigma)=\vartheta(0)-\vartheta(\sigma)$ and its outer corner moves to $y(\sigma)=-R_{t(\sigma)}b(\sigma)$. Indeed,
\[
 g_\sigma(S)\subset\mathbb L
 \quad\Longleftrightarrow\quad
 S_1\subset R_{t(\sigma)}(\mathbb L-b(\sigma))=L_{t(\sigma)}(y(\sigma)).
\]
The end conditions put $S_1$ in the two strips
\[
 -1\le p_2-y(0)_2\le0,\qquad
 -1\le(p-y(1))\cdot\ua(\omega)\le0 .
\]
Translate $S_1$ and all the hallways vertically by the same amount so that the initial outer corner has height $1$. This gives (a) and (c).

By continuity, $t(\sigma)$ takes every value between $0$ and $\omega$. Choosing any one visit to each orientation proves (b). For $\omega\ge\theta$ these visits cover $[0,\theta]$, and for $\omega\le\theta-\pi$ they cover $[\theta-\pi,0]$. For the remaining rotations the exit strip in (c) supplies the extra condition in the definition of $\mathcal S_\omega$.
\end{proof}

\section{Area bounds from strips and sections}\label{sec:strip-bounds}
At a full turn the exit strip is parallel to the entrance strip. A partial turn gives a second direction of width at most one. This restricts the area, but it also gives a way to extend the turn. Whenever a set fits inside a strip, one arm of the hallway suffices.

\begin{lemma}[Strips]\label{o:lem:A-strip}
Let $S$ be compact and $t\in\R$. If $S$ lies in a strip $\{h-1\le p\cdot\ua(t)\le h\}$ or in a strip $\{h-1\le p\cdot\ub(t)\le h\}$, then $S\subset L_t(y)$ for some $y$.
\end{lemma}
\begin{proof}
For nonempty $S$, let $n$ be the given strip normal and $m$ the other wall normal. Since they are independent, we can choose $y$ with $y\cdot n=h$ and $y\cdot m=\max_{p\in S}p\cdot m$. Then $S$ lies in the outer sector and $(p-y)\cdot n\ge-1$ throughout $S$, so $S$ misses the inner wedge. For the empty set any $y$ works.
\end{proof}

Both patterns allow the same preliminary extension. At either end of the turn we may rotate as long as the set still fits in that arm alone.

\begin{lemma}[Extending at both ends]\label{lem:strip-extension}
Let $0<l<L$. Consider a hallway whose two wall normals $n_0(t),n_1(t)$ turn counterclockwise at unit speed, and let a nonempty compact set fit a translate of it at every time in $[0,l]$. Let $w_0(t),w_1(t)$ be the widths of the set in the directions $n_0(t),n_1(t)$, and assume $w_0(0)\le1$ and $w_1(l)\le1$. There are $d_0,d_1\ge0$ with $l'=l+d_0+d_1\le L$ such that
\[
 w_0\le1\ \text{on }[-d_0,0],\qquad
 w_1\le1\ \text{on }[l,l+d_1].
\]
The set fits a translate at every time of the extended interval. Either $l'=L$ or both widths at the new ends equal one.
\end{lemma}
\begin{proof}
Maximize $d_0+d_1$ subject to the displayed conditions and the length bound. The feasible region is nonempty and compact by continuity of the widths. If $l'<L$, any slack at either endpoint would allow a further extension there. The new hallway positions follow from \Cref{o:lem:A-strip}.
\end{proof}

\begin{lemma}[Sections parallel to the bisector]\label{lem:bisector-sections}
Every line parallel to the bisector of the two outer normals cuts the hallway in a segment of length $\sec(\theta/2)$. Thus any compact set in the hallway whose projection perpendicular to the bisector is $E$ has area at most $|E|\sec(\theta/2)$.
\end{lemma}
\begin{proof}
Take the inner corner as origin and the sum of the two normals as the positive horizontal direction. The hallway consists of points for which the larger of the two normal coordinates lies in $[0,1]$, that is,
\[
 0\le x\cos(\theta/2)+|y|\sin(\theta/2)\le1 .
\]
At each height this interval in $x$ has the same length. Integrate over $E$.
\end{proof}

\begin{figure}[ht]
\centering
\begin{tikzpicture}[scale=4.2]
\coordinate (O) at (0,0);
\coordinate (C) at (0.4663,1);
\coordinate (A1) at (0.4663,0);
\coordinate (A2) at (-0.2997,0.3572);
\coordinate (B1) at (0,1);
\coordinate (B2) at (0.7660,0.6428);
\coordinate (R) at (1.3054,0);
\coordinate (Lf) at (-0.8391,1);
\fill[gray!12] (O) -- (R) -- (C) -- (Lf) -- cycle;
\fill[red!40] (O) -- (A1) arc[start angle=270,end angle=220,radius=1] -- cycle;
\fill[blue!30] (C) -- (B1) arc[start angle=90,end angle=40,radius=1] -- cycle;
\draw[thick] (O) -- (R) -- (C) -- (Lf) -- cycle;
\draw[densely dashed] (A1) arc[start angle=270,end angle=220,radius=1];
\draw[densely dashed] (B1) arc[start angle=90,end angle=40,radius=1];
\draw[densely dotted] (C) -- (A1);
\draw[densely dotted] (C) -- (A2);
\draw[densely dotted] (O) -- (B1);
\draw[densely dotted] (O) -- (B2);
\fill (O) circle (0.3pt) node[below] {\scriptsize $O$};
\fill (C) circle (0.3pt) node[above] {\scriptsize $C$};
\fill (A1) circle (0.3pt) node[below] {\scriptsize $A_1$};
\fill (A2) circle (0.3pt) node[left] {\scriptsize $A_2$};
\node at (0.62,0.35) {\scriptsize $P_\varepsilon$};
\draw[red!70!black,very thin] (-0.04,0.08) -- (-0.3,0.08) node[left=-2pt] {\scriptsize $U$};
\draw[blue!70!black,very thin] (0.5,0.92) -- (0.78,0.92) node[right=-2pt] {\scriptsize $U^\sharp$};
\draw[->] (1.0,0.3640) -- ++(0.1915,0.1607) node[right] {\scriptsize $n_\varepsilon$};
\draw[->] (-0.45,1) -- ++(0,0.25) node[right] {\scriptsize $n_0$};
\node[below] at (0.95,0) {\scriptsize $p_2=0$};
\end{tikzpicture}
\caption{The corner cut of \Cref{o:prop:A-elementary}(c) in $P_\varepsilon$ for $\varepsilon=50^\circ$. The region $U$ is the part of $OA_1CA_2$ outside the unit disc about $C$. Its area is $\tan\frac\varepsilon2-\frac\varepsilon2\sim\varepsilon^3/24$ as $\varepsilon\to0$. The region $U^\sharp$ is its image under $p\mapsto C-p$.}\label{o:fig:A-cut}
\end{figure}
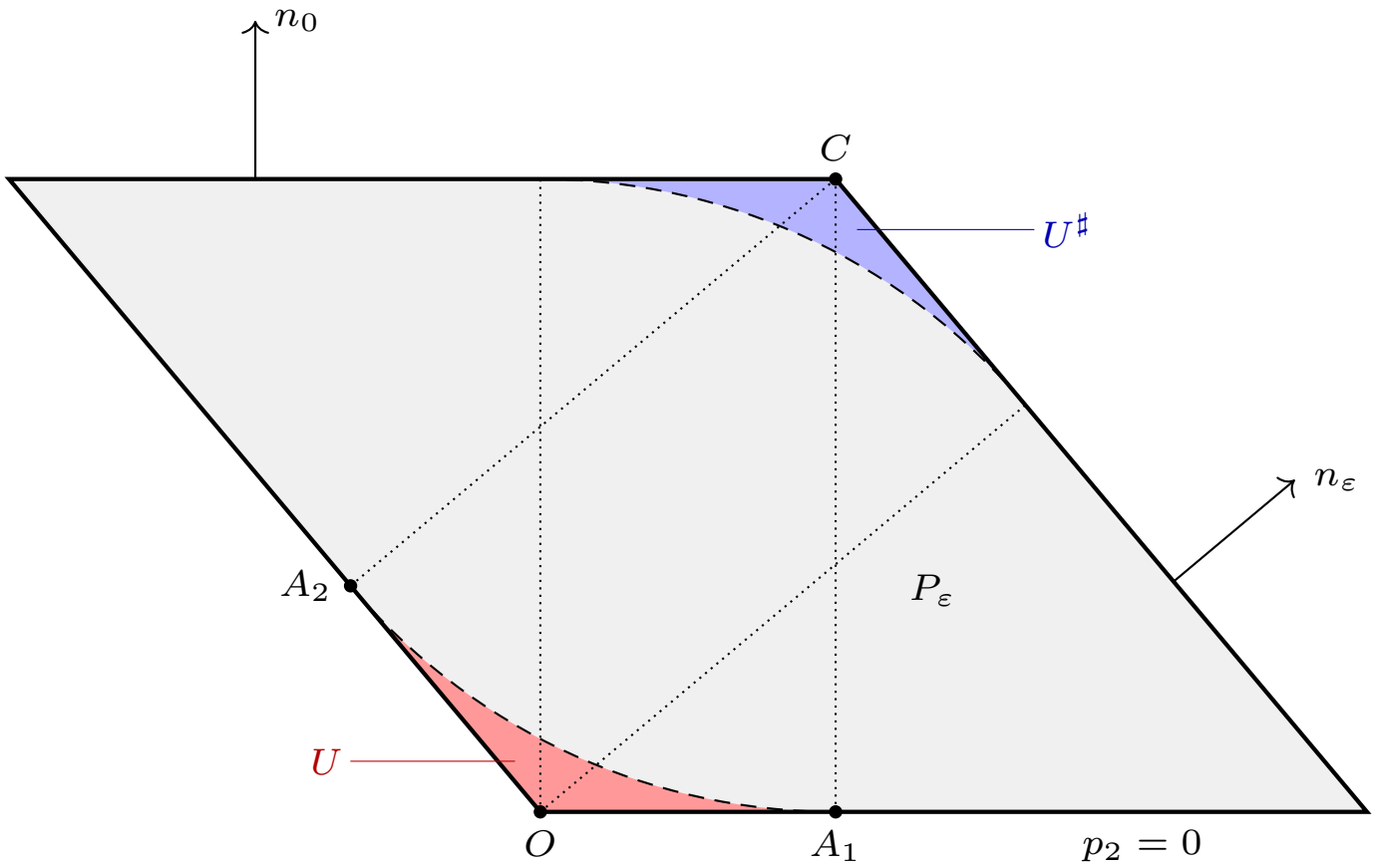

\begin{proposition}[Elementary bounds]\label{o:prop:A-elementary}
\begin{enumerate}[nosep,label=\textup{(\alph*)}]
\item (Strip.) If $S\in\mathcal S(\Theta)$ and $t\in\Theta$ with $\sin t\ne0\ne\sin(\theta-t)$, then $|S|\le1/|\sin t|+1/|\sin(\theta-t)|$; in particular $\muI\le2/\sin\frac\theta2$.
\item (Exit.) If $S\in\mathcal S_\omega$, $\theta-\pi<\omega<\theta$, then $|S|\le1/\sin(\theta-\omega)$.
\item (Corner cut.) Let $\frac\pi2<\theta<\pi$, $\theta-\pi<\omega<\theta$ and $S\in\mathcal S_\omega$. If $\varepsilon:=\theta-\omega<\frac\pi2$, there is a compact $S'\subset S$ with $S'\in\SI$ and $|S\setminus S'|\le\Delta(\varepsilon)=\tan\frac\varepsilon2-\frac\varepsilon2$. If $\varepsilon:=\omega-(\theta-\pi)<\frac\pi2$, the same holds with $\SII$ in place of $\SI$.
\end{enumerate}
\end{proposition}
\begin{proof}
Two unit strips with normals making an angle $\delta$ meet in a parallelogram of area $1/|\sin\delta|$ when $\sin\delta\ne0$. Indeed, the two normal coordinates map it onto a unit square with Jacobian $|\sin\delta|$. For (a), intersect $P$ with the two strips containing the arms of $L_t(y)$ and add the areas of the two intersections. Taking $t=\theta/2$ gives the bound for $\muI$. For (b), intersect $P$ with the exit strip, whose normal makes angle $\theta-\omega\in(0,\pi)$ with the vertical.

For (c) we complete the missing part of the turn by fitting the remaining set into a unit strip at every intermediate orientation. We first compute the cost of doing this for two strips whose normals differ by $\varepsilon\in(0,\pi/2)$.

Write $n_\delta=(\sin\delta,\cos\delta)$. After a horizontal translation and, if necessary, reflection about the vertical axis, the intersection of the strips is
\[
 P_\varepsilon=\{p:0\le p\cdot n_0\le1,\ 0\le p\cdot n_\varepsilon\le1\}.
\]
The obtuse vertices of this rhombus are $O=(0,0)$ and $C=(\tan\frac\varepsilon2,1)$. Every intermediate normal $n_\delta$ is a nonnegative combination of $n_0,n_\varepsilon$, so $C$ maximizes all these projections. Keeping one side of each strip through $C$ forces us to discard exactly
\[
 U=\{p\in P_\varepsilon:(C-p)\cdot n_\delta>1
           \text{ for some }0\le\delta\le\varepsilon\}.
\]
The remainder is compact and lies in every strip $C\cdot n_\delta-1\le p\cdot n_\delta\le C\cdot n_\delta$.

To compute the loss, observe that both endpoint projections of $C-p$ are at most $1$. A larger maximum must occur at an interior angle where $n_\delta$ points along $C-p$. Thus $U$ consists of the points with $|C-p|>1$ in the sector from $C$ spanned by $-n_0,-n_\varepsilon$, clipped to the rhombus (\Cref{o:fig:A-cut}). Its bounding rays hit the opposite sides at $A_1=C-n_0$ and $A_2=C-n_\varepsilon$. The resulting quadrilateral $OA_1CA_2$ consists of two right triangles with legs $1$ and $\tan(\varepsilon/2)$. Removing the circular sector of radius $1$ leaves area
\[
 |U|=\tan(\varepsilon/2)-\varepsilon/2.
\]

Apply this construction to $P$ and the exit strip. Undo the coordinate changes and intersect the remainder with $S$ to obtain $S'$. It inherits every hallway available to $S$. By \Cref{o:lem:A-strip}, each intermediate strip supplies a hallway as well, and reversing a strip normal makes no difference.
\begin{itemize}
\item If $\varepsilon=\theta-\omega$, then $\omega>0$ and $\ua(\theta-\delta)=n_\delta$. The new strips cover $[\omega,\theta]$, completing $[0,\theta]$.
\item If $\varepsilon=\omega-(\theta-\pi)$, then $\ua(\theta-\pi+\delta)=-n_{-\delta}$. The new strips cover $[\theta-\pi,\omega]$. This already covers $[\theta-\pi,0]$ when $\omega\ge0$. Otherwise $S'$ inherits $[\omega,0]$ from $S$.
\end{itemize}
\end{proof}

The exit bound also enters the reduction for acute angles in \Cref{sec:rot-elementary}. \Cref{o:ch:B} uses the corner cut of part (c) in the comparison of gain and loss for partial rotations (\Cref{o:B:thm:gain,o:B:cor:partial}).

\section{Unit strips and the net rotation}\label{un:sec:width}
The initial and final strips give a simple obstruction to a partial turn. If a sofa fits a unit strip in only one orientation, the two strips in the frame of the sofa must be parallel. We will recognize this property from four contact points in the acute and right-angle cases and from three in the obtuse case.

For a nonempty compact set $Z$ and $r\in\R$ let $\mathrm w_r(Z)=\max_{p,p'\in Z}(p-p')\cdot u_r$ be its width in the direction $u_r=(\cos r,\sin r)$. Thus $\mathrm w_{r+\pi}=\mathrm w_r$.

\begin{lemma}[Width criteria]\label{un:lem:widthcrit}
Let $Z\subseteq\{0\le p_2\le1\}$ be compact.
\begin{enumerate}[label=\textup{(\alph*)}]
\item \emph{(Two diagonals.)} Suppose $Z$ contains points $T^\pm$ on the line $\{p_2=1\}$ and $V^\pm$ on $\{p_2=0\}$ with $(V^+-T^+)_1>1$ and $(T^--V^-)_1>1$. Then $\mathrm w_r(Z)>1$ for every $r\in[0,\pi]\setminus\{\frac\pi2\}$.
\item \emph{(A triangle.)} Suppose the convex hull of $Z$ contains a triangle with a base of length $L>2/\sqrt3$ on $\{p_2=0\}$ and its apex on $\{p_2=1\}$ above the midpoint of the base. Then $\mathrm w_r(Z)>1$ for every $r\in[0,\pi]\setminus\{\frac\pi2\}$.
\end{enumerate}
\end{lemma}
\begin{proof}
The width is the support function of the difference body $C=\operatorname{conv}(Z-Z)$. In both cases $C$ contains the convex hull of
\[
 (\pm L,0),\qquad (\pm D,\pm1),\qquad 0<D\le L .
\]
In (a) the two differences $T^\pm-V^\pm$ bracket $[-D,D]$ at height one, where $D>1$ is the smaller horizontal displacement in absolute value. Central symmetry gives the opposite segment, so take $L=D$. In (b) subtract the base vertices from each other and from the apex, giving $D=L/2$.

The horizontal sides of this polygon touch the unit disc. The other sides have distance
\[
 \frac{L}{\sqrt{1+(L-D)^2}}
\]
from the origin, which exceeds one in both cases. Thus the disc lies in $C$ and every nonvertical unit vector lies in its interior. The width in each of those directions is strictly greater than one.
\end{proof}

At $L=2/\sqrt3$ the triangle in (b) is equilateral and its difference body also touches the disc along the other four sides. This proves sharpness.

\begin{lemma}[Unit strips and rotation]\label{un:lem:norot}
Let $Z\subseteq\{0\le p_2\le1\}$ be compact with $\mathrm w_r(Z)>1$ for every $r\in[0,\pi]\setminus\{\frac\pi2\}$. Let $S$ be a compact set with $\mathrm w_{\pi/2}(S)\le1$, and let $g(p)=R_\psi p+v$ be a rigid motion with $g(S)=Z$. Then $\psi\in\pi\Z$. Moreover, for any motion of a sofa congruent to $Z$, its net rotation $\omega$ satisfies
\[
 \theta-\omega\in\pi\Z .
\]
\end{lemma}
\begin{proof}
$(g(p)-g(p'))\cdot u_{\pi/2+\psi}=R_\psi(p-p')\cdot R_\psi u_{\pi/2}=(p-p')\cdot u_{\pi/2}$, so $\mathrm w_{\pi/2+\psi}(Z)=\mathrm w_{\pi/2}(S)\le1$. Hence $\frac\pi2+\psi\in\frac\pi2+\pi\Z$.

For the second assertion, \Cref{o:lem:A-reduction} puts a copy of the sofa in two unit strips, with normals $u_{\beta(0)}$ and $u_{\alpha(\omega)}$. A congruence onto $Z$ carries them to two unit strips containing $Z$. By hypothesis $Z$ has width at most one only in the vertical direction, so both image strips are horizontal. A congruence preserves the angle between two lines, so the normal angles of the original strips differ by a multiple of $\pi$. Their difference is $\beta(0)-\alpha(\omega)=\theta-\omega$.
\end{proof}

\chapter{Caps and Niches}\label{fw:ch:caps}

The two pairs of walls play different roles. Intersecting the outer half-planes with the fixed strip gives a convex region, the \emph{cap}. The inner walls exclude a union of open wedges, the \emph{niche}. Once the supporting hallways are fixed, we can take every point of the cap outside the niche because the relaxed problem allows disconnected sets. We first carry out this reduction for full turns of pattern~I. In \Cref{part:acute} we will also need caps adapted to shorter turns (\Cref{z:def:cap}).

\section{The wedge criterion}\label{fw:sec:caps}

Recall that $S\in\SI$ if $S$ is a compact subset of $P$ and fits a translate of the hallway at every $t\in[0,\theta]$. For nonempty $S$ put $a_S(t)=h_S(\alpha(t))$ and $b_S(t)=h_S(\beta(t))$. The wedge of the supporting hallway is
\[ W_S(t)=\{p:\ p\cdot\ua<a_S(t)-1,\ p\cdot\ub<b_S(t)-1\}. \]

\begin{lemma}[Wedge criterion]\label{o:B:lem:wedge}
A nonempty compact set $S$ fits some $L_t(y)$ if and only if it misses $W_S(t)$. Equivalently, every $p\in S$ satisfies at least one of
\[
 \max_{r\in S}(r-p)\cdot\ua(t)\le1,\qquad
 \max_{r\in S}(r-p)\cdot\ub(t)\le1 .
\]
\end{lemma}
\begin{proof}
By \Cref{lem:support} it suffices to test the supporting hallway. Its outer half-planes contain $S$ by construction. A point of $S$ lies outside the wedge precisely when its distance to at least one of the two supporting lines is at most one.
\end{proof}

\begin{definition}[Caps and niches]\label{fw:def:cap}
Let $J=[\frac\pi2-\theta,\frac\pi2+\theta]$ be the arc swept out by the two outer normals. A \emph{cap} is a convex body $K\subset P$ satisfying
\[
 h_K(\tfrac\pi2)=1,\qquad K=P\cap\bigcap_{\psi\in J}H_K(\psi).
\]
We call $K$ \emph{grounded} if it meets the floor $\{p_2=0\}$.

For $0\le t\le\theta$ write $a(t)=h_K(\alpha(t))$, $b(t)=h_K(\beta(t))$. The \emph{corner path} $q(t)=q_K(t)$ traces the inner corner of the supporting hallway, so $q\cdot\ua=a-1$ and $q\cdot\ub=b-1$. The union of its open wedges $W(t)=W_K(t)$ is the \emph{niche}. We write
\[
 \N(K)=\bigcup_{0\le t\le\theta} W(t),\qquad
 \A(K)=|K\setminus\N(K)|.
\]
A cap is \emph{tight} if every supporting line with normal in $J$ meets $K\setminus\N(K)$.
\end{definition}
Every cap obtained from a set in $\SI$ is tight (\Cref{o:B:prop:caps}).
Here only the part of the niche inside $K$ costs area. In \Cref{part:acute}, by contrast, the symbols $\N(K)$ and $\A(K)$ have a different meaning: there we truncate the niche at the floor and charge all of the remaining niche, including any part outside the cap (\Cref{z:def:niche}). This distinction matters when we vary a wall.

For $\theta\le\pi/2$ these caps are the $\theta$-caps of \Cref{z:def:cap}. For all $\theta$, $\alpha(\theta)=\beta(0)=\pi/2$ puts both endpoint wedges below the floor, with $q_2(0)=q_2(\theta)=0$. From $\sin t\,\ua+\sin(\theta-t)\,\ub=(0,s)$ we get
\begin{equation}\label{o:B:eq:q2}
s\,q_2(t)=(a(t)-1)\sin t+(b(t)-1)\sin(\theta-t)\qquad(0\le t\le\theta),
\end{equation}
so at each fixed $t$ the height $q_2(t)$ depends affinely on the support values and increases weakly under inclusion of caps.

\begin{proposition}[Reduction to caps]\label{o:B:prop:caps}
Let $S\in\SI$ be nonempty with $\max_Sp_2=1$, and $K_S=P\cap\bigcap_{\psi\in J}H_S(\psi)$. Then $K_S$ is a tight cap and $S\subset K_S\setminus\N(K_S)$. Conversely $K\setminus\N(K)\in\SI$ for every cap $K$. Hence $\muI(\theta)=\sup\{\A(K):K\text{ a cap}\}$.
\end{proposition}
\begin{proof}
The end normals of $J$ have horizontal components $s$ and $-s$, so their half-planes bound the horizontal extent of $K_S$ inside $P$. Thus $K_S$ is compact. Since $S\subset K_S\subset H_S(\psi)$ for each $\psi\in J$, we have $h_{K_S}=h_S$ on $J$. Thus $K_S$ is a cap. Its wedges miss $S$ by \Cref{o:B:lem:wedge}, so $S$ witnesses tightness.

Conversely, $K\setminus\N(K)$ is compact and lies in every supporting hallway of $K$. The suprema agree because translating a nonempty $S\in\SI$ up to the ceiling preserves feasibility and area.
\end{proof}

\section{Contact with the floor}
In the acute problem the cap extends vertically down to the floor. An obtuse cap can float above it, but then the two outer walls at the ends of the turn enclose it in a small triangle.

\begin{lemma}[Grounded caps]\label{o:B:lem:ground}
For $\theta\le\pi/2$ every cap is grounded. For $\pi/2<\theta<\pi$, a cap is grounded if and only if $a(0)+b(\theta)\ge0$, and a cap that is not grounded has area at most $|\cot\theta|$.
\end{lemma}
\begin{proof}
For $\theta\le\pi/2$ every defining normal in $J$ has nonnegative vertical component, so lowering any point of $K$ to the floor keeps it in $K$.

Now let $\theta>\pi/2$, so $c<0$. Omit the floor constraint and write $C=\bigcap_{\psi\in J}H_K(\psi)$. The two end half-planes and the ceiling bound $C$ in a triangle. Since $K\subset C$, the support values of $C$ agree with those of $K$ on $J$.

The only gap in $J$ has length $2(\pi-\theta)<\pi$ and contains the downward normal. By \Cref{lem:normal-gaps} the two end lines therefore meet at a lowest point $V$ of $C$. Adding their equations gives
\[
 \min_C p_2=V_2=\frac{a(0)+b(\theta)}{2c}.
\]
Since $C$ meets the ceiling, $K=C\cap P$ meets the floor exactly when $V_2\le0$, or $a(0)+b(\theta)\ge0$. Otherwise $K=C$ lies in the triangle
\[
 V_2\le p_2\le1,\qquad |p_1-V_1|\le (p_2-V_2)|c|/s
\]
of area $(1-V_2)^2|c|/s\le|\cot\theta|$.
\end{proof}

\part{Hallways turning by at~most~a~right~angle}\label{part:acute}
\chapter{Monotone Sofas and Caps}\label{z:sec:ch2}
The reduction in \Cref{fw:ch:caps} leaves two questions open. Can we fill the cap outside its niche and still have a connected sofa? What changes if the sofa rotates through only part of the hallway angle?

For $0<\omega\le\theta\le\pi/2$ we incorporate the initial and final strips into the definition of the cap. The key geometric condition is that the cap contain its niche. Under this condition the remaining set is connected and can follow the supporting hallways through the turn (\Cref{sec:mono-contain}). This gives the monotone reduction of \Cref{z:thm:R1}, following Baek's Chapter~2. We then construct the $\theta$-Hammersley sofa, whose area will serve as a lower bound (\Cref{sec:mono-hamm}).

\section{The fixed region}\label{z:sec:fixed}
At the start a sofa lies in the first arm. We take its horizontal strip to be $\{0\le y\le1\}$. At the end ($t=\omega$) it lies in the second arm, whose normal is $u_{\alpha(\omega)}=u_{\pi/2-\varepsilon}$.
\begin{itemize}
\item If $\omega=\theta$, the second arm is again horizontal. Put $P=\{0\le y\le1\}$ and $\Fan=\{y\ge0\}$.
\item If $\omega<\theta$, put $n_\varepsilon=u_{\pi/2-\varepsilon}=(\sin\varepsilon,\cos\varepsilon)$, $\ell_\varepsilon=\ell(\pi/2-\varepsilon,0)$, and
\[ P=P_\varepsilon=\{0\le y\le1\}\cap\{0\le p\cdot n_\varepsilon\le1\},\qquad \Fan=\{y\ge0\}\cap\{p\cdot n_\varepsilon\ge0\}. \]
$P_\varepsilon$ is the rhombus with vertices $O=(0,0)$, $(1/\sin\varepsilon,0)$, $C=(\tan\frac\varepsilon2,1)$ and $(-\cot\varepsilon,1)$.
\end{itemize}
Thus $P$ now denotes the intersection of the two end strips. The \emph{fan} $\Fan$ retains just their lower bounds. We call the lines bounding $\Fan$ its \emph{floors}: $\{y=0\}$ and $\ell_\varepsilon$ for a partial turn, and only $\{y=0\}$ for a full turn. We use $n_\varepsilon=(\sin\varepsilon,\cos\varepsilon)$ also for $\varepsilon=0$, when the two bounds coincide.

Reflection $R$ in the line of direction $\pi/2-\varepsilon/2$ exchanges the two strip normals. Its axis is the diagonal $OC$ for a partial turn and the vertical axis for a full turn. In particular,
\[
 R(P)=P,\qquad R(\Fan)=\Fan,\qquad
 Ru_\varphi=u_{\pi-\varepsilon-\varphi},\qquad
 Rv_\varphi=-v_{\pi-\varepsilon-\varphi}.
\]
This \emph{mirror symmetry} exchanges the walls at $\alpha(t)$ and $\beta(\omega-t)$.

Every wedge points out of the fan: moving from the apex into a wedge decreases both coordinates that define the fan. The next lemma makes this precise.

\begin{lemma}\label{z:lem:Fdir}
$\Fan$ is closed in the direction $(0,1)$ and $\R^2\setminus \Fan$ in the direction $(0,-1)$. Let $t\in[0,\omega]$ and let $d$ be a nonzero vector of the closed cone $\overline{W_S(t)}-q_S(t)$. Then $d\cdot(0,1)\le0$ and $d\cdot n_\varepsilon\le0$ (for $\omega=\theta$ read $n_\varepsilon=(0,1)$), and both inequalities are strict if $0<t<\omega$. In particular, for $0<t<\omega$, if $q_S(t)\notin \Fan^\circ$ then $W_S(t)\cap \Fan=\emptyset$.
\end{lemma}
\begin{proof}
Since $\cos\varepsilon>0$, moving up increases both coordinates defining the fan. To see what a wedge does to these coordinates, project its generators onto the two normals:
\[
\begin{array}{c|cc}
 &-v_\alpha&v_\beta\\ \hline
 (0,1)&-\sin(\theta-t)&-\sin t\\
 n_\varepsilon&-\sin(\omega-t)&-\sin(t+\varepsilon)
\end{array}
\]
All entries are nonpositive, and strictly negative at interior times. Thus the wedge cannot enter the fan if its apex fails either strict lower bound.
\end{proof}

\section{Sofas with prescribed rotation}\label{sec:mono-sofas}
\begin{definition}\label{z:def:sofa}
A \emph{sofa rotating by $\omega$ in standard position} is a compact connected set $S\subseteq P$ with $h_S(\pi/2)=1$, and also $h_S(\pi/2-\varepsilon)=1$ if $\omega<\theta$, such that for every $t\in[0,\omega]$, $S$ is contained in some hallway with outer normals $u_{\alpha(t)},u_{\beta(t)}$.
\end{definition}
The conditions on $h_S$ fix the position of the sofa. For $\omega<\theta$ the two end strips have independent normals, so one translation sets both upper supports to one. For a full turn the strips have the same normal, and only the vertical translation is needed. Any sofa with a motion of net rotation $\omega$ can be put in this position, and the intermediate hallways come from \Cref{o:lem:A-reduction}. \Cref{lem:rev2} uses the same normalization.

Put $J=\alpha([0,\omega])\cup\beta([0,\omega])=[\pi/2-\theta,\pi/2-\varepsilon]\cup[\pi/2,\pi/2+\omega]$, the set of \emph{cap normals}.

\begin{definition}
For $S$ as in Definition~\ref{z:def:sofa} put
\[ \mathcal I(S)=P\cap\bigcap_{t\in[0,\omega]}L_S(t),\qquad \mathcal C(S)=P\cap\bigcap_{t\in[0,\omega]}Q^+_S(t). \]
We call a set of the form $\mathcal I(S)$ a \emph{monotone sofa}. It fills all the space in the two end strips allowed by the supporting hallways of $S$.
\label{bkc:def:monotonization}
\end{definition}

\begin{lemma}\label{z:lem:samesupp}
$S\subseteq\mathcal I(S)\subseteq\mathcal C(S)$, and $h_X=h_S$ on $J$ for $X=\mathcal I(S),\mathcal C(S)$. Hence $L_X(t)=L_S(t)$ and $Q^+_X(t)=Q^+_S(t)$ and $W_X(t)=W_S(t)$ for all $t\in[0,\omega]$.
\end{lemma}
\begin{proof}
By \Cref{lem:support}, $S\subseteq L_S(t)\subseteq Q^+_S(t)$. The intersection defining $\mathcal C(S)$ is bounded, since the normals at $\alpha(0)$ and $\beta(\omega)$ have horizontal components $s>0$ and $-\sin\omega<0$, and $0\le y\le1$. Thus both intersections are compact. For $\varphi\in J$, $\mathcal C(S)\subseteq H_S(\varphi)$, so $h_{\mathcal C(S)}\le h_S$ on $J$; the reverse inequality holds since $S\subseteq\mathcal C(S)$. The hallway $L_X(t)$ depends only on $h_X(\alpha(t))$ and $h_X(\beta(t))$.
\end{proof}

\begin{theorem}\label{z:thm:Iconn}
$\mathcal I(S)$ is connected.
\end{theorem}
\begin{proof}
Fix $p\in\mathcal I(S)$. We will find a segment in $\mathcal I(S)$ joining $p$ to $S$. The common directions of the wedges give us a family of lines along which the intersection with $\mathcal I(S)$ is an interval. The two extreme supporting walls will force at least one such line to meet $S$.

Write $X=\bigcup_tW_S(t)$, so $\mathcal I(S)=\mathcal C(S)\setminus X$. For $\omega\le\varphi\le\pi-\theta$, all wedges are closed in the direction $-u_\varphi$ by \Cref{z:cor:commondir}. On the line $p+\R u_\varphi$ their union therefore removes only an initial interval from the chord of $\mathcal C(S)$, leaving a segment containing $p$.

To find a chord meeting $S$, consider the signed distance
\[
 (z,\varphi)\longmapsto (z-p)\cdot v_\varphi
 \qquad\text{on }S\times[\omega,\pi-\theta].
\]
At $\varphi=\omega$ the normal $v_\varphi$ equals $u_{\beta(\omega)}$, so this distance is nonnegative at a contact of $S$ with that wall. At $\varphi=\pi-\theta$ we have $v_\varphi=-u_{\alpha(0)}$, so the distance is nonpositive at a contact with the other extreme wall. Both signs follow from $p\in\mathcal C(S)$. The domain is connected, so the distance vanishes somewhere. The corresponding segment joins $p$ to $S$.
\end{proof}

\begin{theorem}[Monotonization]\label{z:thm:monot}
The set $\mathcal I(S)$ contains $S$ and is a sofa rotating by $\omega$ in standard position. It admits a motion with nondecreasing clockwise rotation.
\end{theorem}
\begin{proof}
$\mathcal I(S)$ is compact, connected (Theorem~\ref{z:thm:Iconn}), contains $S$, and has the same support values as $S$ on $J\ni\pi/2,\pi/2-\varepsilon$ (Lemma~\ref{z:lem:samesupp}). It lies in $L_S(t)=L_{\mathcal I(S)}(t)$ for every $t$. By \Cref{z:lem:corners0}, the outer corner $y_S(t)$ depends continuously on the two support values and on $t$. Hence
\[
 p\longmapsto R_{-t}(p-y_S(t))
\]
carries the set continuously through the fixed hallway $\mathbb L$.

At the endpoints $b(0)=a(\omega)=1$. Since $P$ imposes both $0\le p_2\le1$ and $0\le p\cdot n_\varepsilon\le1$, the set starts in the first arm of $L_S(0)$ and finishes in the second arm of $L_S(\omega)$. Slides along these arms give the strict end conditions of \Cref{o:def:A-motion}.
\end{proof}

\section{Caps}\label{sec:mono-caps}
\begin{definition}[$\omega$-caps]\label{z:def:cap}
An \emph{$\omega$-cap} is a convex body $K\subseteq P$ with $h_K(\pi/2)=1$, and also $h_K(\pi/2-\varepsilon)=1$ if $\omega<\theta$, such that
\[ K=P\cap\bigcap_{t\in[0,\omega]}Q^+_K(t)=P\cap\bigcap_{\varphi\in J}H_K(\varphi). \]
We write $a,b,y_K,q_K,W_K$ for its supporting-hallway data, $c^\pm_\alpha(t)=v^\pm_K(\alpha(t))$ and $c^\pm_\beta(t)=v^\pm_K(\beta(t))$ for its \emph{contact points}, and $\mathcal K_\omega$ for the set of $\omega$-caps. The definition allows degenerate caps. The only possibility is a vertical unit segment when $\omega=\theta=\pi/2$, as follows from \Cref{z:lem:capfacts} below. It contributes no positive area.
\end{definition}
For $\omega=\theta$ these are precisely the caps of \Cref{fw:def:cap}. We will need the extra freedom to take $\omega<\theta$ when we compare partial and full turns in \Cref{sec:rotation}.

\begin{lemma}\label{z:lem:capfacts}
Let $K$ be an $\omega$-cap.
\begin{enumerate}[label=(\alph*)]
\item $K$ is closed downward inside $\Fan$: if $p\in K$, $\lambda\ge0$ and $p-(0,\lambda)\in \Fan$, then $p-(0,\lambda)\in K$. In particular $h_K(3\pi/2)=0$.
\item If $\omega<\theta$, then $C\in K$ and $O\in K$. The edge $e_K(3\pi/2)$ contains $[O,(\tan\frac\varepsilon2,0)]$ and the edge on $\ell_\varepsilon$ contains $[O,R(\tan\frac\varepsilon2,0)]$; in particular $h_K(3\pi/2-\varepsilon)=0$.
\item $\sigma_K$ is concentrated on $N=J\cup\{3\pi/2\}\cup\{3\pi/2-\varepsilon\}$ (just $J\cup\{3\pi/2\}$ if $\omega=\theta$).
\item Let $V_R=v_K^+(3\pi/2)$ and $V_L=v^-_K(3\pi/2-\varepsilon)$. These are the right and left ends of the lower boundary, on the same floor for a full turn and on different floors for a partial turn. Then
\[
 V_R=v_K^-(\alpha(0))=c^-_\alpha(0),\qquad
 V_L=v_K^+(\beta(\omega))=c^+_\beta(\omega).
\]
\end{enumerate}
\end{lemma}
\begin{proof}
\emph{Parts (c) and (d).} Use the closed set $N$ of (c). The upper bounds of $P$ are $H_K(\pi/2)$ and $H_K(\pi/2-\varepsilon)$, and its lower bounds have normals $3\pi/2$ and $3\pi/2-\varepsilon$. So $K$ is cut out by half-planes with normals in $N$. It still is if each is tightened to its actual support value, since all still contain $K$. The gaps have lengths $\pi-\theta$ on the sides and, when $\omega<\theta$, $\varepsilon$ at the top and bottom. Thus \Cref{lem:normal-gaps} gives (c). Its common vertices for the side gaps $(3\pi/2,\alpha(0)+2\pi)$ and $(\beta(\omega),3\pi/2-\varepsilon)$ give the two identities in (d).

\emph{Part (a).} Moving downward inside $\Fan$ respects both upper bounds of $P$ and all support inequalities on $J$, whose normals have nonnegative second component. For a full turn, dropping a top point by one reaches the floor, so $h_K(3\pi/2)=0$. For a partial turn this identity follows from $O\in K$, proved in (b).

\emph{Part (b).} The two upper supports have value one, so the upper gap $(\pi/2-\varepsilon,\pi/2)$ has common vertex $C$ by \Cref{lem:normal-gaps}. Dropping $C$ by one gives $(\tan(\varepsilon/2),0)\in K$ by (a). Also $C\cdot u_\varphi=\sin(\varphi+\varepsilon/2)/\cos(\varepsilon/2)\ge0$ on $J$, so $O$ satisfies every defining inequality. This gives the floor segment. The reflection $R$ preserves the defining conditions; this is the first step of the proof of \Cref{z:lem:mirror}, which does not use the present lemma. Applying the argument to $RK$ and reflecting back gives the other segment.

\emph{Degenerate caps.} We prove the claim made after \Cref{z:def:cap}. For a partial turn, $C$ and the floor segment span a triangle, so $K$ has interior. For a full turn, a cap without interior contains a vertical unit segment by (a), and is therefore that segment. Its horizontal normals $0$ and $\pi$ carry its length, so they lie in $N$ by (c). This forces $\theta=\pi/2$.
\end{proof}

\begin{lemma}[Mirror symmetry]\label{z:lem:mirror}
If $K$ is an $\omega$-cap, so is $RK$, and $a_{RK}(t)=b_K(\omega-t)$, $b_{RK}(t)=a_K(\omega-t)$, $W_{RK}(t)=RW_K(\omega-t)$, $q_{RK}(t)=Rq_K(\omega-t)$, $\N(RK)=R\,\N(K)$ (with $\N$ as in Definition~\ref{z:def:niche}).
\end{lemma}
\begin{proof}
$R$ is an isometry with $RP=P$, $R\Fan=\Fan$, and $h_{RK}(\varphi)=h_K(\pi-\varepsilon-\varphi)$. The map $\varphi\mapsto\pi-\varepsilon-\varphi$ exchanges $\alpha(t)$ and $\beta(\omega-t)$ and preserves $J$ as a set. It also exchanges the two fixed normals. Thus reflection takes the defining half-planes to those of $RK$, and the same is true after shifting the walls inward by one. Their intersections give the stated corner and wedge identities. Taking the union inside the fan gives the niche identity.
\end{proof}

\begin{theorem}\label{z:thm:capofsofa}
For $S$ as in Definition~\ref{z:def:sofa}, $\mathcal C(S)$ is an $\omega$-cap. We call it the \emph{cap of $S$}.
\end{theorem}
\begin{proof}
$\mathcal C(S)$ is a convex body in $P$ containing $S$. By Lemma~\ref{z:lem:samesupp}, $h_{\mathcal C(S)}=h_S$ on $J$, so $h_{\mathcal C(S)}(\pi/2)=1$ (and $h_{\mathcal C(S)}(\pi/2-\varepsilon)=1$), and $Q^+_{\mathcal C(S)}(t)=Q^+_S(t)$, which is the defining identity.
\end{proof}

\begin{definition}[Niche]\label{z:def:niche}
The \emph{niche} of an $\omega$-cap $K$ is $\N(K)=\Fan\cap\bigcup_{t\in(0,\omega)}W_K(t)$, and the \emph{sofa area functional} is $\A(K)=|K|-|\N(K)|$.
\end{definition}
We keep the boundary of the fan in this definition so that removing the niche also removes the forbidden points on the floor. The niche is relatively open in $\Fan$. For a full turn it is the intersection of the niche of \Cref{fw:def:cap} with $\Fan$, since both endpoint wedges lie below the floor. This restriction leaves $K\setminus\N(K)$ unchanged. The cost of this convention is explicit. For the restricted niche,
\[
 \A(K)=|K\setminus\N(K)|-|\N(K)\setminus K|.
\]
Thus maximizing $\A$ penalizes any part of the niche outside the cap. We will show that this penalty vanishes at a balanced maximum (\Cref{z:thm:R2}).

\begin{theorem}[Structure]\label{z:thm:structure}
For $S$ as in Definition~\ref{z:def:sofa} with cap $K=\mathcal C(S)$, $\mathcal I(S)=K\setminus\N(K)$. If $S$ is itself a monotone sofa, then $S=K\setminus\N(K)$ and $\mathcal I(S)=S$.
\end{theorem}
\begin{proof}
By \Cref{z:lem:samesupp}, $W_S(t)=W_K(t)$. Intersecting the supporting hallways inside $P$ therefore gives
\[
 \mathcal I(S)=K\setminus\bigcup_{t\in[0,\omega]}W_K(t).
\]
Since $K\subseteq\Fan$, we may restrict the union to the fan. The endpoint wedges miss it altogether. Indeed $b(0)=a(\omega)=1$ gives $W_K(0)\subseteq\{p_2<0\}$ and $W_K(\omega)\subseteq\{p\cdot n_\varepsilon<0\}$. Thus the restricted union is precisely $\N(K)$.

If $S=\mathcal I(S')$, then $S$ and $S'$ have the same supports on $J$ by \Cref{z:lem:samesupp}. Hence their supporting hallways coincide, giving $\mathcal I(S)=\mathcal I(S')=S$.
\end{proof}

\section{The upper boundary}\label{sec:mono-upper}
\begin{definition}
The \emph{upper boundary} of an $\omega$-cap $K$ is $\delta K=\bigcup_{\varphi\in[\alpha(0),\beta(\omega)]}e_K(\varphi)$, the counterclockwise arc of $\partial K$ from $V_R$ to $V_L$.
\label{bkc:def:upper-boundary-of-cap}
\end{definition}
By Lemma~\ref{z:lem:capfacts}(c),(d), $\partial K$ is the union of $\delta K$ and the \emph{lower boundary}: $[V_L,V_R]\subseteq\{y=0\}$ if $\omega=\theta$, and $[V_L,O]\cup[O,V_R]\subseteq\ell_\varepsilon\cup\{y=0\}$ if $\omega<\theta$.

\begin{lemma}\label{z:lem:upper}
$\delta K$ is connected, and $K\setminus\delta K$ is the interior of $K$ relative to $\Fan$. In particular, if $p\in\delta K$ then every neighborhood of $p$ meets $\Fan\setminus K$.
\end{lemma}
\begin{proof}
For a cap with interior, $\delta K$ is an arc of the Jordan curve $\partial K$. For the vertical segment it is the whole segment. In either case it is connected.

The only constraints on $K$ inside $\Fan$ are $p\cdot u_\varphi\le h_K(\varphi)$ for $\varphi\in J$, since these include the upper bounds of the strips. At a point of $K\setminus\delta K$ all are strict, uniformly so by compactness of $J$. This gives a relative neighborhood in $K$.

Conversely, take $z\in\delta K$ with supporting normal $\varphi\in[\alpha(0),\beta(\omega)]$. The angle of $u_\varphi$ differs from either fan normal by at most $\theta\le\pi/2$. Thus $z+\lambda u_\varphi$ stays in the fan and violates the supporting inequality for every $\lambda>0$.
\end{proof}

\section{Caps that contain their niche}\label{sec:mono-contain}
We now characterize the caps that contain their niche. The answer depends only on where the corner path goes (\Cref{prop:iff}). We first locate the points where the inner walls meet the floor.

For $t\in[0,\omega]$ with $t<\theta$, let $X_\alpha(t)$ be the point of the inner $\alpha$-line on $\{y=0\}$. For $\omega<\theta$ let $Z_\beta(t)$ be the point of the inner $\beta$-line on $\ell_\varepsilon$; for $\omega=\theta$ let $Z_\beta(t)=X_\beta(t)$ be the point of the inner $\beta$-line on $\{y=0\}$ ($t>0$).

\begin{lemma}[Wedge ends]\label{lem:wedgeends}
For every $t\in[0,\omega]$ for which $X_\alpha(t)$ is defined,
\[
 (V_R)_1-X_\alpha(t)_1\ge\tan\frac{\theta-t}{2}.
\]
The reflected assertion places $Z_\beta(t)$ on the ray from $V_L$ through $O$ for a partial turn, and gives $X_\beta(t)_1\ge(V_L)_1$ for a full turn whenever the point is defined.
\end{lemma}
\begin{proof}
The supporting line at $\alpha(0)$ passes through $V_R$ and has normal $(s,c)$. Hence $s p_1+c p_2\le s(V_R)_1$ for $p\in K$. Since $c p_2\ge0$, the entire cap lies to the left of $V_R$.

Put $\gamma=\theta-t>0$. Bounding the two coordinates of a contact by $(V_R)_1$ and $1$ gives
\[
 X_\alpha(t)_1\sin\gamma=a(t)-1
 \le (V_R)_1\sin\gamma+\cos\gamma-1 .
\]
Divide by $\sin\gamma$ and use $(1-\cos\gamma)/\sin\gamma=\tan(\gamma/2)$. Apply this to $RK$ at $\omega-t$ and reflect back for the other wall.
\end{proof}

\begin{lemma}[Ends of the cap]\label{z:lem:ends}
For every $\omega$-cap $K$, $V_R\notin\N(K)$ and $V_L\notin\N(K)$.
\end{lemma}
\begin{proof}
For $t\in(0,\omega)$, $V_R-X_\alpha(t)$ is a nonnegative multiple of $(1,0)$ by Lemma~\ref{lem:wedgeends}, and $u_{\alpha(t)}$ has first component $\sin(\theta-t)>0$. So $V_R\cdot u_{\alpha(t)}\ge X_\alpha(t)\cdot u_{\alpha(t)}=a(t)-1$, and $V_R\notin W_K(t)$. Apply this to $RK$ for $V_L$.
\end{proof}

\begin{lemma}[Niche inside the cap]\label{lem:nicheincap}
Let $t\in(0,\omega)$ and suppose $q=q_K(t)\in K$. Then $\Fan\cap W_K(t)\subseteq K$.
\end{lemma}
\begin{proof}
Follow any ray from $q$ into $W_K(t)$. It decreases both fan coordinates strictly by \Cref{z:lem:Fdir}, so it leaves the fan at a finite distance, possibly zero. By convexity it suffices to put every such exit point on the lower boundary of $K$.

On the horizontal floor, the closed wedge imposes $x\le X_\alpha(t)_1\le(V_R)_1$ by \Cref{lem:wedgeends}. Reflecting gives the corresponding bound on the other floor. For a full turn these two bounds put the exit in $[V_L,V_R]$. For a partial turn each floor is a ray from $O$, so the respective bounds put the exit in $[O,V_R]$ or $[O,V_L]$. All these segments belong to $K$.
\end{proof}

\begin{proposition}[Connectedness criterion]\label{prop:iff}
For an $\omega$-cap $K$ the following are equivalent:
\begin{enumerate}[label=(\arabic*)]
\item $\N(K)\subseteq K$;
\item $\N(K)\subseteq K\setminus\delta K$;
\item for every $t\in(0,\omega)$, $q_K(t)\notin \Fan^\circ$ or $q_K(t)\in K$;
\item $K\setminus\N(K)$ is connected.
\end{enumerate}
\end{proposition}
\begin{proof}
We first express containment in terms of the upper boundary and the corner path. We then use vertical lines to test connectedness. A line either joins a point of the sofa to the upper boundary or, if the corner has escaped above the cap, separates the two ends of the sofa.

Write $S=K\setminus\N(K)$. Since $\N(K)$ is relatively open in $\Fan$, containment in $K$ is equivalent to containment in its relative interior in $\Fan$. By \Cref{z:lem:upper} this proves the equivalence of (1) and (2).

For the equivalence of (1) and (3), consider a single wedge. If its apex lies outside $\Fan^\circ$, the wedge misses the fan by \Cref{z:lem:Fdir}. Otherwise its portion in the fan has the apex in its closure. Containment of that portion in $K$ therefore forces the apex to lie in $K$, and \Cref{lem:nicheincap} gives the converse.

Suppose (2) holds. From any $p\in S$ go vertically up to the last point $z$ of $K$ on that ray. The ray stays in the fan, so $z\in\delta K$ by \Cref{z:lem:upper}. Every wedge is closed in the downward direction by \Cref{lem:wedge}, hence $[p,z]$ avoids all wedges. Thus every point of $S$ is joined in $S$ to the connected set $\delta K\subseteq S$, proving (4).

Finally, if (3) fails, take $q=q_K(t)\in\Fan^\circ\setminus K$. The upward ray from $q$ misses $K$ by \Cref{z:lem:capfacts}(a), and the open downward ray lies in $W_K(t)$ by \Cref{lem:wedge}. Hence the vertical line through $q$ misses $S$. Yet the two ends of the cap belong to $S$ by \Cref{z:lem:ends}, and
\[
 (V_L)_1\le Z_\beta(t)_1<q_1<X_\alpha(t)_1\le(V_R)_1 .
\]
Indeed, the two rays from $q$ in directions $v_\beta$ and $-v_\alpha$ move strictly left and right until they meet their respective floor lines. The outer inequalities are \Cref{lem:wedgeends}. For a partial turn the left one also uses that $\ell_\varepsilon$ has direction $(\cos\varepsilon,-\sin\varepsilon)$, so the first coordinate increases along the ray from $V_L$ through $O$. This separation contradicts (4).
\end{proof}

\begin{theorem}[Monotone reduction]\label{z:thm:R1}
\begin{enumerate}[label=(\alph*)]
\item If $K$ is an $\omega$-cap with $\N(K)\subseteq K$, then $S=K\setminus\N(K)$ is a monotone sofa rotating by $\omega$ in standard position, with cap $K$ and area $\A(K)$. It admits a motion.
\item If $S$ is a sofa rotating by $\omega$ in standard position, then its cap $K=\mathcal C(S)$ satisfies $\N(K)\subseteq K$ and $S\subseteq K\setminus\N(K)$. So $|S|\le\A(K)$.
\end{enumerate}
Hence the supremum of the areas of sofas rotating by $\omega$ equals $\sup\{\A(K):K\in\mathcal K_\omega,\ \N(K)\subseteq K\}$.
\end{theorem}
\begin{proof}
(a) Since the niche is relatively open in the fan, $S$ is compact. By \Cref{prop:iff} it is connected and contains the upper boundary $\delta K$. Thus it meets every supporting line of $K$ with normal in $J$, and $h_S=h_K$ there.

By construction $S$ misses every interior wedge, and the endpoint wedges miss the entire fan. Hence $S$ fits every supporting hallway of $K$. The support identities put it in standard position with cap $K$. Now \Cref{z:thm:structure} gives $\mathcal I(S)=K\setminus\N(K)=S$. Hence $S$ admits a motion by \Cref{z:thm:monot}.

(b) By \Cref{z:thm:capofsofa,z:thm:structure,z:thm:Iconn}, $K$ is an $\omega$-cap and $K\setminus\N(K)=\mathcal I(S)$ is connected. Thus \Cref{prop:iff} gives $\N(K)\subseteq K$. Since $S\subseteq\mathcal I(S)$, this proves the bound.
\end{proof}

\section{The Hammersley construction}\label{sec:mono-hamm}
The following example of a monotone sofa gives the lower bound on $\mu(\theta)$ that we use in \Cref{sec:fivephase,sec:rotation}. This generalization of Hammersley's sofa is due to \citet{gut}.

\begin{lemma}[The $\theta$-Hammersley sofa]\label{lem:hamm}
For $0<\theta\le\pi/2$,
\[ \mu(\theta)\ \ge\ H(\theta):=\theta+\cot\theta+\frac{\sin^2\theta}{\theta-\sin\theta\cos\theta}. \]
$H$ is strictly decreasing and $sH(\theta)>2$, so $\mu(\theta)\ge H(\pi/2)=\frac\pi2+\frac2\pi$. With $s=\sin\theta$, $c=\cos\theta$ and $z=\theta-sc$, the comparison with the construction whose niche has radius one is
\begin{equation}\label{eq:hamm-unit-niche}
 sH(\theta)=2+c(2-2c-c^2)+s\,\frac{(z-s)^2}z .
\end{equation}
\end{lemma}
\begin{proof}
Take a horizontal rectangle of width $2r$ and height one and attach an end bounded by a unit arc and its tangent to each vertical side. The rectangle contributes area linear in $r$, while the niche will have area proportional to $r^2$. We can therefore choose $r$ by maximizing a quadratic.

Put $A=(r,0)$ and $A'=(-r,0)$, with $r>0$. Define $K$ in $P$ by
\[
 (p-A)\cdot u_\alpha\le1,\qquad (p-A')\cdot u_\beta\le1\qquad(0\le t\le\theta).
\]
These inequalities hold throughout the rectangle, and the second holds automatically for $x\ge r$ since $\cos\beta\le0$. In a direction from $A$ within the range of $\alpha$, the tightest constraint has that direction as normal. Below this angular range the tightest one has normal $\alpha(0)$. Thus $K\cap\{x\ge r\}$ consists of
\begin{itemize}
\item the sector of the unit disc about $A$ with directions in $[\frac\pi2-\theta,\frac\pi2]$ (area $\theta/2$);
\item the triangle $A,\ A+(\sin\theta,\cos\theta),\ A+(1/\sin\theta,0)$ (area $\cot\theta/2$).
\end{itemize}
The left end is its reflection. Every prescribed line touches one of the two arcs, so the prescribed levels are the actual supports and $K$ is a cap. Hence $|K|=2r+\theta+\cot\theta$.

\emph{Niche.} For $p$ above the floor let $\gamma_1,\gamma_2\in(0,\pi)$ be the directions of $p-A,p-A'$. The inner walls pass through $A,A'$, so the two strict wedge inequalities say
\[
 \gamma_1>\alpha(t)+\tfrac\pi2,\qquad \gamma_2<\beta(t)-\tfrac\pi2,
 \qquad\text{or equivalently}\qquad \gamma_2<t<\gamma_1-\pi+\theta.
\]
Such a time exists precisely when the chord $A'A$ subtends an angle $\gamma_1-\gamma_2>\pi-\theta$ at $p$. On the floor both strict inequalities hold exactly between $A'$ and $A$. Thus $\N(K)$ is the circular segment cut off by $A'A$, including the open chord and excluding the arc on which the inscribed angle equals $\pi-\theta$. Its circle has radius $\varrho=r/\sin\theta$ and the arc has central angle $2\theta$, so
\[ |\N(K)|=\tfrac{\varrho^2}{2}(2\theta-\sin2\theta)=\frac{r^2(\theta-\sin\theta\cos\theta)}{\sin^2\theta}. \]
Subtracting gives $\A(K)=2r+\theta+\cot\theta-r^2z/s^2$, maximized at $r=s^2/z$ since $z=\theta-sc>0$. At this choice the segment fits inside the central rectangle. Indeed its height is
\[
 \varrho(1-c)=\frac{s(1-c)}{\theta-sc}<1
\]
because $s<\theta$. Thus $\N(K)\subseteq K$, and \Cref{z:thm:R1} gives a moving sofa of area $H(\theta)$.

\emph{The area needed to complete a turn.} The corner lemma in \Cref{sec:rotation} will require area $2/s$. Give the central rectangle exactly this area by taking $r=1/s$. The niche has height $1/(1+c)\le1$, and its area is at most the combined area of the two ends. Indeed
\[
 sH(\theta)-2\ge s(\theta+\cot\theta)-\frac{z}{s^3}
 =\frac{c(1+s^2)}{s^3}(s-\theta c)\ge0 .
\]
Here $s-\theta c=\int_0^\theta t\sin t\,dt>0$. At a right angle the last bound is zero, but the maximizing choice $r=2/\pi$ improves strictly on $r=1$.

\emph{A reference niche.} For the width comparison in \Cref{sec:fivephase}, take the radius of the niche to be the width of the hallway. Then $\varrho=1$ and $r=s$, so the sector of area $\theta$ in the cap cancels the sector in the niche. The area left is $2s+\cot\theta+sc$. Completing the square in $r$ gives the gain $(z/s^2)(s^2/z-s)^2$ at the optimum. Scaling by $s$ gives \eqref{eq:hamm-unit-niche}.

\emph{Monotonicity.} $\frac{d}{d\theta}(\theta+\cot\theta)=1-\csc^2\theta\le0$. Also
\[ \frac{d}{d\theta}\frac{\sin^2\theta}{\theta-\sin\theta\cos\theta}=\frac{2\sin\theta\,(\theta\cos\theta-\sin\theta)}{(\theta-\sin\theta\cos\theta)^2}<0, \]
by the same integral for $s-\theta c$.
\end{proof}
At $\theta=\pi/2$ this is Hammersley's sofa \citep[Problem~8]{hammersley1968}, with $H(\pi/2)=2.2074\ldots$.

\chapter{Balanced Maximum Caps}\label{z:sec:ch3}
The difficulty in varying a sofa is that a small displacement of a wall may disconnect it. We therefore maximize $|K|-|\N_\Theta(K)|$ over polygon caps, initially allowing the niche to extend beyond the cap. Here $\Theta$ is a finite set of hallway angles and $\N_\Theta(K)$ uses only those wedges. The functional charges the full area of the niche, even the part outside $K$.

Why should the maximizing polygon contain its niche? Moving an outer wall also moves its parallel inner wall. At a maximum the lengths gained and lost must balance. This means that the upper boundary of the cap and the broken line along the niche have the same total length in each direction. The upper boundary orders these directions by angle, so it reaches at least as far as the broken line in every supporting direction (\Cref{z:thm:polyconn}). We then refine the angle sets to recover a maximizing cap for the full turn interval. The argument follows Baek's Chapter~3.

\section{First variation of simple Nef polygons}
What does the sofa gain when one wall moves outward by a small distance? To first order, the gain is the distance moved times the length of boundary exposed along that wall. A wall may contribute several disjoint segments. To count them all at once, we describe membership in the polygon by unions and intersections of half-planes.

A Boolean function $\mathcal E:\{0,1\}^n\to\{0,1\}$ is \emph{monotone} if $P_i\le Q_i$ for all $i$ implies $\mathcal E(P)\le\mathcal E(Q)$. Every expression built from the variables with $\wedge$ and $\vee$ only is monotone. For half-planes $H_1,\dots,H_n$ (each open or closed) put $\mathcal E(H_1,\dots,H_n)=\{p:\mathcal E(\mathbf 1_{H_1}(p),\dots,\mathbf 1_{H_n}(p))=1\}$. If $\mathcal E$ is monotone and the boundary lines $l_1,\dots,l_n$ are pairwise distinct, we call $X=\mathcal E(H_1,\dots,H_n)$ a \emph{simple Nef polygon} with \emph{defining half-planes} $H_i$. Nef polygons in general also allow complements; they are the planar case of the Nef polyhedra of \citet{bieri1995}. Monotonicity means that moving a defining wall outward can only add points, which is why the first variation is a boundary length.

\begin{theorem}\label{z:thm:nef}
Let $X=\mathcal E(H_1,\dots,H_n)$ be a bounded simple Nef polygon with $H_i=H_-(\varphi_i,h_i)$ or $H^\circ_-(\varphi_i,h_i)$. Fix $i$, and let $X'_\delta$ be obtained by replacing $H_i$ with the same kind of half-plane at level $h_i+\delta$. Then for $|\delta|$ small,
\[ |X'_\delta|=|X|+\mathcal H^1(\partial X\cap l_i)\,\delta+O_{\mathcal E,H_1,\ldots,H_n}(\delta^2). \]
\end{theorem}
\begin{proof}
Use coordinates $p=(h_i+x)u_{\varphi_i}+y v_{\varphi_i}$. Let $D(x,y)$ be the difference between the values of $\mathcal E$ with input $i$ set to one and to zero, keeping the other inputs at $p$. By monotonicity $D$ is zero or one. Moving the line changes membership only in the swept strip, so with oriented integration
\[
 |X'_\delta|-|X|=\int_0^\delta L(x)\,dx,\qquad
 L(x)=\int_\R D(x,y)\,dy .
\]
Away from the finitely many intersections on $l_i$, $D(0,y)=1$ exactly at boundary points of $X$. Thus $L(0)=\mathcal H^1(\partial X\cap l_i)$. Near $x=0$ the other parallel lines change no input, and every transverse line cuts the slice at an affine function of $x$. Hence $D(x,\cdot)$ can differ from $D(0,\cdot)$ only on intervals of total length $O(|x|)$ swept by these cuts. Integrating $L(x)=L(0)+O(|x|)$ proves the formula.
\end{proof}
The theorem also covers upper half-planes, since $H_+(\varphi,h)=H_-(\varphi+\pi,-h)$. Raising the level $h$ of such a wall by $\delta$ changes the area by $-\mathcal H^1(\partial X\cap l_i)\,\delta+O(\delta^2)$.

\section{Polygon caps}\label{sec:bal-poly}
We first discretize the turn: the sofa need only fit the hallway at finitely many angles. An \emph{angle set} is a nonempty finite subset $\Theta$ of $(0,\omega)$. For approximation we take $\Theta_n=\{\omega j/n:1\le j<n\}$ with $n\ge2$ a power of two. These meshes are nested, symmetric under $t\mapsto\omega-t$, and contain $\omega/2$.

At every mesh size we retain the normals of the two end strips. Write
\[
 \Phi=\{\beta(0),\alpha(\omega)\}=\{\pi/2,\pi/2-\varepsilon\},\qquad
 \Theta^\diamond=\alpha(\Theta)\cup\beta(\Theta)\cup\Phi .
\]
We call the elements of $\Phi$ the \emph{fixed normals}. For a full turn they coincide.
 
\begin{definition}
A \emph{polygon cap} with angle set $\Theta$ is an $\omega$-cap of the form $K=P\cap\bigcap_{\varphi\in\Theta^\diamond}H_K(\varphi)$; their set is $\mathcal K_\Theta$. For an $\omega$-cap $K$ put
\[ \mathcal C_\Theta(K)=P\cap\bigcap_{t\in\Theta}Q^+_K(t),\qquad \N_\Theta(K)=\Fan\cap\bigcup_{t\in\Theta}W_K(t),\qquad \A_\Theta(K)=|\mathcal C_\Theta(K)|-|\N_\Theta(K)|. \]
\label{bkc:def:angled-cap-space}
\end{definition}

\begin{proposition}\label{z:prop:polyub}
For every $\omega$-cap $K$, $\mathcal C_\Theta(K)$ is a polygon cap containing $K$ with the same support values on $\Theta^\diamond$. It equals $K$ if $K\in\mathcal K_\Theta$. Moreover,
\[
 \N_\Theta(\mathcal C_\Theta(K))=\N_\Theta(K)\subseteq\N(K),\qquad
 \A(K)\le\A_\Theta(K)=\A_\Theta(\mathcal C_\Theta(K)).
\]
\end{proposition}
\begin{proof}
At each sampled normal $\varphi$ we have $K\subseteq\mathcal C_\Theta(K)\subseteq H_K(\varphi)$, which preserves the support value. This includes the fixed normals. Thus sampling enlarges the cap while keeping the sampled wedges unchanged. Omitting the other wedges can only decrease the niche.
\end{proof}
So discretizing the turn can only increase the functional, and maximizing $\A_\Theta$ over polygon caps gives an upper bound for $\A$.

\begin{lemma}\label{z:lem:Kclosed}
If $K_i\in\mathcal K_\Theta$ and $K_i\to K$ in $d_{\rm H}$, then $K\in\mathcal K_\Theta$. Also $K\mapsto\A_\Theta(K)$ is continuous on $\mathcal K_\Theta$.
\end{lemma}
\begin{proof}
Put $\widehat\Theta=\Theta^\diamond\cup(\Phi+\pi)$. Its two long gaps run from the largest sampled $\beta$-normal to $3\pi/2-\varepsilon$ and from $3\pi/2$ to the smallest sampled $\alpha$-normal. Their lengths are $\pi-\varepsilon-\max\Theta$ and $\pi-\theta+\min\Theta$. Both are less than $\pi$, because $\Theta$ is a nonempty subset of $(0,\omega)$ and $\omega\le\theta$. Every other gap is shorter than $\theta$. By \Cref{lem:normal-gaps} each $\sigma_{K_i}$ is supported on $\widehat\Theta$, so its weak limit is too by \ref{z:C4}. For each $\nu\in\Phi$ we have $h_{K_i}(\nu)=1$ and $h_{K_i}(\nu+\pi)=0$ by the cap definition and \Cref{z:lem:capfacts}, and both identities pass to the limit by \ref{z:C1}. Applying the same lemma in reverse gives the polygon cap condition. It implies the $\omega$-cap condition, since $\Theta^\diamond\subseteq J$. The limit has width one in each fixed direction, so it is not a point. A segment would require a pair of opposite allowed normals perpendicular to it, whereas the only opposite pairs have width one. Hence $K$ has interior.

Area is continuous in $d_{\rm H}$ \citep[Thm.~1.8.20]{schneider}. The finitely many truncated wedges lie in a common bounded set by \Cref{z:lem:Fdir} and boundedness of their apices. Off their limiting wall lines the indicators converge, so dominated convergence gives continuity of the niche area.
\end{proof}

\section{Maximum polygon caps}\label{sec:bal-max}
\begin{definition}
A \emph{maximum polygon cap} with angle set $\Theta$ is a $K\in\mathcal K_\Theta$ with $C=(\tan\frac\varepsilon2,1)\in K$ that maximizes $\A_\Theta$ on $\mathcal K_\Theta$.
\label{bkc:def:maximum-polygon-cap}
\end{definition}
For $\omega<\theta$ every cap contains $C$ (Lemma~\ref{z:lem:capfacts}(b)). For $\omega=\theta$, $C=(0,1)$, and the condition only fixes the horizontal position: horizontal translations preserve $P$, $\Fan$, caps and $\A_\Theta$.

\begin{lemma}[Bounded width]\label{z:lem:width}
Let $\omega=\theta$ and $\theta/2\in\Theta$. If $K\in\mathcal K_\Theta$ has $\A_\Theta(K)\ge0$, then its $x$-width $d$ satisfies $d\le D_0(\theta)$, where $D_0$ is the larger root of $d=(d-2\csc\frac\theta2)^2/(4\cot\frac\theta2)$.
\end{lemma}
\begin{proof}
Use the middle hallway, whose two normals have opposite horizontal components $\pm\sin(\theta/2)$ and the same positive vertical component. On the floor the outer lines enclose an interval of length $(a+b)/\sin(\theta/2)$ containing the horizontal projection of $K$. Moving both walls inward by one shortens this interval by $2\csc(\theta/2)$.

Thus if $d>2\csc(\theta/2)$, the middle wedge cuts out an open triangle above the floor, with base $B\ge d-2\csc(\theta/2)$ and base angles $\theta/2$. Its area is charged to the niche, whereas $|K|\le d$ by the height bound. Hence
\[
 0\le\A_\Theta(K)\le d-\frac{(d-2\csc(\theta/2))^2}{4\cot(\theta/2)} .
\]
The right side is positive at $2\csc(\theta/2)$ and negative above its larger root. This gives the bound for all $d$.
\end{proof}
For $\omega<\theta$ no argument is needed, since $K\subseteq P_\varepsilon$. In both cases every polygon cap $K$ with $C\in K$ and $\A_\Theta(K)\ge0$ lies in a fixed bounded set
\[ B_{\theta,\omega}=[-D_0,D_0]\times[0,1]\ (\omega=\theta),\qquad B_{\theta,\omega}=P_\varepsilon\ (\omega<\theta), \]
of diameter $D=D(\theta,\omega)$, independent of $\Theta$ (requiring $\theta/2\in\Theta$ only for a full turn).

\begin{theorem}\label{z:thm:maxexists}
For every angle set $\Theta$ (containing $\theta/2$ if $\omega=\theta$) a maximum polygon cap exists.
\end{theorem}
\begin{proof}
Let $K_1=P\cap\bigcap_{\varphi\in\Theta^\diamond}H_-(\varphi,1)$. It contains $O$ and $C$, since $C\cdot u_\varphi=\sin(\varphi+\frac\varepsilon2)/\cos\frac\varepsilon2\le1$ for $\varphi\notin(\pi/2-\varepsilon,\pi/2)$. In fact $K_1$ contains the entire sector of the unit disc in $\Fan$, of area $(\pi-\varepsilon)/2$. This sector contains $u_\varphi$ for every $\varphi\in\Theta^\diamond$, since these vectors have nonnegative projections on both fan normals. Hence all prescribed supports equal one and $K_1$ is a polygon cap. Its sampled wedges have apex $O$ and point out of $\Fan$ (Lemma~\ref{z:lem:Fdir}), so $\N_\Theta(K_1)=\emptyset$ and $\A_\Theta(K_1)\ge(\pi-\varepsilon)/2$.

The set $\mathcal B=\{K\in\mathcal K_\Theta:C\in K,\ \A_\Theta(K)\ge0\}$ is therefore nonempty. It lies in $B_{\theta,\omega}$ (Lemma~\ref{z:lem:width}), and it is closed (Lemma~\ref{z:lem:Kclosed}). By \ref{z:C2} it is compact, and the continuous $\A_\Theta$ attains its maximum on it. Any $K'\in\mathcal K_\Theta$ with $\A_\Theta(K')\ge0$ has a horizontal translate in $\mathcal B$ (if $\omega=\theta$) or lies in $\mathcal B$ (if $\omega<\theta$); so this is the maximum over $\mathcal K_\Theta$.
\end{proof}

\section{The polyline}\label{sec:bal-polyline}
The niche of a polygon cap is bounded above by a broken line. Balancing compares the lengths of its segments with the edge lengths of the cap.

\begin{theorem}[Polyline]\label{z:thm:polyline}
Let $K\in\mathcal K_\Theta$ and $X=\bigcup_{t\in\Theta}W_K(t)$, so that $\N_\Theta(K)=\Fan\cap X$. Then $\Fan\setminus X$ is closed in the direction $(0,1)$, and its boundary is the union of three disjoint pieces, from left to right:
\begin{enumerate}[label=(\arabic*)]
\item the open ray of $\partial \Fan$ from $V_L$ away from $V_R$;
\item an $x$-monotone polyline $\mathbf p_K$ from $V_L$ to $V_R$, each of whose segments lies on a line $\ell(\varphi,h_K(\varphi)-1)$ with $\varphi\in\Theta^\diamond$: an inner line of some $t\in\Theta$ (for $\varphi\notin\Phi$), or $\{y=0\}$ or $\ell_\varepsilon$ (for $\varphi\in\Phi$);
\item the open ray of $\{y=0\}$ from $V_R$ to the right.
\end{enumerate}
\end{theorem}
\begin{proof}
Write $y=f_\varphi(x)$ for the line $\ell(\varphi,h_K(\varphi)-1)$. Each $\varphi\in\Theta^\diamond$ lies in $(0,\pi)$, so every such line is a graph. A wedge lies below both its lines, and the fan lies above each of its floors. Thus $\Fan\setminus X$ is the epigraph of
\[
 \bar f(x)=\max\left\{\max_{\varphi\in\Phi} f_\varphi(x),\
      \max_{t\in\Theta}\min\{f_{\alpha(t)}(x),f_{\beta(t)}(x)\}\right\}.
\]
Finite maxima and minima preserve continuity and piecewise linearity. The graph therefore consists of segments and rays on the stated lines.

The points of $\{y=0\}$ to the right of $V_R$ are not in $X$: for $t\in\Theta$ and $x\ge(V_R)_1$, $(x,0)\cdot u_{\alpha(t)}=x\sin(\theta-t)\ge X_\alpha(t)_1\sin(\theta-t)=a(t)-1$ by Lemma~\ref{lem:wedgeends}. By the mirror argument the points of $\partial \Fan$ beyond $V_L$ are not in $X$ either. So $\bar f$ coincides with the boundary of $\Fan$ outside $[(V_L)_1,(V_R)_1]$. Put $\mathbf p_K=\mathrm{graph}\,\bar f|_{[(V_L)_1,(V_R)_1]}$.
\end{proof}

\begin{definition}
For $\varphi\in\Theta^\diamond$ let $\tau_K(\varphi)$ be the total length of the segments of $\mathbf p_K$ on the line $\ell(\varphi,h_K(\varphi)-1)$. The polygon cap $K$ is \emph{balanced} if $\sigma_K(\{\varphi\})=\tau_K(\varphi)$ for every $\varphi\in\Theta^\diamond$.
\label{bkc:def:polyline-length}
\end{definition}

\begin{lemma}\label{z:lem:polylen}
Let $K\in\mathcal K_\Theta$.
\begin{enumerate}[label=(\arabic*)]
\item For $t\in\Theta$, $\mathcal H^1(\partial\N_\Theta(K)\cap\ell(\alpha,a-1))=\tau_K(\alpha(t))$, and apart from finitely many points this intersection lies on the boundary ray $\{q_K(t)-\lambda v_\alpha:\lambda\ge0\}$ of $W_K(t)$. The same holds for $\beta(t)$ with the ray $\{q_K(t)+\lambda v_\beta:\lambda\ge0\}$.
\item For $\varphi\in\Phi$, with $\ell_\varphi=\ell(\varphi,0)$ the corresponding side of $\Fan$: $\mathcal H^1(\N_\Theta(K)\cap\ell_\varphi)=\mathcal H^1(\partial\N_\Theta(K)\cap\ell_\varphi)=\sigma_K(\{\varphi+\pi\})-\tau_K(\varphi)$.
\end{enumerate}
\end{lemma}
\begin{proof}
In $\Fan^\circ$ the niche is the region strictly below the graph just constructed. Its boundary there is $\mathbf p_K\cap\Fan^\circ$. Away from the finitely many crossings of defining lines, a boundary segment on the inner $\alpha(t)$-line can only come from $W_K(t)$, so it lies on the indicated ray. The crossings, including intersections with the floors, do not affect length. This proves (1) for both walls.

For (2), \Cref{z:thm:polyline} gives a partition of the bottom edge $e_K(\varphi+\pi)$. A point there either lies in the niche or remains on the graph $\mathbf p_K$, and no point of the floor beyond the edge belongs to the niche. The length removed from this edge is therefore $\sigma_K(\{\varphi+\pi\})-\tau_K(\varphi)$. Every removed point lies on the boundary of the niche, since the opposite side of the floor is outside the fan. Taking the closure adds at most finitely many points on the floor, since no defining line of $X$ coincides with it.
\end{proof}

\begin{figure}[t]
\centering
\begin{tikzpicture}[scale=1.6]
\path[fill=black!12] (1.826,0.412) -- (1.903,0.312) -- (2.074,0.000) -- (-2.074,0.000) -- (-1.903,0.312) -- (-1.826,0.412) -- (-1.708,0.525) -- (-1.527,0.651) -- (-1.250,0.788) -- (-0.842,0.917) -- (-0.301,1.000) -- (0.301,1.000) -- (0.842,0.917) -- (1.250,0.788) -- (1.527,0.651) -- (1.708,0.525) -- cycle;
\path[fill=black!55] (0.933,0.000) -- (-0.933,0.000) -- (-0.843,0.164) -- (-0.765,0.152) -- (-0.627,0.331) -- (-0.504,0.293) -- (-0.335,0.455) -- (-0.176,0.377) -- (-0.000,0.500) -- (0.176,0.377) -- (0.335,0.455) -- (0.504,0.293) -- (0.627,0.331) -- (0.765,0.152) -- (0.843,0.164) -- cycle;
\path[draw] (1.826,0.412) -- (1.903,0.312) -- (2.074,0.000) -- (-2.074,0.000) -- (-1.903,0.312) -- (-1.826,0.412) -- (-1.708,0.525) -- (-1.527,0.651) -- (-1.250,0.788) -- (-0.842,0.917) -- (-0.301,1.000) -- (0.301,1.000) -- (0.842,0.917) -- (1.250,0.788) -- (1.527,0.651) -- (1.708,0.525) -- cycle;
\draw[very thin] (-2.474,0) -- (2.474,0);
\draw[line width=1.3pt] (-2.074,0.000) -- (-0.935,0.000) -- (-0.843,0.164) -- (-0.765,0.153) -- (-0.628,0.331) -- (-0.505,0.293) -- (-0.335,0.455) -- (-0.175,0.377) -- (-0.001,0.499) -- (0.175,0.377) -- (0.335,0.455) -- (0.505,0.293) -- (0.628,0.331) -- (0.765,0.153) -- (0.843,0.164) -- (0.935,0.000) -- (2.074,0.000);
\fill (-2.074,0) circle (1.2pt) node[below] {$V_L$};
\fill (2.074,0) circle (1.2pt) node[below] {$V_R$};
\node at (0,0.8) {$K$};
\draw[thin] (0.4,0.08) -- (1.3,-0.4) node[below right] {$\mathcal N_\Theta(K)$};
\draw[thin] (-0.900,0.061) -- (-1.6,-0.4) node[below left] {$\mathbf p_K$};
\end{tikzpicture}
\caption{A polygon cap $K$ with angle set $\Theta_8$ ($\theta=\omega=70^\circ$), its polygon niche $\N_\Theta(K)$ (dark) and the polyline $\mathbf p_K$ (thick) from $V_L$ to $V_R$. The cap is balanced when each edge of $\delta K$ has the same length as the polyline segments on the parallel inner line.}\label{z:fig:polyline}
\end{figure}
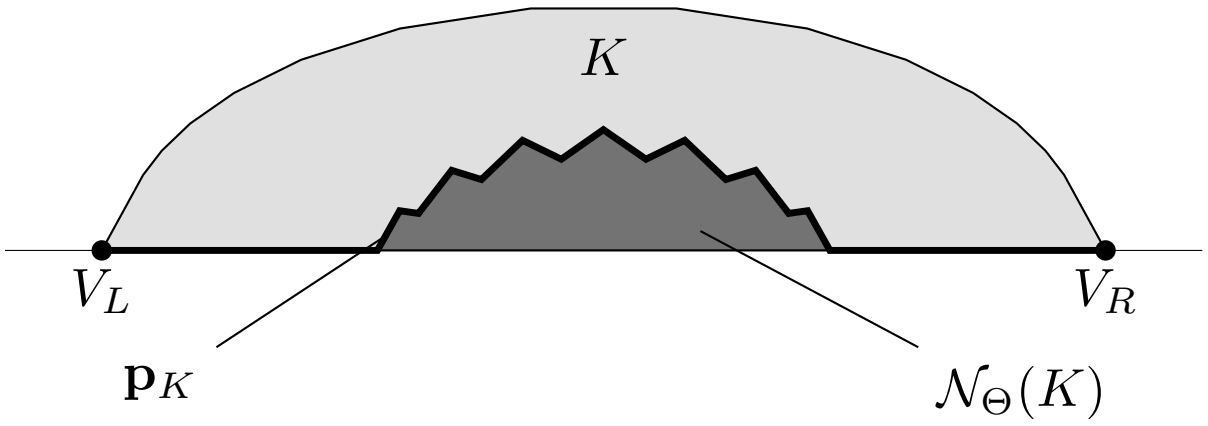

\section{Balancing}\label{sec:bal-balancing}
\begin{lemma}\label{z:lem:unbal}
For a polygon cap $K$ put
\[
 d_K(\varphi)=\sigma_K(\{\varphi\})-\tau_K(\varphi),\qquad
 E_\Theta(K)=\sum_{\varphi\in\Theta^\diamond} d_K(\varphi)^+ .
\]
Then $\sum_\varphi d_K(\varphi)v_\varphi=0$ and
$\sin\varphi\,|d_K(\varphi)|\le E_\Theta(K)$ at every normal in $\Theta^\diamond$.
In particular an unbalanced cap has a positive defect at some normal.
\end{lemma}
\begin{proof}
Traverse $\mathbf p_K$ from $V_R$ to $V_L$. A segment on a line of normal $\varphi\in(0,\pi)$ is traversed in the direction $v_\varphi$, since $x$ decreases and $v_\varphi$ has first component $-\sin\varphi<0$. So $V_L-V_R=\sum_{\varphi\in\Theta^\diamond}\tau_K(\varphi)v_\varphi$. Traversing $\delta K$ instead, Proposition~\ref{z:prop:dv} and Lemma~\ref{z:lem:capfacts}(c),(d) give $V_L-V_R=\sum_{\varphi\in\Theta^\diamond}\sigma_K(\{\varphi\})v_\varphi$. Taking first components, $\sum_\varphi(\tau_K(\varphi)-\sigma_K(\{\varphi\}))\sin\varphi=0$ with all $\sin\varphi>0$, since $\Theta^\diamond\subseteq(0,\pi)$. Thus the positive and negative parts of the weighted sum have equal mass, each at most $E_\Theta(K)$.
\end{proof}

A prescribed wall may cease to touch the polygon when we move it. We therefore distinguish its prescribed height from the actual support value. Moving a fixed normal's wall also moves the opposite edge of its unit strip. Let $\mathcal H_\Theta$ be the set of functions $h:\Theta^\diamond\to\R$, and put
\begin{align*}
P_h&=\bigcap_{\varphi\in\Phi}\bigl(H_-(\varphi,h(\varphi))\cap H_+(\varphi,h(\varphi)-1)\bigr),\qquad \Fan_h=\bigcap_{\varphi\in\Phi}H_+(\varphi,h(\varphi)-1),\\
\mathcal C_\Theta(h)&=P_h\cap\bigcap_{\varphi\in\alpha(\Theta)\cup\beta(\Theta)}H_-(\varphi,h(\varphi)),\\
\N_\Theta(h)&=\Fan_h\cap\bigcup_{t\in\Theta}\Big(H^\circ_-(\alpha(t),h(\alpha(t))-1)\cap H^\circ_-(\beta(t),h(\beta(t))-1)\Big),\\
\A_\Theta(h)&=|\mathcal C_\Theta(h)|-|\N_\Theta(h)|.
\end{align*}
Both $\mathcal C_\Theta(h)$ and $\N_\Theta(h)$ are simple Nef polygons: they are built with $\cap,\cup$ only, and their defining lines are distinct. For $K\in\mathcal K_\Theta$, $\mathcal C_\Theta(h_K)=K$, $\N_\Theta(h_K)=\N_\Theta(K)$ and $\A_\Theta(h_K)=\A_\Theta(K)$. A \emph{cap translate} is a translate $K+\mathbf v$ of some $K\in\mathcal K_\Theta$. All these objects are translation-equivariant ($h\mapsto h+\mathbf v\cdot u_\varphi$), so $\A_\Theta(h_{K+\mathbf v})=\A_\Theta(K)$.

\begin{lemma}\label{z:lem:translred}
If $h^+\in\mathcal H_\Theta$ is such that $K^+=\mathcal C_\Theta(h^+)$ is a cap translate, then $\A_\Theta(h^+)\le\A_\Theta(h_{K^+})$.
\end{lemma}
\begin{proof}
$h_{K^+}\le h^+$ on $\Theta^\diamond$. Since $K^+$ is a cap translate, it has width $1$ in each direction $\varphi\in\Phi$, so it is inscribed in $P_{h^+}$: $h_{K^+}=h^+$ on $\Phi$, hence $\Fan_{h_{K^+}}=\Fan_{h^+}$. Therefore $\N_\Theta(h_{K^+})\subseteq\N_\Theta(h^+)$, while $\mathcal C_\Theta(h_{K^+})=K^+=\mathcal C_\Theta(h^+)$.
\end{proof}

\begin{lemma}[Balancing step]\label{z:lem:balancing}
Let $K\in\mathcal K_\Theta$, $h=h_K$, $\varphi\in\Theta^\diamond$, and let $h^+=h+\eta\,\mathbf 1_{\{\varphi\}}$. Then
\[ \A_\Theta(h^+)=\A_\Theta(K)+(\sigma_K(\{\varphi\})-\tau_K(\varphi))\,\eta+O_{K,\Theta}(\eta^2). \]
If moreover $\sigma_K(\{\varphi\})>0$ and $\eta>0$ is small, then $\mathcal C_\Theta(h^+)$ is a cap translate.
\end{lemma}
\begin{proof}
\emph{First variation.} If $\varphi\notin\Phi$, the two moving lines contribute the lengths of the outer edge and the inner boundary ray, respectively. By \Cref{z:thm:nef} and \Cref{z:lem:polylen}(1) the area derivatives of the cap and the niche are $\sigma_K(\{\varphi\})$ and $\tau_K(\varphi)$.

For $\varphi\in\Phi$ the whole strip moves. Its two edges are a unit apart, so their swept strips are disjoint for small $|\eta|$. Applying \Cref{z:thm:nef} at both edges gives the cap derivative
\[
 \sigma_K(\{\varphi\})-\sigma_K(\{\varphi+\pi\}).
\]
Only the lower edge affects the niche. Its derivative is $-\sigma_K(\{\varphi+\pi\})+\tau_K(\varphi)$ by \Cref{z:lem:polylen}(2). The bottom lengths cancel on subtraction, leaving the same formula as before.

\emph{Cap translate.} It suffices to check contact with each upper wall of the fixed strips. Indeed, translate the new polygon so that those walls have level one. Such a translation exists because the two normals are independent when there are two strips. Tightening the remaining upper walls to their actual supports then gives exactly the defining intersection of a polygon cap.

When $\varphi\notin\Phi$ the polygon only grows inside $P$, so all fixed contacts survive. When $\varphi\in\Phi$, take a relative interior point of the positive-length edge $e_K(\varphi)$. Every other defining inequality is strict there. Moving the point by $\eta u_\varphi$ therefore gives a contact on the new upper wall for small $\eta>0$. If there is a second strip, its upper wall retains the contact $C$, which lies on the old upper wall of the moving strip and hence remains inside that strip.
\end{proof}

\begin{theorem}\label{z:thm:balanced}
Every maximum polygon cap is balanced.
\end{theorem}
\begin{proof}
If $K$ is not balanced, take $\varphi$ with $\sigma_K(\{\varphi\})>\tau_K(\varphi)\ge0$ (Lemma~\ref{z:lem:unbal}) and $h^+=h_K+\eta\mathbf 1_{\{\varphi\}}$ with small $\eta>0$. Then $K^+=\mathcal C_\Theta(h^+)$ is a cap translate, say $K^+=K_0+\mathbf v$ with $K_0\in\mathcal K_\Theta$, and
\[ \A_\Theta(K)<\A_\Theta(h^+)\le\A_\Theta(h_{K^+})=\A_\Theta(K_0) \]
by Lemmas~\ref{z:lem:balancing} and~\ref{z:lem:translred}. A horizontal translate of $K_0$ contains $C$ (if $\omega=\theta$), contradicting maximality.
\end{proof}

\begin{theorem}\label{z:thm:polyconn}
Every balanced polygon cap $K$ contains its polygon niche: $\N_\Theta(K)\subseteq K$.
\end{theorem}
\begin{proof}
By Theorem~\ref{z:thm:polyline}, $\N_\Theta(K)$ consists of the points of $\Fan$ strictly below $\mathbf p_K$. Since $K$ is closed downward in $\Fan$ (Lemma~\ref{z:lem:capfacts}(a)) and convex, it suffices to show that every vertex $p$ of $\mathbf p_K$ lies in $K$. As $p\in \Fan$ and $K=\Fan\cap\bigcap_{s\in\Theta^\diamond}H_K(s)$ (the conditions $y\le1$, $p\cdot n_\varepsilon\le1$ are among them), we must show $p\cdot u_s\le h_K(s)$ for each $s\in\Theta^\diamond$.

Fix a normal $s$. The upper boundary uses all the steps with positive projection onto $u_s$ before taking any with negative projection. The polyline has the same steps by balance, possibly split up and reordered. No partial sum can improve on taking just the positive steps.

Indeed, follow $\mathbf p_K$ from $V_R$ to $p$. As in Lemma~\ref{z:lem:unbal}, $p-V_R=\sum_{\varphi\in\Theta^\diamond}c_\varphi v_\varphi$ with $0\le c_\varphi\le\tau_K(\varphi)$. Now $v_\varphi\cdot u_s=\sin(s-\varphi)$. For $\varphi,s\in\Theta^\diamond$ we have $|s-\varphi|<\theta+\omega\le\pi$, so $\sin(s-\varphi)$ has the sign of $s-\varphi$. Hence
\[ (p-V_R)\cdot u_s\le\sum_{\varphi<s}\tau_K(\varphi)\,v_\varphi\cdot u_s=\sum_{\varphi<s}\sigma_K(\{\varphi\})\,v_\varphi\cdot u_s=(v_K^-(s)-V_R)\cdot u_s , \]
using balance and Proposition~\ref{z:prop:dv} along $\delta K$ from $V_R$ to $v^-_K(s)$. Since $v^-_K(s)\in\ell_K(s)$, this says $p\cdot u_s\le h_K(s)$.
\end{proof}

\section{Balanced maximum caps}\label{sec:bal-limit}
\begin{definition}
A \emph{balanced maximum $\omega$-cap} is a Hausdorff limit $K=\lim K_i$ of maximum polygon caps $K_i$ with angle sets $\Theta_{n_i}$, $2\le n_1<n_2<\cdots$ powers of two.
\label{bkc:def:balanced-maximum-cap}
\end{definition}

\begin{lemma}[Limits on refining meshes]\label{lem:mesh-limit}
Let polygon caps $K_i$ on dyadic meshes $\Theta_{n_i}$ with $n_i\to\infty$ converge to $K$ in Hausdorff distance. Then $K$ is an $\omega$-cap, every $p\in\N(K)$ belongs to $\N_{\Theta_{n_i}}(K_i)$ for all sufficiently large $i$, and
$\limsup_i\A_{\Theta_{n_i}}(K_i)\le\A(K)$.
\end{lemma}
\begin{proof}
The fixed supports pass to the limit. The curvature measures are supported on the same closed set $J\cup(\Phi+\pi)$ by \Cref{z:lem:capfacts}, hence so is their weak limit by \ref{z:C4}. Thus $K$ is the intersection of its supporting half-planes on that set by \Cref{lem:normal-gaps}. This is the cap condition. Every point of $\N(K)$ belongs to some open wedge at a dyadic angle, by continuity in the angle. It belongs to the corresponding wedge for all large $i$, by uniform convergence of the supports. Fatou's lemma gives $|\N(K)|\le\liminf_i|\N_{\Theta_{n_i}}(K_i)|$, and $|K_i|\to|K|$.
\end{proof}

\begin{theorem}[Balanced maximum caps]\label{z:thm:R2}
For every $0<\omega\le\theta\le\pi/2$:
\begin{enumerate}[label=(\alph*)]
\item balanced maximum $\omega$-caps exist, and the mirror image of one is one;
\item every balanced maximum $\omega$-cap $K$ satisfies $\N(K)\subseteq K$;
\item every balanced maximum $\omega$-cap maximizes $\A$ over all $\omega$-caps, and $\A_{\Theta_{n_i}}(K_i)\to\A(K)$.
\end{enumerate}
Hence (Theorem~\ref{z:thm:R1}) $K\setminus\N(K)$ is a monotone sofa of maximum area among sofas rotating by $\omega$.
\end{theorem}
\begin{proof}
(a) Take maximum polygon caps $K_i$ for $\Theta_{2^i}$ (Theorem~\ref{z:thm:maxexists}). They lie in $B_{\theta,\omega}$, so by \ref{z:C2} a subsequence converges. The unit sector in the proof of \Cref{z:thm:maxexists} gives $|K_i|\ge\A_{\Theta_{2^i}}(K_i)\ge(\pi-\varepsilon)/2$ uniformly in $i$. Thus the limit has interior and is a cap by \Cref{lem:mesh-limit}. The mirror image of a maximum polygon cap for $\Theta_n$ is one for $\omega-\Theta_n=\Theta_n$. Indeed, the identities of Lemma~\ref{z:lem:mirror} hold wedge by wedge, so $R$ maps $\mathcal K_{\Theta_n}$ to itself and preserves $\A_{\Theta_n}$, and $R$ fixes $C$. The mirror images of the $K_i$ converge to $RK$.

(b) For any defining sequence $K_i\to K$ and any $p\in\N(K)$, \Cref{lem:mesh-limit} gives $p\in\N_{\Theta_{n_i}}(K_i)$ eventually. By \Cref{z:thm:balanced,z:thm:polyconn} this puts $p$ in $K_i$. Passing to the Hausdorff limit gives $p\in K$.

(c) By \Cref{lem:mesh-limit}, $\limsup_i\A_{\Theta_{n_i}}(K_i)\le\A(K)$. Conversely, for every $\omega$-cap $K'$, $\A(K')\le\A_{\Theta_{n_i}}(K')\le\A_{\Theta_{n_i}}(K_i)$ by Proposition~\ref{z:prop:polyub} and maximality (after translating $\mathcal C_{\Theta_{n_i}}(K')$ horizontally to contain $C$ if $\omega=\theta$). Taking $K'=K$ gives $\liminf\A_{\Theta_{n_i}}(K_i)\ge\A(K)$, so the limit exists and equals $\A(K)$; taking $K'$ arbitrary gives $\A(K')\le\A(K)$.
\end{proof}

\chapter{Arm Lengths and Injectivity}\label{sec:ch6}
Why should a balanced maximum cap have a simple corner path when $0<\omega\le\theta\le\pi/2$? Each arm measures the distance along an outer wall from the outer corner to a contact point. The inner corner moves to the left if both arms exceed $\tau$ (\Cref{lem:corners}). We will prove that each arm is shortest at its prescribed end of the turn, where its length is $1/s\ge\tau$.

The difficulty is that each arm controls the other. On a polygon, neighboring hallways limit how much of an inner wall can appear on the boundary of the niche. Balance transfers this bound to an outer edge. In the limit it bounds the curvature measure, and hence the rate at which an arm can shorten. We show that the two arms cannot drive each other below the threshold in the time available. The argument follows Baek's Chapter~6.
\section{Arm lengths}
The contact formulas in this section hold for every convex body $K$ and $0<\omega\le\theta<\pi$. For $t\in[0,\omega]$ the contact points $c^\pm_\alpha(t)=v^\pm_K(\alpha(t))$ lie on the outer $\alpha$-line through $y=y_K(t)$, and $c^\pm_\beta(t)$ on the outer $\beta$-line. Define the \emph{arm lengths} $f^\pm,g^\pm$ by
\[ c^\pm_\alpha(t)=y(t)-f^\pm(t)\,v_\alpha,\qquad c^\pm_\beta(t)=y(t)+g^\pm(t)\,v_\beta . \]
The perpendicular feet are $q+u_\alpha=y-\tau v_\alpha$ and $q+u_\beta=y+\tau v_\beta$ by the formula for $w=y-q$. Thus $f^\pm-\tau$ and $g^\pm-\tau$ measure how far the contacts lie beyond the feet. These signed distances will be the coefficients in the velocity of $q$.

When the contact is unique we omit the superscript. At an edge the two choices record the limiting contacts before and after the wall passes the edge. Since $v^+_K(\varphi)=v^-_K(\varphi)+\sigma_K(\{\varphi\})v_\varphi$, we have $f^-(t)-f^+(t)=\sigma_K(\{\alpha(t)\})$ and $g^+(t)-g^-(t)=\sigma_K(\{\beta(t)\})$. For the mirror image, $f^\pm_{RK}(t)=g^\mp_K(\omega-t)$.

\begin{lemma}[Corners]\label{lem:corners}
$y_K$ and $q_K$ have right derivatives on $[0,\omega)$ and left derivatives on $(0,\omega]$:
\[ \partial^\pm y=\frac{g^\pm v_\alpha+f^\pm v_\beta}{s},\qquad \partial^\pm q=\frac{(g^\pm-\tau)v_\alpha+(f^\pm-\tau)v_\beta}{s}. \]
\end{lemma}
\begin{proof}
The derivatives of $y$ exist by its explicit formula and \Cref{z:cor:dh}. Differentiate $y\cdot u_\alpha=a$ and $y\cdot u_\beta=b$ from the right. Since the derivatives of $a,b$ give the tangential coordinates of the contacts,
\[
 \partial^+y\cdot u_\alpha=(c^+_\alpha-y)\cdot v_\alpha=-f^+,\qquad
 \partial^+y\cdot u_\beta=(c^+_\beta-y)\cdot v_\beta=g^+ .
\]
These projections determine $\partial^+y$ by \Cref{lem:ip}. Subtract $w'=(v_\alpha+v_\beta)/(1+c)$ and use $s/(1+c)=\tau$ to obtain $\partial^+q$. The left derivatives use the other ends of the same faces.
\end{proof}
When $\theta\le\pi/2$ both tangents point weakly to the left. Thus $f,g\ge\tau$ makes the first coordinate of $q_K$ nonincreasing, the condition (WI) of \Cref{sec:onephase}. For balanced maximum caps we will obtain $f,g\ge1/s$.

\begin{lemma}[Arm bounds]\label{lem:kernel}
For both choices of contact,
\[
 0\le f^\pm,g^\pm\le\mathrm{diam}(K)/s .
\]
\end{lemma}
\begin{proof}
Project $c^\pm_\beta-c^\pm_\alpha=f^\pm v_\alpha+g^\pm v_\beta$ onto $u_\beta$ and $-u_\alpha$. The two projections $sf^\pm,sg^\pm$ are nonnegative by the supporting inequalities, and each is at most the length of the chord.
\end{proof}

\begin{lemma}[Contacts at moving mesh points]\label{z:lem:legconv}
If $K_i\to K$ and $t_i\to t$, then $f^\pm_{K_i}(t_i)\to f_K(t)$ whenever the limiting $\alpha(t)$-face is a point. The analogous statement holds for $g^\pm$ at a singleton $\beta(t)$-face. Both conclusions hold for almost every $t$.
\end{lemma}
\begin{proof}
The corners converge by \Cref{z:lem:corners0} and the contacts by \Cref{z:lem:vertexlim}. The exceptional directions are atoms of a finite measure, hence countable. The diameter bound also gives convergence in $L^1$ for measurable choices $t_i(t)\to t$.
\end{proof}

\begin{lemma}[Arm-length derivatives]\label{lem:fprime}
With the one-sided derivatives of the support data,
\[
 f^\pm=(b-ca)/s-a'_\pm,\qquad g^\pm=b'_\pm+(a-cb)/s .
\]
The right-continuous functions $f^+,g^+$ have bounded variation. As measures on $(0,\omega]$,
\[
 df^+=\frac{g^++cf^+}{s}\,dt-\sigma_K^\alpha,\qquad
 dg^+=-\frac{f^++cg^+}{s}\,dt+\sigma_K^\beta ,
\]
where $\sigma_K^\gamma(A)=\sigma_K(\gamma(A))$ for $\gamma=\alpha,\beta$.
\end{lemma}
\begin{proof}
Project the two arms onto their tangents. The corner has tangential coordinates $(b-ca)/s$ and $(cb-a)/s$, and the contacts have coordinates $a'_\pm,b'_\pm$ by \Cref{z:cor:dh}. This gives the first identities.

The corner $y$ is Lipschitz by its explicit formula, and the contacts have bounded variation by \Cref{z:prop:dv}. Hence so do the arms. The same proposition gives $dc^+_\gamma=v_\gamma\,d\sigma_K^\gamma$. Differentiate $y-c^+_\alpha=f^+v_\alpha$ and $c^+_\beta-y=g^+v_\beta$ as measures and project again. The rotation of each unit tangent is perpendicular to it, so only the relative tangential velocities remain,
\[
 df^+=v_\alpha\cdot dy-\sigma_K^\alpha,\qquad
 dg^+=\sigma_K^\beta-v_\beta\cdot dy .
\]
Now use \Cref{lem:corners} and $v_\alpha\cdot v_\beta=c$.
\end{proof}

\section{The discrete inequality}
We bound each edge of a polygon cap by the mesh step times a function of the opposite arm (\Cref{prop:disc}). By balance an edge is as long as the exposed part of the parallel inner wall, up to its defect, so it suffices to bound how much of that wall survives the neighboring wedges.

We return to $0<\omega\le\theta\le\pi/2$. Let $K$ be any polygon $\omega$-cap with angle set $\Theta_n$, step $\delta=\omega/n$ and diameter at most $D$. Then $f^\pm,g^\pm\le D/s$. We retain the defects of \Cref{z:lem:unbal} because the uniqueness proof will need approximate balance as well.

Fix a sampled time $t$. To bound the exposed length on the inner $\alpha$-wall, we ask which of its points survive the two neighboring wedges. At each neighboring time a surviving point must be on the safe side of at least one inner wall. For $u\in[0,\omega]$ put $H^{\rm b}(u)=H_+(\alpha(u),a(u)-1)$ and $H^{\rm d}(u)=H_+(\beta(u),b(u)-1)$; then $W_K(u)\cup H^{\rm b}(u)\cup H^{\rm d}(u)=\R^2$. Let $\vec b(t)=\{q(t)-\lambda v_\alpha:\lambda\ge0\}$ be the boundary ray of $W_K(t)$ on the inner $\alpha$-line.

\begin{lemma}[Neighboring walls]\label{lem:legT}
Let $0<\delta<\min(\theta,\pi-\theta)$, $T=\tan(\delta/2)$ and $p(\lambda)=q(t)-\lambda v_\alpha$. Put
\[
 \ell_\pm=\frac{1-\cos\delta\ \pm\sin\delta\,(\tau-g^\pm(t))}{\sin(\theta\pm\delta)} .
\]
Let $K$ be a polygon and let $t\pm\delta$ be a neighbor of $t$ such that each of the two normal arcs from $t$ to it has no edge normal in its interior. Then
\[
 \begin{aligned}
 p(\lambda)\in H^{\rm d}(t\pm\delta)&\iff \lambda\le\ell_\pm,\\
 p(\lambda)\in H^{\rm b}(t+\delta)&\iff \lambda\le f^+-\tau+T,\\
 p(\lambda)\in H^{\rm b}(t-\delta)&\iff \lambda\ge f^--\tau-T .
 \end{aligned}
\]
In particular the two $H^{\rm d}$ cut initial segments of lengths $\lambda_\pm=\max(0,\ell_\pm)$ from the ray. These statements hold for polygons at every $0<\theta<\pi$.
\end{lemma}
\begin{proof}
The absence of intervening edge normals means that each neighboring outer line passes through the corresponding endpoint $c^\pm_\gamma(t)$ of the present face, by \Cref{z:prop:dv,z:lem:vertexlim}. Thus we can compare the two inner lines by rotating the normal about a single outer contact. In the frame at that contact, $q-c^\pm_\gamma$ has normal coordinate $-1$ and tangential coordinate $f^\pm-\tau$ for $\alpha$, $\tau-g^\pm$ for $\beta$. Project onto $\cos\delta\,u_\gamma\pm\sin\delta\,v_\gamma$ and subtract the projection of $\lambda v_\alpha$. For $\beta$ this gives $\lambda\sin(\theta\pm\delta)\le 1-\cos\delta\pm\sin\delta\,(\tau-g^\pm)$. For $\alpha$ it gives $\pm\sin\delta\,(\lambda-f^\pm+\tau)\le1-\cos\delta$.
\end{proof}
The same estimate transfers length from this ray to an outer face in both angle ranges. In the acute problem we transfer the whole face length. In \Cref{o:sec:C-law} we will transfer only the length exposed to the exterior of the niche. The bound depends on the sign of the arm beyond its foot. To track it, we use the endpoint
\[
 b_*=f^+(t)-\tau+T
\]
of the interval protected by the next $\alpha$-wall. Write $G_{\rm l}=(g^--\tau)/s$, $G_{\rm r}=(g^+-\tau)/s$ and
\[
 \Law(x)=\max\left\{|x|,\frac{1+|x|}2\right\},\qquad x^\pm=\max(\pm x,0).
\]
Subscripts on $G$ indicate one-sided limits, superscripts on $G$ indicate positive and negative parts. For a part $X$ of the ray $\vec b(t)$, we call a neighbor $t\pm\delta$ \emph{available} if it satisfies the hypothesis of \Cref{lem:legT} and $X$ avoids its wedge $W_K(t\pm\delta)$.

\begin{lemma}[Transfer of length]\label{lem:transfer-length}
Under the hypotheses of \Cref{lem:legT}, let $X$ be a measurable part of the ray. Let $0\le m\le\sigma=\sigma_K(\{\alpha(t)\})$ and $m\le\Hm(X)+e$ for some $e\ge0$. For polygons of bounded diameter the following estimates are uniform as $\delta\to0$.
\begin{enumerate}[label=\textup{(\roman*)},nosep]
\item If the next neighbor is available and $b_*\le0$, then $m\le\delta G_{\rm r}^-+e+O(\delta^2)$.
\item With both neighbors available, $m\le\delta\Law(G_{\rm r})+e+O(\delta^2)$. If also $b_*\ge\ell_+$, one may replace $\Law(G_{\rm r})$ by $\Law(G_{\rm l}^+)$.
\end{enumerate}
\end{lemma}
\begin{proof}
By \Cref{lem:legT}, avoiding the next wedge requires $\lambda\le\max(b_*,\ell_+)$. Since $\ell_+=-\delta G_{\rm r}+O(\delta^2)$ by \Cref{lem:kernel}, this proves (i).

With both neighbors, the two $\beta$-walls protect initial segments of the same ray. The length of their union is
\[
 L=\max(0,\ell_-,\ell_+)
 =\delta\max(0,G_{\rm l},-G_{\rm r})+O(\delta^2)
 \le\delta|G_{\rm r}|+O(\delta^2),
\]
since $G_{\rm l}\le G_{\rm r}$. Beyond this union both $\alpha$-walls must protect the point, leaving only
\[
 b_*+\sigma-2T=f^--\tau-T\le\lambda\le b_* .
\]
If $b_*\ge\ell_+$, every point that avoids the next wedge already satisfies the upper bound. Thus only the preceding $\beta$-wall is needed in the union, and we can take $L=\max(0,\ell_-)=\delta G_{\rm l}^++O(\delta^2)$.

Since $f^-=f^++\sigma$, this interval has length at most $(2T-\sigma)^+$: each unit of side length removes one unit from it. Hence
\[
 m\le L+(2T-\sigma)^++e\le L+(\delta-m)^++e+O(\delta^3).
\]
The inverse of $x\mapsto x-(\delta-x)^+$ is $y\mapsto\max(y,(y+\delta)/2)$. It is increasing and $1$-Lipschitz, and takes $\delta |z|$ to $\delta\Law(z)$. This proves both bounds in (ii).
\end{proof}

\begin{proposition}[Discrete inequality]\label{prop:disc}
Let $k_\theta(x)=\Law((x-\tau)/s)$. For each $t\in\{0\}\cup\Theta_n$,
\[
 \sigma_K(\{\alpha(t)\})\le k_\theta(g^+(t))\,\delta+d_K(\alpha(t))^++O_{\theta,D}(\delta^2),
\]
where the defect at $t=0$ is taken to be zero.
\end{proposition}
\begin{proof}
For $t=0$ the left side is zero. Otherwise take $X=\vec b(t)\cap\partial\N_{\Theta_n}(K)$. By \Cref{z:lem:polylen}(1) the side has length $\sigma=\Hm(X)+d_K(\alpha(t))$. Except at the floor intersections, $X$ lies inside the fan and outside every sampled wedge. The endpoint wedges also miss the fan, so both neighbors are available even at the first and last nodes. Apply \Cref{lem:transfer-length}(ii) with $m=\sigma$ and $e=d_K(\alpha(t))^+$.
\end{proof}

\section{The limit}
We pass from side lengths to a density by spreading each mass over one mesh interval. The endpoint $0$ matters here. An accumulation of short sides near that endpoint could change the initial arm length. Later we will count only the exposed part of each side (\Cref{o:thm:C-law}).

The next lemma turns bounds on the side lengths at the mesh nodes into a bound on the curvature measure of the limit. If each side is at most the mesh step times $b$, up to errors whose sum tends to zero, the limit has density at most $b$.

\begin{lemma}[From sides to curvature]\label{lem:mesh-density}
Let $I=[0,\omega)$. Suppose polygons $K_i\to K$ have uniform meshes of step $\delta_i=\omega/n_i\to0$ on $[0,\omega]$. Assume that on $\alpha([0,\omega))$ their surface area measures are supported at the interior mesh nodes, and a fixed open arc immediately preceding $\alpha(0)$ carries no mass. Write $m_i(t)$ for the mass at $\alpha(t)$. Assume on each compact subset of $I$, for all sufficiently large $i$,
\[
 m_i(t)\le\delta_i b_i(t)+e_i(t)
\]
at the nodes, with $b_i$ uniformly bounded there, $e_i\ge0$ and $\sum_t e_i(t)\to0$ there. If for almost every $x\in I$ the node $t_i=\delta_i\lfloor x/\delta_i\rfloor$ satisfies $\limsup_i b_i(t_i)\le b(x)$ for a bounded measurable $b$, then $\sigma_K^\alpha|_I\le b(x)\,dx$.

The conclusion also holds for a measure $\nu$ in place of $\sigma_K^\alpha|_I$ and partial side lengths $m_i$ if for each nonnegative continuous $p$ compactly supported in $I$,
\begin{equation}\label{eq:mesh-lower}
 \int p\,d\nu\le\liminf_i\sum_t p(t)m_i(t).
\end{equation}
\end{lemma}
\begin{proof}
Let $p\ge0$ be continuous with compact support in $I$. Use the $\alpha$ coordinate to extend it to the circle, setting it to zero outside $I$ except for a continuous taper to zero in the preceding empty arc if $p(0)\ne0$. The limit measure also vanishes on that open arc by weak convergence. Thus \ref{z:C4} gives \eqref{eq:mesh-lower} with equality for the full side lengths and $\nu=\sigma_K^\alpha|_I$.

Write $t_i(x)=\delta_i\lfloor x/\delta_i\rfloor$. Each interior node contributes on a cell of length $\delta_i$, and the total error is bounded by $\|p\|_\infty\sum_{t\in\operatorname{supp}p} e_i(t)\to0$. Hence
\[
 \int p\,d\nu\le\liminf_i\sum_t p(t)m_i(t)
 \le\limsup_i\int_0^\omega p(t_i)b_i(t_i)\,dx\le\int_I p(x)b(x)\,dx .
\]
The integrand is set to zero on the first cell and wherever $p(t_i)=0$. The last step is the upper bound in Fatou's lemma on a compact neighborhood of the support. This proves the measure inequality, including the endpoint.
\end{proof}

\begin{proposition}\label{prop:limit}
Let $K$ be the Hausdorff limit of polygon $\omega$-caps $K_i$ on refining dyadic meshes with $E_{\Theta_{n_i}}(K_i)\to0$. Then $K$ is an $\omega$-cap by \Cref{lem:mesh-limit}. This setting includes every balanced maximum cap, since its polygons have $E_{\Theta_{n_i}}(K_i)=0$ by \Cref{z:thm:balanced}. Then
\[
 \begin{aligned}
 d\sigma_K^\alpha&=\rho_\alpha\,dt,\qquad 0\le\rho_\alpha\le k_\theta(g^+)
     &&\text{on }[0,\omega),\\
 d\sigma_K^\beta&=\rho_\beta\,dt,\qquad 0\le\rho_\beta\le k_\theta(f^-)
     &&\text{on }(0,\omega].
 \end{aligned}
\]
In particular the $\alpha$-contact is unique except possibly at $\omega$, and the $\beta$-contact except possibly at zero. Use $f(\omega)=f^-(\omega)$ and $g(0)=g^+(0)$ at those endpoints. Then $y_K,q_K$ are $C^1$ with the derivatives of \Cref{lem:corners}, and $f,g$ are absolutely continuous with
\[
 f(0)=g(\omega)=1/s,\qquad
 f'\ge kf+m_\theta(g),\qquad -g'\ge kg+m_\theta(f)
\]
almost everywhere, where $k=c/s$ and $m_\theta(x)=x/s-k_\theta(x)$.
\end{proposition}
\begin{proof}
\emph{Limit of the side bounds.} Apply \Cref{lem:mesh-density} on $[0,\omega)$ with
\[
 b_i(t)=k_\theta(g^+_{K_i}(t)),\qquad
 e_i(t)=d_{K_i}(\alpha(t))^++C\delta_i^2 .
\]
The empty arc is $(-\pi/2,\alpha(0))$ by \Cref{z:lem:capfacts}. By \Cref{prop:disc} the errors sum to at most $E_{\Theta_{n_i}}(K_i)+C\omega\delta_i\to0$. The diameters are bounded and \Cref{z:lem:legconv} gives $b_i(t_i)\to k_\theta(g_K^+(x))$ almost everywhere. This proves the required bound.

\emph{Consequences.} The measure bound gives the density $\rho_\alpha$ and excludes atoms even at $t=0$. Reflection preserves the defects and exchanges $f^\pm_{RK}(t)$ with $g^\mp_K(\omega-t)$, giving the second bound. Thus each face in the indicated ranges is a point. The contacts vary continuously by \Cref{z:lem:vertexlim}, including the one-sided choices at the two remaining ends. The velocity formulas in \Cref{lem:corners} now give $C^1$ corner paths.

By \Cref{lem:fprime} we have, on $(0,\omega)$,
\[
 df=\left(\frac{g+cf}{s}-\rho_\alpha\right)dt
 \ge \big(kf+m_\theta(g)\big)\,dt .
\]
The density is bounded by \Cref{lem:kernel} and the estimate for $\rho_\alpha$. Integrating and taking limits at both ends gives absolute continuity on $[0,\omega]$. Reflection gives the result for $g$.

\emph{End values.} $c_\alpha(0)=c^-_\alpha(0)=V_R\in\{y=0\}$ and $y(0)\in\{y=1\}$ (as $b(0)=1$). Both lie on the outer $\alpha(0)$-line, whose direction $v_{\alpha(0)}=(-\cos\theta,\sin\theta)$ rises by $\sin\theta$ per unit length. So $f(0)=1/s$. For $g(\omega)$ apply this to $RK$.
\end{proof}

\section{A comparison of angular speeds}
The two inequalities have data at opposite ends. The following comparison measures how much time is needed for one arm to force an excursion of the other. We will also use it for obtuse angles in \Cref{o:lem:C-comparison}.

\begin{lemma}[Quarter-turn comparison]\label{lem:quarter-turn}
Let $U,V\ge0$ be absolutely continuous on $[0,T]$, with $U(0)=V(T)=0$ and
\[
 U'\le aU+bV,\qquad -V'\le aV+bU
\]
almost everywhere, where $b>0$. Let $T_*$ be the time for the angle $\phi'=b+a\sin(2\phi)$ to advance from $0$ to $\pi/2$. Thus
\[
 T_*=\int_0^{\pi/2}\frac{d\phi}{b+a\sin(2\phi)}\quad\text{if }a+b>0,
 \qquad T_*=\infty\quad\text{otherwise}.
\]
If $T<T_*$ then $U=V=0$. For $T=T_*$ a nonzero pair must satisfy both equations with equality almost everywhere and be strictly positive in the interior.
\end{lemma}
\begin{proof}
Choose weights $p,q$ so that the terms in $U,V$ cancel in $(pU-qV)'$. They solve
\[
 p'=-ap-bq,\qquad q'=bp+aq,\qquad (p(0),q(0))=(1,0).
\]
Uniqueness for the linear system keeps $(p,q)$ away from the origin. Its angular speed is
\[
 \frac{pq'-qp'}{p^2+q^2}=b+a\frac{2pq}{p^2+q^2}=b+a\sin(2\phi).
\] When $a+b\le0$ it approaches the first stationary angle in $(0,\pi/4]$ without crossing it. Otherwise it reaches $\pi/2$ at the indicated time. Thus for $T\le T_*$ the weights are positive in the open interval and $pU-qV$ is nonincreasing. Indeed its derivative is $p(U'-aU-bV)+q(-V'-aV-bU)\le0$ almost everywhere. It starts at zero and ends nonnegative. Hence it vanishes identically and both differential inequalities are equalities. If $T<T_*$ then $p(T)>0$ forces $U(T)=V(T)=0$. At any interior zero of either function both vanish as well. Uniqueness for the linear system proves the claims.
\end{proof}

The comparison will require $(2+c)\theta/s\le\pi$. To see why this ratio is bounded by its value at a right angle, measure a circular arc by its projection. The mean speed in that coordinate is $\sin y/y$ for an arc of angle $y$ traversed at unit angular speed. We will also use its concavity for the one-phase cap and its logarithmic derivative for the teardrop.

\begin{lemma}[Mean speed of a projected arc]\label{lem:projected-arc}
For $z\ge0$ put
\[
 D_z(v)=\frac{1+z+(1-z)v^2}{2},\qquad
 M(z)=\left(\int_0^1\frac{dv}{D_z(v)}\right)^{-1}.
\]
Then $M(\cos y)=\sin y/y$ for $0\le y\le\pi/2$, with the value one at zero. The function $M$ is increasing and concave, with tangent $(2+z)/3$ at $z=1$. On $[0,1]$,
\begin{equation}\label{eq:projected-arc-slope}
 \frac{M'(z)}{M(z)}\ge\frac1{2+z},\qquad
 \frac{2+z}{M(z)}\le\frac2{M(0)}=\pi .
\end{equation}
\end{lemma}
\begin{proof}
For $z=\cos y$ with $y>0$, substitute $v=\tan(t/2)/\tan(y/2)$ in the integral. It becomes $\int_0^y dt/\sin y$. At $y=0$ we have $D_1=1$. The integral depends smoothly on $z\ge0$ since $D_z\ge1/2$. Concavity follows from the variational formula for the harmonic mean,
\[
 M(z)=\min_{\int_0^1 f=1}\int_0^1 D_z(v)f(v)^2\,dv .
\]
Indeed Cauchy--Schwarz gives the minimum at $f=M(z)/D_z$, and each trial value is increasing and affine in $z$. At $z=1$ the minimizer is constant, so $f=1$ gives the tangent $\int_0^1D_z=(2+z)/3$. By concavity, to the left of tangency $M'\ge1/3$ and $M\le(2+z)/3$. This gives the first inequality and makes $(2+z)/M(z)$ decreasing, proving the second.
\end{proof}

Two consequences at $y=\pi/4$ are used later: a lower bound on the travel time, from the same tangent, and the corresponding area gain in \eqref{eq:hamm-unit-niche},
\begin{equation}\label{eq:diagonal-time}
 \frac\pi4=\frac{\sin(\pi/4)}{M(\cos(\pi/4))}
 \ge \ell_\circ:=\frac3{1+2\sqrt2},\qquad
 H(\pi/2)-2\ge\frac{(2\ell_\circ-1)^2}{2\ell_\circ}>\frac15 .
\end{equation}
Indeed the gain $(x-1)^2/x$ increases for $x>1$, and $\pi/2\ge2\ell_\circ>1$ by the first inequality and $5>2\sqrt2$. At $x=\pi/2$ the gain equals $H(\pi/2)-2$ by \eqref{eq:hamm-unit-niche}. The strict bound reduces to $159>112\sqrt2$ after substitution. The gain enters the width comparison in \Cref{lem:width-margin}. The time bound enters the matching equations at the right angle (\Cref{app:hand}).

\begin{theorem}[Injectivity]\label{thm:injU}
Let $0<\omega\le\theta\le\pi/2$. Every cap as in \Cref{prop:limit}, in particular every balanced maximum $\omega$-cap, satisfies $f,g\ge1/s$ on $[0,\omega]$. Moreover $f>1/s$ on $(0,\omega]$ and $g>1/s$ on $[0,\omega)$. Since $1/s=\tau+c/s\ge\tau$, in particular $f,g>\tau$ on $(0,\omega)$.
\end{theorem}
\begin{proof}
\emph{Normalization.} Put $F=(f-\tau)/s$, $G=(g-\tau)/s$, $x=t/s$ and $T=\omega/s$. Use $k_\theta(\tau+sX)=\Law(X)$, and use the identity $k\tau+\tau/s=\tau(1+c)/s=1$. Then \Cref{prop:limit} becomes
\[ \frac{dF}{dx}\ge cF+\Psi(G),\qquad -\frac{dG}{dx}\ge cG+\Psi(F),\qquad F(0)=G(T)=\frac{c}{s^2}, \]
where $\Psi(X)=1+X-\Law(X)$. $\Psi$ is nondecreasing, $\Psi(X)=\frac12+\frac32X$ on $[-1,0]$, and $\Psi(X)\ge0$ iff $X\ge-\frac13$. At $\theta=\pi/2$ this recovers Baek's inequality $f'\ge m_0(g)$ \citep[\S6.4]{baek}, with his $f$ equal to $1+F$. Decreasing $\theta$ introduces the term $cF$, raises the initial value to $c/s^2$ and shortens the available time for a full turn. Nonnegativity of the arms gives $F,G\ge-\gamma$ with $\gamma=\frac1{1+c}\le1$.

\emph{The negative parts.} Write $U=\max(-F,0)$ and $V=\max(-G,0)$ to distinguish negative parts from one-sided contacts. Both are bounded by $\gamma$ and $U(0)=V(T)=0$. On $\{U>0\}$ we have $U'=-F'\le cU-\Psi(G)$. If $G\ge0$ then $V=0$ and $\Psi(G)\ge\frac12$. If $G<0$ then $-1\le-\gamma\le G$, so $\Psi(G)=\frac12-\frac32V$. Hence
\[
 U'\le cU+\tfrac32V-\tfrac12\le cU+(1-c/2)V ,
\]
since $(1+c)V\le1$. The last bound holds almost everywhere also where $U=0$. Reversing time gives $-V'\le cV+(1-c/2)U$. We can now apply \Cref{lem:quarter-turn} with $a=c$ and $b=1-c/2$. The angular speed is at most $a+b=1+c/2$, so $T_*\ge\pi/(2+c)$. The available time satisfies
\[
 (1+c/2)T\le\frac{(2+\cos\theta)\theta}{2\sin\theta}\le\frac\pi2 .
\]
Indeed the middle expression is $(2+c)/(2M(c))$, so this is \eqref{eq:projected-arc-slope}.
Even at equality a nonzero pair is impossible. Both functions would be positive inside, and equality in the bound for $U'$ would force $V=\gamma$ throughout the interior, contrary to $V(T)=0$. Thus $F,G\ge0$.

\emph{Strictness.} Now $\Psi(G)\ge\Psi(0)=1/2$, so $(e^{-cx}F)'\ge e^{-cx}/2>0$ almost everywhere. Hence $F(x)>F(0)=c/s^2$ for $x>0$, giving $f>1/s$ on $(0,\omega]$. Reverse time and exchange the arms to get the bound for $g$.
\end{proof}

\begin{remark}\label{rem:inj}
For a cap as in \Cref{prop:limit}, $q'=\big((g-\tau)v_\alpha+(f-\tau)v_\beta\big)/s$. So if $f,g\ge\tau$, then $q_1'=-\big((g-\tau)\sin\alpha+(f-\tau)\cos t\big)/s\le0$, which is (WI). By \Cref{thm:injU} the derivative is strictly negative at every interior time. Thus $q_1$ is strictly decreasing and the corner path is injective.
\end{remark}

\chapter{The One-Phase Regime}\label{sec:onephase}
When the corner moves from right to left, the signed area beneath its path gives a lower bound for the area of the niche. Subtracting this signed area from the cap area gives a quadratic upper bound for the sofa. Which cap maximizes this bound? When does its niche have exactly the area beneath the path?

The same argument answers the first question for both full and partial turns. Completing two squares in support coordinates reduces the problem to finding a stationary cap. The second question leads to the first change of shape. For a full turn the bound is attained up to $\varphi^*$, the angle at which an inner wall first begins to cut beyond the corner path.

\section{Results}
\begin{definition}
For $0<\omega\le\theta\le\pi/2$, an $\omega$-cap $K$ satisfies the \emph{weak injectivity condition} (WI) if $t\mapsto q_K(t)\cdot(1,0)$ is nonincreasing on $[0,\omega]$. Define the quadratic functional
\[
 \Q(K)=|K|-\J(q_K),\qquad
 \J(q)=\frac12\int_0^\omega q(t)\x q'(t)\,dt .
\]
The integral is the signed area obtained by closing the path with segments to the origin. These segments contribute zero.
\end{definition}
Since $q_K$ is Lipschitz, it suffices for (WI) that $q_1'\le0$ almost everywhere. By \Cref{lem:corners} this follows if the arms have length at least $\tau$ almost everywhere, as they do for balanced maximum caps by \Cref{thm:injU}. Recall that for $0<\theta<\pi/2$,
\[
 A_1(\theta)=\frac{e^{\theta\cot\theta}-s^2}{sc^2}-\frac\theta c .
\]

\begin{theorem}[Conditional upper bound]\label{thm:main}
Let $\theta\in(0,\pi/2)$.
\begin{enumerate}[label=(\alph*)]
\item For every $\theta$-cap $K$, $\Q(K)\le A_1(\theta)$, with equality for an explicit cap $K_\theta$ (Section~\ref{sec:stationary}).
\item Every $\theta$-cap $K$ satisfying (WI) has $\A(K)\le\Q(K)$.
\end{enumerate}
Hence every monotone sofa rotating by $\theta$ whose cap satisfies (WI) has area $\le A_1(\theta)$.
\end{theorem}

\begin{theorem}[Tightness]\label{thm:tight}
Let $\varphi^*$ be the critical angle of \Cref{lem:phistar}. For $0<\theta\le\varphi^*$ the set $S_\theta=K_\theta\setminus\N(K_\theta)$ is a moving sofa of area exactly $A_1(\theta)$, and its cap satisfies (WI). For $\varphi^*<\theta<\pi/2$, $K_\theta$ still contains its niche, but the inner walls cut away additional area beyond the corner path, so $\A(K_\theta)<A_1(\theta)$.
\end{theorem}

\begin{remark}
As $\theta\to\pi/2^-$, $A_1(\theta)\to1+\pi^2/8=2.2337\ldots$. For $\theta>\varphi^*$ the bound of Theorem~\ref{thm:main} is still valid but not sharp; at the right angle its limit exceeds Gerver's constant $2.2195\ldots$.
\end{remark}

\section{Bounding the area by the signed area}
We first prove part~(b): when the corner moves from right to left, the region beneath its path lies in the niche.

\begin{lemma}[Area above the floor of the fan]\label{lem:fan-slices}
For $0<\omega\le\theta<\pi/2$, every $\omega$-cap satisfying \textup{(WI)} has $\J(q_K)\le|\N(K)|$. In particular $\A(K)\le\Q(K)$. For $\omega=\theta$ this is \Cref{thm:main}(b).
\end{lemma}
\begin{proof}
Put $\varepsilon=\theta-\omega$. At abscissa $x$ the fan starts at height $L(x)=\max(0,-x\tan\varepsilon)$. Write $q=q_K$, $x_0=q_1(0)$ and $x_1=q_1(\omega)\le x_0$. For $x\in[x_1,x_0]$ let $Y(x)=\max\{q_2(t):q_1(t)=x\}$. Since $q_1$ is nonincreasing, different heights at the same abscissa require a nontrivial interval of constancy of $q_1$. There are only countably many maximal intervals of constancy of positive length. Thus monotone substitution gives $-\int q_2\,dq_1=\int_{x_1}^{x_0}Y(x)\,dx$.

The path starts on $y=0$ and ends on $y=-x\tan\varepsilon$. Integration by parts gives
\[
 \J(q)=\int_{x_1}^{x_0}Y(x)\,dx-\tfrac12 x_1^2\tan\varepsilon
 \le\int_{x_1}^{x_0}(Y(x)-L(x))^+\,dx ,
\]
since the area under $L$ on this interval is at most $\tfrac12(x_1^-)^2\tan\varepsilon$. For $x_1<x<x_0$ every open slice counted on the right lies in the fan directly below an apex at an interior time, hence in its open wedge. Integration proves the claim.
\end{proof}

\section{Concavity in the support data}\label{sec:op-support}
For part~(a) we write $\Q$ as a quadratic function of the support data and show that its quadratic part is minus a sum of two squares. A stationary cap is then a maximizer, and the squares measure the distance from it.

For an $\omega$-cap $K$ write $a=h_K\circ\alpha$, $b=h_K\circ\beta$ on $[0,\omega]$, so that $a(\omega)=b(0)=1$; $a,b$ are Lipschitz (\Cref{z:cor:dh}). For pairs $(a,b)$ of $C^2$ functions define the \emph{contact curves}, \emph{outer corner} and \emph{arm lengths}
\[ c_\alpha=a\,u_\alpha+a'v_\alpha,\quad c_\beta=b\,u_\beta+b'v_\beta,\quad y=\frac{b\,v_\alpha-a\,v_\beta}{s}, \]
\[ f=(y-c_\alpha)\cdot v_\alpha=\frac{b-ca}{s}-a',\qquad g=(c_\beta-y)\cdot v_\beta=b'+\frac{a-cb}{s}, \]
so that $y=c_\alpha+f v_\alpha=c_\beta-g v_\beta$, $c_\alpha'=(a+a'')v_\alpha$, $c_\beta'=(b+b'')v_\beta$, and
\begin{equation}\label{eq:yprime}
 y'=\frac{g\,v_\alpha+f\,v_\beta}{s},\qquad y'\cdot u_\alpha=-f,\quad y'\cdot u_\beta=g.
\end{equation}

We will use the following identities to convert between the two wall frames.
\begin{gather}\label{u2:eq:ip}
u_\beta=c\,u_\alpha+s\,v_\alpha,\qquad v_\beta=c\,v_\alpha-s\,u_\alpha,\qquad p\x v_\psi=p\cdot u_\psi,\\
X\x Y=\frac{(X\cdot u_\alpha)(Y\cdot u_\beta)-(X\cdot u_\beta)(Y\cdot u_\alpha)}{s}.\notag
\end{gather}
By \Cref{z:lem:corners0} the inner corner of an $\omega$-cap is
\begin{equation}\label{u2:eq:q}
\begin{aligned}
 q_K&=(a-1)u_\alpha+\kappa_\alpha v_\alpha
     =(b-1)u_\beta+\kappa_\beta v_\beta,\\
 \kappa_\alpha&=\frac{(b-1)-c(a-1)}s,\qquad
 \kappa_\beta=\frac{c(b-1)-(a-1)}s .
\end{aligned}
\end{equation}
This expression uses only the values of $a,b$. Thus $q_K$ is Lipschitz even when the contacts jump.

To compute the cap area we start from the usual support formula \citep[\S5.1]{schneider}
\begin{equation}\label{z:eq:area}
|K|=\frac12\int_{S^1}h_K\,d\sigma_K .
\end{equation}
For a polygon it is the sum of the signed areas of the triangles spanned by the origin and the edges. The general case follows by polygonal approximation, using \ref{z:C1}, \ref{z:C4} and the continuity of area.

\begin{lemma}\label{u2:lem:area}
For every convex body $K$, $|K|=\frac12\int_{S^1}\big(h_K^2-h_K'^2\big)\,d\psi$.
\end{lemma}
\begin{proof}
Let $h'_+(\psi)=v^+_K(\psi)\cdot v_\psi$ be the right derivative of $h=h_K$. By \Cref{z:cor:dh}, $h'_+$ is right-continuous of bounded variation, $dh=h'_+\,d\psi$, and $\sigma_K=h\,d\psi+d h'_+$ on every interval $(a,a+2\pi]$. By \eqref{z:eq:area}, $2|K|=\int h\,d\sigma_K=\int h^2\,d\psi+\int h\,dh'_+$. Apply the scalar product rule of \Cref{z:lem:prod} over a full period. Since $h$ is continuous and both factors are periodic,
\[
 0=\int h\,dh'_++\int h'_+\,dh
   =\int h\,dh'_++\int (h'_+)^2\,d\psi .
\]
\end{proof}

\begin{lemma}[Area in support data]\label{u2:lem:capArea}
Let $K$ be an $\omega$-cap, $0<\omega\le\theta\le\pi/2$, or a grounded cap (\Cref{fw:def:cap}) with $\omega=\theta>\pi/2$. Put $\varepsilon=\theta-\omega$ and $k=\cot\theta$. Then
\[
 |K|=\frac12\int_0^\omega(a^2-a'^2+b^2-b'^2)\,dt
       +\frac k2\big(a(0)^2+b(\omega)^2\big)+\tan\frac{\varepsilon}2 .
\]
\end{lemma}
\begin{proof}
On the two moving arcs of normals, \Cref{u2:lem:area} gives the integral above. In both angle ranges the moving supports and the lower sides of $P$ cut out $K$. On every intervening open arc the contact point is constant by \Cref{lem:normal-gaps}. On each gap $h$ therefore satisfies $h''+h=0$ and its contribution is $-\tfrac12[hh']$.

Each side gap has length $\pi-\theta$ and endpoint values $0,H$ in either order, with $H=a(0)$ or $b(\omega)$. Measured from the zero end its support is $H\sin t/s$, giving $-\tfrac12 H^2\cot(\pi-\theta)=kH^2/2$. If $\varepsilon>0$, the two remaining gaps have length $\varepsilon$. The lower one has support zero, and the upper one has endpoint values $1,1$, hence support $\cos t/\cos(\varepsilon/2)$ measured from its midpoint. This gives the last term.
\end{proof}

Fix $0<\omega\le\theta<\pi/2$ and $\varepsilon=\theta-\omega$. Let $\mathcal D$ be the affine space of Lipschitz pairs $(a,b)$ on $[0,\omega]$ with $a(\omega)=b(0)=1$. Its space of differences $\mathcal D_0$ consists of pairs $L=(x,y)$ with $x(\omega)=y(0)=0$. Here $x$ and $y$ are scalar functions, the changes in $a$ and $b$; in variations the outer corner never appears under the name $y$. Define $q$ by \eqref{u2:eq:q} and put
\begin{equation}\label{u2:eq:Phi}
\begin{aligned}
 \Phi(a,b)={}&\tfrac12\int_0^\omega(a^2-a'^2+b^2-b'^2-q\x q')\,dt\\
 &+\tfrac k2\big(a(0)^2+b(\omega)^2\big)+\tan(\varepsilon/2).
\end{aligned}
\end{equation}
By \Cref{u2:lem:capArea} this is $\Q(K)$ on the support data of $K$.
Since $q$ is affine in the supports, the expansion at $z_0\in\mathcal D$ is exact,
\begin{equation}\label{u2:eq:expand}
 \Phi(z_0+L)=\Phi(z_0)+D\Phi(z_0)[L]+\Phi_2(L).
\end{equation}
To identify the two squares, resolve the displacement of the corner in the $\alpha$ frame. This will absorb the signed area term and leave a single scalar integral for the $\beta$ support. The two linear expressions that result are
\[
 f_L=(y-cx)/s-x',\qquad m_L=y\cot(t+\varepsilon)-y'.
\]
Here $f_L$ is the change in the $\alpha$-arm. In the second expression $\cot(t+\varepsilon)$ is the logarithmic derivative of $\sin(t+\varepsilon)$, which equals $s$ at the final time and has derivative $c$ there. This choice will cancel the endpoint term with coefficient $k=c/s$. Even for $\varepsilon=0$, $y\cot(t+\varepsilon)$ stays bounded since $y(0)=0$.

\begin{lemma}[A square in a rotating frame]\label{lem:frame-square}
Let $u=u_{t+t_0}$, $v=v_{t+t_0}$ and write a Lipschitz displacement as $w=p u+zv$. Almost everywhere,
\begin{equation}\label{u2:eq:pwx}
 p'^2-p^2+w\x w'=(p'-z)^2+(pz)' .
\end{equation}
In particular, if $D$ is a nonzero solution of $D''+D=0$, then between its zeros
\begin{equation}\label{eq:line-square}
 p'^2-p^2=\left(p'-\frac{D'}D p\right)^2+
             \left(\frac{D'}D p^2\right)' .
\end{equation}
If $p$ vanishes at a zero of $D$, the boundary term there is zero.
\end{lemma}
\begin{proof}
Since $w'=(p'-z)u+(z'+p)v$, the first identity follows by taking the determinant with $w$. For the second take $w=(p/D)(Du+D'v)$. The vector in parentheses is constant, so $w\x w'=0$. At a common zero, $p=O(D)$ by Lipschitz continuity and the simplicity of the zero.
\end{proof}

\begin{theorem}[Concavity]\label{u2:prop:Q2}\label{thm:concave}
For every $L=(x,y)\in\mathcal D_0$,
\[
 \Phi_2(L)=-\frac12\int_0^\omega\big(f_L^2+m_L^2\big)\,dt .
\]
\end{theorem}
\begin{proof}
The corner displacement is $w=xu_\alpha+zv_\alpha$ with $z=(y-cx)/s$. By \Cref{u2:lem:capArea}, minus twice the quadratic part is
\[
 \int_0^\omega\big(x'^2-x^2+w\x w'\big)+
 \int_0^\omega(y'^2-y^2)-k\big(x(0)^2+y(\omega)^2\big).
\]
Use \eqref{u2:eq:pwx} on the first integral and \eqref{eq:line-square} with $D=\sin(t+\varepsilon)$ on the second. The squares are the stated ones. The boundary terms are
\[
 [xz]_0^\omega=kx(0)^2,\qquad
 [y^2\cot(t+\varepsilon)]_0^\omega=ky(\omega)^2 ,
\]
which cancel the two side gaps. This argument includes $\varepsilon=0$.
\end{proof}

\section{The stationary cap and its value}\label{sec:stationary}
We first derive the equations for the two arcs. For smooth support data write $\rho_\alpha=a+a''$, $\rho_\beta=b+b''$. Vary the data by $L=(x,y)\in\mathcal D_0$, and let $w$ be the corner displacement, with $w\cdot u_\alpha=x$ and $w\cdot u_\beta=y$. Integration by parts in \eqref{u2:eq:Phi} gives
\begin{equation}\label{eq:one-variation}
\begin{aligned}
 D\Phi[L]&=\int_0^\omega(\rho_\alpha x+\rho_\beta y-w\x q')\,dt-\tfrac12[q\x w]_0^\omega\\
 &\quad+x(0)(a'(0)+ka(0))+y(\omega)(kb(\omega)-b'(\omega)).
\end{aligned}
\end{equation}
The determinant at each endpoint vanishes because $q$ and $w$ are both parallel to the corresponding floor. In the integral, $q'\cdot u_\alpha=\tau-f$ and $q'\cdot u_\beta=g-\tau$ by \eqref{eq:yprime}. Thus \eqref{u2:eq:ip} gives
\[
 w\x q'=\frac{g-\tau}{s}x+\frac{f-\tau}{s}y .
\]
At a stationary point the coefficients of the interior variations vanish, so
\[
 \rho_\alpha=(g-\tau)/s,\qquad \rho_\beta=(f-\tau)/s .
\]
The boundary terms have a geometric meaning as well. Since $b(0)=a(\omega)=1$, the arm formulas give
\[
 a'(0)+ka(0)=1/s-f(0),\qquad
 kb(\omega)-b'(\omega)=1/s-g(\omega).
\]
Each arm must therefore have length $1/s$ at its prescribed end. This is exactly the distance along the outer wall from the corner to the corresponding floor.

Substituting the radii in \Cref{lem:fprime} now cancels the opposite arm in each equation. The system decouples into
\[
 f'=kf+\tau/s,\qquad g'=-kg-\tau/s .
\]
The solution is $f(t)=f_\theta(t)$ and $g(t)=f_\theta(\omega-t)$, where
\[
 f_\theta(t)=\frac{e^{kt}-1+c}{sc},\qquad
 f_\theta(t)-\tau=\frac{e^{kt}-s^2}{sc}>0 .
\]
Write $g_\theta(t)=f_\theta(\theta-t)$ for a full turn. We still have to realize these data by a convex cap. Subtracting the common end value $1/s$ from each arm lets us reconstruct the outer corner relative to a single fixed point.

\begin{proposition}[Stationary cap]\label{prop:Ktheta}
Put $Z=(\tan(\varepsilon/2),1)$ for $\varepsilon>0$ and $Z=(1/s-f_\theta(\theta),1)$ for $\varepsilon=0$. The outer corner
\begin{equation}\label{eq:one-fixed-point}
 y=Z+(f-1/s)v_\alpha-(g-1/s)v_\beta
\end{equation}
defines an $\omega$-cap $K_{\theta,\omega}$ with arms $f,g$, radii $\rho_\alpha=(g-\tau)/s$, $\rho_\beta=(f-\tau)/s$ and no end edges. The two upper segments meet at $Z$ and each has length $1/s$. For a full turn they form a single top edge of length $2/s$, and $K_\theta:=K_{\theta,\theta}$ has $y(0)=(0,1)$ and $c_\alpha(0)=(c/s,0)$.
\end{proposition}
\begin{proof}
The identities $(f-1/s)'=k(f-1/s)+1/s^2$ and $kv_\alpha-u_\alpha=v_\beta/s$ give
\[
 \big((f-1/s)v_\alpha\big)'=(f-1/s)v_\beta/s+v_\alpha/s^2 .
\]
Adding the reflected identity for $-(g-1/s)v_\beta$ yields $y'=(gv_\alpha+fv_\beta)/s$. Hence $c_\alpha'=\rho_\alpha v_\alpha$ and $c_\beta'=\rho_\beta v_\beta$ as above, with both radii positive since $f,g\ge1/s>\tau$.

At the start,
\[
 c_\beta(0)=Z+v_{\beta(0)}/s,\qquad
 c_\alpha(0)=(Z_1+g(0)-\tau,0).
\]
Reflection in the angle bisector through $Z$ exchanges the contacts at $t$ and $\omega-t$. For a full turn this is reflection in $x=Z_1$. Thus $c_\alpha(\omega)=Z-v_{\alpha(\omega)}/s$, and $c_\beta(\omega)$ lies on the other floor.

Join the two upper contacts through $Z$. For a partial turn, join the two lower contacts through the origin, which lies to the left of $c_\alpha(0)$ since $Z_1+g(0)-\tau>0$. For a full turn, join them by the bottom segment of half-length $g(0)-\tau>0$. In both cases the positive radii and the order of the joining segments make the tangent turn monotonically through $2\pi$. The curve therefore bounds a convex body. Its surface area measure is supported on the two arcs of normals and the fixed normals of $P$, giving the cap condition by \Cref{lem:normal-gaps}. The two moving supporting lines meet at $y$ by the contact formulas.
\end{proof}

\begin{proposition}[Stationarity]\label{u2:prop:DPhi}\label{prop:stationary}
For every $L\in\mathcal D_0$, the support data $(a_*,b_*)$ of $K_{\theta,\omega}$ satisfy $D\Phi(a_*,b_*)[L]=0$.
\end{proposition}
\begin{proof}
By \Cref{prop:Ktheta} the moving arcs have the two required radii and the end contacts lie on the lower lines. These are exactly the interior and boundary conditions that make \eqref{eq:one-variation} vanish.
\end{proof}

\begin{proposition}[Value]\label{prop:value}
For $0<\omega\le\theta<\pi/2$,
\[
 \Q(K_{\theta,\omega})=\frac1s+\int_0^\omega\frac{f_\theta(t)-\tau}{s}\,dt
 =\frac1s+\frac{e^{k\omega}-1}{sc^2}-\frac\omega c .
\]
In particular $\Q(K_\theta)=A_1(\theta)$.
\end{proposition}
\begin{proof}
In $2|K|=\int h\,d\sigma$ the fixed sides contribute $2/s$ by \Cref{prop:Ktheta}. On the moving arcs subtract
\[
 q\x q'=(a_*-1)\rho_\alpha+(b_*-1)\rho_\beta
\]
from $a_*\rho_\alpha+b_*\rho_\beta$. The two remaining radii have equal integrals by reflection. Integrating $f_\theta-\tau=(e^{kt}-s^2)/(sc)$ gives the formula.
\end{proof}

The two squares determine the displacement up to translation. Later we will exchange the roles of the walls partway through the turn, so we prove the rigidity assertion with an arbitrary split point.

\begin{lemma}[Rigidity from one split]\label{un:lem:squares}
Let $0<\theta<\pi$, $0\le t_0\le m\le t_1\le\theta$, with $t_0<t_1$. Write a Lipschitz displacement $w$ on $[t_0,t_1]$ in terms of its two projections $x=w\cdot u_\alpha$, $y=w\cdot u_\beta$. Suppose $w_2(m)=0$ and, almost everywhere,
\[
 \begin{array}{lll}
 y'-y\cot t=0,& x'=(y-cx)/s & (t_0<t<m),\\
 x'+x\cot(\theta-t)=0,& y'=(cy-x)/s & (m<t<t_1).
 \end{array}
\]
Then $w$ is a constant horizontal vector.
\end{lemma}
\begin{proof}
Subtract $w(m)=(v,0)$. Its projections $v\sin(\theta-t),-v\sin t$ satisfy all four equations. On the left, $y/\sin t$ is constant, hence zero by its value at $m$ if the interval is nonempty. Then $x'+kx=0$ with zero terminal value. On the right $x/\sin(\theta-t)$ is constant and zero, and $y'-ky=0$ with zero initial value. Both projections therefore vanish everywhere.
\end{proof}

\begin{theorem}[Exact one-phase identity and its equality case]\label{u2:lemA}
Let $0<\omega\le\theta<\pi/2$.
\begin{enumerate}[label=\textup{(\alph*)}]
\item For every $\omega$-cap $K$, with $L=(a-a_*,b-b_*)$,
\[
 \Q(K)=\Q(K_{\theta,\omega})-\tfrac12\int_0^\omega(f_L^2+m_L^2)\,dt .
\]
\item For $\omega=\theta$, equality with $A_1(\theta)$ holds exactly for the horizontal translates of $K_\theta$. For $\omega<\theta$, only $K_{\theta,\omega}$ attains the upper bound.
\end{enumerate}
\end{theorem}
\begin{proof}
(a) Apply \eqref{u2:eq:expand} at the stationary cap and use \Cref{thm:concave,prop:stationary,prop:value}. For $\omega=\theta$ this proves \Cref{thm:main}(a).

(b) Equality forces $m_L=f_L=0$ almost everywhere. For a partial turn $y/\sin(t+\varepsilon)$ is constant and $y(0)=0$ forces it to vanish. Then $x'+kx=0$ with $x(\omega)=0$, so $L=0$. For a full turn let $w\cdot u_\alpha=x$, $w\cdot u_\beta=y$. Since $w_2(\theta)=x(\theta)=0$, \Cref{un:lem:squares} with $t_0=0$ and $m=t_1=\theta$ makes $w$ a constant horizontal vector. Conversely such a translation makes both squares zero. In each case the supports determine the cap by \Cref{z:def:cap}.
\end{proof}

\begin{remark}\label{u2:rem:A}
\begin{enumerate}[label=(\roman*)]
\item For a full turn the defect is an $H^1$-type seminorm squared on the support data, with kernel exactly the horizontal translations. Lipschitz regularity suffices throughout.
\item For a full turn the two squares measure changes in lengths along the outer walls. On the $\alpha$-wall we measure from the contact to the outer corner. On the $\beta$-wall we measure from the contact to the floor, since the floor intersection has tangential coordinate $b(t)\cot t$. The same identity \eqref{u2:eq:pwx} will allow us to change walls at any point of the core in \Cref{u2:prop:sos}.
\end{enumerate}
\end{remark}

\section{When the one-phase bound is attained}\label{sec:op-attained}
The bound $\A(K_\theta)\le A_1(\theta)$ is attained exactly when the wedges remove the region below the corner path and nothing more. Two things could go wrong: the corner path could leave the cap, or a wedge could reach above the path. \Cref{lem:inK} rules out the first at every acute angle, and \Cref{lem:G} rules out the second exactly up to $\varphi^*$.

From now on $0<\omega=\theta<\pi/2$. Write $(a_\theta,b_\theta)$ for the support data of $K_\theta$ and put $q=q_{K_\theta}$, $F=f_\theta-\tau$, $G=g_\theta-\tau$ ($G(t)=F(\theta-t)$). In this section and the next, $F$ and $G$ are not divided by $s$, unlike in \Cref{z:sec:Q,sec:fivephase}. By \Cref{lem:corners} we have
\begin{equation}\label{eq:qprime}
\begin{gathered}
 q'=\frac{G\,v_\alpha+F\,v_\beta}{s},\\
 q'_1=-\frac{G\sin\alpha+F\cos t}{s}<0,\qquad
 q'_2=\frac{G(t)\sin(\theta-t)-F(t)\sin t}{s}.
\end{gathered}
\end{equation}
Thus $q$ moves strictly to the left throughout the acute range. It starts at $(-\tau,0)$ and ends on the floor.

Two elementary observations about rotating lines will also apply to the five-phase sofas, on both sides of the right angle.

\begin{lemma}[Projection onto a moving wall]\label{lem:wall-projection}
Let $0<\theta<\pi$ and $0\le t\le a<b\le\theta$. Let $q$ be continuous on $[a,b]$ and differentiable on $(a,b)$. Suppose that on $(a,b)$ the velocity of $q$ is a positive multiple of $Gv_\alpha+Fv_\beta$, with $F,G>0$ and $F/G$ nondecreasing. The minimum of $q(x)\cdot u_{\beta(t)}$ on $[a,b]$ occurs only at the ends.
\end{lemma}
\begin{proof}
For $a<x<b$ the derivative has the sign of
\[
 \frac{\sin(\theta-x+t)}{\sin(x-t)}-\frac{F(x)}{G(x)}
 =s\cot(x-t)-c-\frac{F(x)}{G(x)} .
\]
This is strictly decreasing, so the only possible interior turning point is a maximum.
\end{proof}

\begin{lemma}[Clearance between two contacts]\label{lem:clearance-moment}
Let $0<b-a<\pi$, $H\in C^2([a,b])$, $H(a)=H(b)=0$ and $H''+H=r$ with $r$ continuous and strictly decreasing. If $H'(a)\ge0$, then $H>0$ on $(a,b)$ and $H'(b)<0$. If $H'(a)=0$, then $r(a)>0>r(b)$ and, for $b-a\le\pi/2$,
\[
 0<-H'(b)\le -r(b)\sin(b-a).
\]
\end{lemma}
\begin{proof}
Divide by the solution of the homogeneous equation that vanishes at the first contact. With $N(t)=\int_a^t r(x)\sin(x-a)\,dx$,
\[
 \left(\frac{H(t)}{\sin(t-a)}\right)'
 =\frac{N(t)}{\sin^2(t-a)} .
\]
Since $N'(t)=r(t)\sin(t-a)$ and $r$ decreases strictly, $N$ increases while $r>0$ and decreases strictly afterwards. So $N$ starts at zero and changes sign at most once, from positive to negative. The quotient starts at $H'(a)\ge0$ and ends at zero. If $N(b)\ge0$, then $N>0$ on $(a,b)$, and the quotient would increase strictly from a nonnegative value to zero. Hence $N(b)<0$. In either case the quotient is strictly positive on $(a,b)$, and $H'(b)=N(b)/\sin(b-a)<0$. When $H'(a)=0$, the identity
\[
 H(t)=\int_a^t r(x)\sin(t-x)\,dx
\]
at $t=b$ forces both signs of $r$. Differentiating gives the bound since $\cos(b-x)\ge0$ for $b-a\le\pi/2$.
\end{proof}

\begin{lemma}[Inner walls do not re-enter]\label{lem:G}
Put $E=e^{\theta\cot\theta}$. For $0\le t\le t'\le\theta$ let $\Gamma(t,t')=(q(t')-q(t))\cdot u_{\beta(t)}$. Then $\Gamma\ge0$ throughout this triangle if and only if $E\ge1+2c-c^2$. Otherwise $\Gamma(t,\theta)<0$ for all sufficiently small $t>0$. In either case $q_2(t')=\Gamma(0,t')\ge0$.
\end{lemma}
\begin{proof}
By \eqref{eq:qprime} and \Cref{lem:wall-projection}, it suffices to test $t'=t$ and $t'=\theta$. The first value is zero. Write $H(t)=\Gamma(t,\theta)$. Both endpoints of $q$ lie on the floor, so $H(0)=H(\theta)=0$, which also settles $t=0$.

The initial slope is a difference of horizontal lengths. Indeed $H(t)=q(\theta)\cdot u_{\beta(t)}+1-b_\theta(t)$, so $H'(0)=c_\beta(0)_1-q_1(\theta)$. Since $c_\alpha(\theta)_1=q_1(\theta)+F(\theta)$ and the top edge has length $2/s$ by \Cref{prop:Ktheta},
\[
 H'(0)=F(\theta)-\frac2s=\frac{E-(1+2c-c^2)}{sc}.
\]
Now $H''+H=1-\rho_\beta=1-F/s$ is strictly decreasing. Thus \Cref{lem:clearance-moment} gives clearance whenever the slope is nonnegative. A negative slope gives immediate re-entry.
\end{proof}

\begin{lemma}[The core stays inside the cap]\label{lem:inK}
For $\theta\in(0,\pi/2)$, the path lies in $K_\theta$, strictly in its interior for $0<t<\theta$. Its maximum height satisfies
\[
 \max_t q_2(t)=1-\frac{1+c-e^{(\theta/2)\cot\theta}}{c\cos(\theta/2)}\le\frac\pi4.
\]
\end{lemma}
\begin{proof}
By \eqref{eq:qprime} $q_2'$ is strictly decreasing and antisymmetric about $\theta/2$, so $\max q_2=q_2(\theta/2)$ and $q_2>0$ in the interior of the turn. At $b=\theta/2$ the arms agree, so \eqref{eq:one-fixed-point} gives the height directly. With $Z_*=(e^{kb}-1)/c$,
\[
 q_2(b)=1+2(f_\theta(b)-1/s)\sin b-\sec b
       =1-\frac{1-Z_*}{\cos b}.
\]
We need the clearance $1-q_2(b)$ also for the five-phase perturbation in \Cref{prop:q2}. To bound it uniformly, integrate the chord bound for the exponential on $[0,x]$. This gives
\[
 \frac{e^x-1}{x}\le\frac{1+e^x}{2},
 \qquad e^x-1\le\frac{x}{1-x/2}\quad(0<x<2).
\]
With $x=kb=c/(2M(c))$ and $M(c)=s/\theta$ as in \Cref{lem:projected-arc}, we have $x<1/2$ since $\theta c<s$, and we obtain
\[
 Z_*\le\frac1{2M(c)-c/2}\le\frac\pi4 .
\]
Indeed the denominator is concave with endpoint values $4/\pi$ and $3/2$. Hence $1-q_2(b)\ge 1-Z_*\ge1-\pi/4$, including the limit at a right angle.

\emph{Containment.} For the $\alpha$-wall at time $t+r$ let $\Pi(t,t+r)=a(t+r)-q(t)\cdot u_{\alpha(t+r)}$. Because $a''+a=\rho_\alpha$ and $c_\alpha(t)-q(t)=u_{\alpha(t)}-F(t)v_{\alpha(t)}$,
\[
 \Pi(t,t+r)=\cos r-F(t)\sin r+\int_0^r\rho_\alpha(t+x)\sin(r-x)\,dx .
\]
The integral is nonnegative in either direction. For $r\le0$ this gives $\Pi\ge\cos\theta>0$. For $r\ge0$ and fixed $r$, the whole expression decreases with $t$ since $F$ increases and $\rho_\alpha=G/s$ decreases. Thus
\[
 \Pi(t,t+r)\ge\Pi(\theta-r,\theta)=1-q_2(\theta-r)>0 .
\]
Reflection treats the other wall. Together with $q_2\ge0$ this gives containment, strict off the floor.
\end{proof}

The next lemma identifies a niche from its boundary. If the wedges sweep up to an arc and never beyond it, the niche is the region under the arc.

\begin{lemma}[The region swept by the wedges]\label{lem:swept-slices}
Let $0<\theta<\pi$ and let $q:[0,\theta]\to\R^2$ be a continuous path starting and ending on the floor. Suppose its height rises strictly to $H>0$ and then falls strictly. Let $\Sigma$ be a simple arc between two distinct floor points whose height also rises strictly to $H$ and then falls strictly. Suppose $\Sigma$ misses every open wedge $W(t)$ with apex $q(t)$, and each point of $\Sigma$ at height strictly between $0$ and $H$ lies on the boundary of some $W(t)$, $0<t<\theta$. Then the union of $W(t)$ over $0<t<\theta$ meets the closed upper half-plane in the interior of the curve formed by $\Sigma$ and its base, together with the open base.
\end{lemma}
\begin{proof}
Fix $0\le y<H$. The times with $q_2(t)>y$ form a nonempty open interval. By \Cref{lem:wedge} the corresponding horizontal slices are
\[
 \big(q_1(t)-(q_2(t)-y)\cot t,\quad q_1(t)+(q_2(t)-y)\cot(\theta-t)\big).
\]
Their width is positive because $\cot t+\cot(\theta-t)=s/(\sin t\sin(\theta-t))>0$, even if one cotangent is negative. Their endpoints vary continuously, so neighboring slices overlap and their union $I_y$ is an open interval. No wedge reaches height $H$.

For $0<y<H$ the two points of $\Sigma$ at height $y$ are excluded from $I_y$, but both belong to its closure. Indeed a point on a boundary ray below the apex is an endpoint of a slice. At an apex, take limits from nearby times with higher apices. Thus these two points are exactly the ends of $I_y$.

At the floor we must allow for slices that move sideways as the height changes. Set $C=\max(0,-\cot\theta)$. Since both cotangents are at least $-C$, the displayed formula gives $I_y\subset I_0+[-Cy,Cy]$. As $y$ decreases to zero the two ends on $\Sigma$ tend to the ends of the base, so these lie in $\overline{I_0}$ and again are excluded from $I_0$.
\end{proof}

\begin{proof}[Proof of Theorem~\ref{thm:tight}]
By \Cref{lem:G,lem:inK} the whole path belongs to $K_\theta$ at every acute angle. Thus $\N(K_\theta)\subseteq K_\theta$ by \Cref{prop:iff}. By \eqref{eq:qprime}, $q_1$ decreases strictly, so the cap satisfies (WI). By the proof of \Cref{lem:inK}, $q_2$ rises strictly to its midpoint maximum and then falls strictly. Let $D$ be the region strictly between the graph of $q$ and the floor. The computation in the proof of \Cref{lem:fan-slices}, with $\varepsilon=0$ and a single height over each abscissa, gives $|D|=\J(q)$. Also $D\subseteq\N(K_\theta)$ by the downward direction in \Cref{lem:wedge}.

For $\theta\le\varphi^*$, \Cref{lem:phistar,lem:G} and reflection show that every open wedge misses the graph. Each graph point is itself an apex. Hence \Cref{lem:swept-slices} gives exactly $D$ together with the open base. By \Cref{z:thm:R1}, $S_\theta$ is a moving sofa, with area $|K_\theta|-\J(q)=A_1(\theta)$.

For $\theta>\varphi^*$, \Cref{lem:phistar,lem:G} put $q(\theta)$ strictly below the $\beta$-wall for small $t>0$. It is strictly below the $\alpha$-wall as well, since at $t=0$ its signed projection is $s(q_1(\theta)-q_1(0))<0$. Thus an open wedge contains a neighborhood of the left endpoint of the graph. Its part above the floor and to the left of that endpoint has positive area outside $D$. Hence $\A(K_\theta)<\Q(K_\theta)=A_1(\theta)$.
\end{proof}

\section{The critical angle}
It remains to locate $\varphi^*$: the initial clearance slope in \Cref{lem:G} changes sign exactly once.

\begin{lemma}\label{lem:phistar}
$\zeta(\theta)=\theta\cot\theta-\ln(1+2\cos\theta-\cos^2\theta)$ has exactly one zero $\varphi^*$ in $(0,\pi/2)$, with $\zeta>0$ on $(0,\varphi^*)$ and $\zeta<0$ on $(\varphi^*,\pi/2)$. Numerically $\varphi^*=68.908\ldots^\circ$ (by bisection).
\end{lemma}
\begin{proof}
Scale the initial clearance slope in \Cref{lem:G} by $s$. It becomes $D(\theta)-2$, with
\[
 D(\theta)=sF(\theta)=c+\frac{e^w-1}{c},\qquad w=\theta\cot\theta\in(0,1).
\]
This difference has the sign of $\zeta$. We show that $D$ decreases strictly from $e$ to $\pi/2$.

Write $\Ex(w)=(e^w-1)/w=\int_0^1e^{wt}\,dt$. Differentiating $D$ using $s^2w'=sc-\theta$ and $w^2\Ex'(w)=1+(w-1)e^w$ gives
\begin{equation}\label{eq:end-arm-derivative}
 sD'(\theta)=c^2-(\theta/s)^2\Ex'(w).
\end{equation}
Since $e^{-(1-w)t}\ge1-(1-w)t\ge w$ for $0\le t\le1$,
\[
 \Ex'(w)=\int_0^1 te^t e^{-(1-w)t}\,dt\ge w\int_0^1 te^t\,dt=w .
\]
Now $\theta/s>1$ and $w>c>c^2$, so $D'<0$. The endpoint limits follow from $D=c+(\theta/s)\Ex(w)$. In particular the crossing is simple.
\end{proof}

\chapter{The Core-Plus-Tails Functional}\label{z:sec:Q}
The one-phase bound subtracts from the cap area only the signed area beneath the corner path. Once an inner wall touches the sofa along a tail, the corner path alone misses part of the niche. We retain the corner path between two cuts and use the walls to bound the loss at either end. This gives Baek's core-plus-tails functional $\Q_\theta$ at angle $\theta$.

There are two separate claims to prove. The geometric claim is $\A\le\Q_\theta$ under the hypotheses of \Cref{z:sec:Qdef}. The variational claim is that $\Q_\theta$ is concave on the domain of triples in \Cref{z:sec:L}. We prove the second claim by writing the negative second derivative along each segment as a sum of squares (\Cref{u2:prop:sos}). The identity holds for every $0<\theta<\pi$. For obtuse angles we will combine it with a separate estimate for the area lost to the niche. The equality case of the identity will determine the cap up to horizontal translation in both ranges (\Cref{un:cor:rigid}).

For the geometric comparison in this chapter $0<\omega=\theta\le\pi/2$. So $P=\{0\le y\le1\}$, $\Fan=\{y\ge0\}$, $J=[\alpha(0),\beta(\theta)]=[\frac\pi2-\theta,\frac\pi2+\theta]$, and the surface area measure of a $\theta$-cap is concentrated on $N=J\cup\{3\pi/2\}$ (Lemma~\ref{z:lem:capfacts}). We fix $\varphi\in(0,\theta/2)$ and put $\chi=\theta-\varphi$, so that $\varphi<\theta-\varphi$ and
\[ u_{\alpha(\varphi)}=(\sin\chi,\cos\chi),\qquad u_{\beta(\theta-\varphi)}=(-\sin\chi,\cos\chi). \]

The two tails will be arcs of auxiliary convex bodies $B,D$ cut out by inner walls. We treat them as independent variables because intersecting moving half-planes need not commute with Minkowski addition. We first develop the formulas for varying a body and for varying just one of its arcs.

\section{Convex domains and quadratic functionals}\label{z:sec:domain}
We will test concavity along Minkowski segments between bodies. This section sets up the language. We identify a convex body with its support function in $C(S^1)$. Under this identification the Minkowski combination $(1-\lambda)K+\lambda L$ has support $(1-\lambda)h_K+\lambda h_L$ \citep[Thm.~1.7.5]{schneider}. We call a family closed under such combinations a \emph{convex domain}. A map preserving these combinations is affine. We say a functional is quadratic if its restriction to each segment is a polynomial of degree at most two.

For a functional $f$ on a convex domain let $Df(x;y)$ denote the right derivative of $f((1-\lambda)x+\lambda y)$ at $\lambda=0$.

\begin{lemma}\label{z:lem:quad}
A concave quadratic $f$ attains its maximum at $x$ if and only if $Df(x;y)\le0$ for every $y$ in its domain.
\end{lemma}
\begin{proof}
The derivative at a maximum is nonpositive in every feasible direction. Conversely, concavity on the segment from $x$ to $y$ gives $f(y)-f(x)\le Df(x;y)$.
\end{proof}

\begin{lemma}\label{z:lem:minklin}
Under Minkowski combinations of $K$, the support function $h_K$, the face endpoints $v^\pm_K(\varphi)$ at each fixed normal and the measure $\sigma_K$ vary affinely. For caps the same holds for $a,b,y_K,q_K$, the contacts $c^\pm_\alpha,c^\pm_\beta$ and the arms $f^\pm,g^\pm$.
\end{lemma}
\begin{proof}
The support function is affine by the identification above. Faces add under Minkowski sums, $e_{K+L}(\varphi)=e_K(\varphi)+e_L(\varphi)$ \citep[Thm.~1.7.5]{schneider}, and scale under dilations. The endpoints of a sum of two parallel segments (or points) are the sums of the corresponding endpoints. This gives $v^\pm_K(\varphi)$. For the measure, \Cref{z:prop:dv} gives $\sigma_K=v_\varphi\cdot dv^+_K(\varphi)$ on every interval $(a,a+2\pi]$, and $dv^+_K$ is linear in $v^+_K$. The rest follows from Lemma~\ref{z:lem:corners0} and the definitions of \Cref{sec:ch6}.
\end{proof}

\begin{lemma}\label{z:lem:capconv}
A convex body $K$ is a $\theta$-cap if and only if $K\subseteq P$, $h_K(\pi/2)=1$, $h_K(3\pi/2)=0$ and $\sigma_K(S^1\setminus N)=0$. Consequently the $\theta$-caps form a convex domain.
\end{lemma}
\begin{proof}
The floor and the directions in $J$ leave two gaps of length $\pi-\theta$. With the two prescribed heights the intersection condition of \Cref{lem:normal-gaps} is exactly the cap condition. Every acute or right-angle cap meets the floor by \Cref{z:lem:capfacts}(a).

All four conditions are preserved by Minkowski combinations since $P$ is convex and $h,\sigma$ are affine by \Cref{z:lem:minklin}.
\end{proof}

\section{The curve-area functional}\label{z:sec:J}
The functional $\Q_\theta$ is assembled from signed areas of curves and segments. We collect their basic properties. Let $C^{\rm BV}[a,b]$ be the vector space of continuous maps $\mathbf x:[a,b]\to\R^2$ of bounded variation. The \emph{curve-area functional} is
\[ \J(\mathbf x)=\frac12\int_{(a,b]}\mathbf x(t)\x d\mathbf x(t), \]
where for a measure $\mu=(\mu_1,\mu_2)$ we write $p\x\mu=p_1\mu_2-p_2\mu_1$. This extends the definition for Lipschitz paths in \Cref{sec:onephase}. The integral is quadratic in the path and additive under concatenation. Increasing continuous reparametrizations preserve it, as is seen directly from the Stieltjes sums. Thus $\J(\Gamma)$ is defined for any oriented rectifiable arc. For a closed curve we may change the starting point by interchanging the two pieces at a cut. Translation by $p$ then has no effect either, since $p\x\oint d\mathbf x=0$. For $p,q\in\R^2$ put $\J(p,q)=\frac12\,p\x q$. We use $p\x v_\psi=p\cdot u_\psi$ throughout.

\begin{lemma}\label{z:lem:Jseg}
\begin{enumerate}[label=(\alph*)]
\item The oriented segment from $p$ to $q$ has $\J=\J(p,q)$. If $p,q\in\ell(\psi,h)$ and $q-p=d\,v_\psi$, then $\J(p,q)=hd/2$. Hence $\J(p_1,p_3)=\J(p_1,p_2)+\J(p_2,p_3)$ for collinear $p_1,p_2,p_3$, and $\J(p,q)=0$ if $p$, $q$ and $O$ are collinear.
\item If $p\in\{y=0\}$ and $q\in\{y=1\}$, then $\J(p,q)=p_1/2$. If $p,q\in\{y=1\}$, then $\J(p,q)=(p_1-q_1)/2$.
\end{enumerate}
\end{lemma}
\begin{proof}
(a) With $\mathbf x(t)=p+t(q-p)$, $\J=\frac12\int_0^1\mathbf x\x(q-p)\,dt=\frac12p\x(q-p)=\frac12p\x q$. If $q-p=dv_\psi$, then $p\x q=d\,(p\x v_\psi)=d\,(p\cdot u_\psi)=dh$. Additivity follows since $d$ is additive along the line. (b) is $p\x q=p_1q_2-p_2q_1$.
\end{proof}

We will compare the areas under two graphs with the same endpoints. Integration by parts gives
\[
 \J(\Gamma)=\tfrac12[xy]_{\rm start}^{\rm end}-\int_\Gamma y\,dx .
\]
Thus for graphs traversed from left to right, the signed area of the lower graph minus that of the upper graph is the area between them. Reversing both orientations reverses the sign.

\section{Convex arcs}\label{z:sec:arcs}
For a convex body $K$ and $a<b<a+\pi$ define the \emph{convex arc}
\[ \mathbf u^{a,b}_K=\{v^+_K(a)\}\cup\bigcup_{\psi\in(a,b)}e_K(\psi)\cup\{v^-_K(b)\}. \]

The surface area measure supplies an arc-length parameter even when a whole edge has a single normal. This lets us compute the signed area directly.

\begin{theorem}\label{z:thm:arc}
Let $K$ be a convex body and $a<b<a+\pi$. Then $\mathbf u^{a,b}_K$ is a point or a rectifiable Jordan arc from $v^+_K(a)$ to $v^-_K(b)$, and
\[ \J(\mathbf u^{a,b}_K)=\frac12\int_{(a,b)}h_K\,d\sigma_K=\frac12\int_{(a,b)}v^\pm_K(\psi)\x dv^+_K(\psi). \]
\end{theorem}
\begin{proof}
Put $P=v^+_K(a)$, $Q=v^-_K(b)$ and $\ell=\sigma_K((a,b))$. For $0<r<\ell$ let $\psi(r)$ be the first angle $t$ with $\sigma_K((a,t])\ge r$. Then $\psi$ sends $dr$ to $\sigma_K|_{(a,b)}$, since $\psi(r)\le t$ exactly when $r\le\sigma_K((a,t])$. Set
\[
 X(r)=P+\int_0^r v_{\psi(u)}\,du,\qquad 0\le r\le\ell .
\]
By \Cref{z:prop:dv,z:lem:vertexlim}, $X(\ell)=Q$. For each $a<t<b$, the interval from $\sigma_K((a,t))$ to $\sigma_K((a,t])$ maps onto the face $e_K(t)$, starting at $v^-_K(t)$ and running with velocity $v_t$ if the face has positive length. Thus $X$ traces precisely the arc, including the point case $\ell=0$.

Put $m=(a+b)/2$. Along this curve $X'\cdot v_m=\cos(\psi-m)\ge\cos((b-a)/2)>0$ almost everywhere, so a nonconstant arc is a simple graph in the $v_m$ coordinate. Finally $X(r)\cdot u_{\psi(r)}=h_K(\psi(r))$, whence
\[
 2\J(X)=\int_0^\ell X(r)\x v_{\psi(r)}\,dr
 =\int_{(a,b)}h_K\,d\sigma_K .
\]
The last expression in the statement follows from $dv_K^+=v_\psi\,d\sigma_K$.
\end{proof}

An arc often enters the boundary together with two straight segments on its end lines. Keeping the three pieces together removes all derivatives at the endpoints from the area formula.

\begin{lemma}[An arc with prescribed endpoints]\label{z:lem:bilin}
Let $a<b<a+\pi$, $h=h_K$, and let $Z_a=P$, $Z_b=Q$ lie on the respective support lines. Join $P$ to $v^+_K(a)$, follow $\mathbf u^{a,b}_K$, and join $v^-_K(b)$ to $Q$. The signed area $\J$ of this path is
\begin{equation}\label{eq:joined-arc}
 \mathcal I_{a,b}(h;P,Q)
 =\frac12\int_a^b(h^2-h'^2)\,d\psi
 +\frac12\big[h(\psi)\, Z_\psi\cdot v_\psi\big]_a^b .
\end{equation}
This is a continuous quadratic form in $h\in W^{1,2}(a,b)$ and $P,Q\in\R^2$. For $C^2$ data it also gives the signed area of the curve $hu_\psi+h'v_\psi$ with the same joins, even if $h+h''$ changes sign.

Vary the data affinely, keeping the endpoints on the respective lines. If initially $P=v^+_K(a)$ and $Q=v^-_K(b)$, then
\[
 \dot{\mathcal I}_{a,b}
 =\int_{(a,b)}\dot h\,d\sigma_K+\tfrac12[Z_\psi\x\dot Z_\psi]_a^b .
\]
For the whole body, $\dot{|K|}=\int_{S^1}\dot h\,d\sigma_K$ along a Minkowski segment.
\end{lemma}
\begin{proof}
Write $h'_{\rm in}$ for the right derivative at $a$ and the left derivative at $b$. By \Cref{z:thm:arc,z:cor:dh}, integration by parts on the open interval gives
\[
 2\J(\mathbf u^{a,b}_K)=\int_{(a,b)}h\,d\sigma_K
 =\int_a^b(h^2-h'^2)\,d\psi+[hh'_{\rm in}]_a^b .
\]
Indeed, apply \Cref{z:lem:prod} to $h,h'_+$ on $[a,x]$ and let $x\uparrow b$. The two derivative values are precisely the tangential coordinates of the two contacts. By \Cref{z:lem:Jseg} the joins replace them by $Z_\psi\cdot v_\psi$. Continuity follows from the one-dimensional trace bound. For a smooth signed curve the same computation starts with $(hu_\psi+h'v_\psi)'=(h+h'')v_\psi$.

Differentiate \eqref{eq:joined-arc} and integrate $-h'\dot h'$ by parts. At an initial contact the endpoint expression is
\[
 -h'_{\rm in}\dot h+\tfrac12(\dot h\,Z_\psi+h\,\dot Z_\psi)\cdot v_\psi
 =\tfrac12 Z_\psi\x\dot Z_\psi ,
\]
since $\dot Z_\psi\cdot u_\psi=\dot h$. On the circle, differentiating \Cref{u2:lem:area} and integrating by parts gives the last formula without boundary terms.
\end{proof}

\begin{lemma}\label{z:lem:varJ}
For a continuous curve $\mathbf x$ of bounded variation on $[a,b]$ and an affine variation through such curves,
\[
 \dot{\J}(\mathbf x)=\int_{(a,b]}\dot{\mathbf x}\x d\mathbf x
                    +\tfrac12[\mathbf x\x\dot{\mathbf x}]_a^b .
\]
\end{lemma}
\begin{proof}
Differentiate the two factors in $2\J=\int\mathbf x\x d\mathbf x$ and integrate the second term by parts using \Cref{z:lem:prod}.
\end{proof}

\section{The domain of triples}\label{z:sec:L}
The functional depends on the cap and on two auxiliary bodies $B$ and $D$ that carry the tails. We first cut the cap along two inner walls, then define the admissible triples, and finally show that every cap satisfying our hypotheses gives one (\Cref{z:thm:capext}).

For a $\theta$-cap $K$ and $t\in[0,\theta]$ write
\[ H^{\rm b}_K(t)=\{p\cdot u_{\alpha(t)}\ge a(t)-1\},\qquad H^{\rm d}_K(t)=\{p\cdot u_{\beta(t)}\ge b(t)-1\}, \]
the closed sides of the inner walls facing away from the wedge. So $W_K(t)=\R^2\setminus(H^{\rm b}_K(t)\cup H^{\rm d}_K(t))$. Note that $H^{\rm b}_K(\theta)=H^{\rm d}_K(0)=\Fan$, since $a(\theta)=b(0)=h_K(\pi/2)=1$. Put
\begin{align*}
\breve H^R&=H^{\rm b}_K(\varphi), & b^R_K&=\partial\breve H^R, & W^R_K&=b^R_K\cap\{y=0\},\\
\breve H^L&=H^{\rm d}_K(\theta-\varphi), & d^L_K&=\partial\breve H^L, & Z^L_K&=d^L_K\cap\{y=0\}.
\end{align*}
In the notation of \Cref{sec:mono-contain}, $W^R_K=X_\alpha(\varphi)$ and $Z^L_K=X_\beta(\theta-\varphi)$, with abscissae $(a(\varphi)-1)/\sin\chi$ and $-(b(\theta-\varphi)-1)/\sin\chi$.

\begin{definition}\label{z:def:Ki}
A $\theta$-cap $K$ satisfies the \emph{injectivity condition} if
\begin{enumerate}[label=(I\arabic*)]
\item $\sigma_K$ has no atoms in $[\alpha(0),\pi/2)\cup(\pi/2,\beta(\theta)]$;
\item $f^+(t)>\tau$ and $g^+(t)>\tau$ for $t\in(0,\theta)$.
\end{enumerate}
$\mathcal K^{\rm i}_\theta$ is the set of $\theta$-caps that satisfy the injectivity condition and the \emph{width condition}
\begin{equation*}\tag{W}\label{z:eq:W}
a(\varphi)+b(\theta-\varphi)>2+2\cos\chi .
\end{equation*}
\end{definition}
Under (I1), $f=f^\pm$ and $g=g^\pm$ are continuous on $(0,\theta)$ (Lemma~\ref{z:lem:vertexlim}), and by Lemma~\ref{lem:corners} $q_K$ is Lipschitz on $[0,\theta]$ and $C^1$ on $(0,\theta)$, with
\begin{equation}\label{z:eq:qprime}
q_K'=\frac{(g-\tau)v_\alpha+(f-\tau)v_\beta}{s},\qquad q_K'\cdot u_\alpha=-(f-\tau),\qquad q_K'\cdot u_\beta=g-\tau .
\end{equation}
Thus (I2) makes the two normal velocities strictly negative and strictly positive, respectively. In particular $q_1'<0$. Condition \eqref{z:eq:W} separates the two tail half-planes inside the strip. It replaces Baek's area threshold $|K|\ge2.2$. See \Cref{prop:W} for the area hypothesis that implies \eqref{z:eq:W} at the chosen cut, and \Cref{rem:D} for the margins at the five-phase caps. Balanced maximum caps satisfy (I1) by Proposition~\ref{prop:limit}, and (I2) by \Cref{thm:injU} ($f,g>1/s\ge\tau$ in the open interval).

\begin{lemma}\label{z:lem:Kiconv}
$\mathcal K^{\rm i}_\theta$ is a convex domain.
\end{lemma}
\begin{proof}
By \Cref{z:lem:capconv,z:lem:minklin}, taking Minkowski combinations preserves the cap conditions and the absence of atoms in (I1). The strict affine inequalities in (I2) and \eqref{z:eq:W} are preserved as well.
\end{proof}

\begin{lemma}[The tail half-planes are disjoint]\label{z:lem:D3}
If $K$ satisfies \eqref{z:eq:W}, then $P\cap\breve H^R\cap\breve H^L=\emptyset$. Moreover $(Z^L_K)_1<(W^R_K)_1$.
\end{lemma}
\begin{proof}
At height $y$, $\breve H^R=\{x\ge x_R(y)\}$ with $x_R(y)=(a(\varphi)-1-y\cos\chi)/\sin\chi$, and $\breve H^L=\{x\le x_L(y)\}$ with $x_L(y)=-(b(\theta-\varphi)-1-y\cos\chi)/\sin\chi$. Then
\[ x_R(y)-x_L(y)=\frac{a(\varphi)+b(\theta-\varphi)-2-2y\cos\chi}{\sin\chi}>0\qquad(0\le y\le1) \]
by \eqref{z:eq:W}. At $y=0$ this is the second claim.
\end{proof}

\begin{lemma}[Tail endpoints on the bottom edge]\label{z:lem:D4}
If $K$ satisfies \eqref{z:eq:W}, then $W^R_K$ and $Z^L_K$ lie in the bottom edge $[V_L,V_R]$, and neither is an endpoint.
\end{lemma}
\begin{proof}
By \Cref{lem:wedgeends}, the right cut meets the floor at least $\tan(\chi/2)$ to the left of $V_R$. Reflection gives the same margin at the left end. The two cuts occur in the correct order by \Cref{z:lem:D3}, so
\[
 (V_L)_1<(Z^L_K)_1<(W^R_K)_1<(V_R)_1 .
\]
\end{proof}

\begin{lemma}[Monotonicity on the tails]\label{z:lem:D2}
Let $K$ satisfy the injectivity condition.
\begin{enumerate}[label=(\arabic*)]
\item $t\mapsto q_K(t)\cdot u_{\alpha(\varphi)}$ is strictly decreasing on $[\varphi,\theta]$. For $t\in(\varphi,\theta]$, $q_K(t)\notin\breve H^R$ and $\breve H^R\cap W_K(t)=\breve H^R\setminus H^{\rm b}_K(t)$.
\item $t\mapsto q_K(t)\cdot u_{\beta(\theta-\varphi)}$ is strictly increasing on $[0,\theta-\varphi]$. For $t\in[0,\theta-\varphi)$, $q_K(t)\notin\breve H^L$ and $\breve H^L\cap W_K(t)=\breve H^L\setminus H^{\rm d}_K(t)$.
\end{enumerate}
\end{lemma}
\begin{proof}
(1) By \eqref{z:eq:trig}, $v_{\alpha(t)}\cdot u_{\alpha(\varphi)}=-\sin(t-\varphi)$ and $v_{\beta(t)}\cdot u_{\alpha(\varphi)}=-\sin(\theta+t-\varphi)$. So by \eqref{z:eq:qprime}, for $t\in(\varphi,\theta)$,
\[ q_K'(t)\cdot u_{\alpha(\varphi)}=-\frac{(g-\tau)\sin(t-\varphi)+(f-\tau)\sin(\theta+t-\varphi)}{s}<0, \]
since $t-\varphi\in(0,\pi/2]$ and $\theta+t-\varphi\in(\theta,2\theta)\subseteq(0,\pi)$. As $q_K$ is Lipschitz, the first claim follows. Since $q_K(\varphi)\in b^R_K$, we get $q_K(t)\notin\breve H^R$ for $t>\varphi$.

The set $\Lambda=H^{\rm d}_K(t)\setminus H^{\rm b}_K(t)$ is the cone $q_K(t)+\{\lambda v_{\alpha(t)}+\mu v_{\beta(t)}:\lambda\ge0,\mu>0\}$. Indeed $d\cdot u_\alpha=-\mu s$ and $d\cdot u_\beta=\lambda s$ for $d=\lambda v_\alpha+\mu v_\beta$, by Lemma~\ref{lem:ip}. Both generators have nonpositive $u_{\alpha(\varphi)}$-component, by the formulas above. So $p\cdot u_{\alpha(\varphi)}\le q_K(t)\cdot u_{\alpha(\varphi)}<a(\varphi)-1$ on $\Lambda$, and $\Lambda\cap\breve H^R=\emptyset$. Since $W_K(t)\cup\Lambda=\R^2\setminus H^{\rm b}_K(t)$, this gives the identity.

(2) is (1) applied to the mirror image $RK$ (Lemma~\ref{z:lem:mirror}). $RK$ satisfies the injectivity condition, since $f_{RK}(t)=g_K(\theta-t)$, and $R$ maps $\breve H^L(K)$, $H^{\rm d}_K(t)$ and $W_K(t)$ to $\breve H^R(RK)$, $H^{\rm b}_{RK}(\theta-t)$ and $W_{RK}(\theta-t)$.
\end{proof}

Inside $\breve H^R$, avoiding the wedges after time $\varphi$ amounts to staying on the outer side of each corresponding $\alpha$-wall. The points of $K$ that satisfy these constraints form a convex set $B_K$. We use the analogous body $D_K$ on the left. To vary these bodies together with $K$, we impose the wall inequalities and keep contact at the two ends of each arc.

\begin{definition}\label{z:def:L}
For $K\in\mathcal K^{\rm i}_\theta$ put
\[ B_K=K\cap\bigcap_{t\in[\varphi,\theta]}H^{\rm b}_K(t),\qquad D_K=K\cap\bigcap_{t\in[0,\theta-\varphi]}H^{\rm d}_K(t). \]
$\Lc_\theta$ is the set of triples $(K,B,D)$ of convex bodies with $K\in\mathcal K^{\rm i}_\theta$, $B,D\subseteq K$,
\begin{align*}
h_K(\alpha(t))+h_B(\alpha(t)+\pi)&\le1\quad(t\in[\varphi,\theta]),\ \text{with equality at }t=\varphi,\theta,\\
h_K(\beta(t))+h_D(\beta(t)+\pi)&\le1\quad(t\in[0,\theta-\varphi]),\ \text{with equality at }t=0,\theta-\varphi.
\end{align*}
\end{definition}
These constraints preserve convexity of the domain. Indeed the wall constraints are affine by \Cref{z:lem:minklin}, the two inclusions are inequalities of support functions, and $\mathcal K^{\rm i}_\theta$ is convex. For $(K,B,D)\in\Lc_\theta$ the equalities say that
\[ \ell_B(\alpha(\varphi)+\pi)=b^R_K,\quad\ell_B(3\pi/2)=\{y=0\},\quad\ell_D(\beta(\theta-\varphi)+\pi)=d^L_K,\quad\ell_D(3\pi/2)=\{y=0\}. \]

\begin{theorem}\label{z:thm:capext}
If $K\in\mathcal K^{\rm i}_\theta$ and $\N(K)\subseteq K$, then $(K,B_K,D_K)\in\Lc_\theta$.
\end{theorem}
\begin{proof}
By construction $B_K$ satisfies all the right wall inequalities. To prove equality at the two end normals we find a surviving contact on the floor and one on the cut.

The floor contact is $V_R$. Indeed \Cref{lem:wedgeends} puts it to the right of every $X_\alpha(t)$ for $\varphi\le t<\theta$, and $H^{\rm b}_K(\theta)=\Fan$.

For the cut contact, follow $b^R_K$ up from $W^R_K$. The starting point is interior to the bottom edge by \Cref{z:lem:D4}, and the cap has interior by (I1) and \Cref{z:lem:capfacts}. Thus the line exits at a point $p$ of positive height on $\delta K$. By \Cref{prop:iff} the upper boundary misses the niche. Inside $\breve H^R$, \Cref{z:lem:D2} therefore puts $p$ in every $H^{\rm b}_K(t)$ for $t>\varphi$. Hence $p\in B_K\cap b^R_K$. Reflection supplies the two contacts for $D_K$.
\end{proof}

\begin{remark}[Comparison with Baek]\label{rem:scope}
Baek's Theorem~8.1.8 states that $(K,B_K,D_K)\in\Lc$ for every $K\in\mathcal K^{\rm i}$. Its proof, through Baek's Lemma~8.1.7, uses that the point $p\in\delta K\cap b_K^R$ lies outside $\N(K)$. He deduces this exclusion from condition (2) of his Theorem~2.5.8. That condition is equivalent to $\N(K)\subseteq K$ (\Cref{prop:iff}), which the definition of $\mathcal K^{\rm i}$ does not impose. For instance, the cap in the proof of \Cref{lem:hamm} at $\theta=\pi/2$, with $r>1$, has area $2r+\pi/2$ and a niche of height $r$. Both outer arcs have unit radius and $q(t)=r u_{2t}$, so the cap satisfies Baek's injectivity condition even though its niche leaves the strip. Theorem~\ref{z:thm:capext} and Theorem~\ref{z:thm:AleQ} are therefore stated for caps that contain their niche. The application to balanced maximum caps has precisely this hypothesis by \Cref{z:thm:R2}. The same gap in Baek's Lemma~8.1.7 is recorded independently in the report on Baek's proof that accompanies the formalization \cite{vltanh} (item~E21). The example only illustrates the distinction between the hypotheses. In that example the inner $\alpha$-lines all pass through $(r,0)$, which gives both required contacts for $B_K$, and reflection gives the contacts for $D_K$.
\end{remark}

\section{The upper bound}\label{z:sec:Qdef}
Read the proposed boundary of the niche from left to right. It follows the left tail, joins the corner path, follows that path \emph{backward} from time $\chi$ to $\varphi$, and joins the right tail. Closing along the floor costs zero signed area. This orientation accounts for the minus sign on the core in the following formula.

\begin{definition}\label{z:def:Q}
For $(K,B,D)\in\Lc_\theta$ let
\[ \mathbf b_B=\mathbf u_B^{\alpha(\varphi)+\pi,\,3\pi/2},\ \text{from }X_B=v^+_B(\alpha(\varphi)+\pi)\text{ to }W_B=v^-_B(3\pi/2), \]
\[ \mathbf d_D=\mathbf u_D^{3\pi/2,\,\beta(\theta-\varphi)+\pi},\ \text{from }Z_D=v^+_D(3\pi/2)\text{ to }Y_D=v^-_D(\beta(\theta-\varphi)+\pi), \]
(the arcs have angular length $\theta-\varphi<\pi$), and write $q^R=q_K(\varphi)$, $q^L=q_K(\theta-\varphi)$, $I=[\varphi,\theta-\varphi]$. Define
\[ \Q_\theta(K,B,D)=|K|+\J(\mathbf d_D)+\J(Y_D,q^L)-\J(q_K|_I)+\J(q^R,X_B)+\J(\mathbf b_B). \]
\end{definition}
Note $X_B,q^R,W^R_K\in b^R_K$, $W_B\in\{y=0\}$, and symmetrically on the left. The arc endpoints and $q_K$ vary affinely under Minkowski combinations by \Cref{z:lem:minklin}. Thus \Cref{u2:lem:area,z:lem:bilin} and the quadraticity of $\J$ make $\Q_\theta$ quadratic on $\Lc_\theta$.

\begin{lemma}[Tails]\label{z:lem:tails}
Let $K\in\mathcal K^{\rm i}_\theta$ with $\N(K)\subseteq K$, and $B=B_K$, $D=D_K$. Then
\[ |\N(K)\cap\breve H^R|\ge\J(X_B,W^R_K)-\J(\mathbf b_B),\qquad|\N(K)\cap\breve H^L|\ge\J(Z^L_K,Y_D)-\J(\mathbf d_D). \]
\end{lemma}
\begin{proof}
Consider the right tail. By \Cref{z:thm:capext} the arc $\mathbf b_B$ goes from the cut line to the floor. Its tangents $-v_{\alpha(t)}$ have positive horizontal component, so by \Cref{z:thm:arc} it is a graph from $X_B$ to $W_B$, possibly a point. It is the lower boundary of $B$ over that interval, since each supporting normal there points downward.

Compare this graph with the broken line from $X_B$ through $W^R_K$ to $W_B$. This second graph is the maximum of the cut line and the floor. Indeed $X_B$ lies on the cut at nonnegative height and $W_B$ lies on the floor to the right of the cut, allowing equality. The arc lies above this graph because $B\subseteq\breve H^R\cap\Fan$. The area between them is therefore
\[
 \J(X_B,W^R_K)+\J(W^R_K,W_B)-\J(\mathbf b_B)
 =\J(X_B,W^R_K)-\J(\mathbf b_B).
\]

Both graphs lie in $K$ by convexity and \Cref{z:lem:D4}. Every point strictly between them belongs to $K\cap\breve H^R$ but lies below $B$. It must violate some $H^{\rm b}_K(t)$ with $\varphi<t<\theta$, so \Cref{z:lem:D2} puts it in $W_K(t)$. This proves the right bound. Reflection gives the left one.
\end{proof}

\begin{lemma}[Lower bound for the core]\label{z:lem:core}
Let $K\in\mathcal K^{\rm i}_\theta$. Then
\[ |\N(K)\setminus(\breve H^R\cup\breve H^L)|\ge\J(W^R_K,q^R)+\J(q_K|_I)+\J(q^L,Z^L_K). \]
\end{lemma}
\begin{proof}
Extend the core at both ends along the downward rays of the cut lines. Since $q_1$ decreases strictly and $0<\chi<\pi/2$, the resulting curve is a graph $y=Y(x)$ on the whole real line. Write $L(x)$ for the lesser of the heights of the two cut lines. The region outside both tail half-planes is precisely $y<L(x)$. By \Cref{z:lem:D2} the core lies in its closure, with each endpoint on its own cut below the other line. The extensions follow the lower line on each side. Thus $Y\le L$, with equality outside the horizontal span of the core.

Compare $Y$ with $Y_0=\min(L,0)$. The latter follows the same two lines down to infinity, joining them along the floor between $Z^L_K$ and $W^R_K$ by \Cref{z:lem:D3}. Traverse both graphs from right to left between common endpoints far out on the rays. Subtracting their signed areas and combining collinear segments gives
\[
 \J(W^R_K,q^R)+\J(q_K|_I)+\J(q^L,Z^L_K)
 =\int_\R(Y-Y_0)\,dx\le\int_\R Y^+\,dx .
\]
Indeed where $L<0$ the difference is nonpositive, and elsewhere $Y_0=0$.

Every point with $0<y<Y(x)$ lies outside both tail half-planes and directly below an apex or a point of a boundary ray of an end wedge of the core. At all these times the downward direction lies strictly inside the wedge by \Cref{lem:wedge}. Hence the whole open slice belongs to the niche.
\end{proof}

\begin{theorem}\label{z:thm:AleQ}
If $K\in\mathcal K^{\rm i}_\theta$ and $\N(K)\subseteq K$, then $\A(K)\le\Q_\theta(K,B_K,D_K)$.
\end{theorem}
\begin{proof}
Since the niche lies in $K\subseteq P$, the cuts separate its two tails by \Cref{z:lem:D3}. Subtract the bounds of \Cref{z:lem:tails,z:lem:core} for the tails and the intervening region from $|K|$. On each cut the two straight segments combine by collinearity (\Cref{z:lem:Jseg}). With $B=B_K$ and $D=D_K$ their contributions are
\[
 \begin{aligned}
 -\J(X_B,W^R_K)-\J(W^R_K,q^R)&=\J(q^R,X_B),\\
 -\J(q^L,Z^L_K)-\J(Z^L_K,Y_D)&=\J(Y_D,q^L).
 \end{aligned}
\]
The remaining terms are the signed areas of the two arcs and the reversed core, giving exactly $\Q_\theta(K,B,D)$.
\end{proof}

\section{Concavity and first variation}\label{z:sec:concave}
We prove concavity by writing $\Q_\theta$ in support data and computing its second variation as a sum of squares, the counterpart of \Cref{thm:concave} for the one-phase functional. As in \Cref{sec:op-support}, $a=h_K\circ\alpha$ and $b=h_K\circ\beta$. For a triple $x=(K,B,D)\in\Lc_\theta$ the \emph{support data} are $a,b$ and
\[ p(t)=h_B(\alpha(t)+\pi)\ \ (t\in[\varphi,\theta]),\qquad r(t)=h_D(\beta(t)+\pi)\ \ (t\in[0,\chi]). \]
They are Lipschitz, and the equality cases in \Cref{z:def:L}, with $h_K(\pi/2)=1$, give
\begin{equation}\label{u2:eq:ends}
a(\theta)=b(0)=1,\qquad p(\varphi)=1-a(\varphi),\quad p(\theta)=0,\qquad r(\chi)=1-b(\chi),\quad r(0)=0 .
\end{equation}

\paragraph{Support data and the sum of squares.}

\begin{proposition}[$\Q_\theta$ in support data]\label{u2:prop:rep}
For every $(K,B,D)\in\Lc_\theta$, with $q=q_K$ and $\kappa_\alpha,\kappa_\beta$ as in \eqref{u2:eq:q},
\begin{align*}
\Q_\theta(K,B,D)={}&\frac12\int_0^\theta\big(a^2-a'^2+b^2-b'^2\big)+\frac k2\big(a(0)^2+b(\theta)^2\big)-\frac12\int_\varphi^\chi q\x q'\\
&+\frac12\big(1-a(\varphi)\big)\kappa_\alpha(\varphi)-\frac12\int_\varphi^\theta\big(p'^2-p^2\big)\\
&-\frac12\big(1-b(\chi)\big)\kappa_\beta(\chi)-\frac12\int_0^\chi\big(r'^2-r^2\big).
\end{align*}
\end{proposition}
\begin{proof}
The terms $|K|$ and $-\J(q_K|_I)$ of \Cref{z:def:Q} give the first line (Lemma~\ref{u2:lem:capArea}).

Apply \eqref{eq:joined-arc} to the two tails, including their joins to $q$. For $B$ the normals are $-u_\alpha$ and the endpoints are $q(\varphi),W_B$. For $D$ they are $-u_\beta$ and the endpoints are $Z_D,q(\chi)$. The two floor terms vanish by \eqref{u2:eq:ends}. At the cuts the tangential coordinates are $-\kappa_\alpha(\varphi)$ and $-\kappa_\beta(\chi)$. One cut starts its arc and the other ends it, giving the opposite signs in the last two lines.
\end{proof}

Why keep the freedom to split the core at any $m$? The two terms on either side of $m$ measure changes in different arms. For concavity we need only their signs. Later we will use their sizes to pay for errors in the area comparison, and their vanishing to recover the maximizing cap.

\begin{theorem}[Sum of squares]\label{u2:prop:sos}
For $0<\varphi<\chi<\theta<\pi$, consider the quadratic expression in \Cref{u2:prop:rep} on Lipschitz data satisfying \eqref{u2:eq:ends}. This includes the triples in $\Lc_\theta$ when $\chi=\theta-\varphi$. Let $x_\lambda$ interpolate linearly between two sets of data $(a_i,b_i,p_i,r_i)$, $i=0,1$, and put
\[ x=a_1-a_0,\ \ y=b_1-b_0,\ \ \varpi=p_1-p_0,\ \ \varrho=r_1-r_0, \]
\[ \xi=\frac{y-cx}{s}-x',\quad \eta=y'+\frac{x-cy}{s},\quad w_2=\frac{x\sin t+y\sin(\theta-t)}{s}. \]
Thus $\xi,\eta$ are the changes in the arm lengths and $w_2$ is the vertical displacement of the corner. For every $m\in[\varphi,\chi]$,
\begin{equation}\label{u2:eq:sos}
-\frac{d^2}{d\lambda^2}\Q_\theta(x_\lambda)=\int_\varphi^m\xi^2+\int_m^\chi\eta^2+\Sigma_m,
\end{equation}
\begin{multline*}
\Sigma_m=\int_{[0,\varphi]\cup[m,\theta]}\big(x'+x\cot(\theta-t)\big)^2+\int_\varphi^\theta\big(\varpi'+\varpi\cot(\theta-t)\big)^2\\
+\int_{[0,m]\cup[\chi,\theta]}\big(y'-y\cot t\big)^2+\int_0^\chi\big(\varrho'-\varrho\cot t\big)^2+\frac{s\,w_2(m)^2}{\sin m\,\sin(\theta-m)} .
\end{multline*}
\end{theorem}
\begin{proof}
Let $w$ be the corner displacement, so $w\cdot u_\alpha=x$, $w\cdot u_\beta=y$. Its height is $w_2$ since $u_\alpha\sin t+u_\beta\sin(\theta-t)=(0,s)$. Write
\[
 z_\alpha=w\cdot v_\alpha=(y-cx)/s,\qquad
 z_\beta=w\cdot v_\beta=(cy-x)/s,\qquad E(p)=p'^2-p^2 .
\]
By \Cref{u2:prop:rep} the negative second derivative is
\begin{multline*}
 \int_0^\theta\big(E(x)+E(y)\big)-k\big(x(0)^2+y(\theta)^2\big)
 +\int_\varphi^\theta E(\varpi)+\int_0^\chi E(\varrho)\\
 +\int_\varphi^\chi w\x w'+(xz_\alpha)(\varphi)-(yz_\beta)(\chi).
\end{multline*}

On $[\varphi,m]$ pair $w\x w'$ with $E(x)$ in the $\alpha$-frame. On $[m,\chi]$ pair it with $E(y)$ in the $\beta$-frame. By \eqref{u2:eq:pwx} this gives $\xi^2$ and $\eta^2$, respectively. The boundary terms $[xz_\alpha]_\varphi^m+[yz_\beta]_m^\chi$ cancel both junction terms and leave $(xz_\alpha-yz_\beta)(m)$.

Every remaining integral uses \eqref{eq:line-square}, with $D=\sin(\theta-t)$ for $x,\varpi$ and $D=\sin t$ for $y,\varrho$. The boundary terms at $0,\theta$ cancel the side gaps. Those at the cuts cancel because the data there agree up to sign by \eqref{u2:eq:ends}. Thus only the change of frame at $m$ contributes. Its value is
\[
 \begin{aligned}
 &\big[x(z_\alpha+x\cot(\theta-t))-y(z_\beta-y\cot t)\big]_{t=m}\\
 &\qquad=w_2(m)\left(\frac{x(m)}{\sin(\theta-m)}+\frac{y(m)}{\sin m}\right)
 =\frac{s\,w_2(m)^2}{\sin m\,\sin(\theta-m)} .
 \end{aligned}
\]
Indeed $w_2=x\cos(\theta-t)+z_\alpha\sin(\theta-t)=y\cos t-z_\beta\sin t$. This proves \eqref{u2:eq:sos} for every split, including either endpoint.
\end{proof}

\begin{corollary}[Rigidity of the triple functional]\label{un:cor:rigid}
For $0<\theta<\pi$, let two triples satisfy the end conditions \eqref{u2:eq:ends} and the identity \eqref{u2:eq:sos}. If the second variation vanishes, their support differences are, for some $v\in\R$,
\[
 x=v\sin(\theta-t),\quad y=-v\sin t,\quad
 \varpi=-v\sin(\theta-t),\quad\varrho=v\sin t.
\]
In particular two maximizers on any convex class with this identity have caps differing by a horizontal translation.
\end{corollary}
\begin{proof}
Fix any one split $m$. The height square gives $w_2(m)=0$. On $[\varphi,m]$ the square for $y$ and the arm square $\xi^2$ vanish, and on $[m,\chi]$ the square for $x$ and the arm square $\eta^2$ vanish. Thus \Cref{un:lem:squares} makes the displacement constant and horizontal on the core. Subtract it. On the remaining intervals the vanishing squares say that $x/\sin(\theta-t)$ and $y/\sin t$ are constant, hence zero by continuity at the cuts. The same argument applies to the two tail ratios by \eqref{u2:eq:ends}. This proves the formulas. The segment between maximizers is constant in value by concavity, and the support data on the cap arcs determine the cap in the fixed strip.
\end{proof}

\begin{theorem}[Concavity of $\Q_\theta$]\label{z:thm:concave}
$\Q_\theta$ is a concave quadratic on $\Lc_\theta$.
\end{theorem}
\begin{proof}
By \Cref{z:lem:Kiconv} and \Cref{z:def:L}, $\Lc_\theta$ is convex, and along every segment $\lambda\mapsto\Q_\theta(x_\lambda)$ is a polynomial of degree at most two whose second derivative is $\le0$ by \eqref{u2:eq:sos}.
\end{proof}

Baek's proof of concavity (his Theorem~8.3.8) uses Mamikon areas \citep{mnatsakanian1997}. The rotating-frame calculation groups the boundary terms at the cuts and the split point. Keeping the two arm squares separate will let us control negative arms in \Cref{o:B:cor:concave}.

\paragraph{First variation.}
Write $\breve\sigma_B,\breve\sigma_D$ for the length measures on the two tail arcs in the time coordinate. Thus
\[
 \breve\sigma_B(A)=\sigma_B(\alpha(A)+\pi),\qquad
 \breve\sigma_D(A)=\sigma_D(\beta(A)+\pi)
\]
on $(\varphi,\theta)$ and $(0,\chi)$ respectively. Extend each by zero to the rest of the turn.

\begin{proposition}[First variation]\label{z:prop:DQ}
Let $(K,B,D)\in\Lc_\theta$ with $X_B=q^R$ and $Y_D=q^L$. Vary this triple toward any other triple $(K^*,B^*,D^*)\in\Lc_\theta$. Write $\delta$ for the change in each support function, with $h=h_K$ and $a,b,p,r$ as above. Then
\begin{align*}
D\Q_\theta={}&\int_J\delta h\,d\sigma_K-\int_\varphi^{\theta-\varphi}\Big(\frac{g-\tau}{s}\,\delta a+\frac{f-\tau}{s}\,\delta b\Big)dt\\
&+\int_{(\varphi,\theta)}\delta p\,d\breve\sigma_B+\int_{(0,\theta-\varphi)}\delta r\,d\breve\sigma_D .
\end{align*}
\end{proposition}
\begin{proof}
By \Cref{z:lem:bilin}, the cap contributes $\int_J\delta h\,d\sigma_K$, since the only other possible mass is on the fixed floor. Apply the same lemma to the two joined arcs in \Cref{u2:prop:rep}. The contact hypotheses give the two tail integrals and the endpoint term $\tfrac12[q\x\delta q]_\varphi^\chi$, where $\delta q=q_{K^*}-q_K$. Both floor endpoints move along the floor. The endpoint term cancels that of $-\J(q|_I)$ by \Cref{z:lem:varJ}. What remains from the core is $-\int_I\delta q\x q'\,dt$, with
\[
 \delta q\x q'=\frac{g-\tau}{s}\,\delta a+\frac{f-\tau}{s}\,\delta b
\]
by \eqref{z:eq:qprime} and $\delta q\cdot u_\alpha=\delta a$, $\delta q\cdot u_\beta=\delta b$.
\end{proof}
The proofs of \Cref{u2:prop:rep,z:prop:DQ} use only the support conditions at the joins, the fixed floor and top, and the concentration of $\sigma_K$ on $J$ and the floor. They hold for all $0<\varphi<\chi<\theta<\pi$ under these hypotheses, with $\chi$ in place of $\theta-\varphi$ and the stated contact conditions for the variation.

The cap and the core enter with opposite signs. Their difference must cover exactly the length of the contacts along the two tails. The following criterion makes this balance sufficient for optimality regardless of the order in which the contacts occur.

\begin{corollary}[Balance of contact lengths]\label{cor:contact-balance}
Assume the hypotheses of \Cref{z:prop:DQ}, allowing the general cuts and angles just described. Suppose $\sigma_K$ has no atoms at $\alpha(0),\beta(\theta)$ and, as measures on $(0,\theta)$,
\begin{equation}\label{eq:contact-balance}
 \sigma_K^\alpha=G\mathbf1_I\,dt+\breve\sigma_B,\qquad
 \sigma_K^\beta=F\mathbf1_I\,dt+\breve\sigma_D,
 \qquad F=\frac{f-\tau}{s},\quad G=\frac{g-\tau}{s}.
\end{equation}
Suppose also that $a+p=1$ almost everywhere for $\breve\sigma_B$ and $b+r=1$ almost everywhere for $\breve\sigma_D$. Then the first variation toward any admissible triple is nonpositive.
\end{corollary}
\begin{proof}
The top support is fixed, so the top atom contributes nothing. Substitute \eqref{eq:contact-balance} in \Cref{z:prop:DQ}. The core terms cancel, leaving
\[
 D\Q_\theta=\int(\delta a+\delta p)\,d\breve\sigma_B+
             \int(\delta b+\delta r)\,d\breve\sigma_D .
\]
On each tail the corresponding sum of supports is already one almost everywhere for its length measure. Since the competing sum is at most one, both integrals are nonpositive.
\end{proof}

\subsection{Area variation at balanced contacts}
Later we will differentiate the optimal area with respect to the hallway angle. The same formula works for both directions of rotation. It also applies to the signed areas used before a boundary has been shown to be simple.

Roughly, when the boundary is balanced, a variation changes the signed area only through the rotation of each wall about its contact.

\begin{lemma}[Area variation at balanced contacts]\label{lem:balanced-variation}
Suppose a closed oriented curve consists of finitely many smoothly varying pieces, each smooth up to its moving endpoints. Parametrize the pieces by the time $t$ of the turn, and call the pieces defined at a common time a \emph{group}. For a piece $z$ let $\nu_z(t)$ be the vector with $p\cdot\nu_z=\pm\,p\times z'(t)$ for every $p\in\R^2$, with the sign $+$ if $z$ is traversed in increasing $t$ and $-$ otherwise. Thus $\nu_z\,dt$ is the signed normal measure of $z$. Suppose the vectors $\nu_z$ of each group sum to zero at each time. The pieces of a group consist of the corner $q$ when present and contacts $z$ satisfying
\[
 \nu_z=b_z u_{\alpha_z},\qquad (z-q)\cdot u_{\alpha_z}=\text{constant under the variation}.
\]
With a dot denoting variation at fixed $t$, the contribution of the group to the derivative of signed area is
\[
 -\int\sum_{z\ne q} b_z\,\dot\alpha_z\,(z-q)\cdot v_{\alpha_z}\,dt ,
\]
where the sum is over contact arcs. Straight segments on fixed lines contribute zero.
\end{lemma}
\begin{proof}
Rescale each piece to a fixed parameter interval and differentiate $\frac12\oint z\times dz$. Integration by parts gives $\oint\dot z\times dz$ since the junction terms cancel in pairs. Rescaling adds only tangential velocity, so one may take the derivative at fixed $t$. Since $\sum_z\nu_z=0$, subtract $\dot q$ from all velocities in the group. The corner contribution vanishes, and differentiating the contact equation gives the formula.
\end{proof}

For a turn with the corner use $F=(f-\tau)/s$, $G=(g-\tau)/s$. The two walls have angles $\alpha=\pi/2-\theta+t$ and $\beta=\pi/2+t$. At fixed $t$ only $\alpha$ turns as $\theta$ varies, with angular speed $-1$. Both its outer contact $c_\alpha$ and the point $c_\alpha-u_\alpha$, where the inner wall touches a tail (the offset curve $E_B$ of \Cref{def:match}), have tangential offset $\tau-f=-sF$ from $q$. Thus if the coefficients $b_z$ sum to $G\mathbf1_I$ on the $\alpha$-side and $F\mathbf1_I$ on the $\beta$-side, the corner arc traversed backward on $I$ balances them by \Cref{lem:corners}. With the other edges on fixed lines the derivative is
\begin{equation}\label{eq:balanced-area-I}
 -s\int_I FG\,dt .
\end{equation}
This calculation is independent of the number and order of the contact phases.

\chapter{The Five-Phase Regime}\label{sec:fivephase}
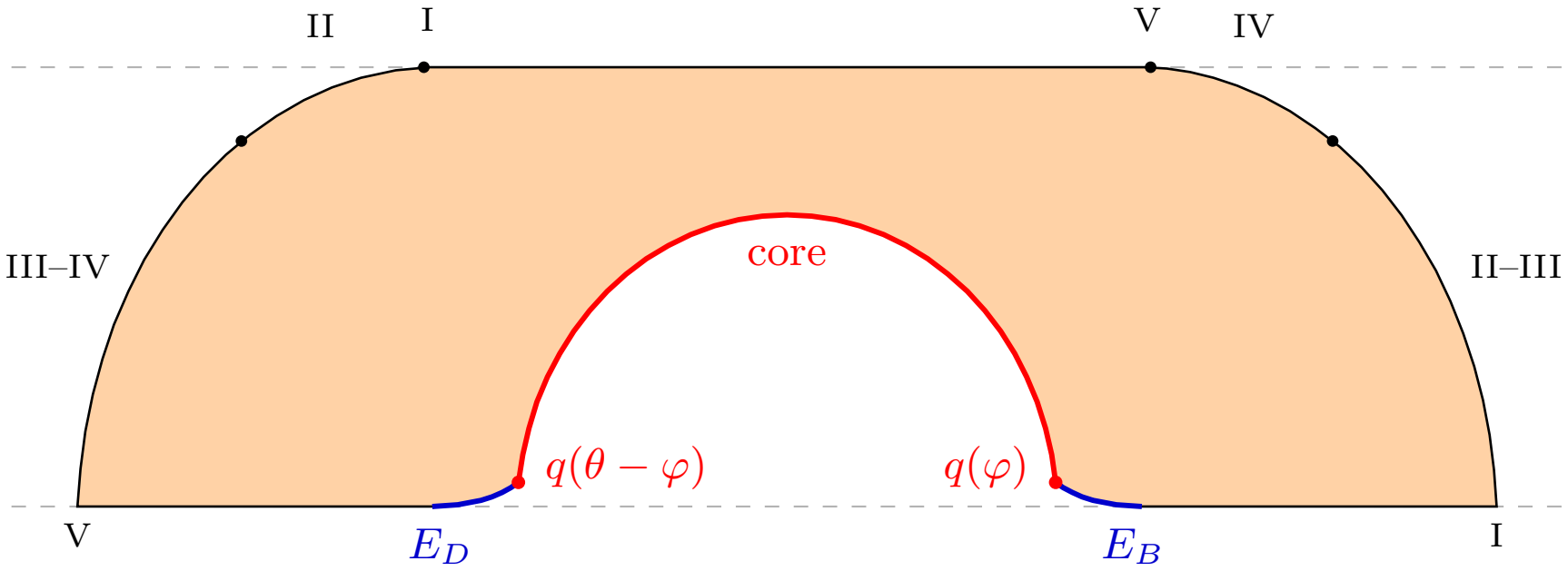
\begin{figure}[t]
\centering
\begin{tikzpicture}[x=3.20cm,y=3.20cm,font=\small]
\draw[gray!60,dashed] (-3.378,0) -- (0.150,0) (-3.378,1) -- (0.150,1);
\path[fill=orange!35,draw=black,line width=.5pt] (-2.583,0.976) -- (-2.504,0.993) -- (-2.427,1.000) -- (-0.802,1.000) -- (-0.750,0.997) -- (-0.697,0.989) -- (-0.644,0.976) -- (-0.590,0.958) -- (-0.529,0.932) -- (-0.470,0.900) -- (-0.412,0.861) -- (-0.357,0.819) -- (-0.307,0.772) -- (-0.260,0.720) -- (-0.216,0.663) -- (-0.176,0.602) -- (-0.138,0.537) -- (-0.105,0.467) -- (-0.076,0.394) -- (-0.051,0.319) -- (-0.031,0.242) -- (-0.016,0.163) -- (-0.006,0.083) -- (0.000,0.000) -- (-0.821,0.000) -- (-0.890,0.008) -- (-0.951,0.026) -- (-0.980,0.040) -- (-1.003,0.055) -- (-1.012,0.118) -- (-1.027,0.181) -- (-1.046,0.241) -- (-1.070,0.299) -- (-1.099,0.353) -- (-1.133,0.405) -- (-1.170,0.453) -- (-1.211,0.497) -- (-1.254,0.534) -- (-1.300,0.568) -- (-1.349,0.597) -- (-1.399,0.621) -- (-1.452,0.640) -- (-1.505,0.653) -- (-1.559,0.661) -- (-1.614,0.664) -- (-1.669,0.661) -- (-1.722,0.653) -- (-1.776,0.640) -- (-1.828,0.621) -- (-1.879,0.597) -- (-1.927,0.568) -- (-1.973,0.534) -- (-2.016,0.497) -- (-2.058,0.453) -- (-2.095,0.405) -- (-2.128,0.353) -- (-2.157,0.299) -- (-2.181,0.241) -- (-2.201,0.181) -- (-2.215,0.118) -- (-2.225,0.055) -- (-2.248,0.040) -- (-2.276,0.026) -- (-2.338,0.008) -- (-2.407,0.000) -- (-3.228,0.000) -- (-3.221,0.086) -- (-3.210,0.171) -- (-3.193,0.255) -- (-3.171,0.336) -- (-3.145,0.414) -- (-3.112,0.490) -- (-3.076,0.562) -- (-3.034,0.630) -- (-2.989,0.693) -- (-2.941,0.750) -- (-2.890,0.801) -- (-2.836,0.846) -- (-2.775,0.889) -- (-2.713,0.925) -- (-2.649,0.954) -- cycle;
\draw[red,line width=1.1pt] (-1.003,0.055) -- (-1.012,0.118) -- (-1.026,0.178) -- (-1.045,0.238) -- (-1.069,0.295) -- (-1.096,0.348) -- (-1.128,0.399) -- (-1.164,0.446) -- (-1.204,0.490) -- (-1.248,0.529) -- (-1.294,0.564) -- (-1.343,0.594) -- (-1.394,0.619) -- (-1.449,0.639) -- (-1.503,0.653) -- (-1.558,0.661) -- (-1.614,0.664) -- (-1.670,0.661) -- (-1.724,0.653) -- (-1.779,0.639) -- (-1.833,0.619) -- (-1.884,0.594) -- (-1.934,0.564) -- (-1.980,0.529) -- (-2.023,0.490) -- (-2.063,0.446) -- (-2.099,0.399) -- (-2.131,0.348) -- (-2.159,0.295) -- (-2.183,0.238) -- (-2.201,0.178) -- (-2.215,0.118) -- (-2.225,0.055);
\draw[blue!80!black,line width=1.1pt] (-1.003,0.055) -- (-0.986,0.043) -- (-0.965,0.032) -- (-0.943,0.022) -- (-0.918,0.014) -- (-0.865,0.004) -- (-0.807,-0.000);
\draw[blue!80!black,line width=1.1pt] (-2.421,0.000) -- (-2.363,0.004) -- (-2.310,0.014) -- (-2.285,0.022) -- (-2.262,0.032) -- (-2.242,0.043) -- (-2.225,0.055);
\fill (-0.373,0.832) circle (1.2pt);
\fill (-0.787,1.000) circle (1.2pt);
\fill (-2.440,1.000) circle (1.2pt);
\fill (-2.855,0.832) circle (1.2pt);
\fill[red] (-1.003,0.055) circle (1.4pt);
\fill[red] (-2.225,0.055) circle (1.4pt);
\node[red,below=3pt] at (-1.614,0.664) {core};
\node[blue!80!black,below right] at (-0.938,-0.012) {$E_B$};
\node[blue!80!black,below left] at (-2.290,-0.012) {$E_D$};
\node[red,left=2pt,yshift=3pt] at (-1.003,0.055) {$q(\varphi)$};
\node[red,right=2pt,yshift=3pt] at (-2.225,0.055) {$q(\theta-\varphi)$};
\node[font=\scriptsize] at (0.045,0.546) {II--III};
\node[font=\scriptsize] at (-0.552,1.095) {IV};
\node[font=\scriptsize] at (-0.795,1.110) {V};
\node[font=\scriptsize] at (-2.432,1.110) {I};
\node[font=\scriptsize] at (-2.675,1.095) {II};
\node[font=\scriptsize] at (-3.273,0.547) {III--IV};
\node[font=\scriptsize,below] at (0.000,0.000) {I};
\node[font=\scriptsize,below] at (-3.228,-0.000) {V};
\end{tikzpicture}
\caption{The five phases of Gerver's sofa ($\theta=\pi/2$). The core of the corner path (red, phases II--IV) joins the two tails (blue). The inner walls trace $E_D$ on the left in phases I--II and $E_B$ on the right in phases IV--V. The dots separate arcs traced by the outer contacts in successive phases. The right contact stays at the bottom right vertex during phase I, and the left contact stays at the bottom left vertex during phase V.}\label{fig:fivephase}
\end{figure}

Beyond $\varphi^*$ an inner wall cuts into the one-phase sofa near each end of the turn. The optimal sofa replaces those parts of the boundary by two tails. We construct it for $\varphi^*<\theta\le\pi/2$ using the five contact phases in \Cref{fig:fivephase}.

The balance of contact lengths tells us how to draw each arc. To join the arcs we must choose two angles $\varphi<\psi$ so that a tail and the core meet at the same point. This gives one complex equation (\Cref{sec:G}). Before solving it we show why its solution should maximize area even among sofas with other contact patterns. The proof requires a width comparison and four geometric conditions (\Cref{sec:Q,sec:DQ}). We then solve the matching equation and verify those conditions in \Cref{sec:fp-exist,sec:fp-verify}, with the detailed analysis of the two real equations in \Cref{app:hand}.

\section{Setting}\label{sec:fp-setting}
We use the notation of \Cref{z:sec:prelim,sec:ch6} for a $\theta$-cap $K$: support values $a,b$, outer corner $y$, contact points $c_\alpha=y-fv_\alpha$ and $c_\beta=y+gv_\beta$ with arm lengths $f,g$, inner corner $q=y-w$, and radii of curvature $\rho_\alpha,\rho_\beta$ (the densities of $\sigma_K$ in the variable $t$). By \Cref{lem:corners,lem:fprime},
\begin{equation}\label{eq:arm}
\begin{aligned}
 f'&=\frac{g+cf}{s}-\rho_\alpha, & g'&=\rho_\beta-\frac{f+cg}{s},\\
 y'&=\frac{g v_\alpha+f v_\beta}{s}, &
 q'&=\frac{(g-\tau)v_\alpha+(f-\tau)v_\beta}{s}.
\end{aligned}
\end{equation}
We identify $\R^2=\mathbb C$, so that $u_\varphi=e^{i\varphi}$, $v_\varphi=ie^{i\varphi}$, $v_\alpha=-e^{-i\theta}e^{it}$ and $v_\beta=-e^{it}$. We use the balance criterion of \Cref{cor:contact-balance} to choose the radii.

\section{The five-phase cap and the matching equation}\label{sec:G}
The contact pattern determines the curvature table. Consider the $\alpha$-wall. A moving corner in contact contributes $G=(g-\tau)/s$ to the first variation. When the parallel inner wall touches along a tail, its contact is the outer contact shifted by $-u_\alpha$. Its velocity is $(\rho_\alpha-1)v_\alpha$, so a tail traversed in direction $-v_\alpha$ contributes $1-\rho_\alpha$. Balance asks that these contributions add up to $\rho_\alpha$. For instance, in phase IV both contacts are present, giving $\rho_\alpha=G+1-\rho_\alpha$. In phase V only the tail remains, giving $\rho_\alpha=1/2$. The other wall follows the reversed schedule. We will justify the contact assumptions after solving for the cuts.

\begin{definition}[Five-phase data]\label{def:phases}
Let $0<\varphi<\psi<\theta/2$. A cap is \emph{five-phase with parameters $(\varphi,\psi)$} if the contacts are continuous and piecewise $C^1$, using the limits from inside the turn at the two endpoints, and there are no end edges, so $f(0)=g(\theta)=1/s$. We require the following densities in the interiors of the five phases, where $F=(f-\tau)/s$ and $G=(g-\tau)/s$.
\[
\renewcommand{\arraystretch}{1.35}
\begin{array}{c|ccccc}
 & \text{I}: [0,\varphi] & \text{II}: [\varphi,\psi] & \text{III}: [\psi,\theta-\psi] & \text{IV}: [\theta-\psi,\theta-\varphi] & \text{V}: [\theta-\varphi,\theta]\\\hline
\rho_\alpha & 0 & G & G & \frac{1+G}2 & \frac12\\
\rho_\beta & \frac12 & \frac{1+F}2 & F & F & 0
\end{array}
\]
\end{definition}
The table is the $\theta$-version of the contact table of Gerver's sofa \citep{romik2018}. In the classification of \Cref{o:sec:G-family}, the inequality $\psi<\theta/2$ distinguishes the Gerver order from the other five-phase order.
\begin{itemize}
\item In I the $\alpha$-contact point is a vertex of $K$, and the $\beta$ wall is balanced against the $D$-tail.
\item In II--IV the inner corner is in contact (the core $q|_{[\varphi,\theta-\varphi]}$).
\item In IV and V the $\alpha$ wall is balanced against the $B$-tail.
\end{itemize}

\begin{proposition}[Arm propagation]\label{prop:closed}
Every five-phase cap satisfies $g(t)=f(\theta-t)$. Extend the equation for $f$ on phases II--III back to time zero and denote its value there by $1/s+\kappa$. Write
\[
 E_k(t)=\int_0^t e^{kx}\dd x=t\Ex(kt),\qquad
 f_{\rm m}(t)=\frac1s+\frac{E_k(t)}{s^2}+\kappa e^{kt},\qquad
 \Fm=\frac{f_{\rm m}-\tau}s .
\]
Then the five phases are given by
\begin{align*}
\text{I:}&\quad f(t)=\tfrac{1+\cos t}{2s}+\lambda\sin t,\qquad g=sf'-cf,\\
\text{II--III:}&\quad f(t)=f_{\rm m}(t),\\
\text{IV:}&\quad f(t)=f_{\rm m}(t)+\delta(t-\theta+\psi),\\
\text{V:}&\quad f(t)=s\,f_{\rm I}'(\theta-t)-c\,f_{\rm I}(\theta-t),
\end{align*}
where
\begin{equation}\label{eq:arm-correction}
 \delta(z)=\frac12\int_0^z e^{k(z-x)}\big(\Fm(\psi-x)-1\big)\dd x .
\end{equation}
Continuity at $\varphi$ and $\theta-\varphi$ gives two linear equations for $\kappa,\lambda$. The formulas include $k=0$, when $E_0(t)=t$.
\end{proposition}
\begin{proof}
First we show that the arm equations force symmetry. The reflected pair $(g(\theta-t),f(\theta-t))$ solves the same equations. Write the difference from this pair as $(h(t),-h(\theta-t))$. The homogeneous phase-I equations and $h(0)=0$ give $h''=-h$ and hence
\[
 h(t)=b_*\sin t,\qquad -h(\theta-t)=sh'(t)-ch(t)=b_*\sin(\theta-t).
\]
On II--III, $h'=kh$, so $h(t)=h(\varphi)e^{k(t-\varphi)}$. On IV, $h'=kh-h(\theta-t)/(2s)$. Integration gives, with $\chi=\theta-\varphi$,
\[
 h(\chi)=h(\varphi)e^{k(\chi-\varphi)}
 \left(1-\frac1{2s}\int_{\theta-\psi}^{\chi}e^{k(\theta-2t)}\dd t\right).
\]
Since $t\ge\theta-\psi>\theta/2$ on the interval of integration and $k\ge0$, the subtracted term is at most $(\psi-\varphi)/(2s)<\theta/(4s)\le\pi/8$. Thus $h(\chi)$ and $h(\varphi)$ would have the same sign if $b_*\ne0$, contrary to phase I. Hence $b_*=0$, and uniqueness for the piecewise linear system gives $h=0$ throughout.

Insert the table into \eqref{eq:arm}.
\begin{itemize}
\item In I, $g=sf'-cf$ and $g'=1/2-(f+cg)/s$. Eliminating $g$ gives $f''+f=1/(2s)$, which yields the stated formula with $f(0)=1/s$.
\item In II and III, $\rho_\alpha=G$ gives $f'=kf+\tau/s$. The solution starting at $1/s$ has derivative $e^{kt}/s^2$, and changing that initial value by $\kappa$ adds $\kappa e^{kt}$.
\item In IV, reflection gives $G(t)=\Fm(\theta-t)$. Relative to the preceding equation the forcing changes by $(G-1)/2$. Variation of constants with zero initial difference gives \eqref{eq:arm-correction}.
\item V is the mirror of I.
\end{itemize}
Continuity of $g$ at the phase boundaries $\varphi,\psi$ is the mirror image of continuity of $f$ at $\theta-\varphi,\theta-\psi$.
\end{proof}

\begin{definition}[Matching equation and $G_\theta$]\label{def:match}
Normalize a five-phase cap $K=K_{\varphi,\psi}$ by $y(0)=(0,1)$. For now suppose it exists. The existence and uniqueness of this cap for prescribed cuts are part of \Cref{prop:fp-unique}. Define the two offset curves
\[
 E_B(t)=c_\alpha(t)-u_\alpha(t),\qquad E_D(t)=c_\beta(t)-u_\beta(t).
\]
They lie on the respective inner walls, with velocities $(\rho_\alpha-1)v_\alpha$ and $(\rho_\beta-1)v_\beta$. Only the portions $t\in[\theta-\psi,\theta]$ of $E_B$ and $t\in[0,\psi]$ of $E_D$ are to be tails.

At its right end the core must meet the $B$-tail. This is the \emph{matching equation}
\begin{equation}\label{eq:M}
 q(\varphi)=E_B(\theta-\psi).
\end{equation}
Reflection gives the left junction $q(\theta-\varphi)=E_D(\psi)$ as well. We write $G_\theta=K\setminus\N(K)$ for the solution with $0<\varphi<\psi<\theta/2$. We prove existence and uniqueness in \Cref{thm:exist,prop:fp-unique} and verify the proposed boundary in \Cref{sec:fp-verify}.
\end{definition}

The two times in \eqref{eq:M} are different. To compare the two points, follow the offset curve from one time to the other and resolve its displacement along and perpendicular to the first wall.

\begin{proposition}[Reduced matching equation]\label{prop:Mstar}
For a five-phase cap, \eqref{eq:M} is equivalent to
\begin{equation*}
\int_\varphi^{\theta-\psi}\big(G(t)-1\big)\,e^{i(t-\varphi)}\,dt\;=\;f(\varphi)-\tau,\qquad G=\frac{g-\tau}{s}.\tag{M$^*$}\label{eq:Mstar}
\end{equation*}
The imaginary and real parts give the two moments
\begin{equation*}
\text{(I)}\ \int_\varphi^{\theta-\psi}(G-1)\sin(t-\varphi)\,dt=0,\qquad\text{(R)}\ \int_\varphi^{\theta-\psi}(G-1)\cos(t-\varphi)\,dt=f(\varphi)-\tau .
\end{equation*}
\end{proposition}
\begin{proof}
Since $w=u_\alpha+\tau v_\alpha$, we have $q-E_B=(f-\tau)v_\alpha$. On phases II--III, $E_B'=(G-1)v_\alpha$. Thus \eqref{eq:M} is equivalent to
\[
 \int_\varphi^{\theta-\psi}(G(t)-1)v_{\alpha(t)}\,dt
    =(f(\varphi)-\tau)v_{\alpha(\varphi)} .
\]
Dividing by the unit complex number $v_{\alpha(\varphi)}$ gives \eqref{eq:Mstar}.
\end{proof}
At $\varphi=\psi=0$ the formulas reduce to the one-phase data (with the limiting values at $\theta=\pi/2$). Then (I) has left side $\theta\Ex(k\theta)/s+c-2$ by integration of the one-phase arm. This is precisely the clearance slope $D-2$ of \Cref{lem:phistar}, so its zero is $\varphi^*$.

\begin{remark}[Unknowns $(\kappa,\varphi,\psi)$]\label{rem:sys3}
The matching equation uses $f_{\rm m}(\varphi)$ and the reflection of $f$ on phases III--IV. Both are affine in $\kappa$ by \eqref{eq:arm-correction}.
Phase I enters only through continuity of the two arms at $\varphi$. Eliminating $\lambda$ from their phase-I formulas gives
\begin{equation*}
\sin(\theta-\varphi)\Big(f(\varphi)-\tfrac{1+\cos\varphi}{2s}\Big)=\sin\varphi\Big(g(\varphi)+\tfrac{\sin\varphi}2+\tfrac{c(1+\cos\varphi)}{2s}\Big).\tag{P}\label{eq:P}
\end{equation*}
Thus the three real equations (P), (I), (R) determine the parameters $(\kappa,\varphi,\psi)$. The first equation is affine in $\kappa$, leaving two equations in the cuts.
\end{remark}

\section{The core and tails under the width condition}\label{sec:Q}
Fix the cut $\varphi\in(0,\theta/2)$ and put $\chi=\theta-\varphi$. To apply the upper bound of \Cref{z:thm:AleQ} we must separate the two tail half-planes in the strip. We do this in two ways. For an unknown maximizing cap we use the area of a trapezoid containing it. For our candidate the two cut lines are determined by the endpoints of the bottom edge.

\begin{proposition}[The width condition]\label{prop:W}
Let $\chi=\theta-\varphi$.
\begin{enumerate}[label=(\alph*)]
\item If a $\theta$-cap $K$ violates \eqref{z:eq:W}, then $|K|\le(2+\cos\chi)/\sin\chi$.
\item Hence every $\theta$-cap with $|K|\ge H(\theta)$ satisfies \eqref{z:eq:W}, provided
\begin{equation*}
H(\theta)>\frac{2+\cos\chi}{\sin\chi}.\tag{W-bal}\label{eq:Wbal}
\end{equation*}
\item For the five-phase cap of Definition~\ref{def:match}, $a(\varphi)+b(\theta-\varphi)=\ell_{\rm bot}\sin\chi$, where $\ell_{\rm bot}=\frac{2\cos\theta}{s}+\frac2s\int_0^\theta f(t)\cos t\,dt$ is the length of its bottom edge. So it satisfies \eqref{z:eq:W} iff
\begin{equation*}
\int_0^\theta f(t)\cos t\,dt\ >\ s\cot\tfrac\chi2-c.\tag{W-G}\label{eq:WG}
\end{equation*}
\end{enumerate}
\end{proposition}
\begin{proof}
(a) $K$ lies in $\{0\le y\le1,\ p\cdot u_{\alpha(\varphi)}\le a(\varphi),\ p\cdot u_{\beta(\theta-\varphi)}\le b(\theta-\varphi)\}$. Its horizontal slice at height $y$ has length at most $\max\{0,(a+b-2y\cos\chi)/\sin\chi\}$. Replacing $a+b$ by its upper bound $2+2\cos\chi$ gives a positive numerator for every $y$. Integration over $[0,1]$ gives $(2+\cos\chi)/\sin\chi$.

(b) follows from (a). In particular this applies to every balanced maximum $\theta$-cap. Its area dominates its sofa area, which is at least $H(\theta)$ by \Cref{z:thm:R2} and the full-turn construction of \Cref{lem:hamm}.

(c) In phase I the $\alpha$-contact stays at the right endpoint of the bottom edge since $\rho_\alpha=0$. Reflection fixes the $\beta$-contact at the left endpoint during phase V. Projecting these two floor points onto the cut normals therefore gives
\[
 a(\varphi)+b(\chi)=\big(c_\alpha(0)-c_\beta(\theta)\big)_1\sin\chi
 =\ell_{\rm bot}\sin\chi .
\]
The two contacts are displaced horizontally from their respective outer corners by $c/s$ and $-c/s$, since $f(0)=g(\theta)=1/s$. By \eqref{eq:arm} and reflection,
\[
 y_1(0)-y_1(\theta)
 =\frac1s\int_0^\theta\big(g(t)\cos(\theta-t)+f(t)\cos t\big)\,dt
 =\frac2s\int_0^\theta f(t)\cos t\,dt .
\]
Adding $2c/s$ gives the asserted length. Now \eqref{z:eq:W} reads $\ell_{\rm bot}>2\cot(\chi/2)$, giving \eqref{eq:WG}.
\end{proof}

\section{The optimality criterion}\label{sec:DQ}
The next theorem states four conditions under which the five-phase cap maximizes $\Q_\theta$. We verify them for the matched cap in \Cref{sec:fp-verify}.
\begin{theorem}\label{thm:DQ}
Let $(\varphi,\psi)$ solve \eqref{eq:M}, let $K$ be the five-phase cap, and suppose:
\begin{enumerate}[label=(S\arabic*)]
\item $f,g\ge\tau$ on $[0,\theta]$ and $f,g>\tau$ on $(0,\theta)$. Then $\rho_\alpha,\rho_\beta\ge0$, and $K$ is a cap satisfying the injectivity condition.
\item $g\le\tau+s$ on phase IV, so that $1-\rho_\alpha\ge0$ there. By symmetry $f\le\tau+s$ on phase II.
\item The niche is contained in $K$. It consists of the inside of the simple curve formed by the $D$-tail, the reversed core, the $B$-tail and the floor segment joining the free ends, together with the open floor segment. The arcs $\mathbf d_{D_K}$ and $\mathbf b_{B_K}$ of \Cref{z:def:Q} are the indicated tails, with contact at $E_D(t)$ and $E_B(t)$ for their respective wall normals.
\item $K$ satisfies \eqref{z:eq:W}, i.e.\ \eqref{eq:WG}; and \eqref{eq:Wbal} holds, so that $\mathcal K^{\rm i}_\theta$ contains the balanced maximum caps.
\end{enumerate}
Then $(K,B_K,D_K)$ maximizes $\Q_\theta$ on $\Lc_\theta$, and $\Q_\theta(K,B_K,D_K)=|G_\theta|$. Consequently every $K'\in\mathcal K^{\rm i}_\theta$ with $\N(K')\subseteq K'$ has $\A(K')\le|G_\theta|$.
\end{theorem}
\begin{proof}
\emph{Contact lengths.} By (S3) the arc of $B=B_K$ follows $E_B$ from time $\theta-\psi$ to $\theta$. Its velocity is $-(1-\rho_\alpha)v_\alpha$, so by (S2) its length density is $1-\rho_\alpha$. The same point $X_B=E_B(\theta-\psi)=q(\varphi)$ supports the two normals $-u_{\alpha(\varphi)}$ and $-u_{\alpha(\theta-\psi)}$, and hence all intervening normals. The contact joins $E_B$ continuously. Thus
\[
 d\breve\sigma_B=(1-\rho_\alpha)\mathbf1_{[\theta-\psi,\theta]}\,dt .
\]
On this arc $a+p=1$ by contact. Reflection gives the corresponding statements for $D=D_K$.

\emph{Balance.} With $I=[\varphi,\theta-\varphi]$ the table in \Cref{def:phases} gives
\[
 \rho_\alpha=G\mathbf1_I+(1-\rho_\alpha)\mathbf1_{[\theta-\psi,\theta]}
\]
almost everywhere, and likewise for the other wall. For instance, on phase IV the core and tail are both present, so $\rho_\alpha=G+1-\rho_\alpha$. There are no end atoms, since a five-phase cap has no end edges (\Cref{def:phases}). The matching equation and its reflection join both tails to the core. Hence \Cref{cor:contact-balance} gives nonpositive first variation in every feasible direction, and concavity gives maximality by \Cref{z:lem:quad}.

\emph{Value.} By (S3), the niche of $K$ is bounded by the two tails, the core and the bottom segment, and the two connecting segments in $\Q_\theta$ are degenerate. The remaining terms $\J(\mathbf d_D)-\J(q_K|_I)+\J(\mathbf b_B)$ are $\J$ of the upper boundary of $\N(K)$, a graph traversed from left to right with both ends on the floor. The bottom segment closing it contributes $0$. By the formula $\J(\Gamma)=\tfrac12[xy]_{\rm start}^{\rm end}-\int_\Gamma y\,dx$ of \Cref{z:sec:J}, the sum is $-|\N(K)|$. Thus $\Q_\theta(K,B_K,D_K)=|K|-|\N(K)|=|G_\theta|$. The last statement follows from \Cref{z:thm:AleQ}.
\end{proof}

\begin{remark}
On $(\varphi,\theta-\psi)$ the core alone balances the outer measure. Thus $a+p\le1$ may be strict there. Equality is needed only where the tail has length.
\end{remark}

\section{Existence of the phase angles}\label{sec:fp-exist}
We solve the two moment equations at each fixed angle, starting with the component that determines $\varphi$ from $\psi$.
Rotate \eqref{eq:Mstar} by $e^{-i\theta}$ and substitute $x=\theta-t$, using $G(\theta-x)=F(x)$. Let $\rho$ be the left side of \eqref{eq:Mstar} minus the right side. The rotated components $N=\mathrm{Re}(e^{-i\theta}\rho)$ and $T=-\mathrm{Im}(e^{-i\theta}\rho)$ are
\begin{align*}
N(\varphi,\psi)&=\int_\psi^{\theta-\varphi}(F(x)-1)\cos(x+\varphi)\,dx-sF(\varphi)\cos\theta,\\
T(\varphi,\psi)&=\int_\psi^{\theta-\varphi}(F(x)-1)\sin(x+\varphi)\,dx-sF(\varphi)\sin\theta .
\end{align*}
Here $F=(f-\tau)/s$, the constant $\kappa$ is eliminated by the affine equation \eqref{eq:P}, and $f$ is given on phases III--IV by Proposition~\ref{prop:closed}.

The reason for the rotation is visible when the two cuts vanish. At $\varphi=\psi=0$ the real residual is $\cot\theta$ times the imaginary residual, so $T=0$ identically in $\theta$. Varying $\psi$ at the origin also changes the residual only in direction $e^{i\theta}$. Indeed, with $\varphi=0$ the correction in \eqref{eq:arm-correction} has size $O(\psi)$ on an interval of length $\psi$, and the first-order change comes from the moving integration limit. Thus $T$ has no term linear in $\psi$. As \Cref{rem:lead} shows, $N=0$ fixes the leading term of $\psi$ in $\theta-\varphi^*$, and $T=0$ fixes the leading term of $\varphi$ in $\psi^2$.

\begin{theorem}[Existence]\label{thm:exist}
For $\varphi^*<\theta\le\pi/2$ there is a real-analytic solution $(\varphi,\psi)$ of \eqref{eq:Mstar} and \eqref{eq:P} with $0<\varphi<\psi$, tending to $(0,0)$ as $\theta\downarrow\varphi^*$. It satisfies
\[
 s\varphi\le\frac{\psi^2}{4}(1-c-2\psi/3)\le\frac{(1-c)^3}{12},
 \qquad s\varphi<\frac{1-c}{16},
\]
and
\begin{equation*}
 \psi+\varphi<\theta/2.\tag{V1}\label{eq:V1}
\end{equation*}
\end{theorem}
The proof of this theorem and the next proposition is in \Cref{app:hand}. On the graph $T=0$ the moment $N$ is negative at the origin and positive when the graph first reaches $\varphi+\psi=\theta/2$. Every zero is an upward crossing, giving both existence and uniqueness (\Cref{sec:hand-unique,sec:exist}).

\begin{proposition}[Uniqueness]\label{prop:fp-unique}
Let $\varphi^*<\theta\le\pi/2$. For every $(\varphi,\psi)$ with $0<\varphi<\psi<\theta/2$ there is exactly one five-phase cap with parameters $(\varphi,\psi)$ and $y(0)=(0,1)$. It has $f(\varphi)>\tau$, $f(\theta-\varphi)>\tau$, and $f$ strictly increasing on $[\varphi,\theta-\varphi]$. The matching equation \eqref{eq:M} has exactly one solution $(\varphi,\psi)$ with $0<\varphi<\psi<\theta/2$, namely the solution of \Cref{thm:exist}. At it, $\det\partial(N,T)/\partial(\varphi,\psi)>0$ and $F(\psi)<1$.
\end{proposition}
In particular $G_\theta$ is well defined. \Cref{lem:mono} below extends the monotonicity to the entire turn.

\section{Verification of (S1)--(S4)}\label{sec:fp-verify}
We first show that the arm length is monotone, which gives (S1) and (S2). Then we show that every wedge misses the core and tails. This identifies the region swept out by the wedges and gives (S3).

\begin{lemma}[Monotonicity of the arm length]\label{lem:mono}
For every five-phase cap, $f$ is strictly increasing on $[0,\theta]$. In particular $f,g\ge1/s\ge\tau$, strictly above $\tau$ in the open interval, giving (S1). If $F(\psi)\le1$ then $G\le1$ on phase IV, giving (S2).
\end{lemma}
\begin{proof}
We need only the nonnegativity of the two arms at the first junction. This holds for a cap, and the same argument applies to the formal solutions of \Cref{prop:closed} as soon as $f(\varphi),g(\varphi)\ge0$.

On phase I the ratio $f'(t)/\cos t=\lambda-\tan t/(2s)$ decreases strictly. Its left limit at $\varphi$ is nonnegative since $sf'(\varphi^-)=g(\varphi)+cf(\varphi)$. Thus $f$ increases from $1/s$ up to that junction.

Thereafter the arm equation reads
\[
 sF'-cF=1+G-\rho_\alpha .
\]
Up to $\theta-\psi$ the right side is one. Thus $F$ stays positive and increases, since $c\ge0$. On the remaining interval the reflected times lie in $[0,\psi]$, where we already know $F\ge0$. Hence $G\ge0$ there and the phase table gives $\rho_\alpha\le(1+G)/2$. The right side is therefore at least $1/2$, proving strict increase all the way to $\theta$. Reflection gives the assertions about $g$ and $G$.
\end{proof}

We prove clearance for both five-phase orders at once, so that the next two lemmas also serve the obtuse range in \Cref{part:obtuse}. The order of $\psi$ and $\theta-\psi$ will play no role. Use $0<\theta<\pi$, $0<\varphi<\psi<\chi=\theta-\varphi$ and $L=\chi-\psi$. Write $B_p(t)=(p-q(t))\cdot u_{\beta(t)}$. We use the kinematic identities
\[
 q'=Gv_\alpha+Fv_\beta,\qquad E_D=q+sGv_\beta,\qquad
 E_D'=-(1-\rho_\beta)v_\beta
\]
and their reflections. Throughout the next two lemmas we assume the symmetry $G(x)=F(\theta-x)$. For the five-phase caps of this chapter it holds by \Cref{prop:closed}.

\begin{lemma}[Clearance on the core and the adjacent tail]\label{lem:five-clearance}
Let the arms be continuous and piecewise $C^1$. Suppose $L\le\pi/2$, $E_D(\psi)=q(\chi)$ and $F$ is strictly increasing on $[\varphi,\chi]$. Assume that $\rho_\beta$ equals $1/2$, $(1+F)/2$ and $F$ on the successive intervals cut out by $0,\varphi,\psi,\chi$. Then
\begin{equation}\label{eq:contact-signs}
 F(\psi)<1<G(\varphi),\qquad 0<sF(\varphi)\le (G(\varphi)-1)\sin L .
\end{equation}
For $0\le t\le\chi$ the following inequalities hold.
\begin{enumerate}[label=(\roman*),nosep]
\item $B_{E_D(x)}(t)\ge0$ for $0\le x\le\psi$, with equality only for $x=t$ or $(t,x)=(\chi,\psi)$.
\item $B_{q(x)}(t)\ge0$ for $\max(t,\varphi)\le x\le\chi$, with equality only for $x=t$ or $(t,x)=(\psi,\chi)$.
\end{enumerate}
\end{lemma}
\begin{proof}
The junction lies on the inner wall at two times. For $\psi\le t\le\chi$ its clearance is
\begin{equation}\label{eq:clearance-integral}
 \Gamma(t)=B_{q(\chi)}(t)=(E_D(\psi)-E_D(t))\cdot u_{\beta(t)}
 =\int_\psi^t(1-F(x))\sin(t-x)\,dx .
\end{equation}
Thus $\Gamma(\psi)=\Gamma'(\psi)=\Gamma(\chi)=0$, and $\Gamma'(\chi)=-q'(\chi)\cdot u_{\beta(\chi)}=-sF(\varphi)$. Apply \Cref{lem:clearance-moment} with $r=1-F$ to get \eqref{eq:contact-signs} and $\Gamma>0$ on $(\psi,\chi)$.

In particular $\rho_\beta<1$ almost everywhere along the tail. Since
\[
 \frac{d}{dx}B_{E_D(x)}(t)=(1-\rho_\beta(x))\sin(x-t),
\]
the unique minimum is at $x=\min(t,\psi)$. Its value is zero up to time $\psi$ and $\Gamma(t)$ thereafter. This proves (i).

On the core both arms are positive and $F/G$ is increasing. By \Cref{lem:wall-projection} it suffices to check the endpoints. The right endpoint is $E_D(\psi)$, covered by (i). The case $t=\chi$ is immediate. For $t<\chi$ the left endpoint gives zero if it is $q(t)$. For $t<\varphi$ it gives
\[
 B_{q(\varphi)}(t)=B_{E_D(\varphi)}(t)+sG(\varphi)\sin(\varphi-t)>0 .
\]
This proves (ii), including the equality cases.
\end{proof}

\begin{lemma}[One line separates the opposite tail]\label{lem:tail-separation}
Under the preceding hypotheses suppose $\varphi+2L\le\pi$ and, for $0\le x\le\varphi$,
\[
 F(x)\le F(\varphi),\qquad sG(x)\ge (G(\varphi)-1)\sin(\psi+x).
\]
Then for $0\le x\le\varphi$ and $\theta-\psi\le t\le\theta$, the normal $n=u_{\alpha(\theta-\psi)}=(\sin\psi,\cos\psi)$ satisfies
\[
 n\cdot q(x)\le n\cdot q(\varphi)\le n\cdot E_B(t).
\]
In particular the open wedge at $x$ misses the entire $B$-tail.
\end{lemma}
\begin{proof}
The angle $\theta-\psi-x$ lies in $[L,\pi-L]$, and $0\le\psi+x\le\theta<\pi$. By the hypotheses and \eqref{eq:contact-signs}, $G(x)\ge0$ and $F(x)\le F(\varphi)$, so
\[
 n\cdot q'(x)=G(x)\sin(\theta-\psi-x)-F(x)\sin(\psi+x)
 \ge G(x)\sin L-F(\varphi)\sin(\psi+x)\ge0 .
\]
For the last step multiply the hypothesis on $sG(x)$ by $\sin L/s$ and use $sF(\varphi)\le(G(\varphi)-1)\sin L$ from \eqref{eq:contact-signs}.
On the other side of the line, reflection gives $E_B(\theta-\psi)=q(\varphi)$ and $\rho_\alpha<1$ almost everywhere along the tail. Thus
\begin{equation}\label{eq:tail-projection}
 n\cdot(E_B(t)-q(\varphi))
 =\int_{\theta-\psi}^t(1-\rho_\alpha(r))\sin(r-\theta+\psi)\,dr\ge0 .
\end{equation}
Since $\alpha(x)<\alpha(\theta-\psi)<\beta(x)$ and $\beta(x)-\alpha(x)=\theta<\pi$, $n$ is a positive combination of the two wall normals. Every point of the open wedge therefore has strictly smaller projection than $q(x)$.
\end{proof}

\begin{theorem}[Validity: wedges avoid the niche boundary]\label{thm:valid}
Let $K$ be a five-phase cap solving \eqref{eq:M}. Let $\Sigma$ be the curve made of the $D$-tail $E_D|_{[0,\psi]}$, the core $q|_{[\varphi,\theta-\varphi]}$ and the $B$-tail $E_B|_{[\theta-\psi,\theta]}$. Then:
\begin{enumerate}[label=(\alph*)]
\item $F(\psi)<1$, so (S2) follows from \Cref{lem:mono}.
\item \emph{(Gerver's clearance.)} $\Gamma(t):=(q(\theta-\varphi)-q(t))\cdot u_{\beta(t)}\ge0$ for $t\in[\psi,\theta-\varphi]$. Explicitly,
\[ \Gamma(t)=\int_\psi^t\sin(t-x)\,\big(1-F(x)\big)\,dx . \]
\item For every $t\in[0,\theta-\varphi]$ and every point $p$ of the $D$-tail or of $q|_{[t,\theta-\varphi]}$, we have $(p-q(t))\cdot u_{\beta(t)}\ge0$, so $p\notin W_K(t)$. By mirror symmetry, the same holds for every $t\in[\varphi,\theta]$ and every point of the $B$-tail or of $q|_{[\varphi,t]}$, with $u_{\alpha(t)}$.
\item Every open wedge misses $\Sigma$.
\end{enumerate}
\end{theorem}
\begin{proof}
The phase table, matching and \Cref{lem:mono} give all the hypotheses of \Cref{lem:five-clearance}. This proves (a), (b) and the tail assertion of (c). For (c) we also want the corner points before time $\varphi$ when $t<\varphi$. In the acute range \Cref{lem:mono} gives $F,G>0$ and increasing $F/G$ throughout the open turn. Thus \Cref{lem:wall-projection} applies on all of $[t,\chi]$ when $t<\chi$. The first endpoint gives zero and the second is $E_D(\psi)$, already covered by the tail assertion. Reflection gives the other wall.

 Only the early wedges against the $B$-tail and their reflections remain. Here $\varphi+2L<2\theta\le\pi$, $F(x)\le F(\varphi)$ and $G(x)\ge G(\varphi)>1$ for $0\le x\le\varphi$. Since $\psi+x<\theta\le\pi/2$ gives $\sin(\psi+x)\le s$, \Cref{lem:tail-separation} proves (d).
\end{proof}

\begin{remark}[Gerver's clearance]
Part (b) is the analogue, for every $\theta$, of the property of Gerver's sofa that Baek lists in Theorem~8.4.1 and notes was only verified numerically. The point is that $\Gamma$ solves $\Gamma''+\Gamma=1-F$ with a double zero at $\psi$ and a zero at $\theta-\varphi$, and $1-F$ changes sign once.
\end{remark}

We can now identify the niche and prove containment at the same time. The tails start below the ends of the top edge. Thus the rectangle directly under that edge contains the whole niche as soon as the proposed boundary is a graph of height less than one.

\begin{proposition}[The five-phase niche]\label{u2:prop:CG}
At the solution of \Cref{thm:exist} put $x_L=c_\beta(0)_1$, $x_R=c_\alpha(\theta)_1$.
\begin{enumerate}[label=\textup{(\roman*)}]
\item The arc $\Sigma$ of \Cref{thm:valid} is the graph of a continuous $Y$ on $[x_L,x_R]$, with endpoint values zero and $0<Y<1$ in the interior.
\item The rectangle $[x_L,x_R]\times[0,1]$ lies in $K$, and the open arc lies in $\operatorname{int}K$.
\item $\N(K)=\{(x,y):x_L<x<x_R,\ 0\le y<Y(x)\}$.
\end{enumerate}
\end{proposition}
\begin{proof}
By \Cref{lem:mono} the corner travels to the left,
\[
 q_1'=-G\cos(\theta-t)-F\cos t<0\qquad (0<t<\theta).
\]
Its vertical velocity $q_2'=G\sin(\theta-t)-F\sin t$ decreases strictly and changes sign at the midpoint. Thus $q_2$ rises from zero to its midpoint maximum and returns to zero. The maximum is less than one by \Cref{prop:q2}.

By \Cref{thm:valid}(a), $E_D'=(1-\rho_\beta)u_t$ has both coordinates positive in the open tail, off the cuts. The tail rises from $(x_L,0)$ to $q(\theta-\varphi)$. Following the core backward increases the abscissa strictly, and the reflected tail completes the graph at $(x_R,0)$. This proves (i). Downward closure of $K$ beneath its top edge gives (ii) by \Cref{z:lem:capfacts}(a).

For (iii), \Cref{thm:valid}(d) excludes every open wedge. The core consists of apices, and $E_D(t)=q(t)+sG(t)v_{\beta(t)}$ lies on a boundary ray since $G(t)>0$ for $0<t\le\psi$. The other tail follows by reflection. Thus \Cref{lem:swept-slices} gives (iii), including the open base. In particular $\N(K)\subset K$. Every apex at an interior time belongs to $\cl\N(K)$ by approach from below, and continuity includes the two endpoint apices as well.
\end{proof}

\paragraph{The boundary in (S3).}
The preceding proposition identifies the swept region. It remains to identify the two tail bodies.

For $0\le x\le\psi$, $E_D(x)$ lies in $K$ by \Cref{u2:prop:CG}(i),(ii), and \Cref{thm:valid}(c) places it in every $H^{\rm d}_K(t)$ for $0\le t\le\theta-\varphi$. Hence $E_D(x)\in D_K$. It attains equality at $t=x$. For $\psi\le t\le\theta-\varphi$ the two extreme normals $-u_{\beta(\psi)}$ and $-u_{\beta(\theta-\varphi)}$ both support $D_K$ at $E_D(\psi)=q(\theta-\varphi)$, so every intermediate normal does too. This identifies the lower arc $\mathbf d_D$ of \Cref{z:def:Q} with the $D$-tail. Indeed the support point traced above varies continuously with the normal, hence gives both one-sided limits at every interior normal and the required one-sided limits at the ends. Reflection identifies $\mathbf b_B$.

\paragraph{Summary.} Let $(\varphi,\psi)$ be the solution of the matching equation given by \Cref{thm:exist}. Conditions (S1) and (S2) follow from \Cref{lem:mono} and \Cref{thm:valid}(a). \Cref{u2:prop:CG} and the identification of the two tail arcs give (S3). (S4) is \Cref{prop:Wproof}.

\section{Comparison with Guttesen's construction}\label{sec:fp-gut}
For $0<\theta\le\pi/2$, \citet{gut} defined a sofa through the path of the inner corner. The path solves one linear equation in each contact phase. Below $\varphi^*$ it has a closed form; above $\varphi^*$ it is fixed by three shooting conditions, which he solved numerically. He conjectured that the resulting sofa is optimal. We show that his sofa is a horizontal translate of $G_\theta$, so his conjecture holds.

The proof translates his construction into ours, in three observations.
\begin{itemize}[nosep]
\item His equation in each phase is our balance condition (\Cref{g:lem:bal}).
\item Above $\varphi^*$, his shooting conditions are our normalization $f(0)=1/s$, the continuity of the corner velocity at $\theta/2$, and our matching equation \eqref{eq:M}.
\item The set he takes as the sofa is $K\setminus\N(K)$ (\Cref{g:lem:S}).
\end{itemize}
The uniqueness of the five-phase cap for each pair of cuts and of the matching solution (\Cref{thm:exist,prop:fp-unique}) then identifies the two constructions. We first state the result and recall his construction, in our notation.

\begin{theorem}[Guttesen's conjecture]\label{g:thm}
Let $0<\theta\le\pi/2$, and let $q$ and $S(q)$ denote Guttesen's corner path and sofa.
\begin{enumerate}[label=(\alph*)]
\item If $\theta\le\varphi^*$, his path is $q=q_{K_\theta}+(\tau,0)$. It is also the only path
 in the phase $(0,0;1)$ with $q(0)=0$ satisfying (C1) and (C2) of \eqref{g:cond}. His sofa is $S(q)=S_\theta+(\tau,0)$.
\item If $\varphi^*<\theta\le\pi/2$, his shooting conditions \eqref{g:cond} have exactly one solution with $0<\varphi<\psi<\theta/2$.
 At it, $(\varphi,\psi)$ is the solution of \Cref{thm:exist}, $q=q_K+(\tau,0)$ for the five-phase cap
 $K$ of \Cref{def:match}, and $S(q)=G_\theta+(\tau,0)$.
\end{enumerate}
Consequently Guttesen's sofa exists for every $0<\theta\le\pi/2$ and is a horizontal translate of $G_\theta$.
By the Main Theorem it is an optimal sofa, unique up to congruence, and its area is $\mu(\theta)$.
\end{theorem}
Guttesen states (C1) and (C2) only for the five-phase branch, but his closed form below $\varphi^*$ satisfies them. The areas in his table are numerical values of $\mu(\theta)$.

\paragraph{Guttesen's construction in our notation.}
Guttesen writes $\varphi$ for the turning angle; we keep $\theta$. His frame is ours: the sofa is fixed in the strip $P=\{0\le y\le1\}$, and the hallway turns counterclockwise. His two wall normals $(-\sin t,\cos t)$ and $(\sin(\theta-t),\cos(\theta-t))$ are our $u_\beta(t)$ and $u_\alpha(t)$, and their rotations by $\pi/2$ are $v_\beta(t)$ and $v_\alpha(t)$. We write $J$ for the rotation by $\pi/2$ (not the arc $J$ of \Cref{fw:def:cap}).

For a $C^1$ path $q$ of the inner corner we use the quantities of the rest of the paper, defined from $q$ alone:
\[
 f=\tau-q'\cdot u_\alpha,\qquad g=\tau+q'\cdot u_\beta,\qquad F=\tfrac{f-\tau}s,\qquad G=\tfrac{g-\tau}s,\qquad y=q+w,
\]
with $w$ as in \Cref{z:lem:corners0}, and
\[
 c_\alpha=y-fv_\alpha,\qquad c_\beta=y+gv_\beta,\qquad E_B=c_\alpha-u_\alpha,\qquad E_D=c_\beta-u_\beta .
\]
For the corner path $q=q_K$ of a cap $K$ whose contacts are continuous, such as $K_\theta$ and the five-phase caps, these are the arm lengths and contact points of $K$ (\Cref{sec:fp-setting}, \eqref{eq:arm}) and, for a five-phase cap, the offset curves of \Cref{def:match}. His envelopes $A_2,A_1,B_2,B_1$ are $c_\alpha,c_\beta,E_B,E_D$ (\Cref{g:lem:kin}(c)). His sofa is the set
\[
 S(q)=P\cap\bigcap_{0\le t\le\theta}\Big(\big\{z:\ (z-q(t))\cdot u_\alpha(t)\le1,\ (z-q(t))\cdot u_\beta(t)\le1\big\}\setminus W_q(t)\Big),
\]
where $W_q(t)=\{z:\ (z-q(t))\cdot u_\alpha(t)<0,\ (z-q(t))\cdot u_\beta(t)<0\}$ is the open wedge at the corner.

He labels a contact phase by three indicators $(\delta_D,\delta_B;\delta_q)\in\{0,1\}^3$, which record whether $E_D$, $E_B$ and $q$ are exposed, that is, lie on the boundary of $S(q)$. On such a phase the path solves
\begin{equation}\label{g:ode}
 Mq''+(\delta_qJ-2MJ)q'+u_\alpha+u_\beta=0,\qquad M=(1+\delta_D)\,u_\beta u_\beta^{\mathsf T}+(1+\delta_B)\,u_\alpha u_\alpha^{\mathsf T}.
\end{equation}
He uses two branches.
\begin{itemize}[nosep]
\item \emph{Reduced branch} ($\theta\le\varphi^*$): the single phase $(0,0;1)$ on $[0,\theta]$, with
 $q(0)=0$ and $q'(0)=\big(-(c/s+v_0c)/s,\ v_0\big)$, where $v_0=(e^{\theta k}-s^2)/(sc)$.
\item \emph{Five-phase branch} ($\varphi^*<\theta\le\pi/2$): the unknowns are $q'(0)\in\R^2$ and two cuts $0<\varphi<\psi<\theta/2$, which he calls $a,b$. The phases are
 $(1,0;0)$ on $[0,\varphi]$, $(1,0;1)$ on $[\varphi,\psi]$ and $(0,0;1)$ on $[\psi,\theta/2]$, with $q(0)=0$ and $q,q'$ continuous. The second half is the mirror image, $q(\theta-t)=\mathcal R q(t)$, where $\mathcal R$ is the reflection in the vertical line through $q(\theta/2)$. The shooting conditions are
 \begin{equation}\label{g:cond}
 \text{(C1) } [c_\alpha(0)]_y=0,\qquad \text{(C2) } [q'(\theta/2)]_y=0,\qquad \text{(C3) } q(\varphi)=\mathcal R E_D(\psi).
 \end{equation}
\end{itemize}
After reflection the five phases are $(1,0;0)$, $(1,0;1)$, $(0,0;1)$, $(0,1;1)$ and $(0,1;0)$ (\Cref{g:lem:refl}(c)). So $\delta_D$ is on during the first two phases, while $E_D$ traces the $D$-tail of \Cref{def:match}; $\delta_q$ is on during the middle three, while $q$ traces the core; and $\delta_B$ is on during the last two.

\paragraph{Four lemmas.} The first collects the kinematics of a corner path.

\begin{lemma}[Kinematics of a corner path]\label[lemma]{g:lem:kin}
Let $q$ be $C^1$ on an interval and $C^2$ off a finite set, and put
\[
 \rho_\alpha=1+u_\alpha\cdot q''+2v_\alpha\cdot q',\qquad \rho_\beta=1+u_\beta\cdot q''+2v_\beta\cdot q'.
\]
Then:
\begin{enumerate}[label=(\alph*),nosep]
\item $q'=Gv_\alpha+Fv_\beta$;
\item $f'=(g+cf)/s-\rho_\alpha$ and $g'=\rho_\beta-(f+cg)/s$, so \eqref{eq:arm} holds with these $\rho$;
\item $c_\alpha=q+u_\alpha+(q'\cdot u_\alpha)v_\alpha$ and $c_\beta=q+u_\beta+(q'\cdot u_\beta)v_\beta$, which are Guttesen's outer envelopes; moreover $c_\alpha'=\rho_\alpha v_\alpha$ and $c_\beta'=\rho_\beta v_\beta$.
\end{enumerate}
Conversely, continuous piecewise $C^1$ arms $(f,g)$ and a starting point determine the path
$q=q(0)+\int_0^t(Gv_\alpha+Fv_\beta)$, and the construction above returns $(f,g)$.
\end{lemma}
\begin{proof}
(a) Both sides have projection $-sF$ on $u_\alpha$ and $sG$ on $u_\beta$, by \Cref{lem:ip}.

(b) Since $u_\alpha'=v_\alpha$ and $v_\alpha'=-u_\alpha$, we have $f'=-u_\alpha\cdot q''-v_\alpha\cdot q'$. Using
$\tau(1+c)=s$ and $u_\beta-cu_\alpha=sv_\alpha$ we get
$(g+cf)/s=1+v_\alpha\cdot q'$, and the first identity follows. The second is the same computation with
$u_\alpha-cu_\beta=-sv_\beta$.

(c) By \Cref{z:lem:corners0}, $w=u_\alpha+\tau v_\alpha=u_\beta-\tau v_\beta$, so
$c_\alpha=y-fv_\alpha=q+u_\alpha+(\tau-f)v_\alpha$ and $c_\beta=y+gv_\beta=q+u_\beta+(g-\tau)v_\beta$; here $\tau-f=q'\cdot u_\alpha$ and $g-\tau=q'\cdot u_\beta$. Differentiating, and writing
$q'=(q'\cdot u)u+(q'\cdot Ju)Ju$ for $u=u_\alpha,u_\beta$, gives $c_\alpha'=(1+u_\alpha\cdot q''+2v_\alpha\cdot q')v_\alpha$ and likewise for $c_\beta$.

The converse is (a) read backward.
\end{proof}

The second lemma is the heart of the comparison.

\begin{lemma}[Guttesen's equation is the balance condition]\label[lemma]{g:lem:bal}
On an interval where $q$ is $C^2$, \eqref{g:ode} with indicators $(\delta_D,\delta_B;\delta_q)$ holds if and only if
\[
 \rho_\beta=\delta_qF+\delta_D(1-\rho_\beta),\qquad \rho_\alpha=\delta_qG+\delta_B(1-\rho_\alpha).
\]
In particular the phases $(1,0;0)$, $(1,0;1)$, $(0,0;1)$, $(0,1;1)$ and $(0,1;0)$ give exactly the columns
I--V of the table in \Cref{def:phases}.
\end{lemma}
\begin{proof}
Since $J^{\mathsf T}=-J$ we have $-u^{\mathsf T}J=(Ju)^{\mathsf T}$, so
\[
 Mq''-2MJq'=(1+\delta_D)(\rho_\beta-1)u_\beta+(1+\delta_B)(\rho_\alpha-1)u_\alpha .
\]
For any $p$,
$u_\alpha(u_\beta\cdot p)-u_\beta(u_\alpha\cdot p)=(u_\beta\times u_\alpha)Jp=-sJp$, because $u_\beta\times u_\alpha=-s$.
With $u_\beta\cdot q'=sG$ and $u_\alpha\cdot q'=-sF$ this gives $Jq'=-Gu_\alpha-Fu_\beta$. Hence the left side of
\eqref{g:ode} equals
\[
 \big((1+\delta_D)\rho_\beta-\delta_D-\delta_qF\big)u_\beta+\big((1+\delta_B)\rho_\alpha-\delta_B-\delta_qG\big)u_\alpha ,
\]
and $u_\alpha,u_\beta$ are independent. For the table: $(1,0;0)$ gives $\rho_\beta=1/2$ and $\rho_\alpha=0$;
$(1,0;1)$ gives $\rho_\beta=(1+F)/2$ and $\rho_\alpha=G$; $(0,0;1)$ gives $\rho_\beta=F$ and $\rho_\alpha=G$. The last two phases are the mirror images.
\end{proof}

The third lemma identifies his set with the sofa of the cap.

\begin{lemma}[The sofa of a corner path]\label[lemma]{g:lem:S}
If $q=q_K$ for a cap $K$, then $S(q)=K\setminus\N(K)$.
\end{lemma}
\begin{proof}
Since $q\cdot u_\alpha=h_K(\alpha(t))-1$ and $q\cdot u_\beta=h_K(\beta(t))-1$, the two inequalities in the definition of $S(q)$ at time $t$ define the half-planes $H_K(\alpha(t))$ and $H_K(\beta(t))$, and $W_q(t)$ is the open wedge $W_K(t)$. As $t$ runs over $[0,\theta]$ the
normals $\alpha(t),\beta(t)$ cover $[\pi/2-\theta,\pi/2+\theta]$. So
$S(q)=\big(P\cap\bigcap_{\omega\in[\pi/2-\theta,\pi/2+\theta]}H_K(\omega)\big)\setminus\bigcup_tW_K(t)=K\setminus\N(K)$ by \Cref{fw:def:cap}.
\end{proof}

The fourth lemma handles his reflected second half.

\begin{lemma}[Reflection]\label[lemma]{g:lem:refl}
Let $q$ be $C^1$ on $[0,\theta]$ and $C^2$ off a finite set, and let $\mathcal R$ be the reflection in the vertical line
through $q(\theta/2)$. The reflected path $\tilde q(t)=\mathcal Rq(\theta-t)$ has arms
$\tilde f(t)=g(\theta-t)$ and $\tilde g(t)=f(\theta-t)$, radii $\tilde\rho_\alpha(t)=\rho_\beta(\theta-t)$ and
$\tilde\rho_\beta(t)=\rho_\alpha(\theta-t)$, and curves $\tilde c_\alpha(t)=\mathcal Rc_\beta(\theta-t)$ and
$\tilde E_B(t)=\mathcal RE_D(\theta-t)$. Hence:
\begin{enumerate}[label=(\alph*),nosep]
\item $q(\theta-t)=\mathcal Rq(t)$ for all $t$ if and only if $g(t)=f(\theta-t)$ for all $t$;
\item in that case $E_B(\theta-t)=\mathcal RE_D(t)$ and $c_\alpha(\theta-t)=\mathcal Rc_\beta(t)$;
\item $q$ satisfies \eqref{g:ode} with phase $(\delta_D,\delta_B;\delta_q)$ near $\theta-t$ if and only if $\tilde q$ satisfies
 it with phase $(\delta_B,\delta_D;\delta_q)$ near $t$.
\end{enumerate}
\end{lemma}
\begin{proof}
Let $\Lambda=\mathrm{diag}(-1,1)$. Then $\tilde q'(t)=-\Lambda q'(\theta-t)$, $\Lambda u_\alpha(t)=u_\beta(\theta-t)$
and $\Lambda v_\alpha(t)=-v_\beta(\theta-t)$. Hence $\tilde f(t)=\tau+q'(\theta-t)\cdot u_\beta(\theta-t)=g(\theta-t)$,
and likewise for $\tilde g$. The radii follow from \Cref{g:lem:kin}(b). By \Cref{g:lem:kin}(c),
\[
 \tilde c_\alpha(t)=\tilde q(t)+u_\alpha(t)+(\tilde q'(t)\cdot u_\alpha(t))v_\alpha(t)
 =\mathcal R\big(q+u_\beta+(q'\cdot u_\beta)v_\beta\big)(\theta-t)=\mathcal Rc_\beta(\theta-t),
\]
and subtracting $u_\alpha(t)=\Lambda u_\beta(\theta-t)$ gives the statement for $\tilde E_B$.

(a) Both paths pass through $q(\theta/2)$ at $t=\theta/2$, so they coincide if and only if their velocities do, that is (\Cref{g:lem:kin}), if and only if their arms do.

(b) If $\tilde q=q$ then $c_\alpha=\tilde c_\alpha$ and $E_B=\tilde E_B$.

(c) We have $\tilde F(t)=G(\theta-t)$ and $\tilde G(t)=F(\theta-t)$, so the two conditions of \Cref{g:lem:bal} for
$\tilde q$ at $t$ are those for $q$ at $\theta-t$ with $\delta_D,\delta_B$ exchanged.
\end{proof}

\paragraph{Translations.} For a constant vector $e$, the path $q+e$ has the same arms and radii as $q$, and its
curves $c_\alpha,c_\beta,E_B,E_D$ and its reflection $\mathcal R$ are translated by $e$. If $e$ is horizontal, the translation
also preserves $P$, so $S(q+e)=S(q)+e$. It also preserves the cap conditions, so a translate of the corner path of a cap is the corner path of the
translated cap. We use this with $e=(\tau,0)$.

\begin{proof}[Proof of \Cref{g:thm}]
\emph{(a) The reduced branch.} By \Cref{g:lem:bal} the phase $(0,0;1)$ means $\rho_\alpha=G$ and $\rho_\beta=F$. These are the stationary radii
of \Cref{sec:stationary}, and \eqref{eq:arm} decouples into $f'=kf+\tau/s$ and $g'=-kg-\tau/s$.
His initial velocity gives, with $u_\alpha(0)=(s,c)$ and $u_\beta(0)=(0,1)$,
\begin{gather*}
 f(0)=\tau-\big(sq_x'(0)+cq_y'(0)\big)=\tau+\tfrac cs=\tfrac1s,\\
 g(0)=\tau+v_0=\frac{c(1-c)+e^{\theta k}-s^2}{sc}=\frac{e^{\theta k}-1+c}{sc}.
\end{gather*}
These are $f_\theta(0)$ and $f_\theta(\theta)=g_\theta(0)$. By uniqueness for the linear equations,
$(f,g)=(f_\theta,g_\theta)$ on $[0,\theta]$. By \Cref{g:lem:kin} the velocities agree, so $q-q_{K_\theta}$ is
constant, equal to $q(0)-q_{K_\theta}(0)=(0,0)-(-\tau,0)$. Here the normalization $y_{K_\theta}(0)=(0,1)$ of the cap gives
$q_{K_\theta}(0)=y_{K_\theta}(0)-w(0)=(-\tau,0)$, since $w(0)=(\tau,1)$.

For the conditions, (C1) is $f(0)=1/s$, because $[c_\alpha(0)]_y=1-sf(0)$, with
$y(0)=q(0)+w(0)=(\tau,1)$ and $v_\alpha(0)=(-c,s)$. Also (C2) is $F(\theta/2)=G(\theta/2)$, because
$q_y'=G\sin(\theta-t)-F\sin t$. On $[0,\theta/2]$ these two conditions fix the solutions $f=f_\theta$ and
$g(t)=f_\theta(\theta-t)$ of the decoupled equations, so they fix $q'(0)$ uniquely. Finally
$S(q)=(K_\theta\setminus\N(K_\theta))+(\tau,0)=S_\theta+(\tau,0)$ by \Cref{g:lem:S}, and his area formula is
$A_1(\theta)$ verbatim.

\emph{(b) Fixed cuts.} Fix $0<\varphi<\psi<\theta/2$. Call an arm pair $(f,g)$ on $[0,\theta]$ \emph{admissible} if it is continuous, $C^1$ on each open phase, has the radii of \Cref{def:phases}, and satisfies
$f(0)=g(\theta)=1/s$. We claim that, through \Cref{g:lem:kin} and the translation by $(\tau,0)$, his paths satisfying (C1) and (C2) correspond exactly to the admissible arm pairs.

Given his path, $q$ and $q'$ are continuous on $[0,\theta/2]$ by construction. Differentiating
$q(\theta-t)=\mathcal Rq(t)$ at $t=\theta/2$ gives
$q'(\theta/2^+)=\big(q_x',-q_y'\big)(\theta/2^-)$, so (C2) is exactly the continuity of $q'$ at $\theta/2$.
Hence the arms are continuous on $[0,\theta]$. By \Cref{g:lem:bal} and \Cref{g:lem:refl}(c) they have the five-phase radii,
(C1) gives $f(0)=1/s$, and \Cref{g:lem:refl}(a) gives $g(\theta)=f(0)=1/s$. So the arm pair is admissible.

Conversely, let $(f,g)$ be admissible. By \Cref{prop:closed}, whose first paragraph uses only the arm equations,
$k\ge0$ and $\psi-\varphi<\theta/2$, we have $g(t)=f(\theta-t)$. Let $q$ be the path with these arms and $q(0)=0$.
On $[0,\theta/2]$ it solves his phase equations by \Cref{g:lem:bal}, so it is his propagated path from $q'(0)$.
By \Cref{g:lem:refl}(a) his reflected second half is $q$ itself. (C1) holds since $f(0)=1/s$, and
(C2) holds since $F(\theta/2)=G(\theta/2)$.

Every admissible arm pair is given by the formulas of \Cref{prop:closed}, with $(\kappa,\lambda)$ solving the two
continuity equations at $\varphi$ and $\theta-\varphi$. These equations are affine in $(\kappa,\lambda)$. Eliminating
$\lambda$ gives \eqref{eq:P}, whose coefficient $P_\kappa$ is positive by \eqref{eq:gerver-phase-response}
(\Cref{sec:hand-unique}, Step~1). An affine equation with nonzero slope has exactly one root, and back-substitution gives
$\lambda$. The resulting formulas satisfy the phase equations, $f(0)=1/s$, the symmetry and both continuity
conditions. Hence there is exactly one admissible arm pair; this gives the uniqueness part of the first assertion of \Cref{prop:fp-unique}. Its arms are those of the
five-phase cap $K_{\varphi,\psi}$ constructed in \Cref{sec:hand-unique} after Step~1, normalized by $y(0)=(0,1)$, and $q=q_{K_{\varphi,\psi}}+(\tau,0)$.

\emph{(b) Matching.} For this path, after translating by $(-\tau,0)$, (C3) reads $q_{K_{\varphi,\psi}}(\varphi)=\mathcal RE_D(\psi)$. By \Cref{g:lem:refl}(b) this is
$q_{K_{\varphi,\psi}}(\varphi)=E_B(\theta-\psi)$, the matching equation \eqref{eq:M}. By \Cref{thm:exist,prop:fp-unique} it has exactly one
solution with $0<\varphi<\psi<\theta/2$. So \eqref{g:cond} has exactly one solution in the Gerver order. At it,
$K_{\varphi,\psi}=K$ and $S(q)=G_\theta+(\tau,0)$ by \Cref{g:lem:S}.

\emph{Consequences.} For $\theta\le\varphi^*$ the pattern-I sofa $G_\theta$ is by definition the one-phase sofa $S_\theta$
(\Cref{sec:intro}), a moving sofa of area $A_1(\theta)$ by \Cref{thm:tight}.
In both regimes, parts (a), (b) and (e) of the Main Theorem give $|S(q)|=\mu(\theta)$ and uniqueness up to congruence.
His description of the boundary, with $E_D$ on $[0,\psi]$, $q$ on $[\varphi,\theta-\varphi]$, $E_B$ on $[\theta-\psi,\theta]$, the outer
envelopes $c_\alpha,c_\beta$ and three segments, is \Cref{u2:prop:CG} together with the identification of the tails in (S3). So
the area he computes by Green's formula is $|S(q)|$.
\end{proof}

\begin{remark}[What the comparison adds to Guttesen's argument]
His equations agree with the true balance conditions in every phase. This includes the
pure-tail phases $(1,0;0)$ and $(0,1;0)$, where \eqref{g:ode} forces the opposite outer contact to be a vertex
($\rho_\alpha=0$ in phase I). Our proof supplies three things that his paper leaves open.
\begin{enumerate}[nosep]
\item \emph{Symmetry.} He imposes the reflection. \Cref{prop:closed} shows that it is forced.
\item \emph{Existence and uniqueness of the shooting solution.} He solves \eqref{g:cond} numerically.
 \Cref{thm:exist,prop:fp-unique} give exactly one solution for every $\varphi^*<\theta\le\pi/2$.
\item \emph{Feasibility above $\varphi^*$.} He states feasibility only for the reduced branch and ``locally above'' $\varphi^*$. \Cref{thm:valid,u2:prop:CG}
 show that his curve, made of the core, the two tails, the two outer envelopes and three segments, bounds $S(q)$ at every such angle.
\end{enumerate}
We do not use his statement on the regularity of the area at $\varphi^*$ ($C^2$ but not $C^3$).
\end{remark}

\chapter{The Rotation Angle}\label{sec:rotation}
A sofa leaving the hallway at a slant can avoid some of the orientations of a full turn. We show that a maximizing cap for a shorter turn has room for the missing rotation at the start whenever its remaining area reaches the Hammersley bound. The argument applies throughout $0<\theta\le\pi/2$, independently of the number of contact phases.

The end strips of a partial turn intersect in a rhombus. Following Baek's Chapter~4, we look for a triangle at its corner that the sofa cannot occupy. Removing this triangle makes room for the extra rotation. The key comparison is with the rectangle of width $2/s$ in \Cref{lem:hamm}. The corner lemma needs area at least $2/s$ and greater than $2$. For an acute turn $2/s>2$, so the area of the rectangle suffices. At a right angle $2/s=2$, and we use the strict gain of the Hammersley sofa over this rectangle.

\section{Elementary bounds}\label{sec:rot-elementary}
Fix a motion as in \Cref{o:def:A-motion}. We use the angle of the hallway in the frame of the sofa, $\phi(\sigma)=\vartheta(0)-\vartheta(\sigma)$. It is the angle $t(\sigma)$ in the proof of \Cref{o:lem:A-reduction}. The net rotation is $\omega=\phi(1)$.

\begin{lemma}[Reduction at the Hammersley area]\label{lem:rev2}
Let $0<\theta\le\pi/2$. If a moving sofa $S$ has $|S|\ge H(\theta)$, every motion has $\omega>0$ and a congruent copy of $S$ rotates by $\min(\omega,\theta)$ in standard position.
\end{lemma}
\begin{proof}
By \Cref{lem:hamm}, $H(\theta)>2/s>\max\{\sqrt2,1/s\}$.

Freeze the sofa as in the proof of \Cref{o:lem:A-reduction}. The frozen copy lies in a horizontal unit strip, and at every parameter $\sigma$ it lies in a hallway with outer normals $u_{\alpha(\phi(\sigma))}$ and $u_{\beta(\phi(\sigma))}$. Suppose first that $\phi$ reaches $(\theta-\pi)/2$. At that parameter the two normals are $u_{-\theta/2}$ and $u_{\theta/2}$. Their bisector is horizontal, parallel to the initial strip, so \Cref{lem:bisector-sections} gives $|S|\le\sec(\theta/2)\le\sqrt2$. Otherwise $\phi>(\theta-\pi)/2$ throughout, since $\phi(0)=0$ and $\phi$ is continuous. Then $\omega\le0$ would put $\theta-\omega$ in $[\theta,(\theta+\pi)/2)$, giving $|S|\le\max(1/s,\sec(\theta/2))$ by the exit bound of \Cref{o:prop:A-elementary}. Both bounds are impossible.

By \Cref{o:lem:A-reduction} the intermediate hallways are available up to $\min(\omega,\theta)$. Translate the copy to make its top support one. If $\omega<\theta$, a horizontal translation also makes the support at $\alpha(\omega)$ one, since the exit normal has positive horizontal component. For $\omega\ge\theta$ the initial strip already supplies both end conditions since $\alpha(\theta)=\beta(0)$. These are precisely the requirements of \Cref{z:def:sofa}.
\end{proof}

\section{Making room for the missing rotation}\label{sec:corner}
We show that a large cap for a shorter turn loses a whole triangle at the corner $O$ of the rhombus to a single wedge, and that removing this triangle makes room for the missing rotation. The argument needs a lower bound on the length of the top edge, which we prove first.

Fix $0<\omega<\theta$ and put $\varepsilon=\theta-\omega$. We use the rhombus $P_\varepsilon$ and reflection $R$ of \Cref{z:sec:fixed}. Write $\ell=\ell_\varepsilon$ for the final floor and $\A_\omega,\N_\omega$ for the functional and niche of \Cref{z:def:niche}.

\subsection{The side-length inequality}\label{sec:ch4}
We first transfer a length on the floor that survives every wedge to a lower bound on the length of the top edge. For an $\omega$-cap $K$ and $t\in[0,\omega]$ put $w_K(t)=(V_R-X_\alpha(t))_1\ge0$ (Lemma~\ref{lem:wedgeends}) and $w_K^\circ=\inf_{t\in(0,\omega)}w_K(t)$. On the reflected floor let $z_K(t)$ be the distance from $Z_\beta(t)$ to $V_L$ along $\ell_\varepsilon$, and $z_K^\circ=\inf_{t\in(0,\omega)}z_K(t)$.

\begin{lemma}\label{z:lem:wgap}
If $K,K'$ are $\omega$-caps with $d_{\rm H}(K,K')=\eta$, then $|w^\circ_K-w^\circ_{K'}|\le(1/\sin\varepsilon+1/\sin\theta)\,\eta$.
\end{lemma}
\begin{proof}
$X_\alpha(t)_1=(a(t)-1)/\sin(\theta-t)$ with $\sin(\theta-t)\ge\sin\varepsilon$ for $t\in[0,\omega]$. Also $V_R=c^-_\alpha(0)$ lies on $\{y=0\}$ and on $\ell(\alpha(0),a(0))$ (Lemma~\ref{z:lem:capfacts}(d)), so $(V_R)_1=a(0)/\sin\theta$. By \ref{z:C1} each support value moves by at most $\eta$. Taking the infimum preserves the resulting bound on $w_K(t)$.
\end{proof}

\begin{theorem}\label{z:thm:sidelength}
For $0<\omega<\theta$ every maximum polygon cap and every balanced maximum cap satisfies
\[ \sigma_K(\{\pi/2\})\ge w_K^\circ,\qquad \sigma_K(\{\pi/2-\varepsilon\})\ge z_K^\circ . \]
The same inequalities hold for any $\omega$-cap $K$ obtained as a limit of polygon caps $K_i$ with $E_{\Theta_i}(K_i)\to0$.
\end{theorem}
\begin{proof}
\emph{Polygon caps.} On the floor, all points to the right of $X_\alpha(t)$ avoid $W_K(t)$. Moreover $X_\alpha(\omega)=O$, so continuity gives $w_K^\circ\le(V_R)_1$. Thus the final segment of $[O,V_R]$ of length $w_K^\circ$ survives every sampled wedge. The bottom edge $e_K(3\pi/2)$ is $[O,V_R]$ by \Cref{z:lem:capfacts}(b),(d), so $\sigma_K(\{3\pi/2\})=(V_R)_1$, and the polygon niche covers at most $(V_R)_1-w_K^\circ$ of it. Hence $\tau_K(\pi/2)\ge w_K^\circ$ by \Cref{z:lem:polylen}(2). The defect bound of \Cref{z:lem:unbal} at $\pi/2$ now gives
\[
 w^\circ_K\le\tau_K(\pi/2)\le\sigma_K(\{\pi/2\})+E_\Theta(K).
\]
The error vanishes for maximum polygons by \Cref{z:thm:balanced}.

\emph{Limits.} Let $K_i\to K$ with $E_{\Theta_i}(K_i)\to0$. Then $w^\circ_{K_i}\to w^\circ_K$ by Lemma~\ref{z:lem:wgap}, and $\limsup_i\sigma_{K_i}(\{\pi/2\})\le\sigma_K(\{\pi/2\})$ by \ref{z:C4} and the Portmanteau theorem, since $\{\pi/2\}$ is closed. Reflection preserves the total positive defect and takes $w_K^\circ$ to $z_{RK}^\circ$ by \Cref{z:lem:mirror}, giving the other bound.
\end{proof}

\subsection{The corner lemma}
Write $\tau_\varepsilon=\tan\frac\varepsilon2$, so that $C=(\tau_\varepsilon,1)$.
Let $A_1=(\tau_\varepsilon,0)$ and $A_2=C-n_\varepsilon=(\tau_\varepsilon-\sin\varepsilon,\,1-\cos\varepsilon)$. Both lie at distance $\tau_\varepsilon$ from $O$, on $\{y=0\}$ and on $\ell=\{p\cdot n_\varepsilon=0\}$ respectively. Let $\Delta_\varepsilon=\mathrm{conv}\{O,A_1,A_2\}$.

Removing $\Delta_\varepsilon$ suffices to fit the remaining set into a unit strip at every intermediate angle, as we show at the end of the proof. We will find a single wedge that removes the whole triangle.

\begin{theorem}[Corner lemma]\label{thm:corner}
Let $0<\varepsilon<\theta\le\pi/2$ and let the $\omega$-cap $K$ satisfy the two side-length bounds of \Cref{z:thm:sidelength}. Suppose
\[
 \A_\omega(K)\ge m,\qquad m\ge 2\csc\theta,\qquad m>2 .
\]
Then $\Delta_\varepsilon\subset W_K(t)$ for some $0<t<\omega$. Consequently $K\setminus\N_\omega(K)$ has width at most one along every $n_{\varepsilon'}$, $0\le\varepsilon'\le\varepsilon$. If also $\N_\omega(K)\subseteq K$, a rotation of $K\setminus\N_\omega(K)$ by $+\varepsilon$ followed by a translation is a sofa rotating by exactly $\theta$ in standard position.
\end{theorem}
By \Cref{lem:hamm} we may take $m=H(\theta)$ throughout the range.

\begin{proof}
The two walls impose opposing requirements on the time $t$. We first extract from the area a point on the floor and a point on the ceiling. Their projections will provide the two clearances (\Cref{fig:corner-chord}). A half-angle substitution then puts both requirements in the same coordinate.

Since $m\le|K|\le|P_\varepsilon|=1/\sin\varepsilon$, we have
\[
 \sin\varepsilon\le1/m\le\tfrac12\sin\theta .
\]
In particular $\varepsilon<\pi/6$ and $2\varepsilon<\theta$ by strict concavity of sine. Every $0<t\le\varepsilon$ is therefore available.

\emph{Step 1 (area).} For $0\le d\le\cot\varepsilon$ let $R_{\varepsilon,d}=P_\varepsilon\cap\{x\le d+\tau_\varepsilon\}\cap R\{x\le d+\tau_\varepsilon\}$. The two cut-off pieces are right triangles at the acute vertices, with legs $\cot\varepsilon-d$ and $1-d\tan\varepsilon$. Their interiors are disjoint. Indeed $d\ge0$ puts the first triangle in $\{x\ge\tau_\varepsilon\}\cap P_\varepsilon\subseteq\{x\ge\tau_\varepsilon y\}$, on one side of the axis $OC$ of $R$, and the second triangle is its mirror image. Using $1/\sin\varepsilon-\cot\varepsilon=\tau_\varepsilon$,
\[ |R_{\varepsilon,d}|=\frac1{\sin\varepsilon}-(\cot\varepsilon-d)^2\tan\varepsilon=2d+\tau_\varepsilon-d^2\tan\varepsilon . \]

Let $X=\max_K x$ and $d=X-\tau_\varepsilon$. Reflect $K$ if necessary so that $d$ is at least the corresponding quantity for $RK$. Since $C\in K$ and $X\le1/\sin\varepsilon$, we have $0\le d\le\cot\varepsilon$. Now $K\subseteq R_{\varepsilon,d}$, so
\[
 m\le A_\varepsilon(d):=2d+\tau_\varepsilon-d^2\tan\varepsilon .
\]
This function increases on $[0,\cot\varepsilon]$.

\begin{figure}[tbp]
\centering
\begin{tikzpicture}[x=2.2cm,y=2.2cm,font=\small]
\pgfmathsetmacro{\xx}{1.65+tan(10)}
\pgfmathsetmacro{\hh}{1-1.65*tan(20)}
\pgfmathsetmacro{\ggg}{sqrt(1-\hh*\hh)}
\coordinate (O) at (0,0);
\coordinate (C) at ({tan(10)},1);
\coordinate (P) at (\xx,0);
\coordinate (U) at (\xx,\hh);
\coordinate (S) at ({\xx-\ggg},0);
\coordinate (T) at ({tan(10)-\ggg},1);
\draw[gray] (O)--({1/sin(20)},0)--(C)--({-1/tan(20)},1)--cycle;
\filldraw[fill=black!9] (O)--(P)--(U)--(C)
 --({(sin(20)-\xx)/cos(20)},1)--({-\xx*cos(20)},{\xx*sin(20)})--cycle;
\filldraw[fill=red!35,draw=red!75!black] (O)--({tan(10)},0)
 --({tan(10)-sin(20)},{1-cos(20)})--cycle;
\draw[blue,very thick] (S)--node[below] {$g$} (P)
 (T)--node[above] {$g$} (C);
\draw[thick] (S)--node[above left,inner sep=1pt] {$1$} (U);
\node at (-.71,.64) {$R_{\varepsilon,d}$};
\foreach \pt/\pos/\lab in {O/below/O,C/above/C,P/below/P_0,U/above right/U,S/below/p_*,T/above/P_1}
 \fill (\pt) circle (.9pt) node[\pos] {$\lab$};
\end{tikzpicture}
\caption{The corner lemma at $\varepsilon=20^\circ$. The gray hexagon bounds $K$ from outside. The unit segment from $p_*$ to $U$ protects a length $g$ on the floor. The side-length inequality gives the same length on the ceiling. We use $P_0$ and $P_1$ to clear the red triangle at $O$.}
\label{fig:corner-chord}
\end{figure}
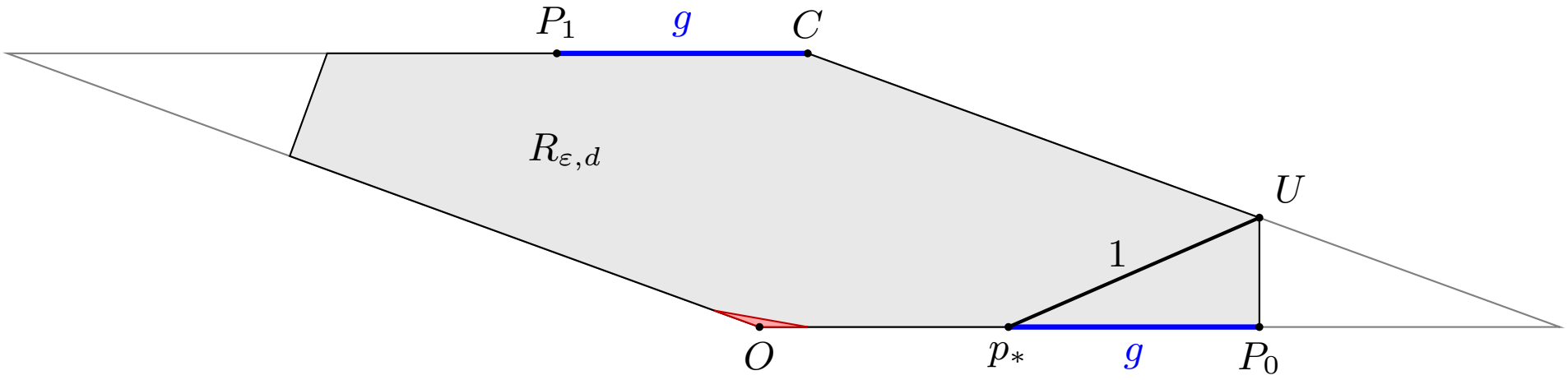

\emph{Step 2 (the top edge is long).} Let $U=(X,U_2)$ be the point of $\{x=X\}\cap\{p\cdot n_\varepsilon=1\}$, so $U_2=1-d\tan\varepsilon\in[0,1]$. Put $g=\sqrt{1-U_2^2}$ and $p_*=(X-g,0)$, so $|U-p_*|=1$. The edges of $R_{\varepsilon,d}$ through $U$ lie on $\{x=X\}$ and $\{p\cdot n_\varepsilon=1\}$, with outward normals $u_0$ and $n_\varepsilon=u_{\pi/2-\varepsilon}$. Since $0\le\alpha(t)\le\pi/2-\varepsilon$ for $0\le t\le\omega$, the point $U$ supports $R_{\varepsilon,d}\supseteq K$ in every direction $u_{\alpha(t)}$. The projection of the unit segment $Up_*$ has length at most one, so the inner wall of $K$ leaves $p_*$ on the safe side,
\[ a(t)-1\le U\cdot u_{\alpha(t)}-(U-p_*)\cdot u_{\alpha(t)}=p_*\cdot u_{\alpha(t)} . \]
The support inequality at $\alpha(0)$ gives $X=(V_R)_1$. Thus the floor intercept of each inner $\alpha$-line lies at least $g$ to the left of $V_R$, giving $w_K^\circ\ge g$.

The two side-length bounds are interchanged by reflection, so both remain available after Step~1. In particular the horizontal top edge ending at $C$ has length at least $w_K^\circ\ge g$.

\emph{Step 3 (the two clearances).} We now have $P_0=(X,0)=V_R$ and $P_1=C-(g,0)$ in $K$. To place $\Delta_\varepsilon$ inside the wedge it suffices that its projections on the two normals fall short of those of $P_0$ and $P_1$, respectively, by more than one.

The line $OC$ bisects the angle between $OA_1$ and $OA_2$. For $0<t\le\varepsilon$ the normal $u_{\alpha(t)}$ lies to its right, since $\theta-t>\varepsilon/2$, and $u_{\beta(t)}$ to its left. Thus $A_1$ and $A_2$ give the respective maximum projections of the triangle. Both projections are positive. Using $P_0-A_1=(d,0)$ and $P_1-A_2=n_\varepsilon-(g,0)$ gives the two requirements
\[
 d>\csc(\theta-t),\qquad
 g>\frac{1-\cos(\varepsilon+t)}{\sin t}.
\]

\emph{Step 4 (a common time).} The same quadratic that bounded the area controls the chord $g$,
\[
 \frac{g^2}{\sin^2\varepsilon}
 =\frac{A_\varepsilon(d)-\tau_\varepsilon}{\sin\varepsilon\cos\varepsilon}
 \ge\frac{m-\tau_\varepsilon}{\sin\varepsilon\cos\varepsilon}\ge m^2 .
\]
Indeed the numerator of the last quotient decreases and the denominator increases up to $\bar\varepsilon=\arcsin(1/m)<\pi/6$, where the quotient equals $m^2$.

To use this bound, measure time by $r=\tan(t/2)/\tan(\varepsilon/2)$. The second threshold then has the symmetric form
\[
 \frac{1-\cos(\varepsilon+t)}{\sin t\sin\varepsilon}
 =1+\frac{r^{-1}+r}{2}.
\]
Choose $r=\tan(\theta/2)\le1$, that is, $t=2\arctan\big(\tan\frac\theta2\tan\frac\varepsilon2\big)\in(0,\varepsilon]$. The half-angle identities give
\[
 \frac{r^{-1}+r}{2}=\csc\theta,\qquad
 \frac{r^{-1}-r}{2}=\cot\theta .
\]
The threshold for $g/\sin\varepsilon$ is now $1+\csc\theta$. It is less than $m$: for $\theta<\pi/2$ we have $m\ge2\csc\theta>1+\csc\theta$, and at $\theta=\pi/2$ we have $1+\csc\theta=2<m$. So the $\beta$-wall clears the triangle. The identity involving $\cot\theta$ controls how much farther the $\alpha$-wall must reach at this same time.

Put $\gamma=\theta-t$ and $D=\csc\gamma$. We have $D<\cot\varepsilon$, since
\[
 \sin\gamma\ge\sin(\theta-\varepsilon)
 \ge\sin\varepsilon(2\cos\varepsilon-c)>\tan\varepsilon .
\]
For the middle inequality expand $\sin(\theta-\varepsilon)=s\cos\varepsilon-c\sin\varepsilon$ and use $s\ge2\sin\varepsilon$. For the last inequality use $\cos(2\varepsilon)>c\ge c\cos\varepsilon$. We can therefore compare $A_\varepsilon(D)$ with $A_\varepsilon(d)$ on the increasing branch. The difference of two sines gives
\[
 \frac{2(D-\csc\theta)}{D^2}
 =2\frac{\sin\gamma}{\sin\theta}\tan(t/2)(\cos\gamma+c)
 < r\tan\varepsilon\,(\cos\gamma+c).
\]
Here $\tan(t/2)=r\tan(\varepsilon/2)$ and $2\tan(\varepsilon/2)<\tan\varepsilon$. Also $\sin\gamma\le\sin\theta$, since $\theta-\varepsilon\le\gamma\le\theta\le\pi/2$. Now $2rc\le2r\cot\theta=1-r^2$. Adding $2r\cos\gamma\le r^2+\cos^2\gamma$ yields
\[
 r(\cos\gamma+c)\le\tfrac12(1+\cos^2\gamma)=1-\frac1{2D^2}.
\]
Hence $D-\csc\theta<\tfrac12\tan\varepsilon\,(D^2-\tfrac12)$. Since $\tau_\varepsilon\le\tfrac12\tan\varepsilon$, this rearranges to
\[
 A_\varepsilon(D)=2D+\tau_\varepsilon-D^2\tan\varepsilon
 <2\csc\theta+\tau_\varepsilon-\tfrac12\tan\varepsilon\le2\csc\theta .
\]
Thus $A_\varepsilon(D)<2\csc\theta\le m\le A_\varepsilon(d)$, hence $D<d$. Both walls clear the triangle at the chosen time. If we reflected $K$ in Step~1, reflect back using $R\Delta_\varepsilon=\Delta_\varepsilon$ and $RW_{RK}(t)=W_K(\omega-t)$.

\emph{Step 5 (pre-rotation).}
Thus $S=K\setminus\N_\omega(K)$ lies in the closed pentagon obtained by cutting $P_\varepsilon$ along $A_1A_2$ and retaining the side containing $C$. The cutting edge itself misses $S$, since the whole closed triangle lies in an open wedge.

For $0\le\varepsilon'\le\varepsilon$ the normal $n_{\varepsilon'}$ is a nonnegative combination of the two upper normals, so $C$ maximizes its projection. The minimum occurs at $A_1$ or $A_2$, since the two remaining vertices lie farther along the rays $OA_1$ and $OA_2$, whose projections are nonnegative. The differences from $C$ are $\cos\varepsilon'$ and $\cos(\varepsilon-\varepsilon')$, both at most one. If $\N_\omega(K)\subseteq K$, then $S$ is a sofa by \Cref{z:thm:R1}. Rotate it by $+\varepsilon$ and translate it to have top support one. For $0\le t\le\varepsilon$ its width along $u_{\beta(t)}$ is the original width along $n_{\varepsilon-t}$, hence at most one. This puts it in $P$ at $t=0$ and in a translate of the first arm throughout this interval. For $\varepsilon\le t\le\theta$ use the original supporting hallway at $t-\varepsilon$, rotated and translated with the sofa. This proves the assertion by \Cref{z:def:sofa}.
\end{proof}

\section{Reduction to monotone rotation}\label{sec:rot-reduction}
We now combine the reduction at the Hammersley area with the corner lemma.

\begin{theorem}[Reduction to monotone rotation]\label{thm:rot}
For $0<\theta\le\pi/2$, let $K^*$ be any balanced maximum $\theta$-cap. Then
\[
 \mu(\theta)=\A(K^*)=\max_{K\in\mathcal K_\theta}\A(K).
\]
\end{theorem}
\begin{proof}
By \Cref{z:thm:R1,z:thm:R2}, $M=\A(K^*)$ is the maximum area for a full turn, so $H(\theta)\le M\le\mu(\theta)$. Take any moving sofa with $|S|\ge M$. By \Cref{lem:rev2} its motion gives a copy in standard position. If the net rotation is at least $\theta$ we obtain $|S|\le M$ at once.

For $0<\omega<\theta$, take a balanced maximum $\omega$-cap $B$. Again by \Cref{z:thm:R1,z:thm:R2}, it contains its niche and $\A_\omega(B)\ge|S|$. We need only compare this area with $M$.

Since $\A_\omega(B)\ge M\ge H(\theta)$ and $B$ satisfies the side bounds of \Cref{z:thm:sidelength}, the corner lemma applies with $m=H(\theta)$. By the corner lemma a rotated copy of $B\setminus\N_\omega(B)$, which has area $\A_\omega(B)$, is a sofa rotating by $\theta$ in standard position. Thus $|S|\le\A_\omega(B)\le M$. Hence no moving sofa has area greater than $M$, so $\mu(\theta)=M$. Finally $M=\max_{K\in\mathcal K_\theta}\A(K)$ by \Cref{z:thm:R2}(c).
\end{proof}

\section{The cost of shortening a one-phase turn}\label{sec:under}
The geometric argument works on both sides of $\varphi^*$. In the one-phase range we can also quantify the loss. Write $\Q_\omega(K)=|K|-\J(q_K|_{[0,\omega]})$. By \Cref{z:thm:R2,thm:injU} and \Cref{rem:inj}, every balanced maximum $\omega$-cap satisfies (WI), so part~(b) below applies to it. The proof of the Main Theorem does not use this section. When $\theta\le\varphi^*$, \Cref{thm:tight} identifies the full-turn value $A_1(\theta)$ with an attained area.

\begin{theorem}[Under-rotation bound]\label{thm:under}
Let $0<\omega<\theta<\pi/2$ and
\[ Q^*_{\rm I}(\theta,\omega)=\frac1s+\frac{e^{k\omega}-1}{sc^2}-\frac\omega c. \]
\begin{enumerate}[label=(\alph*)]
\item $\Q_\omega(K)\le Q^*_{\rm I}(\theta,\omega)$ for every $\omega$-cap $K$.
\item If $t\mapsto q_K(t)_1$ is nonincreasing on $[0,\omega]$ (WI), then $\A_\omega(K)\le\Q_\omega(K)$.
\item $A_1(\theta)-Q^*_{\rm I}(\theta,\omega)\ge\varepsilon\,c/s^2>0$. Moreover $\partial_\omega Q^*_{\rm I}=(e^{k\omega}-s^2)/(s^2c)>0$ and $Q^*_{\rm I}(\theta,\theta)=A_1(\theta)$.
\end{enumerate}
\end{theorem}

\begin{proof}
Parts (a) and (b) are \Cref{u2:lemA,prop:value,lem:fan-slices}. The integral in \Cref{prop:value} shows directly what is lost by shortening the turn,
\[
 A_1(\theta)-Q^*_{\rm I}(\theta,\omega)
 =\int_\omega^\theta\frac{f_\theta(t)-\tau}{s}\,dt .
\]
The integrand is the stated derivative with respect to $\omega$ at $t=\omega$. It increases from $c/s^2$, giving (c).
\end{proof}

\chapter{Optimal Sofas for Acute and Right Angles}\label{sec:assembly}
We can now find the optimal area by choosing a balanced maximum cap for the full turn. The rest of the chapter answers a different question. Given an arbitrary optimal sofa and a motion, what forces the same shape and rules out a shorter turn? \Cref{ch:uniq-acute} shows that every maximizing cap, in particular the cap of an optimal sofa, is a limit of nearly balanced polygons. So it has the structure proved in the preceding chapters (\Cref{u1:sec:floating}). \Cref{ch:uniq-equality} then recovers the sofa from its cap, and \Cref{u2:sec:proof} proves uniqueness.

\section{The optimal area}

\begin{proof}[Proof of the Main Theorem, parts (a) and (b)]
For $0<\theta\le\pi/2$ take a balanced maximum $\theta$-cap $K^*$. By \Cref{thm:rot,z:thm:R2,thm:injU},
\[
 \mu(\theta)=\A(K^*),\qquad \N(K^*)\subseteq K^*,\qquad f,g\ge1/s .
\]
In particular $K^*$ satisfies \textup{(WI)} by \Cref{rem:inj}.

\emph{(a) One phase.} For $\theta\le\varphi^*$, \Cref{thm:main,thm:tight} give
\[
 \mu(\theta)=\A(K^*)\le\Q(K^*)\le A_1(\theta)=|S_\theta|\le\mu(\theta).
\]

\emph{(b) Five phases.} For $\varphi^*<\theta\le\pi/2$ take a solution $(\varphi,\psi)$ of the matching equation from \Cref{thm:exist}. The resulting cap $K$ satisfies (S1)--(S4) by \Cref{sec:fp-verify}, so $G_\theta=K\setminus\N(K)$ is a moving sofa. Also $K^*$ belongs to $\mathcal K^{\rm i}_\theta$: (I1) holds by \Cref{prop:limit}, (I2) by \Cref{thm:injU}, and \eqref{z:eq:W} by \Cref{prop:W}(b), since $|K^*|\ge\A(K^*)=\mu(\theta)\ge H(\theta)$ and \eqref{eq:Wbal} holds by \Cref{prop:Wproof}. Its triple lies in $\Lc_\theta$ by \Cref{z:thm:capext}. Thus \Cref{z:thm:AleQ,thm:DQ} give
\[
 \mu(\theta)=\A(K^*)\le\Q_\theta(K^*,B_{K^*},D_{K^*})
 \le\Q_\theta(K,B_K,D_K)=|G_\theta|\le\mu(\theta).
\]
Both chains are equalities, proving the values and attainment. At $\theta=\pi/2$ the construction gives Gerver's sofa by \Cref{prop:gerver-id} below. Thus part~(b) at the right angle is Baek's theorem \citep{baek}, proved here independently.
\end{proof}

\begin{proposition}[Gerver's sofa]\label{prop:gerver-id}
$G_{\pi/2}$ is Gerver's sofa.
\end{proposition}
\begin{proof}
We use the construction of Gerver's sofa, not its optimality. Its motion has five phases with parameters $0<\varphi_{\rm G}<\psi_{\rm G}<\pi/4$. In each phase the walls touch the sofa as listed after \Cref{def:phases}, and Gerver's balance condition holds \citep{gerver1992}. \citet[proof of Theorem~2]{romik2018} writes these conditions as differential equations for the contact points (his equations (17)--(22)). In our notation they are the densities of \Cref{def:phases} at $\theta=\pi/2$. During the first phase the right contact is the bottom right vertex of the sofa, on the floor, and symmetrically for the last phase. So there are no end edges. After a translation giving $y(0)=(0,1)$, the cap $K_{\rm G}$ of Gerver's sofa is therefore a five-phase cap with parameters $(\varphi_{\rm G},\psi_{\rm G})$.

The rest of the boundary of Gerver's sofa consists of the core $q|_{[\varphi_{\rm G},\pi/2-\varphi_{\rm G}]}$, the two tails and two segments on the floor. In particular the core meets the $B$-tail at its right end, which is the matching equation \eqref{eq:M}. By \Cref{prop:fp-unique}, \eqref{eq:M} has exactly one solution with $0<\varphi<\psi<\pi/4$, and the five-phase cap with prescribed cuts is unique. Thus $(\varphi_{\rm G},\psi_{\rm G})$ is the solution of \Cref{thm:exist}, and $K_{\rm G}$ is the cap $K$ of $G_{\pi/2}$. The core and tails of $K$ bound exactly $\N(K)$ by \Cref{sec:fp-verify}. Hence Gerver's sofa is $K\setminus\N(K)=G_{\pi/2}$.
\end{proof}

\section{From a selected cap to every maximizer}\label{ch:uniq-acute}\label{ch:uniq-selection}

Fix $0<\omega\le\theta\le\pi/2$. For the area bound we could choose a cap obtained as a limit of maximizing polygons. For uniqueness the sofa is given, so we have to work with its own cap. Penalized selection lets us prescribe this limit. The cost is a small error in the first variation at every wall. To recover the geometry of the cap we need the \emph{sum} of the positive errors to tend to zero.

There are two kinds of variation. Moving a single wall changes just one sampled support. Moving an entire strip can change them all, but there are at most two such strips. We call the first normals \emph{floating} and the second \emph{pinned}. The pinned normals are the fixed normals $\Phi$ of \Cref{sec:bal-poly}. The floating estimates give injectivity, and the pinned estimates let us complete a partial turn.

\subsection{Maximizers at a prescribed rotation}\label{u1:sec:max}

\begin{definition}\label{u1:def:max}
Put $\mu_\omega=\sup\{\A(K):K\in\K_\omega\}$. An $\omega$-cap $K_*$ is a \emph{maximizer} if $\A(K_*)=\mu_\omega$.
\end{definition}

\begin{lemma}[The maximum value]\label{u1:lem:maxval}
\begin{enumerate}[label=(\alph*)]
\item $\mu_\omega$ is attained, $(\pi-\varepsilon)/2\le\mu_\omega\le\mu(\theta)$, and $\mu_\theta=\mu(\theta)$.
\item If $K_*$ is a maximizer, so is $RK_*$.
\item Let $S$ be a sofa rotating by $\omega$ in standard position (\Cref{z:def:sofa}) with $|S|=\mu(\theta)$. Then its cap $K=\mathcal C(S)$ is a maximizer, $\A(K)=\mu_\omega=\mu(\theta)$, $\N(K)\subseteq K$, and $S\subseteq K\setminus\N(K)$.
\end{enumerate}
\end{lemma}
\begin{proof}
(a) By \Cref{z:thm:R1,z:thm:R2}, a balanced maximum cap attains $\mu_\omega$ and its remainder is a monotone sofa. Thus $\mu_\omega\le\mu(\theta)$, with equality for $\omega=\theta$ by \Cref{thm:rot}.

For the lower bound, the unit sector in the proof of \Cref{z:thm:maxexists} gives $\A_{\Theta_n}(K_n)\ge(\pi-\varepsilon)/2$ for each maximum polygon cap. Pass to the limit along a defining sequence by \Cref{z:thm:R2}(c).

(b) $R$ maps $\K_\omega$ onto itself, and $\A(RK)=|RK|-|R\,\N(K)|=\A(K)$ by \Cref{z:lem:mirror}.

(c) By \Cref{z:thm:R1}(b), $\N(K)\subseteq K$, $S\subseteq K\setminus\N(K)$ and $\mu(\theta)=|S|\le\A(K)\le\mu_\omega\le\mu(\theta)$.
\end{proof}

\subsection{Penalized approximation}\label{un:sec:select}
Following \cite[Chapters~11--12]{vltanh}, we favor polygons whose supports are close to those of the prescribed maximizer. The natural penalty is the integral of the squared discrepancy on the moving normals. Its mesh approximation weights each sample by the mesh width, precisely the factor needed when summing the errors.

We prove the selection lemma for two choices of area functional.
\begin{itemize}[nosep]
\item For $0<\omega\le\theta\le\pi/2$ use $\A_n=\A_{\Theta_n}$ from \Cref{sec:bal-poly}, subtracting the area of the whole polygon niche in the fan.
\item For the later application to $\pi/2<\theta<\pi$ take $\omega=\theta$ and the cap problem of \Cref{fw:def:cap}. Keep the strip and only the supporting half-planes at sampled times. The resulting polygon caps are defined in \Cref{o:sec:C-law}. For such a polygon cap $K$ use $\A_n(K)=|K\setminus\bigcup_{t\in\Theta_n}W_K(t)|$.
\end{itemize}
In either problem let $K_*$ maximize the corresponding cap functional $\A$ with value $M>0$. Write $\delta_n=\omega/n$, $\Theta_n=\{j\delta_n:1\le j<n\}$, with $n\ge4$ a power of two. Put
\begin{equation}\label{eq:uniform-penalty}
 P_n(K)=\delta_n\sum_{t\in\Theta_n}\sum_{\xi\in\{\alpha,\beta\}}
 \big(h_K(\xi(t))-h_{K_*}(\xi(t))\big)^2 .
\end{equation}
Let $C_n$ denote the polygon cap of $K_*$ on this mesh. Choose a fixed closed box $B$ containing $C_4$ in its interior. Refinement only adds constraints, so $K_*\subseteq C_n\subseteq C_4$.

\begin{lemma}[Penalized selection]\label{un:lem:select}
Among polygon caps in $B$ on the mesh $\Theta_n$, the functional $\A_n-P_n$ attains its maximum. Every choice of maximizers $K_n$ satisfies
\[
 \A_n(K_n)-P_n(K_n)\ge M,\qquad K_n\longrightarrow K_*,\qquad P_n(K_n)\longrightarrow0 .
\]
Write $\eta_n=\dH(K_n,K_*)$. For large $n$ the box permits all sufficiently small variations of $K_n$. If a variation changes the sampled supports by at most $r$ on $m$ normals and leaves the others fixed, the increase in $\A_n$ is at most
\begin{equation}\label{eq:selection-cost}
 m\delta_n(2\eta_n r+r^2).
\end{equation}
\end{lemma}
\begin{proof}
\emph{Comparison polygon.} The midpoint walls bound $C_4$ horizontally, so the box exists. The polygon $C_n$ has the same sampled supports as $K_*$, giving $P_n(C_n)=0$. Since $C_n$ contains $K_*$ and uses only a subset of its wedges, $\A_n(C_n)\ge M$ for either functional. Thus we may restrict the maximization to polygons with $|K|\ge M$.

\emph{Compactness.} Consider a sequence of these polygons on a fixed mesh or on refining dyadic meshes. By Blaschke selection and continuity of area we can pass to a Hausdorff limit $L$ with $|L|\ge M>0$. The fixed upper supports pass to the limit. We claim that the end strips and the supporting half-planes of $L$ at the limiting normals cut out exactly $L$. Here the limiting normals are the sampled normals for a fixed mesh and the full arcs for refining meshes.

Indeed, let $x$ satisfy those inequalities and let $z$ be an interior point of $L$. Move $x$ any positive fraction of the way toward $z$. The new point satisfies every inequality with a uniform positive margin, since a disc about $z$ lies in $L$. Uniform convergence of supports puts this point in every sufficiently late polygon, hence in $L$. Letting the fraction decrease to zero proves the claim. This argument also covers an obtuse cap that misses the floor.

\emph{Upper semicontinuity.} At acute and right angles \Cref{z:lem:Kclosed,lem:mesh-limit} give continuity on a fixed mesh and $\limsup_i\A_{n_i}(K_i)\le\A(L)$ on refining meshes. For obtuse angles, every point outside $L$ eventually lies outside the polygons. On a fixed mesh the strict inequalities of each limiting sampled wedge persist under uniform convergence of supports. On refining meshes we can use any limiting wedge, since its strict inequalities persist also at nearby times. Thus the upper limit of the indicators of the surviving sets is bounded by the indicator of the limiting surviving set. Integration over $B$ gives upper semicontinuity in both cases. Since $P_n$ is continuous, a maximizer exists on each mesh.

\emph{Identification.} Along any convergent subsequence $K_{n_i}\to L$,
\[
 0\le\limsup_i P_{n_i}(K_{n_i})
 \le\limsup_i\A_{n_i}(K_{n_i})-M\le\A(L)-M\le0 .
\]
By uniform convergence of supports the penalties converge to the integral of the two squared differences in \eqref{eq:uniform-penalty} over $[0,\omega]$, evaluated at $L$. The integrand is continuous, so its vanishing integral gives equality of supports throughout $J$. These supports determine the cap, hence $L=K_*$. Compactness gives convergence of the whole sequence and eventual clearance from the boundary of $B$.

\emph{Variations.} Let $K'$ be a polygon cap in $B$ on the mesh $\Theta_n$. Since $K_n$ maximizes $\A_n-P_n$, we have $\A_n(K')-\A_n(K_n)\le P_n(K')-P_n(K_n)$. Each changed square increases by at most $2\eta_n r+r^2$ since $\|h_{K_n}-h_{K_*}\|_\infty=\eta_n$. This proves \eqref{eq:selection-cost}.
\end{proof}

\subsection{Almost balance}\label{u1:sec:defects}\label{u1:sec:select}

Return to $0<\omega\le\theta\le\pi/2$ and fix a maximizing cap $K_*$. By \Cref{u1:lem:maxval} we have $\mu_\omega>0$. Let $K_n$ maximize the penalized polygon area of \Cref{un:lem:select} in the box $B$ with $M=\mu_\omega$. Write $K=K_n$, $\Theta=\Theta_n$, $\delta=\omega/n$, $\eta=\eta_n=\dH(K_n,K_*)$ and $D=\operatorname{diam} B$. The floating normals are $\alpha(\Theta)\cup\beta(\Theta)$ and the pinned normals form $\Phi$. Recall from \Cref{z:lem:unbal} that
\[
 E_\Theta(K)=\sum_{\varphi\in\Theta^\diamond}d_K(\varphi)^+,\qquad
 d_K(\varphi)=\sigma_K(\{\varphi\})-\tau_K(\varphi).
\]

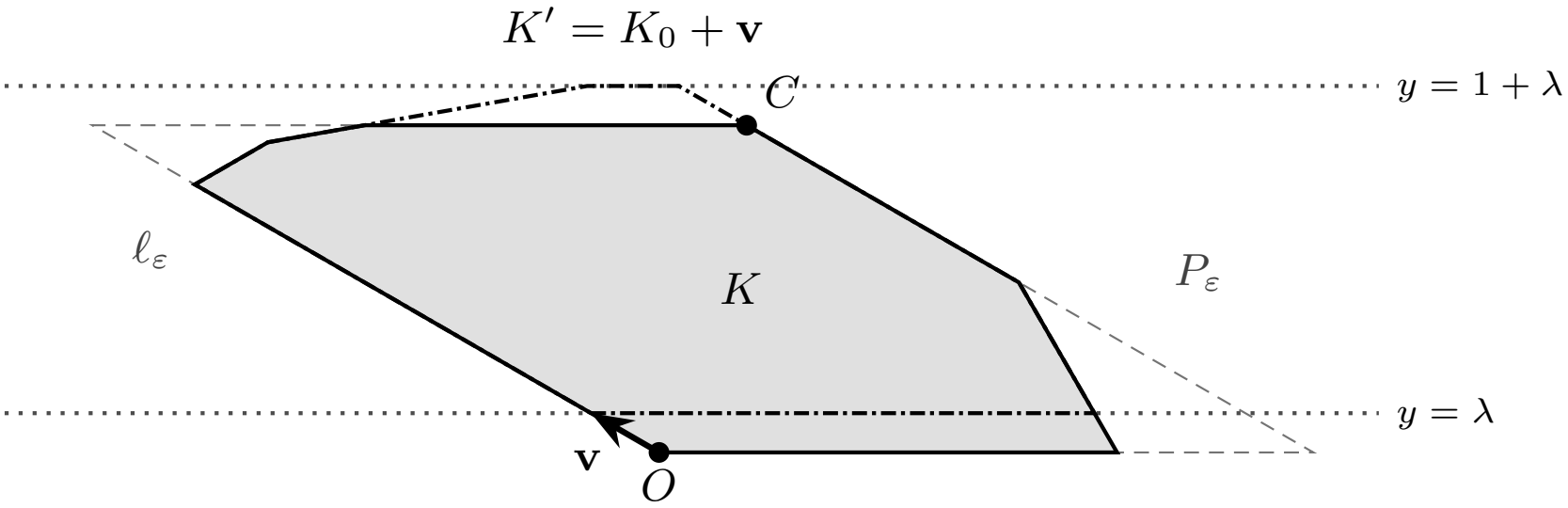
\begin{figure}[t]
\centering
\begin{tikzpicture}[scale=2.3,>=Stealth]
  \draw[densely dashed,black!55] (0,0) -- (2,0) -- (0.2679,1) -- (-1.7321,1) -- cycle;
  \draw[dotted,thick,black!70] (-2.0,0.12) -- (2.2,0.12);
  \draw[dotted,thick,black!70] (-2.0,1.12) -- (2.2,1.12);
  \node[right,font=\scriptsize] at (2.2,0.12) {$y=\lambda$};
  \node[right,font=\scriptsize] at (2.2,1.12) {$y=1+\lambda$};
  \fill[black!12] (0,0) -- (1.4,0) -- (1.1,0.5196) -- (0.2679,1) -- (-0.9,1) -- (-1.1954,0.9479) -- (-1.4186,0.8190) -- cycle;
  \draw[thick] (0,0) -- (1.4,0) -- (1.1,0.5196) -- (0.2679,1) -- (-0.9,1) -- (-1.1954,0.9479) -- (-1.4186,0.8190) -- cycle;
  \draw[thick,densely dashdotted] (-0.2078,0.12) -- (1.3307,0.12) -- (1.1,0.5196) -- (0.0601,1.12) -- (-0.2194,1.12) -- (-1.1954,0.9479) -- (-1.4186,0.8190) -- cycle;
  \draw[->,very thick] (0,0) -- (-0.2078,0.12);
  \node[below left,font=\small] at (-0.12,0.06) {$\mathbf v$};
  \fill (0,0) circle (0.9pt) node[below,font=\small] {$O$};
  \fill (0.2679,1) circle (0.9pt) node[above right,font=\small] {$C$};
  \node[font=\small] at (0.25,0.5) {$K$};
  \node[font=\small] at (-0.08,1.30) {$K'=K_0+\mathbf v$};
  \node[font=\small,black!75] at (1.65,0.55) {$P_\varepsilon$};
  \node[font=\small,black!75] at (-1.55,0.62) {$\ell_\varepsilon$};
\end{tikzpicture}
\caption{The pinned move (\Cref{u1:prop:balance}) in $P_\varepsilon$ for $\theta=70^\circ$, $\omega=40^\circ$, $n=4$ and $\lambda=0.12$. The sampled normals are $u_{\alpha(t)}=u_{20^\circ+t}$ and $u_{\beta(t)}=u_{90^\circ+t}$ for $t=10^\circ,20^\circ,30^\circ$. The polygon cap $K$ has edges with normals $u_{30^\circ}$, $u_{100^\circ}$ and $u_{120^\circ}$; the other sampled normals support it at vertices. Raising the support value at $\pi/2$ by $\lambda$ replaces the strip $\{0\le y\le1\}$ by $\{\lambda\le y\le1+\lambda\}$ and keeps all other sampled half-planes. For this small $\lambda$ the new polygon $K'$ (dash-dotted) still has width $1$ in both strip directions. So it is the polygon cap $K_0=K'-\mathbf v$ translated by $\mathbf v=\lambda(-\cot\varepsilon,1)$, which runs along $\ell_\varepsilon$.}\label{u1:fig:pinned}
\end{figure}

\begin{proposition}[Total defect]\label{u1:prop:balance}
For all sufficiently large $n$, $E_{\Theta_n}(K_n)\le C_{\theta,\omega,B}\,\eta_n$. In particular the total positive defect tends to zero.
\end{proposition}
\begin{proof}
Fix a normal $\varphi$ with $d_K(\varphi)>0$. Its face has positive length. Raise its support by $\lambda>0$ and write $h^+=h_K+\lambda\mathbf1_{\{\varphi\}}$. For small $\lambda$, \Cref{z:lem:balancing,z:lem:translred} give $K'=\mathcal C_\Theta(h^+)=K_0+\mathbf v$ with $K_0$ a polygon cap and
\[
 d_K(\varphi)\lambda+O_{K,\varphi}(\lambda^2)
 =\A_\Theta(h^+)-\A_\Theta(K)\le\A_\Theta(K_0)-\A_\Theta(K).
\]
We estimate the right side by \eqref{eq:selection-cost}.

\emph{Floating normals.} Here $K\subseteq K'=K_0$ and $h_{K'}\le h^+$ on $\Theta^\diamond$. Only one support can change, by at most $\lambda$. The enlarged polygon tends to $K$ as $\lambda\downarrow0$, so it remains in the box. Division by $\lambda$ and passage to the limit give $d_K(\varphi)\le2\delta\eta$.

\emph{Pinned normals.} Moving a strip translates both its boundary lines. Pick $p,q\in K$ on its upper and lower lines, respectively. For $0<\lambda<1$,
\[
 (1-\lambda)K+\lambda p\ \subseteq\ K'\ \subseteq\ (1+\lambda)K-\lambda q .
\]
Indeed, contraction toward $p$ puts $K$ inside the new strip and preserves the other constraints. Conversely $x\mapsto(x+\lambda q)/(1+\lambda)$ sends $K'$ into the old strip and preserves the unchanged half-planes. Thus $\dH(K',K)\le D\lambda$.

To put the strips back, choose $\mathbf v$ with $\mathbf v\cdot u_\psi=\lambda\mathbf1_{\{\psi=\varphi\}}$ for $\psi\in\Phi$. The cap translate fills each strip by \Cref{z:lem:capfacts}, so these equations determine its translation, up to a free horizontal shift for a single strip. In that case take $\mathbf v=\lambda u_\varphi$. For two strips the vector is parallel to the unchanged strip and has length $\lambda/\sin\varepsilon$ (\Cref{u1:fig:pinned}). Thus $\dH(K_0,K)\le (D+b_\Phi)\lambda$ with $b_\Phi=1$ for one strip and $b_\Phi=\csc\varepsilon$ for two. All $2(n-1)$ supports may move, but their total weight is at most $2\omega$. Apply \eqref{eq:selection-cost} with $m=2(n-1)$ and $r=(D+b_\Phi)\lambda$, divide by $\lambda$ and let $\lambda\downarrow0$. This gives $d_K(\varphi)\le4\omega(D+b_\Phi)\eta$.

There are at most two pinned normals, and the floating estimates sum to at most $4\omega\eta$. This proves the claim.
\end{proof}

\section{Geometry of every maximizer}\label{u1:sec:floating}\label{u1:sec:pinned}
The penalized polygons converge to the given maximizer and are nearly balanced. So the estimates proved for balanced maximum caps pass to every maximizer.

\begin{theorem}[Injectivity and side lengths]\label{u1:thm:inj}\label{u1:thm:pinned}
Every maximizer $K_*$ satisfies the curvature bounds of \Cref{prop:limit} and the strict arm bounds of \Cref{thm:injU}. In particular it satisfies \textup{(WI)}. If $\omega<\theta$ it also satisfies
\[
 \sigma_{K_*}(\{\pi/2\})\ge w^\circ_{K_*},\qquad
 \sigma_{K_*}(\{\pi/2-\varepsilon\})\ge z^\circ_{K_*}.
\]
\end{theorem}
\begin{proof}
By \Cref{un:lem:select,u1:prop:balance}, $K_n\to K_*$ with $E_{\Theta_n}(K_n)\to0$. Apply \Cref{prop:limit,thm:injU,rem:inj,z:thm:sidelength}.
\end{proof}

\begin{corollary}[Admissibility at a full turn]\label{u1:cor:Ki}
Every maximizing $\theta$-cap $K_*$ satisfies \textup{(WI)} and the injectivity conditions \textup{(I1)}, \textup{(I2)} of \Cref{z:def:Ki}. For $\varphi^*<\theta\le\pi/2$ it also satisfies \eqref{z:eq:W} at the matched cut, so $K_*\in\K^{\rm i}_\theta$.
\end{corollary}
\begin{proof}
The curvature bounds in \Cref{u1:thm:inj} exclude atoms on $\alpha([0,\theta))\cup\beta((0,\theta])$, giving (I1). The arm bounds give (I2) and (WI). Finally $|K_*|\ge\A(K_*)=\mu(\theta)\ge H(\theta)$ by \Cref{u1:lem:maxval,lem:hamm}. Apply \Cref{prop:W}(b) with \eqref{eq:Wbal} from \Cref{prop:Wproof}.
\end{proof}

\subsection{Completing the rotation}\label{u1:sec:rotation}
\begin{corollary}[The rotation step]\label{u1:cor:rot}
Let $0<\theta\le\pi/2$. Suppose that $S$ rotates by $0<\omega<\theta$ in standard position and has area $\mu(\theta)$. Then a rotation of $S$ by $\varepsilon=\theta-\omega$ followed by a translation gives a copy $S'$ in standard position for a full turn. Its cap $K'$ satisfies
\[
 S'\subseteq K'\setminus\N(K'),\qquad \N(K')\subseteq K',
 \qquad \A(K')=\mu(\theta).
\]
\end{corollary}
\begin{proof}
By \Cref{u1:lem:maxval}(c), $K=\mathcal C(S)$ is a maximizing $\omega$-cap containing its niche. By \Cref{u1:thm:pinned} it satisfies both side-length bounds. Its area functional has value $\mu(\theta)\ge H(\theta)$, and $m=H(\theta)$ satisfies $m>2/s\ge2$ by \Cref{lem:hamm}. Thus the corner lemma puts $K\setminus\N_\omega(K)$ in standard position for a full turn by the stated motion.

The same motion carries $S$ into this full-turn sofa. The copy inherits all intermediate hallways. Translate vertically if necessary to make its upper support one. It then satisfies \Cref{z:def:sofa}, so \Cref{u1:lem:maxval}(c) applied at $\omega=\theta$ gives the claim.
\end{proof}

\section{From the cap to the sofa}\label{ch:uniq-equality}

At a full turn the area bound leaves three possible sources of ambiguity. The maximizing cap might vary, a closed subset of its surviving region might have full area, or the same sofa might fit a unit strip in another direction. We settle these questions in turn. We write $G_\theta=S_\theta$ in the one-phase range.

\subsection{Rigidity of the cap}\label{u2:sec:A}
Let $K_G$ denote the cap of $G_\theta$, namely $K_\theta$ in the one-phase case and the matched cap of \Cref{thm:exist} in the five-phase case.

\begin{proposition}[Equality in the full-turn bound]\label{u2:cor:A}
If a maximizing $\theta$-cap $K$ contains its niche, then for some $v\in\R$
\[
 K=K_G+(v,0),\qquad K\setminus\N(K)=G_\theta+(v,0).
\]
\end{proposition}
\begin{proof}
We have $\A(K)=\mu(\theta)$ by \Cref{u1:lem:maxval}. In each range the proof of the area bound places a concave functional between these two equal numbers.

For $\theta\le\varphi^*$ we have $\mu(\theta)=A_1(\theta)$ by part~(a) of the Main Theorem, proved at the start of this chapter. The cap satisfies (WI) by \Cref{u1:cor:Ki}. Thus \Cref{thm:main,u2:lemA} give
\[
 A_1(\theta)=\A(K)\le\Q(K)\le A_1(\theta).
\]
The vanishing squares in \Cref{u2:lemA}(b) give $K=K_\theta+(v,0)$.

For $\theta>\varphi^*$ we have $\mu(\theta)=|G_\theta|$ by part~(b) of the Main Theorem. Use the cuts of $G_\theta$. By \Cref{u1:cor:Ki,z:thm:capext} the triple $x_K=(K,B_K,D_K)$ belongs to $\Lc_\theta$. With $x_G$ the corresponding triple for $K_G$, \Cref{z:thm:AleQ,thm:DQ,sec:fp-verify} give
\[
 |G_\theta|=\A(K)\le\Q_\theta(x_K)\le\Q_\theta(x_G)=|G_\theta|.
\]
Thus both triples maximize on the same convex class. The functional is constant on their segment, so \Cref{un:cor:rigid} gives $K=K_G+(v,0)$. \Cref{un:cor:rigid} uses only the support data that enter $\Q_\theta$: the supports $a,b$ of the cap and the supports $p,r$ of the tail bodies on their arcs.

In both cases the translation moves each supporting hallway and its open wedge by $(v,0)$ and preserves the upper half-plane. Hence it translates the niche by the same vector.
\end{proof}

\subsection{Regular closedness}\label{u2:sec:C}

To recover a sofa from its area we need it to be regularly closed (\Cref{u2:lem:recover}). The next lemma gives a convenient criterion: the region outside a niche bounded by a graph is regularly closed if the graph runs through the interior of the cap.

\begin{lemma}\label{u2:lem:abstract}
Let $\Fan=\{p_2\ge0\}$ and let $K\subseteq\Fan$ be a convex body with interior points. Let $x_L<x_R$ and let $Y:[x_L,x_R]\to[0,\infty)$ be continuous, with $Y(x_L)=Y(x_R)=0$ and $Y>0$ on $(x_L,x_R)$. Let $\Sigma$ be its graph, $\Sigma^\circ=\{(x,Y(x)):x_L<x<x_R\}$,
\[ \Db=\{x_L\le x\le x_R,\ 0\le y\le Y(x)\},\qquad \Df=\Db\setminus\Sigma=\{x_L<x<x_R,\ 0\le y<Y(x)\}. \]
If $\Sigma^\circ\subseteq\operatorname{int}K$, then $S=K\setminus\Df$ is closed and $S=\overline{\operatorname{int}S}$.
\end{lemma}
\begin{proof}
The removed set is relatively open in $K$, so $S$ is closed. Put $\Omega=\operatorname{int}K\setminus\Db$. This open set lies in $S$, hence in $\operatorname{int}S$. It is also dense in $S$. Indeed $K\setminus\Db\subseteq\overline\Omega$, since every point of the convex body $K$ is a limit of interior points and $\Db$ is closed. Also $\Sigma^\circ\subseteq\overline\Omega$ by moving each graph point slightly upward inside $\operatorname{int}K$. Taking closures includes both endpoints, and $S=(K\setminus\Db)\cup\Sigma$.
\end{proof}

The hypothesis on the open graph is useful even when there is no rectangle in $K$ above the graph. For instance, in the one-phase range the right endpoint of the graph has abscissa $q_1(0)=-\tau$, whereas the right endpoint of the top edge has abscissa $2/s-f_\theta(\theta)$ by \Cref{prop:Ktheta}. Their difference is
\[
 \frac2s-f_\theta(\theta)+\tau
 =\frac{1+2c-c^2-e^{\theta\cot\theta}}{sc}.
\]
The numerator has the sign of $-\zeta(\theta)$. So by \Cref{lem:phistar} the top edge falls short for $\theta<\varphi^*$ and reaches the vertical through $q(0)$ exactly at the transition.

\begin{figure}[ht]
\centering
\begin{tikzpicture}[x=1.45cm,y=1.45cm]
\draw[black!40] (-6.9,0) -- (1.6,0); \draw[black!40,densely dashed] (-6.9,1) -- (1.6,1);
\fill[black!8] (1.192,0.000) -- (1.034,0.128) -- (0.881,0.243) -- (0.731,0.348) -- (0.585,0.443) -- (0.444,0.528) -- (0.308,0.603) -- (0.176,0.670) -- (0.049,0.730) -- (-0.073,0.781) -- (-0.189,0.826) -- (-0.301,0.865) -- (-0.408,0.897) -- (-0.509,0.925) -- (-0.606,0.947) -- (-0.697,0.965) -- (-0.783,0.978) -- (-0.865,0.988) -- (-0.941,0.995) -- (-1.013,0.999) -- (-1.080,1.000) -- (-1.080,1.000) -- (-4.192,1.000) -- (-4.259,0.999) -- (-4.330,0.995) -- (-4.407,0.988) -- (-4.488,0.978) -- (-4.575,0.965) -- (-4.666,0.947) -- (-4.762,0.925) -- (-4.864,0.897) -- (-4.971,0.865) -- (-5.082,0.826) -- (-5.199,0.781) -- (-5.321,0.730) -- (-5.448,0.670) -- (-5.579,0.603) -- (-5.716,0.528) -- (-5.857,0.443) -- (-6.003,0.348) -- (-6.152,0.243) -- (-6.306,0.128) -- (-6.463,0.000) -- (-6.463,0.000) -- cycle;
\fill[red!18] (-0.364,0.000) -- (-0.588,0.126) -- (-0.814,0.238) -- (-1.040,0.337) -- (-1.267,0.421) -- (-1.495,0.492) -- (-1.722,0.550) -- (-1.951,0.595) -- (-2.179,0.627) -- (-2.407,0.646) -- (-2.636,0.652) -- (-2.864,0.646) -- (-3.093,0.627) -- (-3.321,0.595) -- (-3.549,0.550) -- (-3.777,0.492) -- (-4.005,0.421) -- (-4.232,0.337) -- (-4.458,0.238) -- (-4.683,0.126) -- (-4.908,0.000) -- (-4.908,0.000) -- cycle;
\draw[thick] (1.192,0.000) -- (1.034,0.128) -- (0.881,0.243) -- (0.731,0.348) -- (0.585,0.443) -- (0.444,0.528) -- (0.308,0.603) -- (0.176,0.670) -- (0.049,0.730) -- (-0.073,0.781) -- (-0.189,0.826) -- (-0.301,0.865) -- (-0.408,0.897) -- (-0.509,0.925) -- (-0.606,0.947) -- (-0.697,0.965) -- (-0.783,0.978) -- (-0.865,0.988) -- (-0.941,0.995) -- (-1.013,0.999) -- (-1.080,1.000) -- (-1.080,1.000) -- (-4.192,1.000) -- (-4.259,0.999) -- (-4.330,0.995) -- (-4.407,0.988) -- (-4.488,0.978) -- (-4.575,0.965) -- (-4.666,0.947) -- (-4.762,0.925) -- (-4.864,0.897) -- (-4.971,0.865) -- (-5.082,0.826) -- (-5.199,0.781) -- (-5.321,0.730) -- (-5.448,0.670) -- (-5.579,0.603) -- (-5.716,0.528) -- (-5.857,0.443) -- (-6.003,0.348) -- (-6.152,0.243) -- (-6.306,0.128) -- (-6.463,0.000) -- (-6.463,0.000) -- cycle;
\draw[very thick,red!70!black] (-0.364,0.000) -- (-0.588,0.126) -- (-0.814,0.238) -- (-1.040,0.337) -- (-1.267,0.421) -- (-1.495,0.492) -- (-1.722,0.550) -- (-1.951,0.595) -- (-2.179,0.627) -- (-2.407,0.646) -- (-2.636,0.652) -- (-2.864,0.646) -- (-3.093,0.627) -- (-3.321,0.595) -- (-3.549,0.550) -- (-3.777,0.492) -- (-4.005,0.421) -- (-4.232,0.337) -- (-4.458,0.238) -- (-4.683,0.126) -- (-4.908,0.000) -- (-4.908,0.000);
\draw[densely dotted] (-0.364,0) -- (-0.364,1.12) node[above] {\small $x_0=-\tau$};
\draw[densely dotted] (-4.908,0) -- (-4.908,1.12) node[above] {\small $x_1$};
\fill (-1.080,1.000) circle (1.3pt) node[below left=-1pt] {\small $c_\alpha(\theta)$};
\fill (-4.192,1.000) circle (1.3pt) node[below right=-1pt] {\small $c_\beta(0)$};
\fill (1.192,0.000) circle (1.3pt) node[below] {\small $V_R$};
\fill (-6.463,0.000) circle (1.3pt) node[below] {\small $V_L$};
\fill (-0.364,0.000) circle (1.3pt) node[below] {\small $q(0)$};
\fill (-4.908,0.000) circle (1.3pt) node[below] {\small $q(\theta)$};
\node[red!60!black] at (-2.64,0.3) {\small $\N(K_\theta)$};
\node at (-2.64,0.83) {\small $S_\theta$};
\end{tikzpicture}
\caption{At $\theta=40^\circ$ the red graph extends past both ends of the top edge. The rectangle used at a right angle in \cite[\S12.21]{vltanh} would protrude from the cap. Every interior point of the red arc still has room directly above it.}\label{u2:fig:rc}
\end{figure}
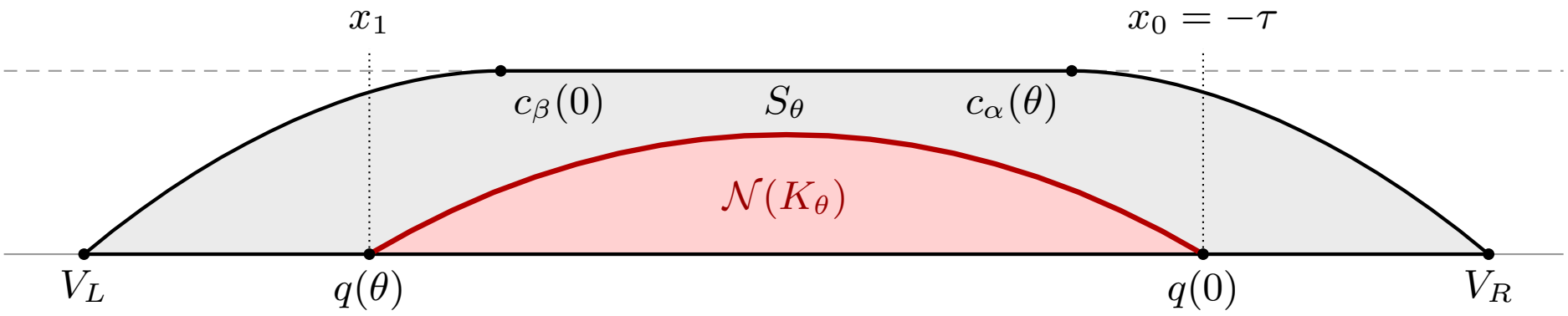

\begin{corollary}[Recovery of the sofa]\label{u2:lemC}
For $0<\theta\le\pi/2$, $G_\theta$ is regularly closed. Every closed subset of $G_\theta$ of the same area equals $G_\theta$.
\end{corollary}
\begin{proof}
For one phase the corner path itself is the graph. Its first coordinate decreases strictly by \eqref{eq:qprime}, its height is positive between its endpoints, and the open arc is interior by \Cref{lem:inK}. The proof of \Cref{thm:tight} identifies the niche with the region below the graph, including the open base. For five phases \Cref{u2:prop:CG} gives the same properties for the core joined to its two tails. Apply \Cref{u2:lem:abstract,u2:lem:recover}.
\end{proof}

\subsection{Width and rotation}\label{u2:sec:D}

We use the width $\mathrm w_r$ of \Cref{un:sec:width}.

\begin{theorem}[The unique strip orientation]\label{u2:lemD}
Let $Z=S_\theta$ with $0<\theta\le\varphi^*$, or $Z=G_\theta$ with $\varphi^*<\theta\le\pi/2$.
\begin{enumerate}[label=\textup{(\alph*)}]
\item $\mathrm{w}_{\pi/2}(Z)=1$, and $\mathrm{w}_r(Z)>1$ for every $r\in[0,\pi]\setminus\{\pi/2\}$.
\item If $S$ is a moving sofa and $g(p)=R_\psi p+v$ is a rigid motion with $g(S)=Z$, then $\psi\in\pi\mathbb Z$. In particular, if $|\psi|<\pi$, then $S=Z-v$ is a translate of $Z$.
\end{enumerate}
\end{theorem}
\begin{proof}
(a) Use the four contacts $T_L=c_\beta(0)$, $V_R=c_\alpha(0)$, $T_R=c_\alpha(\theta)$ and $V_L=c_\beta(\theta)$ of the candidate cap $K_G$. The two $T$'s lie on the ceiling since $\beta(0)=\alpha(\theta)=\pi/2$. The two $V$'s lie on the floor because $f(0)=g(\theta)=1/s$ (\Cref{prop:Ktheta,def:phases}), as in the proof of \Cref{prop:limit}. All four belong to $Z$ since the upper boundary of $K_G$ avoids the niche by \Cref{prop:iff}.

The outer corner cancels when we subtract the two contacts at the same time. The horizontal displacements are
\[
 (V_R-T_L)_1=\frac cs+g(0),\qquad
 (T_R-V_L)_1=\frac cs+f(\theta).
\]
By reflection $g(0)=f(\theta)$. In both families $f$ increases strictly from $1/s$, by the exponential formula in \Cref{sec:stationary} or by \Cref{lem:mono}. Thus both displacements exceed $(1+c)/s=\cot(\theta/2)\ge1$. Apply \Cref{un:lem:widthcrit}(a). The ceiling and floor contacts give vertical width one.

(b) A translate of $S$ lies in the first arm $H_\theta\subseteq\{0\le y\le1\}$ (\Cref{def:intro-sofa}), so $\mathrm w_{\pi/2}(S)\le1$, and \Cref{un:lem:norot} applies.
\end{proof}

\section{Uniqueness for acute and right angles}\label{u2:sec:proof}

\begin{theorem}[Uniqueness of the optimal sofa, $0<\theta\le\pi/2$]\label{u2:thm:unique}
Let $0<\theta\le\pi/2$. Every optimal sofa is congruent to $G_\theta$, and each of its motions has net rotation $\omega\ge\theta$ with $\theta-\omega\in\pi\Z$.
\end{theorem}
\begin{proof}
\emph{Reduction to a full turn.} Fix an optimal sofa $S$ and a motion of net rotation $\omega$. Since $|S|=\mu(\theta)\ge H(\theta)$, \Cref{lem:rev2} gives $\omega>0$ and a copy in standard position for $\min(\omega,\theta)$. If $\omega\ge\theta$, take the cap of this copy. Otherwise \Cref{u1:cor:rot} supplies a full-turn cap containing a rotated copy outside its niche. In either event we have a congruent copy $S'$ and a $\theta$-cap $K$ with
\[
 S'\subseteq K\setminus\N(K),\qquad \N(K)\subseteq K,\qquad
 \mu(\theta)=|S'|\le\A(K)\le\mu_\theta=\mu(\theta)
\]
by \Cref{u1:lem:maxval}.

\emph{Equality and recovery.} By \Cref{u2:cor:A}, $K\setminus\N(K)$ is a horizontal translate of $G_\theta$. The closed subset $S'$ has full area there, so \Cref{u2:lemC} gives equality of the sets. Finally \Cref{u2:lemD,un:lem:norot} give $\theta-\omega\in\pi\Z$. Since $\omega>0$ and $\theta\le\pi/2$, we must have $\omega\ge\theta$.
\end{proof}

\begin{remark}
The theorem includes $\theta=\pi/2$, where it is the uniqueness of Gerver's sofa \cite{vltanh}. The penalized selection of \Cref{ch:uniq-acute} is needed only to know that the cap of an arbitrary optimal sofa has the structure of \Cref{part:acute}. The floating estimates control the arms during a full turn. The pinned estimates let us complete a partial turn in either regime.
\end{remark}

\begin{remark}[Obtuse angles]
For $\pi/2<\theta<\pi$ this argument fails in several places. A sofa can then rotate either with the turn, by $\theta$, or against it, by $\pi-\theta$, and the two kinds of motion exchange optimality at $\theta_c=136.672\ldots^\circ$ (numerically observed by \citet{he2026}). Also, the negative parts in \Cref{thm:injU} now have nonzero incoming values, and the proof of niche containment for balanced polygons requires the outer wall normals to lie in an arc of length at most $\pi$. \Cref{part:obtuse} proves the obtuse case by a different route.
\end{remark}

\part{Obtuse angles and the hardest corner}\label{part:obtuse}
\chapter{The Pattern-I Sofas for Obtuse Angles}\label{o:ch:G}
At a right angle the two inner walls touch Gerver's sofa during disjoint intervals. As the angle increases these intervals first meet, then overlap. Eventually each contains the entire interval of corner contact. At that point five phases become three.

We construct $G_\theta$ up to $\theta_3$, beyond the angle $\theta_c$ at which the teardrop becomes optimal. This chapter gives geometric criteria for a proposed set of contacts to produce a moving sofa. We state the ranges and areas of the resulting families at the end. After constructing the teardrop in \Cref{o:ch:T}, we determine the cuts for three phases in \Cref{ch:match-three} and for five phases in \Cref{ch:match-five}.

For obtuse angles we return to \Cref{fw:def:cap}. The niche $\N(K)$ is the union of the open wedges in the whole plane, and $\A(K)=|K\setminus\N(K)|$ counts the area that remains in the cap.

\section{One family of sofas for all angles}\label{o:sec:G-family}
The same balance law describes all four rows of the table below. Let the first inner wall trace the $D$-tail on $[0,\psi]$, the corner trace the core on $[\varphi,\theta-\varphi]$, and the second inner wall trace the $B$-tail on $[\theta-\psi,\theta]$. The two tails must meet the ends of the core.

\begin{figure}[t]
\centering
\begin{tikzpicture}[x=0.075cm,y=0.55cm,font=\scriptsize]
\foreach \row/\th/\ph/\ps/\name in {0/60/0/0/{one phase, $\theta=60^\circ$},-2/90/2.245/39.03/{five phases, Gerver type, $\theta=90^\circ$},-4/100/5.284/62.34/{five phases, obtuse type, $\theta=100^\circ$},-6/125/19.83/105.17/{three phases, $\theta=125^\circ$}}{
  \begin{scope}[shift={(0,\row)}]
  \node[anchor=east,align=right] at (-3,0.55) {\name};
  \draw[gray] (0,0) -- (\th,0);
  \draw (0,-0.1) -- (0,0.1) node[below=3pt] {$0$};
  \draw (\th,-0.1) -- (\th,0.1) node[below=3pt] {$\theta$};
  \ifdim\ps pt>0pt
    \fill[blue!45] (0,0.75) rectangle (\ps,1.0);
    \fill[blue!45] ({\th-\ps},0.15) rectangle (\th,0.4);
  \fi
  \fill[red!55] (\ph,0.45) rectangle ({\th-\ph},0.7);
  \end{scope}}
\fill[blue!45] (0,-7.3) rectangle (8,-7.05); \node[anchor=west] at (9,-7.17) {$D$-tail (top) and $B$-tail (bottom)};
\fill[red!55] (70,-7.3) rectangle (78,-7.05); \node[anchor=west] at (79,-7.17) {core};
\end{tikzpicture}
\caption{The contact phases of the sofas $G_\theta$, at four angles drawn to scale in $t$. The top and bottom bars show contact with the inner walls of the first and second arms, respectively. The middle bar shows contact with the inner corner. The tails are disjoint in time at $90^\circ$, overlap at $100^\circ$, and each covers the whole core at $125^\circ$.}\label{o:fig:G-family}
\end{figure}
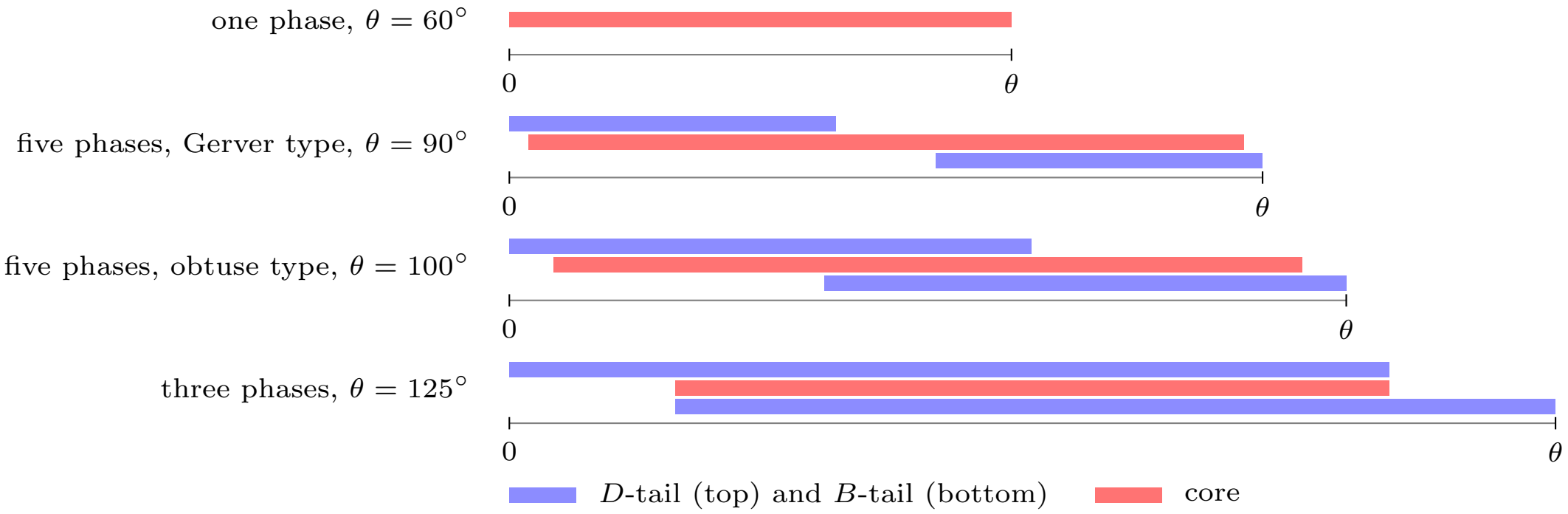

Recall from \Cref{sec:ch6,sec:fp-setting} the arm lengths $f,g$ and the radius of curvature $\rb$ of the cap at its contact with the outer $\beta$-wall. We define them again in \Cref{o:A:def:arm}. On the $\beta$-wall, the core contributes $F=(f-\tau)/s$ to the balance of contact lengths and the $D$-tail contributes $1-\rb$ while it is active (\Cref{cor:contact-balance}). Thus the required outer density satisfies
\[
 \rb=F\mathbf1_{[\varphi,\theta-\varphi]}+(1-\rb)\mathbf1_{[0,\psi]}
 \qquad\text{almost everywhere}.
\]
Reflection gives $\ra(t)=\rb(\theta-t)$. The relative order of the four cut times determines the phases (\Cref{o:fig:G-family}).
\begin{center}
\begin{tabularx}{\linewidth}{@{}>{\raggedright\arraybackslash}Xll@{}}
\toprule
contact pattern & cuts & angle range\\
\midrule
one phase & $\varphi=\psi=0$ & $0<\theta\le\varphi^*$\\
five phases, Gerver type & $0<\varphi<\psi<\theta/2$ & $\varphi^*<\theta<\theta_1$\\
five phases, obtuse type & $\theta/2\le\psi<\theta-\varphi$ & $\theta_1\le\theta<\theta_2$\\
three phases & $\psi=\theta-\varphi$ & $\theta_2\le\theta\le\theta_3$\\
\bottomrule
\end{tabularx}
\end{center}
At $\varphi^*$ both cuts emerge from zero (\Cref{thm:exist}). At $\pi/2$ we recover Gerver's sofa. The same crossing criterion determines the cuts on both sides of the right angle while they retain the Gerver order (\Cref{sec:hand-unique,o:A:sec:fam5proof}). At $\theta_1$ the two inner walls exchange the order of their switches. The middle phase has zero length at the switch, so either five-phase description applies there. At $\theta_2$ the two intervals with just one tail and the core shrink to points.

\section{Arm lengths and the corner path}\label{o:A:sec:arm}
In the frame of \Cref{fw:ch:caps} the wall tangents satisfy
\begin{equation}\label{o:A:eq:dots}
\va=-u_{t-\theta},\quad \vb=-u_t,\qquad \va=s\,\ub+c\,\vb ,
\end{equation}
and the inner corner of $L_t(y)$ is $y-w(t)$ with $w(t)=(\ua+\ub)/(1+c)$, $w\cdot\ua=w\cdot\ub=1$. The first arm is horizontal at $t=0$ and the second at $t=\theta$.
\begin{definition}[Pattern-I moving sofa]\label{o:A:def:sofa}
A nonempty compact connected set $S\subset P$ is a \emph{pattern-I moving sofa} for the hallway turning by $\theta$ if there is a continuous $y:[0,\theta]\to\R^2$ with $y_2(0)=y_2(\theta)=1$ and $S\subset L_t(y(t))$ for all $t\in[0,\theta]$.
\end{definition}
\begin{remark}
The endpoint heights put $S$ in the first arm at $t=0$ and in the second arm at $t=\theta$, since $S\subset P$. Slide the first hallway far enough to the right and the last far enough to the left to put $S$ beyond the corresponding inner corner. Reversing the initial slide and appending the final one gives a motion in the sense of \Cref{o:def:A-motion} after returning to the fixed hallway frame (\Cref{o:lem:A-explicit}(a)). Hence $|S|\le\mu(\theta)$.
\end{remark}
\subsection{Arm lengths}
We now run the construction of \Cref{sec:ch6} in reverse. We start with one proposed arm length and obtain the other by reflection. Until convexity and containment have been verified, all contact points and radii are formal data.
\begin{definition}\label{o:A:def:arm}
An \emph{arm-length function} is a continuous, piecewise real-analytic $f:[0,\theta]\to\R$ with $f(0)=1/s$. Put $g(t)=f(\theta-t)$ and
\[ F=\frac{f-\tau}{s},\qquad G=\frac{g-\tau}{s},\qquad \ra=-f'+\frac{g+cf}{s},\qquad \rb=g'+\frac{f+cg}{s}. \]
Each analytic piece extends to its endpoints. Equations for derivatives and radii are understood on the open pieces, with one-sided limits at the finitely many breaks. Equivalently
\begin{equation}\label{o:A:eq:FG}
sF'=G+cF+1-\ra,\qquad sG'=\rb-F-cG-1 ,
\end{equation}
because $\tau(1+c)=s$. By reflection $G(t)=F(\theta-t)$ and $\ra(t)=\rb(\theta-t)$. Define the curves
\begin{gather*}
y(0)=(0,1),\quad y'=\frac{g\,\va+f\,\vb}{s};\qquad q=y-w;\\
c_\alpha=y-f\,\va,\quad c_\beta=y+g\,\vb;\qquad \EB=c_\alpha-\ua,\quad \ED=c_\beta-\ub .
\end{gather*}
\end{definition}
Here $y$ will be the outer corner and $q$ the inner corner. $c_\alpha,c_\beta$ are the contact points of the outer walls, at distances $f,g$ from $y$. $\EB,\ED$ are the points of the inner walls opposite to them. In Romik's labels the outer walls are $A,C$, the inner walls $B,D$, and the inner corner is $x$.

\begin{lemma}[Kinematics]\label{o:A:lem:kin}
Let $f$ be an arm-length function.
\begin{enumerate}[label=(\alph*)]
\item $c_\alpha'=\ra\,\va$ and $c_\beta'=\rb\,\vb$.
\item $q'=G\,\va+F\,\vb$ and $q(0)=(-\tau,0)$.
\item $\EB=q-sF\,\va$, $\ED=q+sG\,\vb$, $\EB'=(1-\ra)\,u_{t-\theta}$ and $\ED'=(1-\rb)\,u_t$.
\item $c_\alpha(0)=(c/s,0)$, $c_\beta(0)=(-g(0),1)$, $\ED(0)=(-g(0),0)$, and $y_2(\theta)=1$.
\item (Symmetry.) Let $x_0=q_1(\theta/2)$ and $\sigma(p)=(2x_0-p_1,p_2)$. Then $\sigma q(t)=q(\theta-t)$, $\sigma y(t)=y(\theta-t)$, $\sigma c_\beta(t)=c_\alpha(\theta-t)$ and $\sigma\ED(t)=\EB(\theta-t)$. The linear part of $\sigma$ maps $\ub(t),\vb(t)$ to $\ua(\theta-t),-\va(\theta-t)$.
\end{enumerate}
\end{lemma}
\begin{proof}
In \Cref{lem:corners,lem:fprime} these formulas were derived from a cap. Here they are definitions, and the same computations run backward. For example,
\[
 c_\beta'=\frac{g(s\ub+c\vb)+f\vb}{s}+g'\vb-g\ub=\rb\vb.
\]
Using $\vb=c\va-s\ua$ gives $c_\alpha'=\ra\va$. Subtracting $w'=\tau(\va+\vb)/s$ from $y'$ gives $q'$. The expressions for the offset curves follow from $w=\ua+\tau\va=\ub-\tau\vb$ in \Cref{z:lem:corners0}, and differentiation gives their velocities.

At zero we have $w(0)=(\tau,1)$, $\va(0)=(-c,s)$ and $\vb(0)=(-1,0)$. Substitution gives the initial points. For symmetry, the linear part $\sigma_0$ sends $u_\gamma$ to $u_{\pi-\gamma}$, so it interchanges the two normals at reflected times and reverses the corresponding tangents. Hence
\[
 \frac{d}{dt}\sigma q(\theta-t)=-\sigma_0 q'(\theta-t)=q'(t).
\]
The curves agree at the midpoint by the choice of $x_0$. Adding the offset $w$ gives the symmetry of $y$, in particular $y_2(\theta)=1$, and the contact formulas give the remaining identities.
\end{proof}

\subsection{The wedges}
With $y=y(t)$ the inner wedge of $L_t(y(t))$ is
\[ W(t)=\{p:A_p(t)<0,\ B_p(t)<0\},\qquad A_p(t)=(p-q(t))\cdot\ua(t),\quad B_p(t)=(p-q(t))\cdot\ub(t). \]
By Lemma~\ref{o:A:lem:kin}(e), $\sigma W(t)=W(\theta-t)$ and $A_{\sigma p}(\theta-t)=B_p(t)$.

\begin{lemma}[Wedge identities]\label{o:A:lem:AB}
For all $t,x\in[0,\theta]$,
\begin{align*}
B_{\ED(x)}(t)&=\int_t^x(1-\rb(r))\sin(r-t)\dd r, & B_{q(x)}(t)&=B_{\ED(x)}(t)+sG(x)\sin(x-t),\\
A_{\EB(x)}(t)&=\int_x^t(1-\ra(r))\sin(t-r)\dd r, & A_{q(x)}(t)&=A_{\EB(x)}(t)+sF(x)\sin(t-x).
\end{align*}
\end{lemma}
\begin{proof}
$\ED(t)-q(t)=sG\vb$ is orthogonal to $\ub(t)$, so $B_{\ED(x)}(t)=(\ED(x)-\ED(t))\cdot\ub(t)=\int_t^x(1-\rb)\,u_r\cdot u_{\pi/2+t}\dd r$. Also $q(x)=\ED(x)-sG(x)\vb(x)$ and $\vb(x)\cdot\ub(t)=-\sin(x-t)$. The second line is the mirror image.
\end{proof}

\begin{lemma}[Shape of a wedge]\label{o:A:lem:wedge}
Let $0<t<\theta$. Then $W(t)=q(t)+\{r\,u_\gamma:r>0,\ \pi+t<\gamma<2\pi+t-\theta\}$, and all these directions point strictly downward. Hence:
\begin{enumerate}[label=(\alph*)]
\item If $q_2(t)\le0$, then $W(t)\cap\{p_2\ge0\}=\emptyset$.
\item If $q_2(t)>0$, then $W(t)\cap\{p_2>0\}$ is the open triangle $\mathcal T(t)$ with vertices $q(t)$, $X_\beta(t)$, $X_\alpha(t)$, where $X_\beta(t)$ (resp.\ $X_\alpha(t)$) is the point of $\{p_2=0\}$ on the line through $q(t)$ with direction $u_t$ (resp.\ $u_{t-\theta}$). Moreover $W(t)\cap\{p_2=0\}$ is the open segment $(X_\beta(t),X_\alpha(t))$, and $X_\beta(t)_1<X_\alpha(t)_1$.
\end{enumerate}
For $t\in\{0,\theta\}$ we have $W(t)\subset\{p_2<0\}$.
\end{lemma}
\begin{proof}
The angular interval is exactly the open sector of \Cref{lem:wedge}. It lies in the lower half-circle. Thus the wedge misses the floor if its apex is at or below it. For a positive apex height, the two boundary rays meet the floor with separation
\[
 X_\alpha(t)_1-X_\beta(t)_1=q_2(t)\big(\cot t+\cot(\theta-t)\big)
 =\frac{s\,q_2(t)}{\sin t\sin(\theta-t)}>0 .
\]
This gives (a) and (b) even when both floor intercepts lie to one side of the apex.

At $t=0$ the upper bound on height is $q_2(0)=0$, with strict inequality in the wedge. Reflection gives the other endpoint.
\end{proof}

\section{Balanced data and a validity criterion}\label{o:A:sec:criterion}
The construction has two steps. Balanced data fix the arcs by the balance law. A validity criterion then says when these arcs bound a moving sofa. For the three- and five-phase sofas of the following sections it then remains only to check the criterion.

\subsection{Balanced data}
\begin{definition}\label{o:A:def:bal}
A \emph{balanced datum} is a triple $(f;\varphi,\psi)$, where $f$ is an arm-length function and $0<\varphi<\theta/2$, $\varphi<\psi\le\theta-\varphi$, such that
\begin{equation}\label{o:A:eq:B}
\rb=\begin{cases}\tfrac12&\text{on }[0,\varphi),\\[2pt] \tfrac{1+F}2&\text{on }[\varphi,\psi],\\[2pt] F&\text{on }(\psi,\theta-\varphi],\\[2pt] 0&\text{on }(\theta-\varphi,\theta],\end{cases}
\qquad\text{and}\qquad \ED(\psi)=q(\theta-\varphi).
\end{equation}
\end{definition}
The density table solves the balance law at the start of the chapter for $\rb$. The second equation joins the $D$-tail to the core. Reflection gives the density on the other wall and the other join $\EB(\theta-\psi)=q(\varphi)$. The two times in each join coincide exactly in the three-phase case $\psi=\theta-\varphi$.

For a balanced datum let
\[ \Sigma=\ED([0,\psi])\ \cup\ q([\varphi,\theta-\varphi])\ \cup\ \EB([\theta-\psi,\theta]) \]
($D$-tail, core, $B$-tail). By \eqref{o:A:eq:B} this is a curve from $\ED(0)$ to $\EB(\theta)=\sigma\ED(0)$, and $\sigma\Sigma=\Sigma$. Put
\[ \ell=\int_0^\theta\rb(t)\cos t\dd t . \]

\begin{lemma}[Half-width]\label{o:A:lem:ell}
For a balanced datum, $\ell=x_0-\ED(0)_1$. Consequently
\begin{gather*}
c_\beta(0)=(x_0-\ell,1),\quad c_\alpha(\theta)=(x_0+\ell,1),\quad c_\beta(\theta)=(x_0-2\ell,0),\quad c_\alpha(0)=(x_0+2\ell,0),\\
\ED(0)=(x_0-\ell,0),\qquad \EB(\theta)=(x_0+\ell,0).
\end{gather*}
\end{lemma}
\begin{proof}
Project the balance law onto the horizontal axis. Since $\ED'=(1-\rb)u_t$, the tail accounts for its horizontal displacement,
\[
 \ell=\ED(\psi)_1-\ED(0)_1+
     \int_\varphi^{\theta-\varphi}F\cos t\dd t .
\]
On the core $q'=-G u_{t-\theta}-F u_t$ by \Cref{o:A:lem:kin}(b). The two terms have equal horizontal integrals by reflection, so
\[
 \int_\varphi^{\theta-\varphi}F\cos t\dd t
 =\tfrac12\big(q_1(\varphi)-q_1(\theta-\varphi)\big)
 =x_0-q_1(\theta-\varphi).
\]
The junction equation cancels the two intermediate coordinates, giving $\ell=x_0-\ED(0)_1$.

Now $c_\beta(0)=\ED(0)+(0,1)$. By Lemma~\ref{o:A:lem:kin}(a), $c_\beta(\theta)_1=c_\beta(0)_1-\int_0^\theta\rb\cos t\dd t$, and $c_\beta(\theta)_2=y_2(\theta)+g(\theta)\vb(\theta)_2=1-\frac1s\sin\theta=0$. The remaining points are mirror images.
\end{proof}

\begin{lemma}[The cap]\label{o:A:lem:cap}
Let $(f;\varphi,\psi)$ be a balanced datum with $\rb\ge0$ and $\ell>0$. Then the closed curve
\[ [c_\alpha(\theta),c_\beta(0)]\ \cup\ c_\beta([0,\theta])\ \cup\ [c_\beta(\theta),c_\alpha(0)]\ \cup\ c_\alpha([0,\theta]) \]
bounds a compact convex set $K\subset P$ with
\[ K\subset\{p:(p-y(t))\cdot\ua(t)\le0,\ (p-y(t))\cdot\ub(t)\le0\}\quad(0\le t\le\theta), \]
$K\cap\{p_2=0\}=[c_\beta(\theta),c_\alpha(0)]$, and $[x_0-\ell,x_0+\ell]\times[0,1]\subset K$.
\end{lemma}
\begin{proof}
Traverse the curve in the order written. The top edge has direction $u_\pi$ and length $2\ell$. By Lemma~\ref{o:A:lem:kin}(a), $c_\beta$ moves with velocity $\rb\,u_{\pi+t}$, $\rb\ge0$. The bottom edge has direction $u_{2\pi}$ and length $4\ell$. Finally $c_\alpha$ moves with velocity $\ra\,u_{3\pi-\theta+t}$, $\ra\ge0$. So the tangent angle is nondecreasing, from $\pi$ to $3\pi$. A closed curve with nondecreasing tangent angle of total variation $2\pi$ is the boundary of a compact convex set. The line through $c_\beta(t)$ with direction $\vb(t)$ is a supporting line with outward normal $\ub(t)$, and it contains $y(t)=c_\beta(t)-g\vb(t)$. This gives the half-plane for $\ub$; $\ua$ is symmetric. The top and bottom edges are supporting segments, so $K\subset P$ and $K\cap\{p_2=0\}$ is the bottom edge. The rectangle has its upper corners at the ends of the top edge and its lower corners on the bottom edge (Lemma~\ref{o:A:lem:ell}), so it lies in $K$.
\end{proof}

\subsection{The sofa}
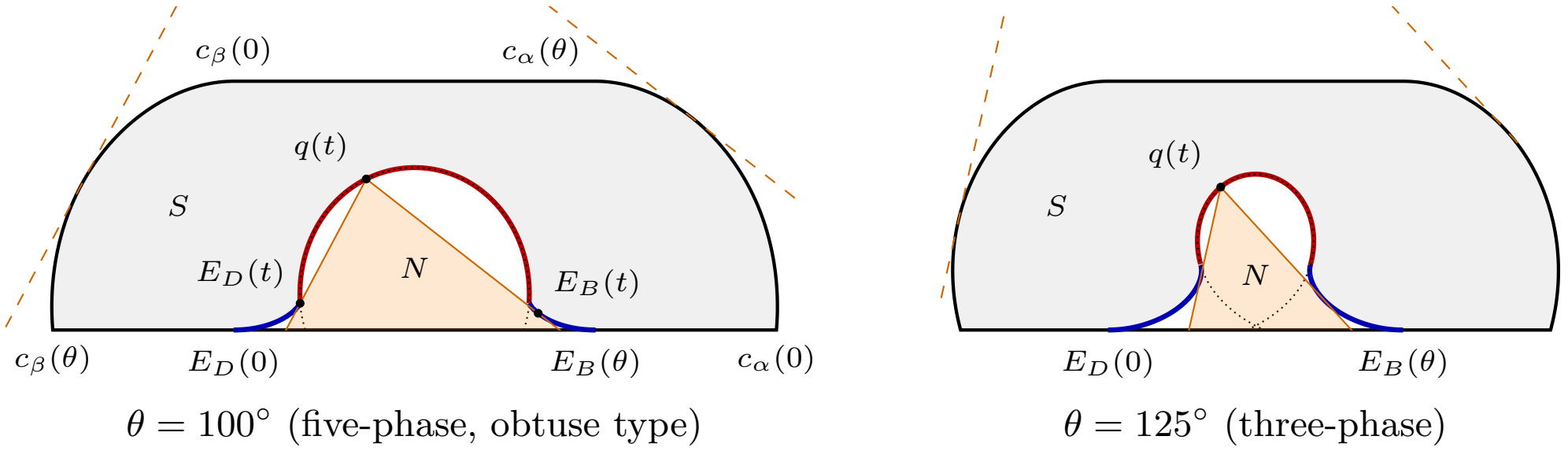
\begin{figure}[t]
\centering
\begin{tikzpicture}[scale=2.09]
\begin{scope}
\figACoords
\fill[gray!12] \figACap;
\fill[white] \figANiche -- cycle;
\draw[thick] \figACap;
\draw[very thick,blue!70!black] \figADtail;
\draw[very thick,red!70!black] \figACore;
\draw[very thick,blue!70!black] \figABtail;
\draw[densely dotted] \figAQ;
\begin{scope}
\clip (-1.75,0) rectangle (1.75,1.3);
\fill[orange,opacity=0.18] \figAWedge -- cycle;
\draw[orange!80!black] \figAWedge;
\draw[orange!80!black,dashed] \figAOuter;
\end{scope}
\fill (Aq) circle (0.5pt) node[above left=1pt] {\scriptsize $q(t)$};
\fill (AED) circle (0.5pt) node[above left=0pt] {\scriptsize $E_D(t)$};
\fill (AEB) circle (0.5pt) node[above right=0pt] {\scriptsize $E_B(t)$};
\node[below=1pt] at (AEDz) {\scriptsize $E_D(0)$};
\node[below=1pt] at (AEBz) {\scriptsize $E_B(\theta)$};
\node[below] at (AVL) {\scriptsize $c_\beta(\theta)$};
\node[below] at (AVR) {\scriptsize $c_\alpha(0)$};
\node[above] at (ATL) {\scriptsize $c_\beta(0)$};
\node[above left=0pt] at (ATR) {\scriptsize $c_\alpha(\theta)$};
\node at (0,0.25) {\scriptsize $N$};
\node at (-0.95,0.5) {\scriptsize $S$};
\node at (0,-0.39) {\small $\theta=100^\circ$ (five-phase, obtuse type)};
\end{scope}
\begin{scope}[xshift=3.38cm]
\figBCoords
\fill[gray!12] \figBCap;
\fill[white] \figBNiche -- cycle;
\draw[thick] \figBCap;
\draw[very thick,blue!70!black] \figBDtail;
\draw[very thick,red!70!black] \figBCore;
\draw[very thick,blue!70!black] \figBBtail;
\draw[densely dotted] \figBQ;
\begin{scope}
\clip (-1.45,0) rectangle (1.45,1.3);
\fill[orange,opacity=0.18] \figBWedge -- cycle;
\draw[orange!80!black] \figBWedge;
\draw[orange!80!black,dashed] \figBOuter;
\end{scope}
\fill (Bq) circle (0.5pt) node[above left=1pt] {\scriptsize $q(t)$};
\node[below=1pt] at (BEDz) {\scriptsize $E_D(0)$};
\node[below=1pt] at (BEBz) {\scriptsize $E_B(\theta)$};
\node at (0,0.22) {\scriptsize $N$};
\node at (-0.8,0.5) {\scriptsize $S$};
\node at (0,-0.39) {\small $\theta=125^\circ$ (three-phase)};
\end{scope}
\end{tikzpicture}
\caption{The cap $K$ has a thick outline. The two blue tails and the red core bound the region removed from $K$ to form $S$. The dotted arcs show the rest of the corner path. The orange lines show the wedge $W(t)$ and the outer walls (dashed) at $t=0.62\,\theta$. The top edge of $K$ has length $2\ell$ and the bottom edge $4\ell$ by \Cref{o:A:lem:ell}.}\label{o:A:fig:sofa}
\end{figure}

We will check that the proposed boundary is simple and that the wedges miss it. One might still worry that a wedge could lie on the wrong side of that boundary, especially when the corner runs below the floor. The circular arc at the start of the first tail will determine the side for us.
\begin{definition}\label{o:A:def:S}
Let $(f;\varphi,\psi)$ be a balanced datum with $\rb\ge0$ and $\ell>0$, and let the \emph{base} be $b=[\ED(0),\EB(\theta)]$, with relative interior $b^\circ$. Traverse $\Sigma$ along the $D$-tail, the reversed core and the $B$-tail. When this is a simple arc as in (N1), let $N$ be the interior of the Jordan curve $\Sigma\cup b$. We impose the following conditions.
\begin{itemize}[nosep]
\item[(N1)] $\Sigma$ is a simple arc, and $\Sigma\setminus\{\ED(0),\EB(\theta)\}\subset(x_0-\ell,x_0+\ell)\times(0,1)$.
\item[(N2)] $\Sigma\cap W(t)=\emptyset$ for all $0<t<\theta$.
\end{itemize}
Here $N$ is the region we propose to remove (\Cref{o:A:fig:sofa}). For a valid sofa we need only show that it contains every wedge above the floor. In \Cref{o:A:swept-niche} we will prove that the wedges sweep out all of $N$ for our two families. Put
\[ S=K\setminus(N\cup b^\circ). \]
\end{definition}

\begin{proposition}[Assembly]\label{o:A:prop:assembly}
Let $(f;\varphi,\psi)$ be a balanced datum with $\rb\ge0$, $\ell>0$ and (N1) and (N2). Then $S$ is the closed Jordan domain bounded by $(\partial K\setminus b^\circ)\cup\Sigma$. It satisfies $S\subset K\subset P$ and $S\subset L_t(y(t))$ for all $t\in[0,\theta]$, where $y_2(0)=y_2(\theta)=1$ (Lemma~\ref{o:A:lem:kin}(d)). So it is a pattern-I moving sofa, and
\begin{equation}\label{o:A:eq:area}
|S|=\int_0^\theta\rb(t)\,(1+\cos t)\dd t .
\end{equation}
\end{proposition}
\begin{proof}
\emph{Topology.} By (N1) and \Cref{o:A:lem:cap}, the open arc of $\Sigma$ lies in $\operatorname{int}K$. Thus replacing $b$ in $\partial K$ by $\Sigma$ gives a Jordan curve $J_S$. Orient $\partial K$ and $\partial N$ counterclockwise. They traverse $b$ in the same direction, so subtracting the two curves cancels $b$ and leaves $J_S$. The winding number of $J_S$ off the two original boundaries is therefore $\mathbf1_K-\mathbf1_N$. Here $N\subset\operatorname{int}K$ since $\Sigma\cup b$ lies in the rectangle of \Cref{o:A:lem:cap}.

Near each point of $b^\circ$ a small disc meets $\partial N$ only along the floor. Its lower half is exterior, so the upper half belongs to $N$. Thus $b^\circ$ is outside $J_S$, and the inside of $J_S$ is precisely $\operatorname{int}K\setminus\overline N$. Adding $J_S$ gives $S$, a compact connected set.

\emph{Which side of the arc?} By \Cref{o:A:lem:wedge}, we need only consider times $0<t<\theta$ with $q_2(t)>0$. The open triangle $\mathcal T(t)$ then misses $\Sigma\cup b$ by (N2). We show that it lies in $N$.

For $0<t\le\varphi$, the first tail has radius $1/2$. Integrating $\ED'=u_t/2$ gives
\[
 \ED(t)=\ED(0)+\tfrac12(\sin t,1-\cos t).
\]
Its tangent is the inner $\beta$-line, which meets the floor at
\[
 X_\beta(t)_1=\ED(t)_1-\ED(t)_2\cot t
 =\ED(0)_1+\tfrac12\tan(t/2).
\]
Since $t\le\varphi<\pi/2$, this intercept lies strictly between $\ED(0)_1$ and $\ED(t)_1$, hence in $b^\circ$ by (N1). The base of the triangle therefore overlaps $b^\circ$ in an interval of positive length. By the half-disc observation above, the triangle meets $N$ and by connectedness lies in $N$.

Throughout $[\varphi,\theta-\varphi]$ the apex belongs to the open arc of $\Sigma$, so (N1) gives $q_2(t)>0$. The triangles have continuously varying vertices and positive area. Nearby triangles overlap, so their union is connected and misses $\Sigma\cup b$. At time $\varphi$ we have just located the triangle in $N$, which places the whole union there. Reflection handles the last phase.

The open base of every such triangle lies in $b^\circ$ because its closure lies in $\overline N$ and $\overline N$ meets the floor only in $b$. Thus $S$ avoids all open wedges. The two outer half-planes already contain $K$ by \Cref{o:A:lem:cap}, proving the hallway containment.

\emph{Area.} By Green's theorem, $2|S|=\oint_{\partial S}(z-O)\cdot\nu\dd\sigma$ for any fixed $O$, with $\nu$ the outward unit normal. Group together the boundary points traced at the same time. By \Cref{o:A:lem:kin} their outward normal vectors weighted by arc length have the following densities with respect to time.
\[
\begin{array}{c|cc}
 &\ua&\ub\\ \hline
 \text{outer contacts}&\ra&\rb\\
 \text{inner wall contacts}&-(1-\ra)\mathbf1_{[\theta-\psi,\theta]}
                            &-(1-\rb)\mathbf1_{[0,\psi]}\\
 \text{reversed core}&-G\mathbf1_{[\varphi,\theta-\varphi]}
                     &-F\mathbf1_{[\varphi,\theta-\varphi]}
\end{array}
\]
Both columns sum to zero by \eqref{o:A:eq:B} and reflection. Hence within each group we may measure displacements from $q(t)$ instead of $O$. The inner walls and the core then contribute zero. Each outer wall is at distance one from $q(t)$, leaving $\ra+\rb$.

The horizontal edges also have total normal vector zero, since the top has length $2\ell$ and the two remaining floor segments have length $\ell$ each. Taking $O$ on the floor gives their contribution $2\ell$. By reflection,
\[
 |S|=\tfrac12\int_0^\theta(\ra+\rb)\dd t+\ell
     =\int_0^\theta\rb(1+\cos t)\dd t .
\]
\end{proof}

\subsection{Clearance and the enclosing rectangle}
We need two kinds of clearance. Each arc must lie below the top of the cap and between the vertical lines through the ends of its top edge. In addition, the two tails must stay on opposite sides of the symmetry axis. For obtuse angles the tail may turn back horizontally, so we bound how much of its initial gain it can lose.

\begin{lemma}[A common rectangle for the core and tails]\label{o:A:lem:rectangle}
For a balanced datum put $\chi=\theta-\varphi$ and $m=\theta/2$. Suppose that $F,G>0$ in the open core, $G\ge F$ on $[\varphi,m]$, $F(m)<1$, and
\[
 \tfrac12\le\rb<1\quad\text{a.e. on }[0,\max(\psi,m)] .
\]
If $\rb\le C$ on $[0,\chi]$ and
\begin{equation}\label{o:A:eq:rect-width}
 \sin\varphi>C(\chi-\pi/2)_+^2 ,
\end{equation}
then $\ell>0$ and the core lies in $(x_0-\ell,x_0+\ell)\times(0,1)$. The $D$-tail rises strictly from $\ED(0)$ and thereafter lies in $(x_0-\ell,x_0)\times(0,1)$. The $B$-tail is its reflection.
\end{lemma}
\begin{proof}
\emph{Height.} Since $\ED'=(1-\rb)u_t$, the tail rises strictly and $\ED(t)_2\le(1-\cos t)/2<1$ up to $\max(\psi,m)$. The core rises up to $m$ because $G\ge F$ and $\sin(\theta-t)>\sin t$ for $t<m$. On its left half $q_2(t)=\ED(t)_2+sG(t)\sin t>0$, and
\[
 q_2(m)<\tfrac12(1-\cos m)+s\sin m\le1 .
\]
The last inequality reduces, after division by $(1+\cos m)/2$, to $4\cos m(1-\cos m)\le1$. Reflection treats the right half.

\emph{Width.} The tail gains $\frac12\sin\varphi$ in horizontal distance before the core starts. Only negative values of $\cos t$ can cost any of this gain along the rest of the tail and then along the core traversed backward to $m$. The two costs have the same weight. Indeed let $m\le x\le\chi$. By \Cref{o:A:lem:kin}(b),(c) and the junction $q(\chi)=\ED(\psi)$,
\[
 q_1(x)-\ED(0)_1=\int_0^\psi(1-\rb)\cos t\dd t+\int_x^\chi\big(G\cos(\theta-t)+F\cos t\big)\dd t .
\]
Here $\rb=\frac12$ on $[0,\varphi)$, $1-\rb\ge0$ on the tail, $F,G\ge0$ on the core, and $\cos(\theta-t)\ge0$ for $t\ge m$. Hence
\[
 \begin{aligned}
 q_1(x)-\ED(0)_1
 &\ge\tfrac12\sin\varphi-\int_0^\psi(1-\rb)(-\cos t)^+\,dt
                   -\int_x^\chi F(-\cos t)^+\,dt\\
 &\ge\tfrac12\sin\varphi-\int_0^\chi\rb(-\cos t)^+\,dt>0 .
 \end{aligned}
\]
Here the second line uses the balance identity \eqref{o:A:eq:B}, and the integral is at most $C(\chi-\pi/2)_+^2/2$. The same bound on the loss applies to every partial tail after $\varphi$. Thus $\ED(t)_1>\ED(0)_1=x_0-\ell$ for $0<t\le\psi$. This persists up to $m$ if $m>\psi$, since $\ED(t)_1$ is increasing there. For $\varphi\le x\le m$ we now have $q_1(x)=\ED(x)_1+sG(x)\cos x>x_0-\ell$. At $m$ this gives $\ell>0$, and reflection gives the other bound on the core.

Finally the tail has greatest abscissa at $t^*=\min(\psi,\pi/2)$. Put $\bar t=\max(m,t^*)$. Then
\[
 \ED(t^*)_1\le\ED(\bar t)_1=q_1(\bar t)-sG(\bar t)\cos\bar t\le q_1(\bar t)\le q_1(m)=x_0.
\]
The first inequality is an equality unless $t^*=\psi<m$, and then $\ED(t)_1$ increases on $[\psi,m]$. For the last, $q_1'=-G\cos(\theta-t)-F\cos t<0$ on $(m,\bar t)$. If $\bar t=m$ the second inequality is strict since $G(m)\cos m>0$. Thus the tails stay on opposite sides of the axis.
\end{proof}

\begin{lemma}[Sharing the excess turn]\label{lem:excess-turn-width}
Let $0<\eta=\theta-\pi/2<\pi/2$ and $0<\varphi<\pi/2$. The width condition \eqref{o:A:eq:rect-width} holds if
\[
 \varphi\ge\frac{\eta}{1+C},\qquad
 C^3\tan\eta<1+C,\qquad C>0 .
\]
\end{lemma}
\begin{proof}
The hypothesis on $\varphi$ says $\eta-\varphi\le C\varphi$: the part of the core beyond the right angle is at most $C$ times the first cut. Concavity gives $\sin\varphi\ge\sin\eta/(1+C)$. Also
\[
 \eta^2\le\int_0^\eta\cos t\,\dd t\int_0^\eta\sec t\,\dd t
 \le\sin\eta\tan\eta
\]
by Cauchy--Schwarz and $\sec t\le\sec^2t$. Consequently
\[
 C(\eta-\varphi)_+^2\le\frac{C^3\eta^2}{(1+C)^2}
 \le\frac{C^3\tan\eta}{1+C}\sin\varphi<\sin\varphi .
\]
\end{proof}

\section{The three-phase sofa}\label{o:A:sec:three}

\subsection{The common outer and middle phases}
For the rest of the construction $\pi/2\le\theta<\pi$. On the outer phase only one tail is active, so its equations are the same as in \Cref{prop:closed}. Where both tails and the corner are active, the sum and difference of the arms satisfy a constant-coefficient system. The square of its characteristic exponent changes sign at $120^\circ$. To use the same expressions on both sides, put
\begin{gather*} \kappa_3^2=\frac{4c^2-1}{4s^2},\qquad K_0=\frac{c(1-c)(\frac12-c)}{2s^3},\\ C_0(\xi)=\cosh\kappa_3\xi,\qquad S_1(\xi)=\frac{\sinh\kappa_3\xi}{\kappa_3},\qquad C_2(\xi)=\frac{\cosh\kappa_3\xi-1}{\kappa_3^2}. \end{gather*}
These are entire functions of $\kappa_3^2$ and $\xi$; $\kappa_3^2<0$ (that is $\theta<120^\circ$) is allowed and gives trigonometric functions. In that case $s^2>\frac34$, so $|\kappa_3|^2=\frac{1-4c^2}{4s^2}<\frac13$, and for $|\xi|\le\theta/2<\pi/3$ we get $|\kappa_3\xi|<\pi/2$. Hence in all cases
\begin{equation}\label{o:A:eq:kappa-signs}
C_0(\xi)>0,\qquad S_1(\xi)\ \text{has the sign of }\xi\qquad(|\xi|\le\theta/2).
\end{equation}
On phase~I the arms depend on one real parameter $\lambda=f_{\rm I}'(0)$, the initial slope. They are
\begin{equation}\label{o:A:eq:phaseI}
f_{\rm I}(t)=\frac{1+\cos t}{2s}+\lambda\sin t,\qquad g_{\rm I}(t)=-\frac{\sin t}2-\frac{c(1+\cos t)}{2s}+\lambda\sin(\theta-t).
\end{equation}
These are the solutions of $\ra=0$, $\rb=\frac12$ with $f_{\rm I}(0)=1/s$, as in \Cref{prop:closed}.

The three-phase sofa and the obtuse type of five-phase sofa use the same outer and middle equations. They differ in the values of the arms when the middle phase starts.

\begin{lemma}[The outer phase]\label{lem:outer-arms}
If $0<\varphi<\theta/2$ and $f_{\rm I}'(\varphi)>0$, then $f_{\rm I}$ increases strictly and $g_{\rm I}$ is strictly concave on $[0,\varphi]$.
\end{lemma}
\begin{proof}
Recall that $\pi/2\le\theta<\pi$ in this section, so $c\le0$. The hypothesis says $\lambda s\cos\varphi>\sin\varphi/2$. Since $0<\varphi<\pi/2$, this gives $\lambda>0$. The tangent increases, so $\lambda s\cos t>\sin t/2$ at every earlier time, and $f_{\rm I}$ increases strictly. Since $c\le0$, we also have $c\cos t\le0$ and $\sin(\theta-t)=s\cos t-c\sin t\ge s\cos t$ on this interval, so
\[
 g_{\rm I}''(t)=\tfrac12\sin t+\frac{c\cos t}{2s}-\lambda\sin(\theta-t)
 \le\tfrac12\sin t-\lambda s\cos t<0 .
\]
\end{proof}

\begin{lemma}[Reflection in the middle phase]\label{lem:middle-reflection}
Use local time starting at $(F,G)=(U,V)$ and let $d=|c|-1/2$. Along the middle equations
\begin{equation}\label{eq:common-middle}
 sF'=(1+G)/2-|c|F,\qquad sG'=|c|G-(1+F)/2
\end{equation}
the difference after time $0\le h\le\theta/2$ is
\begin{equation}\label{eq:middle-gap}
 \Delta_{\rm mid}(h;U,V):=G(h)-F(h)
 =(V-U)C_0(h)-[1-d(U+V)]S_1(h)/s .
\end{equation}
Suppose $\Delta_{\rm mid}=0$. Then the arms on $[0,2h]$ are reflections of each other. If $h>0$ and $0\le U<V$, they are positive in the interior, with $G>F$ before the midpoint. If in addition $d<0$ and $V\le1$, then $G$ decreases strictly and $F$ increases strictly throughout.
\end{lemma}
\begin{proof}
Write $Y=G-F$. The sum and difference satisfy
\[
 s(F+G)'=(1+d)Y,\qquad sY'=d(F+G)-1 .
\]
Thus $Y''=\kappa_3^2Y$, giving \eqref{eq:middle-gap}. At equality of the arms, time reversal followed by interchange fixes the data and preserves the equations. Uniqueness gives the reflection. In particular
\[
 Y(t)=(V-U)\frac{S_1(h-t)}{S_1(h)}\qquad(h>0).
\]
If $0\le U<V$, the sum increases on the first half by \eqref{o:A:eq:kappa-signs}, so $G\ge(U+V)/2>0$ there. Integrating the first equation of \eqref{eq:common-middle} gives $F>0$ after the initial time on this half. Reflection gives interior positivity on the whole interval. When $d<0$, we have $sG'\le d<0$ wherever $G\le1$. Thus if $V\le1$, the arm decreases throughout and its reflection increases.
\end{proof}

For use in both closed forms, put $\xi=t-h$, $p=(f+g)/2$ and $m=(f-g)/2$ on a matched middle phase. Here $F+G=2(p-\tau)/s$ and $G-F=-2m/s$. The two equations for the sum and difference in the proof of \Cref{lem:middle-reflection} therefore read
\[
 sp'=(c-\tfrac12)\,m,\qquad sm'=(c+\tfrac12)(p-\tau)+\tfrac s2 .
\]
Eliminating $m$ gives $p''=\kappa_3^2(p-\tau)+(c-\frac12)/(2s)$. By $(1+c)\tau=s$ the constant term equals $K_0$. Thus $p''=\kappa_3^2p+K_0$ and $m=sp'/(c-1/2)$. By reflection $p'(0)=0$ in the centered coordinate. Thus if the common endpoint average of $f,g$ is $P_2$, the unique formula is
\begin{equation}\label{eq:common-middle-form}
 \begin{gathered}
 p=p_c+DC_2(\xi),\qquad m=\frac{sD}{c-1/2}S_1(\xi),\\
 p_c=\frac{P_2-K_0C_2(h)}{C_0(h)},\qquad
 D=\kappa_3^2p_c+K_0=\frac{\kappa_3^2P_2+K_0}{C_0(h)} ,
 \end{gathered}
\end{equation}
since $1+\kappa_3^2C_2=C_0$. Write $f_{\rm mid}(\xi;h,P_2)=p+m$ for this arm. In the original time coordinate the midpoint is always $\theta/2$.

\subsection{The three-phase matching equation}
In three phases the $D$-tail joins the corner at the very time when both contacts end. Since $\ED-q=sG\vb$, this requires $G(\theta-t_1)=F(t_1)=0$ at the reflected switches. It fixes the initial slope $\lambda$. The one remaining condition is equality of the arms at the midpoint.
\begin{definition}[Three-phase datum]\label{o:A:def:three}
Let $t_1\in(0,\theta/2)$, $h=\theta/2-t_1$, and
\[ \lambda=\frac{1-2c-\cos t_1}{2s\sin t_1}\ \ (\text{so that } f_{\rm I}(t_1)=\tau),\qquad \gamma_1=g_{\rm I}(t_1),\qquad G_1=\frac{\gamma_1-\tau}{s}. \]
The \emph{matching equation} is
\begin{equation}\label{o:A:eq:M}
M(t_1,\theta):=(\gamma_1-\tau)\,s\,C_0(h)-S_1(h)\Big[(c+\tfrac12)(\tau+\gamma_1)+\tau-s\Big]=0 .
\end{equation}
With $P_2=(\tau+\gamma_1)/2$ and the middle arm of \eqref{eq:common-middle-form}, define
\[ f(t)=\begin{cases} f_{\rm I}(t), & 0\le t\le t_1,\\[2pt] f_{\rm mid}(t-\theta/2;h,P_2), & t_1\le t\le\theta-t_1,\\[6pt] g_{\rm I}(\theta-t), & \theta-t_1\le t\le\theta .\end{cases} \]
\end{definition}

\begin{lemma}\label{o:A:lem:threebal}
If \eqref{o:A:eq:M} holds, then $(f;t_1,\theta-t_1)$ is a balanced datum, with
\[ (\ra,\rb)=(0,\tfrac12)\ \text{on }[0,t_1),\qquad \big(\tfrac{1+G}2,\tfrac{1+F}2\big)\ \text{on }[t_1,\theta-t_1],\qquad (\tfrac12,0)\ \text{on }(\theta-t_1,\theta], \]
$F(t_1)=0$, $G(t_1)=G_1$, and $D=\dfrac{G_1(c-\frac12)}{2S_1(h)}$.
\end{lemma}
\begin{proof}
The pair $(f_{\rm I},g_{\rm I})$ satisfies $\ra=0$, $\rb=1/2$ and $f_{\rm I}(0)=1/s$ by differentiation. By $(1+c)\tau=s$, the left side of \eqref{o:A:eq:M} is $s^2\Delta_{\rm mid}(h;0,G_1)$. Hence \Cref{lem:middle-reflection} joins the incoming pair to its reflection by \eqref{eq:common-middle-form}, with $m(-h)=-sG_1/2$, giving the stated value of $D$. The middle densities follow from \eqref{eq:common-middle} and \eqref{o:A:eq:FG}. So $f$ is an arm-length function with the stated $\ra,\rb$, which is \eqref{o:A:eq:B} with $\varphi=t_1$, $\psi=\theta-t_1$. Finally $F(t_1)=0$ gives $G(\theta-t_1)=0$, so $\ED(\theta-t_1)=q(\theta-t_1)$ by Lemma~\ref{o:A:lem:kin}(c).
\end{proof}

\subsection{Validity}
The three hypotheses of the next theorem have separate roles. (T1) makes the arms positive and ordered on the middle phase. (T2) keeps the radius $\rb=(1+F)/2$ below one, so that the tails clear every wedge. (T3) is the width condition \eqref{o:A:eq:rect-width} with $C=1$.

\begin{theorem}[Three-phase validity]\label{o:A:thm:three}
Let $\theta\in(\pi/2,\pi)$ and let $t_1\in(0,\theta/2)$ solve \eqref{o:A:eq:M}. Assume
\begin{itemize}[nosep]
\item[(T1)] $0<G_1\le1$;
\item[(T2)] $\theta<2\pi/3$, or $G<1$ on $(t_1,\theta-t_1]$;
\item[(T3)] $\sin t_1>\big(\theta-t_1-\frac\pi2\big)_+^2$.
\end{itemize}
Then $\rb\ge0$, $\ell>0$ and both (N1) and (N2) hold. So the set $S$ of Definition~\ref{o:A:def:S} is a pattern-I moving sofa, of area $\int_0^\theta\rb(1+\cos t)\dd t$.
\end{theorem}
\begin{proof}
Write $\varphi=t_1$, $\psi=\theta-t_1$.

\emph{Signs and radii.} By \Cref{o:A:lem:threebal} the middle equations start at $(0,G_1)$. Thus (T1) and \Cref{lem:middle-reflection} give $G>F$ on the left half before the midpoint and
\begin{equation}\label{o:A:eq:three-signs}
F>0\ \text{on }(t_1,\theta-t_1],\qquad G>0\ \text{on }[t_1,\theta-t_1),\qquad F(t_1)=G(\theta-t_1)=0 .
\end{equation}

We also have $G<1$ after $t_1$ on the middle phase, by the same lemma when $\theta<2\pi/3$ and by (T2) otherwise. Reflection gives $F<1$ before $\theta-t_1$ there. Consequently
\begin{equation}\label{o:A:eq:three-rho}
\tfrac12\le\rb=\tfrac{1+F}2\le1\ \text{on }[\varphi,\psi],\ \text{with }\rb<1\text{ on }[\varphi,\psi);\qquad 0\le\rb\le1\ \text{on }[0,\theta].
\end{equation}

\emph{Clearance and simplicity.} Here $\rb<1$ almost everywhere on the whole turn. By \Cref{o:A:lem:AB}, for any distinct $x,t\in[0,\theta]$,
\[
 B_{\ED(x)}(t)=\int_t^x(1-\rb(r))\sin(r-t)\dd r>0 .
\]
Indeed the sine has the sign of $r-t$, and reversing the limits compensates for the negative sign when $x<t$. At $x=t$ the clearance is zero. Thus the $D$-tail misses every open wedge, and so does the $B$-tail by reflection.

For $x$ on the core and $t\le x$ we have
\[
 B_{q(x)}(t)=B_{\ED(x)}(t)+sG(x)\sin(x-t)\ge0 ,
\]
strictly if $t<x$. Reflection gives $A_{q(x)}(t)\ge0$ for $t\ge x$. This proves (N2). Strictness also separates any two points of the core, since $B_{q(t)}(t)=0$.

If $q(t)=\ED(x)$ on the two arcs, the first strict inequality forces $x=t$. Then $G(t)=0$, so $t=\psi$. Reflection gives the unique junction with the other tail. Finally apply \Cref{o:A:lem:rectangle} with $C=1$. The arms are ordered as above, \eqref{o:A:eq:three-rho} gives the radius bounds and (T3) gives \eqref{o:A:eq:rect-width}. This places the arcs in the rectangle and makes the tails simple and disjoint, completing (N1).

We have $\rb\ge0$ by \eqref{o:A:eq:three-rho}, and Proposition~\ref{o:A:prop:assembly} applies.
\end{proof}

\begin{remark}\label{o:A:rem:three}
Of the corner path, only the core enters the simple arc $\Sigma$. The free parts of the path may cross, and the arm $F$ need not be monotone. Even the order of the two initial points $q(0)$ and $\ED(0)$ is immaterial here. Their signed separation is $sG(0)$, which vanishes at $\theta_3$. The floor intercept in \Cref{o:A:prop:assembly} depends only on the initial circular arc, so its position requires no sign assumption on $G(0)$.
\end{remark}

\section{The five-phase sofa}\label{o:A:sec:five}

\subsection{Definition}
Between the outer and middle phases there is now a phase in which one tail and the corner are active. Its equations are triangular. We can solve for $F$ first, then use that solution in the equation for $G$. If $\psi<\theta/2$, only the $F$ equation continues unchanged through the middle, where the corner is the sole contact with the inner boundary. If $\psi>\theta/2$, both tails are active in the middle and we use \Cref{lem:middle-reflection}.

Let $k=c/s$ and $A_0=\frac12-\frac{\tau}{2s}$. For given numbers $f_1,g_1$ put
\begin{equation}\label{o:A:eq:phaseII}
\begin{aligned}
f_{\rm II}(x)&=f_1e^{kx}+\frac\tau s\,\frac{e^{kx}-1}{k},\\
g_{\rm II}(x)&=g_1e^{-kx}+A_0\,\frac{1-e^{-kx}}{k}-\frac{f_1}{2s}\,\frac{\sinh kx}{k}-\frac{\tau}{2s^2}\,\frac{\cosh kx-1}{k^2}.
\end{aligned}
\end{equation}
All four quotients are entire in $k$. The pair $(f_{\rm II},g_{\rm II})$ is the solution of $\ra=G$, $\rb=\frac{1+F}2$, that is
\begin{equation}\label{o:A:eq:odeII}
sF'=cF+1,\qquad sG'=-\tfrac{1+F}2-cG,
\end{equation}
with initial values $(f_1,g_1)$ at $x=0$.

\begin{definition}[Five-phase datum]\label{o:A:def:five}
Let $\lambda\in\R$, $0<\varphi<\psi<\theta-\varphi$, and $L=\theta-\psi-\varphi>0$. Let $f_{\rm I},g_{\rm I}$ be as in \eqref{o:A:eq:phaseI}, $f_1=f_{\rm I}(\varphi)$, $g_1=g_{\rm I}(\varphi)$, and $f_2=f_{\rm II}(L)$, $g_2=g_{\rm II}(L)$.

\emph{Gerver type} ($\psi\le\theta/2$):
\[ f(t)=\begin{cases} f_{\rm I}(t),&0\le t\le\varphi,\\ f_{\rm II}(t-\varphi),&\varphi\le t\le\theta-\psi,\\ g_{\rm II}(\theta-t-\varphi),&\theta-\psi\le t\le\theta-\varphi,\\ g_{\rm I}(\theta-t),&\theta-\varphi\le t\le\theta,\end{cases}
\qquad\text{junction:}\quad g_{\rm II}(\psi-\varphi)=f_2. \tag{J$_{\rm G}$} \]

\emph{Obtuse type} ($\psi\ge\theta/2$): with $h=\psi-\theta/2$, $P_2=(f_2+g_2)/2$ and the middle arm of \eqref{eq:common-middle-form},
\[ f(t)=\begin{cases} f_{\rm I}(t),&0\le t\le\varphi,\\ f_{\rm II}(t-\varphi),&\varphi\le t\le\theta-\psi,\\ f_{\rm mid}(t-\theta/2;h,P_2),&\theta-\psi\le t\le\psi,\\[4pt] g_{\rm II}(\theta-t-\varphi),&\psi\le t\le\theta-\varphi,\\ g_{\rm I}(\theta-t),&\theta-\varphi\le t\le\theta,\end{cases} \]
\[ \text{junction:}\quad (f_2-g_2)\,s\,C_0(h)+S_1(h)\Big[(c+\tfrac12)(f_2+g_2)+\tau-s\Big]=0. \tag{J$_{\rm O}$} \]
For $\psi=\theta/2$ the two types coincide. In both types the \emph{matching equations} are
\begin{equation*}\label{o:A:eq:RI}
\int_\varphi^{\theta-\psi}(G-1)\cos(t-\varphi)\dd t=sF(\varphi),\qquad \int_\varphi^{\theta-\psi}(G-1)\sin(t-\varphi)\dd t=0. \tag{R, I}
\end{equation*}
\end{definition}

\begin{lemma}\label{o:A:lem:fivebal}
If the junction equation and \eqref{o:A:eq:RI} hold, then $(f;\varphi,\psi)$ is a balanced datum. Moreover
\begin{equation}\label{o:A:eq:Fprime}
sF'=cF+1\ \text{ on }[\varphi,\theta-\psi),\qquad sF'=\tfrac{1+G}2+cF\ \text{ on }[\theta-\psi,\theta-\varphi].
\end{equation}
\end{lemma}
\begin{proof}
\emph{Continuity and symmetry.} In the Gerver type, $g(t)=f(\theta-t)$ equals $g_{\rm II}(t-\varphi)$ on $[\varphi,\psi]$ and $f_{\rm II}(\theta-t-\varphi)$ on $[\psi,\theta-\psi]$; $f$ is continuous at $\theta-\psi$ by (J$_{\rm G}$). In the obtuse type put $U=(f_2-\tau)/s$, $V=(g_2-\tau)/s$. By $(1+c)\tau=s$ the left side of (J$_{\rm O}$) is $-s^2\Delta_{\rm mid}(h;U,V)$. Thus \Cref{lem:middle-reflection} and \eqref{eq:common-middle-form} join the incoming pair to its reflection, including $h=0$ when $U=V$.

\emph{Densities.} Substitution in \eqref{o:A:eq:FG} gives $(\ra,\rb)=(0,1/2)$ in the outer phase and $(G,(1+F)/2)$ in the next phase. Only the middle interval depends on the order of the two switches. When both tails are active, \eqref{eq:common-middle} gives $((1+G)/2,(1+F)/2)$. When neither is active, $sF'=cF+1$ and its reflection $sG'=-cG-1$ give $(G,F)$. The remaining phases follow by reflection. This proves the density condition of \eqref{o:A:eq:B} and hence \eqref{o:A:eq:Fprime}.

\emph{Matching.} On the whole interval from $\varphi$ to $\theta-\psi$ we have $\ra=G$. Thus the displacement calculation in \Cref{prop:Mstar} applies without change. Its two components are \eqref{o:A:eq:RI}, giving $\EB(\theta-\psi)=q(\varphi)$ and, by reflection, $\ED(\psi)=q(\theta-\varphi)$.
\end{proof}

The two moments in \eqref{o:A:eq:RI} determine the junction geometrically. To evaluate them using only data at the cuts, one can integrate the arm equations once in the rotating frame. We record the result for computing the cuts. The proofs in \Cref{ch:match-five} do not use it; they integrate by parts directly.

\begin{lemma}[Closed form of the matching equations]\label{o:A:lem:potential}
Split $[\varphi,\theta-\psi]$ at $\psi$ if it lies in the interior. On each resulting interval $[a,b]$ put
\[
 H=\begin{cases}
 (1+F)/2 & t<\psi,\\
 1 & t>\psi,
 \end{cases}
 \qquad j=sH'-cH,\qquad e=u_{t-\theta}.
\]
Then $j$ is constant on each interval and \eqref{o:A:eq:RI} is equivalent to
\[
 \sum_{[a,b]}\Big[-sG u_t-sH e+(1-j)v_{t-\theta}\Big]_a^b
   =sF(\varphi)\,u_{\varphi-\theta},
\]
where each bracket uses the one-sided values from its own interval.
\end{lemma}
\begin{proof}
On each interval $sG'=-cG-H$ and $sF'=1+cF$, so $j=(1-c)/2$ before $\psi$ and $j=-c$ after it. The two moments are the components of $\int_\varphi^{\theta-\psi}(G-1)e\dd t$ in the frame at $\varphi-\theta$. To integrate the term $Ge$, use $cu_t-sv_t=e$ to obtain
\[
 (-sGu_t)'=Ge+H u_t .
\]
For the remainder use $u_t=ce+sv_{t-\theta}$. Constancy of $j$ gives
\[
 \big(-sH e+(1-j)v_{t-\theta}\big)'=-(1+cH)e-sH v_{t-\theta}=-e-Hu_t .
\]
Adding and integrating gives the formula.
\end{proof}

\subsection{Validity}
Each hypothesis of the next theorem serves one step of the proof. (P0) and (P1) are the hypotheses of the clearance lemmas of \Cref{sec:fp-verify}: the junction length $L$ is short, and the arm $F$ increases along the core. (P2) is needed only in the Gerver order, to keep $\frac12\le\rb<1$ up to the midpoint. (P3) keeps $G$ positive on phase~I and separates the early wedges from the opposite tail. (P4) is the width condition \eqref{o:A:eq:rect-width} with $C=G(\varphi)$.

\begin{theorem}[Five-phase validity]\label{o:A:thm:five}
Let $\theta\in(\pi/2,\pi)$ and let $(\lambda,\varphi,\psi)$ satisfy the junction equation and \eqref{o:A:eq:RI}. Assume:
\begin{itemize}[nosep]
\item[(P0)] $\varphi+2L\le\pi$.
\item[(P1)] $F'>0$ on $[\varphi,\theta-\varphi]$ (one-sided at breakpoints). By \eqref{o:A:eq:Fprime} this means $cF+1>0$ on $[\varphi,\theta-\psi]$ and $1+G+2cF>0$ on $[\theta-\psi,\theta-\varphi]$.
\item[(P2)] If $\psi<\theta/2$, then $\frac12\le F(\psi)$ and $F(\theta/2)<1$.
\item[(P3)] $s\min\{G(0),G(\varphi)\}>G(\varphi)-1$.
\item[(P4)] $\sin\varphi>G(\varphi)(\theta-\varphi-\pi/2)_+^2$.
\end{itemize}
Then $\rb\ge0$, $\ell>0$ and both (N1) and (N2) hold. So the set $S$ of Definition~\ref{o:A:def:S} is a pattern-I moving sofa, of area $\int_0^\theta\rb(1+\cos t)\dd t$.
\end{theorem}

\begin{proof}
By Lemma~\ref{o:A:lem:fivebal}, $(f;\varphi,\psi)$ is a balanced datum.

\emph{Signs and clearance.} Put $\chi=\theta-\varphi$. By (P0), (P1) and \eqref{o:A:eq:B}, \Cref{lem:five-clearance} applies to either order of the two interior cuts. In particular
\begin{equation}\label{o:A:eq:five-signs}
 F,G>0\ \text{on }[\varphi,\chi],\qquad F(\psi)<1<G(\varphi).
\end{equation}
Since $0<F<1$ on $[\varphi,\psi]$, the balance equation gives
\begin{equation}\label{o:A:eq:five-rho}
\tfrac12\le\rb<1\ \text{on }[0,\psi],\qquad \rb=F>0\ \text{on }(\psi,\theta-\varphi],\qquad \rb\ge0\ \text{on }[0,\theta].
\end{equation}

\emph{Phase I.} At the cut, $f_{\rm I}'(\varphi)=1+G(\varphi)+cF(\varphi)>0$ by \eqref{o:A:eq:five-signs} and (P1). By \Cref{lem:outer-arms}, $F\le F(\varphi)$ and $G$ is concave there. With (P3) this gives
\begin{equation}\label{o:A:eq:Gmin}
G\ge G_{\min}:=\min\{G(0),G(\varphi)\}>0\quad\text{on }[0,\varphi].
\end{equation}

\emph{Avoidance of wedges (N2).} By \Cref{lem:five-clearance}(i),(ii) and reflection, the core misses every open wedge and the $D$-tail misses all wedges up to time $\chi$. For the remaining pairs it suffices by symmetry to separate the $B$-tail from the wedges up to time $\varphi$. This is \Cref{lem:tail-separation}, since $F\le F(\varphi)$ on phase I and $sG\ge sG_{\min}>G(\varphi)-1$ by (P3).

\emph{The common rectangle.} Apply \Cref{o:A:lem:rectangle} with $C=F(\chi)=G(\varphi)>1$. By (P1) the arms are ordered on the left half, and by \eqref{o:A:eq:five-rho} the radius bound holds up to $\psi$. If $\psi<\theta/2$, (P2) extends it to the midpoint since $\rb=F$ there. In either order $F(\theta/2)<1$ and (P4) gives \eqref{o:A:eq:rect-width}. Thus the tails are simple and disjoint and the core lies in the required rectangle. On phase I we also have $q_2(t)=\ED(t)_2+sG(t)\sin t>0$ for $t>0$ by \eqref{o:A:eq:Gmin}. Hence
\begin{equation}\label{o:A:eq:q2pos}
 q_2(t)>0\quad(0<t<\theta).
\end{equation}

\emph{Simplicity (N1).} If $q(t)=q(x)$ for $t<x$ on the core, then $B_{q(x)}(t)=0$. By \Cref{lem:five-clearance}(ii) the only possibility is $(t,x)=(\psi,\chi)$, but $q(\chi)=\ED(\psi)\ne q(\psi)$ since $G(\psi)>0$. Similarly $\ED(x)=q(t)$ forces $B_{\ED(x)}(t)=0$. Part (i) leaves only the junction $(t,x)=(\chi,\psi)$, since $\ED(t)-q(t)=sG(t)\vb(t)\ne0$ throughout the core. Reflection treats the other tail. Together with the preceding bounds this proves (N1).

We have $\rb\ge0$ by \eqref{o:A:eq:five-rho}, and Proposition~\ref{o:A:prop:assembly} gives the result.
\end{proof}

\begin{remark}\label{o:A:rem:five}
(i) The separating line is the same as in \Cref{thm:valid}. For an obtuse turn $\sin(\psi+x)$ can exceed $s$, so we use the lower bound on $sG$ in (P3).

(ii) The matching equations and (P0)--(P1) imply $F(\varphi)>0$, $F(\psi)<1$ and $G(\varphi)>1$ by \Cref{lem:five-clearance}. This matters near $\theta_2$, where $F(\varphi)\to0$ and $F(\psi)\to1$.

\end{remark}

\section{The pattern-I sofas: main results}\label{o:A:sec:main}
We collect the results on the two families. They are proved in \Cref{ch:match-three,ch:match-five}, after the teardrop has been constructed. Write $\Theta(a)=\arccos(-a)$ and take
\[
 I_3=[\Theta(1/3),\Theta(4/5)] .
\]
This interval contains $[\theta_2,\theta_3]$. Its endpoints are chosen so that the comparisons of \Cref{ch:match-three} can be made by hand. The lower endpoint lies below $\theta_2$ by \eqref{eq:three-switch-bracket}, and the upper endpoint is the largest angle allowed by the Cauchy--Schwarz bound in the proof of \Cref{lem:three-time-angle}. In degrees the interval runs from about $109.47^\circ$ to $143.13^\circ$.

\begin{theorem}[The three-phase family]\label{o:A:thm:fam3}
\begin{enumerate}[label=(\alph*)]
\item For every $\theta\in I_3$ the matching equation \eqref{o:A:eq:M} has exactly one solution $t_1=t_1(\theta)$ in $(0,\theta/2)$. It is a simple zero, so $t_1$ is real-analytic in $\theta$.
\item $m_2(\theta)=1-G_1(\theta)$ has exactly one zero $\theta_2$ in $I_3$; $m_2<0$ to its left and $m_2>0$ to its right.
\item $\lambda s^2-1=s^2G(0)$ is strictly decreasing on $I_3$ and has exactly one zero $\theta_3$.
\item For every $\theta\in[\theta_2,\theta_3]$ the conditions (T1)--(T3) of Theorem~\ref{o:A:thm:three} hold. Hence the three-phase set $G_\theta:=S$ is a pattern-I moving sofa, with
$\Garea(\theta):=|G_\theta|$ given by \eqref{o:A:eq:area}.
\item The three-phase area $\Garea_3(\theta)$, the value of \eqref{o:A:eq:area} for the datum of (a), is strictly decreasing on $I_3$; $\Garea=\Garea_3$ on $[\theta_2,\theta_3]$.
\end{enumerate}
\end{theorem}

\begin{lemma}[The normalized arm $G$ on phase I]\label{o:A:lem:Gphase1}
Let $\theta_2\le\theta\le\theta_3$, and let $G=(g-\tau)/s$ be the normalized second arm of the three-phase datum of \Cref{o:A:thm:fam3}(a). Then $G$ is concave on $[0,t_1]$ and $G\ge0$ there.
\end{lemma}
\begin{proof}
At the switch $f_{\rm I}'(t_1)=1+G_1>0$ since $F(t_1)=0$ and $\ra=0$ on phase~I. Thus \Cref{lem:outer-arms} gives concavity. Both endpoint values are nonnegative, since $G(0)=\lambda-1/s^2\ge0$ up to $\theta_3$ and $G(t_1)=G_1>0$ by \Cref{o:A:thm:fam3}.
\end{proof}

\begin{theorem}[The five-phase family]\label{o:A:thm:fam5}
There is a $C^1$ map $\theta\mapsto(\lambda,\varphi,\psi)(\theta)$ on $[\pi/2,\theta_2]$ with the following properties.
\begin{enumerate}[label=(\alph*)]
\item For each $\pi/2\le\theta<\theta_2$ it is the unique five-phase datum of \Cref{o:A:def:five} satisfying the junction equation and \eqref{o:A:eq:RI} on the full domain $0<\varphi<\psi<\theta-\varphi$, $\lambda\in\R$. The solution satisfies
\[
 0<L\le L_{\rm G}<\theta_2/2,\qquad 0<\varphi<1/4,\qquad 2\le\lambda<11/4 .
\]
Here $L_{\rm G}=L(\pi/2)$ is the matching length of Gerver's sofa. The length decreases strictly on $[\pi/2,\theta_1]$ and satisfies $L<\pi/4$ on $[\theta_1,\theta_2]$. The Jacobian of the junction equation and \eqref{o:A:eq:RI} with respect to $(\lambda,\varphi,\psi)$ is invertible in the applicable type, and in both types at the switch $\theta_1$. The map is piecewise real analytic and fails to be $C^2$ at $\theta_1$.
\item At $\theta=\pi/2$ the solution gives Gerver's sofa.
\item $\psi-\theta/2$ has exactly one zero $\theta_1$. It is negative on $[\pi/2,\theta_1)$ (Gerver type) and positive on $(\theta_1,\theta_2]$ (obtuse type).
\item At $\theta_2$ there is no positive-length five-phase solution. The branch ends at $L=0$, $\psi=\theta_2-\varphi$, with $(\lambda,\varphi)=(\lambda,t_1)$ of the three-phase sofa $G_{\theta_2}$. This is the unique zero at $L=0$ with $0<\varphi<\theta_2/2$ and $\lambda\in\R$ of the analytically extended system $({\rm J_O},R,I/L^2)$ in $(\lambda,\varphi,L)$, where $R,I$ are the residuals of \eqref{o:A:eq:RI}. Its Jacobian is invertible.
\item For every $\theta\in(\pi/2,\theta_2)$ the conditions (P0)--(P4) of Theorem~\ref{o:A:thm:five} hold. Hence the five-phase set $G_\theta:=S$ is a pattern-I moving sofa, with $\Garea(\theta):=|G_\theta|=\int_0^\theta\rb(1+\cos t)\dd t$.
\end{enumerate}
\end{theorem}

\begin{remark}[Extent of uniqueness]\label{o:A:rem:unique}
The bounds in part (a) are consequences of the matching equations. In particular a second branch cannot occur at larger $L$, even if no positivity or validity conditions are imposed on its arms. The statement concerns the two contact patterns of \Cref{o:A:def:five}.
\end{remark}

\begin{theorem}[Comparison with the teardrop]\label{o:A:thm:compare}
Let $\Tarea(\theta)$ be the area of the teardrop, given in closed form in \Cref{o:A:thm:td}.
\begin{enumerate}[label=(\alph*)]
\item On $(\pi/2,\theta_2]$ the five-phase area decreases strictly to $\Garea_3(\theta_2)$. Throughout this interval $\Garea>\Tarea$.
\item $\Garea_3-\Tarea$ is strictly decreasing on $I_3$, with exactly one zero $\theta_c$. At this angle $\Garea(\theta_c)=\Tarea(\theta_c)=M_0$.
\end{enumerate}
Thus $\Garea-\Tarea$ decreases strictly on $(\pi/2,\theta_3]$, changing sign at $\theta_c$.
\end{theorem}
The crossing lies in the three-phase range, $\theta_2<3\pi/4<\theta_c<\theta_3$, so that $\Garea(\theta_c)=\Garea_3(\theta_c)$; see the proof of part~(b) in \Cref{ch:match-three}. The bounds on $\theta_2$ and $\theta_3$ used there come from the proof of \Cref{o:A:thm:fam3}(b)--(d).

\chapter{The Teardrop}\label{o:ch:T}
As the teardrop $T_\theta$ turns against the corner, the corner traces its entire left end (\Cref{o:A:fig:teardrops}). The outer walls trace the upper and lower arcs. Balancing these three contacts gives a linear system with constant coefficients for the two radii of curvature. Its solution determines both the shape and its area (\Cref{o:A:thm:td}).

The smallest radius also determines the length of a horizontal edge. We will use that length again in \Cref{o:A:sec:patII} to bound the area of competitors that do not fill the height of the strip. Here we prove that the teardrop fits, compute its area and show that it grows with the angle. The comparison in \Cref{o:A:thm:compare} will then give a lower bound for every obtuse angle.

\section{The teardrop}\label{o:A:sec:teardrop}

In pattern~II the sofa emerges back first. The magnitude of the turn is therefore the supplement of the hallway angle. We use this smaller angle as the length of the time interval and center the construction at its midpoint. Throughout this section $\pi/2\le\theta<\pi$ and
\begin{gather*} \gamma=\pi-\theta\in(0,\pi/2],\quad \beta=\gamma/2,\quad c=\cos\theta\le0,\quad s=\sin\theta=\sin\gamma>0,\\ u_\varphi=(\cos\varphi,\sin\varphi),\quad Ju_\varphi=u_{\varphi+\pi/2}. \end{gather*}
In this chapter $\beta$, $\chi$, $\sigma$, $\ell$, $m$, $H$ and $L(t,q)$ have the meanings given below. They replace the pattern-I meanings of \Cref{o:ch:G}.

\subsection{The three contacts}
Fix the sofa and move the hallway. For $t\in[0,\gamma]$ put
\[ e_1(t)=u_{\pi/2-\gamma+t},\quad e_2(t)=u_{-\pi/2+t},\quad v_i=Je_i\quad(\text{so }v_1=u_{\pi-\gamma+t},\ v_2=u_t), \]
\begin{gather*} L(t,q)=\{z:\ e_1\cdot(z-q)\le1,\ e_2\cdot(z-q)\le1\}\setminus W(t,q),\\ W(t,q)=\{z:\ e_1\cdot(z-q)<0,\ e_2\cdot(z-q)<0\}. \end{gather*}
The outer-wall normals $e_1,e_2$ make the angle $\pi-\gamma=\theta$, so $L(t,q)$ is a congruent copy of the hallway, with inner corner $q$ and \emph{inner wedge} $W$ (opening $\gamma$). We use $e_1\cdot e_2=v_1\cdot v_2=c$, $e_1\cdot v_2=s$ and $e_2\cdot v_1=-s$. Let $H=\{|y|\le\tfrac12\}$. To relate this frame to \Cref{o:sec:A-setting}, put $t'=t-\gamma$. Then
\[
 e_1(t)=\ub(t'),\qquad e_2(t)=\ua(t'),\qquad
 L(t,q)=L_{t'}\left(q+\frac{e_1+e_2}{1+c}\right).
\]
The order of traversal matters. To start in the first arm we run $t$ \emph{from $\gamma$ to zero}. Thus $t'$ runs from zero to $\theta-\pi$. This is pattern~II in the terminology of \citet{he2026}.

\begin{lemma}[Motion against the corner]\label{o:A:lem:motion}
Suppose $q:[0,\gamma]\to\R^2$ is continuous, $q(0)_y=\frac12$ and $q(\gamma)_y=-\frac12$. If a nonempty compact connected set $S$ lies in $H\cap\bigcap_t L(t,q(t))$, then $S+(0,\tfrac12)\in\SII$ and $S$ has a motion of net rotation $\theta-\pi$.
\end{lemma}
\begin{proof}
The frame change gives the asserted membership after translating $H$ to $P$. At $t=\gamma$ the normal $e_1$ points up and at $t=0$ the normal $e_2$ points down. The corresponding strips are both $H$ by the two endpoint heights. Thus at either end we may move the hallway to the right, leaving the horizontal strip fixed and relaxing the other wall inequality since the other normal has horizontal component $s>0$. A sufficiently long slide puts the compact set beyond the inner corner. Reverse the first slide and append the last one. In the fixed hallway the sofa angle is $-t'$, increasing from zero to $\gamma$. Our convention in \Cref{o:def:A-motion} therefore gives net rotation $-\gamma=\theta-\pi$.
\end{proof}

\subsection{Deriving the radii}
Seek two arcs $A,C$ supported by the outer walls and a third arc traced by $q$. Parametrize the outer contacts by $A'=\varrho_A v_1$ and $C'=\varrho_C v_2$. For pattern~I the optimal contacts were balanced: at each time the outward normals weighted by arc length summed to zero (\Cref{cor:contact-balance,o:A:prop:assembly}). We ask the same of the three contacts here. This is a guess at this stage. \Cref{o:A:sec:patII} proves that the resulting shape is optimal for pattern~II. Rotating this relation through $\pi/2$ gives
\[
 q'=-A'-C' .
\]
This determines the tangential offsets as well. Differentiating $e_1\cdot(A-q)=1$ gives $v_1\cdot(A-q)=-s\varrho_C$, and the second wall gives $v_2\cdot(C-q)=s\varrho_A$. Differentiating these offsets gives the two equations \eqref{o:A:eq:ode} below.

The constant solution is $\varrho_A=\varrho_C=r_0=1/(2+c)$. After subtracting it, the coefficient matrix squares to $-(4-c^2)/s^2$ times the identity. Symmetry interchanges the two radii at the midpoint. Hence a single amplitude $m$ determines the oscillation, with the ratio of sine to cosine coefficients fixed by the first equation at the midpoint. Finally $A(0)=0$ and $q(0)_y=1/2$ give
\[
 -\tfrac12=e_1(0)_y-s\varrho_C(0)v_1(0)_y=-c-s^2\varrho_C(0).
\]
This fixes $m$. We now give the construction and verify all three contacts.

\begin{definition}\label{o:A:def:td}
With $r_0=1/(2+c)$ put
\[
 \hat\sigma=\sqrt{4-c^2},\quad \nu=\hat\sigma/s,\quad
 \chi=(2+c)/\hat\sigma,\quad X=\nu\beta,\quad \Phi_\pm=\cos X\pm\chi\sin X .
\]
Define
\[
\begin{gathered}
 m=\frac{-3c}{2(2+c)s^2\Phi_+}\ge0,\qquad \sigma=t-\beta,\\
 \varrho_A(t)=r_0+m\big(\cos\nu\sigma+\chi\sin\nu\sigma\big),\qquad
 \varrho_C(t)=\varrho_A(\gamma-t).
\end{gathered}
\]
With the tip at the origin define, for $t\in[0,\gamma]$,
\begin{gather*} A(t)=\int_0^t\varrho_A v_1,\qquad C(t)=-\int_t^\gamma\varrho_C v_2,\\ q(t)=q_0-\big(A(t)-A(0)\big)-\big(C(t)-C(0)\big),\quad q_0=\Big(-\frac{2-c}{2s},\ \frac12\Big). \end{gather*}
The teardrop $T_\theta$ is the region enclosed, in order, by the curve $q$ (from $q(0)$ down to $q(\gamma)$), the segment from $q(\gamma)$ to $C(0)$, the arc $C$, the arc $A$, and the segment from $A(\gamma)$ back to $q(0)$.
\end{definition}
Here $\Phi_+>0$, since $0<X\le\pi/2$ by \Cref{o:A:lem:X} below and $\chi>0$. Thus $m$ is well defined and $m\ge0$. The companion $\Phi_-$ gives the smaller endpoint radius, $\varrho_A(0)=r_0+m\Phi_-$; we use it in \Cref{o:A:sec:underII}.

\begin{theorem}\label{o:A:thm:td}
For every $\theta\in[\pi/2,\pi)$, $T_\theta$ is a convex moving sofa for the hallway turning by $\theta$ (pattern II), with area $\Tarea(\theta)$ given by
\begin{equation}\label{eq:teardrop-scaled-area}
 s\Tarea(\theta)=\frac{1+2a}4+\frac{\gamma s}b+\frac{3a^2}{2bn},
 \qquad a=-c,\quad b=2-a,\quad n=b+\hat\sigma\cot X .
\end{equation}
In particular $\mu(\theta)\ge \Tarea(\theta)$ and $\Tarea(\pi/2)=(1+\pi)/4$. As $\theta\to\pi$,
\[
 (\pi-\theta)\Tarea(\theta)\to\Tarea_\infty
 =\frac{3\sqrt3\cos X_0+9\sin X_0}{4(\sqrt3\cos X_0+\sin X_0)}
 =1.3565\ldots,\qquad X_0=\frac{\sqrt3}2 .
\]
\end{theorem}
The proof occupies the rest of the chapter. \Cref{o:A:lem:contact} shows that the arcs $A$ and $C$ lie on the outer walls of $L(t,q(t))$. \Cref{o:A:lem:pos,o:A:lem:convex} show that the radii are positive and the closed curve is convex. This gives the motion, at the end of the next section. The area formula and the limit are proved in the last section.

\subsection{Verification of the contacts}
We now check that the formal contacts are those of a convex body. The first step bounds the phase $X$ of the oscillation.

\begin{lemma}[$X\le\pi/2$]\label{o:A:lem:X}
$X$ is increasing in $\gamma$, with $X\to\sqrt3/2$ as $\gamma\to0$ and $X=\pi/2$ at $\gamma=\pi/2$. Hence $\sqrt3/2<X\le\pi/2$.
\end{lemma}
\begin{proof}
In $X=(\gamma/\sin\gamma)\sqrt{4-\cos^2\gamma}/2$ both factors increase, from $1,\sqrt3/2$ to $\pi/2,1$ respectively.
\end{proof}

\begin{lemma}[Contact vectors]\label{o:A:lem:vectors}
On any interval suppose
\begin{equation}\label{o:A:eq:ode}
 s\varrho_A'=2\varrho_C+c\varrho_A-1,\qquad
 s\varrho_C'=1-2\varrho_A-c\varrho_C
\end{equation}
and $A'=\varrho_Av_1$, $C'=\varrho_Cv_2$, $q'=-A'-C'$. Put
\[
 R_1=e_1-s\varrho_Cv_1,\qquad R_2=e_2+s\varrho_Av_2 .
\]
Then $A-q-R_1$ and $C-q-R_2$ are constant vectors. If the interval is $[t_0,t_1]$ and $C(t_1)=A(t_0)$, the total displacement along the two arcs is
\begin{equation}\label{o:A:eq:contact-span}
 3\big(A(t_1)-C(t_0)\big)=[R_1+R_2]_{t_0}^{t_1} .
\end{equation}
\end{lemma}
\begin{proof}
Using $v_2=se_1+cv_1$ and $v_1=-se_2+cv_2$, the two equations give
\[
 R_1'=s\varrho_C e_1+(2\varrho_A+c\varrho_C)v_1=2A'+C',
 \qquad R_2'=A'+2C' .
\]
These are the derivatives of $A-q$ and $C-q$. Adding and integrating gives \eqref{o:A:eq:contact-span}.
\end{proof}

\begin{lemma}[The radii]\label{o:A:lem:ode}
The radii of \Cref{o:A:def:td} solve \eqref{o:A:eq:ode}. Moreover
\[
 \int_0^\gamma\varrho_A(t)\sin(\gamma-t)\,dt=\frac12,\qquad
 \varrho_A(\gamma)=\varrho_C(0)=\frac{1-2c}{2s^2}.
\]
\end{lemma}
\begin{proof}
For $\eta(\sigma)=\cos\nu\sigma+\chi\sin\nu\sigma$ the even and odd parts of
$s\eta'(\sigma)=2\eta(-\sigma)+c\eta(\sigma)$ are $s\nu\chi=2+c$ and $s\nu=(2-c)\chi$. This gives \eqref{o:A:eq:ode} since $(2+c)r_0=1$. The prescribed amplitude gives
\[
 \varrho_C(0)=\varrho_A(\gamma)=r_0+m\Phi_+
 =\frac{2s^2-3c}{2s^2(2+c)}=\frac{1-2c}{2s^2}.
\]
Thus $R_1(0)=-q_0$ and $R_2(\gamma)=\overline{R_1(0)}$, where the bar denotes reflection in the horizontal axis. The heights of $R_1,R_2$ are $-1/2,-1$ at zero and $1,1/2$ at $\gamma$. Hence \eqref{o:A:eq:contact-span} gives a rise of one. Reflection gives $C(0)=\overline{A(\gamma)}$ since $\varrho_C(t)=\varrho_A(\gamma-t)$ and $v_2(t)=-\overline{v_1(\gamma-t)}$. Each arc therefore rises by $1/2$, proving the integral identity.
\end{proof}

\begin{lemma}[Contact relations]\label{o:A:lem:contact}
For all $t\in[0,\gamma]$,
\[
 A-q=R_1,\qquad C-q=R_2 .
\]
Thus $A(t)$ and $C(t)$ lie on the respective outer walls of $L(t,q(t))$. Moreover $q(\gamma)=(q_{0,x},-\tfrac12)$, $C(0)=\overline{A(\gamma)}$, $A(\gamma)_y=\tfrac12$, and $A(0)=C(\gamma)=0$.
\end{lemma}
\begin{proof}
By \Cref{o:A:lem:ode}, $q(\gamma)=q_0-A(\gamma)+C(0)=\overline{q_0}$. The contact vectors agree with the required displacements at the tip, $R_1(0)=-q_0$ and $R_2(\gamma)=-\overline{q_0}$. Now apply \Cref{o:A:lem:vectors}.
\end{proof}

\section{Why the teardrop fits}
The contact equations alone allow signed radii and edges of either orientation. The possible obstruction is at the end of an arc away from the tip. To control that endpoint we compare the angular span $\gamma$ with the phase $X$ of the oscillation. We make the comparison also on shorter intervals for the partial turns of \Cref{o:A:sec:underII}.

Both this comparison and the five-phase matching equations in \Cref{ch:match-five} use a sine normalized to have endpoint values zero and one. We bound its squared norm using the projected arc of \Cref{lem:projected-arc}.

\begin{lemma}[Normalized sine]\label{lem:normalized-sine}
For $0<y\le\pi/2$ put $f_y(t)=\sin(yt)/\sin y$ on $[0,1]$. Then $f_y(t)\ge t$ and $f_y(t)$ increases with $y$ for $0<t<1$. For $z=\cos y$ and $M(z)=\sin y/y$,
\begin{equation}\label{eq:cot-slope}
 \int_0^1 f_y(t)^2\dd t
 =\frac{y-\sin y\cos y}{2y\sin^2 y}
 =\frac12\left(1-z\frac{M'(z)}{M(z)}\right)
 \le\frac1{2+z}.
\end{equation}
\end{lemma}
\begin{proof}
The chord gives the lower bound. The logarithmic derivative in $y$ is positive since $x\cot x$ decreases. Integrating $\sin^2(yt)$ and differentiating $M(\cos y)$ give the identities. Apply \eqref{eq:projected-arc-slope} for the inequality.
\end{proof}

\begin{lemma}[Phase comparison]\label{o:A:lem:phase}
Let $\pi/2<\theta<\pi$, $a=|c|$ and $0<\varkappa\le\gamma$. Write
\[
 X_\varkappa=\nu\varkappa/2,\qquad Q_\varkappa=\hat\sigma\cot X_\varkappa,\qquad
 \Phi_+(\varkappa)=\cos X_\varkappa+\chi\sin X_\varkappa .
\]
Then $\Phi_+(\varkappa)\ge1$ and
\[
 0<2s\cot\varkappa-Q_\varkappa\le 2a-Q_\gamma<a .
\]
More precisely, for $p=\gamma/s$ and $D=2a-Q_\gamma$,
\begin{equation}\label{eq:teardrop-phase-bounds}
 \frac{3a^2(p-a)}{4s^2}\le D\le\frac{3a^2p}{4+a}.
\end{equation}
Moreover $X_\varkappa\le X_\gamma<\pi/2$, $(1+a)p\le2$ and $D\le a(1+2a)/(3+2a)$.
\end{lemma}
\begin{proof}
Put $\alpha=\arccos(a/2)$. Then $\sin\alpha=\hat\sigma/2$, and $\gamma<\alpha<\pi/2$ because $\cos\gamma=a>a/2>0$. Since $\hat\sigma^2-4s^2=3a^2>0$ and $x/\sin x$ increases,
\[
 \gamma<X=X_\gamma=\sin\alpha\,\frac{\gamma}{\sin\gamma}<\alpha<\pi/2 .
\]
Thus $\chi=\tan(\alpha/2)$ gives $\Phi_+(\varkappa)=\cos(X_\varkappa-\alpha/2)/\cos(\alpha/2)\ge1$.
To compare the phases, take the two normalized sines of \Cref{lem:normalized-sine}. For $0<r\le y\le\pi/2$ the Wronskian identity is
\[
 r\cot r-y\cot y=(y^2-r^2)\int_0^1 f_r(t)f_y(t)\dd t .
\]
Indeed integrate $(f_r'f_y-f_rf_y')'$ and use the endpoint values. Taking $r=\varkappa$, $y=X_\varkappa$ gives
\begin{equation}\label{eq:teardrop-wronskian}
 2s\cot\varkappa-Q_\varkappa
 =\frac{3a^2\varkappa}{2s}\int_0^1 f_\varkappa(t)f_{X_\varkappa}(t)\dd t .
\end{equation}
By \Cref{lem:normalized-sine} the product increases with $\varkappa$. Hence the difference is positive and increasing. At the far endpoint $Q_\gamma>\hat\sigma\cot\alpha=a$.

At $\varkappa=\gamma$ the mixed integral in \eqref{eq:teardrop-wronskian} lies between the squared norms of $f_\gamma$ and $f_X$. For the former use the exact value in \eqref{eq:cot-slope}, for the latter its upper bound with $\cos X\ge a/2$. This gives \eqref{eq:teardrop-phase-bounds}.

The phase $X_\varkappa$ increases with $\varkappa$, and $X_\gamma=X<\pi/2$ was shown above. For the edge length we need a bound free of $p$.
Since $(1+a)p=\gamma\cot(\gamma/2)\le2$,
\[
 D\le\frac{6a^2}{(4+a)(1+a)}\le\frac{a(1+2a)}{3+2a}.
\]
The last inequality reduces to $(1-a)(4-a-2a^2)\ge0$.
\end{proof}

We record the resulting bound in the form needed for the endpoint radii,
\begin{equation}\label{eq:teardrop-end-denominator}
 n:=2-a+Q_\gamma=2+a-D\ge\frac{6(1+a)}{3+2a}.
\end{equation}
This bound extends to $a=0$ by continuity.

\begin{lemma}[The edges and the minimum radius]\label{o:A:lem:star}\label{o:A:lem:pos}
For $\theta\in[\pi/2,\pi)$ put $a=|c|$ and
\[
 \Xi(\theta)=(2+c)(1-2c)\cos X+\hat\sigma(1+2c)\sin X .
\]
Then $m\ge0$ and the two horizontal edges $[q(0),A(\gamma)]$ and $[q(\gamma),C(0)]$ have the same length $\ell=A(\gamma)_x-q_{0,x}$. In fact
\[
 2s\ell=2s^2\min_{[0,\gamma]}\varrho_A=2s^2\varrho_A(0)
 =\frac{\Xi}{(2+c)\Phi_+}\ge\frac1{1+a}. \tag{$\star$}
\]
The reflected radius $\varrho_C$ has the same minimum at $\gamma$. In particular $\Xi\ge (2-a)\Phi_+/(1+a)>0$.
\end{lemma}
\begin{proof}
The length of the upper edge is $s$ times the smaller endpoint radius. Indeed $A(\gamma)-q(0)$ has the same horizontal component as $R_1(\gamma)=A(\gamma)-q(\gamma)$, namely $s\varrho_C(\gamma)=s\varrho_A(0)$. Also $m\ge0$ since $\Phi_+>0$. The oscillating part of $\varrho_A$ is proportional to $\cos(\nu\sigma-\arctan\chi)$, whose minimum on $|\nu\sigma|\le X\le\pi/2$ occurs at $-X$. Thus it suffices to bound $\varrho_A(0)$.

The larger endpoint value is fixed by the contact at the tip, $2s^2\varrho_A(\gamma)=1+2a$ by \Cref{o:A:lem:ode}. Only the odd part of the oscillation changes this value at the other end. With $n$ from \eqref{eq:teardrop-end-denominator}, extended by continuity at $a=0$, we have $\hat\sigma\Phi_+=n\sin X$ and
\begin{equation}\label{eq:teardrop-end-radius}
 r_*:=\frac{s^2}2\big(\varrho_A(\gamma)-\varrho_A(0)\big)
 =s^2m\chi\sin X=\frac{3a}{2n}.
\end{equation}
Consequently
\[
 2s^2\varrho_A(0)=1+2a-4r_*
 \ge 1+2a-\frac{a(3+2a)}{1+a}=\frac1{1+a}.
\]
This proves positivity and gives the two lengths by reflection. Multiplying $1+2a-6a/n$ by $(2+c)\Phi_+$ gives $\Xi$, identifying the same edge in the displacement term of \Cref{o:A:eq:splitII}.
\end{proof}

\subsection{One turn of the tangent}
The following argument also applies when the rotation ends early. In that case each horizontal join acquires an inclined segment parallel to the last wall.

\begin{lemma}[Convexity of the three contact arcs]\label{lem:three-contact-turn}
Let $0<\varkappa\le\gamma$ and let positive radii on $[0,\varkappa]$ solve \eqref{o:A:eq:ode} with $\varrho_A+\varrho_C\ge2/(2+c)$. Suppose $A'=\varrho_Av_1$, $C'=\varrho_Cv_2$, $q'=-A'-C'$ and $C(\varkappa)=A(0)$. Write $v=v_1(\varkappa)$. Suppose the arcs close in the following order, with increasing parameter on each arc,
\[
 q\ \xrightarrow{\ -v\ }\ P^-\ \xrightarrow{\ (1,0)\ }\ C
 \ \longrightarrow\ A\ \xrightarrow{\ v\ }\ P^+\ \xrightarrow{\ (-1,0)\ }\ q .
\]
Here the labeled arrows denote straight segments of nonnegative length in the indicated directions. Then the curve bounds a convex body, with supporting outward normals $e_1,e_2$ on $A,C$ and $-(\varrho_Ae_1+\varrho_Ce_2)$ on $q$.
\end{lemma}
\begin{proof}
Starting along the lower horizontal segment, the tangent turns from $0$ to $\varkappa$ along $C$ and from $\pi-\gamma$ to $\pi-\gamma+\varkappa$ along $A$. The turn at the tip is nonnegative. The next segment continues in the last tangent direction $v$, followed by the upper horizontal segment with angle $\pi$.

On the corner path the tangent points strictly down, since
\[
 q'_2=-\varrho_A\sin(\gamma-t)-\varrho_C\sin t<0 .
\]
Its angle therefore stays in $(\pi,2\pi)$. In complex notation $q'=e^{it}z$ with $z=\varrho_Ae^{-i\gamma}-\varrho_C$. The frame contributes one to the angular speed. For the rest, write $p=\varrho_A+\varrho_C$. Then \eqref{o:A:eq:ode} gives
\[
 \begin{aligned}
 |z|^2(\arg z)'&=s(\varrho_C\varrho_A'-\varrho_A\varrho_C')\\
 &=p\left(\tfrac{2+c}2p-1\right)
     +\tfrac{2-c}2(\varrho_A-\varrho_C)^2\ge0 .
 \end{aligned}
\]
At the end $q'(\varkappa)\times(-v)=s\varrho_C(\varkappa)>0$. Thus the turn to $-v$, of angle $2\pi-\gamma+\varkappa$, is to the left. Returning to the horizontal completes exactly one turn.

Every tangent is supporting, since projection onto its outward normal decreases and then increases on a full circuit. The curve therefore traverses the boundary of its convex hull once. Rotating the tangents clockwise through $\pi/2$ gives the stated normals.
\end{proof}

\begin{lemma}[Convexity of the teardrop]\label{o:A:lem:convex}
The teardrop is a convex body with the supporting normals of \Cref{lem:three-contact-turn}.
\end{lemma}
\begin{proof}
Take $\varkappa=\gamma$, so $v=(-1,0)$ and both joins are horizontal. Take $P^\pm$ at their midpoints. The arcs close by \Cref{o:A:lem:contact}, and \Cref{o:A:lem:pos} gives positive radii and edge lengths. Finally $\varrho_A+\varrho_C=2r_0+2m\cos\nu\sigma\ge2/(2+c)$ since $|\nu\sigma|\le X\le\pi/2$.
\end{proof}

\begin{proof}[Admissibility in \Cref{o:A:thm:td}]
Fix $t$. By \Cref{o:A:lem:contact,o:A:lem:convex} the outer walls support the teardrop at $A(t)$ and $C(t)$, and its horizontal edges put it in $H$. At $q(t)$ the supporting half-plane is
\[
 (\varrho_Ae_1+\varrho_Ce_2)\cdot(z-q(t))\ge0 .
\]
Both coefficients are positive, so every point of the open wedge violates this inequality. Thus $T_\theta\subset L(t,q(t))$. The endpoint heights of $q$ are $1/2$ and $-1/2$, and \Cref{o:A:lem:motion} gives the motion.
\end{proof}

\section{Area and its variation}
We compute the area of the teardrop and how it varies with the angle.

\begin{proof}[Area formula in \Cref{o:A:thm:td}]
Apply the area argument of \Cref{o:A:prop:assembly} to the three contacts. In the boundary integral for twice the area, the outward normal measures on $A,C,q$ have densities
\[
 \varrho_Ae_1,\qquad \varrho_Ce_2,\qquad -(\varrho_Ae_1+\varrho_Ce_2)
\]
with respect to $t$. They sum to zero, so we may measure all three displacements from $q(t)$. Each outer wall is at distance one, leaving $\varrho_A+\varrho_C$ by \Cref{o:A:lem:contact}. The two edges balance separately and contribute $\ell$ when measured from the lower edge. By reflection,
\begin{equation}\label{eq:td-area-contacts}
 |T_\theta|=\tfrac12\int_0^\gamma(\varrho_A+\varrho_C)\,dt+\tfrac\ell2=\int_0^\gamma\varrho_A\,dt+\tfrac\ell2 .
\end{equation}
The same difference of endpoint radii that fixes the edge length in \eqref{eq:teardrop-end-radius} also fixes the arc length. Put $a=|c|$, $b=2-a$ and $n=b+Q_\gamma$. Integrating the first equation of \eqref{o:A:eq:ode} and using reflection gives
\begin{equation}\label{eq:teardrop-radius-sum}
 b\int_0^\gamma\varrho_A=\gamma+s\big(\varrho_A(\gamma)-\varrho_A(0)\big)
 =\gamma+\frac{2r_*}s,\qquad
 s\ell=\frac{1+2a}2-2r_*
\end{equation}
by \Cref{o:A:lem:ode,o:A:lem:pos}.
Thus the constant part of the radius gives $\gamma s/b$ in the scaled area. The change in radius contributes $2r_*/b$ through the arcs and $-r_*$ through the edges, leaving
\[
 (2/b-1)r_*=\frac ab\,\frac{3a}{2n}.
\]
This gives \eqref{eq:teardrop-scaled-area}.

At $\theta=\pi/2$ we have $a=0$, so the area is $(1+\pi)/4$. As $\gamma\to0$, $a\to1$, $\gamma/s\to1$ and $X\to\sqrt3/2$. Taking the limit in \eqref{eq:teardrop-scaled-area} gives $\Tarea_\infty$.
\end{proof}

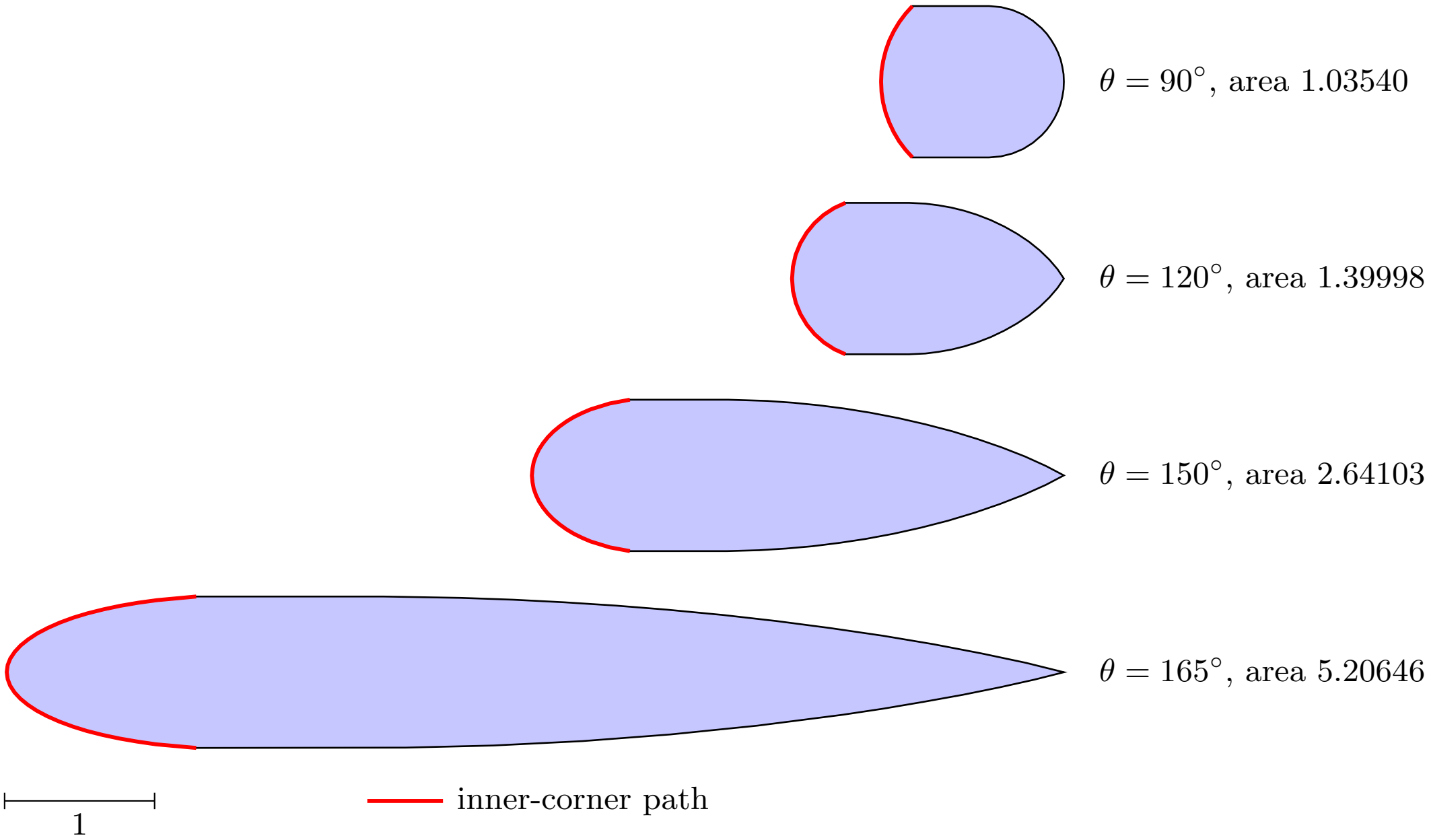
\begin{figure}[ht]\centering
\tikzset{every picture/.append style={scale=0.85}}
\begin{tikzpicture}[x=1.75cm,y=1.75cm,font=\small]
\path[fill=blue!22,draw=black,line width=.5pt] (-1.000,0.500) -- (-1.046,0.449) -- (-1.087,0.394) -- (-1.123,0.334) -- (-1.153,0.272) -- (-1.176,0.207) -- (-1.193,0.139) -- (-1.204,0.071) -- (-1.207,0.001) -- (-1.204,-0.068) -- (-1.194,-0.137) -- (-1.177,-0.204) -- (-1.153,-0.270) -- (-1.124,-0.332) -- (-1.088,-0.393) -- (-1.046,-0.449) -- (-1.000,-0.500) -- (-0.493,-0.500) -- (-0.415,-0.493) -- (-0.340,-0.474) -- (-0.269,-0.444) -- (-0.204,-0.403) -- (-0.146,-0.353) -- (-0.113,-0.317) -- (-0.085,-0.278) -- (-0.060,-0.237) -- (-0.038,-0.192) -- (-0.021,-0.145) -- (-0.010,-0.098) -- (-0.002,-0.050) -- (0.000,0.000) -- (-0.002,0.050) -- (-0.010,0.098) -- (-0.021,0.145) -- (-0.038,0.192) -- (-0.059,0.235) -- (-0.085,0.278) -- (-0.113,0.317) -- (-0.147,0.354) -- (-0.206,0.404) -- (-0.270,0.444) -- (-0.340,0.474) -- (-0.415,0.493) -- (-0.493,0.500) -- cycle;
\draw[red,line width=1.1pt] (-1.000,0.500) -- (-1.046,0.449) -- (-1.087,0.394) -- (-1.123,0.334) -- (-1.153,0.272) -- (-1.176,0.207) -- (-1.193,0.139) -- (-1.204,0.071) -- (-1.207,0.001) -- (-1.204,-0.068) -- (-1.194,-0.137) -- (-1.177,-0.204) -- (-1.153,-0.270) -- (-1.124,-0.332) -- (-1.088,-0.393) -- (-1.046,-0.449) -- (-1.000,-0.500);
\node[anchor=west] at (0.15,0.000) {$\theta=90^\circ$, area $1.03540$};
\path[fill=blue!22,draw=black,line width=.5pt] (-1.443,-0.800) -- (-1.517,-0.834) -- (-1.586,-0.879) -- (-1.647,-0.934) -- (-1.698,-0.996) -- (-1.740,-1.066) -- (-1.771,-1.142) -- (-1.789,-1.221) -- (-1.795,-1.301) -- (-1.789,-1.381) -- (-1.770,-1.461) -- (-1.740,-1.534) -- (-1.698,-1.604) -- (-1.647,-1.666) -- (-1.586,-1.721) -- (-1.517,-1.766) -- (-1.443,-1.800) -- (-1.022,-1.800) -- (-0.914,-1.795) -- (-0.828,-1.784) -- (-0.743,-1.769) -- (-0.658,-1.748) -- (-0.575,-1.722) -- (-0.482,-1.686) -- (-0.392,-1.643) -- (-0.309,-1.596) -- (-0.231,-1.544) -- (-0.159,-1.486) -- (-0.096,-1.425) -- (-0.042,-1.362) -- (-0.000,-1.300) -- (-0.042,-1.238) -- (-0.096,-1.175) -- (-0.159,-1.114) -- (-0.231,-1.056) -- (-0.309,-1.004) -- (-0.392,-0.957) -- (-0.482,-0.914) -- (-0.575,-0.878) -- (-0.658,-0.852) -- (-0.743,-0.831) -- (-0.828,-0.816) -- (-0.914,-0.805) -- (-1.022,-0.800) -- cycle;
\draw[red,line width=1.1pt] (-1.443,-0.800) -- (-1.517,-0.834) -- (-1.586,-0.879) -- (-1.647,-0.934) -- (-1.698,-0.996) -- (-1.740,-1.066) -- (-1.771,-1.142) -- (-1.789,-1.221) -- (-1.795,-1.301) -- (-1.789,-1.381) -- (-1.770,-1.461) -- (-1.740,-1.534) -- (-1.698,-1.604) -- (-1.647,-1.666) -- (-1.586,-1.721) -- (-1.517,-1.766) -- (-1.443,-1.800);
\node[anchor=west] at (0.15,-1.300) {$\theta=120^\circ$, area $1.39998$};
\path[fill=blue!22,draw=black,line width=.5pt] (-2.866,-2.100) -- (-2.997,-2.125) -- (-3.119,-2.162) -- (-3.229,-2.211) -- (-3.277,-2.239) -- (-3.322,-2.270) -- (-3.362,-2.302) -- (-3.400,-2.339) -- (-3.431,-2.375) -- (-3.458,-2.415) -- (-3.479,-2.454) -- (-3.496,-2.496) -- (-3.507,-2.539) -- (-3.512,-2.583) -- (-3.511,-2.626) -- (-3.505,-2.670) -- (-3.493,-2.712) -- (-3.476,-2.752) -- (-3.453,-2.793) -- (-3.426,-2.831) -- (-3.393,-2.869) -- (-3.356,-2.903) -- (-3.313,-2.937) -- (-3.267,-2.967) -- (-3.217,-2.995) -- (-3.164,-3.020) -- (-3.046,-3.062) -- (-2.916,-3.092) -- (-2.866,-3.100) -- (-2.225,-3.100) -- (-2.010,-3.094) -- (-1.834,-3.083) -- (-1.662,-3.068) -- (-1.485,-3.046) -- (-1.311,-3.020) -- (-1.123,-2.985) -- (-0.943,-2.945) -- (-0.764,-2.899) -- (-0.588,-2.846) -- (-0.422,-2.789) -- (-0.265,-2.728) -- (-0.120,-2.663) -- (-0.000,-2.600) -- (-0.118,-2.538) -- (-0.257,-2.475) -- (-0.408,-2.416) -- (-0.570,-2.360) -- (-0.739,-2.308) -- (-0.916,-2.262) -- (-1.095,-2.221) -- (-1.277,-2.186) -- (-1.445,-2.159) -- (-1.616,-2.137) -- (-1.788,-2.120) -- (-1.960,-2.108) -- (-2.216,-2.100) -- cycle;
\draw[red,line width=1.1pt] (-2.866,-2.100) -- (-3.000,-2.125) -- (-3.126,-2.164) -- (-3.182,-2.188) -- (-3.237,-2.215) -- (-3.285,-2.244) -- (-3.331,-2.277) -- (-3.373,-2.312) -- (-3.409,-2.349) -- (-3.440,-2.388) -- (-3.466,-2.428) -- (-3.486,-2.470) -- (-3.501,-2.512) -- (-3.509,-2.555) -- (-3.513,-2.601) -- (-3.509,-2.645) -- (-3.501,-2.688) -- (-3.486,-2.730) -- (-3.466,-2.772) -- (-3.440,-2.812) -- (-3.409,-2.851) -- (-3.373,-2.888) -- (-3.331,-2.923) -- (-3.285,-2.956) -- (-3.237,-2.985) -- (-3.182,-3.012) -- (-3.126,-3.036) -- (-3.000,-3.075) -- (-2.866,-3.100);
\node[anchor=west] at (0.15,-2.600) {$\theta=150^\circ$, area $2.64103$};
\path[fill=blue!22,draw=black,line width=.5pt] (-5.730,-3.400) -- (-5.881,-3.412) -- (-6.024,-3.428) -- (-6.159,-3.448) -- (-6.285,-3.472) -- (-6.402,-3.499) -- (-6.515,-3.531) -- (-6.611,-3.565) -- (-6.701,-3.603) -- (-6.780,-3.644) -- (-6.848,-3.689) -- (-6.900,-3.734) -- (-6.941,-3.783) -- (-6.967,-3.830) -- (-6.980,-3.880) -- (-6.978,-3.931) -- (-6.962,-3.981) -- (-6.944,-4.013) -- (-6.923,-4.042) -- (-6.864,-4.098) -- (-6.783,-4.154) -- (-6.685,-4.204) -- (-6.569,-4.251) -- (-6.436,-4.292) -- (-6.292,-4.327) -- (-6.133,-4.356) -- (-5.939,-4.382) -- (-5.730,-4.400) -- (-4.346,-4.398) -- (-3.767,-4.384) -- (-3.180,-4.355) -- (-2.599,-4.311) -- (-2.025,-4.253) -- (-1.461,-4.181) -- (-1.188,-4.140) -- (-0.923,-4.095) -- (-0.667,-4.049) -- (-0.420,-3.999) -- (-0.195,-3.949) -- (-0.000,-3.900) -- (-0.250,-3.838) -- (-0.543,-3.776) -- (-0.861,-3.715) -- (-1.195,-3.659) -- (-1.545,-3.608) -- (-1.897,-3.562) -- (-2.250,-3.522) -- (-2.619,-3.487) -- (-2.958,-3.460) -- (-3.301,-3.438) -- (-3.636,-3.421) -- (-3.979,-3.409) -- (-4.492,-3.400) -- cycle;
\draw[red,line width=1.1pt] (-5.730,-3.400) -- (-5.989,-3.424) -- (-6.113,-3.441) -- (-6.230,-3.461) -- (-6.339,-3.484) -- (-6.447,-3.511) -- (-6.540,-3.539) -- (-6.630,-3.572) -- (-6.709,-3.607) -- (-6.780,-3.644) -- (-6.839,-3.683) -- (-6.889,-3.723) -- (-6.928,-3.765) -- (-6.958,-3.810) -- (-6.975,-3.853) -- (-6.981,-3.899) -- (-6.975,-3.945) -- (-6.959,-3.988) -- (-6.930,-4.033) -- (-6.891,-4.075) -- (-6.842,-4.115) -- (-6.783,-4.154) -- (-6.713,-4.191) -- (-6.634,-4.226) -- (-6.545,-4.259) -- (-6.452,-4.288) -- (-6.345,-4.315) -- (-6.236,-4.338) -- (-6.120,-4.358) -- (-5.996,-4.376) -- (-5.730,-4.400);
\node[anchor=west] at (0.15,-3.900) {$\theta=165^\circ$, area $5.20646$};
\draw[|-|] (-7,-4.75) -- node[below] {$1$} (-6,-4.75);
\draw[red,line width=1.1pt] (-4.6,-4.75) -- (-4.1,-4.75) node[black,right] {inner-corner path};
\end{tikzpicture}
\caption{The teardrop $T_\theta$ of \Cref{o:A:def:td} at $90^\circ,120^\circ,150^\circ,165^\circ$, all at the same scale. The red back side is the path of the inner corner.}\label{o:A:fig:teardrops}
\end{figure}

\begin{remark}[Shape]
See \Cref{o:A:fig:teardrops}. At $\theta=\pi/2$ we have $m=0$. The arcs $A$ and $C$ form a half-disc of radius $\frac12$ and $q$ is a circular arc of radius $1/\sqrt2$. So $T_{\pi/2}$ is a half-disc, a $\frac12\times1$ rectangle and a circular segment, of area $\frac\pi8+\frac12+(\frac\pi8-\frac14)$. As $\theta\to\pi$ the teardrop becomes a long, thin, pointed body of length $\asymp1/\gamma$. Its back is the inner-corner path and its front tip has angle $2\gamma$. The radii are exactly sinusoidal in $t$ with frequency $\nu=\sqrt{4-\cos^2\theta}/\sin\theta$.
\end{remark}

\begin{lemma}[The area grows with the angle]\label{o:A:lem:Tprime}
For $\frac\pi2<\theta<\pi$,
\[ \Tarea'(\theta)=s\int_0^\gamma\varrho_A\varrho_C\,dt\ >\ 0 . \]
So $\Tarea$ is strictly increasing on $[\frac\pi2,\pi)$.
\end{lemma}
\begin{proof}
At fixed $t$, the normal $e_2$ stays fixed as $\theta$ increases, while $e_1=u_{\pi/2-\gamma+t}$ turns with angular speed $+1$. The three arcs balance by \Cref{o:A:lem:convex} and the edges stay horizontal. The coefficient on $A$ is $\varrho_A$ and its tangential offset from $q$ is $-s\varrho_C$ by \Cref{o:A:lem:contact}. Thus \Cref{lem:balanced-variation} gives
\[
 \Tarea'=-\int_0^\gamma\varrho_A(-s\varrho_C)\,dt>0
\]
by \Cref{o:A:lem:pos}. The sign changes from \eqref{eq:balanced-area-I} because the moving normal turns in the opposite direction.
\end{proof}

For the dilation argument in \Cref{o:B:thm:above} we need more. Even after contracting the horizontal direction by the factor $s$, the teardrop grows in area. We can compare the two effects at each pair of reflected contacts.

\begin{lemma}[Growth of $s\Tarea$]\label{o:A:lem:sT}
For every $\pi/2<\theta<\pi$ we have $(\sin\theta\cdot\Tarea(\theta))'>0$, or equivalently $\Tarea'/\Tarea>-\cot\theta$.
\end{lemma}
\begin{proof}
We compare the gain from turning the wall with the loss from horizontal contraction. Both can be measured at the same three contacts as in \Cref{o:A:lem:Tprime}. Write $a=\cos\gamma$, $u=\gamma-t$ and use the scaled radii
\[
 R(t)=s^2\varrho_A(t),\quad S(t)=s^2\varrho_C(t)=R(\gamma-t),\qquad
 p=(R+S)/2,\quad r=(R-S)/2 .
\]
Apply the divergence theorem to the horizontal field $(x,y)\mapsto(x,0)$. The two edges contribute zero. The three normal measures at $t$ sum to zero, so as in the area proof we can take $q(t)$ as origin. By \Cref{o:A:lem:contact} the horizontal offsets are $\sin u+s\varrho_C\cos u$ and $\sin t+s\varrho_A\cos t$. Hence
\[
 s^2\Tarea=\int_0^\gamma
 \big(R\sin^2u+S\sin^2t+RS\cos(t-u)\big)\dd t .
\]
Combine this with $s^3\Tarea'=\int_0^\gamma RS\dd t$ and use
$1-a\cos(t-u)=\sin^2t+\sin^2u$. It follows that
\begin{equation}\label{eq:teardrop-contact-growth}
 s^2(s\Tarea)'=\int_0^\gamma(\sin^2t+\sin^2u)
 \big[p(p-a)+r(a\omega-r)\big]\dd t,\qquad
 \omega=\frac{\sin^2t-\sin^2u}{\sin^2t+\sin^2u}.
\end{equation}
The term $p(p-a)$ need not be positive on its own. The second term measures the advantage of assigning the larger radius to the smaller of the two weights in the contraction loss. We show that this advantage suffices at every reflected pair.

\emph{Comparison of the two differences.}
By symmetry take $t\ge\gamma/2$ and set $y=t-u$. The relative difference of the two wall weights dominates the normalized difference of the radii,
\[
 \omega=\frac{s\sin y}{1-a\cos y}
 \ge\frac{\sin(\nu y/2)}{\sin X}=\frac{r}{r_*}.
\]
Indeed the two functions vanish at zero and equal one at $\gamma$. As a function of $y$ the first has
\[
 -\frac{\omega''}{\omega}
 =\frac{1+a\cos y-2a^2}{(1-a\cos y)^2}
 \ge\frac1{s^2}>\frac{\nu^2}4 ,
\]
since $\cos y\ge a$. Thus the ratio of the first to the second decreases to one by the Wronskian comparison of \Cref{o:A:lem:phase}. Explicitly, for $f(y)=\sin(\nu y/2)$ the derivative of $\omega'f-\omega f'$ is negative and the Wronskian starts at zero.

\emph{Reduction to the endpoint.}
The bracket in \eqref{eq:teardrop-contact-growth} is at least
\[
 B=p(p-a)+(a/r_*-1)r^2 .
\]
By \eqref{eq:teardrop-end-radius}, $a/r_*=2n/3<2$ since $n<2+a$. On this half-arc $r$ increases from zero to $r_*$, as $X<\pi/2$. Hence $B$ decreases if $p(p-a)+r^2$ does. To see this, write \eqref{o:A:eq:ode} in the mean and difference coordinates,
\[
 sp'=-(2+a)r,\qquad sr'=(2-a)p-s^2 .
\]
Thus $p$ decreases and $2p\ge R(\gamma)+R(0)>a+1/2$. Consequently
\[
 s\frac{\dd}{\dd t}\big(p(p-a)+r^2\big)
 =r\big(-4ap+2a+3a^2-2\big)
 \le r(a^2+a-2)\le0 .
\]
At $t=\gamma$ we have $r=r_*$, so $B=(p-r_*)(p+r_*-a)=R(0)(R(\gamma)-a)=R(0)/2>0$ by \Cref{o:A:lem:ode,o:A:lem:pos}. This proves strict growth.
\end{proof}

\chapter{Matching the Three Phases}\label{ch:match-three}
We prove \Cref{o:A:thm:fam3} and the three-phase part of \Cref{o:A:thm:compare}. Recall that $I_3=[\Theta(1/3),\Theta(4/5)]$ with $\Theta(a)=\arccos(-a)$. At the first switch $t_1$ the arms have normalized values $F=0$ and $G=G_1$. The middle equations \eqref{eq:common-middle} then give $2sF'=1+G_1$. We vary this initial speed and ask whether the arms meet in the time $\theta/2-t_1$ left before the midpoint.

Three comparisons will locate the family. The speed $1+G_1$ passes through two at $\theta_2$, and the initial value $G(0)$ passes through zero at $\theta_3$. Between them the area crosses that of the teardrop at $\theta_c$. For the first two comparisons it will suffice to test a few trial speeds. For the last we will estimate area directly from the time left over at a trial speed.

\section{Comparing travel times}

To compare the two phase durations we measure progress by a distance. In the middle phase we follow the gap between the arms. In the incoming phase we follow the length of a chord of a circle. In both coordinates the acceleration is proportional to the displacement. In either case conservation of energy makes the squared speed affine in the squared distance. The same calculation will give the logarithmic travel times in \Cref{o:B:lem:tstar,o:B:lem:kernel,o:prop:C-endsigns,lem:elem}.

\begin{lemma}[A common mean for the travel times]\label{lem:time-mean}
Let $Y,X>0$ be the speeds at distance zero and one for a motion with acceleration proportional to displacement. Write $t\in[0,1]$ for the distance and $V(t)$ for the speed there. Define the mean speed $\mathcal M(X,Y)$ as the reciprocal of the travel time,
\[
 \frac1{\mathcal M(X,Y)}=\int_0^1\frac{\dd t}{V(t)},\qquad
 V(t)^2=Y^2+(X^2-Y^2)t^2 .
\]
The mean speed lies between the weighted geometric and arithmetic means,
\begin{equation}\label{eq:three-time-mean}
 (XY^2)^{1/3}\le\mathcal M(X,Y)\le\frac{X+2Y}3 .
\end{equation}
In particular its square lies between the harmonic and arithmetic means of the squared speeds. For $A=Y^2$ and $K=X^2-Y^2$ write these bounds as
\begin{equation}\label{eq:energy-means}
 \mathcal H(A,K):=\frac3{2/A+1/(A+K)}
 \le\mathcal M(X,Y)^2\le A+\frac K3 .
\end{equation}
For a circular or hyperbolic arc let the parameter increase at constant rate from zero to $v>0$ in time $\mu v$, where $\mu>0$. At time $x$ take the distance coordinate to be
\[
 \frac{\sin(x/(2\mu))}{\sin(v/2)}\qquad\text{or}\qquad
 \frac{\sinh(x/(2\mu))}{\sinh(v/2)} .
\]
These are the normalized chord length on the circle and its hyperbolic analogue. Their squared speeds have coefficients
\begin{equation}\label{eq:chord-energies}
 (A,K)_{\rm circ}=\frac1{4\mu^2}\left(\frac{2}{1-\cos v},-1\right),
 \qquad
 (A,K)_{\rm hyp}=\frac1{4\mu^2}\left(\frac{2}{\cosh v-1},1\right),
\end{equation}
with $v<\pi$ in the circular case. In either case \eqref{eq:energy-means} bounds $1/(\mu v)^2$.
For comparing sums of times we will also use
\begin{equation}\label{eq:time-chord}
 \underbrace{\frac3{X+2Y}}_{\mathcal T_-(X,Y)}
 \le\frac1{\mathcal M(X,Y)}\le
 \underbrace{\frac13\left(\frac4{X+Y}+\frac1Y\right)}_{\mathcal T_+(X,Y)} .
\end{equation}
For $0<v<\pi/2$ and $A,B>0$ we have, with the continuous value at $A=B$,
\begin{equation}\label{eq:time-mean-arcs}
 \mathcal M(\cos v,1)=\frac{\sin v}v,\qquad
 \mathcal M\left(\frac{A+B}2,\sqrt{AB}\right)=\frac{A-B}{\log A-\log B}.
\end{equation}
\end{lemma}
\begin{proof}
The energy identity follows by integrating $V\,\dd V/\dd t=(X^2-Y^2)t$ in the distance coordinate $t$. For the geometric bound take the cubic mean of the reciprocal speed,
\[
 \mathcal M(X,Y)^{-3}\le\int_0^1\frac{\dd t}{V(t)^3}
 =\left[\frac{t}{Y^2V(t)}\right]_0^1=\frac1{XY^2}.
\]
For the arithmetic bound, project the conic $V^2-Y^2=(X^2-Y^2)t^2$ from the point $(0,-Y)$. The reciprocal slope, normalized to equal one at the far endpoint, is
\[
 v=\frac{(X+Y)t}{V+Y}.
\]
This is the half-angle substitution of \Cref{lem:projected-arc} in the circular case. Solving for $t$ gives
\[
 t=\frac{Yv}{D(v^2)},\qquad
 D(z)=(1-z)\frac{X+Y}2+zY .
\]
Since $V=Y(D-2v^2D')/D$, we have $dt/dv=V/D>0$. Thus the travel time in the new coordinate has a denominator affine in $v^2$,
\[
 \frac1{\mathcal M(X,Y)}=\int_0^1\frac{\dd v}{D(v^2)} .
\]
This identifies $\mathcal M(X,Y)=Y M(X/Y)$ with $M$ from \Cref{lem:projected-arc}. Its tangent at one gives the arithmetic bound, or equivalently the lower time bound in \eqref{eq:time-chord}. For the upper bound, integrate the endpoint chord of the convex function $1/D$, using $\int_0^1v^2\dd v=1/3$. The power mean inequality gives \eqref{eq:energy-means}. For \eqref{eq:chord-energies} differentiate $\sin(x/(2\mu))/\sin(v/2)$ or $\sinh(x/(2\mu))/\sinh(v/2)$ in the elapsed time $x$.

The circular identity in \eqref{eq:time-mean-arcs} is \Cref{lem:projected-arc}. For the logarithmic identity integrate with $V(t)^2=AB+t^2(A-B)^2/4$. For a circular arc we may equivalently use its half-angle, by homogeneity and the double-angle formula,
\begin{equation}\label{eq:half-arc-mean}
 \mathcal M(\cos v,1)=\mathcal M(C^2,C),\qquad C=\cos(v/2).
\end{equation}
\end{proof}

\begin{corollary}[Travel time relative to each endpoint]\label{cor:endpoint-time}
Normalize the speed at distance zero to one and put $R(z)=1/\mathcal M(z,1)$ for $z>0$. Then
\begin{equation}\label{eq:endpoint-time}
\begin{gathered}
 R_1(z)\le R(z)\le R_0(z)\qquad(0<z\le1),\\
 R_1(z)=\frac{14+z}{3(3+2z)},\qquad
 R_0(z)=\frac{19+11z}{3(1+z)(4+z)} .
\end{gathered}
\end{equation}
Both inequalities reverse for $z\ge1$. In particular the same function $R_1$ compares a circular time from below and a hyperbolic time from above,
\begin{equation}\label{eq:opposite-times}
 \sin u\,R_1(\cos u)\le u,\qquad v\le\sinh v\,R_1(\cosh v)
 \qquad(0\le u\le\pi/2,\ v\ge0).
\end{equation}
\end{corollary}
\begin{proof}
Compare the time with that at constant speed $D(i)$, where $D(q)=(1+z+(1-z)q)/2$ as in \Cref{lem:time-mean} and $i=0,1$. The time difference is
\[
 R(z)-\frac1{D(i)}
 =\frac{z-1}{2D(i)}\int_0^1\frac{v^2-i}{D(v^2)}\dd v .
\]
The weight $v^2-i$ has constant sign. The mean of $v^2$ under its absolute value is $\xi_0=3/5$ or $\xi_1=1/5$, respectively. Jensen's inequality for $1/D$ therefore bounds the time from opposite sides by
\[
 R_i(z)=\frac1{D(i)}\left(1+\frac{(z-1)(1/3-i)}{2D(\xi_i)}\right).
\]
The sign of $(z-1)(1/3-i)$ determines the direction. For \eqref{eq:opposite-times} use \eqref{eq:time-mean-arcs}, taking $A=e^v$, $B=e^{-v}$ in the logarithmic mean and using continuity at the endpoints.
\end{proof}

The two comparisons with a hyperbolic arc needed in the wall estimate and in the acute construction come from the same angle. Write $q=(\sqrt3-1)/2$, so $2q(1+q)=1$. The angle $\alpha=\arccos q$ satisfies $\cos(2\alpha)=-2q$, while $b=\sin\alpha$ satisfies $1+b^2=(1+q)^2$. Thus doubling the circular angle and taking the hyperbolic cosine of $\operatorname{arsinh} b$ both use the same quadratic relation.

\begin{lemma}[Arc comparisons at the half-angle]\label{lem:half-angle-times}
With $\alpha,b,q$ as above and $A=1+2q-q^2$,
\[
 2b\operatorname{arsinh}b<\frac\pi2,\qquad
 \frac{\log A}q<\frac{\alpha}{b}.
\]
\end{lemma}
\begin{proof}
Measure both arcs by their projections. For the circular times use the lower bound in \eqref{eq:opposite-times} at $u=\pi/2$ and at $u=\alpha$. It gives $\pi/2\ge R_1(0)=14/9$ and $\alpha/b\ge R_1(q)$. For the hyperbolic times use the chord upper bound $\mathcal T_+(z,1)$ of \eqref{eq:time-chord}. The latter has a useful form in half-angles,
\[
 3v\le 3\sinh v\,\mathcal T_+(\cosh v,1)
      =\sinh v+4\tanh(v/2).
\]
For $v=\operatorname{arsinh}b$ the two terms use $\sinh v=b$ and $\tanh(v/2)=b/(2+q)$. For $v=\log A$ they use $\sinh v=(A-A^{-1})/2$ and $\tanh(v/2)=(A-1)/(A+1)$. In both comparisons the same positive factor remains. Indeed, using $q^2=1/2-q$ and $A=1/2+3q$ gives
\[
 \begin{aligned}
 3\left(\frac\pi2-2b\operatorname{arsinh}b\right)
 &\ge \frac{14}3-2b^2\frac{6+q}{2+q}
 =\frac{(1-2q)^3}{3},\\
 3\left(\frac{\alpha}b-\frac{\log A}q\right)
 &\ge\frac{14+q}{3+2q}-\frac{(2-q)(A^2+10A+1)}{2A(A+1)}\\
 &=\frac{(1-2q)^3(32+9q)}{8A(A+1)(3+2q)} .
 \end{aligned}
\]
Here $1-2q=2q^2>0$.
\end{proof}

\section{Matching the three phases}

\subsection{The shooting parameter}
The middle equations are linear in the two arms. Their difference vanishes at the desired meeting. As a shooting parameter we use the ratio of the initial speed of the first arm to the speed it would have if the two arms were equal.

\begin{lemma}[Time until the middle arms meet]\label{lem:middle-meeting}
Let $\pi/2\le\theta<\pi$, $d=|c|-1/2$ and $Q(z)=1+d-dz^2$. Start \eqref{eq:common-middle} at $(U,V)$. Use the speed at equal arms to normalize the actual speed,
\begin{equation}\label{eq:middle-speed}
 Z(F,G)=\frac{2sF'}{1-2dF}=1+\frac{G-F}{1-2dF}.
\end{equation}
Let $Z_*(x)$ solve $Z_*'=Q(Z_*)$, $Z_*(0)=1$. It is finite and strictly increasing for $0\le x\le\theta/(2s)$. When $1-2dU>0$, the sign of $G(h)-F(h)$ for $0\le h\le\theta/2$ is the sign of
\[
 Z(U,V)-Z_*(h/s).
\]
In particular, if $Q>0$ between $1$ and $Z(U,V)$, the arms meet at time $h$ exactly when
\begin{equation}\label{eq:middle-time}
 h=sJ_3(Z(U,V)),\qquad J_3(z)=\int_1^z\frac{\dd w}{Q(w)} .
\end{equation}
\end{lemma}
\begin{proof}
Put $R=1-2dF$ and $Y=G-F$. Then
\[
 sR'=-d(R+Y),\qquad sY'=-R+dY .
\]
Thus $sZ'=-Q(Z)$ wherever $R\ne0$. Running backward from equal arms gives precisely $Z_*$ in rescaled time. Since $Q(1)=1$, uniqueness keeps $Q(Z_*)>0$ as long as the solution is finite.

To exclude a pole, measure height by the angle
\[
 \beta(z)=2\arctan z-\pi/2,\qquad
 \frac{\dd}{\dd x}\beta(Z_*(x))=1-2|c|\sin\beta(Z_*(x)).
\]
The angle starts at zero and advances at speed at most one. To reach a pole it would have to reach $\pi/2$ with nonnegative speed, which requires $|c|\le1/2$. But then $\theta\le2\pi/3$ and $x\le\theta/(2s)\le2\pi/(3\sqrt3)<\pi/2$.

The linear equations also keep track of the sign without requiring $R$ to stay positive along a trial trajectory. Their coefficient matrix in rescaled time squares to $d(1+d)$ times the identity. Hence
\[
 Z_*(h/s)=1+\frac{S_1(h)}{sC_0(h)+dS_1(h)}
\]
by propagation backward from $(R,Y)=(1,0)$. The denominator is positive since it starts positive and there is no pole. Factoring the difference in \eqref{eq:middle-gap} now gives
\begin{equation}\label{eq:middle-difference}
 \Delta_{\rm mid}(h;U,V)=(1-2dU)\big(C_0(h)+dS_1(h)/s\big)
       \big(Z(U,V)-Z_*(h/s)\big).
\end{equation}
This proves the sign statement. Separating variables in $Z_*$ proves \eqref{eq:middle-time}.
\end{proof}

Throughout the rest of the three-phase argument put ${\mathsf a}=|c|$, ${\mathsf b}={\mathsf a}+1/2$, $d={\mathsf a}-1/2$ and $Q(z)={\mathsf b}-dz^2$.

\begin{proof}[Proof of \Cref{o:A:thm:fam3}(a)]
At a trial switch $t\in(0,\theta/2]$ set $u_{\rm I}(t)=1+(g_{\rm I}(t)-\tau)/s$ with $f_{\rm I}(t)=\tau$. Then
\[
 su_{\rm I}(t)=\frac{{\mathsf b}\cos t-1/2}{\sin t},\qquad
 s\lambda=\frac{{\mathsf b}-(\cos t)/2}{\sin t}.
\]
Subtracting the squares eliminates $t$, while adding the equations gives the half-angle formula. Thus at $u=u_{\rm I}(t)$,
\[
 \lambda=W(u)=\sqrt{u^2+{\mathsf a}/(1-{\mathsf a})},\qquad
 t=\phi(\theta,u)=2\arctan\frac{{\mathsf a}}{s(W+u)} .
\]
Writing $h=\theta/2-t$, the left side of \eqref{o:A:eq:M} is $s^2\Delta_{\rm mid}(h;0,u_{\rm I}(t)-1)$ as in \Cref{o:A:lem:threebal}. The normalized speed of \Cref{lem:middle-meeting} starts at $u_{\rm I}(t)$, so the matching equation has the sign of
\[
 u_{\rm I}(t)-Z_*((\theta/2-t)/s).
\]
This continuous difference tends to $+\infty$ as $t\downarrow0$. At $t=\theta/2$ the target speed is $Z_*(0)=1$, whereas
\[
 s\sin(\theta/2)\big(u_{\rm I}(\theta/2)-1\big)
 =-\tfrac12(1+\cos(\theta/2))<0 .
\] Thus a match exists. At every match $u>1$ and $Q>0$ on $[1,u]$. By \eqref{eq:middle-time} the equation in this range is
\[
 H_3(\theta,u)=\phi(\theta,u)+sJ_3(u)-\theta/2=0 .
\]
The incoming equations rotate $(su,\mathsf b)$ clockwise by $\phi$ to $(sW,1/2)$. The two radii have common squared length
\begin{equation}\label{eq:three-rotation-radius}
 \rho(u)^2=s^2u^2+\mathsf b^2=s^2W^2+\tfrac14
           =\mathsf b Q(u)+\tfrac34u^2 ,
\end{equation}
since $s^2+\mathsf b d=3/4$. Their determinant gives $\rho^2\sin\phi=s(\mathsf b W-u/2)$. At fixed $\theta$, differentiating $\mathsf b\cos\phi-su\sin\phi=1/2$ gives $\phi_u=-\sin\phi/W$. Thus the incoming phase saves less time than the middle phase costs,
\begin{equation}\label{eq:three-relative-time}
 \rho^2\frac{Q(u)}s\,\partial_u H_3
 =\rho^2-Q(u)\frac{\rho^2\sin\phi}{sW}
 =\frac34u^2+\frac{uQ(u)}{2W}>0 .
\end{equation}
This proves uniqueness. The changes of variable have nonzero derivatives at the match since $\phi_u<0$ and $Z_*'=Q(Z_*)>0$, and the factors in \eqref{eq:middle-difference} are positive. The original zero is simple, so $U(\theta)=1+G_1$ and $t_1$ are real analytic, including through $120^\circ$.

\end{proof}

\subsection{How the matching time changes with the angle}
The preceding proof gives $\partial_u H_3>0$. To show that the matched speed $U$ decreases with the angle, we need the sign of the other partial derivative. We state the comparison down to the right angle for use at the end of the five-phase family.

\begin{lemma}[Variation of the matching time]\label{lem:three-time-angle}
For the time difference $H_3=\phi+sJ_3-\theta/2$ we have
\begin{equation}\label{eq:three-angle-comparison}
 \partial_\theta H_3(\theta,u)>0
 \qquad(0\le\mathsf a\le4/5,\quad u\ge\sqrt3,\quad Q(u)>0).
\end{equation}
Here $\theta\ge\pi/2$ and at the right angle we use the right derivative.
\end{lemma}
\begin{proof}
We compare the time $\phi$ spent in the first phase with the time $sJ_3$ spent in the middle phase up to the axis of symmetry.

\emph{The middle phase.}
Return to the angle $\beta$ and use its sine to separate the dependence on the hallway angle. Here and below $t$ denotes this new coordinate, not the time,
\[
 t=t(z)=2\sin\beta(z)=\frac{2(z^2-1)}{z^2+1},\qquad Q(z)=\tfrac12(z^2+1)(1-\mathsf a t).
\]
This coordinate explains the threshold $\sqrt3$. The angular derivative of the time factor $s/(1-\mathsf a t)$ changes sign just once as $t$ increases, at $t=\mathsf a$. Since $t(\sqrt3)=1$, the interval $1\le z\le\sqrt3$ contains this point for every angle under consideration. In fact
\[
 sJ_3(u)=\int_0^{t(u)}\frac{s}{1-\mathsf a t}\frac{\dd t}{\sqrt{4-t^2}},\qquad
 I(u):=\partial_\theta(sJ_3(u))
 =\int_0^{t(u)}\frac{t-\mathsf a}{(1-\mathsf a t)^2}\frac{\dd t}{\sqrt{4-t^2}} .
\]
On $[0,1]$ replacing the increasing weight by its value at the sign change gives a lower bound on both sides. Hence
\[
 I(\sqrt3)\ge\frac{J(\mathsf a)}{\sqrt{4-\mathsf a^2}},\qquad
 J(\mathsf a)=\int_0^1\frac{t-\mathsf a}{(1-\mathsf a t)^2}\dd t
 =1-\int_0^1\frac{t}{1-\mathsf a t}\dd t .
\]
The integrand on the left minus $1-t/(1-\mathsf a t)$ is $-(1+\mathsf a)$ times the derivative of $t(1-t)/(1-\mathsf a t)$. Subtracting the value at the right angle leaves a second moment,
\[
 J(\mathsf a)=\tfrac12-\mathsf a\int_0^1\frac{t^2}{1-\mathsf a t}\dd t .
\]
The fourth moment explains the upper endpoint of $I_3$. Indeed Cauchy--Schwarz gives
\[
 \left(\int_0^1\frac{t^2}{1-\mathsf a t}\dd t\right)^2
 \le \int_0^1t^4\dd t\int_0^1\frac{\dd t}{(1-\mathsf a t)^2}
 =\frac1{5(1-\mathsf a)}\le1 .
\]
Thus $J(\mathsf a)\ge1/2-\mathsf a=1-\mathsf b$.

\emph{The first phase.}
Resolving the two radii of \eqref{eq:three-rotation-radius} into coordinates gives
\begin{equation}\label{eq:trial-rotation}
 \cos(\theta/2)=\sqrt{\frac{1-\mathsf a}2},\qquad
 \cos\phi=\frac{W+2\mathsf b u}{2\mathsf b W+u},\qquad
 \frac{\sin\phi}s=\frac{2\mathsf a}{(1-\mathsf a)(2\mathsf b W+u)} .
\end{equation}
At fixed $u$, differentiate the incoming equation and put $p=u/W$. Then
\[
 u\phi_\theta
 =\frac{u(s\cos\phi+\mathsf a u\sin\phi)}{sW}
 =\frac p{2\mathsf b+p}\left(1+\frac{(1+\mathsf a)p}{1-\mathsf a}\right).
\]
The same threshold $\sqrt3$ controls the incoming contribution. Since $p^2=u^2/(u^2+\mathsf a/(1-\mathsf a))$ and $u^2\ge3$,
\[
 \frac{2p^2}{3(1-\mathsf a)}
 \ge\frac2{3-2\mathsf a}=\frac1{1-d}.
\]
Since $\mathsf b=1+d$, the difference between this last bound and $\mathsf b$ is exactly $d^2/(1-d)$. Thus
\[
 \begin{aligned}
 (2\mathsf b+p)(u\phi_\theta-\mathsf b)
 &=\frac{p^2}3-dp+
 2\mathsf b\left(\frac{2p^2}{3(1-\mathsf a)}-\mathsf b\right)\\
 &\ge \frac{p^2}3-dp+\frac{2\mathsf b d^2}{1-d}>0 .
 \end{aligned}
\]
Only a positive $d$ can cost time here, and then the last term exceeds $d^2$, while $p^2/3+d^2>dp$ by the arithmetic--geometric mean inequality.

Finally, for $u\ge\sqrt3$ we have $t(u)-\mathsf a\ge1-\mathsf a t(u)$. Hence $I'(u)\ge1/Q(u)$ and $u^2/Q(u)\ge3/[2(1-\mathsf a)]>\mathsf b$. Thus $I(u)+\mathsf b/u$ increases, and the two estimates at $\sqrt3$ give
\[
 \partial_\theta H_3
 >\frac{\mathsf b}{\sqrt3}+\frac{1-\mathsf b}{\sqrt{4-\mathsf a^2}}-\frac12
 \ge\frac1{\sqrt{4-\mathsf a^2}}-\frac12\ge0 .
\]
This proves \eqref{eq:three-angle-comparison}.

\end{proof}

\subsection{Three trial comparisons}
We now evaluate the excess time at the trial speeds that locate $\theta_2$ and bound the family.

\begin{lemma}[Signs at the trial speeds]\label{lem:three-trials}
At the lower speed $\sqrt3$ of \eqref{eq:three-angle-comparison} and at the speed $2$ for which $G_1=u-1=1$, the excess times satisfy
\begin{equation}\label{eq:three-switch-bracket}
 H_3(\Theta(4/5),\sqrt3)<0,\qquad
 H_3(\Theta(1/3),2)<0<H_3(\Theta(1/\sqrt8),2).
\end{equation}
\end{lemma}
\begin{proof}
A negative sign means the arms meet before the midpoint of the turn. The first two comparisons need lower bounds on the time available for this. For the last one we can give the gap the entire angle $\pi/4$ and show that even this is too short.

Continue the incoming rotation at unit angular speed after the switch. The time left until the midpoint is the time it takes to sweep the angle $h=\theta/2-\phi$. We compare this time with the time for the gap between the arms to close. Normalize each distance to one. For the middle phase put $l=\mathsf b-du$. The gap $Y=G-F$ starts at $u-1$ with $sY'=-l$ and satisfies $s^2Y''=\mathsf b dY$ by \Cref{lem:middle-reflection}. Its energy identity is
\[
 (sY')^2=Q(u)+\mathsf b dY^2,\qquad l^2=Q(u)+\mathsf b d(u-1)^2.
\]
Thus the two times are
\begin{equation}\label{eq:three-time-average}
 h=\frac{\sin h}{\mathcal M(\cos h,1)},\qquad
 sJ_3(u)=\frac{s(u-1)}{\mathcal M(l,\sqrt{Q(u)})}.
\end{equation}
Indeed on $[1,u]$ with $Q>0$ the gap decreases to zero. Equivalently, differentiating $\int_0^{u-1}(Q(u)+\mathsf b d y^2)^{-1/2}\dd y$ in $u$ gives $1/Q(u)$, and the integral vanishes at one.

We first bound the available angle for every $1<u\le2$ in $I_3$. Write $\delta=\theta-\pi/2$. The incoming equation says that $\phi$ is the zero of $P(x)=(1+2\mathsf a)\cos x-2su\sin x-1$, decreasing on $[0,\pi/2]$. We have $P(\delta)=s-1-2s\mathsf a(u-1)<0$. At $w=\delta/2$,
\[
 P(w)\ge(1+2\mathsf a)\cos w-4s\sin w-1
 =\sin^2 w\left(4\sin w-\frac1{1+\cos w}\right)>0
\]
since $4\sin w(1+\cos w)\ge4\mathsf a>1$. Thus $\delta/2<\phi<\delta$ and $0<h<\pi/4$.

To prove that the gap closes first we need the actual span $h$. Use the vertical projection of the incoming circle (\Cref{fig:incoming-time}). Continue the rotation in \eqref{eq:three-rotation-radius} to $\theta/2$. The remaining arc runs from height $1/2$ to $-v$, where
\[
 v=\cos(\theta/2)\big((1+\mathsf a)u-\mathsf b\big),\qquad
 L=v+1/2,\qquad j=(v-1/2)/2 .
\]
The radius rotates clockwise at unit angular speed, so its horizontal component is the rate at which its endpoint descends. Thus, in unit distance coordinates, the squared speeds of the circle and the gap are
\begin{equation}\label{eq:projected-speeds}
 \begin{aligned}
 X_{\rm c}^2&=\frac{\rho^2-y^2}{L^2},\quad -v\le y\le1/2,\qquad
 X_{\rm g}^2=A+Kz^2,\quad 0\le z\le1,\\
 A&=\frac{Q(u)}{s^2(u-1)^2},\qquad K=\frac{\mathsf b d}{s^2}.
 \end{aligned}
\end{equation}
Take averages over distance, uniformly in $y$ and $z$ respectively. Since the height $y$ has mean $-j$ and variance $L^2/12$, the mean squared speeds are
\begin{equation}\label{eq:projected-moments}
 E_{\rm c}=\frac{\rho^2-j^2}{L^2}-\frac1{12},\qquad E_{\rm g}=A+\frac K3 .
\end{equation}

\begin{figure}[tbp]
\centering
\begin{tikzpicture}[x=3.0cm,y=3.0cm,font=\small]
\pgfmathsetmacro{\radin}{sqrt(17)/2}
\pgfmathsetmacro{\ain}{asin(5/6/\radin)}
\pgfmathsetmacro{\bin}{asin(.5/\radin)}
\pgfmathsetmacro{\cin}{\ain-acos(-1/3)/2}
\pgfmathsetmacro{\yin}{\radin*sin(\cin)}
\coordinate (A) at (\ain:\radin);
\coordinate (B) at (\bin:\radin);
\coordinate (C) at (\cin:\radin);
\fill[blue!8] (0,.5)--(B) arc (\bin:\cin:\radin)--(0,\yin)--cycle;
\draw[gray] (0,.91)--(0,-1.16);
\draw[gray,densely dashed] (0,.5) node[left,black] {$1/2$}--(1.32,.5) (1.49,.5)--(B)
 (0,\yin) node[left,black] {$-v$}--(C);
\draw (A)--(0,0)--(B) (0,0)--(C);
\draw[->] (\ain:1.57) arc (\ain:\bin:1.57) node[midway,left,yshift=-2pt,fill=blue!8,inner sep=1pt,xshift=-3pt] {$\phi$};
\draw[->] (\bin:.58) arc (\bin:\cin:.58) node[midway,right] {$h$};
\draw[thick] (A) arc (\ain:\bin:\radin);
\draw[blue,very thick] (B) arc (\bin:\cin:\radin);
\fill (A) circle (.9pt) node[right] {$(su,\mathsf b)$};
\fill (B) circle (.9pt) node[right] {$(sW,1/2)$};
\fill (C) circle (.9pt);
\draw[<->] (0,-.36) node[left] {$y$}--node[above] {$\sqrt{\rho^2-y^2}$}
 ({sqrt(17/4-.36*.36)},-.36);
\end{tikzpicture}
\caption{The incoming rotation for $\mathsf a=1/3$ and $u=2$. The first phase ends at height $1/2$. Continuing the rotation to the midpoint of the turn gives the blue arc. Its travel time is the integral of the reciprocal of the horizontal width of the shaded region. We use the area of this same region in \Cref{lem:three-area-bounds}.}
\label{fig:incoming-time}
\end{figure}
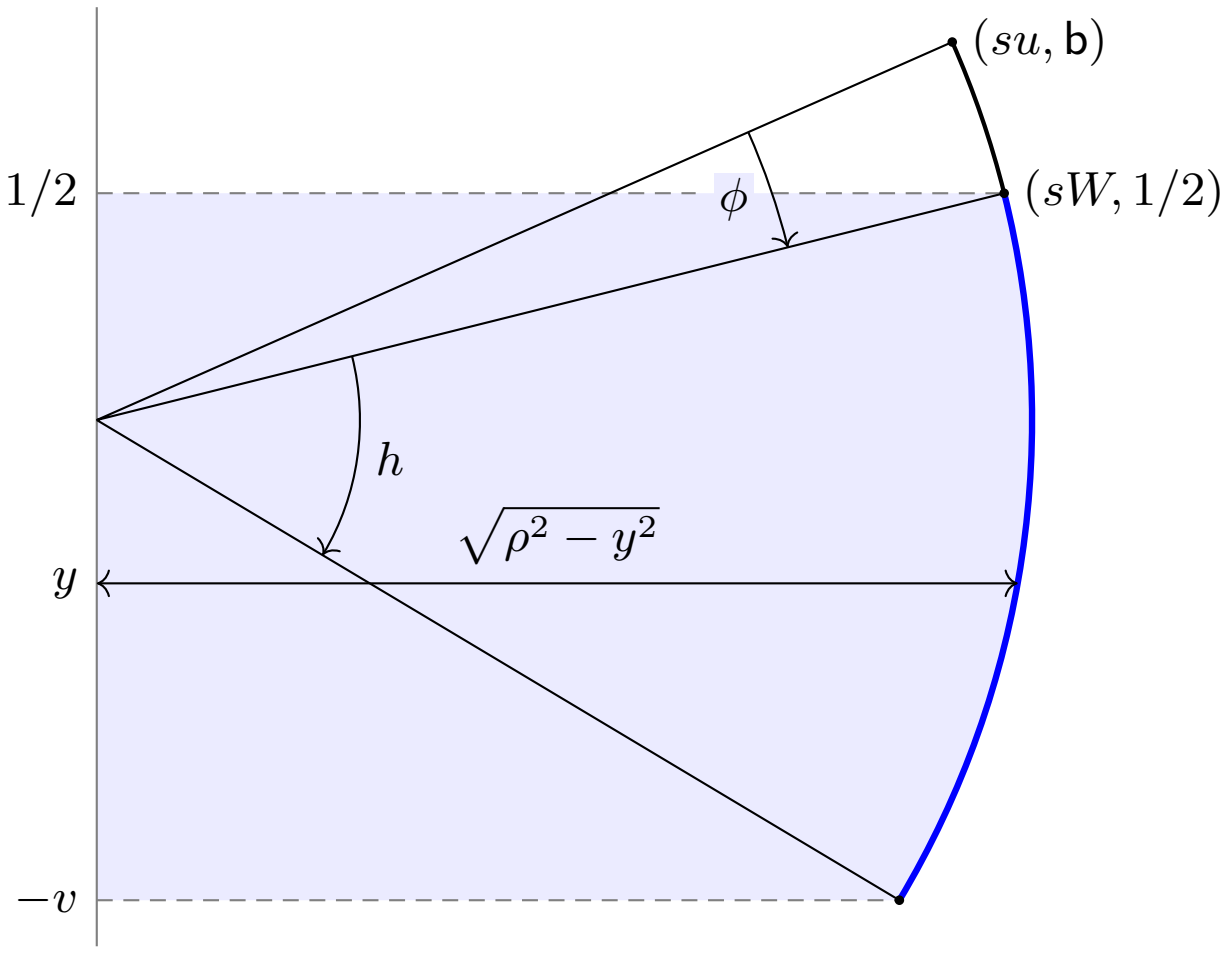

\emph{Comparing the speed profiles.}
Pair the two points $y=-j\pm Lz/2$ at the same distance from the midpoint of the projection. Their mean squared speed is $E_{\rm c}-(z^2-1/3)/4$. Thus both times can be compared using a single family of profiles,
\[
 \mathcal T(E,k)=\int_0^1\frac{\dd z}{\sqrt{E+k(z^2-1/3)}},\qquad
 h\ge\mathcal T(E_{\rm c},-1/4),\qquad sJ_3(u)=\mathcal T(E_{\rm g},K).
\]
The inequality is Jensen's for the inverse square root on each pair. For positive profiles at fixed mean $E$, the time is convex in $k$ and smallest at zero, again by Jensen. It decreases strictly with $E$.

At $(\mathsf a,u)=(1/3,2)$ the gap has both advantages. Its profile is closer to constant, since $-1/4<K=-5/32<0$. Its mean squared speed is larger as well. Indeed $A=27/16$, $\rho^2=17/4$ and $v=11\sqrt3/18$ give
\[
 L^2(E_{\rm g}-E_{\rm c})=\frac{(2-\sqrt3)^3(21+32\sqrt3)}{576}>0 .
\]
Hence $\mathcal T(E_{\rm g},K)<\mathcal T(E_{\rm c},K)\le\mathcal T(E_{\rm c},-1/4)$, so the gap closes first.

At $(\mathsf a,u)=(4/5,\sqrt3)$ the two profiles bend in opposite directions. Compare their means. For the gap take the harmonic bound on the squared speeds in \eqref{eq:energy-means}. The circle profile is not of the form $A+Kz^2$, so \eqref{eq:energy-means} does not apply to it. Use instead the minimum at $k=0$ noted above, $h\ge\mathcal T(E_{\rm c},-1/4)\ge\mathcal T(E_{\rm c},0)=E_{\rm c}^{-1/2}$. Then drop $j^2$ in \eqref{eq:projected-moments} and use $L^2=(v+1/2)^2\ge2v$. We obtain
\[
 \frac1{h^2}\le E_{\rm c}\le\frac{\rho^2}{2v}-\frac1{12}
 <\frac73<\mathcal H(A,K)\le\frac1{(sJ_3(u))^2}.
\]
Here $7/3$ is the mean $A+K/3$ with the two coefficients rounded down to $2$ and $1$. To check that it separates the times, substitute
\[
 A=\frac{5(2+\sqrt3)}9,\qquad K=\frac{13}{12},\qquad
 v=\frac{18\sqrt3-13}{10\sqrt{10}},\qquad \rho^2=\frac{277}{100}.
\]
On the circle side we need $29v>6\rho^2$, which follows by squaring twice. On the gap side
\[
 9A(A+K)-7(3A+2K)=\frac{175\sqrt3-296}{36}>0 .
\]
Thus the gap again closes first.

At $(\mathsf a,u)=(1/\sqrt8,2)$ reverse the roles of the two means. Even if we allow the whole angle $\pi/4$, the gap cannot close. Indeed, the arithmetic bound gives
\[
 \frac1{(sJ_3(2))^2}\le E_{\rm g}
 =\frac{Q(2)+\mathsf b d/3}{s^2}=\frac{59-18\sqrt2}{21}.
\]
For the circle, take the chord of the arc of angle $\pi/4$. By \eqref{eq:chord-energies} its squared speed has coefficients $A=1+1/\sqrt2$ and $K=-1/4$. Hence the harmonic bound gives
\[
 \left(\frac4\pi\right)^2\ge\mathcal H(A,K)
 = E_{\rm g}+\frac{117\sqrt2-164}{84}>E_{\rm g}.
\]
Thus $sJ_3(2)>\pi/4>h$, as required.
\end{proof}

\subsection{The two switches and validity}
\begin{proof}[Proof of \Cref{o:A:thm:fam3}(b)--(d)]
By \Cref{lem:three-time-angle,lem:three-trials}, $H_3(\theta,\sqrt3)<0$ throughout $I_3$. Thus $U>\sqrt3$ by part (a) and $U'=-\partial_\theta H_3/\partial_u H_3<0$. Now $m_2=2-U$ increases through zero exactly once, at $\theta_2$.

In particular $\Theta(1/3)<\theta_2<\Theta(1/\sqrt8)$. With $\delta=\theta-\pi/2$, the bound $\delta/2<\phi<\delta$ proved above will also control the core length.

At fixed $u\ge\sqrt3$,
\[
 \partial_{\mathsf a}(s^2W)^2=(1+{\mathsf a})[1-3{\mathsf a}-4{\mathsf a}(1-{\mathsf a})(u^2-1)]<0 .
\]
Since $s^2W$ increases in $u$, $\lambda s^2$ decreases along the branch. To locate its crossing of one, we use the same bound on the core length that will keep the middle arm below one.

\emph{Length of the middle phase.}
For $\theta\in I_3$ with $\theta\ge\theta_2$ we now have $1<U\le2$. Thus the bound on the available angle applies at the match,
\begin{equation}\label{eq:three-switch-span}
 \delta/2<t_1<\delta,\qquad h=\theta/2-t_1<\pi/4 .
\end{equation}
For example, when $d=0$ we have $Q\equiv1$, so $h=s(U-1)$ and $U(2\pi/3)<1+\pi/(2\sqrt3)$.

\emph{Time needed to reach unit height.}
For $d\ge0$ the middle arm satisfies
\[
 s^2F''=\mathsf b d F-\mathsf b/2,\qquad
 (2sF')^2=U^2-4\mathsf b F+4\mathsf b d F^2
\]
by $F(t_1)=0$ and $2sF'(t_1^+)=U$. Thus to reach $F=1$ the initial speed must satisfy $U\ge U_*:=2\sqrt{1-d^2}$. We show that this much speed would require at least the time needed at $d=0$ for the critical speed $U_*=2$. In fact
\begin{equation}\label{eq:three-core-bound}
 sJ_3(U_*)\ge\sqrt3/2>\pi/4>h=sJ_3(U),\qquad U<U_* .
\end{equation}
Apply the arithmetic bound in \eqref{eq:energy-means} to the gap at $U_*$. With $z=U_*-1$ and $Q(U_*)=(1+d)(1-2d)^2>0$ this gives
\[
 \frac{3s^2}{(sJ_3(U_*))^2}\le\frac{3Q(U_*)}{z^2}+\mathsf b d .
\]
To compare the endpoint speeds, use the circle $(U_*/2)^2+d^2=1$. The squared distance $z^2$ is at least $2(U_*/2)^2-1=1-2d^2\ge1-d$, since the first inequality leaves $2(1-U_*/2)^2$. Moreover $Q(2)=1-3d\ge0$ throughout the range under consideration. Hence the larger squared speed satisfies
\[
 \frac{Q(U_*)}{z^2}+\mathsf b d
 \le\frac{Q(U_*)}{1-d}+\mathsf b d
 =1-d-\frac{d^2 Q(2)}{1-d}\le 1-d .
\]
The squared speed drops by $\mathsf b d$ as the gap closes. By \eqref{eq:projected-moments} its average in the same units is at most
\[
 1-d-\tfrac23\mathsf b d=\tfrac43s^2-\tfrac13d(1-2d)\le\tfrac43s^2 .
\]
Dividing by $s^2$ gives $1/(sJ_3(U_*))^2\le4/3$. Thus the critical speed would take at least $\sqrt3/2$ to close the gap. The available time is less than $\pi/4<\sqrt3/2$, so $U<U_*$ by strict increase of $J_3$. This proves \eqref{eq:three-core-bound} and rules out $F=1$ anywhere on the core.

\emph{The second switch.}
Recall that $\lambda s^2-1=s^2G(0)$. At $\theta_+$, defined by $\mathsf a=\sqrt3-1$, even $s^2W(\sqrt3)>1$, since $s^4W(\sqrt3)^2-1=3s^4+\mathsf a(1+\mathsf a)s^2-1>0$ there. At the other end of $I_3$ we have $s=3/5$ and $d=3/10$, so \eqref{eq:three-core-bound} gives
\[
 (\lambda s^2)^2=(3/5)^4(U^2+4)<(3/5)^4\big(4(1-d^2)+4\big)<1 .
\]
This proves the existence and uniqueness of $\theta_3$ and places it above $\theta_+$.

\emph{(d) Validity.}
On $[\theta_2,\theta_3]$ we have $1<U\le2$, giving (T1). For $d\ge0$, \eqref{eq:three-core-bound} gives $F<1$ and by reflection $G<1$, as required in (T2).

For (T3) apply \Cref{lem:excess-turn-width} with $C=1$. Indeed $t_1>\delta/2$ by \eqref{eq:three-switch-span} and $\tan\delta=\mathsf a/s\le4/3<2$.
This completes the hypotheses of \Cref{o:A:thm:three}.
\end{proof}

\section{The three-phase area and the crossing}

To compare the two families we need the sign of the area difference on either side of the crossing. Monotonicity reduces this to two angles. We will bound the three-phase area at just one of them by treating the time mismatch as the independent variable.

\begin{lemma}[Derivative of the three-phase area]\label{o:A:lem:G3prime}
On $I_3$ the formal area satisfies
$\Garea_3'(\theta)=-s\int_{t_1}^{\theta-t_1}F\,G\dd t<0$.
Both arms are positive on the open core.
\end{lemma}
\begin{proof}
For $\theta_2<\theta<\theta_3$, \Cref{o:A:prop:assembly} gives the signed wall coefficients. By \eqref{o:A:eq:B} and reflection they are
\[
 \ra-(1-\ra)\mathbf1_{[\theta-\psi,\theta]}=G\mathbf1_I,\qquad
 \rb-(1-\rb)\mathbf1_{[0,\psi]}=F\mathbf1_I,\qquad
 I=[t_1,\theta-t_1].
\]
Thus \eqref{eq:balanced-area-I} gives the identity on this interval.

Both the derivative of \eqref{o:A:eq:area} and the integral of $-sFG$ are real analytic in the interior of $I_3$ by part (a) and the phase formulas, after mapping each phase interval affinely onto a fixed interval. The identity theorem extends equality to the interior and continuity gives both endpoints. For the sign on all of $I_3$, the middle equations start at $(0,U-1)$ with $U>1$. Hence $F,G>0$ in the open core by \Cref{lem:middle-reflection}, even outside the interval of validity of the sofa.
\end{proof}

This proves \Cref{o:A:thm:fam3}(e) and completes the three-phase theorem.

\subsection{Area as a function of excess time}
We know how to compare the time needed at a trial speed $u$ with the available time. To turn a time estimate into an area estimate, we first express the area at the matched speed $U$ in terms of $U$ alone, with $\theta$ fixed.

Subtract the horizontal coordinates of $c_\beta(0)$ and $c_\alpha(0)$ in \Cref{o:A:lem:ell}, using their values in \Cref{o:A:lem:kin}(d). This gives $3\ell=c/s+g_{\rm I}(0)=s\lambda=sW(U)$. Integrating the middle equation and using reflection gives $s(U-1)=h-d\int_{\rm core}F\dd t$. Thus \eqref{o:A:eq:area} equals
\begin{equation}\label{eq:area-three-trial}
 \ell+\frac{\theta}4+\frac h2+\frac12\int_{\rm core}F\dd t
 =\mathsf A_3(\theta,U),\qquad
 \mathsf A_3(\theta,u)=\frac{sW(u)}3+\frac\theta4+
 \frac s2\int_1^u\frac{z^2}{Q(z)}\dd z .
\end{equation}
Indeed $h=sJ_3(U)$ and the last integral is $[{\mathsf b}J_3(u)-(u-1)]/d$ for $d\ne0$, with limit $(u^3-1)/3$ at $d=0$.

The right side of \eqref{eq:area-three-trial} makes sense even when $u$ misses the match. Since $H_3$ increases with $u$, we can regard this trial area as a function of the excess time $H_3$. Each additional unit of time contributes two thirds of the squared radius of the incoming rotation,
\begin{equation}\label{eq:three-area-envelope}
 m(u):=\frac{\partial_u\mathsf A_3}{\partial_u H_3}
 =\frac23\rho(u)^2=\frac16+\frac23s^2W(u)^2.
\end{equation}
Indeed, differentiating \eqref{eq:area-three-trial} and comparing with \eqref{eq:three-relative-time} gives
\[
 \frac{Q(u)}s\,\partial_u\mathsf A_3
 =\frac{u^2}2+\frac{uQ(u)}{3W}
 =\frac23\rho(u)^2\frac{Q(u)}s\,\partial_u H_3 .
\]
Since the radius increases with $u$, the area is strictly convex in the excess time. We can bound the area at zero excess time without locating the match.

\subsection{A common comparison angle}\label{sec:theta-plus}
Let $h_+=\sqrt3-1$ and $\theta_+=\arccos(-h_+)$. This is the angle where the incoming height in \Cref{o:sec:C-P0} is twice the equilibrium height,
\[
 \frac{h_+}{1-h_+^2}=\frac2{2-h_+}.
\]
It also satisfies $2\cos(\theta_+/2)=h_+$, so the floor bound of \Cref{o:prop:C-floor} there equals $\sqrt{4-h_+^2}=\sqrt{2\sqrt3}$. We show that this floor bound lies below both competing areas at $\theta_+$.

At $\theta_+$ put $a=h_+$, $u_0=\sqrt3$, $A_0=\mathsf A_3(\theta_+,u_0)$ and $D=-H_3(\theta_+,u_0)$. We know $\theta_2<3\pi/4<\theta_+<\theta_3$ and $D>0$. The two slopes $m(u_0)$ and $m(2)$ bound the rate of change of area between this trial and the true match. 
\begin{lemma}[Area bounds at the comparison angle]\label{lem:three-area-bounds}
With the notation above,
\begin{equation}\label{eq:three-area-at-bound}
 \begin{aligned}
 \Tarea(3\pi/4)&<\sqrt{2\sqrt3}< A_0+m(u_0)D\\
 &<\Garea_3(\theta_+)<A_0+m(2)D<\Tarea(\theta_+).
 \end{aligned}
\end{equation}
\end{lemma}
\begin{proof}
In this proof the letters $q,e,d,w,X,Y,E,\mu$ and $L$ have the local meanings given below. The two inner comparisons follow by integrating \eqref{eq:three-area-envelope} over the missing time $D$. Indeed $u_0<U<U_*<2$ by \eqref{eq:three-core-bound}, so the marginal area increases from $m(u_0)$ to a value below $m(2)$. It remains to compare the endpoints of this interval of area bounds with the floor bound and the teardrop.

\emph{The excess over the floor bound.}
Divide areas by $s$. At $\theta_+$ write
\[
 q=\cos(\theta_+/2)=a/2,\qquad e=q^2=(1-a)/2,\qquad
 d=a-\tfrac12=u_0 e=s^2/2 .
\]
The floor bound in these units is $2/a$. To see how much room there is above it, start with the teardrop.
For any obtuse angle put $\gamma=\pi-\theta$, $a=|\cos\theta|$, $p=\gamma/s=1/\mathcal M(a,1)$ and $D_{\rm T}=2a-Q_\gamma$ as in \Cref{o:A:lem:phase}. Then \eqref{eq:teardrop-scaled-area} and \eqref{eq:teardrop-phase-bounds} give
\begin{equation}\label{eq:teardrop-comparison-area}
 \Tarea=\frac{1+2a}{4s}+\frac{ps}{2-a}
 +\frac{3a^2}{2s(2-a)(2+a-D_{\rm T})},\qquad
 \frac{3a^2(p-a)}{4s^2}\le D_{\rm T}\le\frac{3a^2p}{4+a}.
\end{equation}
At $\theta_+$ we have $q(2+a)=1$ and $s^2(4-a^2)=3a^2$. Thus the last term of $\Tarea/s$ is $1/(2(1-qD_{\rm T}))$. Subtract the floor bound and separate the two contributions from the circular time and the change of phase,
\[
 \frac{\Tarea(\theta_+)}s-\frac2a
 =\frac{p-3q}{2-a}
  +\frac12\left(\frac{qD_{\rm T}}{1-qD_{\rm T}}-\frac d3\right).
\]
The mean speed bound \eqref{eq:time-chord} gives $p\ge3/(2+a)=3q$. Hence $D_{\rm T}\ge(2-a)/4$ and $qD_{\rm T}\ge d/2$. The change of phase alone leaves room for a quadratic excess. Indeed $1-5d+3d^2=4e^4$, so
\begin{equation}\label{eq:area-excess-room}
 \frac{\Tarea(\theta_+)}s-\frac2a
 \ge\frac12\left(\frac d{2-d}-\frac d3\right)
 =\frac{d^2}2+\frac{2de^4}{3(2-d)}>\frac{d^2}2 .
\end{equation}
It therefore suffices to put both bounds for $\Garea_3(\theta_+)/s$ from \eqref{eq:three-area-at-bound} strictly between $2/a$ and $2/a+d^2/2$.

\emph{Area under the incoming circle.}
At $u_0$ the gap starts at height $a$ and closes with speed $a/s$, since $Q(u_0)=a^2$. Its initial speed is $(\mathsf b-du_0)/s=(1+e)a/s$, so $J_3(u_0)=R(1+e)$ by \eqref{eq:three-time-average}. Also $\sin(\theta_+/2)=s/a$. Put $w=W(u_0)$ and $h=\theta_+/2-\phi(\theta_+,u_0)$. Here $h$ is the angle left at the trial speed, not the matched value in \eqref{eq:three-switch-span}, so $D=h-sJ_3(u_0)$. Also $\theta_+/(4s)=R(q)/(2a)$ by \eqref{eq:time-mean-arcs}, and the integral in \eqref{eq:area-three-trial} is $(\mathsf bJ_3(u_0)-a)/d$. Using $2d=s^2$ we obtain, for either slope $m=m(u_0)$ or $m=m(2)$,
\[
 \frac{A_0+mD}s=\frac w3+\frac{mh}s-\frac a{s^2}
 +\frac{R(q)}{2a}
 +\left(\frac{\mathsf b}{s^2}-m\right)R(1+e).
\]
We can absorb the initial speed $w$ into the area swept by the radius. On the arc of \eqref{eq:projected-speeds} let $x(y)=\sqrt{\rho^2-y^2}/s$ be the horizontal coordinate in units of $s$. The endpoint values are
\[
 x(1/2)=w,\quad x(-v)=X=\frac{11-\sqrt3}4,\qquad v=\frac{9\sqrt3-13}4 .
\]
Since $h=\int_{-v}^{1/2}\dd y/(sx(y))$, integration by parts gives the sector area plus the two endpoint triangles,
\[
 2\int_{-v}^{1/2} x(y)\dd y=\frac w2+vX+\frac{\rho^2h}s .
\]
Thus the boundary term $w/3$ cancels at precisely the marginal area $m(u_0)=2\rho^2/3$. Increasing the slope to $m(2)$ adds $2s^2/3$ to the slope and hence $2sh/3$ to the scaled area. Write $L=v+1/2$ for the vertical span and a bar for the uniform average over it. With $m_i=m(u_0)+2is^2/3$, $i=0,1$, we get
\[
 \frac w3+\frac{m_i h}s
 =\frac{4L}3\,\overline{\left(x+\frac{i}{2x}\right)}-\frac{2vX}3 .
\]

\emph{The spread of the projection.}
The mean square of $x$ controls both averages. Put $\mu=\overline x$, $Y=x(0)$ and
\[
 E=\overline{x^2}=\frac{\rho^2-(v^2-v/2+1/4)/3}{s^2}.
\]
We need a lower bound for $\overline x$ and an upper bound for $\overline{x+1/(2x)}$. Both follow from concavity as functions of $x^2$, using a chord for the first and a tangent for the second.

We want to replace the two averages by expressions in $\sqrt3$, so that the final area differences can be compared exactly. Measure the gain over the minimum $X$ in units of the relative speed change $e$ of the gap. We claim that one such unit is a lower bound for the gain in the mean. Put $Z_0=X+e$. Substituting $a^2=4e$ and $s^2=2u_0e$ in the second moment gives
\[
 \frac{E-Z_0^2}{e^2}=\frac{35u_0}{18}-\frac52>\frac12,\qquad
 E+1=Z_0(3-e)-\frac{u_0e^2}{18}.
\]
Since $v>1/2$, we have $X\le x\le Y$. The chord of the square root gives
\[
 \mu-X\ge\frac{E-X^2}{Y+X}>e .
\]
Indeed the first identity for $E$ gives $E-X^2>e(2X+3e/2)$, while
\[
 Y-X=\frac{v^2}{s^2(Y+X)}\le\frac{v^2}{2Xs^2}<\frac{3e}{2},
 \qquad 3eXs^2-v^2=e^2(14\sqrt3-47/2)>0.
\]
Thus $\mu>Z_0$. The second identity gives the upper estimate. Indeed $\sqrt z+1/(2\sqrt z)$ is concave for $z\ge X^2>3/2$. By Jensen and $\sqrt E\ge\mu>Z_0$,
\[
 \overline{\left(x+\frac1{2x}\right)}
 \le\sqrt E+\frac1{2\sqrt E}
 \le\frac12\left(Z_0+\frac{E+1}{Z_0}\right)
 <\frac{X+3}2=:Z_1 .
\]

Both remaining times have positive coefficients. Indeed $s^2=2d$ and $4d^2+12d=3$ give $\mathsf b/s^2-m(u)=4Q(u)/3$ for every $u$, and $Q(u_0)=a^2>0$, $Q(2)=1-3d>0$. For the hyperbolic time use the mean speed bound in \eqref{eq:time-chord} and the upper estimate in \eqref{eq:opposite-times},
\[
 J_0:=\frac3{3+e}\le R(1+e)\le R_1(1+e)=:J_1 .
\]
For the circular time use \Cref{cor:endpoint-time}. Thus with
\[
 B_i=\frac{4LZ_i-2vX}3-\frac a{s^2}
 +\frac{R_{1-i}(q)}{2a}
 +\left(\frac{\mathsf b}{s^2}-m_i\right)J_i
\]
we have $B_0\le(A_0+m_0D)/s$ and $(A_0+m_1D)/s\le B_1$. The two estimates fit between the floor and the quadratic excess in \eqref{eq:area-excess-room}. Indeed $q+e=1/2$ and $u_0^2=3$ give
\[
 B_0-\frac2a=\frac{4(1+3u_0)e^5}{3(3+e)},\qquad
 \frac2a+\frac{d^2}2-B_1=\frac{(244-u_0)e^3}{207}.
\]
Both remainders are positive.

\emph{The teardrop at the smaller angle.}
It remains to bound $\Tarea(3\pi/4)$. By \Cref{o:A:lem:sT} the scaled area $s\Tarea$ increases. An upper bound at $\theta_+$ will therefore give the desired comparison at $3\pi/4$ and also bound the area at the crossing. At $\theta_+$ use $(1+a)p\le2$ and $D_{\rm T}\le a(1+2a)/(3+2a)$ from \Cref{o:A:lem:phase}. Since $a^2+2a=2$ there,
\[
 \frac{\Tarea(3\pi/4)}{\sqrt2}<\sin\theta_+\,\Tarea(\theta_+)
 \le\frac{14+\sqrt3}{12}<\sqrt[4]3 .
\]
The last strict inequality follows from $144\sqrt3-(14+\sqrt3)^2=4e^2(16\sqrt3-1)$. Thus $\Tarea(3\pi/4)<\sqrt{2\sqrt3}$ and $\Tarea(\theta_+)<2$ since $\sin\theta_+>2/3$. This proves \eqref{eq:three-area-at-bound}.

\end{proof}

\begin{proof}[Proof of \Cref{o:A:thm:compare}(b)]
By \Cref{o:A:lem:G3prime,o:A:lem:Tprime}, $\Garea_3-\Tarea$ decreases strictly. Both $3\pi/4$ and $\theta_+$ lie in $I_3$. Since $\Garea_3$ decreases, \eqref{eq:three-area-at-bound} gives $\Garea_3(3\pi/4)>\Garea_3(\theta_+)>\sqrt{2\sqrt3}>\Tarea(3\pi/4)$ and $\Garea_3(\theta_+)<\Tarea(\theta_+)$. Thus the difference has exactly one zero $\theta_c$, and it lies between these two angles. Since $\theta_2<3\pi/4$ and $\theta_+<\theta_3$, we have $\Garea(\theta_c)=\Garea_3(\theta_c)$. Monotonicity of the two areas, and of the sine on obtuse angles, gives the bounds used below,
\begin{equation}\label{eq:three-structural-bracket}
\begin{gathered}
 3\pi/4<\theta_c<\theta_+,\qquad
 \sqrt{2\sqrt3}<M_0=\Garea_3(\theta_c)=\Tarea(\theta_c)<2,\\
 \sin\theta_c>\sin\theta_+=\sqrt{2\sqrt3-3}>2/3 .
\end{gathered}
\end{equation}
\end{proof}

\chapter{Matching the Five Phases}\label{ch:match-five}
We now prove \Cref{o:A:thm:fam5} and the five-phase part of \Cref{o:A:thm:compare}. The three-phase problem had one unknown switch time. Here the first tail can leave the wall before or after the midpoint. We must find this second switch and show that the two possible orders never give competing solutions.

\section{Five phases at prescribed lengths}\label{o:A:sec:fam5proof}

Moving a cut changes both the contact points and the arms that determine them. We first hold the lengths of the contact intervals fixed. The two matching moments then give a linear system for the initial arm values. From these values we recover the angle $\Phi$ at which the first phase ends. We still have to check that the intervals fit into the turn and that the arms join.

The two phase orders differ in how the arms join. In the Gerver order we match one arm to the reflection of the other. In the obtuse order we measure the time the two arms need to reach equality. At $\psi=\theta/2$ the first tail ends just as the second begins. Both tests then ask for equality of the arms at the midpoint. Comparing velocities will show that the switch occurs only once and that the length $L=\theta-\psi-\varphi$ decreases along the Gerver branch from its right-angle value.

Here is how the two tests fit together. After solving the moments we compute how the arms respond to changes in the angle and the cuts (\Cref{sec:five-variations}). We then find the length $M$ at which the tails meet at the midpoint and compare the arm values there (\Cref{sec:five-interface}). The sign of their difference decides which junction to use. In \Cref{sec:five-count} we count the solutions on either side of $M$ and show how they join. Finally \Cref{sec:five-valid} checks that the resulting curves bound moving sofas.

As in the three-phase problem, measure the angle by $\mathsf a=|c|$. The exponential rate of the arm equations gives a second convenient coordinate $\mathsf k$ for differentiation. Put
\[
 {\mathsf a}=|c|,\quad {\mathsf k}=-k={\mathsf a}/s,\quad r=1/s=\sqrt{1+{\mathsf k}^2},\quad
 H_*=\theta/2,\quad \eta=\theta-\pi/2=\arcsin {\mathsf a} .
\]
We work on $[\pi/2,\theta_2]$ and put $H_{\max}=\theta_2/2$. The time comparison \eqref{eq:three-switch-bracket} gives the bounds used throughout,
\begin{equation}\label{eq:five-angle-range}
 \mathsf a<1/\sqrt8,\qquad s^2>7/8,\qquad\mathsf k<1/\sqrt7,\qquad
 H_{\max}<\tfrac12\Theta(1/\sqrt8)<1 .
\end{equation}
For the last inequality use $\Theta(1/\sqrt8)=\pi/2+\arctan(1/\sqrt7)$. Quotients involving ${\mathsf k}$ or ${\mathsf a}$ at zero are read by continuity.

\subsection{Eliminating the matching equations}
\begin{figure}[tbp]
\centering
\begin{tikzpicture}[x=.99cm,y=1cm,font=\small]
\foreach \row/\a/\b/\m/\name in {0/3/7/3/{Gerver order},-2.17/7/3/3/{Obtuse order}}{
 \begin{scope}[shift={(0,\row)}]
 \node[anchor=east] at (-.58,0) {\name};
 \draw[line width=4pt,black!17] (0,0)--(10,0);
 \draw[line width=4pt,blue!45] (0,0)--(3,0) (7,0)--(10,0);
 \draw (0,0)--(10,0);
 \foreach \xx/\lab in {0/\varphi,\a/\psi,5/H_*,\b/\theta-\psi,10/\theta-\varphi}
   \draw (\xx,.1)--(\xx,-.1) node[below] {$\lab$};
 \draw[decorate,decoration={brace,amplitude=3pt}] (0,.18)--(\b,.18) node[midway,above=3pt] {$L$};
 \draw[decorate,decoration={brace,mirror,amplitude=3pt}] (0,-.67)--(\m,-.67) node[midway,below=3pt] {$d$};
 \end{scope}}
\end{tikzpicture}
\caption{The core in the original time coordinate $t$. Blue marks contact with exactly one tail. In the gray interval neither tail touches in the Gerver order and both touch in the obtuse order. When the gray interval closes up, $L=d=H_*-\varphi$.}
\label{fig:cut-lengths}
\end{figure}
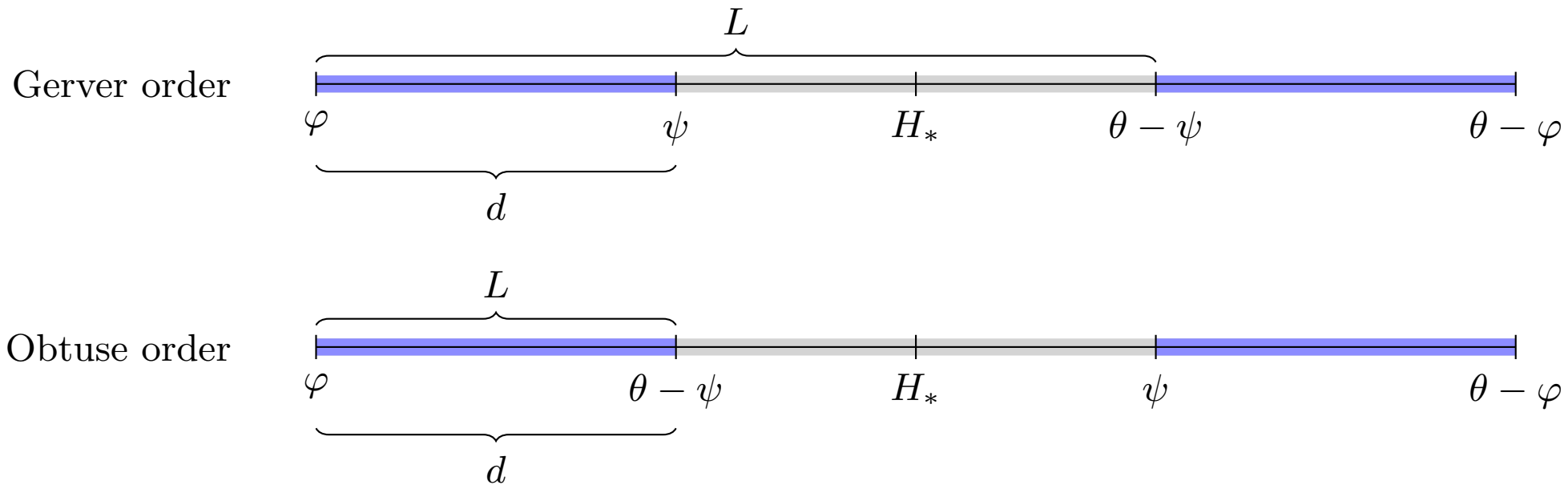

Measure time from the first core contact by $x=t-\varphi$. The second tail begins at $t=\theta-\psi$, or $x=L$. The first tail stays in contact throughout the first $d=\min(\psi-\varphi,L)$ units of this interval. The middle interval is bounded by the two tail switches (\Cref{fig:cut-lengths}). In the Gerver order it is the last part of $[0,L]$, of length $L-d$. In the obtuse order $d=L$ and the middle interval starts at $L$.

On $[0,L]$ propagate the two arms from $u=F(\varphi)$ and $v=G(\varphi)$ by
\[
 X'=r-{\mathsf k}X,\qquad {Y}'={\mathsf k}{Y}-r\mathsf H,\qquad
 \mathsf H(x)=
 \begin{cases}(1+X(x))/2& x<d,\\1&x>d.\end{cases}
\]
We use lower case for the initial values $(u,v)$ and upper case for the final values $(U,V)=(X(L),Y(L))$. In the moment equations we use $\mathsf p=su$ and $z=-Y'$. For the obtuse type $d=L$. For the Gerver type the junction is ${Y}(d)=U$, and
\[
 {Y}(x)-X(d+L-x)=e^{{\mathsf k}(x-d)}[{Y}(d)-U]\qquad(d\le x\le L)
\]
by the two differential equations. Thus the continued ${Y}$ agrees with the reflected arm at a match. This lets us use the same differential equations for both orders even away from a match. Indeed, replacing the reflected arm by the continued arm changes each moment in \eqref{o:A:eq:RI} by a smooth multiple of $Y(d)-U$. At a solution the corresponding change in the Jacobian simply adds a multiple of the junction row to each moment row, so the rank is unchanged.

Let $R,I$ be the cosine and sine residuals of \eqref{o:A:eq:RI}, with the continued arm and the right sides subtracted. Integrating by parts, first in $I=0$ and then in $R=0$, gives
\begin{equation}\label{o:A:eq:linmatch}
\begin{gathered}
 v-1=\int_0^L W_L z,\qquad {\mathsf p}=\int_0^L K_L z,\\
 W_L(x)=\frac{\cos x-\cos L}{1-\cos L},\qquad
 K_L(x)=\sin x-(1-\cos x)\cot(L/2).
\end{gathered}
\end{equation}
Both weights are positive on $(0,L)$. The second is symmetric about $L/2$, with integral $k_L=2-L\cot(L/2)$ and maximum $\tan(L/4)$. Both kernels admit comparisons with their limiting quadratic profiles as $L$ tends to zero. For $0\le y\le1$,
\begin{equation}\label{eq:five-kernel-minorants}
 Ly(1-y)\le K_L(Ly)\le\frac{Ly(1-y)}{1-L^2/24},\qquad
 1-W_L(Ly)=\frac{\sin^2(Ly/2)}{\sin^2(L/2)}\ge y^2 .
\end{equation}
Indeed $2/K_L(x)=\cot(x/2)+\cot((L-x)/2)$ and $\cot t\le1/t$. The reverse bound follows by writing $K_L(x)=2\sin(x/2)\sin((L-x)/2)/\sin(L/2)$ and using $\sin(L/2)/(L/2)\ge1-L^2/24$. The last comparison is concavity of the sine.

Thus both initial values are determined by the rate of decrease $z$ of the reflected arm. In measuring $v-1$ we give most weight to the start of the interval, in measuring $su$ to the middle.

The moment equations are linear in $u,v$. Substitution in \eqref{o:A:eq:phaseI} gives the remaining two equations for the phase angle $\Phi$ and $\lambda$,
\begin{equation}\label{o:A:eq:phiPhase}
\begin{gathered}
 A=\tfrac12+{\mathsf a}+{\mathsf p}/r,\qquad B=(1+v)/r-{\mathsf a}{\mathsf p},\\
 A\cos\Phi-B\sin\Phi=\tfrac12,\qquad s\lambda=A\sin\Phi+B\cos\Phi .
\end{gathered}
\end{equation}
We take $0\le\Phi<\pi/2$. At the solutions below, $A\ge1/2$, $B>0$, so
\[
 s\lambda=\sqrt{A^2+B^2-1/4},\qquad
 \tan(\Phi/2)=\frac{A-1/2}{B+s\lambda}.
\]
In particular these are analytic coordinates in place of $u,v$ since the affine map to $A,B$ is invertible and $s\lambda>0$. Conversely any solution with $0<\varphi<\theta/2$ must have $\varphi=\Phi$ when $B>0$, since the first projection decreases strictly up to $\pi/2$.

\subsection{The two endpoint responses}
Changing a cut changes the forcing in the arm equation. To track its effect on the moments, we first ask how a change at a single time affects the two endpoints. The sine moment fixes the initial value, leaving the cosine moment as the second constraint. This calculation requires no sign assumption on the arms. We allow $0<L\le\theta_2$ and $0\le d\le\min(L,H_{\max})$, covering the whole phase triangle and the auxiliary lengths below. Write $\langle\cdot\rangle_{\mathsf k}$ for the mean with weight $e^{{\mathsf k}x}\sin x$ on $[0,L]$.
For $y'={\mathsf k}y+f_*$ with $\int_0^Ly\sin x\dd x=0$, put $J_f(x)=\int_0^xe^{-{\mathsf k}t}f_*(t)\dd t$. Then
$y=e^{{\mathsf k}x}(J_f-\langle J_f\rangle_{\mathsf k})$.

A unit impulse at $t$ produces a step of height $e^{-\mathsf k t}$ in $J_f$. The responses of $y(L)$ and $-y(0)$ are therefore
\[
 P^{\mathsf k}(t)=e^{\mathsf k(L-t)}\langle\mathbf1_{x<t}\rangle_{\mathsf k},
 \qquad W^{\mathsf k}(t)=e^{-\mathsf k t}\langle\mathbf1_{x>t}\rangle_{\mathsf k}.
\]
Integration by parts gives $\int y\cos x=y(L)\sin L-\int f_*\sin x$, since the sine moment vanishes. Thus the negative cosine moment has response
\[
 K^{\mathsf k}(t)=\sin t-\sin L\,P^{\mathsf k}(t),\qquad
 \int_0^Ly\cos x\dd x=-\int_0^L K^{\mathsf k}(t)f_*(t)\dd t .
\]
In particular, if the forcing is a signed measure $\mu$, the three quantities we need are
\[
 \left(y(L),-y(0),-\int_0^L y(x)\cos x\dd x\right)
 =\int_{[0,L]}(P^{\mathsf k},W^{\mathsf k},K^{\mathsf k})\dd\mu .
\]
At an endpoint take the limit as the impulse approaches from inside. Thus an impulse at $L$ changes only $y(L)$, a fact we will use when the two cuts coincide.

To compare the endpoint responses for different angles, we express them as averages of translates of the same sine divided by the original sine. Extend $\sigma(x)=\sin x$ on $[0,L]$ by zero outside. Translating the numerator in each mean gives
\[
 P^{\mathsf k}(t)=\left\langle\frac{\sigma(x+t-L)}{\sin x}\right\rangle_{\mathsf k},
 \qquad W^{\mathsf k}(t)=\left\langle\frac{\sigma(x+t)}{\sin x}\right\rangle_{\mathsf k}.
\]
On its nonzero interval each ratio has the form $\cos b+\cot x\sin b$, with $b=t-L$ for the first and $b=t$ for the second. Thus the first ratio increases to $\sin t/\sin L$ and the second decreases to zero. Tilting the weight toward larger $x$ consequently increases $P^{\mathsf k}$ and decreases $W^{\mathsf k}$ and $K^{\mathsf k}$. Comparing with zero tilt gives, for $0<t<L$,
\[
 P^{\mathsf k}(t)\ge1-W_L(t),\qquad
 e^{-\mathsf k t} W_L(t)\le W^{\mathsf k}(t)\le W_L(t),\qquad
 0<K^{\mathsf k}(t)\le K_L(t).
\]
Here the lower bound on $W^{\mathsf k}$ follows by tilting the indicator $\mathbf1_{x>t}$ itself. On the shorter intervals $L\le H_{\max}$ we also have $\sin L\le s$ by \eqref{eq:five-angle-range}, so the two responses satisfy a joint bound
\begin{equation}\label{eq:five-response-sum}
 P^{\mathsf k}(t)+rK^{\mathsf k}(t)
 \le P^{\mathsf k}(t)+\frac{K^{\mathsf k}(t)}{\sin L}
 =\frac{\sin t}{\sin L}\le1 .
\end{equation}

\begin{lemma}[The arms at prescribed lengths]\label{lem:five-global}
For $0<L\le\theta_2$ and $0\le d\le\min(L,H_{\max})$ the moment equations determine $u,v$ uniquely, with a nonsingular coefficient matrix. We have $u>0$, $v>1>V$ and $Y(x)\ge V$.
\end{lemma}
\begin{proof}
Apply the cosine moment formula to $y=Y-1$ with forcing $-r(\mathsf H-\mathsf a)$. Then $R=0$ becomes
\begin{equation}\label{o:A:eq:global-p}
 \mathsf p=r\int_0^L K^{\mathsf k}(t)(\mathsf H(t)-\mathsf a)\,dt,\qquad
 X(x)=ue^{-{\mathsf k}x}+\frac{1-e^{-{\mathsf k}x}}{\mathsf a}.
\end{equation}
The right side is affine in $\mathsf p$, positive at zero and of slope
\[
 1-D_*:=\tfrac12r^2\int_0^d K^{\mathsf k}(t)e^{-{\mathsf k}t}\,dt
 \le\frac{d\tan(L/4)}{2s^2}<1 ,
\]
since $d<1$, $L<\pi$ and $2s^2>1$. This proves nonsingularity and gives a bounded continuous solution with $u>0$ for every positive length. Now $\mathsf H>\mathsf a$, so $J_f$ decreases strictly and $v>1>V$. Moreover $Y\ge V$ since the equation forces $Y$ to decrease wherever $Y\le1$.

\end{proof}

\subsection{Bounds on the matching interval}
We work up to the largest half-angle in our range, so the estimates include the entire diagonal $d=L$ of the phase triangle. The wider range in \Cref{lem:five-global} will let us exclude additional solutions outside this interval.

\begin{lemma}[Bounds before imposing the junction]\label{lem:five-bounds}
For $0<L\le H_{\max}$ and $0\le d\le L$ we have
\begin{equation}\label{o:A:eq:unifbounds}
\begin{gathered}
 0<\mathsf p\le u\le\frac{k_L}{1+\mathsf a}<\frac16,\qquad
 1<v<\frac53,\qquad \frac23<V<1,\qquad X'>0,\quad {Y}'<0,\\
 2\le\lambda<\tfrac{11}4,\qquad
 \tfrac4{11}(\mathsf k+\mathsf p)\le\sin\Phi\le\Phi
 \le\tfrac12(\mathsf k+\mathsf p)<\tfrac14,\qquad H_*-\Phi<\tfrac56 .
\end{gathered}
\end{equation}
The derivative signs include both sides of a cut.
\end{lemma}
\begin{proof}
When there is no tail contact we have $\mathsf H\equiv1$. A tail replaces one by $(1+X)/2$ up to the cut. This may exceed one near the cut, so we need an estimate on the average of $X$ for each weight. The three weights are $K_L,W_L,1-W_L$, since $1-V=\int_0^L(1-W_L)z$. The mass $m_L$ of this last weight will bound the final deficit $1-V$. To keep $V$ above $2/3$ we will need the upper bound on $m_L$ in
\begin{equation}\label{o:A:eq:meanweight}
 m_L=\int_0^L(1-W_L)=\frac{L-\sin L}{1-\cos L},\qquad
 \frac L3\le m_L<\frac13,\qquad \frac{L^2}6\le k_L\le\frac{Lm_L}2 .
\end{equation}
Indeed integration gives, with the normalized sine $f_y$ of \Cref{lem:normalized-sine},
\[
 \frac{m_L}L=\int_0^1 f_{L/2}(t)^2\dd t,\qquad
 \frac{k_L}{L^2}=\frac12\int_0^1t f_{L/2}(t)\dd t .
\]
Since $f_{L/2}(t)\ge t$, only the upper bound on $m_L$ needs proof. This mass measures the excess of the arc over its projection. With $z=\cos L$, the upper time bound $R_0$ of \Cref{cor:endpoint-time} gives
\[
 3m_L=3\sin L\,\frac{L/\sin L-1}{1-z}
 \le \tan(L/2)\,\frac{7+3z}{4+z}<1 .
\]
For the last inequality square and clear denominators. We need
\[
 (1+z)(4+z)^2-(1-z)(7+3z)^2
 =10z^3+42z^2+31z-33>0 .
\]
This polynomial increases for $z>0$. At the limiting half-angle $z=\sqrt{(1-a)/2}$ with $a=1/\sqrt8$, it equals $(36-5a)z-(12+21a)>0$, by squaring and using $a^2=1/8$. In particular $k_L<1/6$.

\emph{Weighted comparison.} First, for any of the three weights $q$ and $0<h\le L$,
\begin{equation}\label{eq:five-weight-centroid}
 \frac{\int_0^h xq(x)\dd x}{\int_0^h q(x)\dd x}\le\frac{3h}4 .
\end{equation}
Indeed $q(x)/x^2$ decreases, so the mean is at most that for $x^2$. This follows from the decrease of $W_L$, the concavity of $K_L$ with $K_L(0)=0$, and the decrease of $\sin(x/2)/x$. For $0\le u\le u_*:=k_L/(1+\mathsf a)$ and $d>0$, the mean of $X(x)\le u+x/s$ up to the cut is therefore at most $u_*+3L/(4s)<1$. Thus $\int q\mathsf H\le\int q$ even if $X$ exceeds one near the cut. For $d=0$ equality is automatic.

Second, prescribe any $u\ge0$ and choose $v$ by the sine moment alone. Then $Y-1$ changes sign once, from positive to negative, by the centered primitive above. For $q=K_L,W_L$ the ratio $q(x)/\sin x$ decreases, so $\int qY\ge\int q$. Indeed one can subtract the value of $q/\sin x$ at the sign change before integrating against $(Y-1)\sin x$.

The two comparisons act in the same direction in $sz=\mathsf H-\mathsf a Y$. At the trial value $u_*$ they give
\[
 s\int_0^L K_L z=\int_0^L K_L(\mathsf H-\mathsf a Y)
 \le(1-\mathsf a)k_L=s^2u_* .
\]
The map $\mathsf p\mapsto\int K_L z$ is precisely the affine right side of \eqref{o:A:eq:global-p}, of slope less than one. Its fixed point therefore has $u\le u_*$. Applying the comparison to the other two moments, using $Y\ge V$ for the last, gives
\[
 v-1\le\frac{1-\mathsf a}{s}(L-m_L)\le\frac{2L}3,\qquad
 1-V\le\frac{1-\mathsf a}{s-\mathsf a m_L}m_L\le m_L .
\]
Here $1-s=\mathsf a^2/(1+s)\le\mathsf a(1-m_L)$. Now $X$ increases since $\mathsf a u<1$.

To see that the reflected arm decreases, retain the difference of the two moments. The weight $W_L-K_L$ is nonnegative and decreasing, since
\[
 \frac{K_L(x)}{W_L(x)}
 =\frac{2\sin(L/2)\sin(x/2)}{\sin((L+x)/2)}
\]
increases from zero to $\tan(L/2)<1$. Both observations therefore apply to this weight as well. With $p_0=(1-\mathsf a)/s$ they give
\[
 v-1-\mathsf p=\int_0^L(W_L-K_L)z
 \le p_0(L-m_L-k_L)\le p_0(2L/3-L^2/6)\le p_0/2.
\]
Now $p_0=s/(1+\mathsf a)\le1/(1+\mathsf a)$ and $2\mathsf a(1+\mathsf a)<1$. Hence $\mathsf a(2+p_0)<1$ and
\[
 2\mathsf a v\le\mathsf a(2+p_0)+2\mathsf a\mathsf p<1+u .
\]
Since $X$ increases and $u<1$, we have $\mathsf H\ge(1+u)/2$ on both pieces. The differential equation therefore keeps $Y$ strictly decreasing.

\emph{Recovery of the angle.}
Since $Y$ decreases, $R=0$ gives $\mathsf p\le(v-1)\sin L$. Thus $B-2s=s(v-1)-\mathsf a\mathsf p\ge0$ and $s\lambda\ge B\ge2s$. Put $C=\mathsf a+s\mathsf p$. The phase equations give
\[
 \tan(\Phi/2)=\frac C{B+s\lambda}\le\frac C{4s},
 \qquad s\lambda=B+(A+1/2)\tan(\Phi/2).
\]
The squared length of the phase vector in \eqref{o:A:eq:phiPhase} gives an identity we shall also use for the variation.
\begin{equation}\label{eq:five-phase-speed}
 \lambda^2=(1+v)^2+\frac{\mathsf a}{1-\mathsf a}+(1-2\mathsf a v)u+u^2 .
\end{equation}
Since $1+u-2\mathsf a v>0$, we have $\lambda\ge1+v$. For the upper bound keep the contribution of the initial arm $u$ separate. With $p_0=\sqrt{(1-\mathsf a)/(1+\mathsf a)}$ and $v-1\le2Lp_0/3$ we have
\[
 (1+v)^2+\frac{\mathsf a}{1-\mathsf a}
 \le(2+2p_0/3)^2+(p_0^{-2}-1)/2\le(8/3)^2 .
\]
Indeed the middle expression is convex on $[2/3,1]$ and takes its larger endpoint value at one. Therefore
\[
 \lambda^2\le(8/3)^2+u(1+u)<(11/4)^2,\qquad
 \lambda\le8/3+\mathsf p
\]
since $\mathsf p=su$ and $1+u<16s/3$.
Now $C=\sin\Phi\big(B+A\tan(\Phi/2)\big)\le s\lambda\sin\Phi$. Together with the half-angle bound this gives the two estimates for $\Phi$, since $\mathsf k+\mathsf p\le\mathsf k+p_0/6=(5\mathsf k+r)/6<1/2$. The ratio $(\mathsf k+\mathsf p)/(8/3+\mathsf p)$ increases in $\mathsf p$. Hence, using $\eta=\arctan\mathsf k\le\mathsf k$,
\begin{equation}\label{eq:five-phase-angle}
 \sin\Phi\ge\frac{\mathsf k+\mathsf p}{8/3+\mathsf p}\ge\frac38\mathsf k,\qquad
 H_*-\Phi\le\pi/4+\mathsf k/8<5/6 .
\end{equation}

\end{proof}

\section{How the arms respond to a change of cuts}\label{sec:five-variations}
We have solved the moments for each prescribed $(L,d)$. To follow an actual solution as the hallway angle varies, we must also let the cuts move. We separate these effects by varying one parameter at a time. The endpoint responses computed above give the changes in the arms, and \eqref{o:A:eq:phiPhase} converts those changes into a change of phase.

Throughout this section $0<L\le H_{\max}$ and $0\le d\le L$. All endpoint derivatives are one-sided. The moments and their solution are analytic in the parameters for $L>0$ by splitting the integrals at $d$ and applying \Cref{lem:five-global}.

\subsection{The angle at fixed lengths}
A dot denotes $\partial_{\mathsf k}$ at fixed $L,d$.

\begin{lemma}[Variation with the angle]\label{lem:five-dot}
At fixed lengths the two initial moments decrease with the angle and the final height increases. More precisely,
\begin{equation}\label{o:A:eq:comp}
 \dot {\mathsf p}<0,\qquad \dot v<0,\qquad \dot V>0 .
\end{equation}
\end{lemma}
\begin{proof}
We first vary the angle with $\mathsf p$ fixed. If the resulting forcing in the equation for $\dot Y$ is positive, the cosine moment will force $\mathsf p$ to decrease, reinforcing that change. The sine moment will then give opposite signs at the two ends. Write $\mathsf P=sX$, $j(x)=\int_0^xe^{-{\mathsf k}(x-t)}\mathsf P(t)\dd t$. Then
$\mathsf P'=1-{\mathsf k}\mathsf P$, $\dot{\mathsf P}=e^{-{\mathsf k}x}\dot {\mathsf p}-j$. The forcing for $y=\dot {Y}$ is
\[
 f_*=\mathsf R-\tfrac12r^2e^{-{\mathsf k}x}\dot {\mathsf p}\,\mathbf1_{x<d},\qquad
 \mathsf R=\begin{cases}{Y}-{\mathsf a}/2-{\mathsf k}\mathsf P+r^2j/2&x<d,\\{Y}-{\mathsf a}&x>d.\end{cases}
\]
Since $\dot {\mathsf p}=\int_0^L\dot {Y}\cos x\dd x$, we obtain
\[
 -\dot {\mathsf p}=\frac{\int_0^L K^{\mathsf k}\mathsf R}{D_*},\qquad
 1-D_*\le\tfrac12r^2 k_L<1/10 .
\]
Using $X$ as the variable of integration gives
\begin{equation}\label{eq:five-chord-moment}
 r^2j(x)=(1-\mathsf a X(x))\int_u^{X(x)}
                 \frac{t\,\dd t}{(1-\mathsf a t)^2}
 \ge\frac{X(x)^2-u^2}{2(1-\mathsf a u)} .
\end{equation}
The last step is Chebyshev's inequality for the two increasing factors $t$ and $(1-\mathsf a t)^{-2}$. Hence before the cut
\[
 \mathsf a X-r^2j/2\le\mathsf a X-(X-u)^2/4
 \le\mathsf a(u+\mathsf a)\le\mathsf a/2
\]
by $u\le k_L/(1+\mathsf a)$. Thus $\mathsf R\ge Y-\mathsf a$ on both pieces, with equality after the cut. Since $Y\ge V>2/3$, the response formula gives $\dot{\mathsf p}<0$ and hence $f_*\ge\mathsf R>0$. The strict increase of $J_f$ gives $\dot v<0<\dot V$, proving \eqref{o:A:eq:comp}.

\end{proof}

\subsection{The cut at fixed angle and length}
\begin{lemma}[Variation with the cut]\label{lem:five-cut}
At fixed $\theta,L$, $d+2\Phi$ increases with strictly positive derivative. At $d=L$ the derivatives $u_d,v_d,\Phi_d$ vanish.
\end{lemma}
\begin{proof}
Moving $d$ changes the forcing by a point mass and also changes the initial value of $X$. The full forcing for $Y_d$ and its cosine moment satisfy
\[
 2s\,\dd\mu_d=(1-X(d))\delta_d-u_de^{-\mathsf k x}\mathbf1_{x<d}\dd x,
 \qquad -\mathsf p_d=\frac{(1-X(d))K^{\mathsf k}(d)}{2sD_*}.
\]
Since $D_*>0$, both terms of $\mu_d$ have the same sign. In particular $u_d$ and $v_d$ have the same weak sign, opposite to $V_d$. Write $J=\int|\dd\mu_d|$. Applying \eqref{eq:five-response-sum} to this single variation gives
\begin{equation}\label{eq:five-cut-response}
 |V_d|+|u_d|\le J,\qquad |v_d|\le J,\qquad J\le s|1-X(d)|.
\end{equation}
For the last bound, the triangle under the concave graph of $K_L$ gives $\max K_L\le2k_L/L\le m_L$. Thus $s|u_d|\le m_L J$, and
\[
 2sJ\le |1-X(d)|+d|u_d|\le |1-X(d)|+dm_LJ/s .
\]
This suffices since $2s^2-dm_L>1$. In particular $J<1$ since $0<X(d)\le u+L/s<2$. At $d=L$ the impulse changes only the final value. Indeed $K^{\mathsf k}(L)=0$ gives $\mathsf p_d=su_d=0$, so only the point mass remains and
\[
 v_d=0,\qquad V_d=\frac{1-X(L)}{2s}.
\] At fixed angle, differentiation of \eqref{o:A:eq:phiPhase} gives
\[
 \Phi_\nu=\frac{\sin(\theta-\Phi)u_\nu-\sin\Phi\,v_\nu}{\lambda}.
\]
For the cut the two terms oppose each other. Hence $\lambda|\Phi_d|\le J<1\le\lambda/2$, so $d+2\Phi$ increases strictly.

\end{proof}

\subsection{Length along the diagonal}
On $d=L$ the whole interval has the same contact pattern. Increasing its length separates the final values monotonically. We will also need a bound on how much the initial values can move.

\begin{lemma}[Variation with the length]\label{lem:five-length}
Along $d=L$ at fixed angle, $U_L>0>V_L$, $u_L,v_L>0$ and $\Phi_L>-1/2$.
\end{lemma}
\begin{proof}
Write $\mathsf B(x)=(2s)^{-1}\int_0^x e^{-2{\mathsf k}t}\dd t$. Vary $L$ at fixed angle along the diagonal $d=L$. Use $u_L,v_L$ for total derivatives and $\mathsf g(x)$ for the variation of $Y(x)$ at fixed $x$. The cut derivatives of the initial data vanish at $d=L$. Differentiating the two moments and eliminating the endpoint term gives
\begin{equation}\label{o:A:eq:sl}
 su_L=\int_0^L\mathsf g(x)\frac{\sin(L-x)}{\sin L}\dd x,\qquad
 1-V=\int_0^L\mathsf g(x)\frac{\sin x}{\sin L}\dd x .
\end{equation}
Both weights are positive. For $x<L$,
\[
 \mathsf g(x)=e^{{\mathsf k}x}\big(v_L-\mathsf B(x)u_L\big)
 =e^{-{\mathsf k}(L-x)}\mathsf g_*+B_xu_L,
\]
where $\mathsf g_*=\mathsf g(L^-)$ and
$0\le B_x=e^{{\mathsf k}x}(\mathsf B(L)-\mathsf B(x))\le(L-x)/(2s)$.
The two weights in \eqref{o:A:eq:sl} are reflections with the same mass $T=\tan(L/2)$. Under either weight the mean of $L-x$ is at most $2L/3$. Indeed the mean of $x$ with weight $\sin x$ lies between $L/2$ and $2L/3$ since $\sin x$ increases and $\sin x/x$ decreases. Thus the coefficient left on $u_L$ in the first equation is at least $s-TL/(3s)>0$. It follows that $u_L$ is a positive multiple of $\mathsf g_*$, so the second equation gives $\mathsf g_*>0$ and hence $u_L,v_L>0$.

Now $\mathsf g(x)\le\mathsf g_*+(L-x)u_L/(2s)$. Taking the larger of the two moments gives
\[
 Z_L:=\max\{su_L,1-V\}\le T\left(\mathsf g_*+\frac{L}{3s^2}Z_L\right).
\]
In particular, for $0<L\le\pi/4$,
\begin{equation}\label{o:A:eq:momentbounds}
 \max\left\{u_L,\frac{1-V}s\right\}\le
 \frac{T}{s-TL/(3s)}\mathsf g_*<\frac{2L}3\mathsf g_* .
\end{equation}
For the last bound, $T/L$ and $TL$ increase, with $T\le\sqrt2-1$ and $s^2>7/8$.
For the endpoint sign compare the two representations of $1-V$. On this uncut piece $e^{-\mathsf k x}z(x)$ increases since $\mathsf H$ increases, whereas $e^{-\mathsf k x}\mathsf g(x)$ decreases. Moreover
\[
 1-W_L(x)=\frac{\sin x}{\sin L}\frac{\tan(x/2)}{\tan(L/2)}<\frac{\sin x}{\sin L}
 \qquad(0<x<L).
\]
If $\mathsf g_*\ge z(L)$, we would have $\mathsf g(x)\ge z(x)$ throughout, contradicting
\[
 \int_0^L\mathsf g(x)\frac{\sin x}{\sin L}\dd x=1-V=\int_0^L(1-W_L)z .
\]
Thus $V_L=\mathsf g_*-z(L)<0<U_L=X'(L)+e^{-{\mathsf k}L}u_L$.

For the phase angle write
\begin{equation}\label{o:A:eq:phasevar}
 \lambda\Phi_L=A_{\rm ang} u_L-e^{-{\mathsf k}L}\mathsf g_*\sin\Phi,\qquad
 A_{\rm ang}=\sin(\theta-\Phi)-\mathsf B(L)\sin\Phi .
\end{equation}
The coefficient of $u_L$ satisfies
\[
 \frac{A_{\rm ang}}s\ge\cos\Phi-\frac{L}{2s^2}\sin\Phi>\frac34
\]
by $\cos\Phi\ge1-\sin^2\Phi$, $\sin\Phi<1/4$ and $s^2>7/8$. In particular $\Phi_L>-1/2$, since $\mathsf g_*<\sup z\le r\sup\mathsf H<2$ by $X\le u+L/s$. We will also use $u_L\ge e^{-\mathsf k L}\mathsf g_*\tan(L/2)/s$, directly from the first moment.

\end{proof}

\section{Where the tails meet}\label{sec:five-interface}
The two junction equations agree when $\psi=H_*$. We first locate this interface using only the moments and the length constraint. We then show that the discrepancy between the two arms at the interface changes sign at most once.
\subsection{The phase at half the excess angle}
We compare $\Phi$ with $t=\eta/2$. This is the point where the remaining core has length $\pi/2$. We use the comparison both at the interface and later for the walls of a maximizer.

Take $0<L\le H_{\max}$ and either $d=L$ or a Gerver match. In both cases $\mathsf H$ is nondecreasing, since at a match $X(d)=V<1$ and the jump is upward. Thus $z'=\mathsf k z+r\mathsf H'\ge0$, including the jump. Since $K_L/W_L$ increases as well, Chebyshev's integral inequality with weight $W_L$ gives
\begin{equation}\label{eq:five-moment-ratio}
 \frac {\mathsf p}{v-1}\ge\frac{\int K_L}{\int W_L}
 \ge\frac{L^2/6}{2L/3}=\frac L4\ge\frac38(v-1).
\end{equation}
The last step uses $v-1\le2L/3$. At the half-angle the residual $P(x)=A\cos x-B\sin x-1/2$ of \eqref{o:A:eq:phiPhase} is
\[
 P(t)=\tfrac12(\cos t-1)+2\sin^3t+\cos t\,[{\mathsf p}-s\tan t(v-1)].
\]
The last term charges a linear cost in $v-1$ against a quadratic gain. Writing $y=\sin t$ and using $s\tan t\le y$, we have
\[
 \mathsf p-s\tan t(v-1)\ge
 \tfrac38(v-1)^2-y(v-1)\ge-\tfrac23 y^2 .
\]
Since $(1-\cos t)/2\le y^2/3$, this gives $P(t)\ge-y^2$. If $t>\Phi$, the slope $-P'$ increases from $s\lambda\ge2s$ on $[\Phi,t]$, because $P''(x)=-A\cos x+B\sin x\le0$ there. Indeed $A\cos t-B\sin t\ge1/2-y^2>0$. Thus
\begin{equation}\label{eq:five-core-excess}
 (\eta-2\Phi)^+\le\frac{y^2}s
 =\frac{\sqrt{1+\mathsf k^2}-1}2\le\frac{\mathsf k^2}4 .
\end{equation}
In summary, \eqref{eq:five-core-excess} holds for $0<L\le H_{\max}$ whenever $d=L$ or the cut is a Gerver match.

\subsection{The interface and the Gerver cut}
On $d=L$ put $\mathsf D({\mathsf a},L)=V-U$. We have just shown $\partial_L\mathsf D<0$ and $1+\Phi_L>0$. At the interface $L=d$ and $L+\Phi=H_*$. Define its length $M$ and the arm gap $\Delta_*$ by
\[
 M+\Phi({\mathsf a},M,M)=H_*,\qquad \Delta_*({\mathsf a})=\mathsf D({\mathsf a},M).
\]
We first show that $0<M<\pi/4$. At $L=0$ the matching limits are $u=0$, $v=1$ by \eqref{o:A:eq:linmatch} and boundedness of $z$. Then \eqref{o:A:eq:phiPhase} gives $\Phi\le\mathsf k/2<H_*$, so $L+\Phi<H_*$ there. At $L=\pi/4$ we can sharpen the half-angle comparison to $P(t)>0$ by retaining the length in \eqref{eq:five-moment-ratio}.
On this uncut piece integration of the equation for $z$ gives
\[
 z(x)=e^{{\mathsf k}x}z(0)+\frac{1-{\mathsf a}u}{2s^2}\frac{\sinh({\mathsf k}x)}{\mathsf k},\qquad
 sz(0)=\tfrac12(1+u)-{\mathsf a}v .
\]
Symmetry of $K_L$ therefore gives
\[
 \mathsf p\ge \frac{(1-\mathsf a u)Lk_L}{4s^2}
 \ge\frac{(1-\mathsf a u)L^3}{24s^2}.
\]
We have $s\tan t\le y<L/4$ since $t=\eta/2<\pi/16$. The moment ratio above leaves the fraction $1-4y/L$ of $\mathsf p$. Adding the cubic term completes a convex combination.
\[
 \cos t\,[\mathsf p-s\tan t(v-1)]+2y^3
 \ge (1-4y/L)\,\mathsf p\cos t+(4y/L)\,\frac{Ly^2}2
 >\frac{1-\cos t}2 .
\]
Indeed $\mathsf p\cos t>L^3/32>Ly^2/2$ since $(1-\mathsf a u)\cos t>3/4$, and $L(1+\cos t)>1$.
Thus $\Phi>t$, proving existence, uniqueness and the upper bound for $M$. In the other direction,
\[
 M\ge\frac\pi4-\frac{\mathsf k-\eta+\mathsf p}2>\frac23
\]
since $\mathsf k-\arctan\mathsf k\le\mathsf k^3/3$ and $\mathsf p<1/6$. Thus $M$ is well defined on $[\pi/2,\theta_2]$, with $2/3<M<\pi/4$. It is analytic in $\mathsf a$ since $1+\Phi_L>0$.

\paragraph{The sign at the right angle.}
We will obtain the two signs for the interface from the families at its two ends. At the right angle the same moment inequality that produces the acute solution gives the sign. At the right angle $\mathsf k=0$, $s=1$ and $\mathsf p=u$. On $d=L=M$ we have $X=u+x$, so $z=(1+u+x)/2$, and $2\Phi\le u$ by \eqref{o:A:eq:unifbounds}. Both moments in \eqref{o:A:eq:linmatch} hold with equality, and $M<\pi/4$. Applying \Cref{lem:five-endpoint-gap} with $\theta=\pi/2$, $L=M$ and $\xi=0$ gives
\[
 V<\pi/2-M=M+2\Phi\le M+u=U .
\]
Thus $\Delta_*(0)<0$.

\paragraph{The moving cut.}
For $M\le L\le H_{\max}$ solve
\[
 d+2\Phi({\mathsf a},L,d)=\theta-L,\qquad
 J_{\rm G}(L)=Y(d)-U .
\]
At $d=0$ the left side is below $1/2<\theta-L$. At $d=L$ it is at least $\theta-L$ by the definition of $M$. Strict increase gives a unique cut, with $d=L$ only at $M$. For $L<M$ the same test excludes a cut. By reflection the gap
\begin{equation}\label{eq:five-moving-gap}
 \mathcal D=V-X(d)=e^{\mathsf k(L-d)}J_{\rm G}(L)
\end{equation}
has the same sign as the junction residual. At $L=M$ this gap equals $\Delta_*$.

We will use this gap at the interface and along the branch issuing from the right angle. Only the sign of its derivative at a zero will matter.

\subsection{One crossing comparison for both constraints}
There are two ways to keep the cuts compatible while the angle increases. At the interface move $L=d=M$. In the Gerver order keep $L$ fixed and move $d$. In both cases we compare the increase of the gap at fixed lengths with the most that the moving cut can take away. 
\begin{lemma}[Crossing of the arm gap]\label{lem:five-gap}
At every zero of $\Delta_*$ its derivative with respect to $\mathsf k$ is positive. The same holds for $\mathcal D$ along the moving cut at fixed $L$ whenever $M\le L\le H_{\max}$.
\end{lemma}
\begin{proof}

At a zero write $w=V=X(d)$ and $E=e^{-\mathsf k d}$. In both problems the available length is $\ell_*=\theta-2\Phi$ and the two lengths must satisfy $L+d=\ell_*$. Write $D_\nu$ for differentiation at fixed angle in the direction $\nu$ in the $(L,d)$ plane. At the interface $\nu=(1,1)$, since $L=d$ varies along the diagonal. At fixed $L$ in the Gerver order $\nu=(0,1)$. As before, dots hold both lengths fixed. For $\mathcal L=L+d+2\Phi$ the chain rule along $\mathcal L=\theta$ reads
\[
 \frac{\dd\mathcal D}{\dd\mathsf k}
 =\dot{\mathcal D}+\frac{D_\nu\mathcal D}{D_\nu\mathcal L}\,\dot\ell_* .
\]
If the available length grows, the moving cut can narrow the gap. We compare the gain at fixed lengths with the loss per unit of extra length. The common scale is $rE$, the response of $X(d)$ to a unit increase in $\mathsf p$. We claim
\begin{equation}\label{eq:five-gap-speed}
 \dot{\mathcal D}>rE\max(0,\dot\ell_*),\qquad
 0<-D_\nu\mathcal D\le rE\,D_\nu\mathcal L .
\end{equation}
Together these inequalities give the required positive derivative. We prove the first for both constraints at once, then check the second along each constraint. Put $\xi_*=-\dot{\mathsf p}>0$. The change in $\mathsf p$ alone contributes $rE\xi_*$ to $\dot{\mathcal D}$, so we will subtract that contribution on both sides.

\emph{Both ends of the reflected arm.}
The gain in $V$ widens the gap. The decrease in $v$ also helps, because it increases the outer phase angle $\Phi$. To keep both contributions, recall the bound on the forcing for $\dot{Y}$ from \eqref{eq:five-chord-moment},
\[
 f_*(x)\ge Y(x)-\mathsf a .
\]
The initial response $W^{\mathsf k}$ gives
\[
 -\dot v\ge\int_0^L e^{-\mathsf k x}W_L(x)(Y(x)-\mathsf a)\dd x
 \ge(1-\mathsf a)\int_0^L e^{-\mathsf k x}W_L(x)\dd x .
\]
The second inequality uses the sine moment, since $e^{-\mathsf k x}W_L(x)/\sin x$ decreases. The decreasing weight $W_L$ has mean position at most $L/2$ and mass $L-m_L>1/3$ since $L\ge M>2/3$. Thus, since $s\le1$,
\[
 -\dot v/s\ge-\dot v\ge(1-\mathsf a)(1-\mathsf k L/2)(L-m_L)>(1-\mathsf a)/4
\]
by the tangent bound on the exponential and $\mathsf k L<1/2$.

At the other end we retain the whole chord of the reflected arm. At a match $z$ is nondecreasing by the argument for \eqref{eq:five-moment-ratio}, so $Y$ is concave. In particular
\[
 f_*(x)\ge w-\mathsf a+(v-w)(1-x/L).
\]
The final response $P^{\mathsf k}$ dominates $1-W_L$, the weight of the final deficit. Thus the same mass $m_L$ and centroid bound \eqref{eq:five-weight-centroid} apply to the chord,
\begin{equation}\label{eq:five-chord-response}
 \dot V=\int_0^L P^{\mathsf k}(x)f_*(x)\dd x
 \ge m_L\left(w-\mathsf a+\frac{v-w}4\right).
\end{equation}

\emph{The available length.}
Put $\Gamma=\theta-\Phi$. Resolving the phase vector in the two arm directions rewrites \eqref{o:A:eq:phiPhase} as
\[
 \mathsf p\sin\Gamma=\cos\Gamma+sv\sin\Phi+\tfrac12(1-\cos\Phi),
 \qquad
 s\lambda=\sin\Gamma+\mathsf p\cos\Gamma+sv\cos\Phi+\tfrac12\sin\Phi .
\]
Differentiate the first projection with $\dot\theta=s^2$ and $\dot s=-\mathsf a s^2$. By the second projection the coefficient of $\dot\Phi$ is $s\lambda$, so
\[
 s\lambda\dot\Phi=-\xi_*\sin\Gamma
 +s^2(\sin\Gamma+\mathsf p\cos\Gamma+\mathsf a v\sin\Phi)
 -s\dot v\sin\Phi .
\]
Since $B\ge2s$ and $A\ge2\mathsf a$, we have $s\lambda\ge2\sin\Gamma$. Thus the change in $\mathsf p$ contributes at most $\xi_*$ to $\dot\ell_*=s^2-2\dot\Phi$. Substituting for $s\lambda$ gives
\[
 \frac{\lambda}{s^2}(\dot\ell_*-\xi_*)\le
 (v-1)\cos\Phi+
 \left(\tfrac12+2\dot v/s-\mathsf a(1+2v)\right)\frac{\sin\Phi}s
 -\frac{\mathsf p\cos\Gamma}s .
\]
The first projection controls the last term on either side of a right angle. Indeed $-\cot\Gamma\le-\cot\theta=\mathsf a/s$, so
\[
 -\mathsf p\cos\Gamma
 =-\frac{\cos^2\Gamma}{\sin\Gamma}
 -\cot\Gamma\left(sv\sin\Phi+\tfrac12(1-\cos\Phi)\right)
 \le\mathsf a(v+1/2)\sin\Phi
\]
since $\tan(\Phi/2)<s$. The initial response gives $1/2+2\dot v/s<\mathsf a/2$, so the combined angular contribution is negative. With $y=(v-1)/2$ we obtain
\begin{equation}\label{eq:five-free-length}
 \frac{\dot\ell_*-\xi_*}{s^2}\le\frac{v-1}{\lambda}\le\frac y{1+y}
\end{equation}
by \eqref{eq:five-phase-speed}.

\emph{The two arms move apart.}
Use the two moment bounds on the same scale. Put
\[
 q=\frac{m_L}{s-\mathsf a m_L},\qquad t=(1-\mathsf a)q .
\]
Since $L/3\le m_L<1/3$ and $s/(1+\mathsf a)>2/3$,
\[
 1-w\le t,\qquad y\le\frac{1-\mathsf a}{2s}(L-m_L)\le t,
 \qquad q<\frac1{3s-\mathsf a}<\frac1{2+\mathsf a}.
\]

Both the speed estimate and the final comparison of slopes will use the same inequality, in two forms. Since $2\mathsf a(1+\mathsf a)<1$, we have $t<(1-\mathsf a)/(2+\mathsf a)<1-2\mathsf a$. Thus
\[
 w\ge 1-t,\qquad 1-t>2\mathsf a
 \quad\Longleftrightarrow\quad \frac{t}{1+t}>\frac q2 .
\]
Thus the moment in \eqref{eq:five-chord-moment} already covers the entire term $\mathsf a w$ at the moving endpoint, apart from the initial height,
\[
 \frac{-\dot X(d)-rE\xi_*}s=r^2j(d)-\mathsf a w
 \ge \frac{w^2-u^2}2-\mathsf a w>-\frac{u^2}2 .
\]
The chord estimate for the other arm offsets the term $u^2/2$. Indeed $u\le Lm_L/(2(1+\mathsf a))$, $m_L\le sq$ and $L<1$ give $u^2\le qt/4$. Also
\[
 E=\frac{1-\mathsf a w}{1-\mathsf a u}>\frac12,\qquad
 1-E\ge\mathsf a(w-u)\ge\mathsf a m_L/s ,
\]
since $w-u>1/2>m_L/s$. Hence $m_L/(sE)\ge q$. Adding the endpoint contributions by \eqref{eq:five-chord-response} gives
\[
 \frac{\dot{\mathcal D}-rE\xi_*}{sE}
 > q\left(w-\mathsf a+\frac{v-w}4\right)-\frac{qt}4
 \ge t+q\left(\frac y2-t\right)>\frac y{1+y}.
\]
For the last comparison the line has slope $q/2<1/4$, smaller than the derivative of $y/(1+y)$ on $[0,t]$. At $y=t$ the inequality is precisely $t/(1+t)>q/2$ again. Since $s=r s^2$, this proves the first inequality of \eqref{eq:five-gap-speed} by \eqref{eq:five-free-length}.

\emph{Motion along the constraint.} We now bound the loss per unit length, the second inequality of \eqref{eq:five-gap-speed}.

At the interface $D_\nu\mathcal D=\mathsf D_L<0$ and $D_\nu\mathcal L=2(1+\Phi_L)>2$ by \eqref{o:A:eq:phasevar}, since $u_L\ge E\mathsf g_*\tan(L/2)/s$ and $(3/4)\tan(L/2)>\sin\Phi$ for $L=M>2/3$. By \eqref{o:A:eq:momentbounds}, $u_L<\mathsf g_*$. Hence
\[
 -s\mathsf D_L<s\big(z(L)+X'(L)\big)
 =2(1-\mathsf a w)-\tfrac12(1-w)<2E .
\]
For the moving cut the inequality $w<1$ gives $\mathsf p_d\le0$ and $v_d\le0<V_d$, with both weak inequalities equalities at $d=L$. The joint response \eqref{eq:five-cut-response} costs less than the speed of the advancing arm,
\[
 V_d-Eu_d\le J\le s(1-w)<r(1-\mathsf a w)=X'(d).
\]
Since $X'(d)=rE(1-\mathsf a u)$, we obtain
\[
 0<-\mathcal D_d=X'(d)+rE\mathsf p_d-V_d
 \le rE(1+\mathsf p_d)\le rE(1+2\Phi_d).
\]
The last inequality follows from the phase variation formula since $s\lambda\ge2\sin(\theta-\Phi)$ and $v_d\le0$.

Substitution into the chain rule gives $\dd\mathcal D/\dd\mathsf k>0$. At $d=L$ the fixed-$L$ argument uses the one-sided derivatives from the Gerver range. The estimates remain strict there because the fixed-length gain was strict and the loss bound allows equality.

\end{proof}

\section{Counting the five-phase solutions}\label{sec:five-count}
The interface gap now has a known crossing direction and a negative initial sign. To obtain its final sign we approach the same interface from the three-phase endpoint, where the time comparison is already available.
\subsection{The obtuse junction}
Here $d=L$, $\psi\ge H_*$ and $0\le L\le M$. The middle arms start at $(U,V)$. Use \Cref{lem:middle-meeting} with quadratic coefficient $-e$, where $e=1/2-\mathsf a>0$, so $Q(z)=1-e+ez^2$ is positive everywhere. The time to equality and the excess over the available angle are
\[
 Z=1+\frac{V-U}{1+2eU},\qquad
 h(U,V)=sJ_3(Z),\qquad \mathsf S=\Phi+L+h-H_* .
\]
The left side of (J$_{\rm O}$) is $-s^2\Delta_{\rm mid}(H_*-\Phi-L;U,V)$ as in \Cref{o:A:lem:fivebal}. Thus $\mathsf S=0$ is the junction equation, with a nonsingular change of residual by \eqref{eq:middle-difference}. The integral defines a signed time, negative when $V<U$.

\begin{lemma}[Monotonicity of the meeting time]\label{lem:five-meeting}
For $0<L\le M$ the excess time satisfies $\mathsf S_L>0$.
\end{lemma}
\begin{proof} Along the middle flow \eqref{eq:common-middle} the time remaining decreases at unit speed, since $sZ'=-Q(Z)$. Thus $h_UF'+h_VG'=-1$ at $(F,G)=(U,V)$. On the matching piece $G'$ is the same as in the middle flow, and $F'$ exceeds its middle value by $(1-V)/(2s)$. Hence in $\mathsf S_L=\Phi_L+1+h_UU_L+h_VV_L$ the term $1$ cancels the part of $(U_L,V_L)$ due to the middle flow. The remaining velocity is
\[
 \left(e^{-{\mathsf k}L}u_L+\frac{1-V}{2s},\ \mathsf g_*\right),
\]
by the arm equations on the two sides of the cut. Since $h_U/h_V=-(1+2eV)/(1+2eU)$ by the formula for $Z$, this gives
\[
 \mathsf S_L=\Phi_L+h_V\left[\mathsf g_*-
 \frac{1+2eV}{1+2eU}\left(e^{-{\mathsf k}L}u_L+\frac{1-V}{2s}\right)\right].
\]

The two terms in $\mathsf S_L$ cover complementary fractions of the interval. To see this, retain the attenuation $E=e^{-\mathsf k L}$ in both the value and the variation of $U$. In the value, $U\ge LE$ by integration of $X'+\mathsf k X=1/s$. In the variation, \eqref{o:A:eq:momentbounds} gives
\[
 \frac{1+2eV}{1+2eU}
 \left(Eu_L+\frac{1-V}{2s}\right)
 \le \frac2{1+LE}\,\frac{2E+1}3 L\mathsf g_*
 \le \frac{2L}{1+L}\mathsf g_* .
\]
The first inequality uses $V<1$, $LE<1$ and $2e\le1$. The second follows from $(1-E)(2-L)\ge0$. Thus the middle phase contributes at least $h_V(1-L)\mathsf g_* /(1+L)$.

For the first phase use the lower bound $u_L\ge E L\mathsf g_* /(2s)$ from \eqref{o:A:eq:sl}. Together with \eqref{o:A:eq:phasevar} this gives
\[
 \frac{\lambda\mathsf S_L}{\mathsf g_*}
 \ge (1-L)\frac{\lambda h_V}{1+L}
       +L E\frac{A_{\rm ang}}{2s}-E\sin\Phi>0 .
\]
Indeed each term in the convex combination exceeds $E\sin\Phi$. For the first use $\lambda\ge2$, $\sin\Phi<1/4$ and
\[
 h_V=\frac{s}{1+2eV+e(V-U)^2/(1+2eU)}\ge\frac{s}{1+3e}>\frac14 ,
\]
since $0<U\le u+L/s<L(1/6+1/s)<1$ by $u\le k_L\le Lm_L/2$ and $L\le\pi/4$, and $0<V<1$. For the second use $A_{\rm ang}/s>3/4$.

\end{proof}

\paragraph{The regularized endpoint.}
Rescaling $x=L y$ shows that $R,I/L^2$ extend analytically to $L=0$ with values $-su,(v-1)/2$. They give $u=0,v=1$ with two nonzero pivots. Put $\Phi_0=\Phi({\mathsf a},0,0)$ and $z_0=(1/2-{\mathsf a})/s$. Since $k_L=O(L^2)$ and $\int W_L=2L/3+O(L^3)$, \eqref{o:A:eq:linmatch} yields
\[
 u=O(L^2),\quad v=1+2z_0L/3+O(L^2),\qquad
 \mathsf S_L({\mathsf a},0)=\frac{2z_0}3\left(h_V(0,1)-\frac{\sin\Phi_0}{\lambda}\right)>0 .
\]
Here $\mathsf g_*\to2z_0/3$ and the last inequality uses the preceding bounds. This is the remaining pivot of the regularized system. Indeed at $L=0$ the residuals $R$ and $I/L^2$ depend on $(\lambda,\varphi)$ only through $(u,v)$, and these are analytic coordinates by \eqref{o:A:eq:phiPhase}. After solving the two moments for $(\lambda,\varphi)$, the $L$-derivative of the junction residual is a nonzero multiple of $\mathsf S_L(\mathsf a,0)$ by \eqref{eq:middle-difference}. Hence the Jacobian of the extended system is invertible.

At zero length the middle arms start at $(0,1)$, so their normalized speed is $2$. Phase~I gives $\Phi_0=\phi(\theta,2)$ and therefore
\[
 \mathsf S({\mathsf a},0)=\Phi_0+sJ_3(2)-H_*=H_3(\theta,2).
\]
The comparison \eqref{eq:three-angle-comparison} applies at $u=2$ all the way down to $\pi/2$, since in the notation of the three-phase proof $Q(2)=5/2-3|c|>0$ and $|c|<1/2$. Thus the residual increases and has the same unique zero $\theta_2$ as in \Cref{o:A:thm:fam3}.

\paragraph{The switch between the two families.}
At $\theta_2$ the obtuse junction is matched at zero length. Since $\mathsf S$ increases strictly with length,
\[
 \mathsf S(\mathsf a,M)>\mathsf S(\mathsf a,0)=0 .
\]
At $M$ the outer phases use exactly the available angle, so $\mathsf S(\mathsf a,M)=h(U,V)$ has the sign of $\Delta_*$. Thus the three-phase endpoint gives $\Delta_*>0$, while the acute endpoint gave $\Delta_*<0$. Every zero crosses upward by the common comparison, proving existence and uniqueness of $\theta_1$. Bisection in $M$ and then in the angle gives the approximation in \Cref{rem:phase-locations}.

\subsection{Excluding additional solutions}
We return to the full phase triangle. The global moment formula \eqref{o:A:eq:global-p} gives $u>0$ and $v>1>V$ at every positive length, including limits at the edges.

For the obtuse order, $L\le H_*-\varphi$ by definition, so \eqref{o:A:eq:unifbounds} applies at once. Since $L+\Phi$ increases along the diagonal, $L\le M$.

For a Gerver match, $X(d)=V<1$, so $0<u<1$, $X$ increases and $\mathsf H\le1$. For $L\le H_{\max}$ the cut equation excludes $L<M$, and for larger $L$ we already have $L>M$. Since $M>2/3$, the length stays away from zero even in the closure of the Gerver solutions. The phase equation excludes $\varphi=0$ since $A>1/2$. Here $B=s(1+v-\mathsf a u)>0$ even for $L>H_{\max}$, so the recovered angle is unique. It also bounds $\lambda$ by \eqref{o:A:eq:phiPhase}.

\begin{lemma}[Simplicity on the full Gerver triangle]\label{lem:five-simple}
Every Gerver match with $0<\varphi<\psi\le H_*$ is simple. There is no match on $\varphi=\psi$ with $0<\varphi<H_*$.
\end{lemma}
\begin{proof}
Use the residuals $P,W$ of \Cref{lem:gerver-crossing}, with $\chi=\theta-\varphi$, $\sigma=\varphi+\psi$, $\ell=d$ and, at a match, $h=1-V$. In this proof $k=c/s=-\mathsf k\le0$ is the exponent of \Cref{app:hand}. At a match the values $u,v$ agree with $F(\varphi)$ and $F(\chi)$ there. Equating the two formulas for $f(\varphi)$ replaces $\lambda$ by $\kappa$ invertibly since $\sin\varphi>0$. The profile of that lemma propagates the reflected arm backward from $U$ at $d$, while $Y$ propagates it forward from $v$ at zero. Their difference solves the homogeneous equation $y'=\mathsf k y$. Thus \eqref{o:A:eq:phaseI} gives
\[
 P=\sin\varphi\,\big(g_{\rm I}(\varphi)-f(\chi)\big)
   =s\sin\varphi\,e^{-{\mathsf k}d}\big(Y(d)-U\big).
\]
On $P=0$ the profiles agree and the substitution $x\mapsto\chi-x$ in $W$ gives $W=e^{i\theta}(R-iI)$. Off this surface the profile difference adds a smooth multiple of $P$. These changes preserve the rank at a zero.

The diagonal $\varphi=\psi$ is impossible by the identity in \eqref{eq:diagonal-moment}. The bracket is positive. We have $\sin\chi>\sin\varphi$, and if $\chi>\pi/2$ then $\varphi<\eta$, $\sin\chi\ge s$ and both $\sin\varphi$ and $-su\cos\chi$ are at most $\mathsf a<s/2$.

We check \eqref{eq:gerver-test} on the whole Gerver triangle at a match. First, the projection of \Cref{lem:gerver-lengths} still applies even if $Y$ initially increases. Indeed, propagate $Y-1$ backward from $V-1<0$. Its forcing has magnitude $r(\mathsf H-\mathsf a)\le r-\mathsf k$, so
\[
 Y(x)-1\le(r-\mathsf k)(L-x),\qquad
 Y(x)-v\le\mathsf k\int_0^x(Y(t)-1)\dd t
 \le\frac{\mathsf a}{1+\mathsf a}\frac{L^2}2<1
\]
since $L<2$ and $\mathsf a<1$. Thus $Y-1<v$. Since $s>|\cos\theta|$, \Cref{lem:gerver-lengths} gives the middle inequality.

For the first inequality, put $\omega=\theta-2\varphi$. The phase response controls the full chord between the two cuts. Indeed the first integral in \eqref{eq:gerver-phase-response} equals $s(\sin\chi-e^{k\omega}\sin\varphi)$, so
\[
 e^{-k\varphi}P_\kappa\ge\tfrac34(\sin\chi-\sin\varphi)
 =\tfrac34\frac{\cos H_*}{\cos(\omega/2)}\sin\omega .
\]
The possible gain in the transverse response is on this same scale. In \eqref{eq:gerver-response} the subtracted integral is positive since $\sin(\varphi+t)-\sin(t-\varphi)=2\cos t\sin\varphi$. Hence
\[
 e^{-k\varphi}\mathcal V_T\le\sin\omega-s\le(1-s)\sin\omega .
\]
This proves $svP_\kappa>m\mathcal V_T$ since $m<3v/2$ and $s\cos H_*>2(1-s)$ by $\theta<2\pi/3$ and $s^2>7/8$.

For the last inequality, add the two projections before estimating them. Their weights are reflections about the bisector. With $p(x)=e^{-k\varphi}\partial_\kappa f(x)$, we have
\[
 s e^{-k\varphi}(\mathcal V_T+\mathcal V_D)
 =\int_\psi^\chi p(x)\big(\sin(x+\varphi)-\sin(\theta-x-\varphi)\big)\dd x-s^2 .
\]
The expression in parentheses is odd about $x+\varphi=H_*$. Its positive part has integral at most
\[
 \int_{H_*}^\theta(\sin y-\sin(\theta-y))\dd y
 =2\cos H_*(1-\cos H_*)\le\tfrac12 .
\]
By \eqref{eq:arm-correction}, $p$ is a decaying exponential plus the response to a forcing at most $1/(2s)$ over length $d$. Thus $0<p\le1+d/(2s)<2s^2$ by $d<1$ and $s^2>7/8$. We obtain $\mathcal V_T+\mathcal V_D<0$. Since $0<u/v<1$ and $\mathcal V_D<0$, the required combination is negative as well. This proves simplicity by the same crossing test as in the acute problem.

\end{proof}

\subsection{Continuation from the right angle}
\begin{proof}[Proof of \Cref{o:A:thm:fam5}(a)--(d)]
\emph{The length at the right angle.}
At $\pi/2$ the interface is excluded by $\Delta_*(0)<0$. For strict Gerver order, Step~1 of \Cref{sec:hand-unique} constructs a cap from every solution of $P=0$ at prescribed cuts. Thus the acute proof counts all algebraic matches and gives exactly one. Denote its length by $L_{\rm G}$. This match is the cap of $G_{\pi/2}$, which is Gerver's sofa by \Cref{prop:gerver-id}. This proves (b).

To start continuation we must put $L_{\rm G}$ within reach of \Cref{lem:five-gap}. At the right angle $X$ moves at unit speed. Thus the cut equation gives
\[
 X(d)=u+d=\pi/2-L+(u-2\Phi).
\]
The bounds in \eqref{o:A:eq:unifbounds} give $u-2\Phi\le 3u/11<1/22$. At $L=H_{\max}$ we therefore have
\[
 X(d)<\tfrac12\arccos(1/3)+\tfrac1{22}
 \le\frac{\sqrt2}3\,R_0(1/3)+\tfrac1{22}<\tfrac23<V ,
\]
using $\theta_2>\Theta(1/3)$, \eqref{eq:endpoint-time} and $R_0(1/3)=17/13$. Thus the same gap $V-X(d)$ that is negative at $M$ is positive at $H_{\max}$. Its zero gives a Gerver match, so uniqueness puts $M<L_{\rm G}<H_{\max}$.

\emph{Counting the solutions.}
Call a match with $0<\varphi<\psi\le H_*$ a Gerver solution. By the exclusions above it has $L\ge M>2/3$, $0<u<1$ and bounded $v$ and $\lambda$, and a sequence of such solutions cannot approach $\varphi=0$ or $\varphi=\psi$. Thus the Gerver solutions over $[\pi/2,\theta_2]$ form a compact set. Away from $\psi=H_*$ their number is locally constant in the angle. Indeed each fiber is finite by simplicity and compactness, the implicit function theorem continues each member uniquely, and any additional solutions would have a limit in the same fiber. The only possible boundary contact is $L=M$, $\Delta_*=0$, hence $\theta=\theta_1$.

We have just counted one solution at $\pi/2$, so there is exactly one throughout $[\pi/2,\theta_1)$. We next show that its length decreases. At the right angle the gap \eqref{eq:five-moving-gap} starts negative at $M$ and has its first zero at $L_{\rm G}$. Eliminating $u,v$ by the moment equations and $d$ by the cut equation preserves simplicity, since the moment matrix is invertible and $1+2\Phi_d>0$. The zero is therefore simple in $L$, and the gap has positive $L$-derivative there.

This orientation persists as long as $L<H_{\max}$, since the same elimination prevents the derivative from vanishing. At every such match the derivative of the gap in $\mathsf k$ at fixed $L$ is positive by the moving-cut comparison. Hence $\dd L/\dd\mathsf k<0$. Starting below $H_{\max}$, the branch can therefore never leave this range, and its length decreases all the way to the switch.

At $\theta_1$ the interface solution exists. By the local calculation below it continues to the left as a Gerver solution and leaves the Gerver range as $\theta$ increases. By uniqueness this continuation is our branch, so the branch converges to the interface solution. There can be no interior solution at $\theta_1$. It would be simple and would persist to the left as a second solution. Compactness now excludes Gerver solutions immediately to the right, hence all the way to $\theta_2$.

For the obtuse order, $\mathsf S$ is strictly increasing in $L$ on $[0,M]$. Its value at $M$ has the sign of $\Delta_*$, and its value at zero is negative up to $\theta_2$, where it vanishes. Thus the only match at $\theta_1$ is the common one, and there is exactly one obtuse-type match for $\theta_1<\theta<\theta_2$. It has $L<M<\pi/4$. At the right angle (V1) of \Cref{thm:exist} gives $\varphi+\psi<\pi/4$, so $L_{\rm G}=\pi/2-\varphi-\psi>\pi/4$. Together with the decrease on the Gerver branch, this proves $L\le L_{\rm G}$ on $[\pi/2,\theta_2)$. At $\theta_2$ only the regularized zero remains. The implicit function theorem gives real analyticity on each open branch and one-sided extensions at the endpoints.

\emph{Regularity at the switch.}
Use the obtuse residual
\[
 R_{\rm O}=\Delta_{\rm mid}(H_*-\Phi-L;U,V)
\]
on $d=L$. Both systems extend analytically across $d=L$ by splitting the integrals at $d$ and allowing oriented limits. The moment matrix stays invertible locally and the cut equation has derivative $1+2\Phi_d=1$ there. At the switch put $w=U=V<1$ and $\delta=H_*-\Phi-L$. The two continuations have the same first variations of $u,v,\Phi$ because $u_d,v_d,\Phi_d$ vanish at $d=L$. Write $\dd(V-U)$ for the variation along the diagonal $d=L$.

On the Gerver side the first piece of $Y$ ends at $d=L+2\delta$. Moving its endpoint by $2\delta$ contributes $2Y'(L^-)\dd\delta$ to the variation of the arm gap. On the obtuse side the middle equations run for time $\delta$ and contribute the derivative of $G-F$ at equal arms times $\dd\delta$. The two rates agree,
\[
 2Y'(L^-)=-\frac{1+2ew}{s}=(G-F)'\big|_{F=G=w}.
\]
Consequently
\[
 \dd J_{\rm G}=\dd R_{\rm O}
 =\dd(V-U)-\frac{1+2ew}{s}\,\dd\delta
 =\frac{1+2ew}{s}\,\dd\mathsf S ,
\]
where the last equality follows by differentiating $h$ at $Z=1$.
Both residuals restrict to $\Delta_*$ on $L=M({\mathsf a})$. Their common $L$-derivative is positive and $\dd\Delta_*/\dd {\mathsf k}>0$, so the implicit solutions have the same tangent and cross the interface transversally. Indeed the implicit function theorem applied to the analytic extensions gives $\dd(L-M)/\dd\mathsf k=-(\dd\Delta_*/\dd {\mathsf k})/\partial_L R_{\rm O}<0$ at the switch. Thus the Gerver solution has $L>M$ immediately to the left and its continuation has $L<M$ to the right, outside the Gerver range. Since $\partial_L(H_*-\Phi-L)=-(1+\Phi_L)\ne0$ there, $L-d$ has a simple zero along the Gerver branch. Recovery of $\lambda,\varphi,\psi$ now gives $C^1$ gluing.

The first difference between the two continuations appears in the sine moment. Evaluate the analytic obtuse sine residual at a nearby Gerver solution with the same $(\lambda,\varphi,L)$. Its propagated ${Y}$ differs on $d<x<L$ by
$\int_d^x e^{{\mathsf k}(x-t)}(1-X(t))/(2s)\dd t$. Integrating against $\sin x$ and using the vanishing Gerver residual gives
\[
 I_{\rm O}=\frac{(1-w)\sin M}{4s}(L-d)^2+o((L-d)^2).
\]
The coefficient is positive and $I_{\rm O}$ vanishes identically on the obtuse side. A $C^2$ branch would make the second derivative of this composition continuous, which is impossible.

\end{proof}

\section{Validity, the swept niche and the areas}\label{sec:five-valid}
With the cuts determined, we verify the validity conditions of \Cref{o:A:thm:five}, identify the swept niche and compare the areas with the teardrop.

\begin{proof}[Proof of \Cref{o:A:thm:fam5}(e)]
Condition (P0) follows from $\varphi+2L<2(\Phi+L)<2(1/4+H_{\max})<\pi$.
For (P1) we have the signs of \eqref{o:A:eq:unifbounds} on the matching piece and its reflection. On an obtuse middle piece of positive length the junction gives $0<U<V<1$, since $h(U,V)>0$. Thus \Cref{lem:middle-reflection} gives $F'>0$ there by \eqref{eq:common-middle} and reflection, as $|c|<1/2$.

For (P2), $F(\psi)=V>2/3$ by reflection and \eqref{o:A:eq:unifbounds}. On a Gerver solution the time available to $X$ before the midpoint is $H_*-\Phi<5/6<1-u$. Yet $X$ needs at least $1-u$ units of time to reach one. Indeed $sX'=1-\mathsf a X$ makes $X$ concave, so on a passage from $u$ to one its mean height is at least $(1+u)/2$. Its mean speed is therefore at most $(1-\mathsf a/2)/s\le1$, since $1-s=\mathsf a^2/(1+s)\le\mathsf a/2$. Thus $F(H_*)<1$.

For (P3), $G(0)=\lambda-1/s^2>5/6$, so $s\min(G(0),v)>2/3>v-1$.

For (P4) use the same width comparison as for the three-phase family. Take $C=5/3>v$ in \Cref{lem:excess-turn-width}. The angle bound \eqref{eq:five-phase-angle} gives $\Phi\ge3\mathsf k/8\ge\eta/(1+C)$, and $\tan\eta=\mathsf k<1/\sqrt7<(1+C)/C^3$.
This proves (P4), completing the hypotheses of \Cref{o:A:thm:five}.

\end{proof}

\subsection{The swept niche}\label{o:A:swept-niche}
We record a consequence for both families on $\pi/2<\theta\le\theta_3$. With the geometric notation of Definition~\ref{o:A:def:S},
\[
 \N(K)\cap\{p_2\ge0\}=N\cup b^\circ,\qquad K\setminus\N(K)=G_\theta .
\]
We apply \Cref{lem:swept-slices}. The height $q_2$ increases strictly from zero up to $\theta/2$ and then decreases by symmetry. Indeed on the left half of the open core $G>F>0$ by (P1) and reflection in the five-phase case and by \Cref{lem:middle-reflection} in the three-phase case. In both families \Cref{lem:outer-arms} gives $F\le F(\varphi)$ and $G\ge\min(G(0),G(\varphi))$ on phase~I. In the five-phase case the first bound is below $1/6$ and the second above $5/6$ by \eqref{o:A:eq:unifbounds} and (P3) as proved above. In the three-phase case $F(\varphi)=0$, $F<0$ before the cut and $G\ge0$ by \Cref{o:A:lem:Gphase1}. In each case $q_2'=G\sin(\theta-t)-F\sin t>0$ for $0<t<\theta/2$.

By \Cref{o:A:lem:rectangle} the two tails rise strictly from the floor to the core, so $\Sigma$ has the same height profile in the sense of \Cref{lem:swept-slices}. Condition (N2) excludes the open wedges. Each core point is an apex, and for $0<t<\psi$ the point $\ED(t)=q(t)+sG(t)\vb(t)$ lies on a boundary ray since $G(t)>0$ (on phase I use concavity and $G(\varphi)>0$). The reflected tail has the same property. Thus the wedges sweep exactly $N$ and the open base, proving both identities.

\subsection{Comparison with the teardrop}\label{sec:five-area}
\begin{proof}[Proof of \Cref{o:A:thm:compare}(a)]
At $\theta_2$ the last five-phase sofa is the first three-phase sofa. By part~(b), already proved in \Cref{ch:match-three}, its area exceeds the teardrop's, since $\theta_2<\theta_c$. It suffices to follow the areas back toward the right angle.

On each open five-phase branch the phase data vary analytically by \Cref{o:A:thm:fam5}. The balance law \eqref{o:A:eq:B} gives the same signed wall coefficients as in \Cref{o:A:lem:G3prime}, with core $I=[\varphi,\theta-\varphi]$. Thus \Cref{o:A:prop:assembly} and \eqref{eq:balanced-area-I} give
\[
 \Garea'(\theta)=-s\int_\varphi^{\theta-\varphi}FG\dd t<0
\]
by positivity on the open core. The area is continuous at $\theta_1$ and $\theta_2$ by the matching of the phase data. Hence as the angle decreases, $\Garea$ increases while $\Tarea$ decreases by \Cref{o:A:lem:Tprime}. This proves the comparison on the entire five-phase interval.
\end{proof}

\section{The lower bound}\label{o:sec:A-lower}
The explicit sofas give the lower bounds for $\mu$ in the obtuse range.

\begin{lemma}[The explicit sofas are moving sofas]\label{o:lem:A-explicit}
(a) A pattern-I moving sofa in the sense of Definition~\ref{o:A:def:sofa} is a moving sofa with a motion of net rotation $\theta$, and lies in $\SI$. (b) A translate of the teardrop $T_\theta$ lies in $\SII$ and is a moving sofa with a motion of net rotation $\theta-\pi$.
\end{lemma}
\begin{proof}
(a) Membership in $\SI$ is immediate from the defining containments. Throughout the initial slide $y(0)+\xi(1,0)$ and final slide $y(\theta)-\xi(1,0)$, $\xi\ge0$, the horizontal strip stays fixed and the other normal coordinate decreases by $\xi s$. Thus the two slides described after \Cref{o:A:def:sofa} give the strict end conditions. During the turn the motion is $z\mapsto R_{-t}(z-y(t))$, of net rotation $\theta$.

(b) The admissibility part of the proof of \Cref{o:A:thm:td} shows that $T_\theta\subset H\cap\bigcap_tL(t,q(t))$ for the path $q$ of \Cref{o:A:lem:contact}. Apply \Cref{o:A:lem:motion}.
\end{proof}

\begin{corollary}[Lower bound]\label{o:cor:A-lower}
$\mu(\theta)\ge\Garea(\theta)$ for $\frac\pi2<\theta\le\theta_3$, and $\mu\ge\Tarea$ on $(\frac\pi2,\pi)$. Moreover $\mu^c_{\rm I}\ge\Garea$ on $(\frac\pi2,\theta_3]$, and the function $M_{\rm lb}$ equal to $\Garea$ on $(\frac\pi2,\theta_c]$ and to $\Tarea$ on $(\theta_c,\pi)$ satisfies $M_{\rm lb}\ge M_0$ on $(\frac\pi2,\pi)$, with equality only at $\theta_c$.
\end{corollary}
\begin{proof}
By \Cref{o:A:thm:fam3,o:A:thm:fam5,o:lem:A-explicit}, $G_\theta$ and a translate of $T_\theta$ attain the stated lower bounds in their respective classes. The two areas agree at $\theta_c$. Below $\theta_c$ the area of $G_\theta$ decreases strictly, by \Cref{o:A:thm:compare}(a) on $(\frac\pi2,\theta_2]$ and by \Cref{o:A:thm:fam3}(e) on $[\theta_2,\theta_c]$. The teardrop area increases strictly by \Cref{o:A:lem:Tprime}. This proves the minimum assertion.
\end{proof}

\begin{remark}[Numerical locations]\label{rem:phase-locations}
The proofs use the angle and area comparisons in \eqref{eq:three-switch-bracket} and \eqref{eq:three-structural-bracket}. For orientation, the right-angle solution of \Cref{o:A:thm:fam5} has
\[
 \varphi\approx0.0392,\quad \psi\approx0.6813,\quad
 \lambda\approx2.4206 .
\]
The crossing in \Cref{sec:five-count} gives $\theta_1\approx93.757^\circ$. Bisection of the monotone functions $H_3(\theta,2)$, $s^2W(U(\theta))-1$ and $\Garea_3-\Tarea$ gives
\[
 \theta_2\approx109.721^\circ,\qquad
 \theta_3\approx141.478^\circ,\qquad
 \theta_c\approx136.672^\circ .
\]
These numerical locations fall in the respective degree intervals $(109.5,109.75)$, $(141.4,141.6)$ and $(136.5,136.7)$. The switch and area formulas give $t_1(\theta_2)\approx9.937^\circ$ and $M_0\approx1.8674$.
\end{remark}

\chapter{Pattern II}\label{o:A:sec:patII}
At every interior time the inner wedge points to the left. Thus a visit of the inner corner to $(x,h)$ excludes the entire horizontal ray to its left at height $h$. Several visits to the same height present a difficulty. Area is controlled by the rightmost visit, whereas the integral along the corner path counts all visits with signs. We will pair the crossings to compare the two quantities.

\begin{theorem}[Pattern II]\label{o:thm:A-muII}\label{o:A:thm:muII}
For every $\theta\in(\frac\pi2,\pi)$, $\muII(\theta)=\mu^c_{\rm II}(\theta)=\Tarea(\theta)$. Every $S\in\SII$ has $|S|\le\Tarea(\theta)$, with equality if and only if $S=T_\theta+(x_0,\frac12)$ for some $x_0\in\R$.
\end{theorem}

The proof has three steps. For sets meeting both lines of the strip, the crossing argument bounds the area by the signed area $\mathcal Q_{\rm II}$ between the corner path and the right boundary of the cap (\Cref{o:A:thm:condII}). We then maximize this quadratic functional. Its stationary point is the teardrop cap, and strict concavity modulo horizontal translations gives uniqueness up to that symmetry (\Cref{o:A:thm:QmaxII}). Finally we rescale sets of smaller height. This widens the hallway, so we keep track of the width in the crossing argument from the outset. The length of the teardrop's horizontal edge controls the resulting loss (\Cref{o:A:prop:caheight}).

\section{The frame, caps and niches}\label{o:A:sec:patII-frame}
We use the centered strip and normals of \Cref{o:A:sec:teardrop} throughout this chapter and the next. Write $\gamma=\pi-\theta\in(0,\pi/2)$. For $t\in[0,\gamma]$ put
\[ e_1(t)=u_{\pi/2-\gamma+t}=(\sin(\gamma-t),\cos(\gamma-t)),\qquad e_2(t)=u_{t-\pi/2}=(\sin t,-\cos t), \]
\[ v_1(t)=u_{\pi-\gamma+t},\qquad v_2(t)=u_t . \]
Then $e_i'=v_i$, $v_i'=-e_i$, $e_i\times v_i=1$, and
\begin{equation}\label{o:A:eq:dots2}
e_1\cdot e_2=v_1\cdot v_2=c,\qquad e_1\cdot v_2=s,\qquad e_2\cdot v_1=-s,\qquad v_1\times v_2=-s .
\end{equation}
Let $H=\{z:|z_2|\le\frac12\}$, and for $q\in\R^2$
\begin{align*} W(t,q)&=\{z:e_1\cdot(z-q)<0,\ e_2\cdot(z-q)<0\},\\ L(t,q)&=\{z:e_1\cdot(z-q)\le1,\ e_2\cdot(z-q)\le1\}\setminus W(t,q). \end{align*}
$L(t,q)$ is the hallway with inner corner $q$ and outer normals $e_1,e_2$; its outer corner is $q+w(t)$, where
\[ w=\frac{e_1+e_2}{1+c},\qquad e_1\cdot w=e_2\cdot w=1,\qquad w'=\frac{v_1+v_2}{1+c},\qquad v_2\cdot w=-v_1\cdot w=\tau . \]
Here $\tau=\tan\frac\theta2=\cot\frac\gamma2$. At the two ends of the interval the horizontal legs have normals $e_2(0)=(0,-1)$ and $e_1(\gamma)=(0,1)$. At every interior time both normals have positive horizontal components. This gives the common direction $(-1,0)$ of the open wedges.

\begin{lemma}\label{o:A:lem:classII}
A compact set $S$ belongs to $\mathcal S_{\rm II}$ if and only if $S_0=S-(0,\frac12)$ lies in $H$ and for every $t\in[0,\gamma]$ there is a $q$ with $S_0\subset L(t,q)$.
\end{lemma}
\begin{proof}
As in \Cref{o:A:sec:teardrop}, with $t'=t+\theta-\pi\in[\theta-\pi,0]$ we have $e_1(t)=\ub(t')$, $e_2(t)=\ua(t')$, and $L(t,q)=L_{t'}(q+w(t))$.
\end{proof}
From now on we work in $H$, and say that a compact set $S\subset H$ is \emph{of pattern II} if $S+(0,\frac12)\in\mathcal S_{\rm II}$.

\begin{definition}[Data, cap, niche]\label{o:A:def:capII}
Let $S\subset H$ be compact, nonempty and of pattern II. Its \emph{data} are
\[ a(t)=\max_{z\in S}e_1(t)\cdot z,\qquad b(t)=\max_{z\in S}e_2(t)\cdot z\qquad(0\le t\le\gamma). \]
The \emph{outer corner} $y(t)$ and the \emph{inner corner} $q(t)$ are the points with
\[ e_1\cdot y=a,\quad e_2\cdot y=b,\qquad q=y-w;\qquad\text{explicitly}\quad y=\frac{a\,v_2-b\,v_1}{s}. \]
The \emph{cap} and the \emph{niche} of $S$ are
\[ K(S)=H\cap\bigcap_{t\in[0,\gamma]}\{z:e_1(t)\cdot z\le a(t),\ e_2(t)\cdot z\le b(t)\},\qquad \mathcal N=H\cap\bigcup_{0<t<\gamma}W(t,q(t)). \]
In general, a \emph{cap} is a nonempty closed convex set $K\subset H$, bounded on the right, with $K=H\cap\bigcap_t\{e_1(t)\cdot z\le a_K(t),\ e_2(t)\cdot z\le b_K(t)\}$, where $a_K(t)=\sup_Ke_1(t)\cdot z$ and $b_K(t)=\sup_Ke_2(t)\cdot z$ are its data. Its corners $y_K,q_K$ and its niche $\mathcal N(K)$ are defined from the data in the same way, and $\mathcal A(K)=|K\setminus\mathcal N(K)|$. A cap is \emph{of full height} if it meets both lines $z_2=\pm\frac12$; then $a_K(\gamma)=b_K(0)=\frac12$.
\end{definition}
The data are support values in the directions $e_1(t),e_2(t)$; note $a(\gamma)=\max_Sz_2\le\frac12$ and $b(0)=-\min_Sz_2\le\frac12$. Hence $q_2(0)=1-b(0)\ge\frac12$ and $q_2(\gamma)=a(\gamma)-1\le-\frac12$. The wedges at the two endpoint times lie in $\{z_2>q_2(0)\}$ and $\{z_2<q_2(\gamma)\}$, so they do not meet $H$. This is why the niche uses only interior times.

\begin{lemma}\label{o:A:lem:capII}
Let $S$ be as in Definition~\ref{o:A:def:capII} and $K=K(S)$.
\begin{enumerate}[label=(\alph*)]
\item $S\subset L(t,q(t))$ for all $t\in[0,\gamma]$. Hence $S\subset K\setminus\mathcal N(K)$ and $|S|\le\mathcal A(K)$.
\item $K$ is a cap with the same data as $S$, and $S\subset K\subset H$. It is of full height if and only if $S$ meets both lines $z_2=\pm\frac12$.
\end{enumerate}
For every cap $K$:
\begin{enumerate}[label=(\alph*),resume]
\item If $z\in K$ and $r\ge0$ then $z-(r,0)\in K$. The set $K\setminus\mathcal N(K)$ is bounded, so $\mathcal A(K)<\infty$.
\item On every compact subinterval of $(0,\gamma)$ the data $a,b$ are support functions of a common compact truncation $K^{x_0}=K\cap\{z_1\ge x_0\}$. They are Lipschitz there, their derivatives have bounded variation, and $a+a''$, $b+b''$ are nonnegative measures. These conclusions hold on $[0,\gamma]$ if $K$ attains both extreme heights, in particular for $K(S)$ and for every cap of full height. A cap of full height also contains $H\cap\{z_1\le x_0\}$ for sufficiently negative $x_0$.
\end{enumerate}
\end{lemma}
\begin{proof}
(a) In the frame of \Cref{o:A:lem:classII} these are the supporting hallways of \Cref{lem:support}, with the two normals listed in reverse order. Intersect over time.

(b) The defining inequalities give $a_K\le a$ and $b_K\le b$. The inclusion $S\subset K$ gives both reverse inequalities. The wall $e_1(0)\cdot z\le a(0)$ bounds $z_1$ from above in $H$, so $K$ is a cap. Since $a(\gamma)=\max_S z_2$ and $b(0)=-\min_S z_2$, the two sets have the same extreme heights.

(c) Moving a point to the left preserves all defining inequalities, since both normals have nonnegative first component. At $t=\gamma/2$ both first components are strictly positive. Hence this single wedge contains every point of $H$ sufficiently far to the left. The cap is bounded on the right, so the surviving set is bounded.

(d) On a compact interior interval the first components of both normals have a positive lower bound. Since $|z_2|\le1/2$, all points sufficiently far to the left give smaller projections than a fixed point of $K$, uniformly on that interval.

If the extreme heights are attained at $z^\pm$, choose $x_0<\min(z^+_1,z^-_1)$. By (c) and convexity, $K$ contains the whole half-strip to the left of $x_0$ between those heights. Moving any point there horizontally to $x_0$ can only increase its projections. This gives one truncation for the entire interval. For $K(S)$ the extrema are attained in $S$ by (b). The regularity assertions follow from the support-function identities for compact convex sets (\Cref{z:cor:dh}).
\end{proof}

\section{Arm lengths}\label{o:A:sec:patII-arms}
Let $K$ be a cap. By \Cref{o:A:lem:capII}(d), $y$ and $q$ are locally Lipschitz on $(0,\gamma)$, and Lipschitz on $[0,\gamma]$ when both extreme heights are attained. Define, almost everywhere,
\begin{equation}\label{o:A:eq:fgII}
\begin{gathered}
f=e_1\cdot y'=a'+\frac{b-ca}{s},\qquad g=-e_2\cdot y'=\frac{a-cb}{s}-b',\\
\text{so that}\qquad y'=\frac{g\,v_1+f\,v_2}{s},\qquad q'=\frac{(g-\tau)v_1+(f-\tau)v_2}{s}.
\end{gathered}
\end{equation}
Indeed, differentiate $y=(a v_2-b v_1)/s$ and use \eqref{o:A:eq:dots2}, then subtract $w'=\tau(v_1+v_2)/s$ to get $q'$. At interior times where $a,b$ are differentiable, the two walls touch $K$ at unique points
\[
 A=a\,e_1+a'v_1=y+f\,v_1,\qquad C=b\,e_2+b'v_2=y-g\,v_2 .
\]
Thus $f,g$ measure distances along the walls from the outer corner. We will compare these \emph{arm lengths} with the distance $\tau$ from the outer corner to each perpendicular foot of the inner corner. The feet are $q+e_1=y+\tau v_1$ and $q+e_2=y-\tau v_2$, since
\begin{equation}\label{o:A:eq:wfeet}
w=e_1-\tau v_1=e_2+\tau v_2,\qquad w\times v_1=w\times v_2=1 .
\end{equation}
Thus $f\le\tau$ means that the contact point $A$ lies between the outer corner and the foot of the inner corner. The corresponding comparison with $\tau$ on wall~$2$ has the same interpretation. Figure~\ref{o:A:fig:patII} shows the two corners, the contacts and the feet for the teardrop cap.

\begin{lemma}[Height between the contacts]\label{o:A:lem:autoII}
At each interior time, choose any contacts $A=y+f v_1$ and $C=y-g v_2$ of the cap with its walls. Then
\[
 f,g\ge0,\qquad f\sin(\gamma-t)+g\sin t=A_2-C_2\le1 .
\]
\end{lemma}
\begin{proof}
Since $A$ lies behind the second wall, $e_2\cdot A=b-sf\le b$. Similarly $e_1\cdot C=a-sg\le a$. The height bound follows since both points lie in $H$.
\end{proof}

\subsection{The signed area}
For a cap of full height the corner starts at $q_2(0)=1/2$ and ends at $q_2(\gamma)=-1/2$. Its vertical velocity satisfies
\[
 s q_2'=(g-\tau)\sin(\gamma-t)+(f-\tau)\sin t .
\]
The height bound controls a different linear combination of the arms. In particular, the two sine weights have exchanged places. Instead of requiring the path to descend monotonically, we use the following containment condition. It says that inside the strip the corner stays in the cap. The ray excluded by a visit then ends at or before the right boundary of the cap at that height. \Cref{o:A:rem:condII} shows that the area bound fails without it.

\begin{definition}\label{o:A:def:WI}
A cap of full height satisfies \textup{(C)} if $q(t)\in K$ whenever $|q_2(t)|<1/2$.
\end{definition}

\begin{definition}\label{o:A:def:QII}
For a cap $K$ of full height write $x_K(h)=\max\{x:(x,h)\in K\}$. Traverse this right boundary upward and the corner path from top to bottom, joining their endpoints horizontally. The signed area of the resulting curve is
\begin{equation}\label{o:A:eq:QIIk}
\mathcal Q_{\rm II}(K)=\int_{-1/2}^{1/2}x_K(h)\dd h+\int_0^\gamma q_1q_2'\dd t .
\end{equation}

\end{definition}
Indeed the horizontal joins contribute nothing to $\oint z_1\dd z_2$. A horizontal translation by $d$ adds $d$ to the first integral and subtracts $d$ from the second since $q_2(\gamma)-q_2(0)=-1$.

\section{Comparing two visits to the same height}\label{o:A:sec:patII-two}
A set of pattern II that does not meet both lines of the strip becomes, after scaling, a set of full height in a hallway that is wider than the strip. So we treat hallways of width $1+\xi$, $\xi\ge0$, from the start. The case $\xi=0$ is the one needed for sets of full height.

\begin{definition}\label{o:A:def:epsII}
Let $K$ be a cap of full height and $\xi\ge0$. Put
\[ q^\xi=y-(1+\xi)w,\qquad F^\xi=f-(1+\xi)\tau,\qquad G^\xi=g-(1+\xi)\tau, \]
\[ \mathcal N_\xi(K)=H\cap\bigcup_{0<t<\gamma}W\big(t,q^\xi(t)\big),\qquad \mathcal A_\xi(K)=\big|K\setminus\mathcal N_\xi(K)\big| . \]
$K$ satisfies ($\mathrm C_\xi$) if $q^\xi(t)\in K$ for every $t$ with $|q^\xi_2(t)|<\frac12$. For $\xi=0$ we write $F=f-\tau$, $G=g-\tau$ (in this chapter not divided by $s$); then $q^0=q$, $\mathcal N_0=\mathcal N$, $\mathcal A_0=\mathcal A$, and ($\mathrm C_0$) is (C).
\end{definition}
The point $q^\xi(t)$ is the inner corner of the hallway of width $1+\xi$ whose outer walls are the support lines $\{e_1\cdot z=a\}$, $\{e_2\cdot z=b\}$ of $K$. By \eqref{o:A:eq:fgII} and \eqref{o:A:eq:wfeet},
\begin{equation}\label{o:A:eq:qeps}
(q^\xi)'=\frac{G^\xi v_1+F^\xi v_2}{s},\qquad q^\xi_2(0)=\tfrac12+\xi,\qquad q^\xi_2(\gamma)=-\tfrac12-\xi ,
\end{equation}
because $y_2(0)=-b(0)=-\frac12$, $y_2(\gamma)=a(\gamma)=\frac12$, $w(0)=(\tau,-1)$ and $w(\gamma)=(\tau,1)$. By \eqref{o:A:eq:wfeet}, the points of the two support lines at time $t$ are
\begin{equation}\label{o:A:eq:wallpts}
\begin{aligned}
y+\varphi_1v_1&=q^\xi+(1+\xi)e_1+\alpha\,v_1, &\alpha&=\varphi_1-(1+\xi)\tau,\\
y-\varphi_2v_2&=q^\xi+(1+\xi)e_2-\beta\,v_2, &\beta&=\varphi_2-(1+\xi)\tau .
\end{aligned}
\end{equation}
By \Cref{o:A:lem:capII}(d) each wall meets the cap, even at the endpoint times. For a contact on wall~$1$ or~$2$ we call $\alpha$ or $\beta$, respectively, its \emph{offset}. This is the signed distance from the perpendicular foot, positive beyond the foot as we move away from the outer corner. At interior times of differentiability the contacts are $A(t),C(t)$ and their offsets are $F^\xi(t),G^\xi(t)$. We allow arbitrary contacts at the other times. The parallel lines $\{e_i(t)\cdot z=e_i(t)\cdot q^\xi(t)\}$ through the inner corner are the \emph{inner walls} $1$ and $2$ at time $t$.

\begin{lemma}[The rightmost visit and the surviving section]\label{o:A:lem:nicheII}
Let $K$ be a cap of full height and $\xi\ge0$. For $|h|<\frac12$ let
\[ x_{\max}(h)=\max\{q^\xi_1(t):\ t\in[0,\gamma],\ q^\xi_2(t)=h\}. \]
\begin{enumerate}[label=(\alph*)]
\item If $z\in H$, $|z_2|<\frac12$ and $z_1<x_{\max}(z_2)$, then $z\in\mathcal N_\xi(K)$. Hence $\mathcal A_\xi(K)\le\int_{-1/2}^{1/2}(x_K-x_{\max})_+\dd h$.
\item Fix $0<t<\gamma$ with $|q^\xi_2(t)|<1/2$. If $K\setminus W(t,q^\xi(t))$ meets both edges of the strip, then $q^\xi(t)\in K$. In particular, if $K\setminus\mathcal N_\xi(K)$ contains a point of each of the two lines $z_2=\pm\frac12$, then $K$ satisfies \textup{($\mathrm C_\xi$)}; that is, $x_{\max}\le x_K$ on $(-\frac12,\frac12)$.
\end{enumerate}
\end{lemma}
\begin{proof}
By \eqref{o:A:eq:qeps} and continuity, the level set $\{q^\xi_2=h\}$ is a nonempty compact subset of $(0,\gamma)$, so the maximum exists; $x_{\max}$ is upper semicontinuous, hence measurable.

(a) Choose $t\in(0,\gamma)$ with $q^\xi(t)=(x_{\max}(z_2),z_2)$. Then $z-q^\xi(t)=-(r,0)$ with $r>0$, so $e_1\cdot(z-q^\xi)=-r\sin(\gamma-t)<0$ and $e_2\cdot(z-q^\xi)=-r\sin t<0$. So $z\in H\cap W(t,q^\xi(t))\subset\mathcal N_\xi(K)$. The points of $K\setminus\mathcal N_\xi(K)$ at a height $|h|<\frac12$ therefore have $x_{\max}(h)\le z_1\le x_K(h)$.

(b) Suppose $q:=q^\xi(t)=(x^*,h^*)\notin K$ at such a time. Then $x^*>x_K(h^*)$ by Lemma~\ref{o:A:lem:capII}(c). Every point of $K$ at the height $h^*$ has $z_1\le x_K(h^*)<x^*$ and therefore lies in $W$, by the computation in (a). Now write
\[
 K\setminus W=K_1\cup K_2,\qquad K_i=K\cap\{z:e_i\cdot(z-q)\ge0\}.
\]
Each $K_i$ is convex and misses the line $z_2=h^*$, so it lies entirely on one side of that line. Their union meets both edges of the strip by hypothesis. Thus $K_1$ and $K_2$ lie on opposite sides and are disjoint.

But then the two contacts are too far apart vertically. Choose $A=y+fv_1$ and $C=y-gv_2$ as in \Cref{o:A:lem:autoII}. They belong to $K_1$ and $K_2$ respectively. Since $A\notin K_2$ and $C\notin K_1$,
\[
 1+\xi-sf=e_2\cdot(A-q)<0,\qquad
 1+\xi-sg=e_1\cdot(C-q)<0.
\]
Thus both arms exceed $(1+\xi)/s$. By the height bound,
\[
 1\ge A_2-C_2>(1+\xi)\frac{\sin(\gamma-t)+\sin t}{\sin\gamma}\ge1 ,
\]
a contradiction.
\end{proof}
Only the two convex pieces of $K\setminus W$ at a single time enter this argument. The surviving set $K\setminus\mathcal N_\xi(K)$ may be disconnected and may miss intermediate heights. The two extreme heights are essential by Remark~\ref{o:A:rem:condII}.

\begin{lemma}[Scaling]\label{o:A:lem:scaleII}
Let $S\subset H$ be compact and of pattern II, with $\min_Sz_2=m-\frac\mu2$ and $\max_Sz_2=m+\frac\mu2$, $0<\mu\le1$. Let $\Theta(z)=(z-(0,m))/\mu$ and $1+\xi=1/\mu$. Then $K_1=\Theta(K(S))$ is a cap of full height, $\Theta(S)\subset K_1\setminus\mathcal N_\xi(K_1)$, and
\[ |S|\le\mu^2\,\mathcal A_\xi(K_1). \]
Moreover, $K_1$ satisfies \textup{($\mathrm C_\xi$)}.
\end{lemma}
\begin{proof}
The supporting lines at times $0$ and $\gamma$ include the two horizontal lines through the lowest and highest points of $S$. Thus the defining half-planes already cut out $K(S)$ inside $\Theta^{-1}(H)$. The map $\Theta$ preserves normals and takes supporting lines to supporting lines. Their images therefore cut out a cap $K_1$ of full height, with outer corner $\Theta(y)$.

The same map widens each hallway by the factor $1/\mu$. Its inner corner becomes
\[
 \Theta(q)=\Theta(y)-(1+\xi)w,
\]
and its excluded wedge is the image of the old wedge. Hence \Cref{o:A:lem:capII}(a) gives $\Theta(S)\subset K_1\setminus\mathcal N_\xi(K_1)$. Taking areas gives the bound. Since $\Theta(S)$ meets both horizontal lines, \Cref{o:A:lem:nicheII}(b) gives $(\mathrm C_\xi)$.
\end{proof}

An upward crossing of a level requires at least one positive offset. The following comparison explains why this helps. If the lower contact has nonnegative offset, the corner cannot return to that level farther to the right. Otherwise the lower contact at the first visit and the upper contact at the second would be more than a unit apart vertically. Reflection gives the corresponding restriction on earlier visits.

\begin{lemma}[Two positions of the inner corner]\label{o:A:lem:twoII}
Let $K$ be a cap of full height, $\xi\ge0$, and $0\le t_1<t_2\le\gamma$ with
\[ q^\xi(t_1)=(x_1,h),\qquad q^\xi(t_2)=(x_2,h). \]
Put $\delta=t_2-t_1$ and $\bar t=\frac12(t_1+t_2)$.
\begin{enumerate}[label=(\alph*)]
\item Let $A^\ast$ be a point of $K$ on wall $1$ at time $t_2$, with offset $\alpha$. Then
\begin{equation}\label{o:A:eq:twoa}
\sin(\gamma-t_1)\,(x_2-x_1)\ \le\ (1+\xi)(1-\cos\delta)+\alpha\sin\delta .
\end{equation}
If $x_2>x_1$, then $\alpha>-(1+\xi)\tan\frac\delta2$ and $h\le\frac12-(1+\xi)\dfrac{\cos(\gamma-\bar t)}{\cos(\delta/2)}$.
\item Let $C^\ast$ be a point of $K$ on wall $2$ at time $t_1$, with offset $\beta$. Then
\begin{equation}\label{o:A:eq:twob}
\sin t_2\,(x_1-x_2)\ \le\ (1+\xi)(1-\cos\delta)+\beta\sin\delta .
\end{equation}
If $x_1>x_2$, then $\beta>-(1+\xi)\tan\frac\delta2$ and $h\ge-\frac12+(1+\xi)\dfrac{\cos\bar t}{\cos(\delta/2)}$.
\item If $h\ge\frac12$ then $x_2\le x_1$. If $h\le-\frac12$ then $x_1\le x_2$.
\item If $K$ has a point on wall $2$ at time $t_1$ with offset $\beta\ge0$, then $x_2\le x_1$. If $K$ has a point on wall $1$ at time $t_2$ with offset $\alpha\ge0$, then $x_1\le x_2$.
\end{enumerate}
Part (a) and the first implications in (c),(d) still hold if $(x_2,h)$ is any point $p$ of the inner wall $1$ at $t_2$, with $\alpha$ measured from $p+(1+\xi)e_1(t_2)$.
\end{lemma}
\begin{proof}
The reflection $\varrho(z_1,z_2)=(z_1,-z_2)$ with time reversal $t\mapsto\gamma-t$ interchanges the two walls and preserves their offsets, since $\varrho e_1(t)=e_2(\gamma-t)$ and $\varrho v_1(t)=-v_2(\gamma-t)$. Thus (b) follows from (a), and it suffices to prove the first implications of (c),(d).

For $t_1<t_2$ take any point $p$ of the inner wall $1$ at $t_2$ and write $A^\ast=p+(1+\xi)e_1(t_2)+\alpha v_1(t_2)$. Testing this support point against the outer wall $1$ at $t_1$ gives
\begin{equation}\label{o:A:eq:walltest}
 e_1(t_1)\cdot\big(p-q^\xi(t_1)\big)
 \le (1+\xi)(1-\cos\delta)+\alpha\sin\delta ,
\end{equation}
since $e_1(t_1)\cdot v_1(t_2)=-\sin\delta$. For $p=(x_2,h)$ this gives \eqref{o:A:eq:twoa}. If $x_2>x_1$ then $\alpha>-(1+\xi)\tan(\delta/2)$, so
\[
 \frac12\ge A^\ast_2=h+(1+\xi)\cos(\gamma-t_2)+\alpha\sin(\gamma-t_2)
 \ge h+(1+\xi)\frac{\cos(\gamma-\bar t)}{\cos(\delta/2)} .
\]
This proves (a) and excludes $h\ge1/2$, giving (c).

(d) Let $C^\ast$ be a point on wall $2$ at time $t_1$ with offset $\beta\ge0$, and suppose $x_2>x_1$. Then $C^\ast_2=h-(1+\xi)\cos t_1-\beta\sin t_1\le h-(1+\xi)\cos t_1$, and $C^\ast_2\ge-\frac12$. With the bound for $h$ in (a) (for any point of $K$ on wall $1$ at time $t_2$):
\[ (1+\xi)\Big[\cos t_1+\frac{\cos(\gamma-\bar t)}{\cos(\delta/2)}\Big]\le1 . \]
But $\gamma-\bar t=(\gamma-t_1)-\frac\delta2$, so $\frac{\cos(\gamma-\bar t)}{\cos(\delta/2)}=\cos(\gamma-t_1)+\sin(\gamma-t_1)\tan\frac\delta2>\cos(\gamma-t_1)$, and
\begin{equation}\label{o:A:eq:cossum}
\cos t+\cos(\gamma-t)=2\cos\tfrac\gamma2\cos\big(t-\tfrac\gamma2\big)\ \ge\ 2\cos^2\tfrac\gamma2=1+\cos\gamma>1\qquad(0\le t\le\gamma).
\end{equation}
This contradiction proves (d).
\end{proof}
\begin{lemma}[Outside the strip]\label{o:A:lem:bandII}
Let $K$ be a cap of full height, $\xi\ge0$ and $t\in[0,\gamma]$.
\begin{enumerate}[label=(\alph*)]
\item If $q^\xi_2(t)\ge\frac12$, then $q^\xi_1(t)\le q^\xi_1(0)+\big(\frac12+\xi-q^\xi_2(t)\big)\cot\gamma$.
\item If $q^\xi_2(t)\le-\frac12$, then $q^\xi_1(t)\le q^\xi_1(\gamma)+\big(q^\xi_2(t)+\frac12+\xi\big)\cot\gamma$.
\end{enumerate}
\end{lemma}
\begin{proof}
By reflection and time reversal it suffices to prove (a). Take a support point $A$ on wall $1$ at $t$. Since $A_2\le1/2\le q^\xi_2(t)$, \eqref{o:A:eq:wallpts} gives $t<\gamma$ and $\alpha\le-(1+\xi)\cot(\gamma-t)$. For $t>0$, \eqref{o:A:eq:walltest} with $t_1=0$, $t_2=t$ and $p=q^\xi(t)$ yields
\[
 e_1(0)\cdot\big(q^\xi(t)-q^\xi(0)\big)
 \le(1+\xi)\sin t\left(\tan\frac t2-\cot(\gamma-t)\right)\le0
\]
because $t/2\le\pi/2-\gamma+t<\pi/2$. This also holds at $t=0$. Now use $e_1(0)=(\sin\gamma,\cos\gamma)$ and \eqref{o:A:eq:qeps}.
\end{proof}

\section{The area bound}\label{o:A:sec:patII-area}
The corner can cross the same height several times. The rightmost crossing excludes the longest horizontal ray, whereas every crossing contributes to the signed area. To compare the two, we pair crossings on either side of a rightmost descent.

For a Lipschitz path $p$, a \emph{crossing} of the height $h$ is a time $t$ with $p_2(t)=h$, and $p_1(t)$ is its \emph{abscissa}. It is an \emph{up-crossing} if $p_2'(t)>0$ and a \emph{down-crossing} if $p_2'(t)<0$. The proof below shows that almost every height has finitely many crossings, each of one of these two kinds. Crossings are ordered by time.

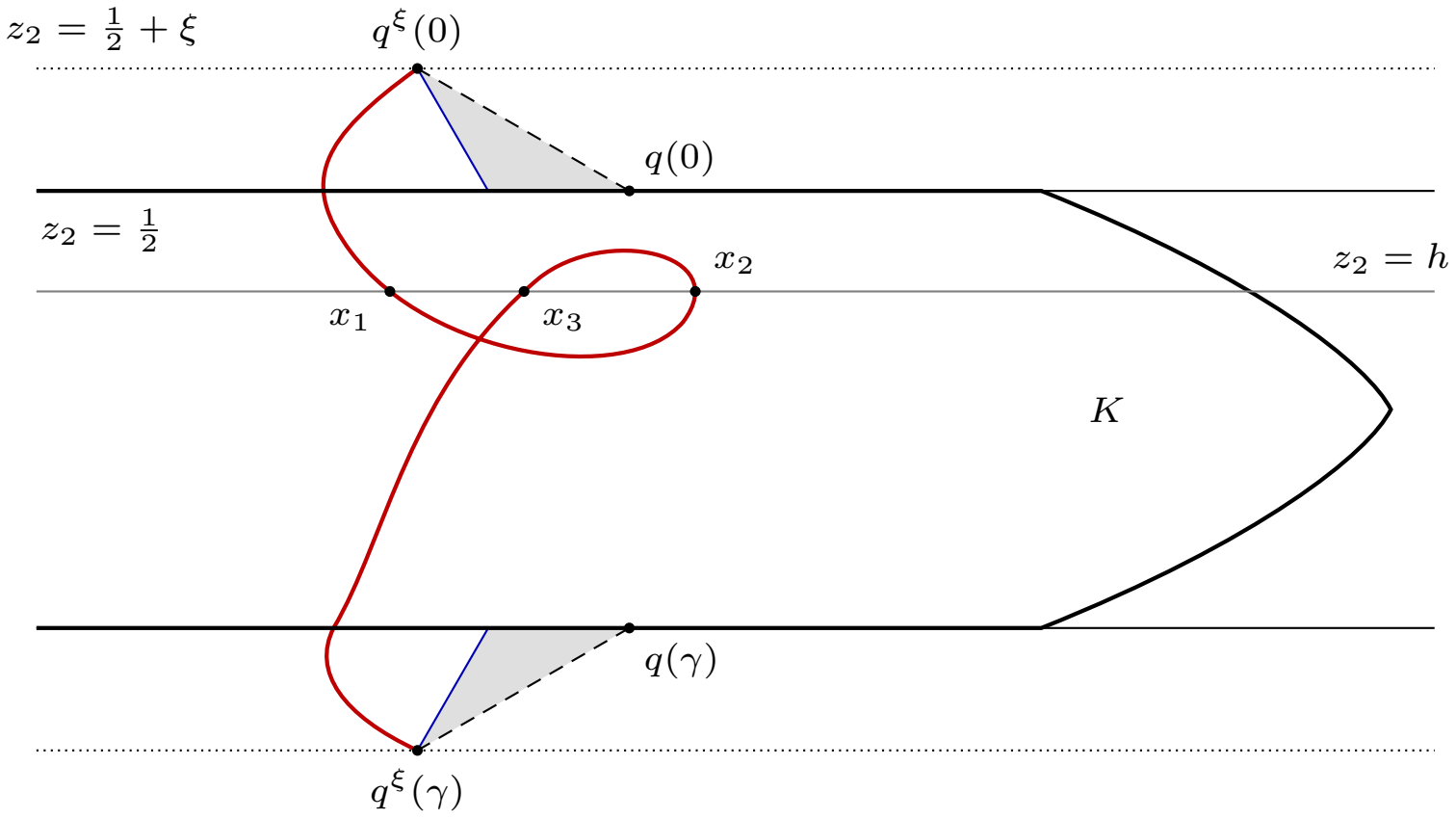
\begin{figure}[ht]
\centering
\begin{tikzpicture}[scale=3.0]
\def\e{0.28}
\draw[thin] (-2.1,0.5) -- (1.1,0.5);
\draw[thin] (-2.1,-0.5) -- (1.1,-0.5);
\draw[thin,densely dotted] (-2.1,0.5+\e) -- (1.1,0.5+\e);
\draw[thin,densely dotted] (-2.1,-0.5-\e) -- (1.1,-0.5-\e);
\fill[gray!25] (-1.066,0.5) -- (-0.743,0.5) -- (-1.228,0.5+\e) -- cycle;
\fill[gray!25] (-1.066,-0.5) -- (-0.743,-0.5) -- (-1.228,-0.5-\e) -- cycle;
\draw[blue!70!black] (-1.228,0.5+\e) -- (-1.066,0.5);
\draw[blue!70!black] (-1.228,-0.5-\e) -- (-1.066,-0.5);
\draw[densely dashed] (-0.743,0.5) -- (-1.228,0.5+\e);
\draw[densely dashed] (-0.743,-0.5) -- (-1.228,-0.5-\e);
\draw[thick,red!75!black] (-1.228,0.5+\e) .. controls (-1.45,0.62) and (-1.5,0.52) .. (-1.38,0.36)
 .. controls (-1.2,0.12) and (-0.75,0.05) .. (-0.62,0.2)
 .. controls (-0.5,0.36) and (-0.8,0.42) .. (-0.95,0.3)
 .. controls (-1.25,0.05) and (-1.3,-0.3) .. (-1.42,-0.5)
 .. controls (-1.47,-0.6) and (-1.4,-0.7) .. (-1.228,-0.5-\e);
\draw[thick] (-2.1,0.5) -- (0.2,0.5) .. controls (0.7,0.3) and (0.95,0.1) .. (1.0,0.0) .. controls (0.95,-0.1) and (0.7,-0.3) .. (0.2,-0.5) -- (-2.1,-0.5);
\draw[thin,gray] (-2.1,0.27) -- (1.1,0.27);
\fill (-1.291,0.27) circle (0.35pt) node[below left=0pt] {\scriptsize $x_1$};
\fill (-0.592,0.27) circle (0.35pt) node[above right=0pt] {\scriptsize $x_2$};
\fill (-0.984,0.27) circle (0.35pt) node[below right=0pt] {\scriptsize $x_3$};
\fill (-1.228,0.5+\e) circle (0.35pt) node[above] {\scriptsize $q^\xi(0)$};
\fill (-1.228,-0.5-\e) circle (0.35pt) node[below] {\scriptsize $q^\xi(\gamma)$};
\fill (-0.743,0.5) circle (0.35pt) node[above right=-1pt] {\scriptsize $q(0)$};
\fill (-0.743,-0.5) circle (0.35pt) node[below right=-1pt] {\scriptsize $q(\gamma)$};
\node at (0.35,0.0) {\scriptsize $K$};
\node at (1.0,0.27) [above] {\scriptsize $z_2=h$};
\node at (-1.95,0.5+\e) [above] {\scriptsize $z_2=\frac12+\xi$};
\node at (-1.95,0.5) [below] {\scriptsize $z_2=\frac12$};
\end{tikzpicture}
\caption{Pairing crossings and completing the path ($\gamma=60^\circ$, schematic). At height $h$ the red path crosses down at $x_1$, up at $x_2$ and down at $x_3$. Pairing $x_1$ with $x_2$ leaves the rightmost down-crossing $x_3$, so $\sigma(h)=x_1-x_2+x_3\le x_3$. The blue lines bound the path outside the strip by Lemma~\ref{o:A:lem:bandII}. The dashed segments run from $q(0)$ to $q^\xi(0)=q(0)-\xi w(0)$ and from $q(\gamma)$ to $q^\xi(\gamma)$. Each gray triangle has area $\xi^2/(2\sin\gamma)$, accounting together for the term $-1/s$ in $N_0$.}\label{o:A:fig:epsII}
\end{figure}

\begin{lemma}[Pairing crossings across a strip]\label{o:A:lem:pairing}
Let $K$ be a cap of full height, $S\subset K$ measurable, and $p$ a Lipschitz path from the upper edge of $H$ to the lower edge. Suppose the following hold at almost every height $h$.
\begin{enumerate}[label=\textup{(\roman*)},nosep]
\item Inside the strip every crossing lies in $K$, and every point of $S$ at height $h$ lies weakly to the right of every crossing.
\item Inside the strip each up-crossing lies weakly to the right of all earlier crossings at that height or of all later ones.
\item In time order the crossing abscissae are nonincreasing at heights above the strip and nondecreasing at heights below it.
\end{enumerate}
Then
\[
 |S|\le\int_{-1/2}^{1/2}x_K(h)\dd h+\int p_1\dd p_2 .
\]
\end{lemma}
\begin{proof}
Almost every height is regular, meaning that the path visits it only finitely many times and $p_2'$ exists and is nonzero at every visit. Indeed the one-dimensional area formula \cite[Section~3.3]{evansgariepy} for $p_2$ gives an integrable count and shows that the critical values form a null set. Lipschitz continuity also lets us discard the heights of any null set of times, including times of nondifferentiability.

At a regular height let $\sigma(h)$ be the sum of the abscissae of the down-crossings minus the corresponding sum for up-crossings. Applying the same formula with weight $p_1\,\mathrm{sgn}\,p_2'$ gives
\[
 \int p_1\dd p_2=-\int_\R\sigma(h)\dd h .
\]
Inside the strip the crossings alternate, starting and ending down. Leave a rightmost down-crossing unpaired (Figure~\ref{o:A:fig:epsII}). Pair each earlier down-crossing with the up-crossing immediately after it, and each later one with the up-crossing immediately before it. The up-crossing lies in time between its partner and the unpaired crossing. By (ii) it lies at least as far right as its partner. Thus each pair contributes at most zero, and $\sigma(h)$ is at most the abscissa of the unpaired crossing. By (i) the section of $S$ has length at most $x_K(h)-\sigma(h)$.

Outside the strip pair consecutive crossings starting with the first. Above the strip each pair goes up then down, and below it each pair goes down then up. In both cases (iii) gives $\sigma(h)\le0$. Integrating the section bound now proves the claim.
\end{proof}

\begin{theorem}[The area bound]\label{o:A:thm:condII}
Let $K$ be a cap of full height and $\xi\ge0$, and suppose that $K$ satisfies \textup{($\mathrm C_\xi$)}. Then
\begin{equation}\label{o:A:eq:areaeps}
\mathcal A_\xi(K)\ \le\ \mathcal Q_{\rm II}(K)-\frac\xi s\int_0^\gamma(F+G)\dd t+\xi^2N_0,\qquad N_0=\frac{\gamma}{1+c}-\frac1s .
\end{equation}
In particular, every cap $K$ of full height that satisfies \textup{(C)} has $\mathcal A(K)\le\mathcal Q_{\rm II}(K)$.
\end{theorem}
\begin{proof}
The path $q^\xi$ starts and ends a distance $\xi$ outside the strip. Complete it along the inner walls at the endpoint times, as in Figure~\ref{o:A:fig:epsII}. Prepend the segment from $(q^\xi_1(0)+\xi\cot\gamma,1/2)$ to $q^\xi(0)$ and append the segment from $q^\xi(\gamma)$ to $(q^\xi_1(\gamma)+\xi\cot\gamma,-1/2)$.

We check \Cref{o:A:lem:pairing} for this path and $S=K\setminus\mathcal N_\xi(K)$. Inside the strip only $q^\xi$ contributes. Condition (i) follows from $(\mathrm C_\xi)$ and \Cref{o:A:lem:nicheII}(a). Discard the heights where $a$ or $b$ fails to be differentiable at a visit. At an up-crossing \eqref{o:A:eq:qeps} gives
\[
 0<s(q^\xi_2)'=G^\xi\sin(\gamma-t)+F^\xi\sin t .
\]
By \Cref{o:A:lem:twoII}(d), a positive $G^\xi$ puts all later crossings weakly to the left, and a positive $F^\xi$ does the same for earlier crossings. This proves (ii). Outside the strip, part (c) of that lemma gives (iii) on the rotating path. By \Cref{o:A:lem:bandII} the added segments supply a rightmost crossing wherever they occur, first above the strip and last below it. This preserves (iii).

The two segments each rise by $\xi$. Integrating their first coordinates by the trapezoid rule gives the completed path integral
\[
 I(\xi)=\int_0^\gamma q^\xi_1(q^\xi_2)'\dd t
   +\xi\big(q^\xi_1(0)+q^\xi_1(\gamma)\big)
   +\xi^2\cot\gamma .
\]
Thus $\mathcal A_\xi(K)\le\int_{-1/2}^{1/2}x_K(h)\dd h+I(\xi)$. At $\xi=0$ this is the desired bound by \eqref{o:A:eq:QIIk}.

For a wider hallway, differentiate $I$ with respect to the width. Since $\partial_\xi q^\xi=-w$, integration by parts gives
\[
 \frac{\dd}{\dd\xi}\int_0^\gamma q^\xi_1(q^\xi_2)'\dd t
 =-[q^\xi_1w_2]_0^\gamma-\int_0^\gamma w\times(q^\xi)'\dd t .
\]
The boundary term cancels the endpoint sum from differentiating the segment integrals, since $w(0)=(\tau,-1)$ and $w(\gamma)=(\tau,1)$. Now $w\times q'=(F+G)/s$ by \eqref{o:A:eq:wfeet}, and $w$ rotates at unit speed, so $w\times w'=|w|^2=2/(1+c)$. Thus
\[
 I'(\xi)=-\frac1s\int_0^\gamma(F+G)\dd t+
 2\xi\left(\frac{\gamma}{1+c}-\tau+\cot\gamma\right).
\]
The parentheses equal $N_0$ since $\tau-\cot\gamma=1/s$. Integration from zero gives \eqref{o:A:eq:areaeps}.
\end{proof}
\begin{remark}\label{o:A:rem:condII}
If $q$ descends monotonically, the pairing argument reduces to the change of variables $h=q_2(t)$. In general $\sigma$ may fall short of $x_{\max}$, leaving slack in the bound.

Containment is essential. Without (C), at a height with $x_{\max}>x_K$ the section is empty but $x_K-\sigma$ may be negative. Correcting just these sections gives
\begin{equation}\label{o:A:eq:defectII}
\mathcal A(K)\ \le\ \mathcal Q_{\rm II}(K)+\int_{\{x_{\max}>x_K\}}(\sigma-x_K)_+\dd h .
\end{equation}
In fact the error without (C) is unbounded at every fixed angle. For $D>\cot\gamma$ take the full-height cap
\[
 K_D=\{(x,h)\in H:x\le D(h-\tfrac12)\}.
\]
The sloping line has normal $e_2(\arctan(1/D))$, so this is a cap in the sense of \Cref{o:A:def:capII}. Write $Z=(0,1/2)$. The first wall always supports at $Z$. The second supports at $Z$ or at $(-D,-1/2)$, with support value $e_2(t)\cdot Z+(\cos t-D\sin t)_+$. Since $e_2\cdot v_1=-s$, we obtain
\[
 q(t)=Z-w(t)-s^{-1}(\cos t-D\sin t)_+v_1(t).
\]
The scalar factor in parentheses decreases from one to zero. Thus both the supremum norm and total variation of $q$ are bounded independently of $D$. In \eqref{o:A:eq:QIIk} the path integral is bounded by $\sup|q_1|$ times the variation of $q_2$, whereas $\int x_{K_D}=-D/2$. Hence $\mathcal Q_{\rm II}(K_D)=-D/2+O_\theta(1)$ and $\mathcal A(K_D)\ge0$. For large $D$ the area bound fails, so (C) fails by \Cref{o:A:thm:condII}. For the caps $K(S)$ of sets of pattern II, condition ($\mathrm C_\xi$) holds after the scaling of Lemma~\ref{o:A:lem:scaleII}.
\end{remark}

\section{The signed area as a quadratic polynomial}
We now express $\mathcal Q_{\rm II}$ through the support data $(a,b)$. For smooth data it is the signed area of an explicit closed curve, hence a polynomial of degree two in the data (\Cref{o:A:lem:smoothII}). We compute its quadratic part (\Cref{o:A:lem:Q2II}) and then extend both formulas to arbitrary caps (\Cref{o:A:lem:denseII}).

We write $\mathcal J(p)=\frac12\int_0^\gamma p\times p'\dd t$ for a curve $p$ on $[0,\gamma]$, and $\mathcal J(P_1,P_2)=\frac12P_1\times P_2$ for a segment.

\subsection{Smooth data}
Let $\mathcal H=C^2([0,\gamma])^2$ and
\[ \mathcal H_1=\{(a,b)\in\mathcal H:a(\gamma)=b(0)=\tfrac12\},\qquad \mathcal H_0=\{(a,b)\in\mathcal H:a(\gamma)=b(0)=0\}. \]
For any $d=(a,b)\in\mathcal H$ define $y,q,f,g,A,C$ by the formulas above, and the \emph{tip} $V$ as the intersection of the lines $\{e_1(0)\cdot z=a(0)\}$ and $\{e_2(\gamma)\cdot z=b(\gamma)\}$. Since $e_1(0)=(s,-c)$ and $e_2(\gamma)=(s,c)$,
\[ V=\Big(\frac{a(0)+b(\gamma)}{2s},\ \frac{b(\gamma)-a(0)}{2c}\Big). \]
All these points are linear in $d$, except $q=y-w$, which is affine. We have $A'=\rho_1v_1$, $C'=\rho_2v_2$ with $\rho_1=a+a''$, $\rho_2=b+b''$. Let $\Gamma_d$ be the closed curve
\[ q\ (t:0\to\gamma)\ \to\ C(0)\ \to\ C\ (t:0\to\gamma)\ \to\ V\ \to\ A(0)\ \to\ A\ (t:0\to\gamma)\ \to\ q(0), \]
with straight segments between the pieces, and
\begin{equation}\label{o:A:eq:QdII}
\begin{aligned}
\mathcal Q(d)=\mathcal J(\Gamma_d)
 &={}\mathcal J(q)+\mathcal J(C)+\mathcal J(A)\\
 &\quad+\tfrac12\big[q(\gamma)\times C(0)+C(\gamma)\times V\\
 &\hspace{4.3em}{}+V\times A(0)+A(\gamma)\times q(0)\big].
\end{aligned}
\end{equation}
$\mathcal Q$ is a polynomial of degree $2$ on $\mathcal H$. Its homogeneous quadratic part $\mathcal Q_2$ is obtained by replacing $w$ by $0$, so for $d_0\in\mathcal H$ and $L\in\mathcal H$
\begin{equation}\label{o:A:eq:expandII}
\mathcal Q(d_0+L)=\mathcal Q(d_0)+D\mathcal Q(d_0)[L]+\mathcal Q_2(L).
\end{equation}
A \emph{smooth cap} is given by $d\in\mathcal H_1$ with $\rho_1,\rho_2\ge0$ such that $A(0)-V$ is a nonnegative multiple of $v_1(0)$ and $V-C(\gamma)$ a nonnegative multiple of $v_2(\gamma)$.

\begin{lemma}\label{o:A:lem:smoothII}
For a smooth cap $d$, the curve consisting of the half-line $\{z_2=-\frac12,\ z_1\le C(0)_1\}$, the arc $C$, the segments $[C(\gamma),V]$ and $[V,A(0)]$, the arc $A$, and the half-line $\{z_2=\frac12,\ z_1\le A(\gamma)_1\}$ bounds a cap $K_d$ of full height with data $d$, and $\mathcal Q_{\rm II}(K_d)=\mathcal Q(d)$.
\end{lemma}
\begin{proof}
$C(0)$ lies on the lower line because $e_2(0)\cdot C(0)=b(0)$, and $A(\gamma)$ on the upper line. Along the curve the tangent direction is $u_0$, then $u_t$ ($t:0\to\gamma$) on $C$, then $u_\gamma$, $u_{\pi-\gamma}$ on the two segments, then $u_{\pi-\gamma+t}$ on $A$, then $u_\pi$. It increases from $0$ to $\pi$ (here $\gamma\le\pi-\gamma$). So the curve bounds a closed convex set $K_d\subset H$, with outward normal $e_2(t)$ at $C(t)$ and $e_1(t)$ at $A(t)$. Hence its support values are $e_2\cdot C=b$ and $e_1\cdot A=a$, and $K_d$ is the intersection of $H$ with its supporting half-planes at the points of the two arcs (at $V$ the two half-planes with normals $e_2(\gamma)$ and $e_1(0)$ suffice). So $K_d$ is a cap with data $d$.

On a closed curve $\mathcal J=\oint z_1\dd z_2$. The horizontal joins contribute zero, and the right boundary contributes $\int_{-1/2}^{1/2}x_K(h)\dd h$. Adding the corner path gives \eqref{o:A:eq:QIIk}.
\end{proof}

\begin{lemma}[The contribution of the tip]\label{o:A:lem:tip-form}
Let $0<b_*\le\gamma$ and consider the homogeneous data with $b(0)=a(b_*)=0$ on $[0,b_*]$. Join $C(b_*)$ to $A(0)$ through the intersection $V$ of their supporting lines. Close the other ends through the origin, so the three arcs $y,C,A$ are traversed in increasing time. Their total signed area, including the joins, is
\[
 3\mathcal J(y)-\frac12\int_0^{b_*}(f^2+g^2)\dd t
 +\frac12V\times\big(y(0)-y(b_*)\big).
\]
\end{lemma}
\begin{proof}
Here \emph{homogeneous} means that $w$ is replaced by $0$: the data $(a,b)\in C^2([0,b_*])^2$ define $y,f,g,A,C$ by the linear formulas of \Cref{o:A:sec:patII-arms}, and $y$ takes the place of the corner path. All integrals, including $\mathcal J(y)$, are over $[0,b_*]$. Since $b(0)=0$, the points $y(0)$ and $C(0)$ lie on the line $\{e_2(0)\cdot z=0\}$. Since $a(b_*)=0$, the points $y(b_*)$ and $A(b_*)$ lie on the line $\{e_1(b_*)\cdot z=0\}$. The closed curve is
\[
 y\ \to\ 0\ \to\ C(0)\ \to\ C\ \to\ V\ \to\ A(0)\ \to\ A\ \to\ 0\ \to\ y(0),
\]
with each arc traversed from $t=0$ to $t=b_*$. The four segments through the origin have zero signed area.

Write $\mathcal I_{e_i}$ for \eqref{eq:joined-arc} on the normal interval $e_i(t)$, $0\le t\le b_*$. The two joined arcs contribute $\mathcal I_{e_2}(b;0,V)+\mathcal I_{e_1}(a;V,0)$. On either arc put $p=e_i\cdot y$, $z=v_i\cdot y$. By \eqref{u2:eq:pwx}, an arc with endpoints $Z_0,Z_{b_*}$ contributes
\[
 2\mathcal I_{e_i}(p;Z_0,Z_{b_*})
 =2\mathcal J(y)-\int_0^{b_*}(p'-z)^2\dd t+[y\times Z_t]_0^{b_*}.
\]
Indeed, the endpoint term is $p(Z_t\cdot v_i-z)$, since $e_i\cdot Z_t=p$. The squares are $g^2$ and $f^2$. Only the two terms at $V$ survive, and the third arc contributes $\mathcal J(y)$.
\end{proof}

\begin{lemma}[Quadratic part]\label{o:A:lem:Q2II}
For $L=(a,b)\in\mathcal H_0$, with $y,f,g$ computed from $L$ and $\lambda=y_1(\gamma)-y_1(0)=\dfrac{b(\gamma)-a(0)}{s}$,
\[ \mathcal Q_2(L)=3\mathcal J(y)-\frac12\int_0^\gamma(f^2+g^2)\dd t-\frac{s}{4|c|}\,\lambda^2 . \]
\end{lemma}
\begin{proof}
In the quadratic part of \eqref{o:A:eq:QdII}, $q$ becomes $y$. Both end joins lie on the horizontal axis, so they may pass through the origin. Apply \Cref{o:A:lem:tip-form} with $b_*=\gamma$. The tip contributes $\lambda V_2/2=s\lambda^2/(4c)$.
\end{proof}
Each of the three curves $q,A,C$ contributes a copy of $\mathcal J(y)$. This term can have either sign. To prove concavity we must show how the motion of the contacts and the displacement of the tip control it.

\subsection{General caps}
The same formula works when the boundary has edges or singular curvature. We include a shorter interval here for use in the next chapter.

\begin{lemma}[The right boundary in support data]\label{o:A:lem:denseII}
Let $0<b_*\le\gamma$ and suppose a full-height cap is cut out in $H$ by the two families of support lines for $0\le t\le b_*$. Let $V$ be the intersection of the support lines with normals $e_2(b_*)$ and $e_1(0)$. Choose $P$ on the lower horizontal line and $Q$ on the upper horizontal line with $e_1(b_*)\cdot Q=a(b_*)$. The path from $P$ horizontally to the right boundary, up that boundary and horizontally to $Q$ has signed area
\begin{equation}\label{o:A:eq:right-boundary}
 \mathcal I_{e_2}(b;P,V)+\mathcal I_{e_1}(a;V,Q).
\end{equation}
In particular, for $b_*=\gamma$,
\[
 \mathcal Q_{\rm II}(K)=\mathcal J(q)+
 \mathcal I_{e_2}(b;q(\gamma),V)+\mathcal I_{e_1}(a;V,q(0)).
\]
This gives the continuous extension of \eqref{o:A:eq:QdII} to $W^{1,2}$ data satisfying the same endpoint conditions.
\end{lemma}
\begin{proof}
Truncate far to the left as in \Cref{o:A:lem:capII}(d). The defining normals are the two closed arcs, the verticals and the leftward horizontal. All gaps are shorter than $\pi$. By \Cref{lem:normal-gaps} the gap from $e_2(b_*)$ to $e_1(0)$ has a common vertex $V$. If $b_*<\gamma$, the gap from $e_1(b_*)$ to the upward vertical likewise gives $Q$ as the upper right vertex. The right boundary then ends at $Q$ with an edge on the line $\{e_1(b_*)\cdot z=a(b_*)\}$, and the last horizontal piece is empty. If $b_*=\gamma$, the point $Q$ is arbitrary on the upper line.

Thus \Cref{z:lem:bilin} gives \eqref{o:A:eq:right-boundary}, including any edges on the end lines. For the full turn choose $P=q(\gamma)$ and $Q=q(0)$ and close with $q$. Integrating $z_1\dd z_2$ around the resulting curve gives \eqref{o:A:eq:QIIk}.

For $C^2$ data the signed-curve assertion of \Cref{z:lem:bilin} gives exactly \eqref{o:A:eq:QdII}, regardless of convexity. The new expression is continuous in $W^{1,2}$, since $q$ depends affinely on the data and $V$ only on their traces. Smooth functions with the prescribed values are dense on either interval. Indeed, approximate each derivative in $L^2$ by smooth functions and integrate from the endpoint where the value is prescribed.
\end{proof}

\section{The teardrop cap is stationary}
We chose the three arcs of the teardrop to balance at each time. We can now see what that balance means for the functional. Extend the teardrop horizontally to the left and take its support data on the two arcs of normals. Moving either wall changes the signed area on the outer arc and on the corner path by opposite amounts. In this section $A$, $C$, $q$, $\varrho_A$ and $\varrho_C$ are the arcs and radii of the teardrop from \Cref{o:A:def:td}, with its tip at the origin.

\begin{proposition}[The teardrop cap]\label{o:A:prop:tearcap}
Let $d_T=(a_T,b_T)$ with $a_T=e_1\cdot A$, $b_T=e_2\cdot C$.
\begin{enumerate}[label=(\alph*)]
\item $d_T$ is a smooth cap, with $\rho_1=\varrho_A$, $\rho_2=\varrho_C$ and $V=A(0)=C(\gamma)$. Its cap $K_T=K_{d_T}$ is $T_\theta$ extended to the left, $K_T=\{z-(r,0):z\in T_\theta,\ r\ge0\}$, and $q_{K_T}=q$.
\item Its arm lengths are $f_T=\tau-s\varrho_C$ and $g_T=\tau-s\varrho_A$. So $f_T,g_T\le\tau-\ell$, and $q_2$ decreases strictly and $K_T$ satisfies \textup{(C)}.
\item $D\mathcal Q(d_T)[L]=0$ for every $L\in\mathcal H_0$.
\item $K_T\setminus\mathcal N(K_T)=T_\theta$ and $\mathcal Q(d_T)=\mathcal Q_{\rm II}(K_T)=\mathcal A(K_T)=\Tarea(\theta)$.
\end{enumerate}
\end{proposition}
\begin{proof}
(a) $a_T'=v_1\cdot A$ and $a_T''=-a_T+\varrho_A$, so $a_T\in C^\infty$, $A=a_Te_1+a_T'v_1$ and $\rho_1=\varrho_A$; likewise for $b_T$. $A(\gamma)$ and $C(0)$ are on the lines $z_2=\pm\frac12$, so $d_T\in\mathcal H_1$. The radii are positive by \Cref{o:A:lem:pos}. Since $A(0)=C(\gamma)=0$ by \Cref{o:A:lem:contact}, the tip is $V=0$ and the two tip segments are degenerate. The boundary of $K_{d_T}$ in Lemma~\ref{o:A:lem:smoothII} is the boundary of $T_\theta$ with the corner path replaced by the two half-lines. The contact relations say $e_1\cdot q=a_T-1$, $e_2\cdot q=b_T-1$, which is $q=y_T-w$.

(b) By \Cref{o:A:lem:contact} the two tangential offsets are
\[
 f_T-\tau=v_1\cdot(A-q)=-s\varrho_C,\qquad
 \tau-g_T=v_2\cdot(C-q)=s\varrho_A .
\]
The vertical velocity is strictly negative, and (C) follows from $q(t)\in T_\theta\subset K_T$.

(c) By \eqref{o:A:eq:expandII}, $D\mathcal Q(d_T)[L]=\frac12\big(\mathcal Q(d_T+L)-\mathcal Q(d_T-L)\big)$. This is continuous in the $W^{1,2}$ norm by \Cref{o:A:lem:denseII}, and smooth pairs are dense in $\mathcal H_0$ for this norm. So it suffices to take $L$ smooth. At the teardrop the three arcs balance by \Cref{o:A:lem:convex}. In the variation $d_T+\epsilon L$ the two wall angles stay fixed and the wall equations still hold. Thus \Cref{lem:balanced-variation} gives zero for the arcs. The horizontal segments remain on fixed lines and the tip segments have zero length at $\epsilon=0$, so their contributions also vanish.

(d) By \Cref{o:A:thm:td}, $T_\theta$ avoids every open wedge. Conversely, by (a) and (b), every point of $K_T\setminus T_\theta$ is of the form $z=q(t)-(r,0)$ with $r>0$. For $0<t<\gamma$ it lies in $W(t,q(t))$ since both normals have positive first component.

The two horizontal edges require a one-sided argument because the niche uses only interior times. For $z=q(0)-(r,0)$ we have $e_1(0)\cdot(z-q(0))=-r\sin\gamma<0$. This inequality persists for small $t>0$, and then
\[
 e_2(t)\cdot(z-q(t))=\sin t\,(z_1-q_1(t))-\cos t\,(\tfrac12-q_2(t))<0
\]
since $q_1(t)>z_1$ and $q_2(t)\le\tfrac12$. Reflection in the horizontal axis interchanges the walls and sends $t$ to $\gamma-t$, giving the lower edge as well. Hence the surviving set is exactly $T_\theta$. Finally $\Gamma_{d_T}$ traverses its boundary counterclockwise, so \Cref{o:A:lem:smoothII} gives the area identities.
\end{proof}
\section{Concavity}
We separate changes of shape with fixed endpoints from motion of the endpoints themselves. In the first problem the outer corner traces a closed curve, and a periodic Wirtinger inequality controls its signed area. For the second we solve a linear boundary value problem. Its two independent modes change the sum and the difference of the endpoint coordinates.
It is convenient to vary the outer corner directly. The map $L=(a,b)\mapsto y_L$ identifies $\mathcal H_0$ with the $C^2$ paths whose endpoints lie on the horizontal axis. Indeed the inverse is $a=e_1\cdot y$, $b=e_2\cdot y$, with $a(\gamma)=y_2(\gamma)$ and $b(0)=-y_2(0)$. Since $f=e_1\cdot y'$ and $g=-e_2\cdot y'$, \Cref{o:A:lem:Q2II} gives $\mathcal Q_2(L)=\Psi(y_L)$, where we define $\Psi$ on the Hilbert space
\[ \mathcal Y=\{y\in W^{1,2}([0,\gamma];\R^2):\ y_2(0)=y_2(\gamma)=0\}, \]
\begin{equation}\label{o:A:eq:PsiII}
\Psi(y)=\frac32\int_0^\gamma y\times y'\dd t-\frac12\int_0^\gamma\big[(e_1\cdot y')^2+(e_2\cdot y')^2\big]\dd t-\frac{s}{4|c|}\big(y_1(\gamma)-y_1(0)\big)^2 .
\end{equation}
$\Psi$ is a continuous quadratic form on $\mathcal Y$. The constant curves $y\equiv(x_0,0)$ correspond to the horizontal translations, $(a,b)=x_0(\sin(\gamma-t),\sin t)$.

We use the constants of Definition~\ref{o:A:def:td}:
\[ \hat\sigma=\sqrt{4-c^2},\qquad \nu=\frac{\hat\sigma}{s},\qquad \chi=\sqrt{\frac{2+c}{2-c}},\qquad X=\frac{\nu\gamma}2,\qquad \hat\sigma=\chi(2-c)=\frac{2+c}{\chi}, \]
and the two numbers
\[ \Xi=(2+c)(1-2c)\cos X+\hat\sigma(1+2c)\sin X,\qquad D=(1+c)\cos X+\frac{1-c}{\chi}\sin X . \]
By Lemma~\ref{o:A:lem:X}, $\frac{\sqrt3}2<X<\frac\pi2$ for $\theta\in(\frac\pi2,\pi)$, so $D>0$. By \Cref{o:A:lem:star}, $\Xi=2s(2+c)\Phi_+\ell>0$ measures the length of the teardrop's horizontal edge.

We allow the turn to end early. The two endpoint lines are then inclined to each other, so moving both endpoints by the same distance costs area. We will see the translation symmetry return when the lines become parallel.

\begin{lemma}[Closed curves]\label{o:A:lem:closedII}
Let $0<\gamma\le\pi/2$. For every $\eta\in W^{1,2}_0([0,\gamma];\R^2)$,
\[
 \frac32\int_0^\gamma\eta\times\eta'\dd t+\frac12\int_0^\gamma|\eta|^2\dd t
 \ \le\ \frac12\int_0^\gamma\big[(e_1\cdot\eta')^2+(e_2\cdot\eta')^2\big]\dd t .
\]
\end{lemma}
\begin{proof}
Resolve the velocity along the moving bisector and its perpendicular. These axes diagonalize the sum of squares, at the cost of a mixed term when the frame turns. Let $m(t)=u_{t-\gamma/2}$, $n(t)=u_{t-\gamma/2+\pi/2}$, so $m'=n$, $n'=-m$, and write $S_\gamma=\sin^2\frac\gamma2$, $C_\gamma=\cos^2\frac\gamma2$. Then $e_1=\sin\frac\gamma2\,m+\cos\frac\gamma2\,n$ and $e_2=\sin\frac\gamma2\,m-\cos\frac\gamma2\,n$, so $(e_1\cdot x)^2+(e_2\cdot x)^2=2S_\gamma(x\cdot m)^2+2C_\gamma(x\cdot n)^2$. Write $\eta=p\,m+r\,n$ with $p,r\in W^{1,2}_0([0,\gamma])$. Then $\eta'=(p'-r)m+(r'+p)n$ and $\eta\times\eta'=pr'-rp'+p^2+r^2$. Subtracting the signed area term from the right side gives
\begin{align*} \mathcal W&=\int_0^\gamma\Big[S_\gamma(p'-r)^2+C_\gamma(r'+p)^2-\tfrac32(pr'-rp')-\tfrac32(p^2+r^2)\Big]\dd t\\ &=\int_0^\gamma\Big[Sp'^2+Cr'^2-pr'-(\tfrac12+S_\gamma)p^2-(\tfrac12+C_\gamma)r^2\Big]\dd t, \end{align*}
where we used $\int p'r=-\int pr'$ and $S_\gamma+C_\gamma=1$. Put $u=(\gamma/\pi)^2\le1/4$. The Dirichlet inequality gives $\|p\|^2\le u\|p'\|^2$ and $\|r\|^2\le u\|r'\|^2$ in $L^2$. For the mixed term we can use the periodic inequality instead. Indeed $\int r'=0$, and $p$ has equal endpoint values. Subtracting its mean $\bar p$ and applying the periodic Wirtinger inequality yields
\[
 \left|\int pr'\right|
 \le\|p-\bar p\|\,\|r'\|
 \le\frac{\sqrt u}{2}\|p'\|\,\|r'\|.
\]
The coefficients of $\|p'\|^2$ and $\|r'\|^2$ left after the Dirichlet bounds are
$S_\gamma(1-u)-u/2\ge u$ and $C_\gamma(1-u)-u/2\ge1/4$, respectively. Here $S_\gamma\ge2u$ by the chord bound for sine on $[0,\pi/4]$, and $C_\gamma\ge1/2$. By the arithmetic--geometric mean inequality the mixed term costs at most half the resulting sum. Hence
\[
 \mathcal W\ge\tfrac12\big(u\|p'\|^2+\tfrac14\|r'\|^2\big)
 \ge\tfrac12\big(\|p\|^2+\|r\|^2\big)=\tfrac12\|\eta\|^2 .
\]
\end{proof}

\paragraph{Two endpoint coordinates.}
Let $0<\varkappa\le\gamma$, $\varepsilon=\gamma-\varkappa$, $t_*=\varepsilon/2$, $\bar\gamma=\gamma-t_*$, $n=e_1(\varkappa)$ and $v=v_1(\varkappa)$. Write $\mathcal Y_\varkappa$ for the $W^{1,2}$ curves on $[0,\varkappa]$ with
\[
 y(0)=(x_0,0),\qquad y(\varkappa)=-x_1v,\qquad
 d_-=x_1-x_0,\quad d_+=x_1+x_0 .
\]
The signed distances $x_0,x_1$ are free. We measure the second along $-v$ so that both increase to the right. At $\varkappa=\gamma$ they are just the horizontal coordinates of the two endpoints. With $E=e_1e_1^{\!\top}+e_2e_2^{\!\top}$ define
\begin{equation}\label{o:A:eq:PsiU}
 \begin{aligned}
 \Psi_\varkappa(y)&=\frac32\int_0^\varkappa y\times y'\dd t
     -\frac12\int_0^\varkappa y'\cdot Ey'\dd t-\mathcal T(x_0,x_1),\\
 \mathcal T(x_0,x_1)&=\frac s4\left[
 \frac{\cos t_*}{\cos\bar\gamma}d_-^2-\frac{\sin t_*}{\sin\bar\gamma}d_+^2\right].
 \end{aligned}
\end{equation}
Thus $\Psi_\gamma=\Psi$. The tip explains the two squares in $\mathcal T$. Indeed, let $V$ be the intersection of the lines with normals $e_1(0),e_2(\varkappa)$ through $y(0),y(\varkappa)$ respectively. In the positively oriented frame $W=u_{-t_*}$, $B=u_{\pi/2-t_*}$ the normals are $\sin\bar\gamma\,W\pm\cos\bar\gamma\,B$. Their support values are $s x_0$ and $sx_1$. Adding and subtracting gives
\[
 V=\frac{s d_+}{2\sin\bar\gamma}W-\frac{s d_-}{2\cos\bar\gamma}B,\qquad
 y(0)-y(\varkappa)=-d_-\cos t_*\,W+d_+\sin t_*\,B .
\]
Thus the tip contribution in \Cref{o:A:lem:tip-form} is
\begin{equation}\label{eq:tip-bisector}
 \tfrac12 V\times\big(y(0)-y(\varkappa)\big)=-\mathcal T(x_0,x_1).
\end{equation}
The integral terms can now be studied with fixed endpoints. We use the same bisector axes to separate the two motions of the endpoints.

\paragraph{The stationary curve with prescribed endpoints.}
For $y\in\mathcal Y_\varkappa$ we seek a curve $y_e$ with the same endpoints that maximizes $\Psi_\varkappa$ among all such curves. Write $\eta=y-y_e$.
Let $\mathcal R$ denote rotation by $\pi/2$. An extremal with momentum $p=Ey_e'$ satisfies $p'=3\mathcal R y_e'$. Indeed the cross term with a zero-endpoint curve $\eta$ is
\[
 3\int_0^\varkappa\eta\times y_e'\dd t-\int_0^\varkappa\eta'\cdot p\dd t
 =\int_0^\varkappa\eta\cdot(p'-3\mathcal R y_e')\dd t .
\]
Hence $\Psi_\varkappa(y)=\Psi_\varkappa(\eta)+\Psi_\varkappa(y_e)$, and integration by parts gives
\[
 \Psi_\varkappa(y_e)=-\tfrac12[y_e\cdot p]_0^\varkappa-\mathcal T(x_0,x_1).
\]
Extending $\eta$ by zero to $[0,\gamma]$ gives $\Psi_\varkappa(\eta)\le-\|\eta\|_{L^2}^2/2$ by \Cref{o:A:lem:closedII}.

To solve the momentum equation, resolve the velocity along the two walls. This brings back the homogeneous part of the teardrop equations \eqref{o:A:eq:ode}.
Write $p=f_e e_1-g_e e_2$ and $y_e'=(g_ev_1+f_ev_2)/s$. Differentiating in the moving frame by \eqref{o:A:eq:dots2} gives
\begin{equation}\label{eq:turn-momentum}
 p'=\frac{sf_e'+cf_e-g_e}{s}e_1-\frac{sg_e'+f_e-cg_e}{s}e_2 .
\end{equation}
Thus $p'=3\mathcal R y_e'$ is equivalent to $sf_e'=-cf_e-2g_e$ and $sg_e'=2f_e+cg_e$. In the difference and sum coordinates $u=(f_e-g_e)/2$, $v_*=\chi(f_e+g_e)/2$ this becomes $u'=-\nu v_*$, $v_*'=\nu u$. With $\sigma=t-\varkappa/2$ it therefore has the form
\[
 \frac{f_e-g_e}2=P\cos\nu\sigma-P_2\sin\nu\sigma,\qquad
 \chi\frac{f_e+g_e}2=P\sin\nu\sigma+P_2\cos\nu\sigma .
\]
The first solution is odd under interchange of the two wall components and reversal of time, the second even. To read off their endpoint values put $X_\varkappa=\nu\varkappa/2$ and
\[
 F_+=\cos X_\varkappa+\frac{\sin X_\varkappa}\chi,\quad
 G_+=-\cos X_\varkappa+\frac{\sin X_\varkappa}\chi,\quad
 H_\pm=\frac{\cos X_\varkappa}\chi\pm\sin X_\varkappa .
\]
Then
\[
 \begin{aligned}
 f_e(\varkappa)&=PF_++P_2H_-,& g_e(\varkappa)&=PG_++P_2H_+,\\
 f_e(0)&=-PG_++P_2H_+,& g_e(0)&=-PF_++P_2H_- .
 \end{aligned}
\]
Start $y_e$ at $(x_0,0)$. We can prescribe its displacement without integrating either mode. Since $p-3\mathcal R y_e$ is constant, the endpoint condition is
\[
 p(\varkappa)-p(0)=3\mathcal R\big(-x_1 v-(x_0,0)\big)
 =3x_1 n+3x_0e_2(0).
\]
Project onto the bisector axes $B,W$ in that order. The normals $n,e_2(0)$ have components $(\pm\cos t_*,\sin t_*)$ and $e_1(0),e_2(\varkappa)$ have components $(\pm\cos\bar\gamma,\sin\bar\gamma)$ in these axes. Since $p(\varkappa)-p(0)=f_e(\varkappa)\,n-g_e(\varkappa)\,e_2(\varkappa)-f_e(0)\,e_1(0)+g_e(0)\,e_2(0)$, the two projections of the left side are
\[
 \begin{aligned}
 \big(f_e(\varkappa)-g_e(0)\big)\cos t_*+\big(g_e(\varkappa)-f_e(0)\big)\cos\bar\gamma
   &=2P\big(F_+\cos t_*+G_+\cos\bar\gamma\big),\\
 \big(f_e(\varkappa)+g_e(0)\big)\sin t_*-\big(g_e(\varkappa)+f_e(0)\big)\sin\bar\gamma
   &=-2P_2\big(H_+\sin\bar\gamma-H_-\sin t_*\big).
 \end{aligned}
\]
The odd solution contributes only to the first projection and the even solution only to the second. The projections of the right side are $3d_-\cos t_*$ and $3d_+\sin t_*$. With the coefficients $D_1,D_2$ of \eqref{eq:turn-end-coefficients} below, this reads
\[
 2D_1P=3d_-\cos t_*,\qquad 2D_2P_2=-3d_+\sin t_* .
\]
Thus $D_1,D_2$ convert amplitudes to displacements. The same two projections enter the area through the boundary term $-[y_e\cdot p]/2$. Combining it with the tip cost will give the numerators $N_1,N_2$ in the second column.
\begin{equation}\label{eq:turn-end-coefficients}
 \begin{aligned}
 D_1&=F_+\cos t_*+G_+\cos\bar\gamma,& N_1&=D_1-3G_+\cos\bar\gamma,\\
 D_2&=H_+\sin\bar\gamma-H_-\sin t_*,& N_2&=3H_+\sin\bar\gamma-D_2 .
 \end{aligned}
\end{equation}
\begin{lemma}[Signs of the endpoint coefficients]\label{o:A:lem:signsU}
For $\theta\in(\pi/2,\pi)$ and $0\le\varepsilon<\gamma$ we have
\[
 D_1,D_2,N_2>0,\qquad N_1>\chi N_2\tan(\varepsilon/2).
\]
\end{lemma}
\begin{proof}
Recall $t_*=\varepsilon/2$, so $0\le t_*<\bar\gamma=\gamma-t_*<\pi/2$. Since $0<X_\varkappa<\pi/2$ by \Cref{o:A:lem:phase}, we have $F_+>|G_+|$ and $H_+>|H_-|$. Together with $\cos t_*>\cos\bar\gamma$ and $\sin t_*<\sin\bar\gamma$ this gives the first three signs.

For concavity we need only $N_1>0$. We retain the stronger comparison because the ratio $N_1/(\chi N_2)$ is the projected end radius for a partial turn (\Cref{o:A:lem:rhoU}). There $\tan(\varepsilon/2)$ is the distance along the slide to the foot of the opposite vertex. The comparison will tell us on which side of that foot the corner stops.

For the remaining sign put $a=|c|$ and use the cotangent $Q_\varkappa$ of \Cref{o:A:lem:phase}. Multiplying by $\cos t_*$ combines the two angles $t_*,\bar\gamma$ into their sum $\gamma$ and difference $\varkappa$. With $\hat\sigma\chi=2-a$ and $\hat\sigma/\chi=2+a$ we obtain
\[
 \begin{aligned}
 D_*&:=\frac{\hat\sigma\cos t_*}{\sin X_\varkappa}
       (N_1-\chi N_2\tan t_*)\\
  &=(2a+\cos\varepsilon)Q_\varkappa+2s^2-3a\cos\varepsilon-4s\sin\varepsilon .
 \end{aligned}
\]
By \Cref{o:A:lem:phase}, $Q_\varkappa>2s\cot\varkappa-a$, and the coefficient $2a+\cos\varepsilon$ is positive. Replace $Q_\varkappa$ by this lower bound. Put $q=\cos\varkappa$ and expand $\cos\varepsilon=aq+s\sin\varkappa$, $\sin\varepsilon=sq-a\sin\varkappa$. This gives
\[
 D_*>2s^2(1-q)+2a\left[q(2+q)\frac{s}{\sin\varkappa}-a(1+2q)\right]\ge0 .
\]
Indeed $q\ge a$, $s\ge\sin\varkappa$ and $2+q\ge1+2q$. At $\varepsilon=0$ the comparison reduces to $(2+c)N_1=\Xi>0$.
\end{proof}

\begin{theorem}[Concavity for full and partial turns]\label{o:A:thm:concII}
For $\pi/2<\theta<\pi$ and $0<\varkappa\le\gamma$, each $y\in\mathcal Y_\varkappa$ admits a decomposition $y=y_e+\eta$ with $\eta$ zero at both ends and
\begin{equation}\label{o:A:eq:splitU}
 \Psi_\varkappa(y)=\Psi_\varkappa(\eta)-\frac s4\left[
 \frac{\cos t_*\,N_1}{D_1\cos\bar\gamma}d_-^2+
 \frac{\sin t_*\,N_2}{D_2\sin\bar\gamma}d_+^2\right].
\end{equation}
Here $\Psi_\varkappa(\eta)\le-\|\eta\|_{L^2}^2/2$. The form is negative definite for a partial turn. For a full turn, with $\lambda=y_1(\gamma)-y_1(0)$,
\begin{equation}\label{o:A:eq:splitII}
 \Psi(\eta)-\Psi(y)=\frac{s\Xi}{4|c|(2+c)D}\lambda^2
 =\frac{s^2\Phi_+}{2|c|D}\,\ell\lambda^2 ,
\end{equation}
where $\ell$ is the length of a horizontal edge of the teardrop. In this case the null space consists of horizontal translations, both for $\Psi$ and for $\mathcal Q_2$.
\end{theorem}
\begin{proof}
By \Cref{o:A:lem:signsU} the two displacement equations determine $P,P_2$ uniquely. Integrating the corresponding velocity from $(x_0,0)$ gives the stationary curve $y_e$ constructed above. It remains to evaluate its area.
Since $y_e(0)\cdot p(0)=sx_0 f_e(0)$ and $y_e(\varkappa)\cdot p(\varkappa)=-sx_1g_e(\varkappa)$, the boundary term is
\[
 -\tfrac12[y_e\cdot p]_0^\varkappa
 =\tfrac s2\big(d_-PG_++d_+P_2H_+\big).
\]
Subtracting $\mathcal T$ now gives \eqref{o:A:eq:splitU}, since
$D_1-3G_+\cos\bar\gamma=N_1$ and $3H_+\sin\bar\gamma-D_2=N_2$.
For $\varepsilon>0$ both costs are strictly positive by \Cref{o:A:lem:signsU}. Equality forces $\eta=0$ and $d_-=d_+=0$, so $P=P_2=0$ and $y=0$.
For $\varepsilon=0$ we have $D_1=D$, $(2+c)N_1=\Xi$ and $d_-=\lambda$. The sum costs nothing and $P_2=0$. This gives \eqref{o:A:eq:splitII}. The form vanishes precisely when $\eta=0$ and $\lambda=0$, in which case $P=P_2=0$ and $y_e$ is constant.
\end{proof}
\begin{remark}\label{o:A:rem:concII}
(i) In a full turn the cost of changing the relative positions of the endpoints is proportional to the length of the horizontal edge. For a partial turn, \Cref{o:A:lem:rhoU} will identify the ratio $N_1/(\chi N_2)$ with the corresponding projected radius $s\varrho_A(0)$. The tip term $-s\lambda^2/(4|c|)$ is essential in \eqref{o:A:eq:splitII}. Without it the coefficient of $\lambda^2$ in $\Psi(y)$ would be $3sG_+/(4D)>0$, since $\tan X>\tan(\sqrt3/2)>1\ge\chi$.

(ii) On the subspace of curves with zero endpoints, \Cref{o:A:lem:closedII} gives a uniform gap of $\frac12\|\eta\|^2$ all the way to $\gamma=\pi/2$. Only the closed-curve expression is used at this endpoint, where the displacement coefficient in \eqref{o:A:eq:PsiII} is singular. 
\end{remark}

\section{The sharp bound at full height}
\begin{theorem}\label{o:A:thm:QmaxII}
Let $\theta\in(\pi/2,\pi)$. For every cap $K$ of full height,
\[ \mathcal Q_{\rm II}(K)=\Tarea(\theta)+\Psi(y_K-y_{K_T})\ \le\ \Tarea(\theta), \]
with equality if and only if $K$ is a horizontal translate of the teardrop cap $K_T$.
\end{theorem}
\begin{proof}
For both caps $y_2(0)=-b(0)=-\frac12$ and $y_2(\gamma)=a(\gamma)=\frac12$, so $y_K-y_{K_T}\in\mathcal Y$. For every $C^2$ pair $d$ with the prescribed endpoint values, put $L=d-d_T$. By \eqref{o:A:eq:expandII}, \Cref{o:A:prop:tearcap}(c),(d) and \Cref{o:A:lem:Q2II},
\[
 \mathcal Q(d)=\Tarea(\theta)+\mathcal Q_2(L)=\Tarea(\theta)+\Psi(y_L).
\]
Both sides extend continuously to $W^{1,2}$ by \Cref{o:A:lem:denseII} and the formula for $\Psi$. At the support data of $K$ the left side is $\mathcal Q_{\rm II}(K)$. By \Cref{o:A:thm:concII} the correction is nonpositive and vanishes exactly when $y_K=y_{K_T}+(x_0,0)$. This says that $K$ and $K_T+(x_0,0)$ have the same support data, which determine the cap.
\end{proof}

\begin{figure}[ht]
\centering
\input{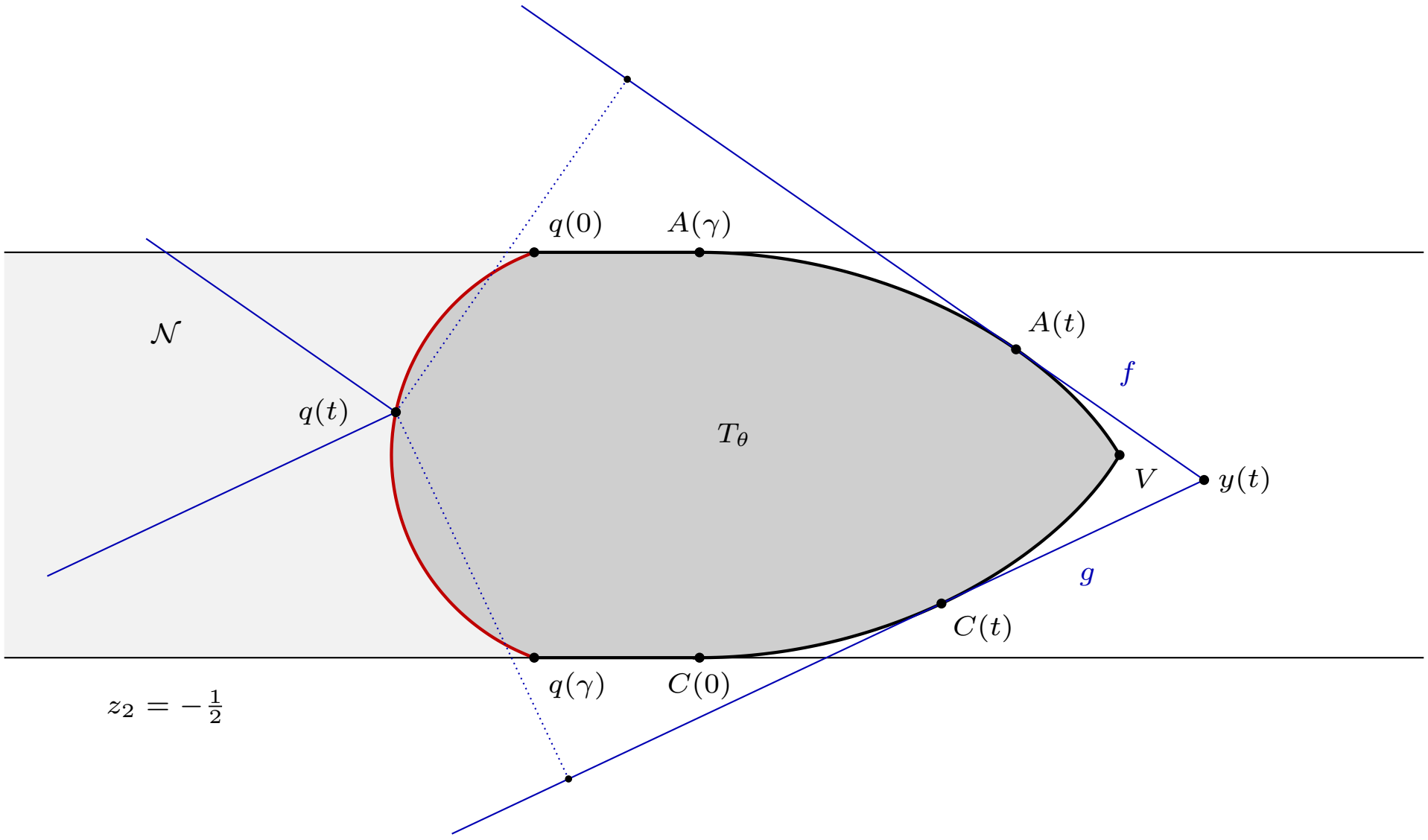}
\begin{tikzpicture}[scale=3.6]
\figTCoords
\clip (-2.75,-1.0) rectangle (0.75,1.14);
\fill[gray!10] (-2.75,0.5) -- (TAe) -- \figTA -- cycle;
\fill[gray!10] (-2.75,0.5) -- (TAe) -- (TV) -- (TCs) -- (-2.75,-0.5) -- cycle;
\fill[gray!10] \figTC -- (TV) -- cycle;
\fill[gray!38] \figTq -- (TCs) -- \figTC -- \figTA -- cycle;
\draw[thin] (-2.75,0.5) -- (0.75,0.5);
\draw[thin] (-2.75,-0.5) -- (0.75,-0.5);
\draw[thick] (Tqb) -- (TCs) -- \figTC;
\draw[thick] \figTA -- (Tqa);
\draw[thick,red!75!black] \figTq;
\draw[blue!70!black] (Twa) -- (Ty) -- (Twb);
\draw[blue!70!black] (Tia) -- (Tq) -- (Tib);
\draw[blue!70!black,densely dotted] (Tq) -- (Tfa);
\draw[blue!70!black,densely dotted] (Tq) -- (Tfb);
\fill (Ty) circle (0.35pt) node[right] {\scriptsize $y(t)$};
\fill (Tq) circle (0.35pt) node[left=8pt] {\scriptsize $q(t)$};
\fill (TA) circle (0.35pt) node[above right=-1pt] {\scriptsize $A(t)$};
\fill (TC) circle (0.35pt) node[below right=-1pt] {\scriptsize $C(t)$};
\fill (TV) circle (0.35pt) node[below right=0pt] {\scriptsize $V$};
\fill (Tqa) circle (0.35pt) node[above right=0pt] {\scriptsize $q(0)$};
\fill (Tqb) circle (0.35pt) node[below right=0pt] {\scriptsize $q(\gamma)$};
\fill (TAe) circle (0.35pt) node[above] {\scriptsize $A(\gamma)$};
\fill (TCs) circle (0.35pt) node[below=0pt] {\scriptsize $C(0)$};
\fill (Tfa) circle (0.25pt);
\fill (Tfb) circle (0.25pt);
\node at (-0.95,0.05) {\scriptsize $T_\theta$};
\node at (-2.35,0.3) {\scriptsize $\mathcal N$};
\node at (-2.35,-0.62) {\scriptsize $z_2=-\frac12$};
\node[blue!70!black] at (0.02,0.2) {\scriptsize $f$};
\node[blue!70!black] at (-0.08,-0.3) {\scriptsize $g$};
\end{tikzpicture}
\caption{The teardrop at $\theta=120^\circ$. The dark region is the part of the cap $K_T$ left after the niche is removed. Its area is the signed area between the corner path (red) and the right boundary. The hallway (blue) is shown at $t=0.42\,\gamma$. From the outer corner $y(t)$ the contact points $A(t),C(t)$ are at distances $f,g$. The perpendiculars from $q(t)$ meet the walls at distance $\tau$ from $y(t)$.}\label{o:A:fig:patII}
\end{figure}

\begin{theorem}[Optimality of the teardrop among sets of full height]\label{o:A:thm:optII}
Let $\theta\in(\pi/2,\pi)$, and let $S\in\mathcal S_{\rm II}$ meet both lines of the strip $P$. Then
\[ |S|\le \Tarea(\theta), \]
with equality if and only if $S=T_\theta+(x_0,\frac12)$ for some $x_0\in\R$. More generally, $\mathcal A(K)\le \Tarea(\theta)$ for every cap $K$ of full height that satisfies \textup{(C)}, with equality only if $K$ is a horizontal translate of $K_T$.
\end{theorem}
\begin{proof}
For every full-height cap satisfying (C), \Cref{o:A:thm:condII,o:A:thm:QmaxII} give
\[
 \mathcal A(K)\le\mathcal Q_{\rm II}(K)\le\Tarea(\theta).
\]
Translate $S$ into $H$ and keep the name $S$. Its cap $K=K(S)$ has full height by \Cref{o:A:lem:capII}. Since $S\subset K\setminus\mathcal N(K)$ meets both edges, \Cref{o:A:lem:nicheII}(b) gives (C), and $|S|\le\mathcal A(K)$.

Equality forces $K=K_T+(x_0,0)$. In the centered strip, \Cref{o:A:prop:tearcap}(d) therefore gives
\[
 S\subset K\setminus\mathcal N(K)=T_\theta+(x_0,0).
\]
The teardrop is a convex body with nonempty interior. Since $S$ is closed and has its full area, \Cref{u2:lem:recover} gives equality. Translating back to $P$ gives the stated copy, and every such copy is admissible by \Cref{o:lem:A-explicit}(b), since $\SII$ is invariant under horizontal translations (\Cref{o:def:A-classes}).
\end{proof}
The set $S$ need not be connected, and its corner path need not be monotone. The cap in Figure~\ref{o:A:fig:patII} is the teardrop cap at $120^\circ$.

\section{Sets of reduced height}\label{o:A:sec:patII-low}
Suppose that a compact set $S$ of pattern~II in the centered strip has height $0<\mu<1$. Scaling it to height one multiplies areas by $(1+\xi)^2$ with $1+\xi=1/\mu$. We will show that the extra area allowed by widening the hallway falls short of this factor by an amount controlled by the horizontal edge of the teardrop. The estimate is effective for $\xi<2$. For smaller heights a single hallway suffices.

\begin{lemma}[Slice bound]\label{o:A:lem:sliceII}
Let $S\subset H$ be nonempty, compact and of pattern II, with height $\mu$. Put $E(S)=\{h:S\cap\{z_2=h\}\ne\emptyset\}$. Then
\[ |S|\le\frac{|E(S)|}{\sin(\gamma/2)}\le\frac{\mu}{\sin(\gamma/2)} . \]
\end{lemma}
\begin{proof}
At time $\gamma/2$ the hallway normals are $(\sin(\gamma/2),\pm\cos(\gamma/2))$. Its bisector is horizontal, so \Cref{lem:bisector-sections} applies with $E=E(S)$ and $\cos(\theta/2)=\sin(\gamma/2)$.
\end{proof}

\subsection{The response to a wider hallway}
The width correction in \eqref{o:A:eq:areaeps} is linear in the two arms. Since $\mathcal Q_{\rm II}$ is quadratic, one particular variation of the teardrop will absorb that linear term for every cap.

\begin{lemma}[The midpoint variation]\label{o:A:lem:MII}
For $\eta\in\mathcal Y$ write $f_\eta=e_1\cdot\eta'$, $g_\eta=-e_2\cdot\eta'$ and
\[
 \mathcal B(\eta)=\frac1s\int_0^\gamma(f_\eta+g_\eta)\dd t .
\]
Let $Z=(A+C+q)/3$ be the centroid of the three teardrop contacts, $a=|c|$ and $y_T=q+w$. Then $\eta^*=(q+y_T-2Z)/a$ belongs to $\mathcal Y$ and
\begin{equation}\label{eq:height-square}
 \Psi(\eta)-\xi\mathcal B(\eta)
 =\Psi(\eta-\xi\eta^*)-\tfrac12\xi^2\mathcal B(\eta^*) .
\end{equation}
Moreover
\begin{equation}\label{eq:height-value}
 -\frac a2\mathcal B(\eta^*)=2\Tarea-\ell-\frac{\gamma}{1-a}.
\end{equation}
\end{lemma}
\begin{proof}
Let $\Psi(\eta,\zeta)$ be the symmetric bilinear form with $\Psi(\eta,\eta)=\Psi(\eta)$. For $\eta,\zeta\in\mathcal Y$ the four points $\eta(0),\zeta(0),\eta(\gamma),\zeta(\gamma)$ lie on the first axis, so $[\eta\times\zeta]_0^\gamma=0$ and $\int\eta\times\zeta'=\int\zeta\times\eta'$. With $p_\eta=f_\eta e_1-g_\eta e_2$ (then $\zeta'\cdot p_\eta=f_\eta f_\zeta+g_\eta g_\zeta$) and $\lambda_\eta=\eta_1(\gamma)-\eta_1(0)$, \eqref{o:A:eq:PsiII} gives
\begin{equation}\label{o:A:eq:bilII}
2\Psi(\eta,\zeta)=3\int_0^\gamma\zeta\times\eta'\dd t-\int_0^\gamma\zeta'\cdot p_\eta\dd t-\frac{s}{2|c|}\lambda_\eta\lambda_\zeta .
\end{equation}
\emph{The midpoint of the two corners.}
Balance gives $A'+C'+q'=0$, so $Z$ is constant and lies on the horizontal axis by reflection. We seek a path whose cross term in \eqref{o:A:eq:bilII} reproduces $\mathcal B$ without a tip contribution. The inner and outer corners have opposite vertical coordinates at both ends and each returns to its initial horizontal coordinate. Thus among affine combinations of the corners only their midpoint has both endpoints on the horizontal axis, and those endpoints coincide. Subtracting $Z$ leaves these properties unchanged. In particular $\eta^*\in\mathcal Y$ and $\lambda_{\eta^*}=0$.

To determine the scale, write $p_x=(e_1\cdot x')e_1+(e_2\cdot x')e_2$ for any path $x$. We have $(e_1-e_2)/s=\mathcal Rw$, so $\mathcal B(\zeta)=\int\zeta'\cdot\mathcal Rw$. The contact identities of \Cref{o:A:lem:contact} give
\[
 \begin{aligned}
 p_q&=-s\varrho_Ce_1+s\varrho_Ae_2
 =\mathcal R\big(e_1+e_2-(A-q)-(C-q)\big)\\
 &=\mathcal R\big((1-a)w+3(q-Z)\big),\\
 p_w&=\tau(e_1-e_2)=(1+a)\mathcal Rw.
 \end{aligned}
\]
Thus the sum of the two corner paths, centered at $Z$, satisfies
\[
 2p_q+p_w-3\mathcal R(2q+w-2Z)=-a\mathcal Rw .
\]
Dividing by $a$ gives $p_{\eta^*}=3\mathcal R\eta^*-\mathcal Rw$, the momentum identity of the concavity proof with exactly the extra term from $\mathcal B$. In \eqref{o:A:eq:bilII} the variation is now a boundary term,
\[
 2\Psi(\eta^*,\zeta)-\mathcal B(\zeta)
 =-3\big[\zeta\cdot\mathcal R\eta^*\big]_0^\gamma=0 ,
\]
since both paths have endpoints on the horizontal axis. Taking $\zeta=\eta^*$ gives $2\Psi(\eta^*)=\mathcal B(\eta^*)$. Expanding the square now proves \eqref{eq:height-square}.

Finally $f_q=-s\varrho_C$, $g_q=-s\varrho_A$ and $f_w=g_w=\tau$. As $a\eta^*=2q+w-2Z$, reflection gives
\[
 -\tfrac a2\mathcal B(\eta^*)=2\int_0^\gamma\varrho_A\dd t-\frac{\gamma}{1-a}.
\]
This is \eqref{eq:height-value} by the contact area formula \eqref{eq:td-area-contacts}.
\end{proof}

\begin{proposition}[Loss under rescaling]\label{o:A:prop:caheight}
Let $K$ be a cap of full height satisfying \textup{($\mathrm C_\xi$)}, $\xi\ge0$. Then
\[
 \mathcal A_\xi(K)\le(1+\xi)^2\Tarea
                 -\xi(1-\xi/2)\ell .
\]
\end{proposition}
\begin{proof}
By Theorem~\ref{o:A:thm:QmaxII}, $\mathcal Q_{\rm II}(K)=\Tarea+\Psi(\eta)$ with $\eta=y_K-y_{K_T}\in\mathcal Y$. By linearity of the arms and \Cref{o:A:prop:tearcap}(b),
$F+G=-s(\varrho_A+\varrho_C)+f_\eta+g_\eta$.
By \eqref{eq:td-area-contacts},
\[ -\frac1s\int_0^\gamma(F+G)\dd t=2\Tarea-\ell-\mathcal B(\eta), \]
so \eqref{o:A:eq:areaeps} and \eqref{eq:height-square} give, on dropping the nonpositive term $\Psi(\eta-\xi\eta^*)$,
\[
 \mathcal A_\xi(K)\le(1+\xi)^2\Tarea-\xi\ell
       +\xi^2\Delta,\qquad \Delta=N_0-\tfrac12\mathcal B(\eta^*)-\Tarea .
\]
The linear loss is the edge length. To bound $\Delta$, put $a=|c|$ and substitute \eqref{eq:height-value} and $N_0=\gamma/(1-a)-1/s$. The angle cancels by \eqref{eq:teardrop-radius-sum},
\[
 \begin{aligned}
 a\Delta&=(2-a)\Tarea-\ell-\gamma-a/s\\
 &=s\big(\varrho_A(\gamma)-\varrho_A(0)\big)-a\ell/2-a/s\\
 &=\frac1{2s}-(1+a/2)\ell .
 \end{aligned}
\]
Here $s\varrho_A(0)=\ell$ and $s^2\varrho_A(\gamma)=a+1/2$. Thus $\Delta\le\ell/2$ is precisely $2s(1+a)\ell\ge1$, the edge estimate in \Cref{o:A:lem:star}.
\end{proof}

\begin{theorem}[Sets of reduced height]\label{o:A:thm:lowII}
If $S\in\mathcal S_{\rm II}$ misses at least one edge of $P$, then $|S|<\Tarea(\theta)$.
\end{theorem}
\begin{proof}
The empty set is immediate. Translate into $H$ and let $\mu$ be the height. If $\mu>1/3$, put $1+\xi=1/\mu$, so $0<\xi<2$. By \Cref{o:A:lem:scaleII,o:A:prop:caheight},
\[
 |S|\le\mu^2\mathcal A_\xi(K_1)
 \le\Tarea-\mu^2\xi(1-\xi/2)\ell<\Tarea .
\]
For $\mu\le1/3$ compare the slice bound with the triangle in the teardrop spanned by the tip and $q(0),q(\gamma)$. Its base has length one and its altitude is $(2+a)/(2s)$, where $a=|c|$. Thus
\[
 |S|\sin(\gamma/2)\le\mu\le\tfrac13<\frac1{2\sqrt2}
 \le\frac{2+a}{4\sqrt{2(1+a)}}\le\Tarea\sin(\gamma/2),
\]
using $(2+a)^2\ge4(1+a)$ and \Cref{o:A:lem:sliceII}.
\end{proof}

\begin{proof}[Proof of \Cref{o:thm:A-muII}]
\Cref{o:A:thm:optII,o:A:thm:lowII} cover all heights and give the equality case. The teardrop is connected, so it attains both suprema.
\end{proof}

\chapter{Partial Rotations Next~to~Pattern~II}\label{o:A:sec:underII}
Could a sofa beat the teardrop by stopping the turn early and sliding out at a slant? Write $\omega=\theta-\pi+\varepsilon$, so $\varepsilon$ measures how much of the pattern-II turn is missing. Shortening the turn removes some hallway constraints, but the sofa must now fit two strips at an angle to one another. We account for both effects by including the final slide in the area calculation.

\section{The result}\label{o:A:sec:underII-res}
\begin{theorem}[Partial rotations on the pattern-II side]\label{o:A:thm:underII}\label{o:thm:A-underII}
Let $\theta\in(\pi/2,\pi)$ and $\gamma=\pi-\theta$.
\begin{enumerate}[label=(\alph*)]
\item Let $\theta-\pi<\omega<0$, $\varepsilon=\omega-\theta+\pi\in(0,\gamma)$, and let $S\in\mathcal S_\omega$ have width exactly $1$ in the two directions $\ub(0)$ and $\ua(\omega)$, that is, $S$ meets all four sides of its rhombus. Then $|S|\le Q^*_{\rm II}(\theta,\varepsilon)$, where $Q^*_{\rm II}$ is the explicit function of Proposition~\ref{o:A:prop:statU}, with $Q^*_{\rm II}(\theta,0)=\Tarea(\theta)$ and $\partial_\varepsilon Q^*_{\rm II}=-\ell_\varepsilon\big(\ell_\varepsilon-\tan\frac\varepsilon2\big)$.
\item $Q^*_{\rm II}(\theta,\varepsilon)<\Tarea(\theta)$ for $0<\varepsilon<\gamma$, and $\frac1s<\Tarea(\theta)$.
\item Consequently, for every $\omega$ with $\theta-\pi<\omega\le\theta-\frac\pi2$, every $S\in\mathcal S_\omega$ has $|S|<\Tarea(\theta)$.
\end{enumerate}
\end{theorem}
We can extend a partial turn as long as either end of the sofa has room to rotate in its strip. This brings us either to a full pattern-II turn or to a set touching all four sides of a rhombus, the intersection of the entrance strip $P$ with the exit strip. In the latter case the inner corner finishes on the line containing an inclined side, possibly outside the rhombus. We follow that line to its intersection with the bottom of the strip to complete the area integral. The signed area has exactly the quadratic part studied in \Cref{o:A:thm:concII}.

The optimum still has three contact arcs. Their radii obey the teardrop equations on a shorter interval, with a new amplitude. Two inclined segments now join them to the horizontal edges. Only these segments contribute to the derivative in (a). The sign has a geometric interpretation in \Cref{o:A:fig:underII}, and the same construction attains the bound for every deficit (\Cref{o:A:rem:attained}).

\emph{Conventions.} We keep the frame of \Cref{o:A:sec:patII-frame} and use unit width throughout. In this chapter $\varepsilon$ always measures the missing rotation, which we call the \emph{deficit}. So the length of the turn is $\varkappa=\gamma-\varepsilon$. Extend the frame and hallway formulas to all real $t$.
Let $\varrho(z_1,z_2)=(z_1,-z_2)$ be the reflection in the horizontal axis, written with a bar in \Cref{o:ch:T}. Rotation shifts the time parameter, while reflection reverses time and exchanges the walls,
\begin{equation}\label{o:A:eq:rotU}
R_\varphi\,L(t,q)=L(t+\varphi,R_\varphi q),\qquad
\varrho\,L(t,q)=L(\gamma-t,\varrho q),
\end{equation}
since $R_\varphi e_i(t)=e_i(t+\varphi)$ and $\varrho e_i(t)=e_{3-i}(\gamma-t)$.

\section{Extending a turn until four sides are touched}
As for full turns, we first reduce to sets that touch all four sides of the two end strips.

\begin{definition}\label{o:A:def:Ukappa}
For $0<\varkappa\le\gamma$ let $\mathcal U_\varkappa$ be the family of compact sets $S\subset H$ such that for every $t\in[0,\varkappa]$ there is a $q$ with $S\subset L(t,q)$, and such that $S$ lies in a strip $\{a_0-1\le e_1(\varkappa)\cdot z\le a_0\}$. A set $S\in\mathcal U_\varkappa$ is \emph{full} if it meets both lines $z_2=\pm\frac12$ and its width in the direction $e_1(\varkappa)$ is exactly $1$.
\end{definition}
For $\varkappa=\gamma$ the strip condition is implied by $S\subset H$, and $\mathcal U_\gamma$ consists of the sets of pattern II (Lemma~\ref{o:A:lem:classII}).

\begin{lemma}[Reduction]\label{o:A:lem:redU}
\begin{enumerate}[label=(\alph*)]
\item Let $\theta-\pi<\omega<0$, $\varepsilon=\omega-\theta+\pi$ and $\varkappa=\gamma-\varepsilon$. A compact set $S$ belongs to $\mathcal S_\omega$ if and only if $\varrho\big(S-(0,\frac12)\big)\in\mathcal U_\varkappa$.
\item If a compact set has width at most $1$ in the direction $e_1(t)$ or in the direction $e_2(t)$, it lies in $L(t,q)$ for some $q$.
\item Let $0<\varkappa<\gamma$ and let $S\in\mathcal U_\varkappa$ be nonempty. Then there are a $\varkappa'\in[\varkappa,\gamma]$ and a congruent copy $S'$ of $S$ with $S'\in\mathcal U_{\varkappa'}$, such that either $\varkappa'<\gamma$ and $S'$ is full, or $\varkappa'=\gamma$. In the second case $|S|<\Tarea(\theta)$.
\end{enumerate}
\end{lemma}
\begin{proof}
(a) Put $S_0=S-(0,\frac12)$. Under the time change $t'=t-\gamma$ of \Cref{o:A:lem:classII}, the interval $[\omega,0]$ becomes $[\varepsilon,\gamma]$ and the final strip has normal $\ua(\omega)=e_2(\varepsilon)$. Thus $S$ belongs to $\mathcal S_\omega$ exactly when $S_0$ lies in $H$, fits a hallway at each of these times and lies in this last strip of width one. Reflection in \eqref{o:A:eq:rotU} changes the interval to $[0,\varkappa]$ and the strip normal to $e_1(\varkappa)$. This is precisely the definition of $\mathcal U_\varkappa$.

(b) Apply \Cref{o:lem:A-strip} in the frame of (a).

(c) Apply \Cref{lem:strip-extension} with $l=\varkappa$, $L=\gamma$ and normals $e_2,e_1$ in that order. Rotate by $d_0$ to move the starting time to zero and translate vertically into $H$. By \eqref{o:A:eq:rotU} the resulting set $S'$ belongs to $\mathcal U_{\varkappa'}$ with $\varkappa'=\varkappa+d_0+d_1$. If $\varkappa'<\gamma$, both end widths equal one.

Let $\varkappa'=\gamma$. Then $S'$ is of pattern II, and $|S'|\le \Tarea(\theta)$ by Theorem~\ref{o:A:thm:muII}. Suppose $|S'|=\Tarea(\theta)$. Then $S'$ is a horizontal translate $T'$ of the teardrop. By \Cref{o:A:lem:contact,o:A:lem:star}, $T'$ has the horizontal edges $[q(0),A(\gamma)]$ on the upper line and $[q(\gamma),C(0)]$ on the lower line, both of length $\ell>0$, and $q(0)$, $q(\gamma)$ have the same first coordinate. So $C(0)-q(0)=(\ell,-1)$ and $A(\gamma)-q(\gamma)=(\ell,1)$, and for small $\delta>0$
\[ e_2(\delta)\cdot\big(C(0)-q(0)\big)=e_1(\gamma-\delta)\cdot\big(A(\gamma)-q(\gamma)\big)=\ell\sin\delta+\cos\delta>1 . \]
At least one extension has positive length. The strip used for that extension gives width at most one in the direction $e_2(\delta)$ for $0<\delta<d_0$ or $e_1(\gamma-\delta)$ for $0<\delta<d_1$, contradicting the display. Thus $|S|=|S'|<\Tarea(\theta)$.
\end{proof}

\section{The slide and the signed area}
Fix $0<\varkappa<\gamma$ and $\varepsilon=\gamma-\varkappa$. The last wall has normal and tangent
\[
 n=e_1(\varkappa)=(\sin\varepsilon,\cos\varepsilon),\qquad
 v=v_1(\varkappa)=(-\cos\varepsilon,\sin\varepsilon).
\]
We retain $\bar\gamma=\gamma-\varepsilon/2$ from the concavity argument.
\begin{definition}[$\varkappa$-caps]\label{o:A:def:kcap}
A \emph{$\varkappa$-cap} is a cap $K$ of full height (Definition~\ref{o:A:def:capII}) cut out by the outer walls for $0\le t\le\varkappa$,
\[ K=H\cap\bigcap_{t\in[0,\varkappa]}\{z:e_1(t)\cdot z\le a_K(t),\ e_2(t)\cdot z\le b_K(t)\}. \]
Let $a_0=a_K(\varkappa)$. The lines $\Pi^+=\{n\cdot z=a_0\}$ and $\Pi^-=\{n\cdot z=a_0-1\}$ bound the strip of the last hallway position; together with the two lines of $H$ they bound a rhombus, whose obtuse corners are
\[ P^+=\Pi^+\cap\{z_2=\tfrac12\},\qquad P^-=\Pi^-\cap\{z_2=-\tfrac12\},\qquad P^+-P^-=n+\tan\tfrac\varepsilon2\,v=\big(\tan\tfrac\varepsilon2,\,1\big). \]
The inner corner $q_K(\varkappa)$ lies on $\Pi^-$. The segment from $q_K(\varkappa)$ to $P^-$ is the \emph{slide}; the \emph{extended corner path} $\tilde q$ is $q_K$ on $[0,\varkappa]$ followed by the slide. The \emph{$\varkappa$-niche} and the functional are
\[ \mathcal N^\varkappa(K)=H\cap\Big(\bigcup_{0<t<\varkappa}W\big(t,q_K(t)\big)\ \cup\ \{z:n\cdot z<a_0-1\}\Big), \]
\begin{equation}\label{o:A:eq:QkU}
\mathcal Q_\varkappa(K)=\int_{-1/2}^{1/2}x_K(h)\dd h+\int_0^\varkappa q_1q_2'\dd t+\int_{\rm slide}z_1\dd z_2 ,
\end{equation}
where $x_K$ is the right boundary of $K$ as in \eqref{o:A:eq:QIIk}, and the last integral is $\frac12\big(q_1(\varkappa)+P^-_1\big)\big(-\frac12-q_2(\varkappa)\big)$.
\end{definition}
The extended path starts on the upper line and ends on the lower one. Thus $\mathcal Q_\varkappa(K)$ is the signed area between this path and the right boundary of the cap. In particular it is invariant under horizontal translation.

The slide accounts for the last strip constraint. As the apex $p$ runs along $\Pi^-$, the wedges $W(\varkappa,p)$ sweep out the entire half-plane $n\cdot z<a_0-1$. Indeed the first wedge inequality is fixed and the second can always be met by moving $p$ along $-v$, since $e_2(\varkappa)\cdot(-v)=s>0$. The area integral uses just the segment joining the last apex to $P^-$ (\Cref{o:A:fig:underII}).

\begin{lemma}\label{o:A:lem:capU}
Let $S\in\mathcal U_\varkappa$ be full, with support values $a(t)=\max_Se_1(t)\cdot z$, $b(t)=\max_Se_2(t)\cdot z$, and let
\[ K_\varkappa(S)=H\cap\bigcap_{t\in[0,\varkappa]}\{z:e_1(t)\cdot z\le a(t),\ e_2(t)\cdot z\le b(t)\}. \]
Then $K=K_\varkappa(S)$ is a $\varkappa$-cap with $a_K=a$, $b_K=b$ on $[0,\varkappa]$, and $S\subset K\setminus\mathcal N^\varkappa(K)$. The set $S$ has a point on each of the four lines $z_2=\pm\frac12$, $\Pi^\pm$.
\end{lemma}
\begin{proof}
The defining inequalities and $S\subset K$ give $a_K=a$ and $b_K=b$ up to time $\varkappa$. Intersecting with the supporting half-planes of $K$ at later times leaves $K$ unchanged. As in \Cref{o:A:lem:capII}, the first wall at time zero bounds $K$ on the right and $S$ supplies both extreme heights. Thus $K$ is a $\varkappa$-cap.

At each time up to $\varkappa$ the supporting hallway contains $S$ by the argument of \Cref{o:A:lem:capII}(a). This excludes all the open wedges in the niche. The width of $S$ in direction $n$ is one and $\max_S n\cdot z=a_0$. Thus $S$ meets $\Pi^\pm$ and avoids the open half-plane below $\Pi^-$.
\end{proof}

The comparisons of \Cref{o:A:lem:nicheII,o:A:lem:twoII} apply to the rotating part of the motion. To include the slide, we need to compare a corner position with a point of the fixed line $\Pi^-$. Inside the strip this is an inner-wall comparison. Below the strip we use a point of the set that touches $\Pi^-$.

\begin{lemma}\label{o:A:lem:posU}
Let $K$ be a $\varkappa$-cap.
\begin{enumerate}[label=(\alph*)]
\item Let $0<t<\varkappa$ and $|q_2(t)|<\frac12$, and suppose that $K\setminus W(t,q(t))$ contains a point of each of the lines $z_2=\pm\frac12$. Then $q(t)\in K$.
\item Let $0\le t_1<\varkappa$, $q(t_1)=(x_1,h)$, and let $p=(x_p,h)$ be the point of $\Pi^-$ at the same height. If $h\ge\frac12$, then $x_p\le x_1$. If $K$ has a point on wall $2$ at time $t_1$ with offset $\beta\ge0$, then $x_p\le x_1$.
\item Let $0<t<\varkappa$ and $q_2(t)\le-\frac12$, and suppose that $K\setminus W(t,q(t))$ contains a point $\lambda$ of $\Pi^-$. Then $n\cdot q(t)\le a_0-1$: the corner lies on or below $\Pi^-$.
\item If $K\cap\{n\cdot z\ge a_0-1\}$ contains a point of each of the lines $z_2=\pm\frac12$, then for every $|h|<\frac12$ the point of $\Pi^-$ at the height $h$ lies in $K$.
\end{enumerate}
\end{lemma}
\begin{proof}
Parts (a) and (b) are the single-time assertion of Lemma~\ref{o:A:lem:nicheII}(b) and the inner-wall version of Lemma~\ref{o:A:lem:twoII}(c),(d), respectively. For the latter take $t_2=\varkappa$ and use $e_1(\varkappa)\cdot p=a_0-1$.

(c) Put $z=\lambda-q(t)$. Since $z_2\ge0$ and $\lambda$ avoids the open wedge, $e_1(t)\cdot z\ge0$. Indeed, if this projection were negative, $e_2(t)\cdot z$ would be nonnegative, contradicting
\[
 s z_2=\sin t\,e_1(t)\cdot z-\sin(\gamma-t)\,e_2(t)\cdot z .
\]
The direction $n=u_{\pi/2-\varepsilon}$ lies between $e_1(t)=u_{\pi/2-\gamma+t}$ and $(0,1)$:
\[ n=\frac{\sin\varepsilon\ e_1(t)+\sin(\varkappa-t)\,(0,1)}{\sin(\gamma-t)} . \]
Hence $n\cdot(\lambda-q(t))\ge0$, and $n\cdot\lambda=a_0-1$.

(d) Let $l,u$ be the two points. The point of the segment $[l,u]$ at the height $h$ lies in $K$ and in $\{n\cdot z\ge a_0-1\}$, so it is not to the left of $\Pi^-$; and $K$ is invariant under $z\mapsto z-(r,0)$, $r\ge0$ (Lemma~\ref{o:A:lem:capII}(c)).
\end{proof}

\begin{theorem}[The area bound]\label{o:A:thm:areaU}
Let $K$ be a $\varkappa$-cap such that $K\setminus\mathcal N^\varkappa(K)$ contains a point of each of the three lines $z_2=\frac12$, $z_2=-\frac12$ and $\Pi^-$. Then
\[ \big|K\setminus\mathcal N^\varkappa(K)\big|\ \le\ \mathcal Q_\varkappa(K). \]
In particular $|S|\le\mathcal Q_\varkappa(K_\varkappa(S))$ for every full $S\in\mathcal U_\varkappa$.
\end{theorem}
\begin{proof}
Apply \Cref{o:A:lem:pairing} to the extended path $\tilde q$ and the surviving set $K\setminus\mathcal N^\varkappa(K)$. Write $l,u$ for surviving points on the bottom and top edges, and $\lambda$ for one on $\Pi^-$. As before, discard the junction height and the heights of exceptional times for $a,b$.

Inside the strip, \Cref{o:A:lem:posU}(a),(d) with $l,u$ put every crossing in $K$. The open ray to its left belongs to the niche, by the wedge inequalities on the rotating path and by $n\cdot z<a_0-1$ on the slide. This gives (i).

For (ii) the slide can add only a final down-crossing inside the strip. At each up-crossing of $q$ either $F>0$ or $G>0$ by \eqref{o:A:eq:qeps}. In the first case all earlier crossings lie weakly to the left by \Cref{o:A:lem:twoII}(d). In the second case this holds for all later crossings, including the slide by \Cref{o:A:lem:posU}(b).

Outside the strip the crossings on $q$ satisfy (iii) by \Cref{o:A:lem:twoII}(c). A final slide crossing above the strip lies weakly to their left by \Cref{o:A:lem:posU}(b). If the corner finishes below the strip, the slide goes upward. Here the contact $\lambda$ ensures by part (c) of the same lemma that the slide crossing lies weakly to their right. Thus (iii) holds in either direction.

The resulting bound is \eqref{o:A:eq:QkU}. Apply \Cref{o:A:lem:capU} to obtain the assertion for full sets.
\end{proof}

\section{The quadratic part for a shortened turn}
As in \Cref{o:A:sec:patII}, we write the bound as a quadratic polynomial in the support data. By a horizontal translation we normalize the last support value to
\[ a_0=\tfrac12\cos\varepsilon,\qquad\text{so that}\qquad P^+=\big(0,\tfrac12\big),\qquad P^-=\big(-\tan\tfrac\varepsilon2,-\tfrac12\big). \]
Let $\mathcal H^\varkappa=C^2([0,\varkappa])^2$ and
\[ \mathcal H^\varkappa_1=\{(a,b)\in\mathcal H^\varkappa:a(\varkappa)=\tfrac12\cos\varepsilon,\ b(0)=\tfrac12\},\qquad \mathcal H^\varkappa_0=\{(a,b)\in\mathcal H^\varkappa:a(\varkappa)=b(0)=0\}. \]
For $d=(a,b)\in\mathcal H^\varkappa$ define $y,q,f,g,A,C,\rho_1,\rho_2$ on $[0,\varkappa]$ by the formulas of \Cref{o:A:sec:patII}, and the \emph{tip} $V$ as the intersection of the lines $\{e_1(0)\cdot z=a(0)\}$ and $\{e_2(\varkappa)\cdot z=b(\varkappa)\}$. Write $\mathcal J(p)=\frac12\int_0^\varkappa p\times p'\dd t$. Let $\Gamma_d$ be the following closed curve, with each of the arcs $q,C,A$ traversed from $t=0$ to $t=\varkappa$.
\[
 q\ \to\ P^-\ \to\ C(0)\ \to\ C\ \to\ V\ \to\ A(0)\ \to\ A\ \to\ P^+\ \to\ q(0).
\]
Put $\mathcal Q^\varkappa(d)=\mathcal J(\Gamma_d)$. This is a quadratic polynomial, since each arc and each segment depends affinely on $d$. The normalization fixes $P^\pm$.

\begin{lemma}[The area in support coordinates]\label{o:A:lem:smoothU}
For every normalized $\varkappa$-cap with data $d$, $\mathcal Q_\varkappa(K)$ equals the continuous $W^{1,2}$ extension of $\mathcal Q^\varkappa(d)$ on the affine space with the prescribed endpoint values.
\end{lemma}
\begin{proof}
Use \Cref{o:A:lem:denseII} with $b_*=\varkappa$, $P=P^-$ and $Q=P^+$. Closing the right boundary with the upper horizontal segment, the corner path and the slide gives
\[
 \begin{aligned}
 \mathcal Q_\varkappa(K)={}&\mathcal J(q)+\mathcal J(q(\varkappa),P^-)
 +\mathcal I_{e_2}(b;P^-,V)\\
 &+\mathcal I_{e_1}(a;V,P^+)+\mathcal J(P^+,q(0)).
 \end{aligned}
\]
Indeed, $\oint z_1\dd z_2$ gives \eqref{o:A:eq:QkU}. This expression includes the entire final edge on $\Pi^+$. It agrees with $\mathcal J(\Gamma_d)$ for arbitrary $C^2$ data in $\mathcal H^\varkappa_1$ by \Cref{z:lem:bilin}, and is continuous in $W^{1,2}$.
\end{proof}

\begin{lemma}[Strict concavity for a partial turn]\label{o:A:lem:Q2U}
For $L=(a,b)\in\mathcal H^\varkappa_0$ the homogeneous quadratic part satisfies
\[
 \mathcal Q^\varkappa_2(L)=\Psi_\varkappa(y_L).
\]
In particular it is strictly negative for $L\ne0$.
\end{lemma}
\begin{proof}
In the quadratic part $q$ becomes $y_L$ and the fixed vertices $P^\pm$ become zero. The endpoint conditions $b(0)=a(\varkappa)=0$ put $y_L$ in $\mathcal Y_\varkappa$. Now \Cref{o:A:lem:tip-form} with $b_*=\varkappa$ gives the two integral terms of \eqref{o:A:eq:PsiU}, and \eqref{eq:tip-bisector} gives the remaining term. By \Cref{o:A:thm:concII} equality forces $y_L=0$, hence $a=e_1\cdot y_L=b=e_2\cdot y_L=0$.
\end{proof}

\section{The stationary data}
\begin{figure}[ht]
\centering
\input{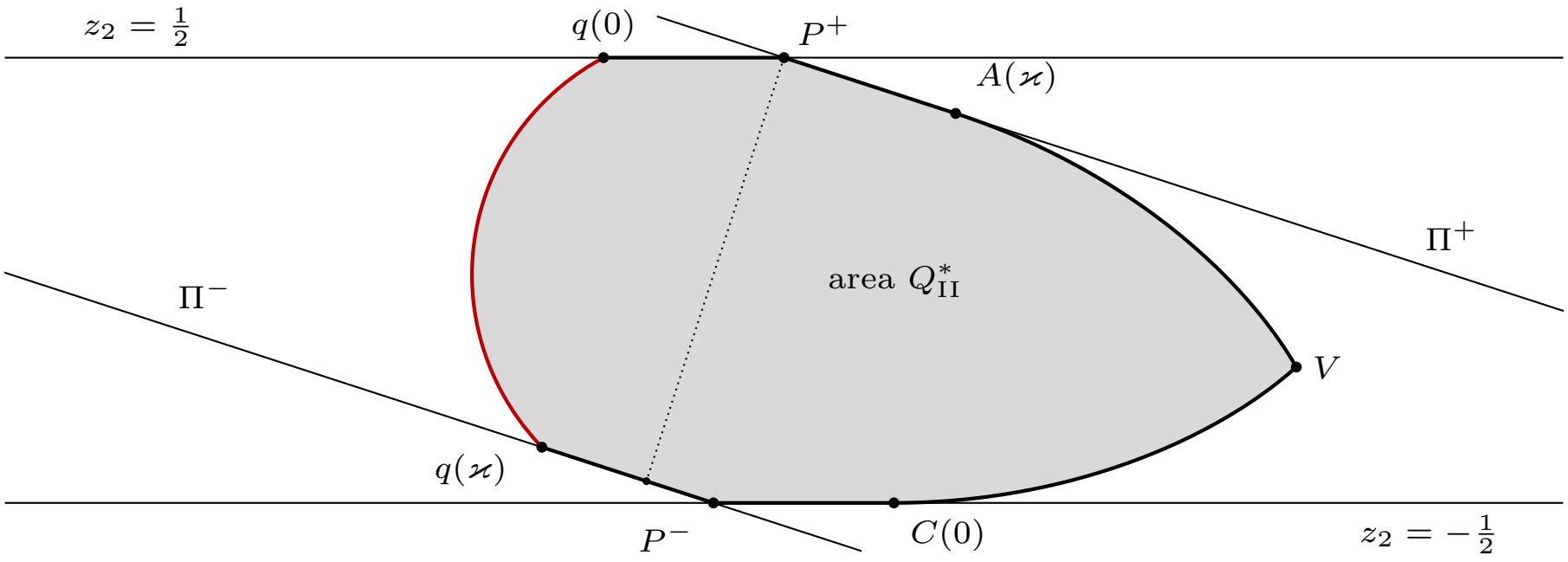}
\begin{tikzpicture}[scale=3.4]
\figUCoords
\clip (-1.75,-0.82) rectangle (1.75,0.82);
\fill[gray!30] \figUq -- (UPm) -- (UCs) -- \figUC -- \figUA -- (UPp) -- cycle;
\draw[thin] (-1.75,0.5) -- (1.75,0.5);
\draw[thin] (-1.75,-0.5) -- (1.75,-0.5);
\draw[thin] (ULa) -- (ULb);
\draw[thin] (UEa) -- (UEb);
\draw[thick] (Uqb) -- (UPm) -- (UCs) -- \figUC;
\draw[thick] \figUA -- (UPp) -- (Uqa);
\draw[thick,red!75!black] \figUq;
\draw[densely dotted] (UPp) -- (UF);
\fill (UPp) circle (0.35pt) node[above right=-1pt] {\scriptsize $P^+$};
\fill (UPm) circle (0.35pt) node[below left=1pt] {\scriptsize $P^-$};
\fill (Uqa) circle (0.35pt) node[above] {\scriptsize $q(0)$};
\fill (Uqb) circle (0.35pt) node[left=4pt,yshift=-5pt] {\scriptsize $q(\varkappa)$};
\fill (UAe) circle (0.35pt) node[above right=1pt] {\scriptsize $A(\varkappa)$};
\fill (UCs) circle (0.35pt) node[below right=0pt] {\scriptsize $C(0)$};
\fill (UV) circle (0.35pt) node[right] {\scriptsize $V$};
\fill (UF) circle (0.25pt);
\node at (0.25,0.0) {\scriptsize area $Q^*_{\rm II}$};
\node at (-1.45,0.57) {\scriptsize $z_2=\frac12$};
\node at (1.45,-0.57) {\scriptsize $z_2=-\frac12$};
\node at (1.5,0.1) {\scriptsize $\Pi^+$};
\node at (-1.3,-0.03) {\scriptsize $\Pi^-$};
\end{tikzpicture}
\caption{A partial turn at $\theta=120^\circ$ with deficit $\varepsilon=18^\circ$. The corner path (red) ends on $\Pi^-$. The four straight pieces each have length $\ell_\varepsilon\approx0.4053$. The perpendicular from $P^+$ to $\Pi^-$ (dotted) meets the slide at distance $\tan(\varepsilon/2)\approx0.1584$ from $P^-$. The difference between these lengths determines the sign of the area derivative in \Cref{o:A:lem:dQU}.}\label{o:A:fig:underII}
\end{figure}

The three arcs obey the same balance equations as the teardrop. We look for a curve symmetric about the perpendicular bisector of $[P^-,P^+]$, with the joins shown in \Cref{o:A:fig:underII}. This reflection interchanges the two outer arcs and takes horizontal segments to segments parallel to $v$.

The four straight pieces must then have a common length. Indeed, $A'+C'+q'=0$ makes the net displacement along the arcs zero. In a closed curve the four segments must therefore cancel in opposite pairs, since the two directions are independent. Reflection identifies the lengths of the two pairs. Writing $\ell_\varepsilon$ for this common length gives
\[
 C(0)-q(0)=P^--P^++2\ell_\varepsilon(1,0).
\]
Its horizontal component must be $s\varrho_A(0)$ by the contact relation at zero. This determines $\ell_\varepsilon$ once we know the radii.

We center the oscillation at $\varkappa/2$ to impose reflection symmetry. Only its amplitude $m$ remains to be found. Below we derive it by projecting the displacement along the outer arcs onto the line through $P^-,P^+$. We use $X_\varkappa=\nu\varkappa/2$ and the coefficients $N_1,N_2$ of \eqref{eq:turn-end-coefficients}.
From here to the end of the chapter, $m$, $\Phi_\pm$, $\varrho_A$, $\varrho_C$, $A$, $C$ and $q$ denote the objects defined below. They depend on $\varkappa$. At $\varepsilon=0$ the amplitude and the radii are those of the teardrop (\Cref{o:A:prop:statU}(g)).
Let $r_0=\frac1{2+c}$ and $\phi(x)=\cos\nu x+\chi\sin\nu x$ as in Definition~\ref{o:A:def:td}, and put $\Phi_\pm=\phi(\pm\frac\varkappa2)=\cos X_\varkappa\pm\chi\sin X_\varkappa$,
\begin{gather*}
m=\frac{3r_0\cos\bar\gamma}{s\chi N_2},\qquad
 \chi N_2=2\Phi_+\sin\bar\gamma+\Phi_-\sin\tfrac\varepsilon2,\\
 \varrho_A(t)=r_0+m\,\phi\big(t-\tfrac\varkappa2\big),\qquad \varrho_C(t)=\varrho_A(\varkappa-t),\\
\ell_\varepsilon=\frac12\Big[\tan\frac\varepsilon2+s\,\varrho_A(0)\Big],\qquad \varrho_A(0)=r_0+m\,\Phi_- ,
\end{gather*}
\begin{equation}\label{o:A:eq:QstarU}
Q^*_{\rm II}(\theta,\varepsilon)=\frac{\varkappa}{2+c}+\frac{2m}{\nu}\sin X_\varkappa+\ell_\varepsilon .
\end{equation}
By \Cref{o:A:lem:signsU}, $m>0$. Define the curves
\[
\begin{aligned}
 C(t)&=P^-+(\ell_\varepsilon,0)+\int_0^t\varrho_Cv_2,\\
 A(t)&=C(\varkappa)+\int_0^t\varrho_Av_1,\\
 q(t)&=P^+-(\ell_\varepsilon,0)-\int_0^t\big(\varrho_Av_1+\varrho_Cv_2\big).
\end{aligned}
\]

\begin{proposition}[The stationary data]\label{o:A:prop:statU}
Let $\theta\in(\pi/2,\pi)$ and $0<\varepsilon<\gamma$.
\begin{enumerate}[label=(\alph*)]
\item $s\varrho_A'=2\varrho_C+c\varrho_A-1$ and $s\varrho_C'=-2\varrho_A-c\varrho_C+1$.
\item \textup{(Closure.)} $A(\varkappa)=P^+-\ell_\varepsilon v$ and $q(\varkappa)=P^-+\ell_\varepsilon v$. So the four segments $[q(0),P^+]$, $[A(\varkappa),P^+]$, $[P^-,C(0)]$ and $[q(\varkappa),P^-]$ (the slide) have the same length $\ell_\varepsilon$.
\item \textup{(Contact relations.)} $e_1\cdot(A-q)=1$, $v_1\cdot(A-q)=-s\varrho_C$, $e_2\cdot(C-q)=1$, $v_2\cdot(C-q)=s\varrho_A$ on $[0,\varkappa]$.
\item $d^*=(a^*,b^*)$ with $a^*=e_1\cdot A$, $b^*=e_2\cdot C$ belongs to $\mathcal H^\varkappa_1$. Its contact points are $A$ and $C$, with $\rho_1=\varrho_A$, $\rho_2=\varrho_C$; its tip is $V=C(\varkappa)=A(0)$; its inner corner is $q$; and $F=-s\varrho_C$, $G=-s\varrho_A$.
\item $D\mathcal Q^\varkappa(d^*)[L]=0$ for every $L\in\mathcal H^\varkappa_0$.
\item $\mathcal Q^\varkappa(d^*)=\frac12\int_0^\varkappa(\varrho_A+\varrho_C)\dd t+\ell_\varepsilon=Q^*_{\rm II}(\theta,\varepsilon)$.
\item At $\varepsilon=0$ the amplitude reduces to that of \Cref{o:A:def:td}, $\ell_0=\frac12\ell$ and $Q^*_{\rm II}(\theta,0)=\Tarea(\theta)$. The function $Q^*_{\rm II}(\theta,\cdot)$ is smooth on $[0,\gamma)$.
\end{enumerate}
\end{proposition}
\begin{proof}
(a) The radii solve \eqref{o:A:eq:ode} by the same even and odd parts as in \Cref{o:A:lem:ode}. Only the midpoint of the parameter interval has changed.

(b)--(c) Use the contact vectors $R_1,R_2$ of \Cref{o:A:lem:vectors}. Put $t_*=\varepsilon/2$ and $U=P^+-P^--\ell_\varepsilon\big((1,0)+v\big)$, and let $B=u_{\pi/2-t_*}$ as in the bisector frame before \eqref{eq:tip-bisector}. Since $P^+-P^-=B/\cos t_*$ and $(1,0)+v=2\sin t_*\,B$,
\[
 U=\big(\cos t_*-s\varrho_A(0)\sin t_*\big)B .
\]
We need $A(\varkappa)-C(0)=U$. At the two outer ends the definition of $\ell_\varepsilon$ gives
\[
 R_1(\varkappa)=P^+-P^--2\ell_\varepsilon v,\qquad
 R_2(0)=P^--P^++2\ell_\varepsilon(1,0),
\]
so $R_1(\varkappa)-R_2(0)=2U$. Since $C(\varkappa)=A(0)$, \eqref{o:A:eq:contact-span} gives
\[
 3\big(A(\varkappa)-C(0)\big)=\big(R_1(\varkappa)-R_2(0)\big)+\big(R_2(\varkappa)-R_1(0)\big).
\]
So it remains to show that the tip term $R_2(\varkappa)-R_1(0)$ equals $U$. Here
\[
 R_2(\varkappa)-R_1(0)=2\big(s\varrho_A(\varkappa)\sin\bar\gamma-\cos\bar\gamma\big)B .
\]
Thus closure is one scalar equation,
\[
 \begin{aligned}
 sm\big(2\Phi_+\sin\bar\gamma+\Phi_-\sin t_*\big)
 &=\cos t_*+2\cos\bar\gamma-sr_0(2\sin\bar\gamma+\sin t_*)\\
 &=3r_0\cos\bar\gamma .
 \end{aligned}
\]
For the last equality use $\bar\gamma+t_*=\gamma$ and $1/r_0=2-\cos\gamma$. This is exactly the defining equation for $m$.

We have obtained $A(\varkappa)=P^+-\ell_\varepsilon v$. Integrating $q'=-A'-C'$ now gives $q(\varkappa)=P^-+\ell_\varepsilon v$. The two outer-end formulas above therefore say $R_1=A-q$ at $\varkappa$ and $R_2=C-q$ at zero. By \Cref{o:A:lem:vectors} both identities hold throughout, giving (c).

(d) As in \Cref{o:A:prop:tearcap}, differentiating $a^*=e_1\cdot A$ gives $a^{*\prime}=v_1\cdot A$ and $a^*+a^{*\prime\prime}=\varrho_A$, and likewise for $b^*$. Thus the contacts are $A,C$ and their common endpoint is the tip. Part (b) places the end contacts on the prescribed lines. The normal components in (c) give $q=y-w$, and the tangential components give $F,G$ by \eqref{o:A:eq:wfeet}.

(e) As in \Cref{o:A:prop:tearcap}(c), it suffices to take $L$ smooth. Indeed $\mathcal Q^\varkappa$ is a quadratic polynomial, continuous in the $W^{1,2}$ norm by \Cref{o:A:lem:smoothU}, and smooth pairs are dense in $\mathcal H^\varkappa_0$. At $d^*$ the three arcs balance since $q'=-A'-C'$. For variations of the data at fixed $\varkappa$, both wall angles are fixed. By \Cref{lem:balanced-variation} the arcs contribute zero. The four end segments remain on their fixed lines and the two tip segments have zero length at $d^*$, proving stationarity.

(f) Group the signed area contributions as in the teardrop area formula. The three arcs together contribute
\[
 \tfrac12\int_0^\varkappa\big((A-q)\times A'+(C-q)\times C'\big)\dd t
 =\tfrac12\int_0^\varkappa(\varrho_A+\varrho_C)\dd t
\]
by balance and (c). Each pair of opposite segments contributes $\ell_\varepsilon/2$. Indeed, their supporting lines are one unit apart and we may compute both cross products from an origin on one of the lines, since their displacements cancel. On the other line the outward normal points away from this origin. The tip segments have zero length. Integrating the cosine gives
$\int_0^\varkappa\varrho_A=\int_0^\varkappa\varrho_C=r_0\varkappa+(2m/\nu)\sin X_\varkappa$.

(g) At $\varepsilon=0$ we have $\varkappa=\bar\gamma=\gamma$ and $\chi N_2=2s\Phi_+$. Thus $m=-3c/(2(2+c)s^2\Phi_+)$ as in \Cref{o:A:def:td}. The radii are those of the teardrop and $\ell_0=s\varrho_A(0)/2=\ell/2$ by \Cref{o:A:lem:pos}. The area formula in (f) therefore gives $Q^*_{\rm II}(\theta,0)=\Tarea(\theta)$. Smoothness follows from $N_2>0$.
\end{proof}

\begin{theorem}[The maximum of $\mathcal Q_\varkappa$]\label{o:A:thm:QmaxU}
Let $\theta\in(\pi/2,\pi)$, $0<\varepsilon<\gamma$ and $\varkappa=\gamma-\varepsilon$. For every $\varkappa$-cap $K$, translated horizontally so that $a_K(\varkappa)=\frac12\cos\varepsilon$,
\[ \mathcal Q_\varkappa(K)=Q^*_{\rm II}(\theta,\varepsilon)+\Psi_\varkappa\big(y_K-y_{d^*}\big)\ \le\ Q^*_{\rm II}(\theta,\varepsilon). \]
Hence $|S|\le Q^*_{\rm II}(\theta,\varepsilon)$ for every full $S\in\mathcal U_\varkappa$.
\end{theorem}
\begin{proof}
For both data $y_2(0)=-b(0)=-\frac12$ and $n\cdot y(\varkappa)=a(\varkappa)=\frac12\cos\varepsilon$, so the difference is in $\mathcal Y_\varkappa$. For any $d\in\mathcal H^\varkappa_1$, put $L=d-d^*$. By \Cref{o:A:prop:statU}(e),(f) and \Cref{o:A:lem:Q2U},
\[
 \mathcal Q^\varkappa(d)=Q^*_{\rm II}+\Psi_\varkappa(y_L).
\]
As in \Cref{o:A:thm:QmaxII}, this identity extends to the data of $K$ by \Cref{o:A:lem:smoothU} and continuity of $\Psi_\varkappa$. The inequality follows from \Cref{o:A:thm:concII}. The last statement is Theorem~\ref{o:A:thm:areaU}.
\end{proof}
So far we have used stationarity on the affine space of support data. To show that the bound is sharp, we still have to verify that the arcs enclose an admissible set. This needs the positivity of the end radius (\Cref{o:A:lem:rhoU}), so we do it last, in \Cref{o:A:rem:attained}.

\section{The loss from shortening the turn}
We now compute how the maximal value changes as the turn is shortened.

\begin{lemma}\label{o:A:lem:dQU}
For $\theta\in(\pi/2,\pi)$ and $0<\varepsilon<\gamma$,
\[ \frac{\partial Q^*_{\rm II}}{\partial\varepsilon}(\theta,\varepsilon)=-\ell_\varepsilon\Big(\ell_\varepsilon-\tan\frac\varepsilon2\Big)=-\frac14\Big[s^2\varrho_A(0)^2-\tan^2\frac\varepsilon2\Big]. \]
\end{lemma}
\begin{proof}
Differentiate the signed area of $\Gamma_{d^*}$ with respect to $\varkappa$ at fixed $\theta$. As in the proof of \Cref{o:A:prop:statU}(e), the three arcs balance and their wall angles at fixed $t$ do not vary. By \Cref{lem:balanced-variation} only the two inclined segments contribute.

Put $l=\ell_\varepsilon$. Parametrize the slide and the upper inclined segment respectively by
\[
 P^-+xv,\qquad P^+-xv,\qquad x:l\longrightarrow0 .
\]
Write a dot for the derivative in $\varkappa$ at fixed $x$. Since $\varepsilon=\gamma-\varkappa$, we have $\dot v=-n$, $\dot P^+=0$ and $\dot P^-=\tfrac12\sec^2(\varepsilon/2)(1,0)$. In particular $\dot P^-\times v=\tan(\varepsilon/2)$. The two contributions to $\oint\dot z\times dz$ are therefore
\[
 \frac{dQ^*_{\rm II}}{d\varkappa}
 =\int_l^0\big(\tan(\varepsilon/2)-x\big)\,dx+\int_l^0(-x)\,dx
 =l\big(l-\tan(\varepsilon/2)\big).
\]
Changing the sign and using $2l=s\varrho_A(0)+\tan(\varepsilon/2)$ gives both forms of the derivative.
\end{proof}
Thus the maximum grows with the rotation angle $\varkappa$ precisely while $\ell_\varepsilon>\tan(\varepsilon/2)$, the condition that the perpendicular from $P^+$ meets the interior of the slide (\Cref{o:A:fig:underII}).

\begin{lemma}[The end radius]\label{o:A:lem:rhoU}
Let $\theta\in(\pi/2,\pi)$. Then $s\varrho_A(0)>\tan\frac\varepsilon2$ for $0\le\varepsilon<\gamma$. Consequently $Q^*_{\rm II}(\theta,\cdot)$ is strictly decreasing on $[0,\gamma)$, and $Q^*_{\rm II}(\theta,\varepsilon)\to\frac1s$ as $\varepsilon\to\gamma$.
\end{lemma}
\begin{proof}
The closure equation has already determined the amplitude in terms of $N_2$. To recover the other endpoint coefficient, put $t_*=\varepsilon/2$ and resolve $N_1$ into its cosine and sine parts as in \eqref{eq:turn-end-coefficients},
\[
 N_1=(\cos t_*+2\cos\bar\gamma)\cos X_\varkappa
     +(\cos t_*-2\cos\bar\gamma)\frac{\sin X_\varkappa}{\chi}.
\]
Using $\bar\gamma+t_*=\gamma$ and $\chi^2=(2+c)/(2-c)$ to compare coefficients with $\chi N_2=2\Phi_+\sin\bar\gamma+\Phi_-\sin t_*$ gives
\[
 (2+c)N_1=s\chi N_2+3\cos\bar\gamma\,\Phi_-,
 \qquad
 s\varrho_A(0)=s(r_0+m\Phi_-)=\frac{N_1}{\chi N_2}.
\]
The comparison in \Cref{o:A:lem:signsU} gives the desired inequality, and \Cref{o:A:lem:dQU} gives strict decrease. As $\varepsilon\to\gamma$ we have $X_\varkappa\to0$ and $\bar\gamma\to\gamma/2$, so $N_1\to3\cos(\gamma/2)$ and $\chi N_2\to3\sin(\gamma/2)$. Hence $\ell_\varepsilon\to\frac12(\tan(\gamma/2)+\cot(\gamma/2))=1/s$. Since $m$ stays bounded, \eqref{o:A:eq:QstarU} gives the same limit for $Q^*_{\rm II}$.
\end{proof}

\begin{proof}[Proof of Theorem~\ref{o:A:thm:underII}]
(a) Put $\widehat S=\varrho\big(S-(0,\frac12)\big)$. By \Cref{o:A:lem:redU}(a), $\widehat S\in\mathcal U_\varkappa$ with $\varkappa=\gamma-\varepsilon$. The two width directions become $e_2(0)$ and $e_1(\varkappa)$, so $\widehat S$ is full. Apply \Cref{o:A:thm:QmaxU} for the bound, \Cref{o:A:prop:statU}(g) for the initial value and \Cref{o:A:lem:dQU} for the derivative.

(b) By \Cref{o:A:lem:rhoU}, $Q^*_{\rm II}$ decreases strictly from $\Tarea(\theta)$ to the limit $1/s$ as $\varepsilon$ increases from zero to $\gamma$.

(c) Take $S$ nonempty. If $\theta-\pi<\omega<0$, extend the turn of $\widehat S$ by \Cref{o:A:lem:redU}(c). If it reaches $\gamma$, that lemma gives strict loss. Otherwise the extended copy $S'$ is full in $\mathcal U_{\varkappa'}$, with a positive deficit $\varepsilon'=\gamma-\varkappa'\le\varepsilon$. \Cref{o:A:thm:QmaxU} and part (b) give $|S|=|S'|\le Q^*_{\rm II}(\theta,\varepsilon')<\Tarea(\theta)$.

For $0\le\omega\le\theta-\pi/2$ the two strips alone suffice. Since $\pi/2\le\theta-\omega\le\theta$, \Cref{o:prop:A-elementary}(b) gives
\[
 |S|\le\frac1{\sin(\theta-\omega)}\le\frac1s<\Tarea(\theta).
\]
\end{proof}

\section{Sharpness under four contacts}
The stationary data bound an actual set, so the bound is attained.

\begin{corollary}[Attainment of the partial-rotation bound]\label{o:A:rem:attained}
For $\pi/2<\theta<\pi$ and $0<\varepsilon<\gamma$, put $\varkappa=\gamma-\varepsilon$. The curve $\Gamma_{d^*}$ of the stationary data bounds a convex body that is full in $\mathcal U_\varkappa$. Its area is $Q^*_{\rm II}(\theta,\varepsilon)$, the maximum among full sets.
\end{corollary}
\begin{proof}
We use the same convexity test as for the full teardrop. By \Cref{o:A:lem:rhoU}, $s\varrho_A(0)>\tan(\varepsilon/2)$. Thus $\ell_\varepsilon>0$, and both radii are positive since the minimum of $\cos x+\chi\sin x$ on $[-X_\varkappa,X_\varkappa]$ occurs at $-X_\varkappa$. Here $X_\varkappa<\pi/2$ by \Cref{o:A:lem:phase}. The sum of the radii is
\[
 2r_0+2m\cos\big(\nu(t-\varkappa/2)\big)\ge2/(2+c).
\]
By \Cref{o:A:prop:statU}(a)--(c) the arcs obey the contact equations and the four joins have exactly the directions required in \Cref{lem:three-contact-turn}. Hence $\Gamma_{d^*}$ bounds a convex body $S$.

The horizontal segments support $S$ on the two edges of $H$. The two inclined segments have outward normals $n$ and $-n$, so $S$ also lies in the last strip and meets both $\Pi^\pm$. At each time $t$, the supporting normals $e_1(t),e_2(t)$ at $A(t),C(t)$ put $S$ behind the two outer walls by \Cref{o:A:prop:statU}(c). The supporting normal at $q(t)$ is a linear combination of these two normals with strictly negative coefficients. Thus every $z\in S$ satisfies
\[
 (\varrho_A e_1+\varrho_C e_2)\cdot(z-q)\ge0 ,
\]
which excludes the open wedge. This proves fullness and membership in $\mathcal U_\varkappa$. The area is $Q^*_{\rm II}$ by \Cref{o:A:prop:statU}(f), attaining the bound of \Cref{o:A:thm:QmaxU}.
\end{proof}

This gives the exact first-order cost of shortening a full turn. By \Cref{o:A:thm:underII}(a) and $\ell_0=\ell/2$,
\[
 Q^*_{\rm II}(\theta,\varepsilon)
 =\Tarea(\theta)-\frac{\ell^2}4\,\varepsilon+O(\varepsilon^2),
\]
where $\ell$ is the length of either horizontal edge of the teardrop.

For an arbitrary moving sofa with net rotation $\omega\le\theta-\pi/2$, \Cref{o:lem:A-reduction} puts a congruent copy in $\SII$ or $\mathcal S_\omega$ according to whether $\omega\le\theta-\pi$ or $\omega>\theta-\pi$. Thus \Cref{o:A:thm:muII,o:A:thm:underII} give the bound $\Tarea(\theta)$ throughout this range, with strict inequality in the second case.

\chapter{The Pattern-I Upper Bound}\label{o:ch:B}

For an obtuse turn the corner path can loop. Its signed area then counts some parts of the niche more than once, and the two tails may overlap. Either error can make the triple functional $\Q_\theta$ too small to bound the area of the sofa.

We first show that the sum of squares in \Cref{u2:prop:sos} leaves room to increase $\Q_\theta$ by a term measuring negative arm lengths. Even with this correction the maximum at the cuts of $G_\theta$ is $\Garea(\theta)$ for $\theta\le\theta_c$ (\Cref{o:B:cor:Qpen}). We then compare the multiplicity of the signed area with the actual loss to the niche. The correction absorbs the cost of moving the cuts past loops, up to the two errors isolated in \Cref{o:B:thm:defect}.

The rest of the full-turn argument is geometric. We show that both errors vanish for any maximizer with the properties in \Cref{o:B:def:structured}. The existence of one such maximizer will therefore give $\muI=\Garea$, and the equality case will recover its cap. \Cref{o:ch:C} proves the required structure. The last two sections here treat shortened turns and compare angles above $\theta_c$ with the crossing angle itself.

\paragraph{Conventions.} Throughout $\theta\in(\frac\pi2,\pi)$ is fixed, with the notation of \Cref{app:symbols}. We write $x^+=\max(x,0)$ and $x^-=\max(-x,0)$, so $x=x^+-x^-$. A prime is a derivative in the time $t$. When a quantity depends affinely on a parameter $\lambda$ (a Minkowski combination), a dot is its derivative in $\lambda$. For $x,y\in\R^2$, $x\times y=x_1y_2-x_2y_1$, so $x\times v_\psi=x\cdot u_\psi$. For an absolutely continuous curve $\gamma$ put $\mathcal J(\gamma)=\frac12\int\gamma\times\gamma'$, and $\mathcal J(x,y)=\frac12\,x\times y$ for the segment from $x$ to $y$. $\mathcal J$ is additive under concatenation, changes sign under reversal, vanishes on segments of the floor, and for three collinear points $\mathcal J(x,y)+\mathcal J(y,z)+\mathcal J(z,x)=0$. For a closed absolutely continuous curve $\Gamma$,
\begin{equation}\label{o:B:eq:green}
\mathcal J(\Gamma)=\int_{\R^2}\operatorname{wind}(\Gamma,z)\dd z ,
\end{equation}
where the winding number is defined off the null set $\Gamma$. We use the identities
\begin{equation}\label{o:B:eq:frame}
\sin t\,\ua+\sin(\theta-t)\,\ub=(0,s),\qquad \sin t\,\va+\sin(\theta-t)\,\vb=(-s,0),
\end{equation}
$\va(t)\cdot\ua(r)=-\sin(t-r)$,
and $\vb(t)\cdot\ua(r)=-\sin(\theta+t-r)$, $\ua\times\va=\ub\times\vb=1$, $\va\times\vb=s$.

\section{Caps and the relaxed problem}\label{o:sec:B-caps}
We return to the caps of \Cref{fw:ch:caps} and the fixed strip $P$. Since $\alpha(\theta)=\beta(0)=\frac\pi2$, $q_2(0)=q_2(\theta)=0$, and $W(0)$, $W(\theta)$ lie below the floor. For $\theta\le\theta_c$, \eqref{eq:three-structural-bracket} gives $s>2/3$ and \Cref{o:cor:A-lower} gives $\muI\ge\Garea\ge M_0>\sqrt{2\sqrt3}>1/s$. Thus \Cref{o:B:lem:ground} reduces the problem to grounded caps.

\paragraph{Regular caps.} A cap $K$ is \emph{regular} if it is grounded and $\sigma_K$ is absolutely continuous on $J\setminus\{\frac\pi2\}$, and \emph{tight} if every face of $K$ with normal in $J$ meets $K\setminus\N(K)$. Regularity allows an edge at the top but rules out all other atoms on $J$. Consequently $a,b\in C^1[0,\theta]$ with absolutely continuous derivatives and nonnegative radii $\ra=a''+a$, $\rb=b''+b$ almost everywhere. The outer contacts satisfy
\[
 c_\alpha=a\ua+a'\va,\qquad c_\beta=b\ub+b'\vb,\qquad
 c_\alpha'=\ra\va,\qquad c_\beta'=\rb\vb .
\]
Write $[V_L,V_R]$ for the floor edge and $[T_L,T_R]$ for the top edge. The first arc runs from $V_R$ to $T_R$ and the second from $T_L$ to $V_L$. Setting the heights of $c_\alpha(0)$ and $c_\beta(\theta)$ equal to zero gives
\begin{equation}\label{o:B:eq:floor}
a'(0)=\tfrac {|c|}s\,a(0),\qquad b'(\theta)=-\tfrac {|c|}s\,b(\theta).
\end{equation}
The arm-length functions are given by
\begin{equation}\label{o:B:eq:FG}
\begin{aligned}
sF&=q\cdot\va-a', & q\cdot\va&=\frac{(b-1)-c\,(a-1)}s,\\
sG&=b'-q\cdot\vb, & q\cdot\vb&=-\frac{(a-1)-c\,(b-1)}s ,
\end{aligned}
\end{equation}
and, by \Cref{lem:corners,lem:fprime} with $sF=f-\tau$, $sG=g-\tau$, satisfy the kinematic equations
\begin{equation}\label{o:B:eq:kin}
q'=G\va+F\vb,\qquad sF'+|c|F=1+G-\ra,\qquad -sG'+|c|G=1+F-\rb,
\end{equation}
with $F(0)=G(\theta)=c/s^2$. The arc $c_\alpha$ rises from the floor to the top line while $c_\beta$ descends from the top line to the floor. Integrating the vertical velocities gives
\begin{equation}\label{o:B:eq:heights}
\int_0^\theta\sin(\theta-r)\,\ra(r)\dd r=1,\qquad\int_0^\theta\sin r\,\rb(r)\dd r=1 .
\end{equation}
The points
\[ \EB(t)=q-sF\va=c_\alpha-\ua,\qquad \ED(t)=q+sG\vb=c_\beta-\ub \]
are the points of tangency of the inner $\alpha$- and $\beta$-walls with their envelopes. Their velocities are $\EB'=(\ra-1)\va$ and $\ED'=(\rb-1)\vb$. For $0<t<\theta$ the inner walls meet the floor at the \emph{feet}
\[ X_\alpha(t)=q-\frac{q_2}{\sin(\theta-t)}\,\va,\qquad X_\beta(t)=q+\frac{q_2}{\sin t}\,\vb , \]
and $X_\alpha(t)_1-X_\beta(t)_1=s\,q_2(t)/(\sin t\sin(\theta-t))$. For $z\in\R^2$ the wall functions $A_z(t)=(z-q(t))\cdot\ua(t)$, $B_z(t)=(z-q(t))\cdot\ub(t)$ satisfy
\begin{equation}\label{o:B:eq:AB}
\begin{gathered}
A_z'=sF+(z-q)\cdot\va=sF+\frac{B_z-cA_z}s,\qquad B_z'=(z-q)\cdot\vb-sG,\\
A_z''+A_z=1-\ra,\qquad B_z''+B_z=1-\rb .
\end{gathered}
\end{equation}
For a point $z=(z_1,0)$ of the floor, $A_z(t)=(z_1-X_\alpha(t)_1)\sin(\theta-t)$ and $B_z(t)=(X_\beta(t)_1-z_1)\sin t$. 

\begin{lemma}[Contact points]\label{o:B:lem:contact}
Let $K$ be a tight regular cap. Then $c_\alpha(t)\notin\N(K)$ for $0\le t<\theta$ and $c_\beta(t)\notin\N(K)$ for $0<t\le\theta$; in particular $V_L,V_R\notin\N(K)$. Every point $p\in\partial K$ with $0<p_2<1$ is a contact point, and so is every endpoint of the floor edge.
\end{lemma}
\begin{proof}
Except at the top normal, regularity makes every supporting face with normal in $J$ a point. Tightness therefore puts each of these points outside $\N(K)$. A boundary point with $0<p_2<1$ has an outer normal in $J\setminus\{\frac\pi2\}$, because $K=P\cap\bigcap_{\psi\in J}H_K(\psi)$.
\end{proof}
For a tight cap, the conclusion about $V_R,V_L$ uses regularity only at $\alpha(0),\beta(\theta)$. An edge with one of these normals could meet the surviving set away from its floor endpoint.

\begin{proposition}[The top line]\label{o:B:prop:topline}
For any cap let $R_y(t),L_y(t)$ be the abscissae where the two inner walls at time $0<t<\theta$ meet the line of height $y$. These functions are locally absolutely continuous. With $T=\theta-t$ and contact heights $h_\alpha,h_\beta\in[0,1]$ we have
\[
 R_y'=\frac{h_\alpha-\cos T-y}{\sin^2 T},\qquad
 L_y'=\frac{h_\beta-\cos t-y}{\sin^2 t},\qquad
 R_y-L_y=\frac{s(q_2-y)}{\sin t\sin T}.
\]
The derivative formulas hold wherever the respective support is differentiable, in particular almost everywhere. If $\theta<\pi-\arcsin((\sqrt5-1)/2)$, then $(R_1-L_1)'\ge s/c^2-1>0$ a.e.\ on $(0,\theta-\pi/2]$. Hence $q_2(\theta-\pi/2)\le1$ implies $q_2<1$ on $(0,\theta-\pi/2)$, with the reflected implication at $\pi/2$.
\end{proposition}
\begin{proof}
The support functions $a,b$ are Lipschitz, and
\[
 R_y=\frac{a-1-y\cos T}{\sin T},\qquad
 L_y=\frac{y\cos t-b+1}{\sin t}.
\]
Differentiation uses $a'\sin T+a\cos T=h_\alpha$ and $b\cos t-b'\sin t=h_\beta$. The difference is $(q_2-y)(\cot t+\cot T)$ since both walls pass through $q$. For $t\le\theta-\pi/2$, the height bounds give
\[
 (R_1-L_1)'\ge\frac{\cos t}{\sin^2t}-\frac1{1-\cos T}\ge\frac{s}{c^2}-1
\]
because $\cos T\le0$. This is positive precisely when $s^2+s>1$. Integration and reflection give the assertions.
\end{proof}

\section{The triple functional}\label{o:sec:B-triple}
We set up the triple functional of \Cref{z:sec:Q} for obtuse angles and general cuts.

\paragraph{Cuts, tail bodies, triples.} Fix two \emph{cuts} $0<\varphi<\chi<\theta$ and put $I=[\varphi,\chi]$. For a cap $K$ let
\[ H^\alpha(t)=\{z:A_z(t)\ge0\},\qquad H^\beta(t)=\{z:B_z(t)\ge0\}, \]
the two closed half-planes whose union is the complement of $W(t)$. The \emph{cut lines} are $\Pi_\alpha=\partial H^\alpha(\varphi)$ and $\Pi_\beta=\partial H^\beta(\chi)$; they meet the floor at the feet $X_\alpha(\varphi)$, $X_\beta(\chi)$. At the height $y$ they have the abscissae
\[ x_R(y)=\frac{a(\varphi)-1-y\cos(\theta-\varphi)}{\sin(\theta-\varphi)},\qquad x_L(y)=-\frac{b(\chi)-1-y\cos\chi}{\sin\chi}, \]
and $H^\alpha(\varphi)=\{p_1\ge x_R(p_2)\}$, $H^\beta(\chi)=\{p_1\le x_L(p_2)\}$. The \emph{tail bodies} of $K$ are
\[ B_K=K\cap\bigcap_{t\in[\varphi,\theta]}H^\alpha(t),\qquad D_K=K\cap\bigcap_{t\in[0,\chi]}H^\beta(t). \]

\begin{definition}[Triples and the triple functional]\label{o:B:def:Q}
$\mathcal L_\theta=\mathcal L_\theta(\varphi,\chi)$ is the set of triples $(K,B,D)$ where $K$ is a grounded cap and $B,D\subset K$ are compact convex sets with
\begin{align*}
h_K(\alpha(t))+h_B(\alpha(t)+\pi)&\le1\quad(\varphi\le t\le\theta),\ \text{with equality at }t=\varphi,\theta,\\
h_K(\beta(t))+h_D(\beta(t)+\pi)&\le1\quad(0\le t\le\chi),\ \text{with equality at }t=0,\chi.
\end{align*}
The inequalities say $B\subset B_K$, $D\subset D_K$; the equalities say that $B$ touches $\Pi_\alpha$ and the floor, and $D$ touches $\Pi_\beta$ and the floor. Let $\mathbf b_B$ be the boundary arc of $B$ with outer normals in $(\alpha(\varphi)+\pi,\frac{3\pi}2)$; it runs from the lowest point $Y_B$ of $B\cap\Pi_\alpha$ to a point $Y_B^0$ of the floor. Let $\mathbf d_D$ be the arc of $D$ with normals in $(\frac{3\pi}2,\beta(\chi)+\pi)$, from a floor point $Y^0_D$ to the lowest point $Y_D$ of $D\cap\Pi_\beta$. Then
\[ \Q_\theta(K,B,D)=|K|+\mathcal J(\mathbf d_D)+\mathcal J(Y_D,q(\chi))-\mathcal J(q|_I)+\mathcal J(q(\varphi),Y_B)+\mathcal J(\mathbf b_B). \]
\end{definition}
Grounded caps are closed under Minkowski combinations. Indeed the floor normal and $J$ leave two gaps of length $\pi-\theta$. By \Cref{lem:normal-gaps} a convex body $K\subset P$ is therefore a grounded cap if and only if $h_K(\frac\pi2)=1$, $h_K(\frac{3\pi}2)=0$ and $\sigma_K$ vanishes off $J\cup\{\frac{3\pi}2\}$. These conditions are preserved, since $P$ is convex and $h_K$, $\sigma_K$ vary affinely by the first assertion of \Cref{z:lem:minklin}, which holds for all convex bodies. The remaining constraints are linear in the support functions. Hence $\mathcal L_\theta$ is convex under componentwise Minkowski combinations. A triple $(K,B_K,D_K)$ belongs to $\mathcal L_\theta$ if and only if $K$ is grounded, $B_K$ meets $\Pi_\alpha$ and the floor, and $D_K$ meets $\Pi_\beta$ and the floor.

\begin{figure}[t]
\centering
\begin{tikzpicture}[x=4.2cm,y=4.2cm]
\draw[black!45] (-3.05,0) -- (0.3,0); \draw[black!45] (-3.05,1) -- (0.3,1);
\fill[black!12] (-0.82,0.52) .. controls (-1.1,0.70) and (-1.8,0.70) .. (-2.08,0.52) -- (-1.95,0) -- (-0.95,0) -- cycle;
\fill[red!18] (-0.82,0.52) -- (-0.95,0) -- (-0.45,0) .. controls (-0.5,0.12) and (-0.62,0.32) .. (-0.82,0.52);
\fill[blue!18] (-2.08,0.52) -- (-1.95,0) -- (-2.45,0) .. controls (-2.40,0.12) and (-2.28,0.32) .. (-2.08,0.52);
\draw[thick] (-2.75,0) -- (-0.15,0) -- (0.05,0.42) -- (-0.25,1) -- (-2.65,1) -- (-2.95,0.42) -- cycle;
\draw[very thick] (-0.82,0.52) .. controls (-1.1,0.70) and (-1.8,0.70) .. (-2.08,0.52);
\draw[thick,red!70!black] (-0.82,0.52) .. controls (-0.62,0.32) and (-0.5,0.12) .. (-0.45,0);
\draw[thick,blue!70!black] (-2.08,0.52) .. controls (-2.28,0.32) and (-2.40,0.12) .. (-2.45,0);
\draw[densely dashdotted] (-0.95,0) -- (-0.70,1); \draw[densely dashdotted] (-1.95,0) -- (-2.20,1);
\fill (-0.82,0.52) circle (0.25pt) node[right=2pt,yshift=4pt] {\small$q(\varphi)$};
\fill (-2.08,0.52) circle (0.25pt) node[left=2pt,yshift=4pt] {\small$q(\chi)$};
\node[below] at (-0.95,0) {\small$X_\alpha(\varphi)$}; \node[below] at (-1.95,0) {\small$X_\beta(\chi)$};
\node[below] at (-2.75,0) {\small$V_L$}; \node[below] at (-0.15,0) {\small$V_R$};
\node at (-1.45,0.3) {\small core}; \node at (-0.66,0.07) {\small$R_B$}; \node at (-2.24,0.07) {\small$R_D$};
\node at (-0.64,0.8) {\small$\Pi_\alpha$}; \node at (-2.27,0.8) {\small$\Pi_\beta$};
\node at (-1.45,0.86) {$K\setminus\N(K)$};
\end{tikzpicture}
\caption{Schematic picture of the decomposition behind $\Q_\theta$, for $\theta>\frac\pi2$ and symmetric cuts. The cut lines $\Pi_\alpha$, $\Pi_\beta$ (dash-dotted) are the inner $\alpha$-wall of the time $\varphi$ and the inner $\beta$-wall of the time $\chi$. The thick arc $q|_I$ runs between them. Here the core cycle encloses the gray region once, and the junction segments have zero length. $R_B$ and $R_D$ lie between the cut lines, the floor and the tail bodies, whose arcs $\mathbf b_B$, $\mathbf d_D$ are drawn in red and blue.}\label{o:B:fig:triple}
\end{figure}
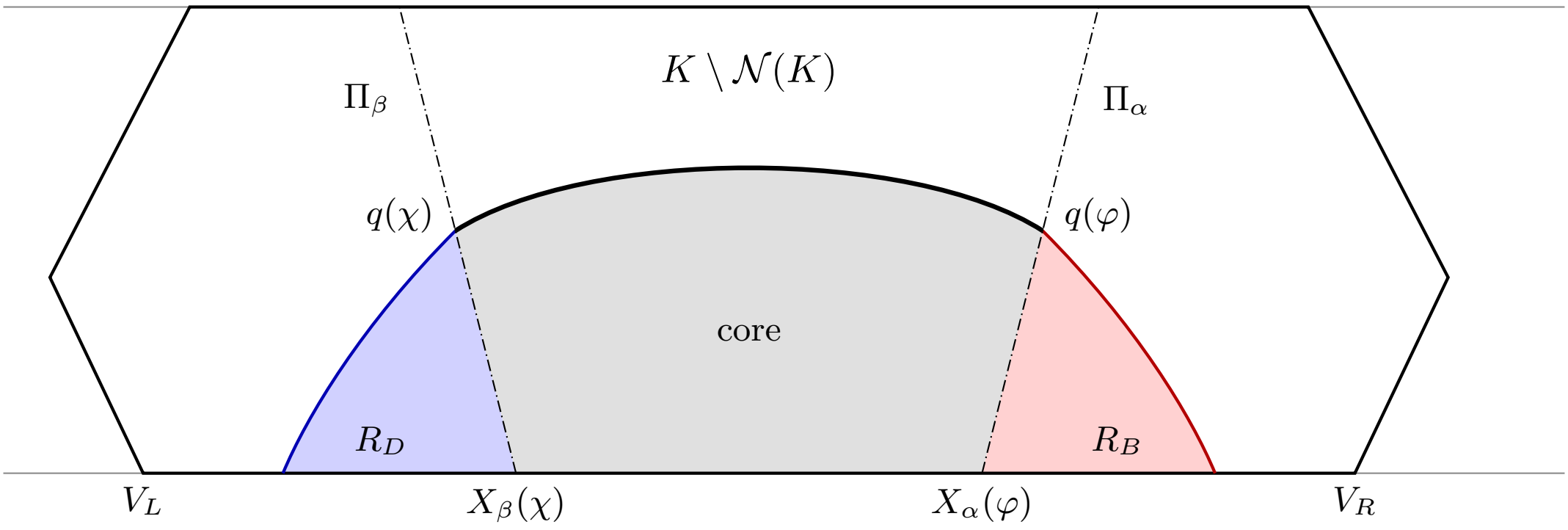

Three closed curves describe $\Q_\theta$ (Figure~\ref{o:B:fig:triple}). Let
\[ \Gamma_{\rm core}=q|_I\cdot[q(\chi),X_\beta(\chi)]\cdot[X_\beta(\chi),X_\alpha(\varphi)]\cdot[X_\alpha(\varphi),q(\varphi)], \]
let $R_B$ be the open set bounded by the curve $[Y_B,X_\alpha(\varphi)]\cdot[X_\alpha(\varphi),Y^0_B]\cdot\overline{\mathbf b_B}$ (the bar denotes reversal; $R_B=\emptyset$ if $Y_B=Y^0_B=X_\alpha(\varphi)$), and define $R_D$ on the left by the analogous boundary $[Y^0_D,X_\beta(\chi)]\cdot[X_\beta(\chi),Y_D]\cdot\overline{\mathbf d_D}$.

\begin{lemma}[Decomposition]\label{o:B:lem:decomp}
For $(K,B,D)\in\mathcal L_\theta$,
\[ |R_B|=\mathcal J(Y_B,X_\alpha(\varphi))-\mathcal J(\mathbf b_B),\qquad \Q_\theta(K,B,D)=|K|-\mathcal J(\Gamma_{\rm core})-|R_B|-|R_D| . \]
Moreover $R_B=\big(H^\alpha(\varphi)^\circ\cap\{p_2>0\}\big)\setminus B^\sharp$ with $B^\sharp=\bigcap_{\psi\in[\alpha(\varphi)+\pi,\frac{3\pi}2]}H_B(\psi)$, and the mirror statement holds for $R_D$.
\end{lemma}
\begin{proof}
The open cone $\Omega=H^\alpha(\varphi)^\circ\cap\{p_2>0\}$ has apex $X_\alpha(\varphi)$ and the edge directions $\va(\varphi)$ (up along $\Pi_\alpha$) and $e_1$. Write $C$ for the closed cone spanned by these directions. A unit vector has nonpositive scalar product with both generators precisely when it is $-\ua(t)$ for $\varphi\le t\le\theta$. These are exactly the directions in which $B+C$ has finite support, and there its support agrees with that of $B$. Since $B+C$ is closed and convex, $B^\sharp=B+C$. Its boundary consists of $\mathbf b_B$ and the rays along the cone edges starting at $Y_B,Y_B^0$. Thus $\Omega\setminus B^\sharp=R_B$.

The boundary of $R_B$ is oriented counterclockwise and the floor contributes zero. This gives the formula for $|R_B|$. To obtain the second formula, insert the foot $X_\alpha(\varphi)$ in the segment from $q(\varphi)$ to $Y_B$. All three points lie on $\Pi_\alpha$, so
\[
 \mathcal J(q(\varphi),Y_B)+\mathcal J(\mathbf b_B)
 =\mathcal J(q(\varphi),X_\alpha(\varphi))-|R_B|.
\]
The reflected identity on the $D$-side leaves exactly the reversed core cycle.
\end{proof}

\paragraph{Support data.} For $(K,B,D)\in\mathcal L_\theta$ let $a,b$ be the support values of $K$ and
\[ \breve a(t)=h_B(-\ua(t))\quad(\varphi\le t\le\theta),\qquad \breve b(t)=h_D(-\ub(t))\quad(0\le t\le\chi). \]
These four functions are Lipschitz with derivatives of bounded variation, and
\begin{equation}\label{o:B:eq:ends}
a(\theta)=b(0)=1,\qquad \breve a(\varphi)=1-a(\varphi),\quad\breve a(\theta)=0,\qquad\breve b(\chi)=1-b(\chi),\quad\breve b(0)=0 .
\end{equation}
The corner $q$ and the functions $sF$, $sG$ are defined by \eqref{o:B:eq:FG} almost everywhere, also for caps that are not regular. A Minkowski combination of triples has the affine combination of the data $(a,b,\breve a,\breve b)$.

These are precisely the end conditions of \eqref{u2:eq:ends} with $p=\breve a$ and $r=\breve b$. Thus the support formula of \Cref{u2:prop:rep} applies, including the side coefficient $\tfrac12\cot\theta=-|c|/(2s)$. In particular $\Q_\theta$ is quadratic. No derivative at either cut enters the formula, so the tail body can have a corner there.

\section{The cost of negative arms}\label{o:sec:B-sos}
The two arm squares in the second variation control the cost of a reversal on the core. We may choose where to switch from one arm to the other. For $m\in[\varphi,\chi]$ put
\[
 \Q^{\rm pen}_m=\Q_\theta+\frac{s^2}2\int_\varphi^m(F^-)^2\dd t
                       +\frac{s^2}2\int_m^\chi(G^-)^2\dd t .
\]

\begin{corollary}[Concavity with the arm correction]\label{o:B:cor:concave}
Both $\Q_\theta$ and $\Q^{\rm pen}_m$ are concave on $\mathcal L_\theta$.
\end{corollary}
\begin{proof}
Along a Minkowski segment \Cref{u2:prop:sos} gives
\begin{equation}\label{o:B:eq:sos}
 -\ddot\Q_\theta=s^2\int_\varphi^m\dot F^2\dd t
                 +s^2\int_m^\chi\dot G^2\dd t+\Sigma_m ,
\end{equation}
where $\Sigma_m\ge0$ is the sum of the remaining squares for $(x,y,\varpi,\varrho)=(\dot a,\dot b,\dot{\breve a},\dot{\breve b})$. Indeed \eqref{o:B:eq:FG} gives $\xi=s\dot F$ and $\eta=s\dot G$.

Adding the two integrals in the correction with the full arms in place of their negative parts leaves second derivative $-\Sigma_m$. To recover $\Q^{\rm pen}_m$ subtract the same integrals with the positive parts. These are convex because the arms vary affinely and $x\mapsto(x^+)^2$ is convex.
\end{proof}

\subsection{The reference triple}
We translate the construction of \Cref{o:ch:G} into the language of triples.

\begin{proposition}[Facts on $G_\theta$]\label{o:B:prop:Gfacts}
Let $\frac\pi2<\theta\le\theta_c$. The cap $K^*$ of $G_\theta$ has a datum $(\varphi_G,\psi_G)$ with $0<\varphi_G<\frac\theta2$ and $\varphi_G\le\theta-\psi_G\le\theta-\varphi_G$; put $I_G=[\varphi_G,\theta-\varphi_G]$ and write $F_*,G_*$ for its arm-length functions.
\begin{enumerate}[nosep,label=\textup{(G\arabic*)}]
\item $K^*$ is a regular cap, symmetric under the reflection in a vertical line ($\ra(t)=\rb(\theta-t)$, $F_*(t)=G_*(\theta-t)$), and a.e.\ on $[0,\theta]$
\[ \ra=G_*\mathbf 1_{I_G}+(1-\ra)\mathbf 1_{[\theta-\psi_G,\theta]},\qquad \rb=F_*\mathbf 1_{I_G}+(1-\rb)\mathbf 1_{[0,\psi_G]} . \]
\item $\EB(\theta-\psi_G)=q(\varphi_G)$ and $\ED(\psi_G)=q(\theta-\varphi_G)$.
\item $\EB([\theta-\psi_G,\theta])\subset K^*$, and $V_R=\EB(\theta)+(\ell,0)$ with $\ell\ge0$; mirror for $\ED$ and $V_L$.
\item $\N(K^*)\cap\{p_2>0\}$ lies in $K^*$ and is the open region bounded by $\ED|_{[0,\psi_G]}$, $q|_{I_G}$, $\EB|_{[\theta-\psi_G,\theta]}$ and the floor; and $\A(K^*)=\Garea(\theta)$.
\end{enumerate}
\end{proposition}
\begin{proof}
The two families in \Cref{o:A:thm:fam3,o:A:thm:fam5} have balanced data. Hence \eqref{o:A:eq:B} and its reflection give the two density identities and the joins in (G2). The boundary description in \Cref{o:A:lem:cap} gives regularity, since the two arcs have velocities $\ra\va,\rb\vb$ and only the top edge contributes an atom on $J$. The common rectangle in (N1) and \Cref{o:A:lem:ell,o:A:lem:cap} give (G3). Finally (G4) is the swept-niche identity in \Cref{o:A:swept-niche}.
\end{proof}

Let
\[ B^*=\operatorname{conv}\big(\EB([\theta-\psi_G,\theta])\cup\{V_R\}\big) \]
and $D^*$ its mirror image.

\begin{lemma}[The tail body of $G_\theta$]\label{o:B:lem:G12}
Let $\frac\pi2<\theta\le\theta_c$ and use the cuts $\varphi=\varphi_G$, $\chi=\theta-\varphi_G$. Put $T=\theta-\psi_G$.
\begin{enumerate}[nosep,label=\textup{(\alph*)}]
\item Both arms are nonnegative on $I_G$ and positive in its interior, and $\ra\le1$ a.e.\ on $[T,\theta]$.
\item $A_{\EB(t)}(r)\ge0$ for $t\in[T,\theta]$, $r\in[\varphi,\theta]$, and $A_{\EB(t)}(\varphi)>0$ for $t\in(T,\theta]$.
\item $(K^*,B^*,D^*)\in\mathcal L_\theta$, $Y_{B^*}=q(\varphi)$, $Y_{D^*}=q(\chi)$, and $\Q_\theta(K^*,B^*,D^*)=\Garea(\theta)$.
\end{enumerate}
\end{lemma}
\begin{proof}
The signs in \eqref{o:A:eq:three-signs} and \eqref{o:A:eq:five-signs} give the arm bounds. By reflection of \eqref{o:A:eq:three-rho} together with \Cref{o:A:lem:threebal}, and of \eqref{o:A:eq:five-rho}, $\ra<1$ almost everywhere on the tail. For $r,t\in[T,\theta]$ we therefore have
\[
 A_{\EB(t)}(r)
  =\int_r^t(1-\ra(x))\sin(x-r)\dd x\ge0 ,
\]
strictly for $t\ne r$. This covers the three-phase case, where $T=\varphi$. In the five-phase case \Cref{lem:five-clearance}(i) reflected in the axis of the sofa gives (b) on the entire interval, including the gap $[\varphi,T]$ before the tail starts.

\emph{The reference triple.} $\ua(r)$ has first coordinate $\sin(\theta-r)\ge0$, so (G3) gives $A_{V_R}(r)\ge A_{\EB(\theta)}(r)\ge0$. With (b), $B^*\subset H^\alpha(r)$ for all $r\in[\varphi,\theta]$, and $B^*\subset K^*$ by (G3). $B^*$ touches the floor at $\EB(\theta)$ and $\Pi_\alpha$ at $q(\varphi)=\EB(T)$. By (b) the rest of the tail lies strictly on the outer side of $\Pi_\alpha$, as does $V_R$ by the same horizontal comparison. Thus $Y_{B^*}=q(\varphi)$. For $T\le t\le\theta$ the normal $-\ua(t)$ supports $B^*$ at $\EB(t)$ by (b). The intermediate normals from $-\ua(\varphi)$ to $-\ua(T)$ all support at the junction $q(\varphi)$, since both extreme normals do. This identifies the entire arc $\mathbf b_{B^*}$ with $\EB|_{[T,\theta]}$.

By reflection $(K^*,B^*,D^*)\in\mathcal L_\theta$. The two junction segments of $\Q_\theta$ are points, and the remaining curve $\mathbf d_{D^*}\cdot\overline{q|_I}\cdot\mathbf b_{B^*}$, closed along the floor, is the boundary of $\N(K^*)\cap\{p_2>0\}$, traversed clockwise (G4). So $\Q_\theta(K^*,B^*,D^*)=|K^*|-|\N(K^*)\cap K^*|=\A(K^*)=\Garea(\theta)$.
\end{proof}

\begin{lemma}[First variation at the reference triple]\label{o:B:prop:crit}
With the cuts and angle of \Cref{o:B:lem:G12}, the derivative of $\Q_\theta$ from $(K^*,B^*,D^*)$ toward any triple in $\mathcal L_\theta$ is nonpositive.
\end{lemma}
\begin{proof}
Put $T=\theta-\psi_G$. By \Cref{o:B:lem:G12} the right tail joins the core at $q(\varphi)$ and follows $\EB$ with velocity $(\ra-1)\va$ on $[T,\theta]$. The intervening normals all support the same junction point. Thus its length measure is $(1-\ra)\mathbf1_{[T,\theta]}\dd t$, concentrated where the corresponding wall constraint is tight. Reflection gives the left tail. Now (G1) is exactly \eqref{eq:contact-balance}, and regularity excludes end atoms. Apply \Cref{cor:contact-balance}.
\end{proof}

\begin{corollary}[$\Q^{\rm pen}_m\le\Garea$]\label{o:B:cor:Qpen}
Let $\frac\pi2<\theta\le\theta_c$, $\varphi=\varphi_G$, $\chi=\theta-\varphi_G$ and $m\in[\varphi,\chi]$. Then
\[ \Q_\theta\le\Q^{\rm pen}_m\le\Garea(\theta)\qquad\text{on }\mathcal L_\theta, \]
with equality at $(K^*,B^*,D^*)$. The two functionals have exactly the same maximizers.
\end{corollary}
\begin{proof}
Join the reference triple to an arbitrary triple and put
$D(x,y)=(y-x)^2-(y^-)^2$. For $x\ge0$ this is nonnegative, since $y^-$ is the distance to $[0,\infty)$. For $x>0$ it vanishes only when $y=x$. The exact quadratic expansion \eqref{o:B:eq:sos} gives
\[
 \begin{aligned}
 2(\Garea-\Q^{\rm pen}_m)
  &=-2\dot\Q_\theta(0)+\Sigma_m\\
  &\quad+s^2\int_\varphi^m D(F_*,F)\dd t
          +s^2\int_m^\chi D(G_*,G)\dd t .
 \end{aligned}
\]
The first term is nonnegative by \Cref{o:B:prop:crit}. Both reference arms are positive in the open core by \Cref{o:B:lem:G12}(a). Thus equality forces the two arm differences to vanish on their respective intervals almost everywhere, so the penalty vanishes as well. The reverse implication follows from $\Q_\theta\le\Q^{\rm pen}_m$.
\end{proof}

\section{Defect bounds}\label{o:sec:B-defect}

The concavity argument bounds $\Q_\theta$. To bound the sofa we must still compare the area it subtracts from $K$ with the area actually lost to the niche. A point counted twice by a loop or by the two tails is removed from the sofa only once.

We first count the multiplicity at each point. We then move the cuts to control the winding of the core and estimate the area swept out in moving them. In \Cref{o:B:thm:defect} only two errors remain beyond the penalized functional. One measures negative arms on the wrong halves of the turn, and the other measures a possible overlap of the tails above the core.

Throughout this section $K$ is a tight regular cap and the triple is $(K,B_K,D_K)$.

\begin{definition}[Admissibility]\label{o:B:def:A}
$K$ is \emph{admissible at the cuts} $(\varphi,\chi)$ if the feet $X_\alpha(\varphi)$, $X_\beta(\chi)$ lie in $K$, $B_K$ meets $\Pi_\alpha$ and the floor, and $D_K$ meets $\Pi_\beta$ and the floor. Then $(K,B_K,D_K)\in\mathcal L_\theta(\varphi,\chi)$. The objects $\Gamma_{\rm core}$, $R_B$, $R_D$ of Section~\ref{o:sec:B-triple} are formed with $B_K$, $D_K$, and
\[ \nu_K=\operatorname{wind}(\Gamma_{\rm core},\cdot)+\mathbf 1_{R_B}+\mathbf 1_{R_D} . \]
\end{definition}

\begin{lemma}[Defect identity]\label{o:B:lem:identity}
If $K$ is admissible at $(\varphi,\chi)$, then $\A(K)-\Q_\theta(K,B_K,D_K)=\int_{\R^2}\big(\nu_K-\mathbf 1_{K\cap\N(K)}\big)\dd z$.
\end{lemma}
\begin{proof}
By \Cref{o:B:lem:decomp} and \eqref{o:B:eq:green}, the triple functional subtracts $\int_{\R^2}\nu_K\dd z$ from $|K|$. The actual area $\A(K)$ subtracts $|K\cap\N(K)|$. Taking the difference gives the identity.
\end{proof}

\begin{lemma}[Tail regions]\label{o:B:lem:RB}
If $X_\alpha(\varphi)\in K$ and $B_K$ meets $\Pi_\alpha$ and the floor, then, up to a null set,
\[ R_B=\{z\in K:\ z_2>0,\ A_z(\varphi)>0,\ A_z(t)<0\text{ for some }t\in(\varphi,\theta)\}, \]
and $R_B\subset K$. The mirror statement holds for $R_D$.
\end{lemma}
\begin{proof}
For $B=B_K$, \Cref{o:B:lem:decomp} gives $R_B=\Omega\setminus B^\sharp$, where $\Omega=H^\alpha(\varphi)^\circ\cap\{p_2>0\}$. The boundary of $R_B$ lies in $K$ by the assumption on the foot, so convexity gives $R_B\subset K$. Now
\[
 B_K\subset B^\sharp\subset\bigcap_{\varphi\le t\le\theta}H^\alpha(t),
 \qquad K\cap B^\sharp=B_K .
\]
Indeed in each direction $-\ua(t)$ the support of $B_K$ is at most $1-a(t)$. Thus within $K\cap\Omega$ membership in $R_B$ means that some inner wall inequality fails. The two endpoint inequalities hold strictly there, since $A_z(\varphi)>0$ and $A_z(\theta)=z_2>0$.
\end{proof}

\subsection{Crossings of a single wall}
There are two ways a point can cross the line of the inner $\alpha$-wall. Below the corner it crosses the boundary of the wedge. Above the corner it crosses only the continuation of the wall. The first kind of crossing determines the winding number. At a crossing of the second kind from $A_z>0$ to $A_z<0$, the corner must be moving in the positive $\alpha$-normal direction. Integrating over these crossings will give precisely the square of the negative part of the arm, with the coefficient in the correction.

Write a point on the line as $z=\Phi(t,\mu)=q(t)+\mu\va(t)$. At a crossing,
\begin{equation}\label{eq:alpha-passage}
 A_z'(t)=sF(t)+\mu,\qquad B_z(t)=s\mu,\qquad
 \partial_t\Phi\times\partial_\mu\Phi=-(sF(t)+\mu).
\end{equation}
These identities follow from \eqref{o:B:eq:kin} and \eqref{o:B:eq:AB}. We may ignore points on the corner path and on the two envelopes, which are absolutely continuous curves. Thus all zeros of $A_z,B_z$ are simple and hence finite in number on the compact time interval. We also exclude the lines at any fixed cuts in use.

For $0<r<u<\theta$ close the corner path along the \emph{same} wall at both ends. Write
\[
 C_\alpha[r,u]=[X_\alpha(r),q(r)]\cdot q|_{[r,u]}
 \cdot[q(u),X_\alpha(u)]\cdot[X_\alpha(u),X_\alpha(r)] .
\]
For a zero-length interval take the zero cycle.

\begin{lemma}[Wall crossings and winding]\label{o:B:lem:core}
For almost every $z$ above the floor, the winding number of $C_\alpha[r,u]$ about $z$ is the number of exits from $W(t)$ through the $\alpha$-wall minus the number of entries through that wall during $(r,u)$. Consequently, if $q_2(u)\ge0$, positive winding about $z$ of the cycle $\Gamma_{\rm core}$ formed with the cuts $\varphi=r$, $\chi=u$ implies $z\in W(t)$ for some $t\in[r,u]$.
\end{lemma}
\begin{proof}
Let $p$ traverse $C_\alpha[r,u]$. On the return along the floor use $p=X_\alpha(t)$ with $t$ decreasing from $u$ to $r$. This changes no winding above the floor. Keep $t$ fixed on the two joining segments. Express $z-p$ in the rotating orthonormal frame $(\ua(t),\va(t))$. The angle of the frame returns to its initial value, so the winding about zero is unchanged.

Count crossings of the negative vertical ray, positively from left to right. The joining segments have constant nonzero first coordinate in this frame. On the floor a vertical vector in frame coordinates must point up the wall since $z_2>0$ and $\va(t)_2>0$. Thus all crossings occur on the corner path, at $A_z=0$ and $\mu<0$. By \eqref{eq:alpha-passage} we have $B_z<0$ there, so a positive crossing is an exit and a negative crossing an entry.

To close along the $\beta$-wall at $u$ instead, add the oriented triangle
\[
 q(u)\ \longrightarrow\ X_\beta(u)\ \longrightarrow\ X_\alpha(u)\ \longrightarrow\ q(u).
\]
Its winding above the floor is $\mathbf1_{W(u)}$ almost everywhere, including when the triangle degenerates. Positive winding therefore requires either an exit through the $\alpha$-wall or membership in $W(u)$.
\end{proof}

\paragraph{Adapted cuts.} Fix a split point $m\in[\varphi,\chi]$. The \emph{adapted cuts} of $K$ are
\[ \varphi'=\sup\{t\in[\varphi,m]:F<0\text{ on }[\varphi,t)\},\qquad \chi'=\inf\{t\in[m,\chi]:G<0\text{ on }(t,\chi]\}, \]
so $\varphi'=\varphi$ if $F(\varphi)\ge0$, and $\varphi\le\varphi'\le m\le\chi'\le\chi$. When $\varphi'<\chi'$, a prime on a geometric object indicates the new cuts. In particular $B'_K\supset B_K$ and $D'_K\supset D_K$.

A point of $R_B$ starts with $A_z(\varphi)>0$ and later has $A_z<0$. We follow its first crossing. If it enters the wedge before the new cut, that entry cancels its contribution to $R_B$. If it enters later, the adapted tail still counts it. Only a crossing above the corner can escape both alternatives.

\begin{lemma}[Moving a cut]\label{o:B:lem:stretch}
Assume admissibility at both pairs of cuts, with $\varphi'<\chi'$. Put $\Gamma_B=C_\alpha[\varphi,\varphi']$. For almost every $z$ above the floor,
\[
 \operatorname{wind}(\Gamma_B,z)+\mathbf1_{R_B}(z)
 \le\mathbf1_{R_{B'}\cap\N(K)}(z)+n_B(z),
 \qquad
 \int_{\R^2}n_B(z)\dd z=\frac12\int_\varphi^\theta(sF^-)^2\dd t ,
\]
where $n_B$ counts passages $z=\Phi(t,\mu)$ with $\varphi<t<\theta$ and $0<\mu<-sF(t)$.
\end{lemma}
\begin{proof}
On $(\varphi,\varphi')$ the arm $F$ is negative. Hence every crossing below the corner has $A_z'<0$ by \eqref{eq:alpha-passage}. By \Cref{o:B:lem:core} the winding is nonpositive, and strictly negative if there is any such crossing.

It suffices to consider $z\in R_B$ with zero winding. By \Cref{o:B:lem:RB} there is a first zero $t$ of $A_z$ after $\varphi$, and $A_z'(t)<0$. If $\mu<0$, this is an entry into the wedge, so $z\in\N(K)$. It must occur after $\varphi'$ by the preceding paragraph. Hence $A_z(\varphi')>0$ and $A_z$ is negative just after $t$, giving $z\in R_{B'}$ by \Cref{o:B:lem:RB}. If $\mu>0$, then $0<\mu<-sF(t)$ and $n_B(z)\ge1$.

Finally the absolute Jacobian in this last range is $-sF(t)-\mu$. Its integral from $0$ to $sF^-(t)$ is $\tfrac12(sF^-(t))^2$. The area formula for $\Phi$ gives the asserted integral with multiplicity.
\end{proof}

Reflection and reversal of time give the corresponding estimate at $\chi$, with $\Gamma_D$ following the corner from $\chi'$ to $\chi$ and closing along the two $\beta$-walls and the floor. The two reversals preserve the sign of the winding, and $\int n_D=\tfrac12\int_0^\chi(sG^-)^2\dd t$.

\begin{figure}[tbp]
\centering
\begin{tikzpicture}[x=1.07cm,y=1.07cm,font=\small]
\begin{scope}
\fill[blue!10] (0,1.25)--(1.25,2.5) .. controls (.85,3) and (-.85,3) .. (-1.25,2.5)--cycle;
\fill[red!15] (-1.25,0)--(0,1.25)--(1.25,0)--cycle;
\draw[gray] (-2,0)--(2,0);
\draw[thick] (-1.25,2.5)--(1.25,0)--(-1.25,0)--(1.25,2.5);
\draw[blue,thick] (1.25,2.5) .. controls (.85,3) and (-.85,3) .. (-1.25,2.5);
\draw[->,thick] (.45,0)--(-.15,0);
\draw[->,thick] (-1.25,2.5)--(-.75,2);
\node at (0,2.25) {$U$};
\node at (0,.44) {$\Delta'$};
\foreach \x/\lab in {1.25/a,-1.25/b}
 \fill (\x,2.5) circle (1pt) node[above=3pt] {$q(\lab)$};
\end{scope}
\begin{scope}[xshift=6.15cm]
\fill[blue!10] (-1.8,0)--(1.8,0)--(.76,1.3) .. controls (.35,1.76) and (-.35,1.76) .. (-.76,1.3)--cycle;
\fill[red!15] (0,2.25)--(-.8,3.25)--(.8,3.25)--cycle;
\draw[gray] (-2.12,0)--(2.12,0);
\draw[thick] (-.76,1.3)--(-1.8,0)--(1.8,0)--(.76,1.3);
\draw[dashed] (-.76,1.3)--(.8,3.25) (.76,1.3)--(-.8,3.25);
\draw[blue,thick] (.76,1.3) .. controls (.35,1.76) and (-.35,1.76) .. (-.76,1.3);
\draw[->,thick] (-.45,0)--(.15,0);
\draw[->,thick] (-.76,1.3)--(-1.16,.8);
\node at (0,.75) {$U$};
\node at (0,2.95) {$\Delta^\uparrow$};
\fill (.76,1.3) circle (1pt) node[right] {$q(a)$};
\fill (-.76,1.3) circle (1pt) node[left] {$q(b)$};
\end{scope}
\end{tikzpicture}
\caption{Closing the core from $q(a)$ to $q(b)$ along the two cut lines and the floor. On the left the lines cross below the arc. The clockwise triangle has winding $-1$, canceling one copy of any tail overlap there. On the right only the extensions cross. The region $\Delta^\uparrow$ above their intersection has winding zero, so any overlap there needs a separate estimate.}
\label{fig:closing-signs}
\end{figure}
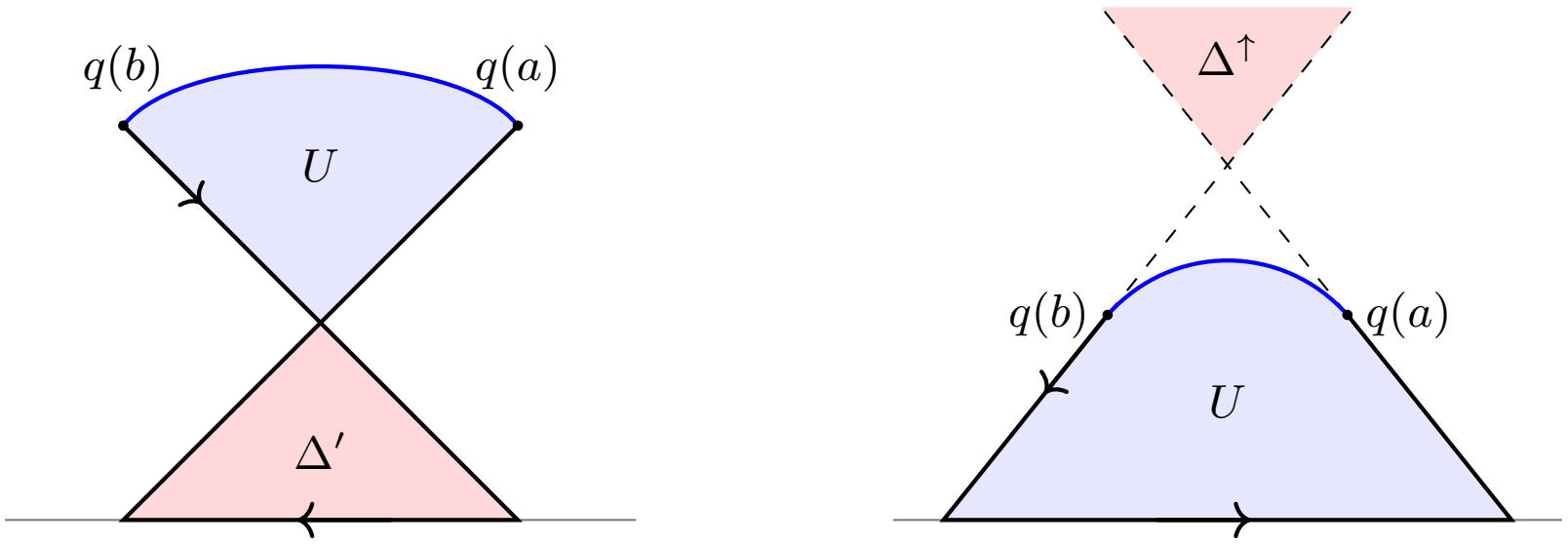

The next issue is whether the two walls used to close the core introduce an extra winding. Comparing the corner at one time with a wall at another gives a geometric test. In (M) the later corner lies strictly on the negative side of the earlier $\alpha$-wall, and the earlier corner lies strictly on the negative side of the later $\beta$-wall. In \Cref{o:B:lem:closing}, \Cref{o:B:thm:defect} and \Cref{o:B:prop:five} the letters $a,b$ denote the adapted cuts and not the support values. In \Cref{o:B:lem:closing} the letter $D$ is the open sector defined there, not a tail body. In \Cref{o:B:thm:defect} the letter $J$ is the overlap set defined there, not the arc of normals.
\begin{lemma}[The closing curve]\label{o:B:lem:closing}
Let $\varphi'<\chi'$ be cuts, and assume $q_2\ge0$ on $[\varphi',\chi']$ and the \emph{two-time wall inequality}
\begin{itemize}[nosep]
\item[\textup{(M)}] $A_{q(t)}(r)<0$ and $B_{q(r)}(t)<0$ for $\varphi'\le r<t\le\chi'$.
\end{itemize}
Write $a=\varphi'$, $b=\chi'$, $C'=\{A_z(a)\le0,\ B_z(b)\le0\}$ and $D=\{A_z(a)>0,\ B_z(b)>0\}$. Split the part of $D$ above the floor into
\[
 \Delta'=D\cap\{0<z_2<\min_{[a,b]}q_2\},\qquad
 \Delta^\uparrow=D\cap\{z_2>\max_{[a,b]}q_2\}.
\]
Only the lower part contributes to the winding number (\Cref{fig:closing-signs}). There is an open $U\subset C'$ such that almost everywhere above the floor
\[
 \operatorname{wind}(\Gamma'_{\rm core},z)=\mathbf 1_U(z)-\mathbf 1_{\Delta'}(z).
\]
Below the floor the winding number is zero. The set $\Delta'$ is empty unless $X_\alpha(a)_1<X_\beta(b)_1$, in which case it is the open triangle between the two cut lines and the floor.
\end{lemma}
\begin{proof}
Write $\ell_a=\{A_z(a)=0\}$ and $\ell_b=\{B_z(b)=0\}$. These are the inner walls at the two cuts, and they meet the floor at $X_\alpha(a)$ and $X_\beta(b)$.

\emph{The core is a cross-cut of $C'$.} Since $A_{q(a)}(a)=0$ and $B_{q(b)}(b)=0$, condition (M) shows three things. The point $q(t)$ lies in the interior of $C'$ for $a<t<b$. The point $q(a)\in\ell_a$ lies strictly inside the half-plane $\{B_z(b)<0\}$, and $q(b)\in\ell_b$ lies strictly inside $\{A_z(a)<0\}$. The core is also simple: if $q(r)=q(t)$ with $r<t$, then $A_{q(t)}(r)=A_{q(r)}(r)=0$, contrary to (M).

\emph{The shape of $D$.} Neither line is horizontal. So at height $y$ the set $C'$ is an interval $x_L(y)\le z_1\le x_R(y)$, with $(x_L(y),y)\in\ell_b$ and $(x_R(y),y)\in\ell_a$, both affine in $y$. The width $d=x_R-x_L$ is affine. By the first step $d>0$ at every height attained by the core, that is, on $[\min q_2,\max q_2]$. If the two lines are parallel, then $d$ is a positive constant. In this case $D$, $\Delta'$ and $\Delta^\uparrow$ are empty, and the two wall segments in the next step never meet. Otherwise $d$ vanishes only at the height $y_P$ of the point $P=\ell_a\cap\ell_b$. So $y_P$ lies below or above this interval, and $D$, the sector opposite to $C'$ at $P$, lies on the other side of $y_P$. If $y_P<\min q_2$, then $D\cap\{z_2>0\}$ is the open triangle between $\ell_a$, $\ell_b$ and the floor. It is nonempty exactly when $y_P>0$, that is, when $d(0)=X_\alpha(a)_1-X_\beta(b)_1<0$. If $y_P>\max q_2$, then $D$ lies above $\max q_2$. This gives the splitting and the description of $\Delta'$.

\emph{The winding number.} The core may touch the floor, so first lower the closing segment to height $-\epsilon<0$, extending the two wall segments along $\ell_a$ and $\ell_b$. The two curves differ by a closed curve in the strip $\{-\epsilon\le z_2\le0\}$, so their winding numbers agree above the floor. Now follow $\ell_b$ down from $q(b)$ and $\ell_a$ down from $q(a)$ until the two segments meet at $P$ or reach height $-\epsilon$, whichever comes first. In the second case join their lower ends horizontally. These segments lie on the boundary of the convex set $C'\cap\{z_2\ge-\epsilon\}$ and meet the core only at its endpoints. With the core they form a Jordan curve $\Gamma_U$, traversed counterclockwise: along the core from right to left, down the left side and up the right. Its interior $U$ is open and lies in $C'$ by convexity.

If the two segments met at $P$ above height $-\epsilon$, the lowered curve also runs along $\ell_b$ and $\ell_a$ below $P$ and along the lowered floor between them. This part is a triangle traversed clockwise, since below $P$ the line $\ell_b$ lies to the right of $\ell_a$. Its part above the floor is $\Delta'$ if $\Delta'\ne\emptyset$, and it lies below the floor otherwise. Adding the winding numbers of $\Gamma_U$ and of this triangle gives the formula above the floor, except on the curves themselves, which are null sets. Finally, the original curve lies in $\{z_2\ge0\}$, so every point below the floor is joined to infinity by a downward ray that misses it, and the winding number vanishes there.
\end{proof}

\begin{lemma}[Wedges in the cap]\label{o:B:lem:triangle}
Let $K$ be a tight regular cap and $0<t<\theta$ with $0<q_2(t)\le1$, $A_{V_R}(t)\ge0$ and $B_{V_L}(t)\ge0$. Then the base $[X_\beta(t),X_\alpha(t)]$ lies in the floor edge $[V_L,V_R]$, and $W(t)\cap\{p_2>0\}\subset K$.
\end{lemma}
\begin{proof}
The floor formulas and $q_2(t)>0$ give
\[
 V_{L,1}\le X_\beta(t)_1<X_\alpha(t)_1\le V_{R,1}.
\]
Both wedge rays point downward. Thus the part of $W(t)$ above the floor is an open triangle with this base and apex $q(t)$. To prove containment it remains to put the apex in $K$.

From a relative interior point of the base, the segment toward the apex enters $\operatorname{int}K$. If the apex were outside $K$, the segment would leave $K$ at a point strictly inside the triangle, at height strictly between zero and one. By \Cref{o:B:lem:contact} this boundary point lies outside $\N(K)$, contradicting its membership in $W(t)$.
\end{proof}

\begin{theorem}[Defect bound]\label{o:B:thm:defect}
Let $K$ be a tight regular cap, $0<\varphi<\chi<\theta$ fixed cuts, $m\in[\varphi,\chi]$, and $\varphi'\le\chi'$ the adapted cuts, with $\varphi'<\chi'$. Assume:
\begin{itemize}[nosep]
\item[\textup{(A)}] $K$ is admissible at $(\varphi,\chi)$ and at $(\varphi',\chi')$;
\item[\textup{(H)}] $q_2\ge0$ on $[\varphi,\chi]$ and $q_2\le1$ on $[\varphi',\chi']$;
\item[\textup{(M)}] the two-time wall inequality of Lemma~\textup{\ref{o:B:lem:closing}} on $[\varphi',\chi']$;
\item[\textup{(V)}] $A_{V_R}(t)\ge0$ and $B_{V_L}(t)\ge0$ for $t\in[\varphi',\chi']$.
\end{itemize}
Put $a=\varphi'$, $b=\chi'$ and let $J=\Delta^\uparrow\cap R_{B'}\cap R_{D'}\cap\N(K)$. Then $(K,B_K,D_K)\in\mathcal L_\theta(\varphi,\chi)$ and
\[
 \A(K)\le\Q^{\rm pen}_m(K,B_K,D_K)+E_{\rm end}(K)+|J|,\qquad
 E_{\rm end}(K)=\frac12\int_0^m(sG^-)^2\dd t+\frac12\int_m^\theta(sF^-)^2\dd t .
\]
The overlap area $|J|$ vanishes under the following sufficient condition
\begin{itemize}[nosep]
\item[\textup{(O)}] $\theta-a+b\ge\pi$ or $\displaystyle\max_{[a,b]}q_2\ge1-\cos\big(\min(a,\theta-b)\big)$.
\end{itemize}
Under (O) the bound reduces to $\A(K)\le\Q^{\rm pen}_m(K,B_K,D_K)$ if $G\ge0$ on $[0,m]$ and $F\ge0$ on $[m,\theta]$.
\end{theorem}
\begin{proof}
\emph{Counting at the adapted cuts.}
As oriented cycles, $\Gamma_{\rm core}=\Gamma'_{\rm core}+\Gamma_B+\Gamma_D$. The extra wall segments cancel and the floor segments add. Thus \Cref{o:B:lem:stretch} and its reflection give almost everywhere above the floor
\[
 \nu_K\le\operatorname{wind}(\Gamma'_{\rm core},\cdot)
   +\mathbf1_{R_{B'}\cap\N(K)}+\mathbf1_{R_{D'}\cap\N(K)}+n_B+n_D .
\]
The first three terms together are at most $\mathbf1_{K\cap\N(K)}+\mathbf1_J$. Indeed, by \Cref{o:B:lem:RB,o:B:lem:closing} the tails lie in $K$ outside $C'$ and intersect only in $\Delta'\cup\Delta^\uparrow$. In $\Delta'$ the negative winding cancels one copy of the overlap. Above the core the double count is precisely on $J$. In $U$ the winding is one, so \Cref{o:B:lem:core} puts almost every such point in some $W(t)$ with $a\le t\le b$. As $q_2(t)>0$, (H), (V) and \Cref{o:B:lem:triangle} put it in $K\cap\N(K)$.

Below the floor $\nu_K=0$ by (H). Integrating and applying \Cref{o:B:lem:identity} now gives
\[
 \A(K)-\Q_\theta-|J|\le
 \frac12\int_\varphi^\theta(sF^-)^2\dd t+
 \frac12\int_0^\chi(sG^-)^2\dd t .
\]
Splitting the integrals at $m$ gives the arm correction and $E_{\rm end}$.

\emph{Excluding upper overlap.}
The slope of $d$ in Lemma~\ref{o:B:lem:closing} is
$-\sin(\theta-a+b)/(\sin(\theta-a)\sin b)$. Thus $\Delta^\uparrow$ can occur only if $\theta-a+b<\pi$. For $z\in\Delta^\uparrow$ and $t\in[a,b]$, the vector $z-q(t)$ has positive scalar products with $\ua(a)$ and $\ub(b)$ since $q(t)\in C'$. The sector between these normals has angle $\theta-a+b<\pi$ and contains $\ua(t),\ub(t)$. Hence $A_z(t),B_z(t)>0$ throughout $[a,b]$.

If $y=z_2\ge1-\cos a$, the abscissa $L_y(t)$ of the inner $\beta$-wall at height $y$ satisfies
\[
 L_y'(t)=\frac{h_\beta(t)-\cos t-y}{\sin^2t}\le0\qquad(0<t\le a)
\]
by \Cref{o:B:prop:topline}, since $h_\beta\le1$. Thus $L_y(t)\ge L_y(a)>z_1$, giving $B_z(t)>0$ all the way back to $0$ and excluding $z$ from $R_{D'}$ by Lemma~\ref{o:B:lem:RB}. Reflection excludes $R_{B'}$ if $y\ge1-\cos(\theta-b)$. Under (O) one of these bounds always holds in $\Delta^\uparrow$.

\end{proof}

\section{Controlling the defect for structured maximizers}\label{o:sec:B-list}

We now work backward from \Cref{o:B:thm:defect}. The signs of the arms will make $E_{\rm end}$ vanish at the midpoint. We also need to rule out the overlap $J$ and compare walls at two different times. The next definition collects the information about a single maximizer from which we will derive these conclusions. \Cref{o:thm:C-main} supplies this information under a geometric condition on a \emph{generating set} of the cap, that is, a compact subset of $K\setminus\N(K)$ with interval projection and the same supports as $K$ on $J$ (\Cref{sec:generating-sets}).

\begin{definition}[Structured maximizer]\label{o:B:def:structured}
Let $\frac\pi2<\theta\le\theta_c$ and put $\Law^+(x)=\max\{x^+,(1+x^+)/2\}$. A cap $K$ is a \emph{structured maximizer} if
\begin{enumerate}[nosep,label=\textup{(K\arabic*)}]
\item $K$ is tight and regular, and $\A(K)=\muI(\theta)$;
\item the refined law holds a.e.\ on $[0,\theta]$: $\ra\le G^-$ where $F<0$, $\ra\le\Law^+(G)$ where $F>0$, and $G\le-\frac13$ where $F=0$; and the mirror statements for $\rb$;
\item \textup{(P0)}: there is no $t$ with $F(t)<0$ and $G(t)<0$;
\item $\{F<0\}=[0,\varphi_F)$ and $\{G<0\}=(\chi_G,\theta]$ with $\varphi_F\le\frac\theta2\le\chi_G$, $\ra=0$ a.e.\ on $[0,\varphi_F)$ and $\rb=0$ a.e.\ on $(\chi_G,\theta]$;
\item $q_2\le1$ on $[\theta-\frac\pi2,\frac\pi2]$;
\item $q_2\ge0$ on $[0,\theta]$.
\end{enumerate}
\end{definition}
The six conditions are tailored to the hypotheses of the defect bound, as \Cref{o:B:prop:five} verifies.
\begin{itemize}[nosep]
\item (K1) is the standing hypothesis of \Cref{o:B:thm:defect}, together with maximality. Tightness rules out an outer face that touches $K$ only inside the niche. Regularity rules out straight segments of the outer arcs other than the top edge, so the radii of curvature exist.
\item (K2) bounds each radius of curvature by the arms. Where both arms are nonnegative it gives the arm inequalities behind the two-time wall inequality (M).
\item (K3) and (K4) say that the arms are negative only near the two ends of the turn, never at the same time, and that the corresponding outer arc does not curve there. They make $E_{\rm end}$ vanish, and they keep the outer contact at a floor vertex while the arm is negative, which gives (V).
\item (K5) and (K6) keep the corner between the floor and the ceiling, which gives (H).
\end{itemize}
The conditional structure theorem in \Cref{o:thm:C-main} gives these six properties in the absence of a separation of the generating set. In this section $K$ is a structured maximizer, and $F_*,G_*$, $\varphi_G$ refer to $G_\theta$.

\begin{lemma}[Early sign changes]\label{o:B:lem:tstar}
Put $u=|c|$ and let $t^*$ be the time for a height $u/s^2$ to descend to zero at speed $(1+uz)/s$ at height $z$. Then
\begin{equation}\label{eq:uninterrupted-descent}
 t^*=s\int_0^{u/s^2}\frac{\dd z}{1+uz}
 =-\frac{2s}u\log s\le u .
\end{equation}
For a structured maximizer, $\varphi_F\le t^*$ and $\theta-\chi_G\le t^*$.
\end{lemma}
\begin{proof}
The speed is affine in height, so the mean speed is the logarithmic mean of the endpoint speeds $1/s$ and $1/s^3$. It is therefore at least their geometric mean $1/s^2$ by \Cref{lem:time-mean}, proving \eqref{eq:uninterrupted-descent}. On $[0,\varphi_F)$ we have $F<0\le G$ by (P0) and $\ra=0$. Thus $-F$ starts at $u/s^2$ and descends at least as fast, since $sF'=1+G+u|F|\ge1+u|F|$. Reflection gives the other bound.
\end{proof}

\begin{corollary}[$q_2\le1$]\label{o:B:cor:q2}
For $\pi/2<\theta\le\theta_c$, every cap with $q_2\le1$ on $[\theta-\pi/2,\pi/2]$ has $q_2\le1$ throughout $[0,\theta]$.
\end{corollary}
Indeed \Cref{o:B:prop:topline} applies since \eqref{eq:three-structural-bracket} gives $s>\sin\theta_+>2/3$, hence $s^2+s>1$. In particular the top edge of a structured maximizer misses the niche, since $\N(K)\subset\{p_2<1\}$.

\begin{lemma}[Walls from a point outside the niche]\label{o:B:lem:walls}
Let $K$ be a structured maximizer.
\begin{enumerate}[nosep,label=\textup{(\alph*)}]
\item If $z\notin\N(K)$, $r\in[0,\theta]$, $F\ge0$ on $[r,\theta]$ and $A_z(r)\ge0$, then $A_z\ge0$ on $[r,\theta]$. The mirror statement holds for $B_z$ and $G\ge0$ on $[0,r]$.
\item $A_{V_R}\ge0$ and $B_{V_L}\ge0$ on $[0,\theta]$.
\item $K$ is admissible at every pair of cuts $(r,r')$ with $\varphi_F\le r<r'\le\chi_G$.
\end{enumerate}
\end{lemma}
\begin{proof}
(a) By \eqref{o:B:eq:AB}, $\big(e^{ct/s}A_z\big)'=e^{ct/s}\big(sF+B_z/s\big)$. On an interval where $A_z<0$ we have $B_z\ge0$, because $z\notin W(t)$; so $e^{ct/s}A_z$ does not decrease there, and such an interval cannot start at a zero of $A_z$.

(b) By (K4), $\ra=0$ on $[0,\varphi_F)$, so $c_\alpha=V_R$ and $A_{V_R}(t)=(c_\alpha-q)\cdot\ua=1$ there. $V_R\notin\N(K)$ by Lemma~\ref{o:B:lem:contact}, and $F\ge0$ on $[\varphi_F,\theta]$ by (K4); so (a) gives $A_{V_R}\ge0$ on $[\varphi_F,\theta]$. Reflect for $V_L$.

(c) By (b) and (K6) we have
\[
 V_{L,1}\le X_\beta(t)_1\le X_\alpha(t)_1\le V_{R,1}
 \qquad(0<t<\theta).
\]
Thus both feet lie in $K$. Also $V_R\in B_K$ by (b), giving the required floor contact.

To find a contact with $\Pi_\alpha$, take the upper endpoint $p$ of $K\cap\Pi_\alpha$. If $p_2=1$, then $p$ misses the niche by \Cref{o:B:cor:q2}. Otherwise \Cref{o:B:lem:contact} gives the same conclusion. Indeed if $p$ is on the floor, it must be an endpoint of the floor edge, since the nonhorizontal cut line would enter $K$ at any relative interior point. Now $A_p(r)=0$ and $F\ge0$ on $[r,\theta]$, so (a) gives $p\in B_K$. Reflection supplies the two contacts for $D_K$.
\end{proof}

\subsection{Separating the corner from an earlier wall}
To prove (M) we compare two ways of measuring the same displacement. Projecting the corner onto the earlier normal gives a sine weight. Transporting the arm length forward by \eqref{o:B:eq:kin} gives an exponential weight. Where the sine is larger, we need a contribution from the opposite arm. The two arms themselves supply this contribution through their coupled differential inequalities.

Use $h_+=\sqrt3-1$ and $\theta_+=\arccos(-h_+)$ from \Cref{sec:theta-plus}. Put $u=|c|$, $\lambda=u/s$, $\delta=\theta-\pi/2$ and
\[
 H_0=\frac\pi2,\qquad H=\max(H_0,\theta-2\varphi_G),\qquad
 P=H_0\,\frac{h_+}{\sin\theta_+}.
\]
We first collect the only information about the reference switches that the wall estimate will need.

\begin{lemma}[Length of the reference core]\label{o:B:lem:span}
The excess length of the core and the angle remaining at the cut satisfy
\[
 H-H_0\le\min\{\lambda^2,\delta\}/4,\qquad
 (\delta-\varphi_G)_+\le\max\{\delta/2,\theta_2-\pi/2\}<\pi/6 .
\]
We have $\lambda H\le P$, and $H>H_0$ implies $\lambda H<2/3$. If $\varphi_G>\delta$ then $\theta<\theta_2$ and $\varphi_G<1/4$.
\end{lemma}
\begin{proof}
On the three-phase range \eqref{eq:three-switch-span} gives $\delta/2<\varphi_G<\delta$, so $H=H_0$ and $\lambda H\le P$. On the five-phase range the half-angle comparison \eqref{eq:five-core-excess} gives
\[
 H-H_0=(\delta-2\varphi_G)^+\le\lambda^2/4 .
\]
Here $\lambda^2=u^2/s^2<u\le\delta$ and $\lambda<1/\sqrt7$ by \eqref{eq:five-angle-range}. Hence $\lambda H<(H_0+1/28)/\sqrt7<2/3<P$.

The remaining angle is bounded by $\delta/2$ in the three-phase range and by $\theta_2-\pi/2$ in the five-phase range, giving the claim since $\theta_2<2\pi/3$ and $\theta<\theta_+<5\pi/6$. If $\varphi_G>\delta$ we must be in the five-phase range, where $\varphi_G<1/4$ by \eqref{o:A:eq:unifbounds}.
\end{proof}

\begin{lemma}[Coupled arm estimates]\label{o:B:lem:arms}
Let $F,G$ be nonnegative absolutely continuous functions on $[r,r+h]$ with
\begin{equation}\label{o:B:eq:arms}
 sF'+uF\ge\frac{1+\min(1,G)}2,\qquad
 -sG'+uG\ge\frac{1+\min(1,F)}2
\end{equation}
almost everywhere. Put $Z(x)=\int_0^x e^{-\lambda v}\dd v/(2s)$. For any multiple $W=\sigma Z$ with $0\le\sigma\le1$ and $W(h)\le1$, we have
\[
 F(r+x)\ge W(x),\qquad
 G(r+x)\ge W(h-x)\left(1+\frac{W(h)+W(x)}2\right)
 \qquad(0\le x\le h).
\]
If $w=W(h)\le2/3$, the two estimates reinforce one another, giving
\begin{equation}\label{eq:coupled-arm-feedback}
 G(r+x)\ge \frac{W(h-x)}{1-w/2}\left(1+\frac{W(x)}2\right)
\end{equation}
and its reflection. In particular, each outgoing arm has length at least $w/(1-w/2)$.
\end{lemma}
\begin{proof}
Integrating forward with forcing $1/2$ gives $F(r+x)\ge Z(x)$, and reflection gives $G(r+x)\ge Z(h-x)$. More generally, suppose both arms dominate $mW$ in their respective directions, with $mW(h)\le1$. Then $\min(1,F(r+v))\ge mW(v)$. Integrating backward and using $Z'\ge W'$ gives
\[
 \begin{aligned}
 G(r+x)&\ge e^{\lambda x}\int_x^h(1+mW(v))W'(v)\dd v\\
 &=W(h-x)\left(1+m\frac{W(h)+W(x)}2\right),
 \end{aligned}
\]
since $e^{\lambda x}(W(h)-W(x))=W(h-x)$. Taking $m=1$ proves the stated bounds.

When $w=W(h)\le2/3$, each arm improves the lower bound on the other. By reflection the common multiplier $m$ can be replaced by $1+mw/2$. Starting at one, these multipliers increase to $m_*=(1-w/2)^{-1}$, with $m_*w\le1$. Substitution at the limit gives \eqref{eq:coupled-arm-feedback} and its reflection.
\end{proof}

The hypotheses \eqref{o:B:eq:arms} hold on every interval where a regular cap satisfies the refined law (K2) and both arms are nonnegative. Indeed the zero sets there are null, since (K2) requires the other arm to be negative almost everywhere on either zero set. Thus \eqref{o:B:eq:kin} gives
\[
 sF'+uF=1+G-\ra\ge1+G-\Law^+(G)=\frac{1+\min(1,G)}2
\]
almost everywhere, and reflection gives the other inequality.

\begin{proposition}[Two-time wall inequality]\label{o:B:prop:twotime}
For a structured maximizer, if $F,G\ge0$ on $[r,t]$ and $0<t-r\le H$, then
\[
 A_{q(t)}(r)<0,\qquad B_{q(r)}(t)<0 .
\]
\end{proposition}
\begin{proof}
Put $h=t-r$. Solve \eqref{o:B:eq:AB} for $A_{q(t)}$ backward from its zero at $t$ with derivative $sF(t)$, and solve \eqref{o:B:eq:kin} for $F$ forward from $F(r)\ge0$. This gives
\begin{align*}
 -A_{q(t)}(r)&=sF(t)\sin h-\int_0^h(1-\ra(r+x))\sin x\dd x,\\
 sF(t)&\ge\int_0^h e^{-\lambda(h-x)}(1+G-\ra)(r+x)\dd x .
\end{align*}
Rescale to $[0,1]$. Write $z=1-y$ and
\[
 B_h(y)=\frac{\sin(hy)}{\sin h},\qquad E_h(y)=e^{-\lambda hz}.
\]
With the arms and curvature evaluated at $r+hy$ we obtain
\begin{align*}
 \frac{-A_{q(t)}(r)}{h\sin h}
 &\ge\int_0^1\big[G E_h+(1-\ra)(E_h-B_h)\big]\dd y\\
 &\ge\int_0^1\min(1,G)E_h\dd y-\int_0^1(B_h-E_h)^+\dd y .
\end{align*}
Indeed the negative contribution from the second summand is at most
$(B_h-E_h)^++(\ra-1)^+ E_h$, and $(\ra-1)^+\le(G-1)^+$.

The first integral measures the contribution of the opposite arm. The second is the cost of replacing the sine by the exponential. \Cref{o:B:lem:kernel} shows that the arm more than covers this cost. Reflection and time reversal give the assertion for $B$.
\end{proof}

\begin{lemma}[Comparison of the wall and arm integrals]\label{o:B:lem:kernel}
Let $F,G$ be nonnegative absolutely continuous functions satisfying \eqref{o:B:eq:arms} on $[r,r+h]$, where $0<h\le H$. With the weights just defined,
\[
 \int_0^1(B_h-E_h)^+\dd y
 <\int_0^1 \min(1,G(r+hy))E_h(y)\dd y .
\]
\end{lemma}
\begin{proof}
We compare all intervals with a quarter turn at the upper bound $\theta_+$. Put $k=h/H$, $p=\lambda H$ and $I(q)=\int_0^1e^{-qz}\dd y$. On passing to a shorter interval the excess of the sine over the exponential decreases at least as fast as $k^2$. The weighted arm integral decreases more slowly. In particular we will bound the two sides by
\[
 k^2\left(\frac1{H_0}-I(P)+\frac{R^2}2\right)
 \quad\text{from above},\qquad
 k^2 I(P)\frac D{2-D}\quad\text{from below}.
\]
Here $1/H_0$ and $I(P)$ are the integrals of the two reference weights. The term $R^2/2$ accounts for taking the positive part, and $D/(2-D)$ comes from the mutual reinforcement of the arms.

\emph{The reference angle.}
Write $s_+=\sin\theta_+$. The two quantities we need are an upper bound $R$ for the residual exponential and a lower bound $D$ for the comparison arm $Z$ at a quarter turn,
\[
 R=\frac{1-s_+}{1+s_+},\qquad D=\frac{1-R}{2h_+}=\frac{s_+}{h_+(1+s_+)} .
\]
In fact $e^{-P}<R$. To see this, put $b=s_+/h_+=\sin(\theta_+/2)$, so $P=H_0/b<2$ since $b=\sin(\theta_+/2)>\sin(\pi/3)>\pi/4$. Since $\tanh(\operatorname{arsinh}b)=s_+$, \Cref{lem:half-angle-times} gives
\[
 -\log R=2\operatorname{artanh}s_+=2\operatorname{arsinh}b<\frac{\pi}{2b}=P .
\]
In particular $H_0 I(P)=b(1-e^{-P})>2s_+D$. We will use $R<1/5$ and $D<2/3$, both consequences of $2/3<s_+<h_+$.

\emph{The wall integral.}
We use the same tangent bound on the exponential at every length,
\begin{equation}\label{eq:wall-exp-tangent}
 e^{-w}\ge\frac{2-w}{2+w}\qquad(w\ge0),
\end{equation}
which is $\tanh(w/2)\le w/2$. The ratio $B_h$ increases with $h$ since $x\cot x$ decreases. The function $(B_h-y)/h^2$ vanishes at both endpoints and its negative second derivative in $y$ is $B_h$, so it too increases with $h$ by concavity of the difference. For the exponential we subtract the same linear function $y$. Now the inequality reverses. With $w=\lambda hz\le Pz<2z$ for $z>0$, \eqref{eq:wall-exp-tangent} gives
\[
 h^3\partial_h\left(\frac{E_h-y}{h^2}\right)
 =2y-(2+w)e^{-w}\le w-2z\le0 .
\]
Subtracting gives $(B_h-E_h)^+\le k^2(B_H-E_H)^+$.

We next compare the full length $H$ with the reference length $H_0$. When the core exceeds a quarter turn, the slow decay of the exponential offsets the increase of the sine ratio. In fact $B_H-E_H\le B_{H_0}-e^{-Pz}$. For $H=H_0$ this follows from $p\le P$. Otherwise $-\cot H=\tan(H-H_0)\le\lambda/4$ by \Cref{o:B:lem:span} and convexity of the tangent. The difference $B_H-B_{H_0}$ is concave since $H^2B_H\ge H_0^2B_{H_0}$. Its tangent at $y=1$ bounds the gain at the wall. The loss in the exponential is larger, since
\[
 B_H-B_{H_0}\le(-H\cot H)z\le pz/4
 \le z(e^{-p}-R)\le\int_p^P ze^{-tz}\dd t=e^{-pz}-e^{-Pz}.
\]
Indeed $p<2/3$ by \Cref{o:B:lem:span}, so $e^{-p}>1/2$ by \eqref{eq:wall-exp-tangent}.

It remains to integrate the positive part at the reference angle. The exponential starts below height $R$ and by $y=R$ lies below the quarter-circle projection. Indeed \eqref{eq:wall-exp-tangent} at $w=PR$, with $P<2$, gives
\[
 e^{PR}<\frac{1+R}{1-R}=\frac1{s_+}<\frac32
 \le\frac{\sin(H_0R)}R .
\]
Here we used the chord of the sine up to $H_0/3$, where the projection reaches half its height. Thus the convex difference $e^{-Pz}-\sin(H_0y)$ is negative at $R$ and zero at one. Its positive part lies below the chord from $(0,R)$ to $(R,0)$ on $[0,R]$ and vanishes thereafter, so the integral of this positive part is at most $R^2/2$. Now $x^+=x+(-x)^+$. Hence the integral of $(B_{H_0}-e^{-Pz})^+$ is the integral of the difference itself, which is $1/H_0-I(P)$, plus at most the area of this triangle. With the two reductions above this gives
\[
 \int_0^1(B_h-E_h)^+\dd y\le k^2\left(\frac2\pi-I(P)+\frac{R^2}2\right).
\]

\emph{The arm integral.}
At the fixed length $H_0$ the exponential is convex in $u=|c|$. Indeed, writing $s=\sqrt{1-u^2}$,
\[
 f(u)=e^{-H_0u/s},\qquad
 f''(u)=\frac{H_0 f(u)}{s^6}(H_0-3us)>0
\]
since $2us\le1$. Its chord from $0$ to $h_+$ therefore gives a uniform lower bound for the arm. By concavity of $Z$ in its length,
\[
 \frac{Z(h)}k\ge Z(H)\ge Z(H_0)
 =\frac{f(0)-f(u)}{2u}\ge\frac{f(0)-f(h_+)}{2h_+}>D .
\]
Thus we can scale $Z$ down to a comparison arm $W$ with $W(h)=kD<2/3$.

By \eqref{eq:coupled-arm-feedback}, $\min(1,G(r+hy))\ge W(hz)/(1-kD/2)$ since $kD/(1-kD/2)\le1$. The substitution $t=W(hz)$ makes the measure $E_h(y)\dd y$ uniform on $[0,kD]$ after normalization. Thus the weighted mean of $W(hz)$ is exactly half its terminal value, and
\[
 \int_0^1\min(1,G(r+hy))E_h(y)\dd y
 \ge I(\lambda h)\frac{kD}{2-kD}\ge k^2 I(P)\frac D{2-D},
\]
using $I(\lambda h)\ge I(P)$ and $k(2-kD)\le2-D$.

\emph{Comparison.}
Cancel $k^2$ from the two bounds. We need $H_0I(P)/(1-D/2)>1+H_0R^2/2$. Since $H_0 I(P)>2s_+D$ and $H_0<2$, it suffices that
\[
 \frac{2s_+D}{1-D/2}>1+\left(\frac{1-s_+}{1+s_+}\right)^2 .
\]
Using $1+s_+^2=2h_+$, clearing the denominators gives
\[
 s_+^2(1+s_+)^2-h_+\big(2h_+(1+s_+)-s_+\big)
 =(3h_+-2)(3s_+-2)>0 .
\]
\end{proof}

\subsection{The two ends of the core}
We need two further checks. If the cut lines converge above the core, the corner must rise high enough to prevent an overlap of the tails there. If the cuts move, we must establish contact with the tail bodies at the original cuts as well. Both checks use a bound on the loss of height along an outer arc.

For later use, wherever $G\ge0$ we have almost everywhere
\begin{equation}\label{eq:outer-radius-bound}
 \rb\le\max\{1,F\},\qquad
 sF\le\cot\frac{\theta-t}2\quad(0<t<\theta).
\end{equation}
Indeed (K2) gives the first bound where $G>0$. On the zero set of $G$ its derivative vanishes almost everywhere, so \eqref{o:B:eq:kin} and (K2) give $\rb=1+F\le2/3$. The second bound follows from $q_2=h_\alpha-\cos(\theta-t)+sF\sin(\theta-t)\le1$ and $h_\alpha\ge0$.

\begin{proposition}[The defect bound for structured maximizers]\label{o:B:prop:five}
Let $K$ be a structured maximizer, $\varphi=\varphi_G$, $\chi=\theta-\varphi_G$ and $m=\theta/2$. Then the adapted cuts are $a=\max(\varphi,\varphi_F)$ and $b=\min(\chi,\chi_G)$. All hypotheses of Theorem~\ref{o:B:thm:defect} hold, including \textup{(O)}, and $E_{\rm end}(K)=0$.
\end{proposition}
\begin{proof}
By (K4) and Lemma~\ref{o:B:lem:tstar}, $\varphi_F,\theta-\chi_G\le u<m$. This gives the stated cuts with $a<m<b$, the end signs and $E_{\rm end}=0$. On $[a,b]$ both arms are nonnegative and $b-a\le H$, so Proposition~\ref{o:B:prop:twotime} gives (M). Condition (H) follows from (K6) and Corollary~\ref{o:B:cor:q2}. Lemma~\ref{o:B:lem:walls}(b),(c) gives (V) and admissibility at the adapted cuts.

\emph{Upper overlap.}
Suppose $\theta-a+b<\pi$, so $a+(\theta-b)>2\delta$. Since $\varphi_F,\theta-\chi_G\le u<\delta$, this forces $a=\theta-b=\varphi>\delta$. By \Cref{o:B:lem:span} we are in the five-phase range and $a<1/4$. Write $l=b-a=\theta-2a$. The core is more than four times the cut length, since $l>\pi/2-2a>4a$. Also $l<\pi/2$ and $\lambda=\tan\delta<\tan a<1/2$, so $\lambda l<1$. Thus the exponential in the arm estimate has mean greater than half. By \Cref{o:B:lem:arms},
\[
 sG(a)\ge sZ(l)=\frac12\int_0^l e^{-\lambda x}\dd x
 \ge\frac l2(1-\lambda l/2)>\frac l4>a .
\]
On $[0,a]$ we have $G\ge0$ and $s\ge\cos a$. By \eqref{eq:outer-radius-bound},
\[
 \rb\le\max\left\{1,\frac1s\cot\frac{\theta-t}2\right\}
 \le\frac{1+\sin a}{\cos^2 a}=\frac1{1-\sin a}.
\]
Thus the vertical projection of the arm at $a$ exceeds the drop of the outer contact, since
\[
 \int_0^a\rb(x)\sin x\dd x\le
 \frac{\sin^2 a}{(1+\cos a)(1-\sin a)}
 <\sin^2 a<sG(a)\sin a
\]
by $\cos a>1/2$ and $\sin a<1/4$. Take heights in $q=c_\beta-\ub-sG\vb$, where $c_\beta$ descends from height one at speed $\rb\sin t$ (see also \Cref{o:lem:C-q2}). Hence
$q_2(a)=1-\cos a-\int_0^a\rb(x)\sin x\dd x+sG(a)\sin a>1-\cos a$.
This proves (O).

\emph{Admissibility at the fixed cuts.}
It suffices by reflection to treat the $\alpha$-side. If $\varphi\ge\varphi_F$, this side agrees with the adapted one. Suppose $\varphi<\varphi_F$. The foot $X_\alpha(\varphi)$ lies on the floor edge by (V) on the full interval (Lemma~\ref{o:B:lem:walls}(b)) and (K6), and $V_R\in B_K$. We need to show that $B_K$ meets $\Pi_\alpha$.

Put $h_0=-\cos(\theta-\varphi)$ and $E=V_R-\ua(\varphi)$. By (K4), $c_\alpha=V_R$ through time $\varphi_F$, so $E$ is the point of $\Pi_\alpha$ at height $h_0$. For $p=E+\kappa_0\va(\varphi)$ we have directly
\begin{equation}\label{o:B:eq:fixcut}
 A_p(t)=1-\cos(t-\varphi)+\kappa_0\sin(t-\varphi)
 \qquad(\varphi\le t\le\varphi_F).
\end{equation}
We claim that the upper end $p$ of the chord $K\cap\Pi_\alpha$ has $p_2\ge h_0$. Only $h_0>0$ requires proof. The angle remaining at the cut gives
\[
 0<h_0=\sin(\delta-\varphi)<1/2<s
\]
by \Cref{o:B:lem:span} and \eqref{eq:three-structural-bracket}. We exhibit points of $K$ on either side of the cut at height $h_0$, so their segment contains $E$.

\emph{A chord on the left.}
Compare the cut with the left end $T_L$ of the top edge. Since $F<0\le G$ up to $\varphi$, \eqref{eq:outer-radius-bound} gives $\rb\le1$ there. Projecting $T_L-c_\beta(\varphi)$ and $c_\beta(\varphi)-q(\varphi)$ onto the cut normal gives
\[
 \begin{aligned}
 A_{T_L}(\varphi)
 &=\int_0^\varphi\rb(x)\sin(\theta-\varphi+x)\dd x+c-s^2G(\varphi)\\
 &\le\cos(\theta-\varphi)=-h_0<0 .
 \end{aligned}
\]
The foot of the cut is on the floor edge, so $V_L$ is also weakly to its left. The chord $[V_L,T_L]$ therefore passes to the left of $E$ at height $h_0$.

\emph{A chord on the right.}
The segment from $V_R$ to $E$ is perpendicular to the cut. A quarter turn after $\varphi$, the supporting normal is parallel to the cut itself,
\[
 t_1=\varphi+\pi/2<\theta,\qquad \ua(t_1)=\va(\varphi).
\]
Thus $c_\alpha(t_1)$ lies on the side of the line $V_RE$ pointed to by $\va(\varphi)$, possibly on the line. Since $\va(\varphi)_1=h_0>0$, the chord from $V_R$ to this contact passes weakly to the right of $E$ provided it reaches height $h_0$.

To see that it does, reflect \eqref{eq:outer-radius-bound}. On $[t_1,\theta]$ we have $F\ge0$ and $\ra(x)\le\max\{1,s^{-1}\cot(x/2)\}\le1/s$. Thus the height still to be gained is
\[
 1-c_\alpha(t_1)_2=\int_{t_1}^\theta\ra(x)\sin(\theta-x)\dd x
 \le\frac{1-\sqrt{1-h_0^2}}s\le\frac{h_0^2}s<h_0<1-h_0 .
\]
The two chords now put $E$ in $K$ by convexity.

\emph{Conclusion.} By the claim, $p=E+\kappa_0\va(\varphi)$ with $\kappa_0=(p_2-h_0)/\sin(\theta-\varphi)\ge0$. Thus \eqref{o:B:eq:fixcut} gives $A_p(t)\ge0$ on $[\varphi,\varphi_F]$. As in the proof of Lemma~\ref{o:B:lem:walls}(c), $p\notin\N(K)$: either $p_2=1$, or $p$ is a contact point or an end of the floor edge. Since $F\ge0$ on $[\varphi_F,\theta]$, Lemma~\ref{o:B:lem:walls}(a) continues $A_p\ge0$ to $[\varphi_F,\theta]$. So $p\in B_K\cap\Pi_\alpha$.
\end{proof}

\section{The pattern-I bound up to the crossing}\label{o:sec:B-equal}

\begin{theorem}[The pattern-I bound]\label{o:B:thm:main}
Let $\frac\pi2<\theta\le\theta_c$, and suppose that a structured maximizer exists. Then
\[ \muI(\theta)=\Garea(\theta). \]
\end{theorem}
\begin{proof}
$\muI\ge\Garea$ because $G_\theta\in\SI$ by \Cref{o:A:thm:fam3,o:A:thm:fam5,o:lem:A-explicit}. Let $K$ be a structured maximizer, $\varphi=\varphi_G$, $\chi=\theta-\varphi_G$, $m=\frac\theta2$. By Proposition~\ref{o:B:prop:five}, the defect bound applies with $E_{\rm end}=|J|=0$. Theorem~\ref{o:B:thm:defect} and Corollary~\ref{o:B:cor:Qpen} give
\[
 \muI(\theta)=\A(K)\le\Q^{\rm pen}_m(K,B_K,D_K)\le\Garea(\theta).
\]
\end{proof}

\begin{theorem}[Equality for a structured maximizer]\label{o:B:thm:equal}\label{un:thm:equal}\label{o:B:thm:compare}
For $\pi/2<\theta\le\theta_c$, every structured maximizer gives a maximizing triple for $\Q_\theta$ at the reference cuts. Its cap and niche are horizontal translates of $K^*$ and $\N(K^*)$ by the same vector. Thus $q_K-q_{K^*}$ is that vector, $F=F_*$ and $G=G_*$ throughout $[0,\theta]$, and the adapted cuts agree with the reference cuts.
\end{theorem}
\begin{proof}
The proof of \Cref{o:B:thm:main} gives equality for $\Q^{\rm pen}_{\theta/2}$, hence for $\Q_\theta$ by \Cref{o:B:cor:Qpen}. Apply \Cref{un:cor:rigid} with the same split, using \eqref{o:B:eq:sos} and the end conditions \eqref{o:B:eq:ends}. Horizontal translation carries every supporting hallway and wedge with the cap and preserves the arms. Since $F_*(\varphi),G_*(\chi)\ge0$ by \Cref{o:B:lem:G12}(a), the first zero of $F$ is at or before $\varphi$ and the last zero of $G$ at or after $\chi$ by (K4). Thus neither cut moves.
\end{proof}

The argument up to this point is conditional on the existence of a structured maximizer. We defer that question to \Cref{o:ch:C}. The next two sections compare turns of different lengths and hallways of different angles. Neither comparison requires regularity of the competitor.

\section{Partial rotations next to pattern I}\label{o:sec:B-partial}

Let $0<\varepsilon<\pi/2$ and $\omega=\theta-\varepsilon$. By \Cref{o:lem:A-reduction}, a motion of net rotation $\omega$ gives a copy in $\mathcal S_\omega$. The corner cut of \Cref{o:prop:A-elementary}(c) completes the turn at a cost of at most $\Delta(\varepsilon)$. We recover that area by adding a triangle along the slanted floor. If an earlier wall prevents us from adding enough, that very wall allows us to complete the turn at the other end without any loss.

Write $n(\gamma)=(\sin\gamma,\cos\gamma)$, so $\ua(t)=n(\theta-t)$ and $\ub(t)=n(-t)$. We use these formulas and the corresponding hallways and wedges also for negative times. The wedge criterion of \Cref{o:B:lem:wedge} applies there by rotation.

We use the same interpolation of wall distances here and in the comparison of hallway angles below. For a point $p$ in the plane put $D_p(v)=\max_{r\in S}(r-p)\cdot v$. This is the support function of $S-p$. For $a\le x\le b$ with $0<b-a<\pi$,
\begin{equation}\label{eq:wall-distance-interpolation}
 D_p(n(x))\le
 \frac{\sin(b-x)D_p(n(a))+\sin(x-a)D_p(n(b))}{\sin(b-a)} .
\end{equation}
Indeed the same formula holds with equality for each fixed displacement $r-p$, by resolving $n(x)$ along the two bounding normals. Both coefficients are nonnegative, so we can take the maximum. For $p\in S$, the condition $D_p(n(x))\le1$ says that $p$ lies in the unit arm with outer normal $n(x)$.

\subsection{A triangle to replace the corner cut}
Call $S\in\mathcal S_\omega$ \emph{full} if its widths in the two end normals $n(0),n(\varepsilon)$ are both one.

\begin{lemma}[Turning further]\label{o:B:lem:turn}
Every nonempty $S\in\mathcal S_\omega$ has a congruent copy in $\SI$ or a full copy in $\mathcal S_{\theta-\varepsilon'}$ for some $0<\varepsilon'\le\varepsilon$.
\end{lemma}
\begin{proof}
Apply \Cref{lem:strip-extension} with $l=\omega$, $L=\theta$ and normals $\ub,\ua$ in that order. Rotate by $d_0$ to move the starting time to zero and translate vertically into $P$. The new deficit is $\varepsilon'=\varepsilon-d_0-d_1$. If it is positive both end strips are tight.
\end{proof}

Let $S$ be full. Translate it horizontally into the rhombus of \Cref{o:fig:A-cut},
\[
 0\le p_2\le1,\qquad 0\le p\cdot n(\varepsilon)\le1.
\]
Write $x=\tan(\varepsilon/2)$, $O=(0,0)$ and $C=(x,1)$. The two floors meet at $O$ and the two ceilings at $C$. Denote the region cut off at $O$ in that figure by $R_\varepsilon$. It has area $\Delta(\varepsilon)$ and lies in the triangle with vertices $O,C-n(0),C-n(\varepsilon)$, since the circular arc lies on the $O$ side of its chord. In particular
\begin{equation}\label{eq:fillet-bounds}
 p\in R_\varepsilon\quad\Longrightarrow\quad
 |p|\le x,\qquad p_2\le1-\cos\varepsilon .
\end{equation}

For $0\le t\le\omega$ write $a(t)=h_S(\ua(t))$, $b(t)=h_S(\ub(t))$. Both are nonnegative. A point of $S$ on the horizontal floor is a nonnegative multiple of $(1,0)$, so it has nonnegative $\alpha$-projection. A point on the slanted floor is a nonnegative multiple of $(-\cos\varepsilon,\sin\varepsilon)$, whose $\beta$-projection is $\sin(t+\varepsilon)>0$. Write $e=(-\cos\varepsilon,\sin\varepsilon)$ for the direction up the slanted floor. The last outer $\beta$-wall meets that floor at
\[
 Y=r_\omega e,\qquad r_\omega=b(\omega)/s,\qquad h=Y_2=r_\omega\sin\varepsilon .
\]
The point $Y$ is behind every earlier outer $\beta$-wall. Indeed, from a point of $S$ supporting $\ub(\omega)$ move in direction $\vb(\omega)$ until reaching the slanted floor. This decreases height and changes the projection on $\ub(t)$ at rate $-\sin(\omega-t)\le0$ for $0\le t\le\omega$. In particular $0\le h\le1$. Define the clearance
\[
 o(t)=b(t)-Y\cdot\ub(t)=b(t)-r_\omega\sin(t+\varepsilon)\ge0.
\]

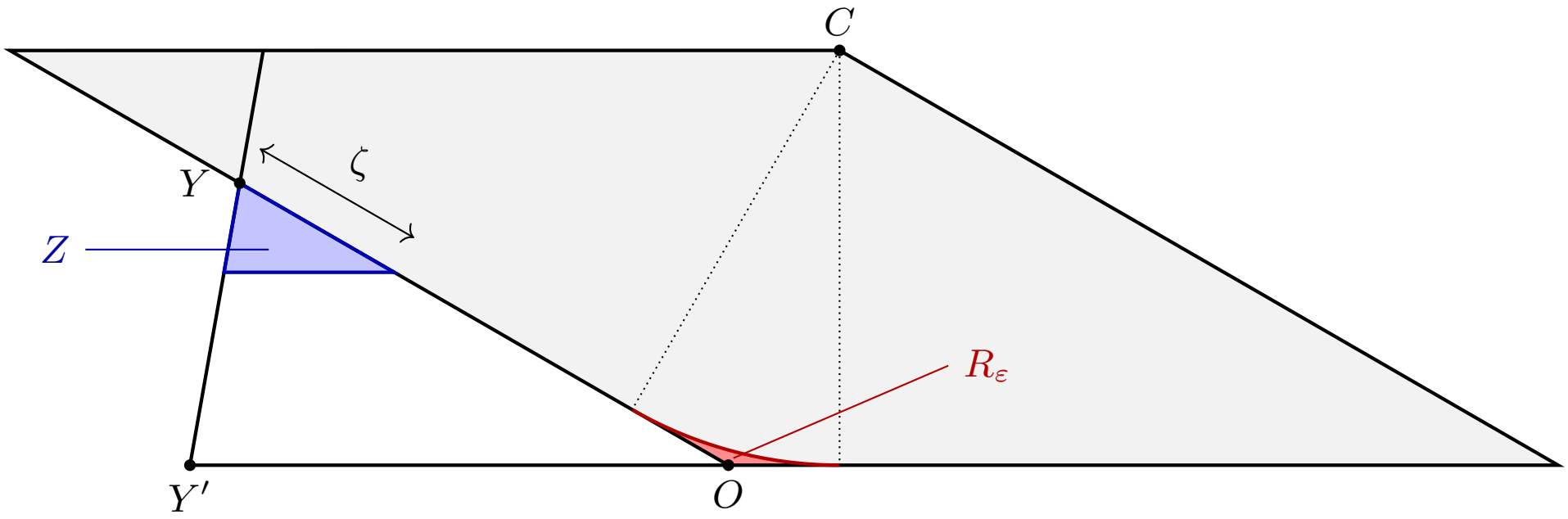
\begin{figure}[tbp]
\centering
\begin{tikzpicture}[scale=3.35,every node/.style={font=\small}]
\coordinate (O) at (0,0);
\coordinate (C) at (.267949,1);
\coordinate (Y) at (-1.177795,.68);
\coordinate (J) at (-1.297697,0);
\coordinate (B) at (-.805404,.465);
\coordinate (A) at (-1.21571,.465);
\fill[black!5] (O)--(2,0)--(C)--(-1.73205,1)--cycle;
\fill[blue!23] (Y)--(B)--(A)--cycle;
\fill[red!45] (O)--(.267949,0) arc[start angle=270,end angle=240,radius=1]--cycle;
\draw[thick] (O)--(2,0)--(C)--(-1.73205,1)--cycle;
\draw[thick] (O)--(J)--(-1.12137,1);
\draw[blue!70!black,thick] (Y)--(A)--(B)--cycle;
\draw[red!70!black,thick] (.267949,0) arc[start angle=270,end angle=240,radius=1];
\draw[densely dotted] (C)--(.267949,0) (C)--(-.232051,.133975);
\draw[blue!65!black] (-1.108,.52)--(-1.55,.52) node[left] {$Z$};
\draw[red!70!black] (.012,.017)--(.53,.24) node[right] {$R_\varepsilon$};
\draw[<->] (-1.1298,.76314)--(-.7574,.54814) node[midway,above right=-1pt] {$\zeta$};
\fill (Y) circle (.4pt) node[left=3pt] {$Y$};
\fill (J) circle (.4pt) node[below] {$Y'$};
\fill (O) circle (.4pt) node[below] {$O$};
\fill (C) circle (.4pt) node[above] {$C$};
\end{tikzpicture}
\caption{Completing a partial turn. The new hallways remove at most the red region near $O$. The blue triangle lies outside the old rhombus, between the slanted floor $OY$ and the last outer $\beta$-wall $YY'$. Its size is determined by the length $\zeta$ available along the floor.}\label{fig:replacement-triangle}
\end{figure}

\emph{The missing positions.}
For $\omega<t\le\theta$ choose the outer $\alpha$- and $\beta$-walls through $C$ and $Y'=(-b(\omega)/\sin\omega,0)$, respectively. Their support values are
\[
 \hat a(t)=C\cdot\ua(t),\qquad \hat b(t)=Y'\cdot\ub(t)=b(\omega)\frac{\sin t}{\sin\omega}.
\]
These outer half-planes contain $S$. Indeed $\ua(t)$ lies between the two ceiling normals, and $\ub(t)$ lies between $\ub(\omega)$ and the downward vertical, the two bounding normals at $Y'$. Let $U$ consist of the points of $S$ excluded by some new inner wedge, thus
\[
 U=\{p\in S:\ p\cdot\ua(t)<\hat a(t)-1,\quad
 p\cdot\ub(t)<\hat b(t)-1\ \text{for some }\omega<t\le\theta\}.
\]
The first inequality puts $U$ in $R_\varepsilon$ by the corner cut. The remaining compact set $S\setminus U$ belongs to $\SI$.

\begin{lemma}[Gain against loss]\label{o:B:thm:gain}
Suppose $\theta+\varepsilon\le\pi$. Put
\[
 \zeta_\beta=\min_{0\le t\le\omega}\frac{1-o(t)}{\sin(t+\varepsilon)},\qquad
 \zeta=\min\left\{\zeta_\beta,r_\omega,1-\frac{\sin\varepsilon}{\sin\omega}\right\}.
\]
If $\zeta\ge0$, then
\[
 |S|-|U|+\frac{\zeta^2s\sin\varepsilon}{2\sin\omega}\le\muI(\theta).
\]
Thus a length $\zeta_0=\sqrt{2\Delta(\varepsilon)\sin\omega/(s\sin\varepsilon)}$ suffices to replace the entire corner cut.
\end{lemma}
\begin{proof}
As \Cref{fig:replacement-triangle} illustrates, the triangle $OYY'$ lies between the two floors and the last outer $\beta$-wall. Take its upper part, of length $\zeta$ along the slanted floor,
\[
 Z=\left\{Y-\mu e-(v,0):\ 0\le\mu\le\zeta,\quad
                   0\le v\le\mu s/\sin\omega\right\}.
\]
Indeed the upper limit on $v$ is where the projection onto $\ub(\omega)$ reaches $b(\omega)$. The triangle lies in $P$, meets $S$ at most along the slanted floor and has the area in the statement by integration in height.

It suffices to put $Z$ in the $\beta$-arm at every time. First check the outer walls. For $t\le\omega$ the $\alpha$-projection is nonpositive since $e\cdot\ua(t)=-\sin(\omega-t)$ and $\zeta\le r_\omega$. The $\beta$-projection is at most $b(t)$ at $O,Y$ and also at $Y'$, since
\[
 Y'-Y=\frac h{\sin\omega}\vb(\omega).
\]
For $t>\omega$ the same outer half-planes used for $S$ contain $Z$, by the two ceilings, the horizontal floor and the last outer $\beta$-wall.

For the inner $\beta$-wall, moving left at fixed height only increases the projection. It suffices to test $Y-\mu e$. Up to time $\omega$ its distance behind the outer wall is $o(t)+\mu\sin(t+\varepsilon)\le1$ by the choice of $\zeta_\beta$. Thereafter the distance is
\[
 (Y'-Y)\cdot\ub(t)+\mu\sin(t+\varepsilon)
 \le\frac{h\sin\varepsilon}{\sin\omega}+\zeta\le1 .
\]
Thus $(S\setminus U)\cup Z\in\SI$, proving the bound even when the triangle degenerates.
\end{proof}

\begin{lemma}[What a loss implies]\label{o:B:prop:apriori}
If $U\ne\emptyset$, then
\[
 r_\omega>r_{\min}:=\frac{(1-x)\sin\omega}{s\max_{\omega\le t\le\theta}\sin t},
 \qquad o(t)\le(1-h)\frac{\sin(\omega-t)}{\sin\omega}
 \quad(0\le t\le\omega).
\]
\end{lemma}
\begin{proof}
A point $p\in U$ satisfies $|p|\le x$ and $p\cdot\ub(t)<\hat b(t)-1$ at some new time $t$. Thus $\hat b(t)>1-x$, giving the first bound. For the second, $o(t)=D_Y(n(-t))$ vanishes at $\omega$ and is at most $1-h$ at zero. Apply \eqref{eq:wall-distance-interpolation}. This second bound does not use the hypothesis $U\ne\emptyset$.
\end{proof}

\subsection{Completing the turn at one end or the other}
We compare the height $h$ with the length $\zeta_0$ needed to replace the fillet. For $\theta+\varepsilon\le\pi$, put
\[
 z=-\cot\theta\tan\varepsilon,\qquad
 Z_\varepsilon=\sqrt{2\Delta(\varepsilon)\cot\varepsilon}.
\]
Then $0\le z\le1$, and the radius bound grows linearly in $1+z$ while the required length grows as its square root,
\begin{equation}\label{eq:fillet-directions}
 \frac{\sin\omega}{s}=(1+z)\cos\varepsilon,\qquad
 r_{\min}\ge(1-x)(1+z)\cos\varepsilon,\qquad
 \zeta_0=Z_\varepsilon\sqrt{1+z}.
\end{equation}
Since $\Delta(\varepsilon)=x-\arctan x=\int_0^x u^2/(1+u^2)\dd u<x^3/3$, we have $Z_\varepsilon^2<x^2(1-x^2)/3$.

\begin{theorem}[Full sets]\label{o:B:thm:full}
Let $\pi/2<\theta<\pi$, $0<\varepsilon<\pi/2$ and $\omega=\theta-\varepsilon$. Suppose
\begin{equation}\label{eq:fillet-room}
 \theta+\varepsilon\le\pi,\qquad
 \zeta_0+\frac{\sin\varepsilon}{\sin\omega}\le1 .
\end{equation}
Then every full $S\in\mathcal S_\omega$ has $|S|\le\muI(\theta)$. If the second inequality is strict, equality requires a congruent copy of $S$ in $\SI$.
\end{theorem}
\begin{proof}
If $U=\emptyset$, the chosen hallways already put $S$ in $\SI$. Otherwise \Cref{o:B:prop:apriori} gives $r_\omega>r_{\min}$. We first show that the height $h=r_\omega\sin\varepsilon$ covers $\zeta_0$. Put $y=\sin\omega/s$. By \eqref{eq:fillet-directions} and \eqref{eq:fillet-room}, $y$ dominates both $\cos\varepsilon$ and $\sin\varepsilon$, hence $y\ge1/\sqrt2$. The area of the fillet and the available length give complementary bounds,
\[
 \zeta_0^2=\frac{2\Delta(\varepsilon)y}{\sin\varepsilon}
 <x^2y\frac{1+x^2}3<x^2y^2,\qquad
 \zeta_0\le1-\sin\varepsilon .
\]
Compare each with $h>(1-x)y\sin\varepsilon$, using $y\ge\sin\varepsilon$ in the second comparison. Since $x\sin\varepsilon=1-\cos\varepsilon$,
\[
 \begin{aligned}
 h-\zeta_0&>xy(\cos\varepsilon-\sin\varepsilon),\\
 h-\zeta_0&>\cos\varepsilon(\sin\varepsilon-\cos\varepsilon).
 \end{aligned}
\]
The first bound gives $h>\zeta_0$ up to $\varepsilon=\pi/4$ and the second gives it thereafter.

\emph{Room along the slanted floor.}
If $\zeta_\beta>\zeta_0$, then $r_\omega\ge h>\zeta_0$ and \eqref{eq:fillet-room} give $\zeta\ge\zeta_0$, strictly if the second inequality is strict. The gain covers the loss by \Cref{o:B:thm:gain}, with strict area improvement in the strict case. 

\emph{Locating the obstructing wall.}
If $\zeta_\beta\le\zeta_0$, an earlier $\beta$-wall blocks the triangle. We locate that wall before using it to complete the turn backward. The minimum exists by continuity since $\sin(t+\varepsilon)>0$. Thus some $t_1\in[0,\omega]$ satisfies
\begin{equation}\label{o:B:eq:over}
1-o(t_1)\le\zeta_0\sin(t_1+\varepsilon).
\end{equation}
Since $\zeta_0<h\le1$, \eqref{o:B:eq:over} forces $o(t_1)>1-h$. For $h=1$ this contradicts the bound on $o$ in \Cref{o:B:prop:apriori}, so $h<1$. The same bound then requires $\sin(\omega-t_1)>\sin\omega$, or equivalently $0<t_1<2\omega-\pi$. In particular $\omega>\pi/2$. 

\emph{Extending backward.} Let $U'=S\cap\bigcup_{-\varepsilon\le t<0}W_S(t)$. Since $\ub(t)$ runs between the two ceiling normals here, a violation of the inner $\beta$-wall puts a point in $R_\varepsilon$, just as the $\alpha$-wall did for $U$. If $U'$ is empty, $S$ fits throughout $[-\varepsilon,\omega]$. Rotating by $\varepsilon$ takes the initial strip with normal $\ub(-\varepsilon)=n(\varepsilon)$ to $P$ and gives a copy in $\SI$.

Suppose $p\in U'$. Then $p_2\le1-\cos\varepsilon=x\sin\varepsilon$ and $D_p(n(\gamma'))>1$ for some $\theta<\gamma'\le\theta+\varepsilon\le\pi$. At this height the slanted floor puts $p$ to the right of $(p_2/\sin\varepsilon)e$. Hence
\[
 p\cdot\ub(t_1)\le\frac{p_2}{\sin\varepsilon}\sin(t_1+\varepsilon)
 \le x\sin(t_1+\varepsilon).
\]
Since $\omega>\pi/2$, the maximum in $r_{\min}$ occurs at $\omega$ and $s<\cos\varepsilon$. Thus the same condition \eqref{eq:fillet-room} gives
\[
 r_\omega-x>\frac{1-x}{\cos\varepsilon}-x
 =\frac{1-\sin\varepsilon}{\cos\varepsilon}\ge\zeta_0 .
\]
By \eqref{o:B:eq:over}, $b(t_1)-1\ge(r_\omega-\zeta_0)\sin(t_1+\varepsilon)>p\cdot\ub(t_1)$.
The obstructing wall therefore excludes $p$ from its own arm. Since $p\in S$, the other arm must contain it, giving $D_p(n(\gamma_1))\le1$ for $\gamma_1=\theta-t_1$. The floor supplies the other bound $D_p(n(\pi))\le p_2$. Interpolating between these normals by \eqref{eq:wall-distance-interpolation} forces
\[
 p_2>\frac{\sin\gamma_1-\sin\gamma'}{\sin(\gamma'-\gamma_1)}
 =\frac{-\cos((\gamma_1+\gamma')/2)}{\cos((\gamma'-\gamma_1)/2)}
 \ge\sin\varepsilon .
\]
Indeed $0<\gamma_1<\gamma'\le\pi$, and $t_1<2\omega-\pi$ puts their bisector beyond $\pi/2+\varepsilon$. This contradicts $p_2\le1-\cos\varepsilon<\sin\varepsilon$, proving $U'=\emptyset$.
\end{proof}

\begin{lemma}[The range]\label{o:B:lem:range}
Let $\pi/2<\theta<\pi$ and $0<\varepsilon<\pi/2$. On the region
\[
 \Omega=\{(\theta,\varepsilon):\ \sin\varepsilon\le\min(3/5,\sin\theta)\}
\]
both inequalities in \eqref{eq:fillet-room} hold, the second strictly. Outside $\Omega$ we have $1/\sin\varepsilon<M_{\rm lb}(\theta)$.
\end{lemma}
\begin{proof}
The two restrictions on $\varepsilon$ come from the explicit sofas. Indeed \Cref{o:cor:A-lower} with \eqref{eq:three-structural-bracket}, \Cref{o:A:thm:compare} below $\theta_c$ and \Cref{o:A:thm:underII}(b) give, with $s=\sin\theta$,
\[
 M_{\rm lb}(\theta)\ge M_0>5/3,\qquad
 M_{\rm lb}(\theta)\ge\Tarea(\theta)>1/s .
\]
Thus outside $\Omega$ the exit bound alone gives the strict inequality.

On $\Omega$ the condition $\sin\varepsilon\le s$ is exactly $\theta+\varepsilon\le\pi$. For the second inequality use \eqref{eq:fillet-directions}. Since
\[
 \frac{\sin\varepsilon}{\sin\omega}
 =\frac{\sqrt{z^2+\tan^2\varepsilon}}{1+z},
\]
we need only prove
\[
 \sqrt{z^2+\tan^2\varepsilon}+Z_\varepsilon(1+z)^{3/2}<1+z .
\]
The chord of the norm between the two extreme directions gives a lower bound on the available length,
\[
 \begin{aligned}
 1+z-\sqrt{z^2+\tan^2\varepsilon}
 &\ge 1+z-(1-z)\tan\varepsilon-z\sec\varepsilon\\
 &=\frac{1-3x}{1-x^2}+\frac{x}{1+x}(1+2z).
 \end{aligned}
\]
This explains the cutoff $\sin\varepsilon\le3/5$. It is exactly $x\le1/3$, which makes the first term nonnegative. The second alone covers the fillet, since $Z_\varepsilon<x/\sqrt3<x/(1+x)$ by \eqref{eq:fillet-directions} and
\[
 (1+z)^{3/2}\le(1+z)(1+z/2)\le1+2z
 \qquad(0\le z\le1).
\]
\end{proof}

\begin{corollary}[Partial rotations next to pattern I]\label{o:B:cor:partial}
Let $\pi/2<\theta<\pi$ and $0<\varepsilon<\pi/2$. Every compact set $S$ with a motion of net rotation $\theta-\varepsilon$ satisfies
\[
 \begin{cases}
 |S|\le\muI(\theta)&\text{if }(\theta,\varepsilon)\in\Omega,\\
 |S|\le1/\sin\varepsilon<M_{\rm lb}(\theta)&\text{otherwise}.
 \end{cases}
\]
In the first case equality requires a congruent copy of $S$ in $\SI$.
\end{corollary}
\begin{proof}
The empty set is immediate. Outside $\Omega$ apply the exit bound of \Cref{o:prop:A-elementary}(b) and \Cref{o:B:lem:range}. Inside $\Omega$, \Cref{o:lem:A-reduction,o:B:lem:turn} give a congruent copy in $\SI$ or a full copy in $\mathcal S_{\theta-\varepsilon'}$ with $0<\varepsilon'\le\varepsilon$. In the second case $(\theta,\varepsilon')$ still belongs to $\Omega$, so \Cref{o:B:lem:range} gives the strict form of \Cref{o:B:thm:full}.
\end{proof}

\section{Comparing hallway angles above the crossing}\label{o:sec:B-above}

For $\theta>\theta_c$ we only need $\muI<\Tarea$. We derive this strict inequality from the value at $\theta_c$ by comparing two hallways of different angles. For $0<\phi<\pi$ write $\SI(\phi)$ and $\muI(\phi)$ for the class and the supremum of Section~\ref{o:sec:B-caps} for the hallway of angle $\phi$.

\begin{lemma}[Angle comparison]\label{o:B:lem:angle}
Let $0<\phi<\theta<\pi$ and
\[ L(\phi,\theta)=\frac{\cos\frac{2\phi-\theta}4}{\cos\frac\theta4}\ \ge1 . \]
If $S\in\SI(\theta)$, then $L(\phi,\theta)^{-1}S\in\SI(\phi)$. Hence $\muI(\theta)\le L(\phi,\theta)^2\,\muI(\phi)$.
\end{lemma}
\begin{proof}
Take $S\ne\emptyset$ and use the wall distances of \eqref{eq:wall-distance-interpolation}, with $e=n(0)$. Since $S\subset P$, $D_p(e)\le1$ for every $p\in S$. By \Cref{o:B:lem:wedge}, membership in $\SI(\theta)$ means that for every $a,b\ge0$ with $a+b=\theta$, each $p\in S$ satisfies $D_p(n(a))\le1$ or $D_p(n(-b))\le1$.

\emph{One wall.} For $a,d\ge0$ with $0<a+d<\pi$, interpolate between the vertical and the given wall. By \eqref{eq:wall-distance-interpolation}, $D_p(n(\pm(a+d)))\le1$ implies
\[ D_p(n(\pm a))\le\frac{\sin a+\sin d}{\sin(a+d)}=\frac{\cos\frac{a-d}2}{\cos\frac{a+d}2}=\frac{1+\tan\frac a2\tan\frac d2}{1-\tan\frac a2\tan\frac d2} . \]

\emph{Sharing the extra angle.}
Put $h=\theta-\phi$. For each position $a+b=\phi$ we want to split $h=d_a+d_b$ so that the one-wall estimate costs at most $L(\phi,\theta)$ on either side. At the symmetric position $a=b=\phi/2$ the equal split gives the factor
\[
 \frac{1+r}{1-r}=L(\phi,\theta),\qquad
 r=\tan\frac\phi4\tan\frac h4<1 .
\]
We show that the same factor works in every position.

For $a>0$ the extra angle allowed by this factor is
\[
 H(a)=2\arctan\left(r\cot\frac a2\right),
 \qquad \tan\frac a2\tan\frac{H(a)}2=r .
\]
Put $H(0)=\pi$, since the vertical wall already has $D_p(e)\le1$. The allowance is convex on $[0,\phi]$, since
\[
 H'(a)=-\frac{r}{r^2+(1-r^2)\sin^2(a/2)}
\]
is increasing. Thus $H(a)+H(b)\ge2H(\phi/2)=h$. We can therefore choose $0\le d_a\le H(a)$ and $0\le d_b\le H(b)$ with sum $h$.

\emph{The two walls.}
The position $(a+d_a,b+d_b)$ of the larger turn gives one of the two distance bounds at each $p\in S$. By the one-wall estimate,
\[
 D_p(n(a))\le L(\phi,\theta)\qquad\text{or}\qquad
 D_p(n(-b))\le L(\phi,\theta).
\]
Scaling about the origin by $1/L$ divides all wall distances by $L$ and keeps the set in $P$. The wedge criterion gives $L^{-1}S\in\SI(\phi)$. Taking areas and then suprema proves the comparison.
\end{proof}
For fixed $\phi$, $L(\phi,\theta)$ increases with $\theta$. For fixed $\theta$ it decreases with $\phi$ when $2\phi>\theta$. Near the diagonal, $L(\phi,\theta)^2=1+\tan\frac\phi4\,(\theta-\phi)+O((\theta-\phi)^2)$.

\begin{theorem}[$\muI<\Tarea$ above $\theta_c$]\label{o:B:thm:above}
Suppose that $\muI(\theta_c)=\Garea(\theta_c)$ (Theorem~\textup{\ref{o:B:thm:main}} at the single angle $\theta_c$). Then for every $\theta\in(\theta_c,\pi)$
\[ \muI(\theta)\ \le\ L(\theta_c,\theta)^2\,\Tarea(\theta_c)\ <\ \Tarea(\theta) . \]
\end{theorem}
\begin{proof}
The first inequality is Lemma~\ref{o:B:lem:angle} with $\phi=\theta_c$, since $\Garea(\theta_c)=\Tarea(\theta_c)$ by \Cref{o:A:thm:compare}. For the second, multiply both sides by $\sin\theta$. The scaled teardrop area increases by \Cref{o:A:lem:sT}. The factor multiplying $\Tarea(\theta_c)$ decreases, since
\[
 \frac{\dd}{\dd\theta}\log\big(\sin\theta\,L(\theta_c,\theta)^2\big)
 =\cot\theta+\frac12\left(\tan\frac{2\theta_c-\theta}4+\tan\frac\theta4\right)
 \le\cot\theta+\tan\frac\theta4<0
\]
since $\theta\ge\theta_c>2\pi/3$ gives $\theta/4<\theta-\pi/2$. The two scaled bounds agree at $\theta_c$, proving strict separation thereafter.
\end{proof}

\chapter{Structure of Maximizers}\label{o:ch:C}
We prove the value and equality case together. For $\pi/2<\theta\le\theta_c$ we show that every maximizer of the full pattern-I relaxation is a horizontal translate of $G_\theta$, even when the competitor may be disconnected (\Cref{un:cor:recover}).

First translate a maximizer up to the ceiling and suppose its horizontal projection is an interval. Either the set splits into two pieces with a common supporting line, possibly after reflection, or its cap satisfies the hypotheses of \Cref{o:B:thm:equal}. In the latter case equality determines the cap. The difficulty is to obtain those hypotheses from a first variation that controls only the exposed boundary.

In the first case we can raise one piece without losing area. This suggests choosing a maximizer with largest vertical moment. To prove uniqueness we must make this choice among maximizers other than horizontal translates of $G_\theta$. In \Cref{un:sec:connected} we show why closing gaps in the horizontal projection preserves this distinction.

The diagram records the steps leading to the conditional structure theorem, \Cref{o:thm:C-main}. The shaded step is the one where the absence of a separation enters.
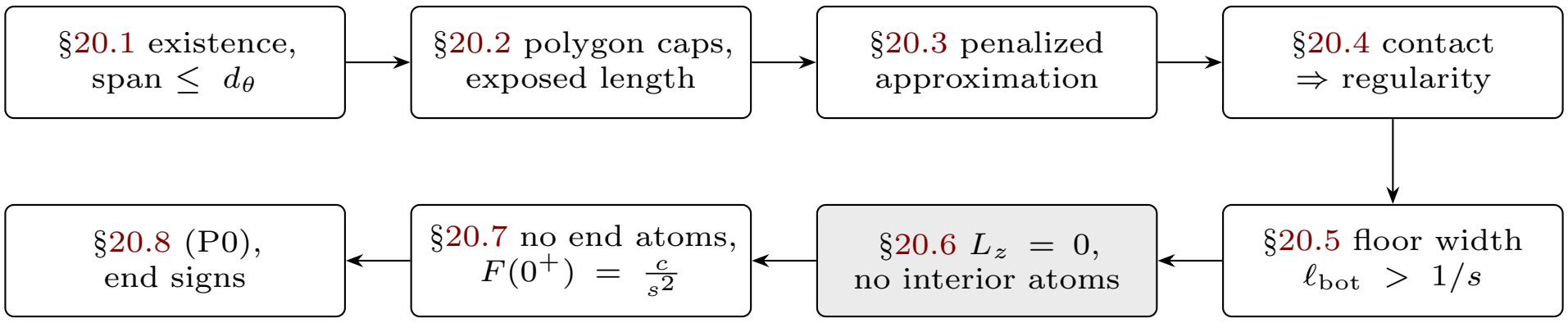
\begin{center}
\begin{tikzpicture}[x=1.11cm,y=1cm,
  box/.style={draw,rounded corners=2pt,align=center,font=\scriptsize,inner sep=2pt,text width=2.6cm,minimum height=0.9cm},
  ca/.style={box,fill=black!8},
  arr/.style={-{Stealth[length=4pt]},thin}]
\node[box] (c1) at (0,0) {\S\ref{o:sec:C-exist} existence,\\span $\le d_\theta$};
\node[box] (c2) at (2.95,0) {\S\ref{o:sec:C-law} polygon caps,\\exposed length};
\node[box] (c3) at (5.9,0) {\S\ref{o:sec:C-select} penalized\\approximation};
\node[box] (c4) at (8.85,0) {\S\ref{o:sec:C-xn} contact\\$\Rightarrow$ regularity};
\node[box] (c5) at (8.85,-1.6) {\S\ref{o:sec:C-floor} floor width\\$\ell_{\rm bot}>1/s$};
\node[ca]  (c6) at (5.9,-1.6) {\S\ref{o:sec:C-contact} $L_z=0$,\\no interior atoms};
\node[box] (c7) at (2.95,-1.6) {\S\ref{o:sec:C-end} no end atoms,\\$F(0^+)=\frac c{s^2}$};
\node[box] (c8) at (0,-1.6) {\S\ref{o:sec:C-P0} (P0),\\end signs};
\draw[arr] (c1)--(c2); \draw[arr] (c2)--(c3); \draw[arr] (c3)--(c4); \draw[arr] (c4)--(c5);
\draw[arr] (c5)--(c6); \draw[arr] (c6)--(c7); \draw[arr] (c7)--(c8);
\end{tikzpicture}
\end{center}
The key distinction is between length on the boundary and time along the turn. A single exposed vertex may support a whole interval of normals. We will pass to the limit by measuring exposed \emph{length} directly. Once contact with the closed niche has length zero, the estimates apply to the entire curvature measure away from the top edge. We establish this first for the interior normals and then at the two ends. The latter step fixes the initial values for the arm equations.

\paragraph{Arm conventions.}
Throughout $\pi/2<\theta<\pi$. We use the notation of \Cref{o:sec:B-caps}, including \eqref{o:B:eq:kin} for regular caps. Before regularity is known, the endpoints $c_\alpha^\pm,c_\beta^\pm$ of each face give two arm lengths as in \Cref{sec:ch6}. For the rescaled arms we mark the two limits by subscripts, reserving $F^-,G^-$ for negative parts,
\[
 sF_{\rm l}=f^--\tau,\qquad sF_{\rm r}=f^+-\tau,\qquad
 sG_{\rm l}=g^--\tau,\qquad sG_{\rm r}=g^+-\tau .
\]
Thus $s(F_{\rm l}-F_{\rm r})$ and $s(G_{\rm r}-G_{\rm l})$ are the lengths of the two faces. At a unique contact we omit the subscript. Write $\gamma=\pi-\theta$. The corner equations give, with the corresponding endpoint on each face,
\begin{equation}\label{o:eq:C-qc}
 c_\alpha=q+\ua-sF\va,\qquad c_\beta=q+\ub+sG\vb .
\end{equation}
Since $\vb\cdot\ua=-s$, $\va\cdot\ub=s$, the open wedge is $W(t)=q(t)+\{x\vb-y\va:x,y>0\}$, and $A_z(t)=-sx$, $B_z(t)=-sy$ for $z=q+x\vb-y\va$. Both generators point downward ($\vb\cdot e_2=-\sin t$, $-\va\cdot e_2=-\sin(\theta-t)$); since $\beta(0)=\alpha(\theta)=\frac\pi2$, $q_2(0)=q_2(\theta)=0$, so $W(0)$ and $W(\theta)$ lie below the floor.

\section{Existence and bounded maximizers}\label{o:sec:C-exist}
We first show that the relaxed problems have maximizers and that these can be enclosed in a bounded region. For $\Theta\subset[0,\theta]$ use the relaxed classes of \Cref{o:def:A-classes} and put $\mu^*(\Theta)=\sup\{|S|:S\in\mathcal S(\Theta)\}$; so $\SI=\mathcal S([0,\theta])$. For a compact set $S\ne\emptyset$ write $a_S(t)=h_S(\alpha(t))$, $b_S(t)=h_S(\beta(t))$ and $W_S(t)=\{z:z\cdot\ua<a_S(t)-1,\ z\cdot\ub<b_S(t)-1\}$. By the wedge criterion of \Cref{o:B:lem:wedge},
\begin{equation}\label{o:eq:C-strips}
\begin{gathered}
 S\subset L_t(y)\text{ for some }y\quad\iff\quad S\cap W_S(t)=\emptyset\\
 \iff\quad\text{for each }z\in S,\quad
 \max_{r\in S}(r-z)\cdot\ua(t)\le1\quad\text{or}\quad
 \max_{r\in S}(r-z)\cdot\ub(t)\le1 .
\end{gathered}
\end{equation}
In words, the two unit strips supporting $S$ in directions $\ua(t)$ and $\ub(t)$ must together cover $S$.

\begin{lemma}[Horizontal contractions]\label{o:lem:C-contract}
Let $\Theta\subset[0,\theta]$, let $\varphi$ be a nondecreasing $1$-Lipschitz function on $\R$, and $\Phi(z_1,z_2)=(\varphi(z_1),z_2)$.
\begin{enumerate}[label=\textup{(\alph*)},nosep]
\item If $S\in\mathcal S(\Theta)$, then $\Phi(S)\in\mathcal S(\Theta)$.
\item Let $S\subset P$ be nonempty and compact, $\pi(S)$ its projection to the first axis, and $\varphi(x)=|\pi(S)\cap(-\infty,x]|$. Then $|\Phi(S)|=|S|$, and the projection of $\Phi(S)$ is $[0,|\pi(S)|]$. Moreover $|\Phi(A)|=|A|$ for every measurable $A\subset S$.
\end{enumerate}
\end{lemma}
\begin{proof}
(a) The set $\Phi(S)$ is compact and stays in $P$. For $r,z\in S$ let $\lambda\in[0,1]$ be the secant slope of $\varphi$ between their abscissae, taking $\lambda=1$ if these agree. For every unit vector $m$,
\begin{equation}\label{eq:horizontal-secant}
 (\Phi r-\Phi z)\cdot m
 =\lambda(r-z)\cdot m+(1-\lambda)(r_2-z_2)m_2 .
\end{equation}
The last projection is at most one. Thus each of the two alternatives in \eqref{o:eq:C-strips} is preserved separately.

(b) The function $\varphi$ is continuous and constant on every gap of the compact projection. Its image on that projection is therefore the full interval $[0,|\pi(S)|]$. Also $\varphi'=\mathbf1_{\pi(S)}$ almost everywhere. Thus the Jacobian of $\Phi$ is one almost everywhere on $S$. Distinct preimages are possible only on the vertical lines corresponding to constant intervals of $\varphi$, of which there are at most countably many. The area formula now gives $|\Phi(A)|=|A|$ for every measurable $A\subseteq S$.
\end{proof}
The map in (b) closes all gaps of the projection. Since it preserves the area of subsets and the height of points, it also preserves $\int_Sz_2\dd z$.

\begin{lemma}[Bounded maximizers]\label{o:lem:C-bounded}
Let $\Theta\subset[0,\theta]$ with $\frac\theta2\in\Theta$; recall $d_\theta=2\cot\frac\theta4<2+2\sqrt2$ and $\tau^{-1}=\cot\frac\theta2<1$.
\begin{enumerate}[label=\textup{(\alph*)},nosep]
\item If $S\in\mathcal S(\Theta)$ has an interval as its projection to the first axis, then this interval has length at most $d_\theta$. Every nonempty $S\in\mathcal S(\Theta)$ has an image $\Phi(S)\in\mathcal S(\Theta)$ under the map of \Cref{o:lem:C-contract}(b) with $|\Phi(S)|=|S|$ and $\Phi(S)\subset[0,d_\theta]\times[0,1]$.
\item $\mu^*(\Theta)$ is attained by a set $S\in\mathcal S(\Theta)$ with $S\subset[0,d_\theta]\times[0,1]$ and $\max_Sz_2=1$, whose projection is an interval.
\item For $S$ as in \textup{(b)} let $K=P\cap\bigcap_{t\in\Theta}\big(H_S(\alpha(t))\cap H_S(\beta(t))\big)$. Then $K$ is compact and convex, $h_K(\frac\pi2)=1$, $h_K=h_S$ on $\alpha(\Theta)\cup\beta(\Theta)$, $K\subset[-\tau^{-1},d_\theta+\tau^{-1}]\times[0,1]$, and $S\subset K\setminus\bigcup_{t\in\Theta}W_K(t)$.
\end{enumerate}
\end{lemma}
\begin{proof}
(a) At the midpoint of the turn the two arms have horizontal width $\csc(\theta/2)$. From floor to ceiling each arm shifts horizontally by $\cot(\theta/2)$. Thus each projects within $P$ onto an interval of length at most
\[
 \csc(\theta/2)+\cot(\theta/2)=\cot(\theta/4).
\]
The projection of $S$ has length at most the sum, and if it is an interval this bounds its span. Moreover, if the projection is an interval and both outer walls support $S$, the two projected arm intervals must touch or overlap, since each contains a contact. Their outer endpoints are the floor intercepts of the walls, so the distance between these intercepts is also at most $d_\theta$. Apply \Cref{o:lem:C-contract}(b) to obtain the stated box.

(b) The strip bound in \Cref{o:prop:A-elementary}(a) gives $\mu^*(\Theta)\le2\csc(\theta/2)$. By (a) take a maximizing sequence $S_k$ in the fixed box, each with interval projection. Pass to a subsequence converging in Hausdorff distance to a nonempty compact set $S$. Its projection is still an interval.

The support functions converge uniformly. If $z\in S\cap W_S(t)$ for some $t\in\Theta$, take $z_k\in S_k$ tending to $z$. Both strict wedge inequalities persist for large $k$, contradicting \eqref{o:eq:C-strips}. Hence $S\in\mathcal S(\Theta)$. Upper semicontinuity of area gives $|S|=\mu^*(\Theta)$. Translate $S$ up to the ceiling, which preserves every wall distance.

(c) The defining half-planes give $h_K\le h_S$ in the prescribed directions and $S\subset K$ gives the reverse inequality. In particular $K$ touches the ceiling and $W_K(t)=W_S(t)$ at every prescribed time. To bound the closed convex set $K$, use the two walls at the midpoint. For $z\in K$,
\[
 \begin{aligned}
 z_1\sin(\theta/2)+z_2\cos(\theta/2)&\le a_S(\theta/2)\le d_\theta\sin(\theta/2)+\cos(\theta/2),\\
 -z_1\sin(\theta/2)+z_2\cos(\theta/2)&\le b_S(\theta/2)\le\cos(\theta/2).
 \end{aligned}
\]
Since $z_2\ge0$, these are the required bounds on $z_1$.
\end{proof}
This argument bounds the span after closing gaps. In the full pattern-I problem we will also need to know when closing gaps can produce the candidate $G_\theta$ (\Cref{lem:un-horizontal-rigid}).

\begin{lemma}[Corner heights for interval projections]\label{o:lem:C-cornerheight}
Let $\Theta\subset[0,\theta]$, let $S\in\mathcal S(\Theta)$ be nonempty with $h=\max_Sz_2$ and an interval as its projection. If $t\in\Theta\cap[\theta-\frac\pi2,\frac\pi2]$ and $q$ is the corner of $W_S(t)$, i.e.\ $q\cdot\ua=a_S(t)-1$, $q\cdot\ub=b_S(t)-1$, then $q_2\le h$.
\end{lemma}
\begin{proof}
Suppose $q_2>h$. At any height $y\le h$ the two arms require, respectively,
\[
 z_1\ge q_1+(q_2-y)\cot(\theta-t),\qquad
 z_1\le q_1-(q_2-y)\cot t .
\]
Both cotangents are nonnegative and at least one is positive. Thus even the two widest ranges, at $y=h$, are separated by a gap. Each contains a point of the projection, since $S$ touches both outer walls. This contradicts the interval hypothesis.
\end{proof}

\section{Polygon caps and the refined law}\label{o:sec:C-law}
As in \Cref{part:acute} we discretize the turn and vary one wall at a time. Moving a wall now gains area only along the exposed part of its face. Balancing therefore bounds only the curvature of the exposed boundary, a weaker statement, the refined balancing law of \Cref{o:thm:C-law}.

\subsection{Polygon caps and the first variation}
Let $n\ge4$ be a power of two, $\delta=\theta/n$, $\Theta_n=\{j\delta:1\le j<n\}$ and $\Theta_n^\diamond=\alpha(\Theta_n)\cup\beta(\Theta_n)\cup\{\frac\pi2\}\subset J$. A \emph{polygon cap} is a cap of the form $K=P\cap\bigcap_{\psi\in\Theta^\diamond_n}H_K(\psi)$. For a cap $K$ put
\[ \N_n(K)=\bigcup_{t\in\Theta_n}W_K(t),\qquad \A_n(K)=|K\setminus\N_n(K)| . \]
The maximum of $\A_n$ over polygon caps is $\mu^*(\Theta_n)\ge\muI$. Indeed $K\setminus\N_n(K)$ fits the sampled hallways, and conversely \Cref{o:lem:C-bounded}(b),(c) encloses a maximizing set for these hallways in a polygon cap without cutting away any of the set.

There is a difficulty in using these polygons to study uniqueness. Their limits need not include the particular maximizer we wish to study. We therefore allow small errors in the first variation, so that we can select the limit in \Cref{o:sec:C-select}. A second difficulty is geometric. In \Cref{z:sec:ch3} the entire niche of a balanced polygon lies in the cap. Here the niche can cross the boundary. When we move an outer wall, the part of its side clear of the closed niche gives a guaranteed first-order gain.

For a polygon cap $K$ and $t\in\Theta_n$ let $e_\alpha(t)=\face_K(\alpha(t))$ (possibly a point), $\sigma=\sigma_K(\{\alpha(t)\})$ its length and $\sigma^{\rm exp}=\Hm(e_\alpha(t)\setminus\cl\N_n(K))$ its \emph{exposed length}. Let $r_t(\lambda)=q_K(t)-\lambda\va(t)$, $\lambda\ge0$, be the boundary ray of $W_K(t)$ on the inner $\alpha$-line, $\Theta'_t=\{t-\delta,t+\delta\}\cap\Theta_n$, and
\[ U_t=\{\lambda\ge0:\ r_t(\lambda)\notin W_K(u)\text{ for all }u\in\Theta'_t\}. \]

At a floating normal (one of $\alpha(t),\beta(t)$ with $t\in\Theta_n$) let $C^+_\eta$ be the polygon obtained by raising its supporting line by $\eta>0$ and leaving every other constraint fixed. We allow an error $\epsilon\ge0$ in the first variation:
\begin{equation}\label{eq:exposed-variation}
 \limsup_{\eta\downarrow0}\frac{\A_n(C^+_\eta)-\A_n(K)}{\eta}
 \le\epsilon\delta
 \qquad\text{at every floating normal}.
\end{equation}
Exact maximizers of $\A_n$ have $\epsilon=0$. Keeping $\delta$ in this bound makes the total error over any interval at most $\theta\epsilon$ for each family of normals.

\begin{lemma}[First variation]\label{o:lem:C-fv}
Let $K$ satisfy \eqref{eq:exposed-variation} and $t\in\Theta_n$. Then $\sigma^{\rm exp}\le\Hm(U_t)+\epsilon\delta$. If $q_K(t)\cdot e_2<0$, then $\sigma^{\rm exp}\le\epsilon\delta$. The mirror statements hold for the sides with normals $\beta(t)$ and the rays $q_K(t)+\lambda\vb(t)$.
\end{lemma}
\begin{proof}
Move the outer $\alpha$-wall at time $t$ out by $\eta$ and write $C^+=C^+_\eta$. The enlarged polygon still touches the ceiling. Its other sampled support values are unchanged, and the one we moved increases by at most $\eta$. We therefore overestimate the new niche by taking the full displacement,
\[
 W^+=\{z:z\cdot\ua(t)<a(t)-1+\eta,\ z\cdot\ub(t)<b(t)-1\},\qquad
 \N^+=\N\cup W^+,\quad \N=\N_n(K).
\]
Since $|C^+\setminus\N^+|\le\A_n(C^+)$, the variation bound gives
\[ |C^+\setminus\N^+|-|K\setminus\N|=|(C^+\setminus K)\setminus\N^+|-|K\cap(\N^+\setminus\N)|\ \le\epsilon\delta\eta+o(\eta) . \]
\emph{Gain along the exposed side.} The map $(x,\zeta)\mapsto x+\zeta\ua$ from $e_\alpha(t)\times(0,\eta]$ is an isometry onto a rectangle outside $K$. For $x$ in the relative interior of $e_\alpha(t)$, the point $x+\zeta\ua$ lies in $C^+\setminus K$ unless $x$ is within $O(\eta)$ of an end of the side. Near $e_\alpha(t)$ the set $\N^+$ coincides with $\N$ for small $\eta$, since $W^+\setminus W_K(t)$ lies within distance $\eta$ of the inner line, at distance $1$ from $e_\alpha(t)$. Thus
\[
 \eta^{-1}\big|(C^+\setminus K)\setminus\N^+\big|\ge\int_{e_\alpha(t)}g_\eta\dd\Hm,\qquad
 g_\eta(x)=\eta^{-1}\mathcal L^1\{\zeta\in(0,\eta]:x+\zeta\ua\in C^+\setminus(K\cup\N)\}.
\]
If $x\notin\cl\N$ and $x$ is not an end of the side, then $x+\zeta\ua\notin\N$ for all small $\zeta$, so $g_\eta(x)\to1$. By Fatou's lemma the lower limit of the left side is at least $\Hm(e_\alpha(t)\setminus\cl\N)=\sigma^{\rm exp}$.

\emph{Loss along the inner ray.} $\N^+\setminus\N\subset W^+\setminus\big(W_K(t)\cup\bigcup_{u\in\Theta'_t}W_K(u)\big)$. In the coordinates $z=q_K(t)-\lambda\va+\zeta\ua$, the condition $z\in W^+\setminus W_K(t)$ becomes $0\le\zeta<\eta$ and $\lambda>\zeta c/s$. Only points of the compact set $K$ are counted, so $\lambda$ stays in a fixed bounded interval. These coordinates are orthonormal. Put $\zeta=\eta v$ with $0\le v\le1$, so that
\[
 \eta^{-1}\big|K\cap(\N^+\setminus\N)\big|\le\iint f_\eta(\lambda,v)\dd\lambda\dd v ,
\]
where $f_\eta$ is the indicator of the rescaled set. Fix $(\lambda,v)$. If $\lambda<0$, the condition $\lambda>\eta vc/s$ fails for small $\eta$. If $r_t(\lambda)$ lies in a neighboring open wedge $W_K(u)$, then so does $z$ for small $\eta$, and $z\in\N$. Hence $\limsup_{\eta\downarrow0}f_\eta\le\mathbf1_{U_t}(\lambda)$. The functions $f_\eta$ are dominated by the indicator of a fixed bounded rectangle, so the reverse Fatou lemma gives
$\limsup_{\eta\downarrow0}\eta^{-1}|K\cap(\N^+\setminus\N)|\le\Hm(U_t)$.

\emph{Conclusion.} Divide the variation bound by $\eta$ and let $\eta\downarrow0$. The gain is at least $\sigma^{\rm exp}$ and the loss at most $\Hm(U_t)$, so $\sigma^{\rm exp}-\Hm(U_t)\le\epsilon\delta$. If the apex is below the floor, the new apex $q_K(t)-(\eta/s)\vb$ stays below it for small $\eta$. Every direction of $W^+$ points strictly downward (\Cref{o:A:lem:wedge}), so $W^+$ misses $K\subset\{z_2\ge0\}$ and the loss is zero. Then $\sigma^{\rm exp}\le\epsilon\delta$. Reflection gives the other family.
\end{proof}
Where $q_2<0$, the hallway at $t$ cuts nothing from $K$, so an exposed side there could be pushed out at no cost.

We can now apply \Cref{lem:transfer-length} to the part of the ray with $\lambda\in U_t$. The preceding lemma gives the required inequality with $m=\sigma^{\rm exp}$ and $e=\epsilon\delta$. As before put $T=\tan(\delta/2)$, so $b_*=sF_{\rm r}+T$. Write $\Law^+(x)=\Law(x^+)$. For $\delta<\pi-\theta$ the available bounds are
\begin{equation}\label{o:eq:C-disc}
 \sigma^{\rm exp}\le\epsilon\delta+O(\delta^2)+\delta
 \begin{cases}
 G_{\rm r}^- & t+\delta\in\Theta_n,\quad b_*\le0,\\
 \Law^+(G_{\rm l}) & t\pm\delta\in\Theta_n,\quad b_*\ge\ell_+,\\
 \Law(G_{\rm r}) & t\pm\delta\in\Theta_n .
 \end{cases}
\end{equation}
Here $\ell_+=-\delta G_{\rm r}+O(\delta^2)$ as in \Cref{lem:legT}. Thus at a strictly positive or strictly negative limiting arm the sign alone decides which refinement applies.

\subsection{Passing exposed length to the limit}
For a cap $K$ with interior, let $\sigma_{K,\rm exp}$ be the image under the outer normal map of length on $\partial K\setminus\cl\N(K)$. The normal exists at almost every boundary point. For a polygon on a mesh we use $\N_n$ in this definition, so the mass of a side normal is precisely $\sigma^{\rm exp}$. We need only a lower bound on the exposed lengths of the approximating polygons. Some exposure may disappear in the limit when a wedge comes into contact with a side.

\begin{lemma}[Persistence of exposed length]\label{lem:exposed-limit}
Suppose polygon caps $K_i$ converge to a cap $K$ with interior. For every open set $V$ of normals,
\[
 \sigma_{K,\rm exp}(V)\le\liminf_i\sigma_{K_i,\rm exp}(V).
\]
\end{lemma}
\begin{proof}
Up to a null set, $\sigma_{K,\rm exp}(V)$ is the length of the set of exposed boundary points of $K$ with a unique normal, lying in $V$. It is therefore the supremum of $\Hm(D)$ over compact subsets $D$ of this set. Fix such a $D$. Then $D$ has positive distance $r$ from $\cl\N(K)$.

\emph{Shrinking.} Let $K$ contain the disc of radius $\rho$ about $o$, and put $\epsilon_i=\|h_{K_i}-h_K\|_\infty\to0$. The body $L_i=o+a_i(K-o)$ with $1-a_i=2\epsilon_i/\rho$ has $h_{L_i}=h_K-(1-a_i)(h_K-o\cdot u)\le h_K-2\epsilon_i\le h_{K_i}-\epsilon_i$. So $L_i\subseteq K_i$. Write $D_i=o+a_i(D-o)$, so $\Hm(D_i)=a_i\Hm(D)$. A point $y\in D_i$ has the same unique normal $n$ as the corresponding point of $D$.

\emph{Following the normals.} From $y\in D_i$ follow $n$ to the point $p_i(y)$ where the ray leaves $K_i$. Since $y$ lies on the supporting line of $L_i$ with normal $n$, the distance traveled is at most $h_{K_i}(n)-h_{L_i}(n)\le\dH(L_i,K_i)\to0$. For large $i$ every normal of $K_i$ at every point $p_i(y)$ lies in $V$. Otherwise there are points $p_i(y_i)$ with normals $n_i\notin V$. Pass to a subsequence with $y_i$ converging to a point $x\in D$ and $n_i\to n\notin V$, since $V$ is open. The supporting inequalities $K_i\subset\{z\cdot n_i\le p_i(y_i)\cdot n_i\}$ pass to the limit $K\subset\{z\cdot n\le x\cdot n\}$. So $n$ is a normal of $K$ at $x$, contrary to the uniqueness of the normal there. For large $i$ the points $p_i(y)$ are also exposed. Indeed, each sampled wedge of $K_i$ is the corresponding wedge of $K$ translated by at most $\|q_{K_i}-q_K\|_\infty\to0$, so $\cl\N_{n_i}(K_i)$ lies within $o(1)$ of $\cl\N(K)$, while $p_i(y)$ lies within $o(1)$ of $D$.

\emph{Projection.} Each $y\in D_i$ is the nearest point of $L_i$ to $p_i(y)$, because $p_i(y)-y$ is an outer normal of $L_i$ at $y$. Nearest-point projection onto $L_i$ is $1$-Lipschitz and maps the set $\{p_i(y):y\in D_i\}$ onto $D_i$. This set lies in the exposed part of $\partial K_i$, and its points have normals in $V$. Hence $\sigma_{K_i,\rm exp}(V)\ge\Hm(D_i)=a_i\Hm(D)$. Take the lower limit in $i$ and the supremum over $D$.
\end{proof}

\begin{theorem}[Refined balancing law]\label{o:thm:C-law}
Let $\pi/2<\theta\le\theta_c$ and let polygon caps $K_i\to K$ on refining dyadic meshes satisfy $\A_{n_i}(K_i)\ge\muI$ and \eqref{eq:exposed-variation} with $\epsilon_i\to0$.
\begin{enumerate}[label=\textup{(\alph*)},nosep]
\item $K$ is a grounded cap with $\A(K)=\muI$.
\item On $\alpha([0,\theta))$ the exposed measure has bounded density $\rho_{\alpha}^{\rm exp}$ in the time variable. Almost everywhere,
\[
 \ra^{\rm exp}\le\Law(G),\qquad
 \ra^{\rm exp}\le G^-\ \text{if }F<0,\qquad
 \ra^{\rm exp}\le\Law^+(G)\ \text{if }F>0 .
\]
The reflected inequalities hold on $\beta((0,\theta])$. In addition,
\[
 \ra^{\rm exp}=\rb^{\rm exp}=0
                  \quad\text{a.e. on }\{q_2<0\}.
\]
\end{enumerate}
\end{theorem}
\begin{proof}
(a) Since $|K_i|\ge\muI>0$, the limit has interior. Each $K_i$ is grounded by \Cref{o:B:lem:ground}, since $\muI\ge M_0>1/s>|\cot\theta|$ by \Cref{o:cor:A-lower} and \eqref{eq:three-structural-bracket}, so the limit $K$ is grounded as well. Its surface area measure is supported on $J\cup\{3\pi/2\}$ by weak convergence, and its top support is one. Thus $K$ is a cap by \Cref{lem:normal-gaps}. Each point of any open wedge of $K$ belongs eventually to a wedge of $K_i$ at a nearby dyadic angle. Each point outside $K$ is eventually outside $K_i$. Integrating the upper limit of the surviving indicators in a common box gives
\[
 \muI\le\limsup_i\A_{n_i}(K_i)\le\A(K)\le\muI
\]
by \Cref{o:B:prop:caps}.

(b) Apply \Cref{lem:mesh-density} to the exposed lengths on $[0,\theta)$. Indeed, \Cref{lem:exposed-limit} gives \eqref{eq:mesh-lower} by integrating over the open superlevel sets of the test function and using Fatou's lemma. As before, we may extend the test function through the empty arc preceding $\alpha(0)$.

Take the smallest applicable coefficient in \eqref{o:eq:C-disc} at each node, using zero when the corner is below the floor by \Cref{o:lem:C-fv}. These coefficients are uniformly bounded by \Cref{lem:kernel}, since the polygons lie in a common box. The errors $\epsilon_i\delta_i+O(\delta_i^2)$ sum to $o(1)$. On a compact subinterval of $[0,\theta)$ the last node is eventually absent. Every node except the first has both neighbors. At the first the preceding vertex is the right end of the floor by groundedness and the gap in the normals. Thus
\[
 f^-_{K_i}(\delta_i)=\frac{y_{K_i}(\delta_i)_2}{\sin(\theta-\delta_i)}\to1/s,
 \qquad sF_{{\rm r},K_i}(\delta_i)\le sF_{{\rm l},K_i}(\delta_i)\to c/s<0,
\]
so $b_*<0$ for large $i$ and the first bound applies.

At almost every time both limiting contacts are unique. Along nodes tending to such a time both endpoint values of each arm converge to its limiting value by \Cref{z:lem:legconv}. Hence the last line of \eqref{o:eq:C-disc} gives the bound $\Law(G)$. The first line applies eventually for $F<0$ and the second for $F>0$. Where $q_2<0$ the approximating corners are eventually below the floor. This proves all the stated density bounds, including vanishing below the floor, by reflection for the other family.
\end{proof}

\begin{corollary}[Atoms lie in the closed niche]\label{o:prop:C-atomsN}
Under the hypotheses of \Cref{o:thm:C-law}, every face of positive length with normal in $J\setminus\{\pi/2\}$ lies in $\cl\N(K)$.
\end{corollary}
\begin{proof}
Any point of the face outside this closed set would give a subsegment of positive exposed length, hence an atom of the exposed measure.
\end{proof}

\section{Selecting a prescribed maximizer}\label{o:sec:C-select}\label{un:sec:penal}
The exposed-length argument allows errors in the first variation provided they are small compared with the mesh width. This is exactly the scale supplied by \Cref{un:lem:select}. We apply it in its obtuse version with $\omega=\theta$, $\A_n(K)=|K\setminus\N_n(K)|$ and $M=\muI$.

\begin{proposition}[First-order structure of every maximizer]\label{un:prop:penal}
Let $\pi/2<\theta\le\theta_c$ and let $K_*$ be a cap with $\A(K_*)=M$. Then $K_*$ admits an approximating sequence as in \Cref{o:thm:C-law}. In particular it satisfies the conclusions of \Cref{o:thm:C-law}(b) (the refined law on the exposed set), of \Cref{o:prop:C-atomsN}, and of \Cref{o:thm:C-xn}.
\end{proposition}
\begin{proof}
Take the penalized maximizers $K_n$ of \Cref{un:lem:select}. We have $K_n\to K_*$ and $\A_n(K_n)\ge M$. Raising one floating support by $r$ enlarges the polygon, leaving every other sampled support fixed and changing that support by at most $r$. The polygon tends to $K_n$ as $r\downarrow0$. Hence for large $n$, \eqref{eq:selection-cost} bounds the gain in $\A_n$ by $\delta_n(2\eta_n r+r^2)$. This is \eqref{eq:exposed-variation} with $\epsilon_n=2\eta_n\to0$. The cited results apply directly.
\end{proof}

\section{Regularity from negligible contact}\label{o:sec:C-xn}
This section is conditional. It shows that a maximizing cap is regular and satisfies the refined law and \eqref{eq:inactive-radius} almost everywhere, as soon as its boundary touches the closed niche in a set of length zero. Let
\[ \Gamma_K=\bigcup_{0\le t<\theta}\face_K(\alpha(t))\ \cup\bigcup_{0<t\le\theta}\face_K(\beta(t)),\qquad \Gamma^\circ_K=\bigcup_{0<t<\theta}\big(\face_K(\alpha(t))\cup\face_K(\beta(t))\big) . \]
$\Gamma_K$ is the part of $\partial K$ with normals in $\alpha([0,\theta))\cup\beta((0,\theta])$, and $\Gamma^\circ_K$ leaves out the two end normals $\alpha(0)$, $\beta(\theta)$. An \emph{atom} is a face of positive length with normal in $\alpha([0,\theta))\cup\beta((0,\theta])$.

\begin{lemma}[The closed niche]\label{o:lem:C-clN}
For every cap, $\cl W(u)=\{z:A_z(u)\le0,\ B_z(u)\le0\}$, $\cl\N(K)=\bigcup_{0\le u\le\theta}\cl W(u)$, and $q([0,\theta])\subset\cl\N(K)$.
\end{lemma}
\begin{proof}
$W(u)$ is the intersection of two open half-planes with non-parallel boundaries. $(z,u)\mapsto(A_z(u),B_z(u))$ is continuous, since $a,b$ are; if $z_k\in W(u_k)$, $z_k\to z$, a subsequence $u_k\to u$ gives $A_z(u),B_z(u)\le0$.
\end{proof}
The end wedges already illustrate why we measure contact by length. Their closures meet the strip in the floor rays
\[
 \cl W(0)\cap P=\{(x,0):x\le q_1(0)\},\qquad
 \cl W(\theta)\cap P=\{(x,0):x\ge q_1(\theta)\}.
\]
For a maximizer both bottom vertices lie on these rays, since its floor is longer than $1/s$ (proved independently in \Cref{o:prop:C-floor}). A single such vertex can account for a whole interval of contact times. For instance, on the three-phase cap $K^*$ we have $c_\alpha(t)=V_R$ for $0\le t\le t_1$.

\begin{theorem}[Regularity from negligible contact]\label{o:thm:C-xn}
Let $K_i\to K$ satisfy the hypotheses of \Cref{o:thm:C-law}.
\begin{enumerate}[label=\textup{(\alph*)},nosep]
\item If $\Hm(\Gamma^\circ_K\cap\cl\N(K))=0$, then $\sigma_K$ has no atoms at the normals $\alpha(t)$, $\beta(t)$, $0<t<\theta$; $a$ and $b$ are $C^1$ on $(0,\theta)$ with locally absolutely continuous derivatives; $\ra=a''+a$, $\rb=b''+b$ are locally integrable on $(0,\theta)$; $F,G$ are continuous and locally absolutely continuous on $(0,\theta)$ and satisfy \eqref{o:B:eq:kin}; and the refined law holds a.e.\ on $(0,\theta)$, with
\begin{equation}\label{eq:inactive-radius}
 \ra=\rb=0\qquad\text{a.e. on }\{q_2<0\}.
\end{equation}
\item If \Xn\ holds, i.e.\ $\Hm(\Gamma_K\cap\cl\N(K))=0$, then moreover $\sigma_K$ has no atoms at $\alpha(0)$, $\beta(\theta)$: $K$ is a regular cap, the refined law and \eqref{eq:inactive-radius} hold a.e.\ on $[0,\theta]$, and $F(0)=G(\theta)=c/s^2$.
\end{enumerate}
\end{theorem}
\begin{proof}
(a) The length omitted from the two open normal arcs in forming $\sigma_{K,\rm exp}$ is at most $\Hm(\Gamma^\circ_K\cap\cl\N(K))=0$. Thus \Cref{o:thm:C-law} applies to the full surface area measure there. Its bounded density excludes atoms and gives the stated regularity by $a''+a=\ra$, $b''+b=\rb$ and \Cref{lem:fprime}.

For clarity, the refined law for the full density reads
\[
 \ra\le\Law(G),\qquad
 \begin{cases}
 \ra\le G^- & F<0,\\
 \ra\le\Law^+(G) & F>0,\\
 \ra=1+G,\quad G\le-1/3 & F=0 ,
 \end{cases}
\]
and likewise with the arms exchanged. Only the zero case needs explanation. There $F'=0$ almost everywhere, so \eqref{o:B:eq:kin} gives $\ra=1+G$. The inequality $1+G\le\Law(G)$ forces $G\le-1/3$.

(b) The same measure equality now includes the two end normals, so neither carries an atom. Groundedness and \eqref{o:B:eq:floor}--\eqref{o:B:eq:kin} give the endpoint values.
\end{proof}

\begin{remark}[An end atom changes the boundary value]\label{o:rem:C-Fzero}
Suppose that the hypothesis of (a) holds but that $\face_K(\alpha(0))=[V_R,p]$ has length $\sigma_0>0$. The lower end $V_R$ is on the floor, so $f^-(0)=1/s$ and $F_{\rm l}(0)=c/s^2$, while $F$ extends continuously from $(0,\theta)$ with
\[ F(0^+)=F_{\rm r}(0)=F_{\rm l}(0)-\frac{\sigma_0}s=\frac c{s^2}-\frac{\sigma_0}s , \]
and the $\alpha$-height on the open interval is $\int_0^\theta\sin(\theta-r)\ra\dd r=1-\sigma_0s$. A priori only $\sigma_0\le1/s$ is known. So without the exclusion of end atoms the boundary value $F(0^+)=c/s^2$ of \eqref{o:B:eq:kin}, on which all of Section~\ref{o:sec:C-P0} rests, is not available. This is why Section~\ref{o:sec:C-end} precedes Section~\ref{o:sec:C-P0}.
\end{remark}

\section{The floor width}\label{o:sec:C-floor}
How wide must the floor of a maximizing cap be? At either end of the turn, shifting the outer wall inward by one unit moves its floor intercept by $1/s$. We need the floor to be longer than this displacement. A shorter floor would restrict the lower slices of the sofa so severely that even the best choice of the hallway at the midpoint of the turn would leave too little area.
For a grounded cap let $[V_L,V_R]=K\cap\{z_2=0\}$, $\ell_{\rm bot}=V_{R,1}-V_{L,1}$; for $0\le y\le1$ let $L(y)\le R(y)$ be the ends of the slice $K\cap\{z_2=y\}$, $D(y)=R(y)-L(y)$, and $\lambda(y)$ the length of $(K\setminus\N(K))\cap\{z_2=y\}$. So $\A(K)=\int_0^1\lambda\dd y$. Throughout this section
\[ w=\frac1s,\qquad \eta=-2\cot\theta,\qquad C=\cos\tfrac\theta2,\qquad b_\theta=2\tau^{-1}=2\cot\tfrac\theta2,\qquad d=\csc\tfrac\theta2 . \]
The half-angle identities give
\begin{equation}\label{o:eq:C-floorid}
b_\theta+\eta=2w,\qquad d=2wC .
\end{equation}

\begin{lemma}[Slices of a grounded cap]\label{o:lem:C-slices}
Let $K$ be a grounded cap. Then $R(y)\le V_{R,1}-y\cot\theta$ and $L(y)\ge V_{L,1}+y\cot\theta$; so $D(y)\le\ell_{\rm bot}+\eta y$, $V_R\in\face_K(\alpha(0))$, $V_L\in\face_K(\beta(\theta))$, and $q_1(0)=V_{R,1}-\frac1s$, $q_1(\theta)=V_{L,1}+\frac1s$.
\end{lemma}
\begin{proof}
The floor and $J$ leave two gaps of length $\pi-\theta$. By \Cref{lem:normal-gaps}, the right and left floor vertices lie on the supporting lines with normals $\ua(0)=(s,c)$ and $\ub(\theta)=(-s,c)$, respectively. At height $y$ their inequalities give the asserted bounds on $R(y),L(y)$. Shifting the same lines inward by one moves their floor intercepts by $1/s$ toward each other, giving the endpoint formulas for $q$.
\end{proof}

\begin{proposition}[Floor width]\label{o:prop:C-floor}
For $\pi/2<\theta\le\theta_c$ put
\[
 Q(C)=\sqrt{1-C^2}\left(\frac52-C-\frac{C}{2(1+C)}\right),
 \qquad C=\cos(\theta/2).
\]
Every grounded cap $K$ with $\A(K)>Q(C)$ has $\ell_{\rm bot}>1/s$. Moreover $Q(C)<M_0$, so this holds for every maximizing cap by \Cref{o:cor:A-lower}. Hence $V_R\in\cl W(\theta)$ and $V_L\in\cl W(0)$ by \Cref{o:lem:C-slices}.
\end{proposition}
\begin{proof}
Suppose $\ell_{\rm bot}\le w$. Consider the two supporting walls of $K$ at time $\theta/2$. The span $v$ between their feet on the floor is controlled by the same slices that bound the area. Indeed the right foot has abscissa
\[
 \max_{(x,y)\in K}\{x+y\cot(\theta/2)\}
 \le V_{R,1}+\max_{0\le y\le1}y\big(\cot(\theta/2)-\cot\theta\big)
 =V_{R,1}+w
\]
by \Cref{o:lem:C-slices}. The reflected inequality for the left foot gives $v\le\ell_{\rm bot}+2w\le3w$.

At height $y$ the separation of the walls is $H=v-b_\theta y$, while the cap slice has length at most $J=w+\eta y$. These two letters have this meaning only in the present proof. We measure the loss from two full arms of width $d$ each,
\[
 2d-\lambda(y)\ge (2d-H)^+ + \min\{d,(H-J)^+\}.
\]
Indeed when $H\le2d$ the available length is at most $\min(H,J)$. When $H>2d$ a slice meeting just one arm loses at least $d$, and a slice meeting both must spend $H-2d$ of its length on the gap.

The first loss is near the ceiling and the second near the floor. Increasing the span trades one against the other. We bound them on strips chosen so that the unknown span cancels. By \eqref{o:eq:C-floorid}, $H-J=v-w-2wy$. Integrating the floor loss by horizontal levels gives
\[
 \int_0^1\min\{d,(v-w-2wy)^+\}\dd y
 =\int_0^d\frac{(v-w-t)^+}{2w}\dd t
 \ge C(v-w-d/2),
\]
since $v\le3w$ and $d/(2w)=C$. Thus the matching ceiling strip has height $C$. On that strip,
\[
 \int_0^1(2d-v+b_\theta y)^+\dd y
 \ge\int_{1-C}^1(2d-v+b_\theta y)\dd y
 =C\big(2d-v+b_\theta(1-C/2)\big).
\]
Adding eliminates $v$ and gives
\[
 \A(K)\le 2d-C\big(3d/2-w+b_\theta(1-C/2)\big)=Q(C).
\]
Both positive factors in $Q(C)$ decrease with $C$. By \eqref{eq:three-structural-bracket} we have $C>\cos(\theta_+/2)=h_+/2$. At this endpoint $h_+^2+2h_+=2$, so the factor in parentheses in $Q$ is exactly two. Hence
\[
 Q(C)<Q(h_+/2)=\sqrt{2\sqrt3}<M_0 .
\]
\end{proof}

\section{No marginal contact, no interior atoms}\label{o:sec:C-contact}
Throughout this section $\frac\pi2<\theta\le\theta_c$ and $K$ is a limit as in \Cref{o:thm:C-law}. Thus $K$ is grounded and $\A(K)=\muI\ge M_0$, so $\ell_{\rm bot}>1/s$ by \Cref{o:prop:C-floor}. Write $\N=\N(K)$, $M=\A(K)=\muI$, and
\[
 \Gamma^*=\partial K\cap\{z_2>0\},\qquad L_e=\Hm(\Gamma^*\setminus\cl\N),\qquad
 L_z=\Hm\big(\Gamma^*\cap(\cl\N\setminus\N)\big).
\]
Here $\Gamma^*$ includes the top edge, and $L_z$ is the length of the \emph{marginal} contact: boundary points that lie on the boundary of the niche but not in it.

\begin{lemma}[Two support estimates]\label{o:lem:C-partial}
\begin{enumerate}[label=\textup{(\alph*)},nosep]
\item If $z\in\face_K(\alpha(t))$, $t<\theta$, then $(r-z)\cdot\ua(u)\le(r_2-z_2)\frac{\sin(u-t)}{\sin(\theta-t)}$ for all $r\in K$, $u\in[0,\theta]$. Hence $A_z(u)\ge1-z_2\frac{\sin(t-u)}{\sin(\theta-t)}>0$ for $0<u<t\le\frac\theta2$.
\item If $z\in\face_K(\alpha(t))$, $u\in[0,\theta]$ and $u-t\ge\pi-\theta$, then $B_z(u)\le1-\ell_{\rm bot}s<0$.
\end{enumerate}
The mirror statements hold for the faces with normals $\beta(t)$.
\end{lemma}
\begin{proof}
(a) Resolve the new normal along the supporting normal at $z$ and the vertical,
\[
 \ua(u)=\frac{\sin(\theta-u)}{\sin(\theta-t)}\,\ua(t)
        +\frac{\sin(u-t)}{\sin(\theta-t)}\,e_2 .
\]
The first coefficient is nonnegative and $(r-z)\cdot\ua(t)\le0$. For $u<t$ the second coefficient is negative, so we can bound $r_2$ from below by zero. Taking the supremum over $r$ gives the estimate on $A_z$. It is strict in sign since $z_2\le1$ and $\sin(t-u)<\sin t\le\sin(\theta-t)$ for $0<u<t\le\theta/2$.

(b) Use the whole floor chord. Testing the support at $z$ against $V_R$ gives $z_1\ge V_{R,1}-z_2\cot(\theta-t)$. Testing the other support against $V_L$ now gives
\[
 b(u)-z\cdot\ub(u)\ge(V_L-z)\cdot\ub(u)
 \ge\ell_{\rm bot}\sin u-z_2\frac{\sin(\theta-t+u)}{\sin(\theta-t)} .
\]
The last term can only increase the bound, since $\pi\le\theta-t+u<2\pi$. Also $\sin u\ge s$ on $[\pi-\theta,\theta]$. Thus the distance to this wall is at least $\ell_{\rm bot}s>1$.
\end{proof}

\begin{lemma}[Marginal contact lies on the corner path]\label{o:lem:C-marginal}
For $\Hm$-almost every $p\in\Gamma^*\cap(\cl\N\setminus\N)$ the following holds. $p$ has a unique outer normal $n$; every $u\in[0,\theta]$ with $p\in\cl W(u)$ (an \emph{active} parameter) has $p=q(u)$; and at every active $u$ we have that $q$ is differentiable at $u$, $q'(u)\ne0$ is tangent to $\partial K$ at $p$, and, with $F(u),G(u)$ defined by $q'(u)=G(u)\va(u)+F(u)\vb(u)$,
\[ F(u)>0,\qquad G(u)>0,\qquad n\in\{x\ua(u)+y\ub(u):x,y>0\}. \]
\end{lemma}
\begin{proof}
Let $Z=\Gamma^*\cap(\cl\N\setminus\N)$. All but countably many points of $\partial K$ have a unique outer normal, and $\Hm$-almost every point of $Z$ is a point of density one of $Z$ in the rectifiable curve $\partial K$. Let $p\in Z$ be such a point with normal $n$; $n=\ua(t)$, $t\in[0,\theta]$, or $n=\ub(t)$, $t\in[0,\theta]$ ($\ua(\theta)=\ub(0)=e_2$ on the top edge). By \Cref{o:lem:C-clN} there is an active time. Every such time is interior since $p_2>0$. Fix any one of them, $u_0$. Then $\max(A_p(u_0),B_p(u_0))=0$ since $p\notin W(u_0)$. Every $p'\in Z$ has $\max(A_{p'}(u_0),B_{p'}(u_0))\ge0$.

If only one inner wall is active at $p$, then nearby points of $Z$ lie on one side of this wall. Density one forces the wall to be tangent to $\partial K$. Its normal cannot be $n$, since the corresponding outer line supports $K$ one unit farther out. Nor can it be $-n$. Indeed an active $\alpha$-wall with $n=-\ua(u_0)$ would give $n=\ub(t)$ with $t-u_0=\pi-\theta$, so the reflected assertion of \Cref{o:lem:C-partial}(b) gives $A_p(u_0)<0$. The same argument applies to the other wall. Thus $p=q(u_0)$ at every active parameter.

The Lipschitz map $q$ sends null sets and the set where $q'=0$ to sets of length zero, by the area formula. We may therefore assume every active $u$ is a density point of $q^{-1}(\partial K)$ where $q'(u)\ne0$ exists. Hence $q'(u)$ is tangent to $\partial K$. At $u$ the derivatives of $A_p,B_p$ are $sF,-sG$ by \Cref{lem:corners}. They cannot have the same strict sign, since then a nearby wedge would contain $p$. Thus $FG\ge0$, and the normal perpendicular to $q'$ belongs to the positive or negative cone of $\ua(u),\ub(u)$.

The negative cone is impossible. For $n=\ua(t)$ it would require $u-t\ge\pi-\theta$, forcing $B_p(u)<0$ by \Cref{o:lem:C-partial}(b). Reflect for $n=\ub(t)$. Neither generating normal can equal $n$, since its outer line is a unit away. Thus $n$ is strictly inside the positive cone. Let $\xi,\zeta$ be its angular distances from $\ua(u),\ub(u)$ respectively. Testing the support at $p$ against the two outer contacts in \eqref{o:eq:C-qc} gives
\[
 sF\sin\xi\ge\cos\xi,\qquad sG\sin\zeta\ge\cos\zeta .
\]
At least one angle is acute since $\xi+\zeta=\theta<\pi$. Hence one arm is positive, and neither vanishes since $q'$ is tangent and $n$ is strictly inside the cone. This proves both signs.
\end{proof}

To detect marginal contact, keep the inner walls fixed and vary the width of the hallway. An outward displacement can expose a strip just beyond the niche. An inward displacement at the same contact may cut away only points already lost to the niche. The next proof makes the one-sided contributions precise by comparing both variations with the quadratic scaling of area.
\begin{theorem}[No marginal contact and a balance identity]\label{o:thm:C-Lz}
$L_z=0$ and $L_e=2M$.
\end{theorem}
\begin{proof}
For $d$ near $1$ let $K(d)=\{z_2\ge0\}\cap\bigcap_{\psi\in J}\{z\cdot u_\psi\le h_K(\psi)+d-1\}$ (all outer walls moved out by $d-1$, the floor kept), and $V(d)=|K(d)\setminus\N|$ with the niche of $K$ \emph{kept fixed}.

\emph{Comparison with dilation.}
At every time the two displaced outer walls and the original inner walls form a hallway of width $d$. Every point of $K(d)\setminus\N$ lies in all these hallways and has height between zero and $d$. Scaling by $1/d$ therefore gives a member of $\SI$. Hence
\[
 V(d)\le d^2M,\qquad V(1)=M .
\]
\emph{The speed of the boundary.}
Fix $o\in\operatorname{int}K$. Write $D=\{u_\psi:\psi\in J\}\cup\{-e_2\}$ and let $w$ be one on the moving normals and zero at $-e_2$. In direction $e=u_\phi$ the radius of $K(d)$ from $o$ is
\[
 r_d(e)=\min_{\substack{m\in D\\ m\cdot e>0}}
 \frac{h_K(m)-o\cdot m+(d-1)w(m)}{m\cdot e},
\]
where $h_K(m)$ denotes support in the vector direction $m$. For $d$ close to one, the bodies contain a common ball about $o$ and lie in a common bounded box, by the floor, the top and the two walls at $\theta/2$. Thus $m\cdot e$ is bounded away from zero at all minimizers. In particular the radii are uniformly Lipschitz in $d$.

Write $r=r_1(e)$ and $p=o+re$. At a point with unique outer normal $n$ every minimizing normal tends to $n$ as $d\to1$, by compactness. The weight $w$ is continuous on $D$, since $-e_2$ is an isolated point of $D$. Testing the minimum at $d$ and at $1$ with each other's minimizers gives
\[
 \left.\partial_d r_d(e)\right|_{d=1}=\frac{w(n)}{e\cdot n},
 \qquad d\mathcal H^1(p)=\frac{r}{e\cdot n}\,d\phi .
\]
The second identity follows by projecting the tangent of the radial graph onto $e^\perp$. Both hold almost everywhere. The map $\phi\mapsto p$ is bi-Lipschitz, since $e\cdot n$ is bounded away from zero, so null sets of directions and null sets of $\partial K$ correspond.

\emph{Dominated convergence.} In polar coordinates about $o$, for $d\ne1$,
\[
 \frac{V(d)-V(1)}{d-1}=\int_0^{2\pi}k_d(\phi)\dd\phi,\qquad
 k_d(\phi)=\frac1{d-1}\int_{r_1(e)}^{r_d(e)}\mathbf 1_{\R^2\setminus\N}(o+\rho e)\,\rho\dd\rho ,
\]
with the inner integral taken with orientation, so that it is negative when $r_d<r_1$. The radii are bounded and uniformly Lipschitz in $d$, so $|k_d|$ is bounded uniformly in $d$ and $\phi$. Dominated convergence therefore applies to both one-sided limits at $d=1$. For almost every $\phi$ the point $p$ has a unique outer normal and the derivative formula holds, and one of three cases occurs.
\begin{itemize}[nosep]
\item If $p\notin\cl\N$, the indicator is one near $p$, and $k_d(\phi)\to r\,w(n)/(e\cdot n)$ from both sides.
\item If $p\in\N$, the indicator is zero near $p$, and $k_d(\phi)\to0$.
\item If $p\in\cl\N\setminus\N$, the limit as $d\downarrow1$ sees only points $p+\varepsilon e$ with $\varepsilon>0$, and the limit as $d\uparrow1$ only points with $\varepsilon<0$. It remains to determine which of these sides lies outside $\N$.
\end{itemize}
By the second identity, integrating $r\,w(n)/(e\cdot n)$ over a set of directions gives the integral of $w$ over the corresponding set of boundary points with respect to $\Hm$.

\emph{Which side survives?}
Away from $\cl\N$ both sides survive, and in $\N$ neither does. Take a marginal point as in \Cref{o:lem:C-marginal}. All active parameters are interior since $p_2>0$. Fix a direction $v$ with $n\cdot v>0$. If $p+\varepsilon v\in W(u_\varepsilon)$ along a sequence $\varepsilon\downarrow0$, take a subsequence with $u_\varepsilon\to u$. Then $u$ is active and $p=q(u)$. At $u$ the two functions $A_p,B_p$ vanish with nonzero derivatives of opposite signs. Thus near $u$,
\[
 \max(A_p(t),B_p(t))\ge c_0|t-u|
\]
for some $c_0>0$. Membership in the wedge gives $|u_\varepsilon-u|=O(\varepsilon)$. By tangency $n\cdot(q(u_\varepsilon)-p)=o(\varepsilon)$. But $n$ remains a positive combination of the two wall normals at $u_\varepsilon$, so the wedge lies strictly below its apex in direction $n$. This contradicts $n\cdot v>0$.

If $n\cdot v<0$, fix any active $u$. The line $v-\lambda q'(u)$ meets the open cone $W(u)-q(u)$, since the line is parallel to $n^\perp$ and the cone contains vectors at every strictly negative $n$-level. Choose such a $\lambda$. Differentiability of $q$ and continuity of the wall normals give $p+\varepsilon v\in W(u+\lambda\varepsilon)$ for all sufficiently small $\varepsilon>0$.

Taking $v=e$ and $v=-e$ shows that only the outer side survives at marginal points. The floor has speed zero, so
\[
 V'_-(1)=L_e,\qquad V'_+(1)=L_e+L_z .
\]

Since $g(d)=d^2M-V(d)\ge0$ and $g(1)=0$, $g'_+(1)\ge0\ge g'_-(1)$, i.e.\ $L_e+L_z\le2M\le L_e$. So $L_z=0$ and $L_e=2M$.
\end{proof}
Thus the perimeter exposed above the floor is twice the area. To show that almost all of the boundary above the floor is exposed we must still exclude faces that enter the \emph{open} niche.

\subsection{Separating and moving two pieces}
When a wedge crosses a supporting face between its two surviving ends, the face supplies a common supporting line for two pieces of the generating set. We will slide one piece upward. The direction of the slide must keep all the hallway positions feasible, including those far from the separating position.

To detect the gain at fixed area, write $J_v(S)=\int_S z_2\dd z$. Let $\theta/2\in\Theta\subseteq[0,\theta]$ and let $S\in\mathcal S(\Theta)$ be nonempty with interval projection. At $u\in\Theta$ put $q=q_S(u)$, $A(z)=(z-q)\cdot\ua(u)$, $B(z)=(z-q)\cdot\ub(u)$, $R=S\cap\{A\ge0\}$ and $L=S\cap\{B\ge0\}$. We say that $S$ admits a \emph{separation} if for some such $u$ the two nonempty pieces have a common supporting line, that is, $h_R(\nu)=h_L(\nu)=h_S(\nu)$, with
\begin{equation}\label{o:eq:C-18}
0<\nu<\tfrac\pi2,\qquad\alpha(u)<\nu<\beta(u),\qquad h_S(\nu)<q\cdot u_\nu .
\end{equation}

\begin{lemma}[Horizontal overlap]\label{o:lem:C-overlap}
Let $\frac\pi2<\theta\le\theta_c$. Under \eqref{o:eq:C-18}, $R$ and $L$ are disjoint, $S=R\cup L$, $B<0$ on $R$, $A<0$ on $L$, $R$ lies below the height $q_2$, and
\[ \max_Lz_1-\min_Rz_1<\tau^{-1} . \]
\end{lemma}
\begin{proof}
Write $u_\nu=\lambda\ua(u)+\mu\ub(u)$ with $\lambda,\mu>0$. Every $z\in S$ satisfies
\[
 \lambda A(z)+\mu B(z)=(z-q)\cdot u_\nu\le h_S(\nu)-q\cdot u_\nu<0 .
\]
Thus $A,B$ cannot both be nonnegative. Since $S$ avoids $W_S(u)$, they cannot both be negative either. This proves the disjoint decomposition and the strict inequalities on each piece. Write $a=\theta-u$, so $\ua(u)=(\sin a,\cos a)$, $\ub(u)=(-\sin u,\cos u)$.

Since $\alpha(u)<\nu<\pi/2$, the separating normal is a positive combination of $\ua(u)$ and the upward vertical. Thus $A\ge0$ forces $z_2<q_2$. In particular $q_2>0$ because $R$ contains a point on the outer $\alpha$-wall. Thus $u$ is interior, since at either endpoint a horizontal wall gives $q_2=\max_S z_2-1\le0$. Also every point above $q_2$ lies to the left of $q_1$, since both coordinates of the separating normal are positive.

Below $q_2$ the two inner walls give
\[
 z_1\ge q_1+(q_2-z_2)\cot a\quad(z\in R),\qquad
 z_1\le q_1-(q_2-z_2)\cot u\quad(z\in L).
\]
If both $a,u$ are at most $\pi/2$, these inequalities separate the projections at $q_1$. At most one angle can exceed $\pi/2$. Write $m=\max(a,u)$, $n=\min(a,u)$. The overlap is at most $q_2(-\cot m)_+$, so suppose $m>\pi/2$.

We bound $q_2$ using the outer walls at time $\theta/2$. Put $x=\tau^{-1}$ and $e=\csc(\theta/2)$. For any $z,z'\in S$,
\[
 z_1-z'_1+x(z_2+z'_2)\le d_\theta=2e+2x .
\]
Indeed the two supporting walls meet the floor at distance at most $d_\theta$ by the projection argument in \Cref{o:lem:C-bounded}(a). Each wall moves inward by $x$ per unit of height. Use the outer contacts $A(z^\alpha)=B(z^\beta)=1$ for $z,z'$, respectively. Their horizontal separation is
\[
 \csc a+\csc u+(q_2-z^\alpha_2)\cot a+(q_2-z^\beta_2)\cot u .
\]
The height coefficients after adding $x(z^\alpha_2+z^\beta_2)$ are $x-\cot m>0$ and $x-\cot n<0$ in the order of the two angles. Minimizing over the heights in $[0,1]$ gives
\[
 d_\theta\ge \csc m+\tan(n/2)+x+q_2(\cot m+\cot n).
\]
Since $\cot m+\cot n=s/(\sin m\sin n)$, it follows that
\[
 s q_2(-\cot m)\le\sin n\,\sin(m-\pi/2)(2e+x-1)
 \le\frac{1-s}2(2e+x-1).
\]
The last product of sines is largest when its two arguments are equal, as their sum is $\theta-\pi/2$. The comparison with $sx=1+\cos\theta$ now depends only on $s$. Indeed $2e\le 2+x^2$ and $s=2x/(1+x^2)$ give
\[
 \frac{1-s}2(2e+x-1)
 \le\frac{1+x^2}2(1-s)(1+s/2)
 <\frac{1+x^2}2\,s^2=sx .
\]
The strict inequality is exactly $s>2/3$, by \eqref{eq:three-structural-bracket}.
\end{proof}

If the normal $\nu$ is close to vertical, we can slide $R$ along the common supporting line. Otherwise we use the tangent at the nearest end of the interval $[\pi/2-\gamma,\pi/2+\gamma]$. Beyond this interval the overlap estimate alone keeps the two pieces within one unit in every direction in which the slide could increase their separation.

\begin{lemma}[Translation]\label{o:lem:C-translate}
Under the hypotheses of \Cref{o:lem:C-overlap}, put $\gamma=\pi-\theta$ and $\nu_0=\max(\nu,\pi/2-\gamma)$. For all sufficiently small $\varepsilon>0$,
\[
 S_\varepsilon=L\cup(R+\varepsilon v_{\nu_0})\in\mathcal S(\Theta),\quad
 |S_\varepsilon|=|S|,\quad
 J_v(S_\varepsilon)=J_v(S)+\varepsilon|R|\cos\nu_0 .
\]

\end{lemma}
\begin{proof}
The pieces are disjoint compact sets by \Cref{o:lem:C-overlap}, so they stay disjoint and the two integral identities follow. We check that every strip alternative in \eqref{o:eq:C-strips} persists with one choice of $\varepsilon$ for all normals. The displacement in direction $u_\psi$ is $\varepsilon\sin(\psi-\nu_0)$ on $R$ and zero on $L$.

\emph{Directions far from the vertical.}
Put $\zeta=|\psi-\pi/2|$. For $\gamma\le\zeta\le\theta$, the only projections of differences that can increase are $(l-r)\cdot u_\psi$ for a right-facing normal and $(r-l)\cdot u_\psi$ for a left-facing normal, where $r\in R$, $l\in L$. Indeed $\theta-\pi/2\le\nu_0<\pi/2$. By \Cref{o:lem:C-overlap} these projections are strictly below
\[
 \tau^{-1}\sin\zeta+|\cos\zeta|\le1 ,
\]
since $\tau^{-1}=\tan(\gamma/2)$ and $\min(\zeta,\pi-\zeta)\ge\gamma$. The strict margin is uniform by compactness.

\emph{Directions near the vertical.}
For $|\psi-\pi/2|\le\gamma$, the common tangent determines which piece supplies the support. In fact, for some $c_0>0$,
\begin{equation}\label{eq:split-margin}
 \begin{cases}
 h_R(\psi)-h_L(\psi)\ge c_0(\nu-\psi)&(\psi<\nu),\\
 h_L(\psi)-h_R(\psi)\ge c_0(\psi-\nu)&(\psi>\nu).
 \end{cases}
\end{equation}
To see the first bound, fix a point $x_R\in R$ on the common tangent, and put $m=-B(x_R)>0$ and $X=\nu-\beta(u)+\pi$. Then $X<\pi$, since the angular range from the direction $-\ub(u)=u_{\beta(u)-\pi}$ to $u_\nu$ is less than a half-turn. For every $l\in L$ we have $(x_R-l)\cdot u_\nu\ge0$, because $x_R$ is on the common supporting line, and $(x_R-l)\cdot(-\ub(u))=B(l)-B(x_R)\ge m$, because $B\ge0$ on $L$. For $\beta(u)-\pi\le\psi\le\nu$ write
\[
 u_\psi=a\,u_\nu+b\,(-\ub(u)),\qquad a\ge0,\qquad b=\frac{\sin(\nu-\psi)}{\sin X}\ge\frac{\nu-\psi}X ,
\]
where the last inequality holds because $\sin y/y$ decreases on $(0,\pi)$. Hence $(x_R-l)\cdot u_\psi\ge bm$ for every $l\in L$, and $h_R(\psi)-h_L(\psi)\ge(m/X)(\nu-\psi)$. For the other bound use a point $x_L\in L$ on the common tangent and the separator $-\ua(u)$, with $m'=-A(x_L)>0$. Then $c_0=\min(m/X,m'/X')$ works, where $X'$ is the corresponding angular range. These decompositions cover the stated interval because
\[
 \beta(u)-\pi<\pi/2-\gamma,\qquad \pi+\alpha(u)>\pi/2+\gamma .
\]

Thus a small translation cannot change which piece supplies the support. Indeed $\nu_0$ is the projection of $\nu$ onto this angular interval, so $|\sin(\psi-\nu_0)|\le|\psi-\nu|$. For $\psi<\nu$ the supporting piece $R$ moves inward, and for $\psi>\nu$ it moves toward the support of $L$. In either case \eqref{eq:split-margin} prevents a switch for $\varepsilon<c_0$. The support minus the projection of any point can therefore only decrease. At a tie in this interval $\nu=\nu_0$ and the displacement is tangent. In particular the top stays fixed, and the displacement is upward, so $S_\varepsilon\subset P$. This proves feasibility even for $\Theta=[0,\theta]$.

\end{proof}

\subsection{Generating sets and separation}\label{sec:generating-sets}
Let $K$ be a maximizing cap. By \Cref{un:prop:penal} the hypotheses of \Cref{o:thm:C-law} hold. Suppose $S\subseteq K\setminus\N(K)$ is compact with interval projection and $h_S=h_K$ on $J$. We call such a set a \emph{generating set} of $K$. Then $S\in\SI$, $\max_S z_2=1$ and every supporting face with normal in $J$ meets $S$. Thus $K$ is tight. Both endpoints of each face with normal interior to $J$ belong to $S$, since contacts from either side converge to the respective endpoints by \Cref{z:lem:vertexlim}. At the ends of $J$ we have the corresponding one-sided assertion.

\begin{lemma}[A face crossing the niche separates the generating set]\label{un:prop:split}
If $\face_K(\alpha(t))$ with $0<t<\theta$ meets $W(u)$, then the two closed sets $R,L$ defined above at $u$ separate $S$ and have a common supporting line satisfying \eqref{o:eq:C-18}. The reflected statement holds for $\beta$.
\end{lemma}
\begin{proof}
Let $z^*$ be a point of the face in $W(u)$. Its ends $c^\pm$ belong to $S$ and avoid the wedge. Thus the two affine functions $A,B$ must have strictly opposite slopes along the face, one cutting off each end. These slopes are $\sin(u-t)$ and $\sin(\theta+u-t)$. The possibility $u>t$ would require $u-t>\pi-\theta$, but then $B<0$ on the whole face by \Cref{o:lem:C-partial}(b). Hence $0<u<t$, and \Cref{o:lem:C-partial}(a) gives $t>\theta/2$. Here $A$ decreases and $B$ increases, so $c^-\in R$ and $c^+\in L$.

The face normal $\nu=\alpha(t)$ belongs to $(0,\pi/2)$ and lies strictly between $\alpha(u)$ and $\beta(u)$. Write $u_\nu=\lambda\ua(u)+\mu\ub(u)$ with $\lambda,\mu>0$. Since $z^*$ lies on the common supporting line, every $z\in S$ satisfies
\[
 \lambda A(z)+\mu B(z)\le\lambda A(z^*)+\mu B(z^*)<0 .
\]
This gives \eqref{o:eq:C-18} and makes $R,L$ disjoint. They cover $S$ since $S$ avoids $W(u)$.
\end{proof}

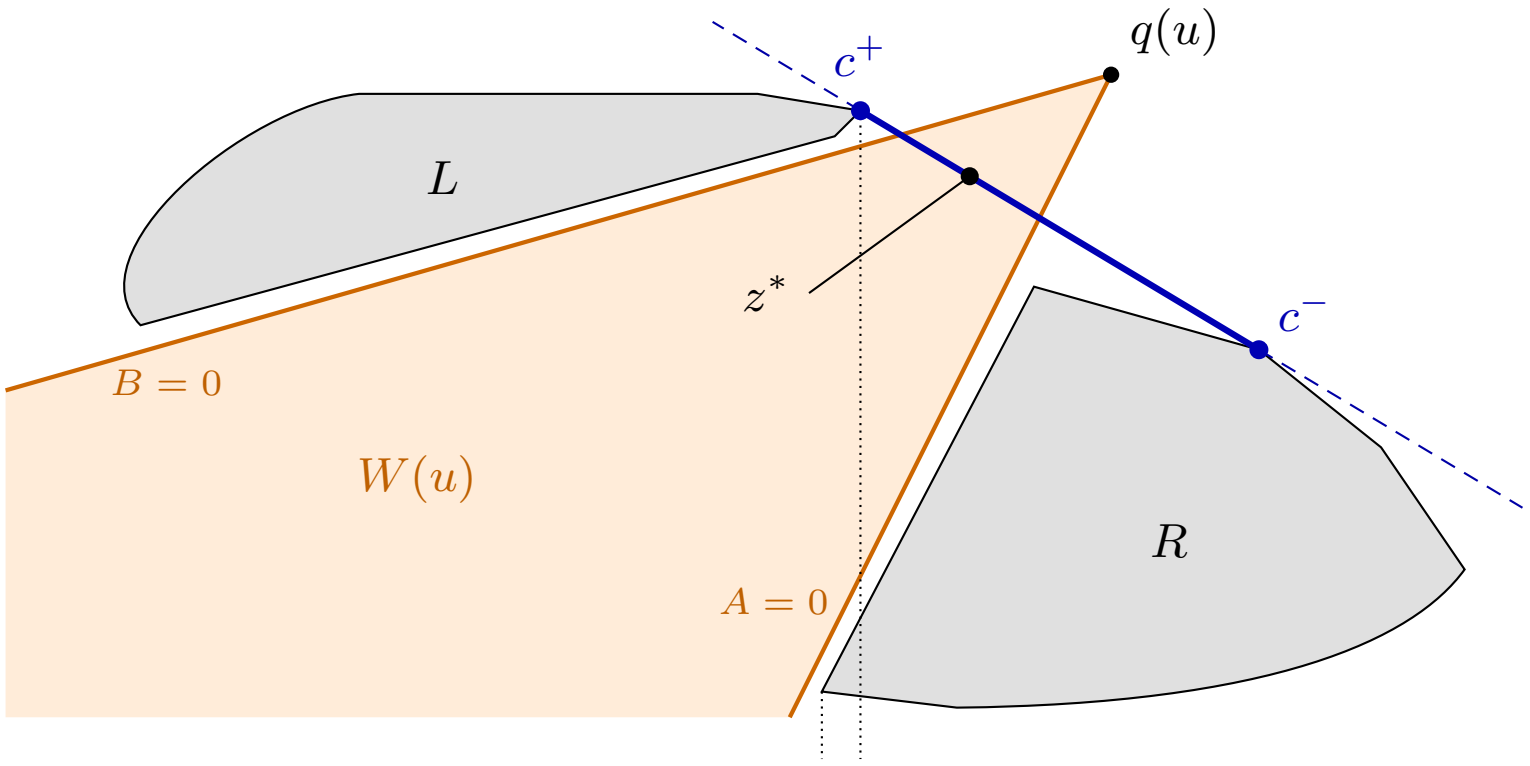
\begin{figure}[t]
\centering
\begin{tikzpicture}[scale=4.25,font=\small]
\coordinate (q) at (0,1);
\coordinate (cm) at (.23,.572);
\coordinate (cp) at (-.39,.944);
\coordinate (z) at (-.22,.842);
\fill[orange!15] (q)--(-1.72,.508571)--(-1.72,0)--(-.5,0)--cycle;
\draw[orange!80!black,thick] (-1.72,.508571)--(q)--(-.5,0);
\filldraw[fill=black!12,draw=black] (cp)--(-.43,.904)--(-1.51,.61)
 .. controls (-1.62,.72) and (-1.35,.95) .. (-1.17,.97)
 --(-.55,.97)--cycle;
\filldraw[fill=black!12,draw=black] (cm)--(-.12,.67)--(-.45,.04)
 --(-.24,.015) .. controls (.25,.02) and (.47,.12) .. (.55,.23)
 --(.42,.42)--cycle;
\draw[densely dotted] (-.45,.04)--(-.45,-.065) (-.39,.944)--(-.39,-.065);
\draw[blue!70!black,very thick] (cp)--(cm);
\draw[blue!65!black,densely dashed] (cp)--(-.62,1.082) (cm)--(.64,.326);
\fill (q) circle (.36pt) node[above right] {$q(u)$};
\fill[blue!70!black] (cp) circle (.42pt) node[above=3pt] {$c^+$};
\fill[blue!70!black] (cm) circle (.42pt) node[above right] {$c^-$};
\fill (z) circle (.4pt);
\draw[thin] (z)--(-.47,.66) node[left] {$z^*$};
\node at (-1.04,.84) {$L$};
\node at (.09,.275) {$R$};
\node[orange!75!black] at (-1.08,.37) {$W(u)$};
\node[orange!75!black,below] at (-1.47,.57) {\scriptsize $B=0$};
\node[orange!75!black,left] at (-.41,.18) {\scriptsize $A=0$};
\end{tikzpicture}
\caption{A supporting face crosses the open wedge at $z^*$ (\Cref{un:prop:split}). Both pieces lie below the blue line and touch it at opposite ends of the face. The dotted verticals mark their small horizontal overlap. Only the local separating geometry is shown.}\label{un:fig:split}
\end{figure}

\begin{proposition}[No interior atoms]\label{o:prop:C-noatoms}
If neither $S$ nor its reflection in a vertical line admits the separation \eqref{o:eq:C-18}, no face $\face_K(\alpha(t))$ or $\face_K(\beta(t))$ with $0<t<\theta$ meets $\N(K)$, and all are singletons. Moreover $\Hm(\Gamma^\circ_K\cap\cl\N(K))=0$ and \Cref{o:thm:C-xn}(a) applies.
\end{proposition}
\begin{proof}
A face meeting an open wedge would give exactly the excluded separation by \Cref{un:prop:split}. Thus $\Gamma^\circ_K$ avoids the open niche. Except for the two floor vertices its contact with the closed niche is marginal, so it has length zero by \Cref{o:thm:C-Lz}. Now \Cref{o:thm:C-xn}(a) gives all the assertions.
\end{proof}

\section{No end atoms}\label{o:sec:C-end}
Continue under the hypotheses of \Cref{o:prop:C-noatoms}, excluding separation in both orientations. Write $S_K=K\setminus\N(K)$, so $|S_K|=\muI$. We know the refined law and \eqref{eq:inactive-radius} on the open interval, and $\ell_{\rm bot}>1/s$. The two endpoints pose a different problem. At an interior normal, contacts from both sides force both ends of the face to survive. At $\alpha(0)$ only the upper end is forced to survive. The entire face below it could be hidden in the niche.

We will use this possible loss on the floor to bound the length of the top edge. The bound forces the inner wall to travel farther than the refined law permits. This argument uses only the interior law, before the endpoint values of the arms are known.

The argument has three steps. Suppose the end face $[V_R,p]$ has positive length. Its upper end $p$ survives, yet it lies in the closed niche. \Cref{o:prop:C-endatom} finds the wedge that touches $p$, at a time $u>\pi/2$, together with a contact $r$ at unit distance from $p$ and the information that the rest of the face is hidden. \Cref{o:lem:C-top} shows that the top edge is no longer than the part of the floor that survives. Finally, \Cref{o:thm:C-endall} follows the inner wall point $c_\alpha(t)-\ua(t)$ from $p$ at time $u$ to the point below $T_R$ at time $\theta$. The two floor widths force it to travel far to the left, while the refined law limits how far it can travel. These two requirements are incompatible.

\begin{lemma}[Corner height from interval projection]\label{o:lem:C-topline}
We have $q_2\le1$ on $[0,\theta]$.
\end{lemma}
\begin{proof}
\Cref{o:lem:C-cornerheight} gives the bound on $[\theta-\pi/2,\pi/2]$. Corollary~\ref{o:B:cor:q2} extends it to the ends without any regularity assumption there.
\end{proof}

\subsection{The unit chord at a hidden face}
\begin{proposition}[A unit chord]\label{o:prop:C-endatom}
Let $\face_K(\alpha(0))=[V_R,p]$, $h=p_2$, $d(t)=a(t)-p\cdot\ua(t)\ge0$, and suppose $h>0$. Then there is $u$ with
\[ \tfrac\pi2<u<\theta,\qquad \face_K(\alpha(u))=\{p+\ua(u)\},\qquad [V_R,p)\subset W(u),\qquad d(u)=1=\max_{[0,\theta]}d . \]
In particular $h\le1-\cos(\theta-u)$.
\end{proposition}
\begin{proof}
The upper end $p$ belongs to $S$ by the limiting contact property. It therefore avoids $\N(K)$, but \Cref{o:prop:C-atomsN} puts it in $\cl\N(K)$. We first locate a wedge touching $p$. Since $A_p(t)=1-d(t)$, any active parameter $u$ must have $d(u)\ge1$.

For $0\le t\le\gamma$, \Cref{o:lem:C-partial}(a) at the end face gives
\[
 d(t)\le(1-h)\sin t/s\le1-h .
\]
For $\gamma\le t\le\theta$, part (b) gives $B_p(t)<0$. Now $p$ can avoid the wedge only if $d(t)\le1$. Since $d(\theta)=1-h$, every active parameter lies in $(\gamma,\theta)$ and maximizes $d$ with value one.

At this maximum the left derivative is nonnegative and the right derivative nonpositive. They are the minimum and maximum tangential coordinates of the supporting face relative to $p$. Both must therefore vanish. The face consists of the single point $r=p+\ua(u)$, giving the unit chord.

Testing $r$ against the support at $p$ gives $\cos u=\ua(u)\cdot\ua(0)\le0$. Equality would put $r=p+\va(0)$ beyond the upper end of the same face. Thus $u>\pi/2$. Along the face in direction $\va(0)$ the function $A_\cdot(u)$ has slope $\sin u>0$ and vanishes at $p$, while $B_\cdot(u)<0$ throughout by \Cref{o:lem:C-partial}(b). Hence $[V_R,p)\subset W(u)$. Finally $r_2=h+\cos(\theta-u)\le1$.
\end{proof}

\subsection{Comparing the floor and the top edge}
Let $[T_L,T_R]$ be the top edge and $\ell_{\rm top}=T_{R,1}-T_{L,1}$. To compare it with the surviving floor, we raise the strip by $\varepsilon$ and add a layer along the top. We must check that the new wedges cost only $o(\varepsilon)$ beyond the discarded bottom layer.

\begin{lemma}[The top edge is not longer than the surviving floor]\label{o:lem:C-top}
$\ell_{\rm top}\le\Hm(S_K\cap\{z_2=0\})$.
\end{lemma}
\begin{proof}
Assume $\ell_{\rm top}>0$ and fix $0<\eta<\ell_{\rm top}/2$. Put
\[
 D_\varepsilon=[T_{L,1}+\eta,T_{R,1}-\eta]\times[1,1+\varepsilon].
\]
Use the supporting hallways of $S_K\cup D_\varepsilon$. Keep the points of this union above or on the line $z_2=\varepsilon$ that survive every new wedge. The resulting compact set translates down into $\SI$, so its area cannot exceed $|S_K|$.

\emph{Where the wedges change.}
Since $K$ is tight, $S_K$ has the same supports on $J$ as $K$. Comparing the rectangle with $T_L$, the $\beta$-support can increase only if $\varepsilon\cos t>\eta\sin t$, hence only within $O_\eta(\varepsilon)$ of zero. The increase is at most $\varepsilon$. The $\alpha$-support changes only near $\theta$ by reflection. The changed corners therefore have height $O_\eta(\varepsilon)$, since the old path is Lipschitz with both ends on the floor. All other corners have height at most one by \Cref{o:lem:C-topline}. Thus the entire rectangle survives.

\emph{Old points near the floor.}
Consider the change near time zero. For $x\le T_{L,1}+\eta$ and $y\ge\varepsilon$, the projection of any displacement from $(x,y)$ to the new rectangle on $\ub(t)$ is at most $(1+\varepsilon-y)\cos t\le1$. Thus no old point there loses its $\beta$-alternative.

Fix $x>T_{L,1}+\eta$. If $(x,0)\notin S_K$, compactness excludes losses near the floor on this vertical line for small $\varepsilon$. Otherwise $(T_L-(x,0))\cdot\ub(t)>1$ for small positive $t$, so the floor point must survive by its $\alpha$-alternative. Passing to zero gives
\[
 A_{(x,0)}(0)=s(x-q_1(0))\ge0 .
\]
Except at one abscissa this inequality is strict. By continuity the unchanged $\alpha$-walls then protect every old point on this line near the floor for all sufficiently small $\varepsilon$.

The additional length lost on almost every vertical line is therefore eventually zero, and it is bounded uniformly by $O_\eta(\varepsilon)$. Dominated convergence gives an additional area loss $o(\varepsilon)$, including the reflected contribution near $\theta$. Hence
\[
 \ell_{\rm top}-2\eta
 \le\limsup_{\varepsilon\downarrow0}
 \frac{|S_K\cap\{z_2<\varepsilon\}|}{\varepsilon}
 \le\Hm(S_K\cap\{z_2=0\}).
\]
The last inequality follows from upper semicontinuity of the slice lengths of a compact set. Let $\eta\downarrow0$.
\end{proof}

The same floor geometry controls an end atom and a later excursion of the corner below the floor. A contact at height zero costs $\sec(\delta-t)$ in horizontal distance, and one at height one costs $\tan(t/2)$. Replacing the latter by its tangent at zero gives the following common lower bound.

\begin{lemma}[Floor width from two fixed contacts]\label{lem:floor-envelope}
Let $0<\delta=\theta-\pi/2<\pi/2$, $\sin\delta<\sqrt3-1$, and define
\[
 L(x)=\min_{0\le t\le x}\big\{\sec(x-t)+t/2\big\}\qquad(0\le x\le\delta).
\]
Then $L$ is convex. It agrees with $\sec$ up to $\delta_*$, where $\sec'(\delta_*)=1/2$, and continues along the tangent thereafter. Moreover
\begin{equation}\label{eq:floor-envelope-rise}
 \delta/2<\delta_*,\qquad
 L(\delta)-1>\tfrac34\sin\delta\,(\sec\delta-1).
\end{equation}
\end{lemma}
\begin{proof}
In the minimum one pays the smaller of the increasing marginal cost $\sec' x$ and the constant cost $1/2$. Thus the minimizing $t$ is $(x-\delta_*)^+$, giving the stated graph. Write $s=\cos\delta>2/3$ and $y=\delta/2$. Since $\sin\delta_*=\sqrt2-1$ and $\sin^2y=(1-s)/2<1/6<\sin^2\delta_*$, the tangent at $y$ is common to both graphs. Hence
\[
 L(\delta)-1\ge\sec y-1+y\sec' y
 \ge\tfrac12\sin^2y+\tan^2y
 =(\sec\delta-1)\left(\frac s4+\frac{s}{1+s}\right).
\]
Here $y\ge\sin y$ and $\sec y-1\ge\sin^2y/2$. The last factor exceeds $3\sin\delta/4$ since $s>2/3$ and $\sin\delta<3/4$.
\end{proof}

\subsection{How far the inner wall can move}
\begin{theorem}[No end atoms]\label{o:thm:C-endall}
For $\frac\pi2<\theta\le\theta_c$, $K$ has no atom at $\alpha(0)$ or at $\beta(\theta)$.
\end{theorem}
\begin{proof}
Suppose $[V_R,p]$ is an $\alpha(0)$-atom. Take the unit chord from $p$ to $r=p+\ua(u)$ of \Cref{o:prop:C-endatom}. Put
\[
 x_0=u-\pi/2,\qquad \delta=\theta-\pi/2,\qquad
 B=\sin\delta=|c|,\qquad D=\sec\delta=1/s .
\]
Thus $0<x_0<\delta$, $B<\sqrt3-1<3/4$ and $s>2/3$ by \eqref{eq:three-structural-bracket}. In this proof $B$, $D$ and later $A$ are numbers. The wall functions always carry a subscript, as in $A_z(u)$. Consider the inner wall point
\[
 Z(t)=c_\alpha(t)-\ua(t),\qquad Z(u)=p,\qquad
 Z(\theta^-)=T_R-(0,1).
\]
The contact $c_\alpha$ moves from $r$ to $T_R$. Dropping the unit normal from it gives a path from $p$ to the point on the floor directly below $T_R$ (\Cref{fig:end-displacement}). Write $w_p=p_1-T_{L,1}$. The net displacement to the left is $w_p-\ell_{\rm top}$. We first bound it below by comparing both widths to the same convex function $L$. Then we bound all leftward travel from above, even if the arc reverses direction. The key is that the faster of the two possible motions cannot begin until the slower one has brought the contact within reach of the opposite strip.

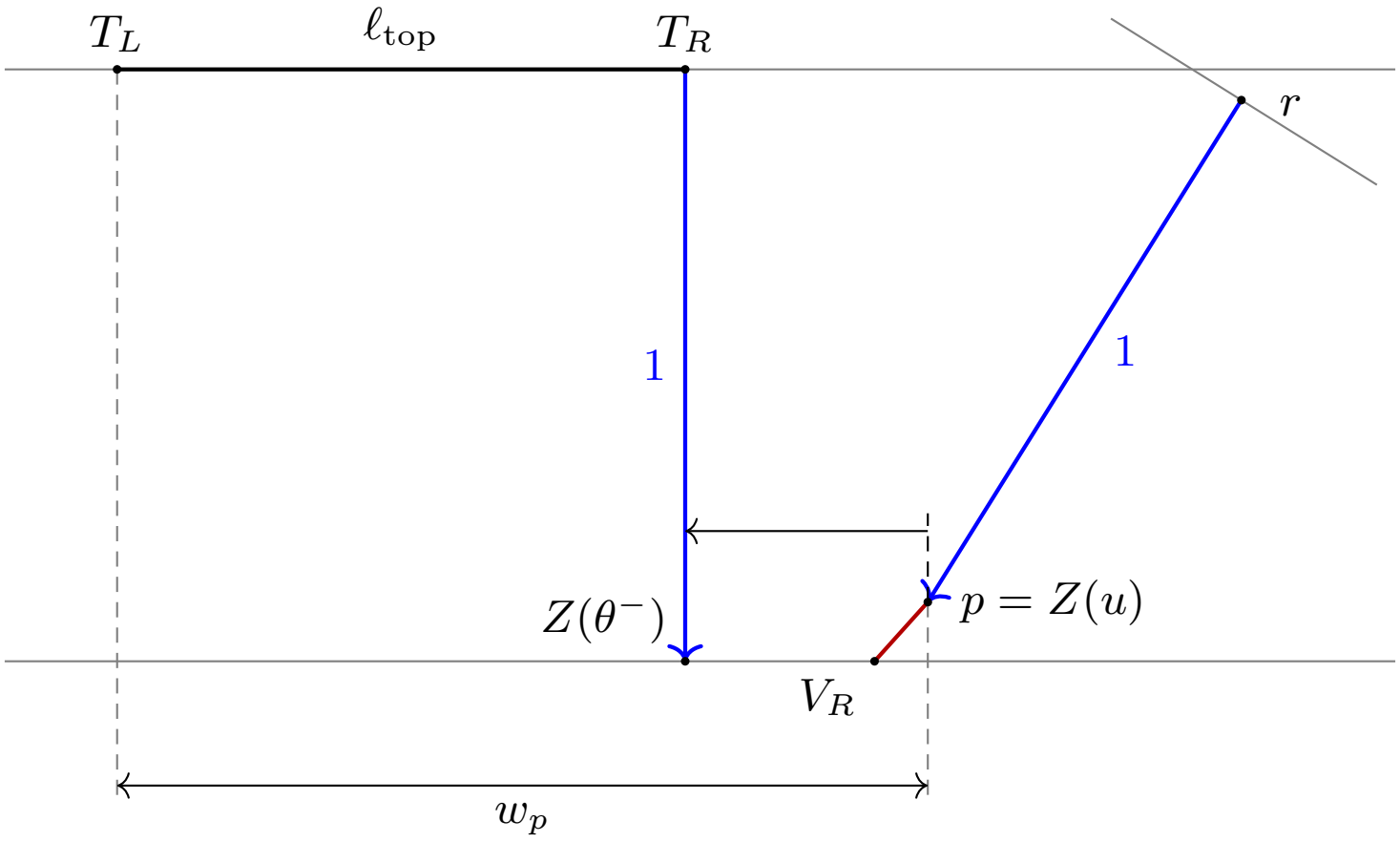
\begin{figure}[tbp]
\centering
\begin{tikzpicture}[x=4.1cm,y=4.1cm,font=\small]
\coordinate (TL) at (-1.37,1);
\coordinate (TR) at (-.41,1);
\coordinate (P) at (0,.1);
\coordinate (R) at ({sin(32)},{.1+cos(32)});
\coordinate (V) at ({-.1*tan(42)},0);
\coordinate (Z) at (-.41,0);
\draw[gray] (-1.56,0)--(.79,0) (-1.56,1)--(.79,1);
\draw[thick] (TL)--node[above] {$\ell_{\rm top}$} (TR);
\draw[thick,red!70!black] (V)--(P);
\draw[gray,densely dashed] (TL)--(-1.37,-.24) (P)--(0,-.24);
\draw[gray] (R)++(148:.26)--++(-32:.53);
\draw[blue,->,thick] (R)--node[midway,right=2pt] {$1$} (P);
\draw[blue,->,thick] (TR)--node[midway,left] {$1$} (Z);
\draw[<->] (-1.37,-.21)--node[below] {$w_p$} (0,-.21);
\draw[densely dashed] (P)--(0,.25);
\draw[<-] (-.41,.22)--(0,.22);
\fill (TL) circle (.85pt) node[above] {$T_L$};
\fill (TR) circle (.85pt) node[above] {$T_R$};
\fill (R) circle (.85pt) node[right=4pt,yshift=-1pt] {$r$};
\fill (V) circle (.85pt) node[below left=0pt] {$V_R$};
\fill (P) circle (.85pt) node[right=3pt] {$p=Z(u)$};
\fill (Z) circle (.85pt) node[above left] {$Z(\theta^-)$};
\end{tikzpicture}
\caption{The proposed end face $[V_R,p]$ in red. The two unit normals (blue) locate the ends of the path $Z$. Its net displacement to the left is $w_p-\ell_{\rm top}$, indicated by the short horizontal arrow. Only the supporting lines and contacts used for this comparison are shown.}
\label{fig:end-displacement}
\end{figure}

\emph{The two floor widths.}
First,
\[
 w_p\ge\min_{0\le t\le\delta}\left\{\sec(\delta-t)+\tan(t/2)\right\}.
\]
Suppose not. The minimum is at most its value $\sec\delta=D$ at $t=0$, so $w_p<D$. The inner walls meet the floor at $R_0(t),L_0(t)$ of \Cref{o:B:prop:topline}, with $R_0-L_0$ of the sign of $q_2$. At zero the limiting difference $V_{R,1}-D-T_{L,1}$ is negative. Thus $q_2<0$ just after zero. By \eqref{eq:inactive-radius} and absolute continuity of both contact arcs in the interior, the contacts stay at $p,T_L$ until $q_2$ returns to zero. But with these contacts and $h=p_2$ we have
\[
 R_0(t)-L_0(t)=w_p+h\cot(\theta-t)-\sec(\delta-t)-\tan(t/2)<0
 \qquad(0<t\le\delta).
\]
Thus $p$ still supports at the horizontal normal $\alpha(\delta)$, contrary to $r_1>p_1$.

For the other width, every point $z$ of the floor edge has $A_z(u)<0$. Indeed the inner $\alpha$-wall passes through $p$, while $z_1\le V_{R,1}\le p_1$, $h>0$ and $\cos(\theta-u)>0$. Thus the surviving floor lies in the $\beta$-strip at $u$, giving $\ell_{\rm top}\le\csc u$ by \Cref{o:lem:C-top}.

We can follow the surviving floor backward while the strips are disjoint. In fact
\[
 \ell_{\rm top}\le\csc v
 \quad\text{if}\quad \pi/2\le v\le u,\quad B\ge\cos v+s\sin v .
\]
For $v\le t\le u$, testing the supports at $r$ and $V_L$ gives
\[
 R_0(t)\ge V_{R,1}-\tan\frac{\theta-t}2,\qquad
 L_0(t)\le V_{L,1}+\csc t .
\]
Here $1-\cos(u-t)\le1-\cos(\theta-t)$. The total reach of the strips from the two ends is at most $D$, since
\[
 s\sin t\sin(\theta-t)\left(D-\csc t-\tan\frac{\theta-t}2\right)
 =(1-\cos(\theta-t))(B-\cos t-s\sin t)\ge0
\]
by monotonicity of $\cos t+s\sin t$. Since $\ell_{\rm bot}>D$, no surviving point can change strips before $v$. This proves the claim.

We can now compare both widths with the same convex function $L$ of \Cref{lem:floor-envelope}. We claim
\begin{equation}\label{eq:floor-tangent}
 w_p\ge L(\delta),\qquad \ell_{\rm top}\le L(x_0).
\end{equation}
The first inequality is the definition of $L$ and $\tan(t/2)\ge t/2$. For the top bound take $v=\pi/2+\min(x_0,\delta_*)$. At $v=u$ use the strip at $u$. Otherwise the floor test applies because
\[
 \cos v+s\sin v\le-\sin\delta_*+\cos^2\delta_*=\sin\delta_*<B .
\]

Thus $w_p-\ell_{\rm top}$ is at least the rise of $L$ over $[x_0,\delta]$. To get a contradiction we must show that the moving wall cannot cover this distance.

\emph{Displacement of the inner wall.}
Write $t=\pi/2+x$ and measure only the leftward motion of $Z$,
\[
 X(x)=\int_{x_0}^x(\ra(\pi/2+y)-1)^+\cos(\delta-y)\dd y .
\]
Since $Z'=(\ra-1)\va$, we have $w_p-\ell_{\rm top}\le X(\delta)$. We need only consider times with $\ra>1$. Then $0\le q_2\le1$ a.e.\ by \eqref{eq:inactive-radius} and \Cref{o:lem:C-topline}. By the refined law $F\ne0$ there. The identity $q_2=c_{\beta,2}-\cos t+sG\sin t$ and $0\le c_{\beta,2}\le1$ give
\[
 \begin{array}{lll}
 F>0:&\ra\le G\le D\cot(t/2)=D(\sec x-\tan x),\\
 F<0:&\ra\le-G\le D\tan(t/2)=D(\sec x+\tan x).
 \end{array}
\]
The first bound decreases to one and then gives no further leftward travel. The second increases, but can apply only once the point directly below $Z$ on the floor lies to the left of the inner $\beta$-wall. We will compare the two speeds with the motion of that wall.

To bound the contribution from $F>0$, let $\lambda$ be the angle where $D(\sec\lambda-\tan\lambda)=1$. Then
\[
 \sin\lambda=\frac{B^2}{1+s^2}<B/2,\qquad \lambda<\delta/2 ,
\]
since $B^2+2B<2$ and $\sin\delta=2\sin(\delta/2)\cos(\delta/2)$. The bound $D\cot(\pi/4+x/2)$ is convex, so its excess over one lies below the chord from $D-1$ to zero on $[0,\lambda]$. Also $\cos(\delta-x)\le\cos\lambda$ there. Integrating this triangle bounds the entire contribution from $F>0$ by
\begin{equation}\label{eq:chord-displacement}
 \frac{D-1}2\,\lambda\cos\lambda\,(1-x_0/\lambda)_+^2
 \le A:=\frac{B(D-1)}4(1-x_0/\delta),
\end{equation}
using $\lambda\cos\lambda\le\sin\lambda$.

It remains to count the faster motion. A useful way to measure the distance still separating $Z$ from the opposite strip is to compare the leftward travel $X(x)$ with the width $D-\sec x$ that the strip has yet to gain.

For $F<0$, \eqref{o:eq:C-qc} gives $Z_2=q_2-sF\sin(\theta-t)\ge0$. Testing the opposite support at $V_L$ yields
\[
 0>s^2F=b(t)-Z\cdot\ub(t)-1
 \ge (Z_1-V_{L,1})\sin t-Z_2\cos t-1 .
\]
Equivalently, since $\cos t\le0$,
\[
 p_1-X(x)\le Z_1<L_0(t)+Z_2\cot t\le L_0(t)\le V_{L,1}+\sec x .
\]
Here the first inequality allows for any rightward motion of $Z$. Since $p_1\ge V_{R,1}>V_{L,1}+D$, the faster motion requires $X(x)>D-\sec x$. Let $\nu$ be the first point of equality, which exists since $X(x_0)=0$ and $D-\sec\delta=0$. Only the first contribution is possible up to $\nu$, hence $D-\sec\nu=X(\nu)\le A$.

At the first possible switch the strip has at most $A$ of width still to gain. We show that during this last part the faster motion covers at most twice that gain. Put $Q=\sec x$, $Y=\tan x$. If $D$ were $Q$, the excess speed would be $Q(Q+Y)-1=Y(Q+Y)$. This leaves $Y(Q-Y)$ of the allowance $2\sec' x=2QY$ to cover $(D-Q)(Q+Y)$. Since $(Q-Y)(Q+Y)=1$, it suffices to check $(D-Q)(Q+Y)^2\le Y$.

For $\nu\le x\le\delta$ we have
\[
 D-Q\le A\le B(D-1)/4,\qquad
 \frac{D-Q}{Y}(Q+Y)^2
 \le\frac{B}{4-B}\tan(x/2)\frac{1+B}{1-B}<1 .
\]
Indeed $D-Q\le B(D-1)/4$ gives $(4-B)(D-Q)\le B(Q-1)$. Now use $(Q-1)/Y=\tan(x/2)\le B/(1+s)<1/2$ and $(Q+Y)^2\le(1+B)/(1-B)$ with $B<3/4$. Consequently
\[
 D(Q+Y)-1=Y(Q+Y)+(D-Q)(Q+Y)
 \le Y(Q+Y)+Y(Q-Y)=2\sec' x .
\]
The contribution from $F<0$ is therefore at most $2(D-\sec\nu)\le2A$. Together the two signs give $X(\delta)\le3A$.

\emph{The floor requires more.}
By convexity of $L$, \eqref{eq:floor-tangent} gives
\[
 w_p-\ell_{\rm top}\ge (1-x_0/\delta)\big(L(\delta)-1\big).
\]
By \eqref{eq:floor-envelope-rise} the right side exceeds $3A$, a contradiction. Reflection excludes $\beta(\theta)$ as well.
\end{proof}

\begin{corollary}[Regularity at both ends]\label{o:cor:C-regular}
Under the hypotheses of this section the following hold.
\begin{enumerate}[label=\textup{(\alph*)},nosep]
\item $K$ satisfies \Xn; it is a tight regular cap, the refined law and \eqref{eq:inactive-radius} hold a.e.\ on $[0,\theta]$, and $F(0)=F(0^+)=G(\theta)=G(\theta^-)=c/s^2$;
\item $V_R,V_L\notin\N(K)$. Equivalently, with $X_\alpha(u)$ the point where the inner $\alpha$-wall at time $u$ meets the floor,
\[ \textup{(F0)}\qquad X_\alpha(u)_1\le V_{R,1}\quad\text{for }u\in(\pi-\theta,\theta), \]
and the mirror statement; in particular $T_{R,1}\le V_{R,1}$ and $T_{L,1}\ge V_{L,1}$.
\end{enumerate}
\end{corollary}
\begin{proof}
(a) By \Cref{o:thm:C-endall} the two end faces are singletons. Adding these two points to $\Gamma^\circ_K$ adds no length, so \Cref{o:prop:C-noatoms} gives \Xn. Now apply \Cref{o:thm:C-xn}(b). In particular the endpoint values in \eqref{o:B:eq:kin} are the one-sided limits of the arms.

(b) Tightness now puts $V_R$ outside the niche. For $u>\pi-\theta$, \Cref{o:lem:C-partial}(b) gives $B_{V_R}(u)<0$. Thus avoidance of $W(u)$ for $\pi-\theta<u<\theta$ is equivalent to
\[
 A_{V_R}(u)=(V_{R,1}-X_\alpha(u)_1)\sin(\theta-u)\ge0 ,
\]
which is (F0). For $0<u\le\pi-\theta$ the first support estimate of \Cref{o:lem:C-partial} at $t=0$ already gives $a(u)-V_R\cdot\ua(u)\le\sin u/s\le1$. Finally $a(\theta)=1$ and $a'(\theta^-)=-T_{R,1}$ give
\[
 X_\alpha(u)_1=\frac{a(u)-1}{\sin(\theta-u)}\longrightarrow T_{R,1}\qquad (u\uparrow\theta).
\]
Reflect for the left endpoint.
\end{proof}

\section{The signs of the two arms}\label{o:sec:C-P0}
The absence of end atoms fixes the starting value $F(0)=c/s^2<0$ and the reflected value $G(\theta)=c/s^2<0$. To remove the endpoint error in \Cref{o:B:thm:defect}, each negative excursion must stay on its own side of the midpoint. We distinguish two assertions. The first is condition (K3) of \Cref{o:B:def:structured}. It is unrelated to hypothesis (P0) of \Cref{o:A:thm:five}.
\begin{itemize}[nosep]
\item[(P0)] there is no $t\in[0,\theta]$ with $F(t)<0$ and $G(t)<0$;
\item[(S)] $G\ge0$ on $[0,\frac\theta2]$ and $F\ge0$ on $[\frac\theta2,\theta]$.
\end{itemize}
Throughout this section $K$ is a regular cap that satisfies the refined law and \eqref{eq:inactive-radius} a.e.\ on $[0,\theta]$, and
\begin{equation}\label{o:eq:C-bv}
F(0)=G(\theta)=\frac c{s^2}=-\bar c,\qquad \bar c:=\frac {|c|}{s^2} .
\end{equation}
These hypotheses follow from Corollary~\ref{o:cor:C-regular}(a). The absence of end atoms matters twice. It fixes the contacts at the ends of the floor and the top edge in Lemma~\ref{o:lem:C-start}, and gives the initial value $\bar c$ for the comparison in Lemma~\ref{o:lem:C-est}. An end atom of length $\sigma_0$ would give $F(0^+)=-\bar c-\sigma_0/s$ instead (Remark~\ref{o:rem:C-Fzero}).

The sign argument compares the incoming height $\bar c$ with the equilibrium $H$ of the two negative parts. Write
\[
 h=|c|,\qquad H=\frac1{2-h},\qquad h_+=\sqrt3-1 .
\]
Then $\bar c=H$ at $h=1/2$, and $\bar c=2H$ at $h=h_+$. The area comparison \eqref{eq:three-structural-bracket} places this problem in $h<h_+$. At this limiting height the excess over equilibrium equals $H$ itself.

Put $U=F^-$ and $V=G^-$. The kinematics \eqref{o:B:eq:kin} read $sF'=1+G-|c|F-\ra$, $sG'=-1-F+|c|G+\rb$.

\begin{lemma}[Corner height]\label{o:lem:C-q2}
For a regular cap and $0\le t\le\theta$,
\[ q_2(t)=\int_0^t\sin r\,(1-\rb(r))\dd r+sG(t)\sin t=\int_t^\theta\sin(\theta-r)\,(1-\ra(r))\dd r+sF(t)\sin(\theta-t), \]
and $q_2'=G\sin(\theta-t)-F\sin t$.
\end{lemma}
\begin{proof}
Take heights in $q=c_\beta-\ub-sG\vb$. The contact $c_\beta$ starts at height one and descends at speed $\rb\sin t$. Hence
\[
 q_2(t)=1-\int_0^t\rb(r)\sin r\dd r-\cos t+sG(t)\sin t .
\]
Combining the two elementary terms gives the first formula. Reflection gives the second, and the vertical component of $q'=G\va+F\vb$ gives the derivative.
\end{proof}

\begin{lemma}[Excursions below the floor]\label{o:lem:C-start}
Every component of $\{q_2<0\}$ adjoins an endpoint. Let $\pi/2<\theta\le\theta_c$ and $\delta=\theta-\pi/2$. A component adjoining $0$ lies in $[0,\delta/2)$ and satisfies $V<1-s$ on its closure. The reflected statement holds at $\theta$ with $U$ in place of $V$. In particular, since $\delta/2<\theta/2$, every point of $[0,\theta/2]$ with $q_2<0$ lies in a component adjoining $0$.
\end{lemma}
\begin{proof}
By \eqref{eq:inactive-radius} the two contacts are fixed on such a component. Write them as $(x_\alpha,y_\alpha)$ and $(x_\beta,y_\beta)$. By Proposition~\ref{o:B:prop:topline} the sign of $q_2$ is the sign of the gap
\[
 R_0-L_0=x_\alpha-x_\beta-D_{y_\alpha}(\theta-t)-D_{y_\beta}(t),
 \qquad D_y(v)=\frac{1-y\cos v}{\sin v}
 =(1-y)\csc v+y\tan(v/2).
\]
Both summands defining $D_y$ are convex, and $D_y$ is strictly convex since $0\le y\le1$. Thus the gap is strictly concave and cannot be negative between two interior zeros. The component cannot occupy the full interval since the second identity in \eqref{o:B:eq:heights} holds.

On a component $(0,r)$ the two heights are $0,1$. Put $w=x_\alpha-x_\beta$. The gap is now $w-b_*(t)$ with
\[
 b_*(t)=\sec(\delta-t)+\tan(t/2),\qquad
 w-\sec\delta=sG(0),\qquad w=b_*(r).
\]
Indeed \Cref{o:B:prop:topline} gives $R_0-L_0=s q_2(t)/(\sin t\sin(\theta-t))$, which tends to $q_2'(0)=sG(0)$. Since $b_*(t)>b_*(r)$ to the left, $b_*'(r)\le0$. Thus $\sec'(\delta-r)\ge1/2$, so the excursion ends by $\delta-\delta_*<\delta/2$ by \Cref{lem:floor-envelope}.

We compare both endpoint losses with $s(1-s)$. At zero, $w\ge L(\delta)$ and the rise in \eqref{eq:floor-envelope-rise} exceeds $h^2(\sec\delta-1)$ since $h<3/4$. Thus
\[
 -sG(0)\le\sec\delta-L(\delta)<(1-h^2)(\sec\delta-1)=s(1-s).
\]
At the return, \Cref{o:lem:C-q2} gives $-sG(r)=\tan(r/2)$. Since $r<\delta_*\le\delta-r$, we have $1+\cos r>1+\cos^2\delta_*$ and $\sin(\delta-r)\ge\sin\delta_*$. Bounding the sine product by its value at an equal split and writing $\sin r=(1+\cos r)\tan(r/2)$ gives
\[
 \begin{aligned}
 1-s=2\sin^2(\delta/2)
 &\ge 2\sin r\sin(\delta-r)\\
 &>2(1+\cos^2\delta_*)\sin\delta_*\,\tan(r/2).
 \end{aligned}
\]
The slope condition $\cos^2\delta_*=2\sin\delta_*$ makes the coefficient $1+3\sin^2\delta_*>3/2$ by \Cref{lem:floor-envelope}. Since $s>2/3$, this proves the same strict bound at the return.
Between the endpoints both densities vanish. Differentiate the third equation of \eqref{o:B:eq:kin} and use the last two equations to eliminate $F'$ and $G'$. With $h=|c|$ and $s^2=1-h^2$ this gives
\[
 (-G)''=\frac{1+h}{s^2}+\frac{1-h^2}{s^2}\,G=\frac1{1-h}+G .
\]
Thus $y=-G-\frac1{1-h}$ satisfies $y''+y=0$ on $[0,r]$. At both endpoints $-G<1-s<\frac1{1-h}$, so $y<0$ there. Hence $y<0$ throughout. Otherwise $y$ would be positive somewhere, since a zero with $y\le0$ nearby is a double zero and forces $y\equiv0$, and then $y$ would have a positive arch of length $\pi$ inside an interval of length $r<\pi$. So $(-G)''=-y>0$, and the convex function $-G$ lies below its endpoint values. This gives $V=G^-<1-s$ on the closure.
\end{proof}

The two negative parts are controlled from opposite ends. We first give a comparison principle for this situation. The constant solution separates two questions. Can either function reach that level in the interior? Below that level, how far can positive values propagate from the ends?

\begin{lemma}[Comparison from opposite ends]\label{o:lem:C-comparison}
Let $0<h<1$ and $H=1/(2-h)$. Suppose $U,V$ are nonnegative absolutely continuous functions on $[0,L]$ satisfying
\begin{equation}\label{o:eq:C-pair}
 U'+hU\le-1+2V\quad\text{on }\{U>0\},\qquad
 -V'+hV\le-1+2U\quad\text{on }\{V>0\}
\end{equation}
almost everywhere. Write $a=\max\{U(0),V(L)\}<H$.
\begin{enumerate}[label=\textup{(\alph*)},nosep]
\item If $L<\pi/4$, then $U,V<H$ throughout.
\item If $U,V<H$ throughout and $2a\le L$, then $U=V=0$ on $[a,L-a]$. On the left half $V\le ha/2$, and on the right half $U\le ha/2$.
\end{enumerate}
\end{lemma}
\begin{proof}
(a) For $a<C<H$ the excesses $A=(U-C)^+$ and $B=(V-C)^+$ satisfy
\[
 A'+hA\le2B,\qquad -B'+hB\le2A .
\]
Here $A(0)=B(L)=0$. The comparison angle in \Cref{lem:quarter-turn} has speed $2-h\sin(2\phi)\le2$ in the first quadrant. A quarter turn takes at least $\pi/4$, so both excesses vanish.

(b) \emph{A comparison principle.} Let $u,w<H$ be nonnegative absolutely continuous functions on $[0,L]$ with $u(0)\ge U(0)$, $w(L)\ge V(L)$ and, almost everywhere on the whole interval,
\begin{equation}\tag{$\ast$}\label{eq:comparison-super}
 u'+hu\ge-1+2w,\qquad -w'+hw\ge-1+2u .
\end{equation}
We show $U\le u$ and $V\le w$. The constant $H$ satisfies both relations with equality, since $hH=-1+2H$. So we measure distances from it: put $P=H-U$, $Q=H-V$, $p=H-u$ and $q=H-w$, all positive. On $\{U>0\}$ the first relation of \eqref{o:eq:C-pair} gives $P'+hP\ge1-2V+hH=2Q$, and \eqref{eq:comparison-super} gives $p'+hp\le2q$. Symmetrically, $-Q'+hQ\ge2P$ on $\{V>0\}$ and $-q'+hq\le2p$.

Let $m$ be the minimum over $[0,L]$ of the two continuous ratios $P/p$ and $Q/q$, and suppose $m<1$. Put $D=P-mp$ and $E=Q-mq$, both nonnegative. On $\{U>0\}$,
\[
 D'+hD\ge2(Q-mq)=2E\ge0 .
\]
At the incoming end $D(0)\ge(1-m)p(0)>0$, and wherever $U=0$ we have $D=H-mp\ge(1-m)H>0$, since $p\le H$. On each component of $\{U>0\}$ the function $e^{hy}D$ is nondecreasing and starts positive, so $D>0$ on $[0,L]$. In the same way $-E'+hE\ge2D\ge0$ on $\{V>0\}$, with $E(L)>0$ and $E>0$ wherever $V=0$, and integration from the right end gives $E>0$ on $[0,L]$. Then both ratios exceed $m$ everywhere, contradicting the choice of $m$. Hence $m\ge1$, that is, $U\le u$ and $V\le w$.

\emph{The comparison pair.} Choose the ratio $w/u=h/2$ to cancel the term $hu$ in the first relation, which makes the comparison linear. On the left half take
\[
 u(y)=(a-y)^+,\qquad w(y)=hu(y)/2 ,
\]
and on the right half the reflection with $u$ and $w$ interchanged. The two pieces meet at zero since $2a\le L$, and $u(0)=w(L)=a$ dominates the incoming values. Where $u>0$ on the left,
\[
 u'+hu=-1+2w,\qquad -w'+hw+1-2u=\tfrac{4-h^2}2(H-u)>0 ,
\]
and where both vanish the relations \eqref{eq:comparison-super} read $0\ge-1$. The right half is symmetric. The comparison principle gives $U\le u$ and $V\le w$, which is (b).
\end{proof}

\begin{lemma}[Separation of the negative parts]\label{o:lem:C-est}
For $\pi/2<\theta\le\theta_c$, put $A=\max\{H,\bar c\}$. Without any hypothesis on the end signs,
\[
 \sup_{[0,\theta/2]}V<\tfrac12,\qquad
 \sup_{[\theta/2,\theta]}U<\tfrac12,\qquad
 F,G\ge0\quad\text{on }[sA,\theta-sA],\qquad sA<\theta/2 .
\]
\end{lemma}
\begin{proof}
Use time $y=t/s$ of total duration $R=\theta/s$. Where $U>0$ the law gives $\ra\le V$ and $U'+hU\le-1+V+\ra$. Reflection gives the other inequality in \eqref{o:eq:C-pair}. On the left half, $q_2\ge0$ gives $V\le\tan(t/2)/s$ by \Cref{o:lem:C-q2}. Below the floor, \Cref{o:lem:C-start} gives $V<1-s$ and \eqref{eq:inactive-radius} gives $\ra=0$ a.e. Thus
\begin{equation}\label{o:eq:C-height-control}
\begin{aligned}
 V&\le\max\{1-s,\tan(sy/2)/s\},\\
 V+\ra&\le C(y):=\max\{1-s,2\tan(sy/2)/s\}\quad\text{where }U>0 .
\end{aligned}
\end{equation}

\emph{Entry below the equilibrium.}
Use $H$ as the unit of time as well as height. Up to time $H$ we have
\begin{equation}\label{o:eq:C-height-line}
 C(y)\le\max\{1-s,y/H\}\qquad(0\le y\le H).
\end{equation}
Indeed $1-H=(1-h)H$, so the unit-circle identity gives
\[
 \sin^2(sH/2)\le(sH/2)^2=(1-H)\frac{(1+h)H}4<1-H .
\]
Thus $\cos(sH/2)>H$ and $2\tan(sy/2)/s\le y/\cos(sH/2)\le y/H$. In particular $V<1/2$ before time $H$ by \eqref{o:eq:C-height-control}.

Put $Y=A-H$. We claim $U(Y)\le H$. For $h\le1/2$ this says simply $U(0)=\bar c\le H$. Otherwise $Y=(2h-1)/(s^2(2-h))<H$ since $\bar c<2H$. While $U\ge H$ and $y\le H$ we have $-U'\ge1+hH-C(y)\ge hH>0$. Thus $U$ cannot cross back above $H$ before time $H$. To lose the initial excess $Y$ by time $Y$, it suffices that the mean of $C$ up to $Y$ be at most $hH$. In units of $H$ the excess over $1-s$ in \eqref{o:eq:C-height-line} is a triangle of base and height $s$. Contracting to $[0,Y/H]$ reduces its mean by at least the same factor, by convexity. Hence
\[
 \frac1Y\int_0^Y C(y)\dd y
 \le 1-s+\frac YH\int_0^1(z-1+s)^+\dd z
 =1-s+\frac{s^2Y}{2H}=\tfrac12+h-s .
\]
The same circle identity bounds the loss from replacing $h$ by $hH$,
\[
 h-hH=s\,\frac{hs}{(1+h)(2-h)}<\frac s4<s-\tfrac12 .
\]
Indeed $2hs\le h^2+s^2=1$, $(1+h)(2-h)=2+h(1-h)>2$ and $s>2/3$. This proves the claim.

\emph{Passage through the middle.}
Follow the height bound until it reaches the equilibrium. Put
\[
 \vartheta_H=\arctan(sH),\qquad y_0=\min\{R/2,2\vartheta_H/s\}.
\]
We have $R/2>A$. Indeed $sH\le1/\sqrt3<\pi/4$ since $(2-h)^2-3s^2=(2h-1)^2$, while $s\bar c=h/s<3h/2<\pi/4+h/2\le\theta/2$. By \eqref{o:eq:C-height-line}, $\tan(sH/2)\le s/2<sH$, so $2\vartheta_H>sH$ and $y_0>H>Y$.
By \eqref{o:eq:C-height-control}, $V<H$ up to $y_0$ with possible equality at $y_0$. Hence $U<H$ on $(Y,y_0]$ by forward integration of \eqref{o:eq:C-pair} relative to the constant solution. Reflection gives the opposite bound at $R-y_0$.

The remaining interval is too short for a quarter turn. In fact $R-2y_0=2(\theta/2-2\vartheta_H)^+/s$. The tangent addition formula with $\tan\vartheta_H=s/(2-h)$ gives
\[
 \tan(\theta/2-2\vartheta_H)=\frac{s}{1-h}\frac{2h-1}{7-2h}.
\]
Here $\theta/2-2\vartheta_H\in(-\pi/2,\pi/2)$. The very condition $\bar c<2H$ says $2h-1<s^2$. Thus
\[
 R-2y_0\le\frac{2(2h-1)^+}{(1-h)(7-2h)}
 <\frac{2(1+h)}{7-2h}<\frac\pi4 .
\]
At the two ends the incoming negative parts $U(y_0)$ and $V(R-y_0)$ are strictly below $H$. By \Cref{o:lem:C-comparison}(a) both negative parts stay below $H$ across this interval. On $(Y,y_0)$ we have $U<H$ by the forward integration and $V<H$ by \eqref{o:eq:C-height-control}. Reflection gives both bounds on $(R-y_0,R-Y)$. Hence $U,V<H$ throughout $(Y,R-Y)$.

Apply part (b) on $[Y+\varepsilon,R-Y-\varepsilon]$ with incoming values below $H$ and let $\varepsilon\downarrow0$. The linear comparison gives $U=V=0$ on $[Y+H,R-Y-H]$ and $V\le hH/2<1/2$ on $[Y,R/2]$. Reflection completes the proof.
\end{proof}

\begin{proposition}[The core between the two zeros]\label{o:prop:C-P0hand}
Let $\frac\pi2<\theta\le\theta_c$. Then $F$ increases strictly to its first zero $\varphi_F<\theta/2$ and $G$ decreases strictly from its last zero $\chi_G>\theta/2$ to the right endpoint. We have $sF'>|c|\,|F|$ a.e.\ before $\varphi_F$. On $[\varphi_F,\chi_G]$ both arms are nonnegative and satisfy the coupled inequalities \eqref{o:B:eq:arms} with $u=|c|$, with $g_\flat:=G(\varphi_F)>0$ and $f_\flat:=F(\chi_G)>0$.
\end{proposition}
\begin{proof}
On the left half wherever $F<0$, the refined law gives $\ra\le V$. Since $G\ge-V$, \Cref{o:lem:C-est} gives
\[
 sF'\ge1+|c|\,|F|-2V>|c|\,|F| .
\]
Thus $F$ increases strictly while negative. It starts at $-\bar c$ and is nonnegative near the midpoint. Once it reaches zero it cannot become negative again on this half.

On $[\varphi_F,\theta/2]$ a negative $G$ would have $\rb\le F^-=0$ and hence $sG'\le-1+|c|G<-1$, preventing a return to the nonnegative value at the midpoint. Thus both arms are nonnegative here, and by reflection on $[\theta/2,\chi_G]$ as well.

As shown after \Cref{o:B:lem:arms}, the refined law now gives \eqref{o:B:eq:arms}. Integrating with forcing at least $1/2$, forward from $\varphi_F$ and backward from $\chi_G$, gives $F>0$ on $(\varphi_F,\chi_G]$ and $G>0$ on $[\varphi_F,\chi_G)$.
\end{proof}

\begin{proposition}[One zero per arm]\label{o:prop:C-endsigns}
For $\frac\pi2<\theta\le\theta_c$, the only zeros of $F,G$ are $\varphi_F,\chi_G$, respectively. In particular $G(0)>0$, $F(\theta)>0$, and \textup{(P0)} and \textup{(S)} hold. We have $\ra=0$ a.e.\ on $[0,\varphi_F)$ and $\rb=0$ a.e.\ on $(\chi_G,\theta]$.
\end{proposition}
\begin{proof}
By \Cref{o:prop:C-P0hand} an extra zero can only be a zero of $G$ to the left of the core or of $F$ to its right. Look outward from the core at each end and suppose we encounter at least one such zero. The stretch from the core to the first zero encountered has opposite arm signs throughout its interior, regardless of the signs farther out.

The proof compares two bounds on the arm $g_\flat=G(\varphi_F)$ at the start of the core. If $G$ has a zero before the core, an energy that cannot increase along the arms bounds $g_\flat$ above by a function $p(x)$ of the depth $x$ of the negative part of $F$ at that zero. On the other hand, the negative parts at the two ends are climbed in a limited time, so a long stretch of time remains for the core. On the core the coupled arm inequalities make $g_\flat$ grow with this time, and the lower bound they give exceeds $p(x)$.

\emph{Energy up to the core.}
On the left let $r\in[0,\varphi_F)$ be the last zero of $G$ before $\varphi_F$, if one exists. On $(r,\varphi_F)$ we have $F<0<G$, so $\ra=0$ and $\rb\le1/2$ by the refined law. Replacing $\rb$ by its upper bound makes the system Hamiltonian. Indeed the first equation fixes the terms involving $G$ in the energy, and the second fixes the remaining terms. Put
\[
 \mathcal E(F,G)=\frac{F^2+G^2}2+\frac F2+G-hFG .
\]
Then $sF'=\partial_G\mathcal E>0$ and
$s\,\dd\mathcal E/\dd t=\partial_G\mathcal E\,(\rb-1/2)\le0$.
Thus the energy at $(0,g_\flat)$ is at most that at $(-x,0)$, where $x=-F(r)$ is the remaining height of the negative part at the last zero of $G$. Since $g_\flat>0$ and $F$ increases from $-\bar c$,
\[
 g_\flat(g_\flat+2)\le x(x-1),\qquad
 1<x\le\bar c,\qquad g_\flat\le p(x):=\sqrt{1+x(x-1)}-1 .
\]
The case $x=\bar c$ includes a zero at the endpoint itself.

\emph{Time of descent.}
Use the reflected definition on the right. Choose the smaller of the available heights $x$ and orient the cap so it occurs on the left. A larger value of $x$ allows a larger outgoing arm by the energy inequality. It also leaves less of the descent on which the opposite arm could slow the motion. We keep these two effects together.

Use time $y=t/s$ as in \Cref{o:lem:C-est}. Until the last zero we have $U\ge x>1$ and
\[
 -U'\ge1+h(U-1).
\]
Indeed $\bar c>1$ gives $h>1/2$, and $\bar c-1<2H-1=hH$. Thus \eqref{o:eq:C-height-line} gives $C(y)\le h$ up to time $\bar c-1$. The speed estimate therefore holds until $\min\{r/s,\bar c-1\}$. If $r/s\ge\bar c-1$, integration would give $U(\bar c-1)\le1$, contradicting $U\ge x$. After the last zero, $G\ge0$ and $\ra=0$ a.e., so $-U'\ge1+hU$. At an end without an extra zero the opposite arm stays positive all the way to the core, so this latter bound holds throughout.

\emph{One travel time for the ends and the core.}
Use the uninterrupted descent of \eqref{eq:uninterrupted-descent} as our reference. Its duration in rescaled time is
\[
 J=t^*/s=\int_0^{\bar c}\frac{\dd z}{1+hz},\qquad 3sJ\le3h<\theta
\]
since $sJ\le h$ by \eqref{eq:uninterrupted-descent} and $3h<\pi/2+h\le\theta$. After two such descents there would still be more than $J$ units of time in the core.

An extra zero can cost time only above height $x$. There the extra time per unit of height is at most
\[
 \frac1{1+h(z-1)}-\frac1{1+hz}
 =\frac{h}{(1+h(z-1))(1+hz)}\le\frac h{1+h}<\frac12
 \qquad(z\ge x>1).
\]
Since we chose the smaller height, each end takes at most $J+(\bar c-x)/2$, including an end without an extra zero. The actual time in the core therefore satisfies
\begin{equation}\label{o:eq:C-middle-time}
 T:=\frac{\chi_G-\varphi_F}s\ge\theta/s-2J-(\bar c-x)>J-(\bar c-x).
\end{equation}

On the core we apply \Cref{o:B:lem:arms} with $u=h$. Over $y$ units of rescaled time its comparison arm grows to
\[
 w(y)=Z(sy)=\frac{1-e^{-hy}}{2h},\qquad
 w(J)=\frac{1-s^2}{2h}=\frac h2 .
\]
Hence \eqref{eq:coupled-arm-feedback} on the first $\min(T,J)$ units gives
\[
 g_\flat\ge P(\min(T,J)),\qquad P(y)=\frac{w(y)}{1-w(y)/2}.
\]
The growth of this lower bound is no faster than the growth of the energy bound $p$ at the last zero. In fact, since $2h>1$,
\[
 P'(y)=\frac{1-2hw(y)}{2(1-w(y)/2)^2}\le\tfrac12\le p'(x).
\]
The last inequality follows because $1+p(x)$ is the distance from $(x,0)$ to $(1/2,\sqrt3/2)$, a convex function with derivative $1/2$ at one. By \eqref{o:eq:C-middle-time},
\[
 g_\flat-p(x)\ge P(J)-p(\bar c).
\]
It remains to compare at the uninterrupted descent. Since $\bar c<2H$ and $2H-1=hH$,
\[
 (1+p(\bar c))^2-1=\bar c(\bar c-1)<2hH^2
 <\frac{16h}{(4-h)^2}=(1+P(J))^2-1 .
\]
Indeed $(4-h)H=1+2H<1+\sqrt3<2\sqrt2$, using $h<3/4$ and the quadratic mean of $1,\sqrt3$. Thus $g_\flat>p(x)$, contradicting the energy bound.

There are therefore no extra zeros. By continuity $G>0$ on $[0,\varphi_F]$ and $F>0$ on $[\chi_G,\theta]$. Together with the core signs this proves \textup{(P0)} and \textup{(S)}. The refined law gives $\ra\le G^-=0$ on the left tail and $\rb\le F^-=0$ on the right, a.e.
\end{proof}

\begin{corollary}[Lower corner height]\label{o:cor:C-q2low}
For $\frac\pi2<\theta\le\theta_c$ we have $q_2>0$ on $(0,\varphi_F]\cup[\chi_G,\theta)$ and on $[\varphi_F,\chi_G]\setminus[\theta-\frac\pi2,\frac\pi2]$, and $q_2\ge0$ on $[0,\theta]$.
\end{corollary}
\begin{proof}
On $(0,\varphi_F)$ we have $F<0<G$ by \Cref{o:prop:C-endsigns}, so $q_2'=G\sin(\theta-t)-F\sin t>0$. Thus the corner rises strictly from the floor and, by reflection, descends strictly to it on the last interval. This already excludes every excursion below the floor, since each would have to adjoin an endpoint by \Cref{o:lem:C-start}.

On the core $G\ge0$, so $q_2=c_{\beta,2}-\cos t+sG\sin t\ge-\cos t$. This gives strict positivity for $t>\pi/2$, and reflection gives it for $t<\theta-\pi/2$.
\end{proof}

\subsection{The structure theorem}
\begin{theorem}[Structure of maximizers]\label{o:thm:C-main}
Let $\frac\pi2<\theta\le\theta_c$. Let $K$ be a maximizing cap with a compact $S\subseteq K\setminus\N(K)$ satisfying $h_S=h_K$ on $J$ and having interval projection. Assume that neither $S$ nor its reflection in a vertical line admits the separation \eqref{o:eq:C-18}. This holds in particular when $S$ is connected. Then $K$ is a structured maximizer in the sense of \Cref{o:B:def:structured}.
\end{theorem}
\begin{proof}
By \Cref{un:prop:penal} the cap admits the polygonal approximation used throughout the chapter. Hence \Cref{o:cor:C-regular} gives tightness, regularity and the refined law, which are (K1) and (K2). In particular the absence of end atoms gives exactly the boundary values \eqref{o:eq:C-bv}. We can therefore apply \Cref{o:prop:C-endsigns} to obtain (K3) and (K4). The upper and lower bounds (K5) and (K6) follow from \Cref{o:lem:C-topline,o:cor:C-q2low}.
\end{proof}

\section{The pattern-I maximum and its equality case}\label{un:sec:connected}
We now combine the structure theorem with the defect bound of \Cref{o:ch:B} to find the maximum and every maximizer. Write $M=\muI(\theta)$, with $\pi/2<\theta\le\theta_c$. We know only $M\ge\Garea(\theta)$ at this point. We use $K^*$, $\varphi_G$, $\chi_*$ and $F_*,G_*$ for the candidate data of \Cref{o:B:prop:Gfacts}, where $\chi_*=\theta-\varphi_G$.

\begin{proposition}\label{un:prop:regclosed}
For $\frac\pi2<\theta\le\theta_c$, $G_\theta=K^*\setminus\N(K^*)$ is regularly closed.
\end{proposition}
\begin{proof}
The swept niche calculation in \Cref{sec:five-valid} (p.~\pageref{o:A:swept-niche}) identifies this set with the closed Jordan domain of \Cref{o:A:prop:assembly}.
\end{proof}

\begin{lemma}[Separation of any other maximizer]\label{un:thm:structured}
Suppose $S\in\SI$, $|S|=M$, $\max_S z_2=1$ and the horizontal projection of $S$ is an interval. Unless $S$ is a horizontal translate of $G_\theta$, it admits the separation \eqref{o:eq:C-18}, possibly after reflection in a vertical line. In particular for some $u\in[0,\theta]$ and $\nu\in J$,
\begin{equation}\label{eq:competitor-separation}
 h_S(\nu)<q_S(u)\cdot u_\nu .
\end{equation}
For $G_\theta$ the reverse inequality is strict for \emph{all} $u,\nu$ in these ranges.
\end{lemma}
\begin{proof}
By \Cref{o:B:prop:caps}, $K=K_S$ has $\A(K)=M$, $h_S=h_K$ on $J$ and $S\subseteq K\setminus\N(K)$. In the absence of either separation, \Cref{o:thm:C-main} gives all six conditions of \Cref{o:B:def:structured}. Thus \Cref{o:B:thm:main} gives $M=\Garea(\theta)$ and \Cref{un:thm:equal} identifies $K$ with a horizontal translate of $K^*$, and \Cref{un:prop:regclosed,u2:lem:recover} give equality of the sets. Reflection preserves $J$ and interchanges the walls at $u$ and $\theta-u$, so either separation gives \eqref{eq:competitor-separation} in the original frame.

For the candidate, $q_2(u)>0$ throughout the open turn by the height argument on p.~\pageref{o:A:swept-niche}. Hence each such apex lies in the closure of the swept niche above the floor, and the endpoint apices do too by continuity. By (N1) and \Cref{o:A:lem:ell,o:A:lem:cap} this closure lies in
\[
 [x_0-\ell,x_0+\ell]\times[0,1),
\]
whereas the floor extends from $x_0-2\ell$ to $x_0+2\ell$. The top edge spans the full width of the rectangle by \Cref{o:A:lem:ell}. The trapezoid joining it to the wider floor puts every point of the rectangle in the interior of $K^*$ or in the relative interior of the floor. The floor normal is outside $J$. Thus no such point attains a support in $J$.
\end{proof}

\subsection{Horizontal contractions and recovery}\label{un:sec:recover}
Closing gaps in the horizontal projection preserves area and vertical moment. Could it turn a different maximizer into $G_\theta$? The next lemma rules this out by following the contacts along the core.

\begin{lemma}[Rigidity under horizontal contraction]\label{lem:un-horizontal-rigid}
Let $X\in\SI$ and $\Phi(x,y)=(\varphi(x),y)$ with $\varphi$ nondecreasing and $1$-Lipschitz. If $\Phi(X)$ contains a horizontal translate of $G_\theta$, then $X$ itself is a horizontal translate of $G_\theta$.
\end{lemma}
\begin{proof}
Translate the image so that $G_\theta\subseteq\Phi(X)$. All contacts and support values below refer to $G_\theta$. At a fixed time $t$ consider a point $p\in G_\theta$ with
\[
 (c_\beta(t)-p)\cdot\ub(t)>1 .
\]
This strict inequality holds for any lifts of the two points to $X$ by \eqref{eq:horizontal-secant}. Thus, for every lift $z$ of $p$ and every $r\in X$, the wedge criterion forces
\begin{equation}\label{eq:lift-contact}
 (r-z)\cdot\ua(t)\le1 .
\end{equation}

\emph{First take $\Phi$ to be the identity.}
For $\varphi_G<t<\chi_*$ use $p=q(t-h)$ with $h>0$ small. Indeed $q'(t)\cdot\ub(t)=sG_*(t)>0$ by \Cref{o:B:lem:G12}(a), so the strict inequality holds. Letting $h\downarrow0$ in \eqref{eq:lift-contact} gives $r\cdot\ua(t)\le a(t)$.
For $\chi_*<t<\theta$ use the tail point $p=\EB(t)=q(t)-sF_*(t)\va(t)$. Here $F_*(t)>0$ by the reflected tail sign on p.~\pageref{o:A:swept-niche}, so $(p-q(t))\cdot\ub(t)=-s^2F_*(t)<0$, and the same bound follows. By continuity and reflection this proves all the supporting inequalities on $\alpha([\varphi_G,\theta])$ and $\beta([0,\chi_*])$. These and the floor cut out $K^*$ by \Cref{o:B:prop:Gfacts,lem:normal-gaps}, since the omitted arcs carry no length and the two gaps have length $\pi-\theta+\varphi_G<\pi$. Thus $G_\theta\subseteq X\subseteq K^*$, so $X$ has the same supports on $J$ and avoids the same niche. This proves $X=G_\theta$ in the identity case.

\emph{Now allow a contraction.}
Fix an interior core time and a lift $r$ of $c_\alpha(t)$. Use $p=q(t-h)$ as above and take a converging subsequence of its lifts as $h\downarrow0$, with limit $z$ over $q(t)$. Then
\[
 (r-z)\cdot\ua(t)\le1=(\Phi r-\Phi z)\cdot\ua(t).
\]
The vertical term in \eqref{eq:horizontal-secant} is strictly below one because $|\cos(\theta-t)|<1$. Consequently the secant slope is one. A nondecreasing $1$-Lipschitz function of slope one between two points is a translation on that entire interval.

Thus over the open interval $(q_1(t),c_{\alpha,1}(t))$ the inverse in the first coordinate is a unique translation. Reflection gives the same conclusion over $(c_{\beta,1}(t),q_1(t))$. These intervals cover the interior of the horizontal projection of $G_\theta$, as four observations show.
\begin{itemize}[nosep]
\item Each interval is nonempty, by the unit contact equations and the strict bound on the vertical term.
\item The endpoints depend continuously on $t$, so nearby intervals overlap. Hence the union $U_\alpha$ of the intervals $(q_1(t),c_{\alpha,1}(t))$ over the interior core times is an open interval, and so is the union $U_\beta$ of the reflected intervals.
\item $U_\alpha$ and $U_\beta$ overlap. Indeed $q_1'(\theta/2)<0$ by \Cref{o:A:lem:kin}(b). So for $t$ slightly below $\theta/2$ the interval $(c_{\beta,1}(t),q_1(t))$ contains points just to the right of $q_1(\theta/2)$, and these lie in $(q_1(\theta/2),c_{\alpha,1}(\theta/2))$.
\item $\sup U_\alpha$ is the rightmost abscissa of $G_\theta$. The rightmost point has outer normal $(1,0)=\ua(\theta-\pi/2)$, so it is the contact $c_\alpha(\theta-\pi/2)$, and $\theta-\pi/2<\theta/2$. If $\theta-\pi/2$ is a core time, this is immediate. Otherwise $\theta-\pi/2\le\varphi_G$. By (G1) of \Cref{o:B:prop:Gfacts}, $\ra=0$ on $[0,\varphi_G)$, so the contact stays fixed from $\theta-\pi/2$ to $\varphi_G$. It is then the limit of $c_\alpha(t)$ as $t\downarrow\varphi_G$.
\end{itemize}
Reflection gives the left endpoint, $\inf U_\beta$.

The local translations therefore agree. Lifting the points of $G_\theta$ over this open projection and taking closures shows that $X$ contains a horizontal translate of $G_\theta$, by \Cref{un:prop:regclosed}. The identity case finishes the proof.
\end{proof}

\begin{theorem}[Uniqueness in the relaxed pattern-I class]\label{un:cor:recover}
Let $\frac\pi2<\theta\le\theta_c$. Then $\muI(\theta)=\Garea(\theta)$, and every $S\in\SI$ of this area is a horizontal translate of $G_\theta$.
\end{theorem}
\begin{proof}
A maximizer exists by \Cref{o:lem:C-bounded}(b). Suppose some maximizer is not a horizontal translate of $G_\theta$. Close the gaps in its projection by \Cref{o:lem:C-contract} and translate it up to the top of $P$. The result is still a different maximizer by \Cref{lem:un-horizontal-rigid}. Indeed a copy of $G_\theta$ has height one, so the vertical translation could only have been zero if the result were such a copy.

Consider all these other maximizers with interval projection in $[0,d_\theta]\times[0,1]$ and maximum height one. The preceding normalization and the span bound of \Cref{o:lem:C-bounded} make this family nonempty. It is compact. To see closedness, take a Hausdorff limit. Feasibility, the interval projection and the top contact pass to the limit, and upper semicontinuity of area gives maximality. By \Cref{un:thm:structured} each set has a witness $(u,\nu)$ to \eqref{eq:competitor-separation}. Pass to a subsequence on which these witnesses converge. Uniform convergence of supports and hence of the corner paths gives $h_S(\nu)\le q_S(u)\cdot u_\nu$ in the limit. This excludes every horizontal translate of $G_\theta$ by the strict reverse inequality in the same lemma.

Choose a member maximizing $J_v$ on this compact family. The moment is upper semicontinuous because $z_2\ge0$ in the box and the upper limit of the indicators is bounded by the indicator of the Hausdorff limit. We can take it to be the support of its area measure. Indeed restrict to that support, close projection gaps and translate up as before. This preserves area and cannot decrease $J_v$. It also preserves the exclusion of $G_\theta$, since otherwise the rigidity lemma would put a horizontal translate of $G_\theta$ in the original set, and its identity case would give equality. The resulting set is the support of its area measure since the contraction is continuous and preserves the area of every measurable subset.

Now \Cref{un:thm:structured} gives a separation, after reflection if necessary. Both pieces have positive area since each is nonempty and relatively open. Apply \Cref{o:lem:C-translate} with $\Theta=[0,\theta]$. This preserves maximality and strictly increases $J_v$. The two compact pieces remain disjoint, so their union cannot be a translate of the connected set $G_\theta$. Closing gaps and normalizing once more gives a member of the same family with larger $J_v$, a contradiction.

Thus every maximizer is a horizontal translate of $G_\theta$ and $M=|G_\theta|$.
\end{proof}

\chapter{Optimal Sofas for Obtuse Angles}\label{o:ch:D}
The two full-turn classes have the two candidate shapes as their maximizers: the teardrop for pattern~II (\Cref{o:thm:A-muII}) and $G_\theta$ for pattern~I up to $\theta_c$ (\Cref{un:cor:recover}). Partial turns lose area on the pattern-II side (\Cref{o:A:thm:underII}). The only remaining possibility for equality is a partial turn next to pattern~I that extends to a full turn without loss of area (\Cref{o:B:cor:partial}). The original end strips would then have to accommodate $G_\theta$ in two different orientations. By \Cref{un:sec:width} this is impossible once $G_\theta$ has width greater than one in every nonvertical direction. We prove this in \Cref{un:lem:width} and then assemble the obtuse theorem.

\section{The triangle in the convex hull}
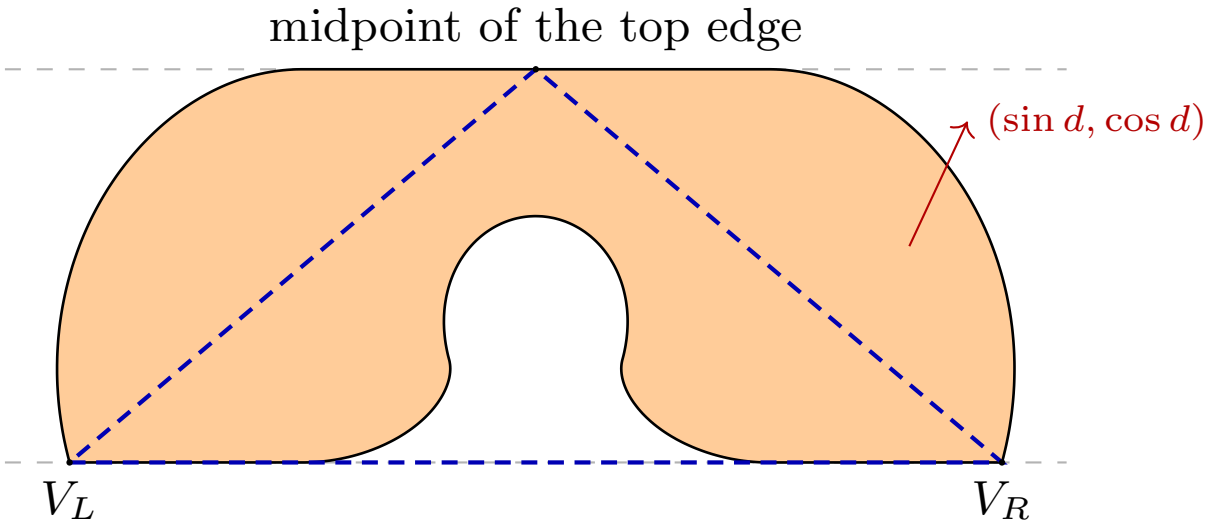
\begin{figure}[b]
\centering
\begin{tikzpicture}[x=2.6cm,y=2.6cm,font=\small]
\figBCoords
\draw[gray!60,dashed] (-1.35,0) -- (1.35,0) (-1.35,1) -- (1.35,1);
\path[fill=orange!40,draw=black,line width=.5pt] \figBSofa;
\draw[blue!70!black,thick,densely dashed] (BVL) -- (BVR) -- (0,1) -- cycle;
\fill (BVL) circle (0.6pt) node[below] {$V_L$};
\fill (BVR) circle (0.6pt) node[below] {$V_R$};
\fill (0,1) circle (0.6pt) node[above] {midpoint of the top edge};
\draw[->,red!70!black] (0.95,0.55) -- ++({0.35*sin(25)},{0.35*cos(25)}) node[right,font=\scriptsize] {$(\sin d,\cos d)$};
\end{tikzpicture}
\caption{The dashed triangle in the convex hull of $G_\theta$ at $\theta=125^\circ$. Its base is longer than $2/\sqrt3$, so every oblique projection has length greater than one.}\label{un:fig:width}
\end{figure}

Let $K^*$ be the cap of $G_\theta$ for $\pi/2<\theta\le\theta_c$ (\Cref{o:B:prop:Gfacts}). The two floor vertices and the midpoint of the top edge form the triangle in \Cref{un:fig:width}. Its height is one. By \Cref{un:lem:widthcrit}(b) we need only show that its base is longer than that of the equilateral triangle of the same height.

\begin{lemma}[$G_\theta$ has width $1$ only vertically]\label{un:lem:width}
Let $\frac\pi2<\theta\le\theta_c$. The width of $G_\theta$ in the direction $(\sin d,\cos d)$ is greater than $1$ for every $d\in(0,\pi)$.
\end{lemma}
\begin{proof}
Put $L=\ell_{\rm bot}(K^*)$ and $x=-\cot\theta$. By \Cref{o:B:prop:Gfacts}(G1),(G4), $K^*$ is a regular, hence grounded, cap with $\A(K^*)=\Garea$, and $\Garea\ge M_0$ by \Cref{o:cor:A-lower}. So the floor bound and the slice bound of \Cref{o:prop:C-floor,o:lem:C-slices} give
\[
 (L-x)(L+x)=L^2-x^2>1,\qquad L+x\ge |K^*|\ge\A(K^*)\ge M_0>\sqrt3 .
\]
The last inequality holds since $M_0>\sqrt{2\sqrt3}$ by \eqref{eq:three-structural-bracket}.
The inequality $L^2-x^2>1$ is the floor bound $L>1/s$, since $1/s^2=1+x^2$. Write it as $L-x>1/(L+x)$. Adding $L+x$ and using the increase of $z+1/z$ for $z>1$ gives
\[
 2L>(L+x)+\frac1{L+x}>\sqrt3+\frac1{\sqrt3}=\frac4{\sqrt3}.
\]
By \Cref{o:A:prop:assembly} the floor vertices and the whole top edge belong to $G_\theta$. The reflection symmetry in (G1) places the midpoint of the top edge directly above the midpoint of the base. Now \Cref{un:lem:widthcrit}(b) gives $\mathrm w_r(G_\theta)>1$ for every $r\in[0,\pi]\setminus\{\frac\pi2\}$. Since $(\sin d,\cos d)=u_{\pi/2-d}$ and $\mathrm w_{r+\pi}=\mathrm w_r$, this is the assertion for every $d\in(0,\pi)$, in the form required by \Cref{un:lem:norot}.
\end{proof}

\section{Area and equality cases}\label{o:sec:D-thm}
\begin{theorem}[Obtuse angles]\label{o:thm:main}
For $\pi/2<\theta<\pi$ the optimal area is
\[
 \mu(\theta)=
 \begin{cases}
 \Garea(\theta),&\pi/2<\theta\le\theta_c,\\
 \Tarea(\theta),&\theta_c\le\theta<\pi .
 \end{cases}
\]
Up to congruence the maximizers are $G_\theta$ for $\theta<\theta_c$, $T_\theta$ for $\theta>\theta_c$, and both at $\theta_c$. Every motion of an optimal sofa congruent to $G_\theta$ has $\omega\ge\theta$, and every motion of an optimal sofa congruent to $T_\theta$ has $\omega\le\theta-\pi$.
\end{theorem}
\begin{proof}
Write $M_{\rm lb}(\theta)$ for the displayed value. The constructions attain it by \Cref{o:cor:A-lower}. Fix a moving sofa $S$ with $|S|\ge M_{\rm lb}(\theta)$ and any motion of $S$. We apply \Cref{o:lem:A-reduction} in the frame of the sofa.

\emph{Full turns.} If $\omega\ge\theta$, a congruent copy belongs to $\SI$. By \Cref{un:cor:recover},
\[
 \muI(\theta)=\Garea(\theta)\qquad(\pi/2<\theta\le\theta_c).
\]
The equality at $\theta_c$ is the hypothesis of \Cref{o:B:thm:above}, so $\muI(\theta)<\Tarea(\theta)$ above the crossing. Thus $\theta\le\theta_c$, and the copy in $\SI$ is a horizontal translate of $G_\theta$.

If $\omega\le\theta-\pi$, a congruent copy belongs to $\SII$. Its area is at most $\Tarea(\theta)$ by \Cref{o:thm:A-muII}, strictly less than $M_{\rm lb}(\theta)$ below the crossing by \Cref{o:A:thm:compare}. Hence $\theta\ge\theta_c$ and equality in the pattern-II bound identifies $S$ up to congruence with $T_\theta$.

\emph{Partial turns.} For $\theta-\pi<\omega\le\theta-\pi/2$, \Cref{o:A:thm:underII}(c) gives $|S|<\Tarea(\theta)\le M_{\rm lb}(\theta)$, which is impossible. The second inequality is \Cref{o:A:thm:compare} below $\theta_c$ and the definition above it. In the remaining interval $0<\theta-\omega<\pi/2$, \Cref{o:B:cor:partial} gives either $|S|<M_{\rm lb}(\theta)$ or $|S|\le\muI(\theta)$. Only equality in the latter bound is possible, and only for $\theta\le\theta_c$. The equality clause puts a copy in $\SI$, so again $S$ is congruent to $G_\theta$. In the frame of $G_\theta$ both end strips must then have vertical normals. By \Cref{un:lem:width,un:lem:norot} this requires $\theta-\omega\in\pi\Z$, impossible in the remaining interval.

Finally the two shapes at the crossing are distinct. The teardrop is convex by \Cref{o:A:thm:td}. The floor segment between the vertices of $G_{\theta_c}$ contains the open base of the niche, which the construction removes by \Cref{o:A:prop:assembly}. Thus $G_{\theta_c}$ is nonconvex.

In every case $|S|=M_{\rm lb}(\theta)$. So no moving sofa has larger area, $\mu(\theta)=M_{\rm lb}(\theta)$, and every maximizer is congruent to $G_\theta$ or to $T_\theta$ as stated. Let $S$ be a maximizer congruent to $G_\theta$. No motion of $S$ is a partial turn. A motion with $\omega\le\theta-\pi$ would make $S$ congruent to $T_\theta$ with $\theta=\theta_c$, which we have just excluded. Hence $\omega\ge\theta$. In the same way every motion of a maximizer congruent to $T_\theta$ has $\omega\le\theta-\pi$.
\end{proof}

\chapter{Proof of the Main Theorem}\label{ch:main-proof}

We now combine the area bounds with their equality cases. The only angle at which two different optimal shapes survive is also the unique minimum of the optimal area. We finish by showing that the area decreases strictly up to that angle and increases strictly thereafter.

\section{Proof}\label{mp:sec:proof}

\begin{proof}[Proof of the Main Theorem]
\emph{Parts (a) and (b).} For $0<\theta\le\pi/2$, \Cref{sec:assembly} gives the optimal area and a sofa attaining it. The change from one phase to five occurs at $\varphi^*$. Above this angle the complex equation \eqref{eq:M} determines both cuts uniquely by \Cref{prop:fp-unique}.

\emph{Parts (c) and (d).} For obtuse turns \Cref{o:thm:main} gives the optimal area and the shapes attaining it. The five phases of $G_\theta$ persist up to $\theta_2$, with the middle phase shrinking to a point and reopening in the opposite order at $\theta_1$ (\Cref{o:A:thm:fam5}(c),(e)). From $\theta_2$ to $\theta_c$ the sofa has three phases (\Cref{o:A:thm:fam3,o:A:thm:fam5}). At $\theta_c$ the teardrop attains the same area and remains optimal for every larger angle.

\emph{Part (e), uniqueness.} For $0<\theta\le\pi/2$ this is \Cref{u2:thm:unique}. For obtuse angles the equality cases are part of \Cref{o:thm:main}. Its proof also shows that $T_{\theta_c}$ is convex and $G_{\theta_c}$ is not, so the two are not congruent.
\end{proof}

At $\theta=\pi/2$ the two constructions agree. By \Cref{o:A:thm:fam5}(b) and its proof, at the right angle the obtuse family is the unique solution of the acute matching problem. Its sofa is $G_{\pi/2}$, which is Gerver's sofa by \Cref{prop:gerver-id}.

\section{The hardest corner}\label{mp:sec:hardest}
\begin{corollary}[Monotonicity in the angle]\label{mp:cor:monotone}
The optimal area $\mu$ is strictly decreasing on $(0,\theta_c]$ and strictly increasing on $[\theta_c,\pi)$.
\end{corollary}
\begin{proof}
By parts (a)--(c) of the Main Theorem, $\mu(\theta)=|G_\theta|$ on $(0,\theta_c]$. The construction of $G_\theta$ changes only at $\varphi^*$, $\pi/2$, $\theta_1$ and $\theta_2$. We call the open intervals between consecutive changes, and $(\theta_2,\theta_c)$, the branches. On every branch the derivative has the same form. Write $I$ for the interval of corner contact, with $I=[0,\theta]$ in the one-phase case. Then
\[
 \mu'(\theta)=-s\int_I F(t)G(t)\dd t<0,
 \qquad F=(f-\tau)/s,\quad G=(g-\tau)/s .
\]
On the obtuse branches this is proved in \Cref{sec:five-area,o:A:lem:G3prime}. On the two acute branches we now check the hypotheses of \eqref{eq:balanced-area-I}.

With one phase the outer contact coefficients are $\ra=G$ and $\rb=F$ by \Cref{prop:Ktheta}, and the reversed corner arc closes along the floor. With five phases the two tails must first be subtracted. The calculation in the proof of \Cref{thm:DQ} gives the signed wall coefficients
\[
 \rho_\alpha-(1-\rho_\alpha)\mathbf1_{[\theta-\psi,\theta]}=G\mathbf1_I,\qquad
 \rho_\beta-(1-\rho_\beta)\mathbf1_{[0,\psi]}=F\mathbf1_I .
\]
In each case the reversed core balances these two terms. The remaining segments lie on fixed horizontal lines, since there are no end edges (\Cref{prop:Ktheta} and $f(0)=g(\theta)=1/s$) and the niche is bounded by the tails, the core and the floor (condition (S3) of \Cref{thm:DQ}, verified in \Cref{sec:fp-verify}). The phase formulas are analytic after rescaling each interval to unit length, by \Cref{prop:Ktheta,thm:exist,prop:closed}. Thus the variation formula applies. Both arms are positive in the open core by \Cref{prop:Ktheta,lem:mono}.

It remains to join the intervals. As $\theta\downarrow\varphi^*$ the cuts and the displacement $\kappa$ tend to zero by \Cref{thm:exist,rem:lead}. The tails shrink and the remaining arcs converge to the one-phase arcs by \Cref{prop:closed}, giving continuity of area by Green's formula. At $\pi/2$ the two families meet at Gerver's sofa, as noted at the end of \Cref{mp:sec:proof}. The acute branch of \Cref{thm:exist} includes $\pi/2$, so the area is continuous from the left. The obtuse data are continuous on $[\pi/2,\theta_2]$ by \Cref{o:A:thm:fam5}(a), and at $\pi/2$ they give Gerver's sofa by \Cref{o:A:thm:fam5}(b), which is $G_{\pi/2}$ by \Cref{prop:gerver-id}. Green's formula again gives continuity of area from the right. The data agree at $\theta_1$ and $\theta_2$ by \Cref{o:A:thm:fam5}. Finally the two optimal areas agree at $\theta_c$, beyond which $\Tarea'>0$ by \Cref{o:A:lem:Tprime}.
\end{proof}

\begin{corollary}[The hardest corner]\label{cor:hardest}
For every $\theta\in(0,\pi)$ with $\theta\ne\theta_c$,
\[ \mu(\theta)>\mu(\theta_c)=M_0 . \]
\end{corollary}
\begin{proof}
By \Cref{mp:cor:monotone} the minimum occurs only at $\theta_c$, where \Cref{o:thm:main,o:A:thm:compare} give $\mu(\theta_c)=\Garea(\theta_c)=\Tarea(\theta_c)=M_0$.
\end{proof}

Thus the largest sofa that can pass a corner of a unit-width hallway has least area when the turn is $\theta_c$. Numerically $\theta_c\approx136.672^\circ$ and $M_0\approx1.8674$. This is also the only angle at which the optimal sofa is not unique up to congruence.

\begin{remark}[Uniqueness beyond the prescribed contact patterns]
The five-phase parameters are unique on $0<\varphi<\psi<\theta/2$ for $\varphi^*<\theta\le\pi/2$ by \Cref{prop:fp-unique}, and on the full domain $0<\varphi<\psi<\theta-\varphi$ for $\pi/2\le\theta<\theta_2$ by \Cref{o:A:thm:fam5}(a). The uniqueness theorem for sofas allows arbitrary contact patterns. In the obtuse range even the relaxed full-turn classes, whose members may be disconnected, have the same equality cases, by \Cref{un:cor:recover} for pattern~I up to $\theta_c$ and \Cref{o:thm:A-muII} for pattern~II throughout.
\end{remark}

\clearpage\phantomsection\addcontentsline{toc}{part}{Appendices}
\appendix
\crefalias{chapter}{appendix}
\chapter{Five Phases up to the Right Angle}\label{app:hand}\label{sec:hand}

There are three unknowns in the construction of \Cref{sec:fivephase}. The continuity equation $P=0$ fixes the initial displacement $\kappa$ of the middle arm. One component $T=0$ of the matching equation then determines the first cut $\varphi$ from the second cut $\psi$. For $\varphi^*<\theta\le\pi/2$ the other component $N$ is negative at the origin. We show that it is positive by the time the sum of the cuts reaches $\theta/2$, and that it crosses zero only upward. This proves \Cref{thm:exist,prop:fp-unique}.

Two arguments also apply on the obtuse side of the right angle. The first tests the direction of crossing locally. The second compares the two moments at the boundary of the region in which we seek a solution. We state each in the generality needed in \Cref{sec:five-count}. Finally we use the displacement $\kappa$ to compare the width and height of the matched cap with their one-phase values.

\section{The matching residual through the right angle}\label{sec:hand-NT}
\begin{proposition}[A single formula for the two moments]\label{prop:uniform}
Put $\chi=\theta-\varphi$, $\ell=\psi-\varphi$ and $E_\alpha(t)=\int_0^t e^{\alpha x}\dd x$ for real or complex $\alpha$. With the middle arm of \Cref{prop:closed}, set $D(x)=\Fm(x)-1$. Then
\[
 \begin{aligned}
 N+iT={}&\int_\psi^\chi D(x)e^{i(x+\varphi)}\dd x
                 -s\Fm(\varphi)e^{i\theta}\\
 &+\frac1{2s}\int_0^\ell D(\psi-x)e^{i(\theta-\ell+x)}
                         E_{k+i}(\ell-x)\dd x .
 \end{aligned}
\]
The residual and the phase equation are affine in $\kappa$ and real analytic in the angles, including at $\theta=\pi/2$ and at vanishing phase lengths.
\end{proposition}
\begin{proof}
The first line is the residual obtained by continuing the middle arm all the way to $\chi$. The correction in \eqref{eq:arm-correction} starts at $\theta-\psi$. A change of forcing at distance $x$ from this cut acts for the remaining time $\ell-x$. Its contribution to the complex moment acquires the factor $e^{kt}$ from propagation and $e^{it}$ from rotation after time $t$. Interchanging the two integrals gives exactly the second line.

All the integrals can be rescaled to $[0,1]$ with oriented limits. Since $E_\alpha(t)=t\Ex(\alpha t)$ with $\Ex(y)=\int_0^1e^{xy}\dd x$ entire, the assertions follow directly. In particular at $k=0$ we have $\Fm(t)=t+\kappa$ and $\delta(z)=z(\psi-1+\kappa-z/2)/2$.
\end{proof}

\subsection{The limiting one-phase profile}\label{sec:setting}
For the acute problem, $\varphi^*\le\theta\le\pi/2$, where $\varphi^*=1.2026\ldots\approx68.908^\circ$ is the unique root in $(0,\pi/2)$ of $e^{\theta\cot\theta}=1+2\cos\theta-\cos^2\theta$. We write $s=\sin\theta$, $c=\cos\theta$, $k=\cot\theta$, and
\[ \sigma=\psi+\varphi,\qquad \ell=\psi-\varphi,\qquad \chi=\theta-\varphi . \]
Use $F_1(t)=c/s^2+t\Ex(kt)/s^3$ for the one-phase arm, so $\Fm(t)=F_1(t)+\kappa e^{kt}/s$ continues the middle profile. All formulas are read by continuity at $\theta=\pi/2$.

Write $N_1(\theta)=(\theta\Ex(k\theta)/s+c-2)/s$ for the residual $N$ at $\varphi=\psi=0$.

\begin{lemma}[The one-phase endpoint]\label{lem:elem}
For $\varphi^*\le\theta\le\pi/2$ we have $c<c_\circ=(\sqrt3-1)/2$ and
\[
 s^2F_1(\theta)=c+Y=2+sN_1\le2,\qquad
 Y=\frac{E_k(\theta)}s .
\]
In particular $N_1$ vanishes simply at $\varphi^*$ and is negative thereafter, and $e^{k\theta}\le1+2c-c^2$.
\end{lemma}
\begin{proof}
The quantity $c+Y$ is precisely the decreasing function $D$ of \Cref{lem:phistar}, with $D(\varphi^*)=2$ and $D'<0$ by \eqref{eq:end-arm-derivative}. Finally $e^{k\theta}=1+cY$. The comparison angle for the width estimate below is $\alpha=\arccos c_\circ$, exactly half the angle $\theta_+$ of \Cref{sec:theta-plus}. The second comparison in \Cref{lem:half-angle-times} gives
\[
 \alpha\cot\alpha>\log(1+2c_\circ-c_\circ^2).
\]
Thus $\alpha<\varphi^*$ by \Cref{lem:phistar}, giving $c<c_\circ$ even at the endpoint.
\end{proof}
For orientation, $\cos\varphi^*\approx0.359862$ and $\sin\varphi^*\approx0.933006$. The width proof below uses only $c<c_\circ$.

\section{The direction of crossing}\label{sec:hand-unique}
To prove uniqueness we need to know the direction in which $N$ crosses zero along $T=0$. It suffices to compute the derivative at a common zero. Two successive upward crossings would require the function to return from positive to negative values in between. This local test applies on both sides of $\pi/2$ as long as the cuts have the Gerver order.

For this calculation take $0<\theta<\pi$, $0<\varphi<\psi\le\theta/2$ and use the arm formulas regardless of whether the candidate is a cap. Write $\chi=\theta-\varphi$, $\sigma=\varphi+\psi$, $\ell=\psi-\varphi$ and $L=\theta-\sigma$. Use $\Fm$ and $\delta$ from \Cref{prop:closed}, which apply for either sign of $k$. Thus $F=\Fm$ up to $\theta-\psi$ on the core, and $F(x)=\Fm(x)+\delta(x-\theta+\psi)/s$ thereafter. Set $f=\tau+sF$, $u=F(\varphi)$, $v=F(\chi)$ and $h=1-F(\psi)$. The three residuals are $P$ and the two components of $W$,
\[
 \begin{aligned}
 P&=\sin\chi\, f(\varphi)-\sin\varphi\, f(\chi)-\tfrac12(1+\cos\varphi),\\
 W&=N+iT=\int_\psi^\chi(F(x)-1)e^{i(x+\varphi)}\,dx-sue^{i\theta}.
 \end{aligned}
\]
Here $P=0$ is \eqref{eq:P}. Write $Z_T=\operatorname{Im}Z$, $Z_D=\operatorname{Im}(e^{-i\theta}Z)$, so $W_D=cT-sN$ is the clearance integral in \eqref{eq:clearance-integral} evaluated at $\chi$. We will differentiate first at fixed $\kappa$, then allow $\kappa$ to vary so as to maintain continuity. Write $-m$ and $hn$ for the two cut derivatives of $P$, $hB$ for the $\psi$ derivative of $W$, and $\mathcal V$ for the response of $W$ to the initial displacement. Explicitly,
\[
 m=v\sin\chi+\tfrac12u\sin\varphi,\qquad n=\tfrac12e^{k\ell}\sin\varphi,\qquad
 B=e^{i\sigma}+\tfrac12(e^{-i\ell}-e^{k\ell}),\qquad \mathcal V=\partial_\kappa W.
\]

\begin{lemma}[Crossing in the Gerver order]\label{lem:gerver-crossing}
At a zero of $P,W$ suppose $u,v,h>0$ and
\begin{equation}\label{eq:gerver-test}
 svP_\kappa>m\mathcal V_T,\qquad
 u\sin\sigma<v\sin L,\qquad
 \mathcal V_D+(u/v)\mathcal V_T<0 .
\end{equation}
Then $P=T=0$ locally determines $\kappa,\varphi$ as functions of $\psi$, and $N$ has strictly positive derivative along this curve. In particular the zero is simple.
\end{lemma}
\begin{proof}
\emph{Changing the cuts.}
At fixed $\kappa$ write the correction to $sF(x)$ for $x\ge\theta-\psi$ as
\[
 \frac12\int_{\theta-\psi}^x e^{k(x-t)}\big(\Fm(\theta-t)-1\big)\dd t .
\]
Only the lower limit depends on $\psi$. Hence $s\partial_\psi F(x)=-he^{k(x-\theta+\psi)}/2$ beyond the cut. The correction vanishes at the cut, so splitting the moment there produces no boundary term. Differentiating the residuals, using the endpoint arm equations for the $\varphi$ variation, gives
\begin{equation}\label{eq:gerver-differential}
 \partial_\varphi(P,W)=(-m,iW-u-ve^{i\theta}),\qquad
 \partial_\psi(P,W)=(hn,hB).
\end{equation}
For example, in $W_\psi$ the moving endpoint gives $he^{i\sigma}$. The change in the arm contributes
\[
 -\frac h{2s}e^{i(\theta-\ell)}E_{k+i}(\ell)
 =\frac h2(e^{-i\ell}-e^{k\ell}),
\]
since $s(k+i)=e^{i\theta}$.

\emph{Changing the initial value.}
Differentiation in $\kappa$ gives
\begin{equation}\label{eq:gerver-response}
 \begin{aligned}
 \mathcal V_D&=-\int_\psi^\chi\partial_\kappa F(x)\sin(\chi-x)\,dx<0,\\
 \mathcal V_T&=e^{k\varphi}\big(\sin(\theta-2\varphi)-s\big)
 -\int_\varphi^\psi\frac{e^{kt}}s\big(\sin(\varphi+t)-\tfrac12\sin(t-\varphi)\big)\,dt .
 \end{aligned}
\end{equation}
The first sign follows because both the exponential profile and its correction in \eqref{eq:arm-correction} have nonnegative derivatives in $\kappa$, with the first strictly positive. The response of the uncorrected arm to its initial value is exponential. Its projection onto the wall has a useful primitive,
\begin{equation}\label{eq:acute-response}
 \mathcal E(t)=e^{kt}\sin(\theta-t),\qquad
 \mathcal E'(t)=-e^{kt}\sin t/s,\qquad
 D_t=\mathcal E(t)-\mathcal E(\theta-t).
\end{equation}
Here the subscript of $D_t$ is its argument. Thus $sD_\varphi=\int_\varphi^\chi e^{kx}\sin x\dd x$. This is the contribution to $sP_\kappa$ before the last phase corrects the arm. Including that correction gives
\begin{equation}\label{eq:gerver-phase-response}
 s e^{-k\varphi}P_\kappa
 =\int_0^{\theta-2\varphi}e^{kt}\sin(\varphi+t)\dd t
   -\frac{\sin\varphi}4\int_0^{2\ell}e^{kt}\dd t
 \ge\frac34\int_0^{\theta-2\varphi}e^{kt}\sin(\varphi+t)\dd t>0 .
\end{equation}
Here $2\ell\le\theta-2\varphi$ and $\sin(\varphi+t)\ge\sin\varphi$. For the second line of \eqref{eq:gerver-response} use the same primitive shifted by $\varphi$ to integrate the exponential part from $\varphi$ to $\chi$, then subtract its part up to $\psi$. Interchanging the integrals in the correction gives the term involving $\tfrac12\sin(t-\varphi)$.

\emph{Following the common zero curve.}
The first inequality of \eqref{eq:gerver-test} makes the two equations $P=T=0$ nonsingular in $\kappa,\varphi$. Differentiating along their common zero curve gives
\[
 (svP_\kappa-m\mathcal V_T)\kappa'=h(mB_T-svn),\qquad
 sv\varphi'=hB_T+\mathcal V_T\kappa'.
\]
Here $B_T=\sin\sigma-\frac12\sin\ell>\frac12\sin\sigma$ since $\sin\sigma-\sin\ell=2\cos\psi\sin\varphi>0$. Also $e^{-kt}\sin t$ increases up to $\theta$ since its derivative is $e^{-kt}\sin(\theta-t)/s$. Thus
\[
 \sin\chi\sin\sigma=s\sin\psi+\sin\varphi\sin L>se^{k\ell}\sin\varphi ,
\]
so $\kappa'>0$. The same monotonicity gives
$\operatorname{Im}(e^{-i\sigma}B)=(e^{k\ell}\sin\sigma-\sin2\psi)/2\le0$,
or $B_D\le-B_T\sin L/\sin\sigma$. Consequently
\[
 -sN'=W_D'=h\big(B_D+(u/v)B_T\big)
       +\kappa'\big(\mathcal V_D+(u/v)\mathcal V_T\big)<0
\]
by the remaining two inequalities in \eqref{eq:gerver-test}.
\end{proof}

The middle inequality in \eqref{eq:gerver-test} comes from looking at the matching vector in the direction perpendicular to the final normal. This argument works on both sides of the right angle.

\begin{lemma}[Projection of the matching vector]\label{lem:gerver-lengths}
Let $L,\sigma>0$, $\theta=L+\sigma<\pi$, $s=\sin\theta$ and $v>0$. Assume $s>|\cos\theta|$ and
\[
 \int_0^L (Y(x)-1)e^{ix}\dd x=su,\qquad Y(x)-1\le v .
\]
Then $u\sin\sigma<v\sin L$.
\end{lemma}
\begin{proof}
Project onto the direction at angle $L-\pi/2$. The weight $\sin(L-x)$ is nonnegative, so
\[
 su\sin L=\int_0^L(Y(x)-1)\sin(L-x)\dd x\le v(1-\cos L).
\]
Now $s(1+\cos L)-\sin\sigma=s+\cos\theta\sin L>0$. Multiplying by $\sin\sigma$ and using $(1-\cos L)(1+\cos L)=\sin^2 L$ proves the assertion.
\end{proof}

\subsection{Solving for the first cut}
Return to $\varphi^*<\theta\le\pi/2$. We first solve $P=0$ on the open triangle $0<\varphi<\psi<\theta/2$. We then show that $T$ decreases as we move horizontally across the triangle at fixed $\psi$. This gives a graph $\varphi=\Phi(\psi)$ on which we can apply the crossing test. On the edges we use the limiting arm formulas.

\emph{Step 1. The continuity equation.} $P$ is affine in $\kappa$ with $P_\kappa>0$ by \eqref{eq:gerver-phase-response}. So $\kappa=\kappa(\varphi,\psi)$ is unique and analytic. At the value of $\kappa$ where $u=0$, the equation $sF'=1+cF$ makes $F$ positive immediately to the right of $\varphi$. On phase IV the equation becomes $sF'=(1+G)/2+cF$ with $G$ given by reflection from the positive middle profile. Thus $F(\chi)>0$, so at this trial value
\[
 P<\tau(\sin\chi-\sin\varphi)-\tfrac12(1+\cos\varphi)
 =-\cos\chi-\tfrac12(1-\cos\varphi)<0 .
\]
Since $P$ and $u$ both increase with $\kappa$, the root has $u>0$. The same differential equations now give $F'>0$ on each open phase in $[\varphi,\chi]$.

\emph{Constructing the cap.} We now have $f(\varphi)>\tau$ and $g(\varphi)=f(\chi)>\tau$. Thus the proof of \Cref{lem:mono} applies already to these formal arms. They increase in their respective time directions, so the densities are nonnegative. Integrate \eqref{eq:arm} from $y(0)=(0,1)$ and put $D=s^{-1}\int_0^\theta f(t)\cos t\dd t$. Reflection gives $y(\theta)=(-2D,1)$. The lower and upper horizontal segments joining the contact arcs have lengths $2(D+c/s)$ and $2(f(\theta)-D)$, respectively, both positive. Indeed $D$ is the average of $f$ with the weight $\cos t/s\ge0$ on $[0,\theta]$, and $f$ increases from $1/s$ to $f(\theta)$. As in \Cref{prop:Ktheta}, the tangent turns monotonically through $2\pi$ and the support lines have the prescribed normals. This constructs the cap. The arms and initial point determine every boundary point, proving uniqueness in this normalization.

\emph{Step 2. Signs of the derivatives.} Use \eqref{eq:gerver-differential} and \eqref{eq:gerver-response}. In this range $\mathcal V_T<0$: in \eqref{eq:gerver-response} the positive factor $e^{k\varphi}$ multiplies $\sin(\theta-2\varphi)-s<0$, and the integrand is positive. Also $\mathcal V_D<0$.

\emph{Step 3. Monotonicity of $T$.} With $\kappa_\varphi=m/\partial_\kappa P>0$, we get $T_\varphi=N-sv+\kappa_\varphi\mathcal V_T$. Since $F\le v$ on $[\psi,\chi]$, $N<v(s-\sin\sigma)$, so $T_\varphi<-v\sin\sigma<0$ on the whole triangle.

\emph{Step 4. The edges.} For fixed $0<\psi<\theta/2$ we need opposite signs at $\varphi=0$ and $\varphi=\psi$. The response $P_\kappa$ stays positive at both ends by \eqref{eq:gerver-phase-response}. On the diagonal the argument of Step~1 still gives $u>0$. At $\varphi=0$ we have $\kappa=0$ and $u=c/s^2$, which vanishes at the right angle.
\begin{itemize}
\item On the diagonal the correction vanishes. Integrating $sF'=1+cF$ against $\sin(\chi-x)$ gives the identity
\begin{equation}\label{eq:diagonal-moment}
 T(\varphi,\varphi)=-2\sin\varphi\,(\sin\chi-\sin\varphi+su\cos\chi)<0 .
\end{equation}
Indeed $(sF(x)\sin(\chi-x))'=\sin(\chi-x)-F(x)\sin(x+\varphi)$. The identity holds for either sign of $c$. Here $\chi>\varphi$ and $\chi\le\pi/2$, which give the displayed sign.
\item On $\varphi=0$, integrating $T_\psi$ from \eqref{eq:gerver-differential} gives
\[
 T(0,\psi)=\tfrac12\int_0^\psi(1-F_1(x))\sin x\,dx .
\]
To see positivity, write $\langle F_1\rangle_{w,b}$ for its weighted mean with weight $w$ on $[0,b]$. With $b=\theta/2$ we have
\[
 \langle F_1\rangle_{\sin x,b}\le\langle F_1\rangle_{x,b}
 \le\langle F_1\rangle_{\theta-x,\theta}
 \le\langle F_1\rangle_{\sin(\theta-x),\theta}<1 .
\]
The first and third comparisons follow from the decrease of $\sin x/x$ and the increase of $F_1$. For the middle comparison apply convexity on $[0,x]$ and then integrate over $x$,
\[
 4\int_0^{\theta/2}tF_1(t)\dd t
 =\int_0^\theta xF_1(x/2)\dd x
 \le\int_0^\theta\int_0^x F_1(t)\dd t\dd x
 =\int_0^\theta(\theta-t)F_1(t)\dd t .
\]
The two weights here have the same mass. The last bound is the one-phase moment $\int_0^\theta(1-F_1(x))\sin(\theta-x)\dd x=-sN_1(\theta)>0$. Shortening $[0,b]$ to $[0,\psi]$ can only decrease the first mean.
\end{itemize}
Hence $\{T=0\}$ is the graph of an analytic $\Phi:(0,\theta/2)\to\R$ with $0<\Phi(\psi)<\psi$.

\emph{Step 5. Upward crossing.} At a zero of $h_N(\psi)=N(\Phi(\psi),\psi)$, \eqref{eq:contact-signs} gives $h>0$ and $v>1$. With $L=\theta-\sigma$, the two matching equations are precisely the complex moment in \Cref{lem:gerver-lengths} for $Y(x)=G(\varphi+x)$, by reflection. Step~1 gives $Y\le v$ and \Cref{lem:elem} gives $s>c$, so the projection proves the middle inequality of \eqref{eq:gerver-test}. Step~2 gives the others. By \Cref{lem:gerver-crossing} every zero has $h_N'>0$, so there is at most one. At such a zero the Jacobian is $-T_\varphi h_N'>0$.

\section{Existence and uniqueness at a fixed angle}\label{sec:exist}
We now locate the crossing on the graph $\varphi=\Phi(\psi)$ just constructed. Put $H_*=\theta/2$. At $\psi=0$ the graph starts at the origin since $0<\Phi(\psi)<\psi$. It must reach $\varphi+\psi=H_*$ before $\psi=H_*$. Otherwise $\varphi$ would tend to zero there, contrary to $T(0,H_*)>0$ by Step~4. We work up to the first such intersection.

\paragraph{A bound along $T=0$.}
Write $u=F(\varphi)$ and $v=F(\chi)$. Since $F_1(0)=c/s^2$ and $F_1^\prime(t)=e^{kt}/s^3$, we have $F_1(t)\ge c+t$.
For the estimates below take $0\le\varphi\le\psi$ and $\sigma=\varphi+\psi\le H_*$. By Steps~3 and~4, $\kappa(0,\psi)=0$ and $\kappa_\varphi>0$ in the interior, so $\kappa\ge0$. On phases II--III, $F=F_1+\kappa e^{kt}/s$. On phase IV, $sF'=cF+(1+G)/2\ge1/2$. In particular
\[
 v\ge c+\theta-\psi+(\psi-\varphi)/2\ge c+3\theta/4\ge3\pi/8>1 ,
\]
where $c+3\theta/4$ decreases since $s>3/4$.

The phase equation also controls the starting height. Substituting $f=\tau+sF$ in $P=0$ and using $\tau s=1-c$ gives
\[
 su\sin\chi=c\cos\varphi+s(1+v)\sin\varphi+\tfrac12(1-\cos\varphi).
\]
Since $\sin\chi\le\cos\varphi$ and $v>1$, we have $u\ge c+2\varphi$.

\emph{Response to moving the first cut.}
In Step~3 we only used the sign of the response $\kappa_\varphi\mathcal V_T$. Keeping its size gives a second bound on the cut from the same derivative. Indeed $P_\kappa\le e^{k\varphi}\sin\chi$ by \eqref{eq:gerver-phase-response} and \eqref{eq:acute-response}, so $\kappa_\varphi=m/P_\kappa\ge ve^{-k\varphi}$. In \eqref{eq:gerver-response} use $\sin(\theta-2\varphi)\le s\cos(2\varphi)$ and $\sin(t-\varphi)\le\sin(t+\varphi)$. The two contributions cover adjacent arcs,
\[
 -e^{-k\varphi}\mathcal V_T
 \ge s(1-\cos(2\varphi))+\frac{\cos(2\varphi)-\cos\sigma}{2s}
 \ge\frac s2(1-\cos\sigma).
\]
In $N$ bound $F$ by $v$ and drop $-suc$, giving $N\le(v-1)(s-\sin\sigma)$. Thus with $v_*=3\pi/8$,
\[
 -\frac{T_\varphi}s
 \ge 1+(v_*-1)\sin\sigma+\tfrac12(1-\cos\sigma)
 >\max\{1,3\sigma/2\}\qquad(0<\sigma\le\pi/4).
\]
Indeed the middle expression has slope less than $3/2$. At $\pi/4$ the sine and cosine coincide, so its excess over $3\sigma/2=v_*$ is $(3/2-v_*)(1-\sin(\pi/4))>0$.

Integrate at fixed $\psi$ from zero to the graph, using $\sigma\ge\psi$. By Step~4,
\[
 s\varphi\max\{1,3\psi/2\}<T(0,\psi)
 \le\tfrac12\int_0^\psi(1-c-t)\sin t\dd t .
\]
Here $\psi\le H_*<1-c$ since $\theta\le\pi/2-c$ and $c<c_\circ<2-\pi/2$. Using $\sin t\le t$ gives the first bound below. Using also $1-c-t\le(1-c)(1-t)$ and dividing by $3\psi/2$ gives the second,
\begin{equation}\label{eq:acute-phase-bound}
 s\varphi\le\frac{\psi^2}4\left(1-c-\frac{2\psi}3\right)
 \le\frac{(1-c)^3}{12},\qquad
 \frac{s\varphi}{1-c}<\frac\psi6\left(1-\frac{2\psi}3\right)\le\frac1{16}.
\end{equation}
The first integral is largest at $\psi=1-c$, and the quadratic in the second estimate peaks at $\psi=3/4$.

\begin{lemma}[Endpoint gap from the two moments]\label{lem:five-endpoint-gap}
Let $0<L\le\theta/2\le\pi/4$, $u\ge0$ and $z(x)\ge\min\{1,(1+u+x)/2\}$ on $[0,L]$. Suppose the kernels of \eqref{o:A:eq:linmatch} satisfy, for some $\xi\ge0$,
\[
 u+\xi\ge\int_0^L K_L z,\qquad
 1-V\ge\int_0^L(1-W_L)z+\xi .
\]
Then $V<\cos\theta+\theta-L$.
\end{lemma}
\begin{proof}
An error in the first moment is harmless if the second gains at least as much. Indeed $z\ge(1+x)/2$, so \eqref{eq:five-kernel-minorants} and symmetry give
\[
 u+\xi\ge\int_0^L\frac{x(L-x)}L\,\frac{1+x}2\dd x
 =w(L):=\frac{L^2(1+L/2)}{12}.
\]
Since $w(L)+L<1$, we now have $z+\xi/2\ge(1+w(L)+x)/2$. Since $0\le1-W_L\le1$, adding $\xi/2$ to $z$ increases the second integral by at most $L\xi/2\le\xi$. Hence
\[
 \frac{1-V}L\ge\frac12\int_0^1 t^2(1+w(L)+Lt)\dd t
 =\frac{1+w(L)}6+\frac L8 .
\]
As $\theta+\cos\theta$ increases, it suffices to take $\theta=2L$ and prove
\[
 \frac{2\sin^2 L}{L}<1+\frac{1+w(L)}6+\frac L8 .
\]
The most demanding angle is the right angle. Indeed the left side is $\int_0^2\sin(tL)\dd t$. By the chord of the cosine its derivative is at least $\int_0^2t(1-t/2)\dd t=2/3$, whereas the derivative of the right side $f(L)$ is $1/8+w'(L)/6<1/4$ since $L<1$.

At $L=\pi/4$ the left side is $1/L$. Both $f(L)$ and $-1/L$ increase with $L$, and $\pi/4\ge\ell_\circ$ by \eqref{eq:diagonal-time}. Thus we may replace $L$ by $\ell_\circ$. With $p=\tan(\pi/8)=\sqrt2-1$ we have $1/\ell_\circ=1+2p/3$ and $p^2=1-2p$, giving
\[
 f(L)-\frac1L\ge f(\ell_\circ)-\frac1{\ell_\circ}
 =\ell_\circ^3p^4\left(\frac1{144}+\frac{\sqrt2}{81}\right)>0 .
\]
\end{proof}

\paragraph{The sign at the boundary.}
At the intersection with $\sigma=H_*$ put $L=\theta-\sigma=H_*$, $X(x)=F(\varphi+x)$, $Y_*(x)=G(\varphi+x)$ and $z=-Y_*'$ on $[0,L]$. Reflection and $X(x)\ge u+x$ give
\[
 V:=Y_*(L)=X(\psi-\varphi)\ge u+\psi-\varphi\ge c+\theta-L .
\]
But $sz=cY_*+\mathsf T$, where $\mathsf T=(1+X)/2$ before $\psi-\varphi$ and $\mathsf T=1$ afterward. Thus $z\ge\min\{1,(1+u+x)/2\}$.

Suppose $N\le0$. Since $T=0$, the cosine and sine residuals of \eqref{eq:Mstar} are $cN$ and $sN$. Put $\xi=-sN/(1-\cos L)\ge0$. Integration by parts, keeping the residuals in \eqref{o:A:eq:linmatch}, gives
\[
 1-V=\int_0^L(1-W_L)z+\xi,\qquad
 \int_0^L K_L z=su+\left(\sin L-\frac cs(1-\cos L)\right)\xi\le u+\xi .
\]
Indeed the second identity subtracts $\cot(L/2)$ times the sine moment from the cosine moment. Now \Cref{lem:five-endpoint-gap} contradicts the lower bound on $V$. Hence $N>0$ at the intersection.

\begin{remark}[Leading order]\label{rem:lead}
Put $d=\theta-\varphi^*$. Write $\Lambda_1=F_1(0)-1=(c-s^2)/s^2<0$. The affine equation \eqref{eq:P} is nonsingular at the origin, so \Cref{prop:uniform} gives analytic functions of both phases there. On $\varphi=0$, $\kappa=0$ and $T(0,\psi)=\tfrac12\int_0^\psi(1-F_1(t))\sin t\dd t$ by Step~4. Here $F_1(t)=(f_\theta(t)-\tau)/s$. At the origin \eqref{eq:gerver-differential} gives $N_\psi=-\Lambda_1$ and $T_\varphi=N_1-sF_1(\theta)=-2/s$, since $\mathcal V_T=0$. Taylor expansion on $0\le\varphi\le\psi$ now gives
\[ N=N_1(\theta)-\Lambda_1\psi+O(\psi^2+\varphi),\qquad T=-\frac{\Lambda_1}{4}\psi^2-\frac{2}{s}\varphi+O(\psi^3+\psi\varphi). \]
Along any solution approaching the origin, $T=0$ first gives $\varphi=O(\psi^2)$. Substituting in $N=0$ and using the simple zero of $N_1$ gives the two limits
\[
 \frac{\psi}{d}\longrightarrow\frac{N_1'(\varphi^*)}{\Lambda_1(\varphi^*)}\approx1.98,
 \qquad
 \frac{\varphi}{\psi^2}\longrightarrow
 \left.\frac{s^2-c}{8s}\right|_{\theta=\varphi^*}\approx0.0684 .
\]
For comparison, substituting the right-angle cuts of \Cref{rem:phase-locations} gives $\psi/d\approx1.85$ and $\varphi/\psi^2\approx0.0844$.
\end{remark}

\begin{proof}[Proof of \Cref{thm:exist,prop:fp-unique}]
By \Cref{lem:elem} the residual starts at $N_1(\theta)<0$. The change of sign gives a zero with $\sigma<H_*$. Step~5 gives uniqueness on the whole graph and a positive Jacobian, so the implicit function theorem gives real analytic dependence on $\theta$, including at $\pi/2$. The bounds follow from \eqref{eq:acute-phase-bound}.

To identify the limit at $\varphi^*$, apply the implicit function theorem at the origin. There $P_\kappa=s>0$ and, after eliminating $\kappa$, $T_\varphi=-2/s$, $T_\psi=0$ and $N_\psi=1-c/s^2>0$ by \Cref{rem:lead}. Since $N_1'(\varphi^*)<0$, the local solution has $\psi'(\varphi^*)>0$, $\varphi'(\varphi^*)=0$ and $\varphi/\psi^2$ tending to the positive limit in \Cref{rem:lead}. It therefore lies on our graph just above $\varphi^*$ and agrees with the unique zero.
\end{proof}

\section{Arm correction and width conditions}\label{sec:hand-crude}\label{sec:hand-width}
\begin{lemma}[Correction to the one-phase arm]\label{lem:crude}
At the solution of \Cref{thm:exist}, $0\le s(1+c)\kappa<1/7$.
\end{lemma}
\begin{proof}
We have $\kappa\ge0$ by \Cref{sec:exist}. Since $F(\psi)<1$ by Step~5 of \Cref{sec:hand-unique}, we have $G<1$ on phase IV. Thus $\delta\le0$ by $\delta'=k\delta+(G-1)/2$ and $\delta(0)=0$.

We estimate $\kappa$ directly from the phase equation. The one-phase profile misses the matching condition by an amount of order $\varphi$, while changing its initial value still has an effect of order one. To compare the two, put
\[
 p=\frac{(1+c)\varphi}s=\frac{s\varphi}{1-c}<\frac1{16},
 \qquad E=e^{k\theta}\le(1+c)^2
\]
by \eqref{eq:acute-phase-bound} and \Cref{lem:elem}. The initial clearance from half-height and the width margin of the unit-radius niche in \eqref{eq:hamm-unit-niche} have a common factor
\[
 j(c)=1-2c-c^2=s^2(1-2F_1(0)).
\]
Moving the switch consumes this clearance in two ways, by increasing the arm and by shortening the angle. Both losses are at most four times the projected displacement. In fact $2c(1+c)\le1$ and \eqref{eq:acute-phase-bound} give
\begin{equation}\label{eq:acute-initial-clearance}
 j(c)\ge(1-c)^2/3>4s\varphi .
\end{equation}
Here $\psi<1-c$ makes the cubic bound strict. Since $E\le1+2c-c^2=2s^2-j(c)$, we have $2s^2 F_1'(t)=2e^{kt}/s\le4s$. Also $|j'|\le4$ on $[0,1]$ and $\sin(\theta-t)\le s$ for $0\le t\le\varphi$. Hence throughout this interval
\begin{equation}\label{eq:acute-shared-clearance}
 \min\big\{s^2(1-2F_1(t)),\,j(\cos(\theta-t))\big\}
 \ge j(c)-4st>0 .
\end{equation}

For $f_1=\tau+sF_1$ let $P_0(t)$ be the residual of \eqref{eq:P} on the one-phase profile,
\[
 P_0(t)=\sin(\theta-t)f_1(t)-\sin t\,f_1(\theta-t)-\tfrac12(1+\cos t).
\]
It vanishes at zero. Use $sf_1'=cf_1+\tau$. Then use $F_1(t)\le1/2$ from \eqref{eq:acute-shared-clearance}, $F_1(\theta-t)\le F_1(\theta)$ and $\sin(\theta-t)\le s$. This gives, for $0\le t\le\varphi$,
\[
 -P_0'(t)=\big(F_1(t)-\tfrac12\big)\sin t+F_1(\theta-t)\sin(\theta-t)
 \le sF_1(\theta)\le2/s .
\]
By \eqref{eq:acute-response} the corrected equation is
\[
 0=P_0(\varphi)+\kappa D_\varphi-\delta(\ell)\sin\varphi .
\]
Since the exponential is convex, the sum of its values at reflected points is largest at the endpoints. Thus
\[
 -\frac{\dd D_t}{\dd t}=\frac{e^{kt}\sin t+e^{k(\theta-t)}\sin(\theta-t)}s
 \le e^{kt}+e^{k(\theta-t)}\le1+E\le2(1+c)
\]
by \Cref{lem:elem}. Starting from $D_0=s$, we obtain $D_\varphi\ge s(1-2p)$. Integrating the bound for $-P_0'$ now gives
\begin{equation}\label{eq:acute-perturb}
 \kappa D_\varphi\le-P_0(\varphi)\le2\varphi/s,\qquad
 s(1+c)\kappa\le\frac{2p}{1-2p}<\frac17 .
\end{equation}
\end{proof}

When the first switch is at zero, the width threshold in \eqref{eq:Wbal} is $(2+c)/s$. The margin above this threshold has a concavity property on the whole acute range.

\begin{lemma}[Concavity of the width margin]\label{lem:width-margin}
For $0\le c<1$, write $\theta=\arccos c$ and $s=\sin\theta$. Then
\[
 \mathcal D(c)=sH(\theta)-c-2
\]
is strictly concave.
\end{lemma}
\begin{proof}
Put $z=\theta-sc$ and $Q=z/s^3$. By \Cref{lem:hamm},
\[
 \mathcal D(c)=s\theta+\frac1Q-2,\qquad
 \frac{\dd^2}{\dd c^2}(s\theta)=-Q .
\]
Thus it suffices to bound the curvature of $1/Q$ by $Q$. To do this, rescale the circular segment of area $z$ to a fixed interval. Substituting $t=c+(1-c)x$ in $z=2\int_c^1\sqrt{1-t^2}\dd t$ gives
\[
 Q=\frac{J(p)}{1+c},\qquad p=\frac{1-c}{1+c},\qquad
 J(p)=2\int_0^1\sqrt{(1-x)(1+px)}\dd x .
\]
Normalize the integrand of $J$ to a probability density and write $\langle\cdot\rangle$ for its average. With $T=x/(1+px)$, differentiation gives
\[
 \frac{2J'}J=\langle T\rangle,\qquad
 \frac{-4J''}J=\langle T^2\rangle,\qquad
 4J(1/J)''=2\langle T\rangle^2+\langle T^2\rangle .
\]
The density decreases since $p\le1$. Thus the second moment of $T\le x$ is no larger than that of the uniform distribution. By Cauchy--Schwarz,
\[
 4J(1/J)''\le3\langle T^2\rangle\le3\int_0^1 x^2\dd x=1<J^2 ,
\]
where the last inequality follows by bounding the square root below by $1-x$.
Since $1/Q=(1+c)/J(p)$, the first derivative terms cancel on differentiating twice, leaving
\[
 \frac{\dd^2}{\dd c^2}\frac1Q
 =\frac{4(1/J)''(p)}{(1+c)^3}<\frac{J(p)}{1+c}=Q .\qedhere
\]
\end{proof}

\begin{proposition}[Width conditions]\label{prop:Wproof}\label{rem:D}
The solution of \Cref{thm:exist} satisfies \eqref{eq:WG} and \eqref{eq:Wbal}.
\end{proposition}
\begin{proof}
The two width tests differ by one unit in the numerator of the same threshold,
\[
 \Xi_j(t)=\frac{j+\cos t}{\sin t},\qquad
 -\Xi_j'(t)=\frac{1+j\cos t}{\sin^2 t},\qquad j=1,2 .
\]
Since $\Xi_1(t)=\cot(t/2)$ and $s\Xi_j(\theta)=j+c$, the margins before moving the switch are
\[
 D_1=\int_0^\theta f(t)\cos t\dd t-1,\qquad
 D_2=sH(\theta)-2-c=\mathcal D(c).
\]
Moving the switch from zero to $\varphi$ replaces $\theta$ by $\chi$ in both tests. Since $-\Xi_2'\ge-\Xi_1'$, it suffices to show
\[
 s\big(\Xi_2(\chi)-\Xi_2(\theta)\big)<\min(D_1,D_2).
\]

\emph{Cost of moving the switch.}
On $[\chi,\theta]$, \eqref{eq:acute-shared-clearance} puts $\cos t$ below the positive zero $\sqrt2-1$ of $1-2x-x^2$. Thus $-\Xi_2'(t)\le(3+\sqrt2)/2<4/\sqrt3$. By the cubic bound in \eqref{eq:acute-phase-bound},
\[
 s\big(\Xi_1(\chi)-\Xi_1(\theta)\big)
 \le s\big(\Xi_2(\chi)-\Xi_2(\theta)\big)
 <\left(\frac{1-c}{\sqrt3}\right)^3 .
\]

\emph{Available width.}
For $D_1$, integrate the increase of the arm against the remaining cosine mass. The arm increases by \Cref{lem:mono}, and on phases II--III we have $f'=kf+\tau/s\ge1/s^2$. These phases have combined length $\theta-\sigma>\theta/2\ge s/2$. Keeping just their first $s/2$ gives
\[
 D_1=\int_0^\theta f'(t)(s-\sin t)\dd t
 \ge\int_0^{s/2}\frac{s-\varphi-x}{s^2}\dd x
 =\frac38-\frac{\varphi}{2s}\ge\frac13 ,
\]
since $\varphi/s\le(1-c)^2/(12(1+c))$.

For $D_2$ the cubic scale is dictated by the half-angle $c_\circ$, since $1-c_\circ=\sqrt3\,c_\circ$. Indeed $\mathcal D(c)$ is concave by \Cref{lem:width-margin}, whereas the cubic bound on the cost is convex. At zero \eqref{eq:diagonal-time} gives $\mathcal D(0)=H(\pi/2)-2>1/5>1/(3\sqrt3)$. At $c=c_\circ$ even the niche of radius one suffices. By \eqref{eq:hamm-unit-niche},
\[
 \mathcal D(c_\circ)\ge c_\circ(1-2c_\circ-c_\circ^2)
 =c_\circ^3=\left(\frac{1-c_\circ}{\sqrt3}\right)^3 .
\]
Thus both margins cover the loss throughout the interval, proving \eqref{eq:WG} and \eqref{eq:Wbal}.
\end{proof}

\section{Height of the niche}\label{sec:cont}
\begin{proposition}[Height of the five-phase path]\label{prop:q2}
At the solution of \Cref{thm:exist}, $\max q_2<1$.
\end{proposition}
\begin{proof}
Compare the heights at $b=\theta/2$, where the vertical velocity changes sign by \Cref{lem:mono} and reflection. The identity $q=E_D-sGv_\beta$ and the velocity $E_D'=(1-\rho_\beta)u_t$ give
\[
 q_2(b)=sF(b)\sin b+\int_0^b(1-\rho_\beta)\sin t\,dt .
\]
For the one-phase profile the same formula gives the height $Q_0$ with $F_1$ in place of both $F$ and $\rho_\beta$. By \Cref{lem:inK}, $Q_0\le\pi/4$, including the right angle by continuity.

The change in the integral can only lower the height. Indeed on the first phase $\rho_\beta=1/2>F_1$ by \eqref{eq:acute-shared-clearance}. On the second phase $\rho_\beta=(1+F)/2\ge F$ since $F(\psi)<1$, and on the third $\rho_\beta=F$. On both of these phases $F=\Fm\ge F_1$ because $\kappa\ge0$.

It remains to bound the increase of the arm at the midpoint. Since $e^{kb}\le1+c$ by \Cref{lem:elem} and $\sin b\le s$, \Cref{lem:crude} gives
\[
 q_2(b)-Q_0\le s(F(b)-F_1(b))\sin b
 =\kappa e^{kb}\sin b\le s(1+c)\kappa<1/7 .
\]
Since $1/7<1-\pi/4$, the path stays below the ceiling.
\end{proof}

\chapter{Guide to the Key Inequalities}\label{o:app:cert}
\makeatletter\let\sofa@oddhead\@oddhead\def\@oddhead{{\slshape APPENDIX~B. GUIDE TO THE KEY INEQUALITIES}\hfil\thepage}\makeatother
The decimal values in the text help locate the transitions. The proofs depend on which of two quantities is larger, often over a whole interval of angles. The table gives a guide to these comparisons.

\begin{longtable}{@{}>{\raggedright\arraybackslash}p{0.33\textwidth}>{\raggedright\arraybackslash}p{0.63\textwidth}@{}}
\toprule
Question & Decisive comparison\\
\midrule
\endhead
\bottomrule
\endfoot
\multicolumn{2}{@{}l}{\emph{Constructing the candidates}}\\*
Where do the five phases match? &
The two moments force a single crossing for acute angles. The same derivative test controls the Gerver order on either side of $\pi/2$ (\Cref{lem:gerver-crossing,lem:five-endpoint-gap,sec:exist,sec:five-count}).\\
\addlinespace
Do the inner walls clear the proposed boundary? &
The clearance has a double zero at the join and the forcing changes sign once. Projection separates the opposite tail (\Cref{lem:five-clearance,lem:tail-separation,o:A:lem:rectangle}).\\
\addlinespace
Where does the three-phase branch meet the teardrop? &
Weighted means bound the matching time. Convexity in the excess time then bounds the area at a trial angle (\Cref{lem:time-mean,eq:three-angle-comparison,eq:three-area-envelope}).\\
\addlinespace
Why does the teardrop grow? &
A comparison of normalized sine functions controls the end radius. Each reflected pair of contacts contributes positively even to the derivative of $s\Tarea$ (\Cref{o:A:lem:phase,o:A:lem:star,o:A:lem:Tprime,o:A:lem:sT}).\\
\addlinespace
\multicolumn{2}{@{}l}{\emph{Bounding the competitors}}\\*
Why do the arms have the required signs? &
For acute angles a negative excursion would require a quarter turn. For obtuse angles a comparison with the constant solution separates the two incoming excursions. The time needed for descent excludes further zeros (\Cref{thm:injU,o:lem:C-est,o:prop:C-endsigns}).\\
\addlinespace
Can a shorter turn improve the area? &
In the acute problem the corner lemma completes the turn in both regimes, and the one-phase arm integral quantifies the loss (\Cref{lem:rev2,thm:under,thm:corner}). In the obtuse problem one adds a triangle on the pattern-I side and estimates the end radius on the pattern-II side (\Cref{o:B:thm:gain,o:B:lem:range,o:A:lem:rhoU}).\\
\addlinespace
How wide must the floor be? &
In a single supporting hallway, integration cancels the unknown span between losses at the floor and ceiling. For a set with interval projection, the midpoint walls bound how far the two pieces of a separation can overlap horizontally (\Cref{o:prop:C-floor,o:lem:C-overlap}).\\
\addlinespace
Can an end face have positive length? &
The floor would require more displacement beyond a unit chord than the inner wall can supply (\Cref{lem:floor-envelope,o:thm:C-endall}).\\
\addlinespace
Can two walls at different times interfere? &
The coupled arm inequalities compare the wall and arm integrals with the same kernels for both phase patterns (\Cref{o:B:lem:arms,o:B:lem:kernel,o:B:prop:twotime}).\\
\addlinespace
What controls the pattern-II bound? &
Containment controls the signed area error. The closed-curve estimate controls the second variation, and the edge length controls the loss on rescaling (\Cref{o:A:rem:condII,o:A:lem:closedII,o:A:prop:caheight}). The stationary partial turn is attained by a convex body (\Cref{o:A:rem:attained}).\\
\end{longtable}

\chapter{Table of Symbols}\label{app:symbols}
\makeatletter\def\@oddhead{{\slshape APPENDIX~C. TABLE OF SYMBOLS}\hfil\thepage}\makeatother
Unless specified otherwise we use the frame of pattern~I. For pattern~II we center the strip and reverse the order of the normals (\Cref{o:A:sec:patII-frame}).

{\small
\renewcommand{\arraystretch}{1.11}
\begin{longtable}{@{}>{\raggedright\arraybackslash}p{0.28\textwidth}>{\raggedright\arraybackslash}p{0.66\textwidth}@{}}
\toprule
Symbol & Meaning\\\midrule
\endfirsthead
\toprule
Symbol & Meaning\\\midrule
\endhead
\multicolumn{2}{@{}l}{\emph{Angles and constants}}\\*
$\theta$ & turning angle of the hallway, $0<\theta<\pi$\\
$s,\ c,\ k$ & $\sin\theta$, $\cos\theta$, $\cot\theta=c/s$; for $\theta>\pi/2$, $c<0$ and $|c|=-\cos\theta$\\
$\bar c$ & $|c|/s^2$, for $\theta>\pi/2$\\
$\tau,\ \tau^{-1}$ & $\tan\frac\theta2=\frac{1-c}{s}$ and $\cot\frac\theta2$\\
$\gamma$ & $\pi-\theta$, for $\theta>\pi/2$\\
$E$ & $e^{\theta\cot\theta}$\\
$d_\theta$ & $2\cot(\theta/4)$, span bound after closing gaps for $\theta>\pi/2$\\
$\omega,\ \varepsilon$ & net rotation and deficit, with $\varepsilon=\theta-\omega$ next to pattern~I, and $\varepsilon=\omega-(\theta-\pi)$ next to pattern~II (\Cref{o:A:lem:redU})\\
$\varkappa$ & $\gamma-\varepsilon=-\omega$, the angle turned in a partial motion next to pattern~II (\Cref{o:A:sec:underII})\\
$\Delta(\varepsilon),\ \tau_\varepsilon$ & $\tan\frac\varepsilon2-\frac\varepsilon2$, the corner-cut error, and $\tan\frac\varepsilon2$\\
$\Omega$ & the partial turns $\sin\varepsilon\le\min(3/5,\sin\theta)$ next to pattern~I (\Cref{o:B:lem:range})\\
$u_\varphi,\ v_\varphi$ & $(\cos\varphi,\sin\varphi)$ and $(-\sin\varphi,\cos\varphi)$; $e_1,e_2$ the standard basis, except in \Cref{o:ch:T,o:A:sec:patII,o:A:sec:underII}, where $e_1(t),e_2(t)$ are the pattern-II wall normals\\
$p\x q$ & $p_1q_2-p_2q_1$\\
$\alpha(t),\ \beta(t)$ & outer-wall normal angles at time $t$: $\frac\pi2-\theta+t$ and $\frac\pi2+t$\\
$\ua,\ \ub,\ \va,\ \vb$ & $u_{\alpha(t)}$, $u_{\beta(t)}$, $v_{\alpha(t)}$, $v_{\beta(t)}$\\
$J$ & $\alpha([0,\omega])\cup\beta([0,\omega])$ for an $\omega$-cap, the arc $[\pi/2-\theta,\pi/2+\theta]$ for a full turn\\
$\varphi^*$ & critical angle $68.908\ldots^\circ$ (\Cref{lem:phistar})\\
$\theta_1,\theta_2$ & change of five-phase type at $93.757\ldots^\circ$ and passage to three phases at $109.721\ldots^\circ$ (\Cref{o:A:thm:fam3,o:A:thm:fam5})\\
$\theta_c,\theta_3$ & equal areas at $136.672\ldots^\circ$ and end of the three-phase construction at $141.477\ldots^\circ$ (\Cref{o:ch:G})\\
$M_0$ & $\Garea(\theta_c)=\Tarea(\theta_c)=1.8674\ldots$\\
$M_{\rm lb}(\theta)$ & $\Garea(\theta)$ on $(\frac\pi2,\theta_c]$ and $\Tarea(\theta)$ on $(\theta_c,\pi)$, the obtuse lower bound (\Cref{o:cor:A-lower})\\
$h_+,\ \theta_+$ & $\sqrt3-1$ and $\arccos(-h_+)$, the comparison angle above $\theta_c$ (\Cref{sec:theta-plus})\\
\addlinespace[4pt]
\multicolumn{2}{@{}l}{\emph{Hallways, motions, classes}}\\*
$L_\theta,\ H_\theta,\ V_\theta$ & the hallway and its first and second arms (\Cref{def:intro-hallway})\\
$\mathbb L,\ \mathbb L_\alpha,\ \mathbb L_\beta$ & $L_0(0)$ and the parts of its second and first arms beyond the inner corner (\Cref{o:def:A-motion})\\
$L_t(y)$ & the copy of the hallway rotated by $t$ with outer corner $y$\\
$\mu(\theta)$ & supremum of the areas of moving sofas in $L_\theta$\\
$P,\ P_\varepsilon,\ \Fan$ & unit strip, rhombus of end strips and fan between the two floors (\Cref{z:sec:fixed})\\
$\mathcal S(\Theta),\ \SI,\ \SII$ & compact sets in $P$ fitting the hallway at all $t\in\Theta$, with $\Theta=[0,\theta]$ for $\SI$ and $[\theta-\pi,0]$ for $\SII$ (\Cref{fw:ch:motions})\\
$\mathcal S_\omega$ & compact sets in $P$ fitting the hallway from $0$ to $\omega$ and lying in an exit strip at $\omega$\\
$\muI,\ \muII;\ \mu^c_{\rm I},\ \mu^c_{\rm II}$ & area suprema in the two full-turn classes, first over all members and then over connected members\\
\addlinespace[4pt]
\multicolumn{2}{@{}l}{\emph{Convex bodies and caps}}\\*
$h_K,\ \sigma_K$ & support function and surface area measure of a convex body $K$\\
$H_K(\psi),\ \face_K(\psi)$ & supporting half-plane and face of $K$ with normal $\psi$\\
$\ell(\varphi,h),\ H_\pm(\varphi,h)$ & line $\{p\cdot u_\varphi=h\}$ and its two closed half-planes\\
cap, grounded cap, tight cap & \Cref{fw:def:cap} and the text after it; regular caps: \Cref{o:sec:B-caps}\\
$a(t),\ b(t)$ & support values $h_K(\alpha(t))$, $h_K(\beta(t))$\\
$L_K(t),\ W_K(t)$ & supporting hallway at time $t$ and its open wedge (\Cref{z:def:supphall})\\
$y_K(t),\ q_K(t)$ & outer and inner corner of $L_K(t)$; $q_K$ is the corner path\\
$w(t)$ & $y_K(t)-q_K(t)=(u_\alpha+u_\beta)/(1+c)$; in \Cref{o:sec:C-floor}, $w=1/s$\\
$V_R,\ V_L;\ \ell_{\rm bot}$ & endpoints of the lower sides (\Cref{z:lem:capfacts}) and floor length for a full turn\\
$T_R,\ T_L;\ \ell_{\rm top}$ & right and left ends of the top edge and its length\\
$\delta K$ & upper boundary of a cap, the arc of $\partial K$ from $V_R$ to $V_L$\\
$\Gamma_K$ & the part of $\partial K$ with normals in $\alpha([0,\theta))\cup\beta((0,\theta])$\\
$X_\alpha(t),\ Z_\beta(t)$ & inner wall intersections with the two floors (\Cref{lem:wedgeends})\\
$X_\beta(t)$ & inner $\beta$-wall intersection with the floor (\Cref{o:sec:B-caps})\\
$\N(K),\ \N_\omega(K)$ & union of the open wedges in \Cref{fw:def:cap}, restricted to $\Fan$ in \Cref{z:def:niche}\\
$\A(K)$ & $|K\setminus\N(K)|$ in \Cref{fw:def:cap} and $|K|-|\N(K)|$ in \Cref{z:def:niche}. The two values agree at a full turn when the fan-restricted niche lies in $K$\\
$A_z(u),\ B_z(u)$ & wall functions $(z-q(u))\cdot\ua(u)$ and $(z-q(u))\cdot\ub(u)$ of a point $z$; $z\in W(u)$ iff both are negative\\
\Xn & $\Hm(\Gamma_K\cap\cl\N(K))=0$\\
\addlinespace[4pt]
\multicolumn{2}{@{}l}{\emph{Arm lengths and phases}}\\*
$c_\alpha,\ c_\beta;\ c^\pm_\alpha,\ c^\pm_\beta$ & contact points of the outer walls with $K$; the ends of the faces\\
$f,\ g$ & arm lengths, $f=(y-c_\alpha)\cdot v_\alpha$ and $g=(c_\beta-y)\cdot v_\beta$\\
$F,\ G$ & normalized arm lengths $(f-\tau)/s$ and $(g-\tau)/s$; in \Cref{sec:op-attained}, the section after it, and \Cref{o:A:sec:patII,o:A:sec:underII}: $f-\tau$ and $g-\tau$\\
$\rho_\alpha,\ \rho_\beta$ & radii of curvature (densities of $\sigma_K$ in the variable $t$)\\
$\Law(x),\ \Law^+(x)$ & $\max(|x|,\frac{1+|x|}2)$ and $\max(x^+,\frac{1+x^+}2)$, the functions of the refined balancing law\\
$\varphi,\ \psi$ & phase angles of the five-phase cap\\
$\lambda,\ \kappa$ & first-phase parameter and initial displacement $f_{\rm m}(0)-1/s$ of the continued middle arm (\Cref{prop:closed,prop:uniform})\\
$E_B,\ E_D$ & offsets $c_\alpha-u_\alpha$, $c_\beta-u_\beta$ tracing the $B$- and $D$-tails during contact (\Cref{def:match})\\
\addlinespace[4pt]
\multicolumn{2}{@{}l}{\emph{Functionals and bounds}}\\*
$\J(\gamma)$ & curve-area functional $\frac12\int\gamma\x d\gamma$\\
(WI) & weak injectivity: $t\mapsto q_K(t)_1$ is nonincreasing\\
$\Q(K)$ & one-phase upper bound $|K|-\J(q_K)$ (\Cref{sec:onephase})\\
$\Q_\omega,\ Q^*_{\rm I}(\theta,\omega)$ & one-phase bound and its maximum (\Cref{thm:under})\\
$\mathcal K^{\rm i}_\theta,\ \Lc_\theta$ & caps satisfying the injectivity and width conditions, and the triples $(K,B,D)$ on which the core-plus-tails functional is defined (\Cref{z:sec:L})\\
$B_K,\ D_K$ & right and left tail bodies of a cap\\
$\Q_\theta(K,B,D),\ \Q^{\rm pen}_m$ & core-plus-tails functional (\Cref{z:def:Q}) and its penalized version ($m$ a split point)\\
$\Q_{\rm II},\ \Q_\varkappa$ & signed areas for full and partial turns in pattern~II\\
$Q^*_{\rm II}(\theta,\varepsilon)$ & maximum of $\Q_\varkappa$ for deficit $\varepsilon=\gamma-\varkappa$ (\Cref{o:A:thm:QmaxU})\\
$\xi$ & extra width on rescaling in pattern~II (\Cref{o:A:sec:patII-two})\\
\eqref{z:eq:W} & width condition separating the tails in $P$ (\Cref{z:lem:D3})\\
$H(\theta)$ & area of the $\theta$-Hammersley sofa (\Cref{lem:hamm})\\
$\Xi(\theta)$ & scaled edge length $2s(2+c)\Phi_+\ell$ of the teardrop (\Cref{o:A:lem:star})\\
$n,\ \delta,\ \Theta_n$ & subdivision count, step $\delta=\omega/n$ and interior nodes $\{j\delta:1\le j<n\}$, with $\omega=\theta$ for a full turn\\
$\sigma_{K,\rm exp}$ & surface area measure outside $\cl\N(K)$ (\Cref{o:sec:C-law})\\
$E_\Theta(K)$ & total positive defect of a polygon cap (\Cref{z:lem:unbal})\\
\addlinespace[4pt]
\multicolumn{2}{@{}l}{\emph{The explicit sofas}}\\*
$A_1(\theta);\ K_\theta,\ S_\theta$ & area of the one-phase sofa; the one-phase cap and sofa\\
$G_\theta,\ \Garea(\theta)$ & pattern-I candidate and its area. The candidate is optimal through $\theta_c$ and continues to $\theta_3$\\
$T_\theta,\ \Tarea(\theta)$ & the teardrop, $\pi/2\le\theta<\pi$ (\Cref{o:ch:T}), and its area\\
\addlinespace[4pt]
\multicolumn{2}{@{}l}{\emph{The matching equation for $\varphi^*<\theta\le\pi/2$ (\Cref{app:hand})}}\\*
$N,\ T$ & components of the matching equation adapted to the bifurcation\\
$N_1(\theta)$ & $N$ on the one-phase family, $(\theta\Ex(k\theta)/s+c-2)/s$; it has the sign of $\zeta$ in \Cref{lem:phistar}, so it is negative exactly for $\theta>\varphi^*$ (\Cref{lem:elem})\\
$Y$ & $(e^{k\theta}-1)/c=\theta\,\Ex(k\theta)/s$ (\Cref{sec:setting})\\
$\Ex(y),\ E_k(t)$ & $\int_0^1 e^{xy}\dd x$ and $t\Ex(kt)$ (\Cref{prop:closed}); in \Cref{prop:uniform} the subscript may be any real or complex number\\
\addlinespace[4pt]
\multicolumn{2}{@{}l}{\emph{Uniqueness}}\\*
$P_n,\ \eta_n$ & selection penalty and Hausdorff distance (\Cref{un:sec:select})\\
$\mathrm w_r(Z)$ & width of $Z$ in direction $u_r$ (\Cref{un:sec:width})\\
\bottomrule
\end{longtable}}
\clearpage\makeatletter\let\@oddhead\sofa@oddhead\makeatother

\backmatter
\printbibliography

\end{document}